\documentclass[11pt,reqno]{amsart}
\usepackage[T1]{fontenc}
\usepackage{lmodern,amssymb,mathtools,booktabs,microtype,tikz,adjustbox}
\usetikzlibrary{arrows.meta}
\usepackage[letterpaper,textwidth=6.8in,textheight=9in,centering]{geometry}

\usepackage[hidelinks,linktoc=all]{hyperref}
\hypersetup{pdftitle={Nonlocal minimal graphs over R7 at every stable (4,3) Lawson order},pdfsubject={Fractional perimeter on the stationary (4,3) Lawson branch},pdfkeywords={nonlocal minimal graph, Lawson cone, Jacobi field, interval arithmetic}}
\newtheorem{proposition}{Proposition}[section]

\newtheorem{corollary}{Corollary}[section]

\newtheorem{theorem}{Theorem}[section]
\newtheorem{lemma}{Lemma}[section]
\theoremstyle{definition}\newtheorem{definition}{Definition}[section]\theoremstyle{plain}

\DeclareMathOperator{\supp}{supp}\DeclareMathOperator{\sgn}{sgn}
\newcommand{\dd}{\,\mathrm d}
\numberwithin{equation}{section}
\numberwithin{figure}{section}
\numberwithin{table}{section}
\newcommand{\R}{\mathbb R}
\DeclareMathOperator{\PV}{PV}

\allowdisplaybreaks[2]
\title[Nonlocal minimal graphs at stable Lawson orders]{Nonlocal minimal graphs over $\R^7$}

\author[C. Gui]{Changfeng Gui}
\address{Department of Mathematics, University of Macau, Taipa,
	Macau SAR 519000, China.}
\email{changfenggui@um.edu.mo}

\author[Z. Qian]{Zhenye Qian}
\address{Department of Mathematics, The Chinese University of Hong Kong, Shatin, New Territories,
	Hong Kong.}
\email{zyqian@math.cuhk.edu.hk}

\author[J. Wei]{Juncheng Wei}
\address{Department of Mathematics, The Chinese University of Hong Kong, Shatin, New Territories,
	Hong Kong.}
\email{wei@math.cuhk.edu.hk}

\author[M. Zhao]{Mingfeng Zhao}
\address{School of Mathematics, Southwestern University of Finance
	and Economics, Chengdu 611130, China.}
\email{mingfengzhao@swufe.edu.cn}

\begin{document}
	\begin{abstract}
		In this paper, we construct counterexamples to the nonlocal Bernstein problem in dimension seven. More precisely, for every $0<s\leq\sigma_{4,3}$, where $\sigma_{4,3}$ is the stability threshold of the stationary $(4,3)$ Lawson cone introduced by D\'avila, del Pino and Wei \cite{DDW}, we first prove, by means of a nonlocal calibration, that the cone is the unique minimizer of the fractional $s$-perimeter with its prescribed exterior data. We then construct, on each side of the cone, a smooth minimizing hypersurface whose dilations foliate the corresponding region. Using these two foliations, we construct a smooth nonaffine entire solution of the nonlocal minimal graph equation in $\R^7$, whose graph has the vertical cylinder over the cone as its unique blow-down at infinity.
	\end{abstract}
	\maketitle
	\setlength{\parskip}{0.2cm}
	
	\begingroup
	\setlength{\parskip}{0pt}
	\tableofcontents
	\endgroup
	
	\section{Introduction}\label{sec:1-1}
	\subsection{History and background}\label{subsec:1-1}
	The~classical Bernstein problem asks whether every~entire solution of~the minimal surface
	equation
	\begin{equation*}
		\operatorname{div} \left(\frac{\nabla u}{\sqrt{1 + |\nabla u|^{2}}} \right) = 0
		\qquad \textnormal{in } \R^{n}
	\end{equation*}
	is affine. For\nobreakspace \begin{math} n \le 7 \end{math} the~answer is yes, by~the work of Bernstein,
	Fleming, De Giorgi, Almgren and Simons\nobreakspace \cite{Bernstein,Fleming,DeGiorgi,Almgren,Simons}.
	Simons\nobreakspace \cite{Simons} linked the~problem to~the stability of minimal cones. In~the next
	dimension, Bombieri, De Giorgi and Giusti\nobreakspace \cite{BDG} proved that the Simons\nobreakspace cone
	in\nobreakspace \begin{math} \R^{8} \end{math} minimizes area and constructed a~nonaffine entire
	minimal\nobreakspace graph over \begin{math} \R^{8} \end{math}. Their construction uses hypersurfaces on
	both\nobreakspace sides of~the Simons\nobreakspace cone. The~cylinder over~this cone is~the tangent\nobreakspace cone of~the graph
	at\nobreakspace infinity.
	
	Let\nobreakspace \begin{math} m, n \end{math} be positive integers and
	set\nobreakspace \begin{math} N = m + n \end{math}. Consider the~Lawson hypersurfaces
	\begin{equation*}
		\{(x, y) \in \R^{m} \times \R^{n}:\lvert y \rvert = \alpha \lvert x \rvert \}, \qquad \alpha > 0.
	\end{equation*}
	For\nobreakspace \begin{math} m, n \ge 2 \end{math} the hypersurface is stationary for~the classical area
	functional when \begin{math} \alpha = \sqrt{(n - 1)/(m - 1)} \end{math}. Lawson and
	Sim\~oes\nobreakspace \cite{Lawson,Simoes} studied which of~these stationary hypersurfaces minimize area.
	For~proofs of minimality by calibration and foliation, as\nobreakspace well as quantitative estimates,
	see\nobreakspace \cite{Davini,DPP,DPM,Liu}.
	
	Hardt and Simon\nobreakspace \cite{HS} proved that if~an area-minimizing hypercone has~an isolated
	singularity, then each\nobreakspace component of~its complement admits a~foliation by dilations of
	a~smooth minimizing hypersurface. They described the asymptotics of~these hypersurfaces
	in~terms of Jacobi\nobreakspace fields on~the cone. In\nobreakspace \cite{Simon89}, Simon used this description to
	construct entire minimal\nobreakspace graphs asymptotic to cylinders over a~large class of minimizing
	cones, among them the nonsymmetric Lawson\nobreakspace cones. Mooney and Yang\nobreakspace \cite{MYfol,MY} gave
	related constructions in~the anisotropic setting.
	
	We study the~Bernstein problem for~the fractional\nobreakspace perimeter of Caffarelli, Roquejoffre and
	Savin\nobreakspace \cite{CRS}. Fix\nobreakspace \begin{math} 0 < s < 1 \end{math} and a~bounded
	open\nobreakspace set\nobreakspace \begin{math} D \subset \R^{N} \end{math}. The~fractional
	\begin{math} s \end{math}-perimeter of a~measurable set\nobreakspace \begin{math} E \end{math}
	in\nobreakspace \begin{math} D \end{math} is
	\begin{equation*}
		P_{s}(E; D) = \frac{1}{2} \iint_{\{P \in D\ {\rm or}\ Q \in D\}}
		\frac{|\chi_{E}(P) - \chi_{E}(Q)|}{|P - Q|^{N + s}} \, dP \, dQ.
	\end{equation*}
	A~set minimizes the fractional\nobreakspace perimeter if~no measurable set agreeing with it
	almost\nobreakspace everywhere outside \begin{math} D \end{math} has smaller fractional\nobreakspace perimeter. We
	take the exterior-minus-interior convention for~the nonlocal mean\nobreakspace curvature,
	\begin{equation*}
		H_{s}[E](P) = \PV \int_{\R^{N}} \frac{1 - 2\chi_{E}(Q)}{|P - Q|^{N + s}} \, dQ.
	\end{equation*}
	Thus the~curvature at a~single point depends on~the entire set. In\nobreakspace \cite{CRS}, Caffarelli,
	Roquejoffre and Savin established compactness, regularity and density estimates and reduced
	the~regularity problem to~the study of minimizing cones. Figalli and Valdinoci\nobreakspace \cite{FV}
	proved regularity for Lipschitz nonlocal minimal\nobreakspace graphs. They also showed that the absence
	of singular minimizing cones in a~given dimension implies the~Bernstein theorem for~graphs
	over~that dimension. For further results on regularity and~the variational properties of
	nonlocal minimal\nobreakspace graphs, see\nobreakspace \cite{BFV,CL}.
	
	The order\nobreakspace \begin{math} s \end{math} affects the~geometry of nonlocal minimal cones. In~the
	plane, Savin and Valdinoci\nobreakspace \cite{SV} proved that~every minimizing cone is flat
	for\nobreakspace all\nobreakspace \begin{math} s \in (0, 1) \end{math}. The~results of Caffarelli and
	Valdinoci\nobreakspace \cite{CV} give the~classical range of dimensions for regularity
	when\nobreakspace \begin{math} s \end{math} is sufficiently close to\nobreakspace one.
	
	For stable\nobreakspace cones in\nobreakspace dimension three, Cabr\'e, Cinti and Serra\nobreakspace \cite{CCS} proved flatness
	for~orders sufficiently close to\nobreakspace \begin{math} s = 1 \end{math}. Chan, Dipierro, Serra and
	Valdinoci\nobreakspace \cite{CDSV} developed an approximation theory for~stable nonlocal minimal surfaces
	and quantified the~separation between sheets. Dipierro, Serra, Tsiamis and
	Valdinoci\nobreakspace \cite{DSTV} extended the~analysis to~higher dimensions. They proved that~stable
	entire hypersurfaces in\nobreakspace \begin{math} \R^{7} \end{math} are flat
	for\nobreakspace \begin{math} s \end{math} sufficiently close to\nobreakspace one and obtained compactness results for
	stable\nobreakspace cones in\nobreakspace \begin{math} \R^{8} \end{math}. For sufficiently small\nobreakspace orders, see
	the~flatness results of Caselli\nobreakspace \cite{Caselli} in\nobreakspace dimension two~and Tsiamis\nobreakspace \cite{Tsiamis}
	in\nobreakspace dimension three.
	
	For~the nonlocal Lawson\nobreakspace cones, D\'avila, del Pino and Wei\nobreakspace \cite{DDW} proved that~there is
	a~unique stationary aperture \begin{math} \alpha_{m, n}(s) \end{math} for~each~pair
	\begin{math} (m, n) \end{math} and every\nobreakspace \begin{math} s \in (0, 1) \end{math}. A~sharp
	Hardy\nobreakspace inequality on~the cone led them to~stable singular cones in\nobreakspace dimension seven for
	small\nobreakspace \begin{math} s \end{math} and to~the question of whether a~stability threshold exists.
	In\nobreakspace \cite{threshold}, Gui, Qian, Wei and Zhao determined the~stability intervals of~all
	nonlocal Lawson\nobreakspace cones. Each of~the three families \begin{math} (4, 3) \end{math},
	\begin{math} (5, 2) \end{math} and\nobreakspace \begin{math} (6, 1) \end{math} in\nobreakspace dimension seven has
	a~unique stability threshold. For~the family \begin{math} (4, 3) \end{math}, we write
	\begin{equation*}
		C_{s} = \{(x, y) \in \R^{4} \times \R^{3}:\lvert y \rvert > \alpha(s) \lvert x \rvert \},
		\qquad \Sigma_{s} = \partial C_{s} \setminus \{0\}, \qquad
		\alpha(s) = \alpha_{4, 3}(s).
	\end{equation*}
	Then\nobreakspace \begin{math} \Sigma_{s} \end{math} is stable if\nobreakspace and\nobreakspace only\nobreakspace if
	\begin{math} 0 < s \le \sigma_{4, 3} \end{math}, where\nobreakspace \begin{math} \sigma_{4, 3} \end{math}
	is~the unique zero of~the Hardy\nobreakspace gap along~the stationary\nobreakspace branch.
	
	Using a~quartic level-set function and Cabr\'e's nonlocal calibration,
	Palatucci\nobreakspace \cite{Palatucci} proved that both\nobreakspace phases of~the stationary
	\begin{math} (4, 3) \end{math} cone minimize the fractional\nobreakspace perimeter for sufficiently small
	positive \begin{math} s \end{math}. See\nobreakspace \cite{Cabre} for~the calibration theorem. For~the
	Simons\nobreakspace cone in\nobreakspace \begin{math} \R^{8} \end{math}, Novaga and Paolini\nobreakspace \cite{NP} proved
	minimality for~orders sufficiently close to\nobreakspace \begin{math} s = 1 \end{math}. Del Pino and
	Wei\nobreakspace \cite{DPW} constructed nonaffine entire graphs over \begin{math} \R^{8} \end{math} with
	zero fractional mean\nobreakspace curvature for\nobreakspace \begin{math} s \end{math} sufficiently close to\nobreakspace one. They
	matched fractional minimal leaves with Jacobi\nobreakspace fields on~the Simons\nobreakspace cylinder and with
	a~classical core.
	
	In\nobreakspace dimension seven two~questions remain.
	
	{\bfseries (i)} Does \begin{math} C_{s} \end{math} minimize the fractional\nobreakspace perimeter
	throughout its~stability interval?
	
	{\bfseries (ii)} Does the~geometry of\nobreakspace \begin{math} C_{s} \end{math} yield a~nonlocal
	analogue of~the Bombieri--De Giorgi--Giusti graph in~one lower dimension?
	
	Both~answers are affirmative. In\nobreakspace particular, we obtain an~entire minimizing graph over
	\begin{math} \R^{7} \end{math} for\nobreakspace every \begin{math} 0 < s \le \sigma_{4, 3} \end{math}.
	
	\subsection{Main results}\label{subsec:1-2}
	The~following theorem also gives the~growth of~the graph at\nobreakspace infinity.
	\begin{theorem}
		\label{thm:1-1}
		For\nobreakspace every \begin{math} 0 < s \le \sigma = \sigma_{4, 3} \end{math} there is
		an\nobreakspace \begin{math} O(4) \times O(3) \end{math}-invariant, nonaffine
		\begin{math} u_{s} \in C^{\infty}(\R^{7}) \end{math}
		with\nobreakspace \begin{math} u_{s}(0) = 0 \end{math}. Its~subgraph
		\begin{math} E_{s} = \{(X, z):z < u_{s}(X)\} \end{math} minimizes
		\begin{math} s \end{math}-perimeter in every\nobreakspace ball of\nobreakspace \begin{math} \R^{8} \end{math} among
		measurable sets with the\nobreakspace same exterior\nobreakspace data, and
		\[
		\chi_{R^{-1}E_{s}} \longrightarrow \chi_{C_{s} \times \R}
		\quad \text{in }L^{1}_{\mathrm{loc}}(\R^{8}) \quad (R \to \infty).
		\]
		Let \begin{math} \mu = \mu(s) = (5 - s)/2 \end{math}.
		For\nobreakspace \begin{math} s < \sigma \end{math}, let
		\begin{math} \gamma(s) \in (3/2, \mu) \end{math} be~the smaller radial\nobreakspace root in
		Proposition~\ref{prop:3-1}. For\nobreakspace \begin{math} r \ge 2 \end{math}, the
		function\nobreakspace \begin{math} A_{s} \end{math} is defined by
		\[
		A_{s}(r) =
		\begin{cases}
			r^{1 + \gamma(s)}, & s < \sigma,\\
			r^{1 + \mu}(\log r)^{-1/\mu}, & s = \sigma .
		\end{cases}
		\]
		If\nobreakspace \begin{math} r = \lvert X \rvert \ge 2 \end{math}, then
		\begin{math} \lvert u_{s}(X) \rvert \le C_{0}(s)A_{s}(r) \end{math}. Moreover,
		if\nobreakspace \begin{math} K \end{math} is a~closed angular subcone of\nobreakspace \begin{math} C_{s} \end{math}
		or \begin{math} \R^{7} \setminus \overline{C_{s}} \end{math}, then there are constants
		\begin{math} c > 0 \end{math} and\nobreakspace \begin{math} r_{0} \ge 2 \end{math}, depending
		on\nobreakspace \begin{math} s \end{math} and\nobreakspace \begin{math} K \end{math}, such\nobreakspace that
		for\nobreakspace \begin{math} X \in K \end{math} and\nobreakspace \begin{math} r \ge r_{0} \end{math} we have
		\begin{math} u_{s}(X) \ge cA_{s}(r) \end{math} or
		\begin{math} u_{s}(X) \le -cA_{s}(r) \end{math}, respectively.
	\end{theorem}
	
	For~the specified blow-down the~endpoint is sharp. Indeed,
	if\nobreakspace \begin{math} \sigma < s < 1 \end{math}, then by \textbf{Lemma~\ref{lem:14-1}} no entire
	perimeter minimizer has \begin{math} C_{s} \times \R \end{math} as~a blow-down along even
	a~single sequence of~radii tending to\nobreakspace infinity. There may still be graphs with other
	tangent\nobreakspace cones at\nobreakspace infinity.
	
	\subsection{Outline of the proof}\label{subsec:1-3}
	\noindent\textbf{Step 1. Minimality of the cone.}
	Cabr\'e's calibration theorem \cite{Cabre} reduces minimality to a
	curvature sign on a foliation of each chamber. The choice of the leaves
	is dictated by two conditions. At the vertex we want a profile $g_b$
	with vanishing quadratic term. At infinity we want to use the exponent
	$\mu=(5-s)/2$ at which the radial Jacobi coefficient takes its minimum
	$c_s(\mu)=-\Delta_s$ (Proposition~\ref{prop:3-1}).
	For $b=\alpha(s)^2$ or $\alpha(s)^{-2}$ the choice
	\[
	g_b(r)^2=br^2+(1+cr^2)^{-d}
	=1+(b-cd)r^2+O(r^4),\qquad
	g_b(r)-\sqrt b\,r\sim\frac{c^{-d}}{2\sqrt b}\,r^{-2d-1}
	\]
	meets both conditions when $cd=b$ and $2d+1=\mu$.
	Compare the quartic defining function of Palatucci~\cite{Palatucci}.
	
	Appendix~\ref{app:A-1} gives the comparison near the axes and the
	expansion at infinity. Even at $s=\sigma$, where $\Delta_s=0$,
	the finite-radius correction gives a strict sign. On $1/128\le R\le128$
	we interpolate on three grids of alternating Chebyshev nodes.
	Appendices~\ref{app:B-1} and~\ref{app:C-1} bound the interpolation
	error and enclose the nodal values. The computer-assisted estimates
	are confined to the curvature signs and the parameter enclosures used
	for them. We use Arb ball arithmetic and Johansson's integration
	algorithm~\cite{arb,arbint}. Every comparison includes the quadrature
	error. The order and root bounds in Propositions~\ref{prop:2-1}
	and~\ref{prop:3-1} are analytic.
	
	\noindent\textbf{Step 2. Minimizing hypersurfaces.}
	We seek a foliation by minimizing leaves on either side, as in the
	classical construction of Hardt and Simon~\cite{HS}. In either order
	of the factors, approximate the chamber $C(c)=\{|z|>c|x|\}$ from within
	by $C(b_j)$, $b_j\downarrow c$. We minimize inside this constraint
	with the cone data fixed outside $B_1^m\times B_{b_j}^n$.
	Ordering under union and intersection, rearrangement and dilation
	gives a radial profile $g_j$ with $g_j$ nondecreasing and $g_j(r)/r$
	nonincreasing (compare \cite{CdL,BLL}). We dilate by $1/g_j(0+)$.
	Minimality of the limiting cone removes the constraint in the limit.
	Regularity and strict comparison then give the smooth foliation in
	Proposition~\ref{prop:4-3} (see \cite{CRS,FV,BFV,DSV}).
	
	\noindent\textbf{Step 3. Matching and barriers.}
	Choosing a minimizing leaf at each height does not make the assembled
	surface stationary, since each slice interacts with every other slice.
	To control this error we match the first two terms of the normal height
	of a leaf to the two traces of a Jacobi field on the cylinder.
	
	For $s<\sigma$ the two radial roots $\gamma<\gamma_+$ are simple.
	The Mellin transform in Proposition~\ref{prop:5-2}
	(compare \cite{DRVW}) gives the inward height
	\[
	h_j^{\rm in}(r)=A_jr^{-\gamma}+B_jr^{-\gamma_+}
	+O(r^{-2\gamma-1+\varepsilon}),\qquad A_j>0.
	\]
	A dilation by $\lambda$ multiplies the coefficients by
	$\lambda^{1+\gamma}$ and $\lambda^{1+\gamma_+}$, respectively.
	Thus choosing the first coefficient already prescribes the second.
	Following Simon~\cite{Simon89}, we use inversion and axial translation
	to construct fields on the cylinder. The slow trace is obtained from
	the fast trace by a fractional Poisson extension (compare \cite{CS}),
	with a subtraction at infinity for growing data.
	Proposition~\ref{prop:6-1} matches the two traces by a finite iteration.
	Reflection in the target slice cancels the first-order errors, and a
	positive field with exponent between the roots produces the strict
	barriers of Proposition~\ref{prop:7-1}.
	
	At $s=\sigma$ the roots coalesce. The leading term is now
	$r^{-\mu}(A_j+B_j\log r)$. The logarithmic comparison profiles of
	Proposition~\ref{prop:9-3} imply $B_j>0$ in Proposition~\ref{prop:10-1}.
	The matching and the construction of the barriers both require
	logarithmic corrections, developed in Section~\ref{sec:12-1}.
	
	\noindent\textbf{Step 4. Exhaustion.}
	Following Simon~\cite{Simon89}, we solve the graph problem on $B_T$
	with exterior value $(L+U)/2$ between the two barriers
	\cite{CL}. Comparison reduces the largest vertical displacement $M_T$
	beyond the barriers to a fixed ball. The relative energy of this
	displacement is at most $C_0M_T$. If $M_T$ is large, density estimates
	and the level-set inequality of Lemma~\ref{lem:8-1} give
	\[
	cM_T R^{9-2P-s}\le C_0M_T+C_R .
	\]
	Here $P=1+\gamma$ below the threshold. At the threshold we take
	$P=1+\mu+\xi$, $0<\xi<1/2$, to absorb logarithmic factors.
	In either case $8-2P-s>0$, so a single large $R$ gives a bound
	independent of $T$. Theorem~\ref{thm:8-1} then yields the entire
	minimizer.
	
	\section{The parameter and the comparison problem}\label{sec:2-1}
	For $0<s<1$, recall that $C_s=C(\alpha(s))$ and
	$\Sigma_s=\partial C_s\setminus\{0\}$. The stationary aperture
	\begin{math} \alpha(s) \in (0, \infty) \end{math} is~the unique
	number\nobreakspace \begin{math} a > 0 \end{math} for~which the~cone
	\begin{math} C(a) = \{\lvert y \rvert > a \lvert x \rvert \} \end{math} satisfies
	\begin{equation*}
		\PV \int_{\R^{7}}
		\frac{1 - 2\chi_{C(a)}(Y)}{|Y - (e_{4}, ae_{3})|^{7 + s}} \, dY = 0 .
	\end{equation*}
	Throughout, \begin{math} e_{j} \end{math} denotes a~fixed unit\nobreakspace vector
	in\nobreakspace \begin{math} \R^{j} \end{math}. Invariance under dilations and rotations implies that the
	nonlocal mean\nobreakspace curvature vanishes at~every regular point of~the cone. The~existence and
	uniqueness of~the stationary aperture were proved in\nobreakspace \cite[Theorem 3]{DDW}.
	
	Fix the~unit point
	\begin{math} P_{\ast} = (e_{4}, \alpha e_{3})/\sqrt{1 + \alpha^{2}} \end{math}, where
	\begin{math} \alpha = \alpha(s) \end{math}. Let\nobreakspace \begin{math} \nu \end{math} be a~continuous
	unit\nobreakspace normal on\nobreakspace \begin{math} \Sigma_{s} \end{math}, and set
	\begin{math} \Lambda_{s} = \Sigma_{s} \cap S^{6} \end{math} and
	\begin{math} L_{s} = \mathcal{H}^{5}(\Lambda_{s}) \end{math}.
	Following\nobreakspace \cite[equations~(2.7)--(2.9)]{threshold}, we define the~normalized Hardy\nobreakspace gap by
	\begin{equation*}
		G_{s} = \frac{1}{L_{s}} \PV \int_{\Sigma_{s}}
		\frac{\nu(P_{\ast}) \cdot \nu(Y) - |Y|^{-(5 - s)/2}}{|P_{\ast} - Y|^{7 + s}} \, d \mathcal{H}^{6}(Y).
	\end{equation*}
	By\nobreakspace \cite[Theorem~1(3) and Proposition~6.1]{threshold}, the
	function\nobreakspace \begin{math} G_{s} \end{math} has a~unique zero
	\begin{math} \sigma = \sigma_{4, 3} \end{math} in\nobreakspace \begin{math} (0, 1) \end{math},
	and\nobreakspace \begin{math} \Sigma_{s} \end{math} is stable
	if\nobreakspace and\nobreakspace only\nobreakspace if\nobreakspace \begin{math} s \le \sigma \end{math}. We also use the unnormalized
	Hardy\nobreakspace gap\nobreakspace \begin{math} \Delta_{s} = L_{s}G_{s} \end{math}. In
	\textbf{Proposition~\ref{prop:2-1}} we derive the order bound needed for the Jacobi operator.

\begin{figure}[htbp]\centering
		\begin{tikzpicture}[x=1.23cm,y=1.05cm,>=Latex,font=\small]
			\draw[->] (0,0)--(3.1,0) node[below] {$|x|$};\draw[->] (0,0)--(0,2.8) node[left] {$|y|$};
			\draw[gray,dashed] (0,0)--(2.94,2.45);
			\draw[thick,blue!60!black,domain=0:2.88,samples=75] plot(\x,{sqrt((25/36)*\x*\x+exp(-0.7*ln(1+(25/36)*\x*\x/0.7)))});
			\draw[gray](-0.055,1)--(0.055,1) node[left=4pt] {$1$};\node at (1.55,-0.53){$(4,3)$};
			\begin{scope}[shift={(4.62,0)}]
				\draw[->] (0,0)--(2.65,0) node[below] {$|x'|$};\draw[->] (0,0)--(0,3.08) node[left] {$|y'|$};
				\draw[gray,dashed] (0,0)--(2.475,2.97);
				\draw[thick,orange!80!black,domain=0:2.45,samples=75] plot(\x,{sqrt(\x*\x/((25/36))+exp(-0.7*ln(1+\x*\x/((25/36)*0.7))))});
				\draw[gray](-0.055,1)--(0.055,1) node[left=4pt] {$1$};\node at (1.35,-0.53){$(3,4)$};
		\end{scope}\end{tikzpicture}
		\caption{Comparison profiles from \eqref{eqn:2-1} (solid) and their asymptotic cones (dashed). The schematic plots use $d=7/10$ and slopes $5/6$ and $6/5$.}\label{fig:2-1}
	\end{figure}
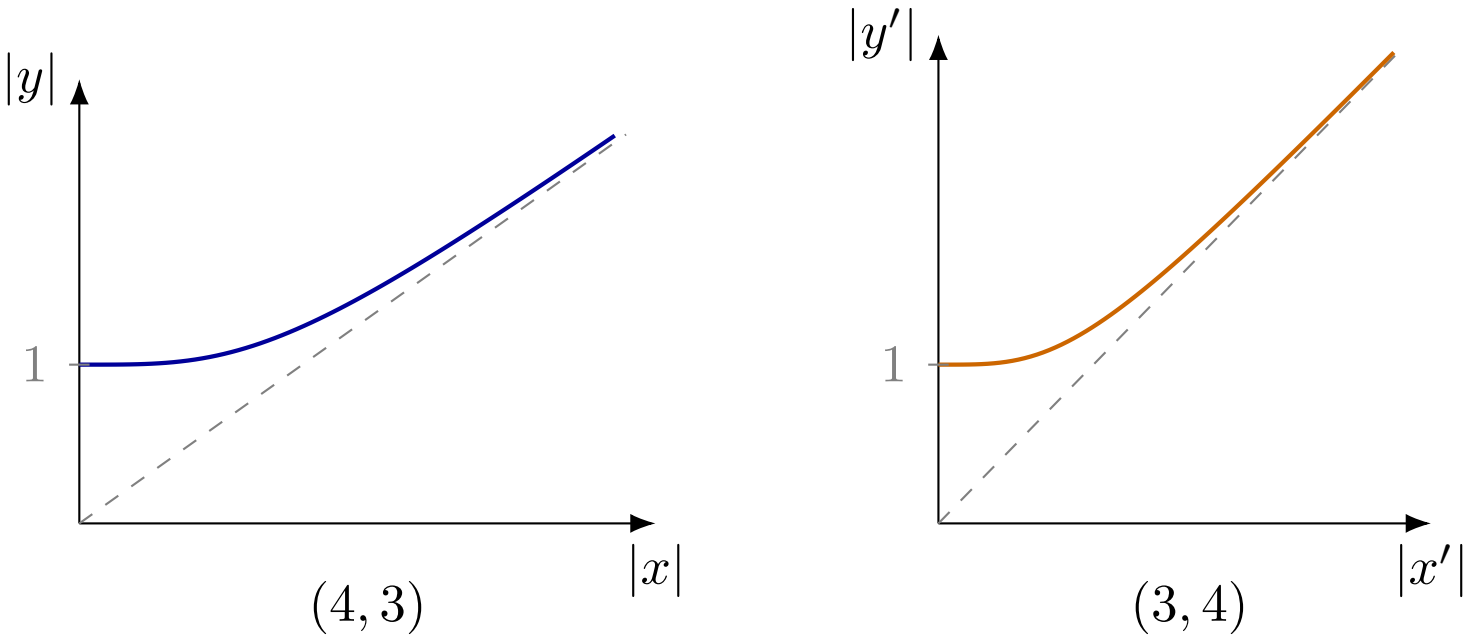

	For \begin{math} (m, n) = (4, 3), (3, 4) \end{math},
	take\nobreakspace \begin{math} b = \alpha(s)^{2} \end{math} and
	\begin{math} b = \alpha(s)^{-2} \end{math}, respectively. In\nobreakspace either case, set
	\begin{equation} \label{eqn:2-1}
		d = \tfrac{3 - s}{4}, \quad c = b/d, \quad g_{b}(R) = \sqrt{bR^{2} + (1 + cR^{2})^{-d}}, \qquad
		G_{mn} = \{\lvert y \rvert > g_{b}(\lvert x \rvert )\}.
	\end{equation}
	For~fixed unit vectors \begin{math} e_{m}, e_{n} \end{math}, the~curvature at
	\begin{math} P = (Re_{m}, g_{b}(R)e_{n}) \end{math} is defined by
	\begin{equation} \label{eqn:2-2}
		H_{mn}(s, R) = \PV \int_{\R^{7}}(1 - 2\chi_{G_{mn}}(Y))|Y - P|^{-7 - s} \, dY.
	\end{equation}
	For\nobreakspace every\nobreakspace \begin{math} 0 < s < 1 \end{math}, the principal\nobreakspace value in\nobreakspace \eqref{eqn:2-2} exists.
	Indeed, \begin{math} G_{mn} = \{F > 0\} \end{math}, where
	\begin{equation*}
		F(x, y) = |y|^{2} - b|x|^{2} - (1 + c|x|^{2})^{-d},
		\qquad |\nabla_{y} F(P)| = 2g_{b}(R) > 0 .
	\end{equation*}
	This~inequality holds even at\nobreakspace \begin{math} R = 0 \end{math}. If~the phase and~its tangent
	halfspace differ at\nobreakspace \begin{math} P + t \omega \end{math}, Taylor's formula gives
	\begin{math} \lvert \nabla F(P) \cdot \omega \rvert \le C_{P}t \end{math}. The~resulting
	band on\nobreakspace \begin{math} S^{6} \end{math} has measure \begin{math} O_{P}(t) \end{math}.
	Reflection across the tangent\nobreakspace plane interchanges the two halfspaces and preserves both the
	kernel and~every annulus centered at\nobreakspace \begin{math} P \end{math}. The~signed integral for~the
	tangent halfspace therefore vanishes on~each such annulus. The contribution near~the point
	is thus \begin{math} O(\int_{0}^{1}t^{-s} \, dt) \end{math}, while the~integral at\nobreakspace infinity
	is bounded by
	\begin{math} \lvert S^{6} \rvert \int_{1}^{\infty} t^{-1 - s} \, dt \end{math}. We take
	the~positive chamber in each\nobreakspace order of~the factors, so we must show that the curvature
	in\nobreakspace \eqref{eqn:2-2} is negative in\nobreakspace both cases. Figure~\ref{fig:2-1} shows the two profiles.
	
	The~proof of \textbf{Theorem~\ref{thm:1-1}} begins by determining the~signs of~the
	two~curvatures. At~the critical\nobreakspace order, the double\nobreakspace root of~the radial Jacobi\nobreakspace equation calls
	for a~separate matching argument.
	\begin{figure}[htbp]\centering
		\begin{tikzpicture}[x=1.23cm,y=1cm,>=Latex,font=\small]
			\fill[orange!15] (1.9,0) rectangle (6,2.65);\foreach \i in {1,2}{\draw[orange!60!black] ({1.9+4.1*\i/3},0)--({1.9+4.1*\i/3},2.65);}\fill[blue!12] (0,0) rectangle (1.9,2.65);\fill[blue!12] (6.0,0) rectangle (7.4,2.65);
			\draw[gray!65] (0,2.65)--(7.4,2.65);\draw[->] (0,0)--(7.7,0) node[right]{$R$};\draw[->] (0,0)--(0,2.93) node[above]{$s$};
			\draw[densely dashed,gray] (1.9,0)--(1.9,2.65) (6,0)--(6,2.65);
			\node[below]at (1.9,0){$1/128$};\node[below]at (6,0){$128$};\node[left] at (0,2.65){$\sigma$};
			\node[align=center]at (0.9,1.32){near\\axis};\node[align=center]at (6.7,1.32){far\\end};\node[below] at (3.2667,0){$1$};\node[below] at (4.6333,0){$8$};
			\node at (2.5833,1.32){$15\times90$};\node at (3.95,1.32){$19\times60$};\node at (5.3167,1.32){$19\times71$};
		\end{tikzpicture}
		\caption{Ranges in the $(R,s)$ plane, with schematic axis scales. Blue indicates the axis and exterior bounds. The three central rectangles cover the full order interval in both phases. The two numbers indicate the numbers of order and radius nodes. We evaluate the pairs whose indices have even sum.}\label{fig:2-2}
	\end{figure}
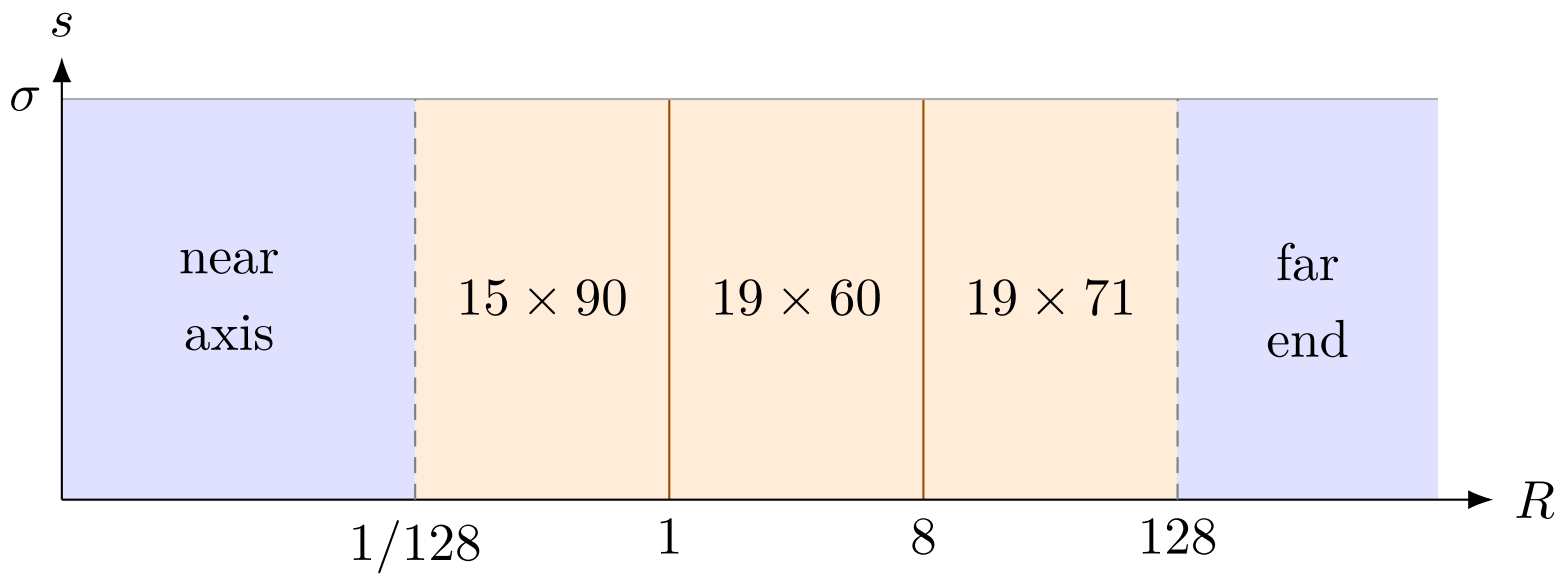
	
	Figure~\ref{fig:2-2} shows how we divide the~range of~radii into~three parts. Before
	estimating the~curvatures, we derive integral formulas for~the stationary aperture and~the
	normalized Hardy\nobreakspace gap.
	
	\subsection{The stationary slope and the Hardy gap}
	\label{subsec:2-1}
	
	For\nobreakspace \begin{math} j \ge 2 \end{math}, define the~spherical coordinate weight and~the
	corresponding normalized integral by
	\begin{equation*}
		w_{j}(u) = \frac{\Gamma(j/2)}{\sqrt{\pi} \, \Gamma((j - 1)/2)}(1 - u^{2})^{(j - 3)/2},
		\qquad \langle f \rangle_{j} = \int_{-1}^{1}f(u)w_{j}(u) \, du .
	\end{equation*}
	For \begin{math} \omega = (\cos \theta, \sin \theta \, \eta) \end{math},
	\begin{math} \eta \in S^{j - 2} \end{math}, we have
	\begin{math} d \omega = \sin^{j - 2} \theta \, d \theta \, d \eta \end{math}. By~the
	change\nobreakspace of\nobreakspace variables \begin{math} u = \cos \theta \end{math}, we obtain
	\begin{equation*}
		\int_{-1}^{1}(1 - u^{2})^{(j - 3)/2} \, du = \mathrm{B}\!\left(\tfrac{1}{2}, \tfrac{j - 1}{2} \right),
		\qquad \frac{1}{|S^{j - 1}|} \int_{S^{j - 1}}f(\omega_{1}) \, d \omega = \langle f \rangle_{j} .
	\end{equation*}
	In\nobreakspace particular, \begin{math} \langle 1 \rangle_{j} = 1 \end{math},
	\begin{math} w_{3} = 1/2 \end{math} and
	\begin{math} w_{4}(u) = 2 \sqrt{1 - u^{2}}/\pi \end{math}.
	\begin{lemma}\label{lem:2-1}
		Let\nobreakspace \begin{math} F \end{math} be a~real quadratic polynomial
		such\nobreakspace that\nobreakspace \begin{math} F(P) = 0 \end{math} and\nobreakspace \begin{math} \nabla F(P) \ne 0 \end{math} at
		a~point in\nobreakspace \begin{math} \R^{7} \end{math}. We write
		\begin{math} F(P + r \omega) = 2r \ell(\omega) + r^{2} \phi(\omega) \end{math}
		for\nobreakspace \begin{math} \omega \in S^{6} \end{math}. Then
		for\nobreakspace any\nobreakspace \begin{math} 0 < s < 1 \end{math}, the~nonlocal mean\nobreakspace curvature with~the sign
		convention in\nobreakspace \eqref{eqn:2-2} satisfies
		\begin{equation} \label{eqn:2-3}
			H_{s}[\{F > 0\}](P) = -\frac{2^{-s}}{s} \int_{S^{6}}
			\sgn (\phi)|\phi|^{s} |\ell|^{-s} \, d \omega .
		\end{equation}
		For \begin{math} (m, n) = (4, 3), (3, 4) \end{math}, the~normalized angular average is
		defined by
		\begin{equation*}
			\langle F \rangle_{m, n} = \int_{-1}^{1}\!\int_{-1}^{1} F(u, v)w_{m}(u)w_{n}(v) \, dv \, du,
			\qquad w_{3}(v) = \tfrac{1}{2}, \quad w_{4}(v) = \tfrac{2}{\pi} \sqrt{1 - v^{2}}.
		\end{equation*}
		For\nobreakspace \begin{math} 0 \le t < 1 \end{math}, set
		\begin{math} T_{m, n}(t) = \langle |v - tu|^{-s} \rangle_{m, n} \end{math}. Then for\nobreakspace any
		complex number\nobreakspace \begin{math} s \end{math} with\nobreakspace \begin{math} \Re s < 1 \end{math}, we have
		\begin{equation} \label{eqn:2-4}
			T_{m, n}(t) = c_{n}(s) \, {}_{2}F_{1}\!\left(\frac{s}{2}, \frac{s + 2 - n}{2}; \frac{m}{2}; t^{2} \right),
			\qquad c_{n}(s) = \frac{\Gamma(n/2)\Gamma((1 - s)/2)}
			{\sqrt{\pi} \, \Gamma((n - s)/2)} .
		\end{equation}
		For\nobreakspace \begin{math} 0 < s < 1 \end{math}, \begin{math} q = (7 + s)/2 \end{math}
		and\nobreakspace \begin{math} b > 0 \end{math}, define
		\begin{equation} \label{eqn:2-5}
			J(s, b) = \int_{0}^{1}(1 - v^{2})^{s}\!
			\left[\frac{v^{3} T_{4, 3}(v)}{(v^{2} + b)^{q}}
			-\frac{v^{2} T_{3, 4}(v)}{(1 + bv^{2})^{q}} \right]dv.
		\end{equation}
		With\nobreakspace \begin{math} \alpha = \sqrt{b} \end{math} and
		\begin{math} P = (e_{4}, \alpha e_{3}) \end{math}, we have
		\begin{equation*}
			H_{s}[C(\alpha)](P) = -\frac{8 \pi^{3} \alpha^{3}}{s2^{s}}J(s, b).
		\end{equation*}
		Moreover, the~function \begin{math} b \mapsto (1 + b)^{q}J(s, b) \end{math} is strictly
		decreasing and~its unique zero is\nobreakspace \begin{math} b = \alpha(s)^{2} \end{math}. By
		interchanging the two\nobreakspace factors and taking the~complement, we obtain the~stationary
		slope\nobreakspace \begin{math} 1/\alpha(s) \end{math} for~the pair \begin{math} (3, 4) \end{math}.
	\end{lemma}
	\begin{proof}
		We begin with~the curvature formula for a~quadratic polynomial. Since
		\begin{math} 2 \ell = \nabla F(P) \cdot \omega \end{math}
		and\nobreakspace \begin{math} \nabla F(P) \ne 0 \end{math}, the set\nobreakspace \begin{math} \{\ell = 0\} \end{math}
		is a~great sphere of surface measure\nobreakspace zero. For\nobreakspace \begin{math} \ell \ne 0 \end{math}, set
		\begin{math} r_{0} = 2 \lvert \ell/\phi \rvert \end{math}
		if\nobreakspace \begin{math} \phi \ne 0 \end{math} and\nobreakspace \begin{math} r_{0} = \infty \end{math}
		if\nobreakspace \begin{math} \phi = 0 \end{math}. The~signed indicator
		of\nobreakspace \begin{math} \{F > 0\} \end{math} equals \begin{math} -\sgn F \end{math} off~its
		boundary, and
		\begin{equation*}
			\tfrac{1}{2} \bigl[\sgn F(P + r \omega) + \sgn F(P - r \omega) \bigr]
			= \sgn (\phi) \, \mathbf{1}_{\{r > r_{0}\}} \qquad \textnormal{for all }r \ne r_{0}.
		\end{equation*}
		Integration in polar\nobreakspace coordinates gives
		\begin{equation*}
			H_{s}[\{F > 0\}](P)
			= -\int_{S^{6}} \sgn (\phi) \int_{r_{0}}^{\infty}r^{-1 - s} \, dr \, d \omega
			= -\frac{1}{s} \int_{S^{6}} \sgn (\phi)r_{0}^{-s} \, d \omega .
		\end{equation*}
		When\nobreakspace \begin{math} \phi = 0 \end{math}, the two linear terms have opposite signs
		for\nobreakspace every\nobreakspace \begin{math} r > 0 \end{math}, so the two integrands cancel. To justify
		the~passage to~the principal\nobreakspace value, we first exclude a~ball of
		radius\nobreakspace \begin{math} h \end{math} centered at~the point in question. Then
		\begin{equation*}
			\int_{\max (h, r_{0})}^{\infty} r^{-1 - s} \, dr \le s^{-1}r_{0}^{-s}
			\le C_{0}(s)|\ell|^{-s} \in L^{1}(S^{6}).
		\end{equation*}
		For~the last bound, note that\nobreakspace \begin{math} \phi \end{math} is bounded and~that, after
		a~rotation, \begin{math} \ell \end{math} is a~nonzero multiple of~the first coordinate
		on\nobreakspace \begin{math} S^{6} \end{math}. The corresponding weight\nobreakspace \begin{math} w_{7} \end{math} is
		bounded near\nobreakspace zero, which gives the~required integrability. We can therefore pass to~the
		limit by dominated convergence.
		
		For~the cone, we have \begin{math} F(x, y) = |y|^{2} - b|x|^{2} \end{math} and
		\begin{equation*}
			\phi = |\omega_{y}|^{2} - b|\omega_{x}|^{2}, \qquad
			\ell = \alpha e_{3} \cdot \omega_{y} - b e_{4} \cdot \omega_{x} .
		\end{equation*}
		Write \begin{math} \omega = (\sqrt{1 - h} \, \xi, \sqrt{h} \, \eta) \end{math},
		where\nobreakspace \begin{math} \xi \in S^{3} \end{math} and\nobreakspace \begin{math} \eta \in S^{2} \end{math}, and
		set\nobreakspace \begin{math} u = \xi \cdot e_{4} \end{math}
		and\nobreakspace \begin{math} v = \eta \cdot e_{3} \end{math}. In spherical coordinates, the
		substitution \begin{math} h = bk^{2}/(1 + bk^{2}) \end{math} gives
		\begin{equation*}
			d \omega = \tfrac{1}{2} h^{1/2}(1 - h) \, dh \, d \xi \, d \eta, \qquad
			\tfrac{1}{2} h^{1/2}(1 - h) \, dh = \alpha^{3} k^{2}(1 + bk^{2})^{-7/2} \, dk .
		\end{equation*}
		In\nobreakspace particular, we have
		\begin{equation*}
			\phi = \frac{b(k^{2} - 1)}{1 + bk^{2}}, \qquad
			\ell = \frac{b(kv - u)}{\sqrt{1 + bk^{2}}} .
		\end{equation*}
		For\nobreakspace \begin{math} k < 1 \end{math}, we have
		\begin{math} \langle|kv - u|^{-s} \rangle_{4, 3} = T_{3, 4}(k) \end{math}.
		For\nobreakspace \begin{math} k > 1 \end{math}, the substitution \begin{math} t = 1/k \end{math} gives
		\begin{math} \langle|kv - u|^{-s} \rangle_{4, 3} = t^{s} T_{4, 3}(t) \end{math} and
		\begin{equation*}
			\frac{k^{2}(k^{2} - 1)^{s}}{(1 + bk^{2})^{q}}t^{s} \lvert dk \rvert 
			= \frac{(1 - t^{2})^{s} t^{2q - s - 4}}{(t^{2} + b)^{q}} \, dt
			= \frac{(1 - t^{2})^{s} t^{3}}{(t^{2} + b)^{q}} \, dt .
		\end{equation*}
		Since \begin{math} |S^{3}||S^{2}| = 8 \pi^{3} \end{math}, the~curvature equals
		\begin{math} -8 \pi^{3} \alpha^{3}J(s, b)/(s2^{s}) \end{math}, with~the integral given
		by\nobreakspace \eqref{eqn:2-5}. To~prove monotonicity, note that for\nobreakspace \begin{math} 0 < v < 1 \end{math},
		\begin{equation*}
			\partial_{b} \frac{1 + b}{v^{2} + b} = \frac{v^{2} - 1}{(v^{2} + b)^{2}} < 0, \qquad
			\partial_{b} \frac{1 + b}{1 + bv^{2}} = \frac{1 - v^{2}}{(1 + bv^{2})^{2}} > 0 .
		\end{equation*}
		We know from\nobreakspace \cite[Theorem~3]{DDW} that \begin{math} H_{s}[C(\alpha(s))](P) = 0 \end{math}.
		In~the integral formula for~the curvature this~reads
		\begin{math} J(s, \alpha(s)^{2}) = 0 \end{math}. Of~the two derivatives above, the one
		on~the left is negative and~the one on~the right positive. As~the integral is a~difference,
		both\nobreakspace signs contribute to~the strict decrease of\nobreakspace \begin{math} (1 + b)^{q}J(s, b) \end{math},
		proving uniqueness of~the zero. With~the two\nobreakspace factors interchanged and~the slope inverted,
		the~phase coincides almost\nobreakspace everywhere with~the complement
		of\nobreakspace \begin{math} C(\alpha) \end{math}. The~point at~which we evaluate the~curvature becomes
		\begin{math} P/\alpha \end{math}, where~the scaling law gives
		\begin{math} -\alpha^{s} H_{s}[C(\alpha)](P) \end{math}.
		
		For~the angular average, we integrate first in~the second variable.
		For\nobreakspace \begin{math} \lvert t \rvert < 1 \end{math}, write
		\begin{math} f(t) = \int_{-1}^{1}|x - t|^{-s}w_{n}(x) \, dx \end{math}. Under~the
		change\nobreakspace of\nobreakspace variables \begin{math} x = (t + y)/(1 + ty) \end{math} the~endpoints remain fixed
		and
		\begin{equation*}
			x - t = \frac{(1 - t^{2})y}{1 + ty}, \quad
			1 - x^{2} = \frac{(1 - t^{2})(1 - y^{2})}{(1 + ty)^{2}}, \quad
			dx = \frac{1 - t^{2}}{(1 + ty)^{2}} \, dy .
		\end{equation*}
		With\nobreakspace \begin{math} a = (n - 1 - s)/2 \end{math} and\nobreakspace \begin{math} b = (1 - s)/2 \end{math},
		the~integral becomes
		\begin{equation*}
			f(t) = (1 - t^{2})^{a + b - 1/2}
			\int_{-1}^{1} |y|^{-s}(1 + ty)^{-2a}w_{n}(y) \, dy .
		\end{equation*}
		On\nobreakspace \begin{math} \lvert t \rvert \le v < 1 \end{math} the~binomial expansion converges
		uniformly. The integrability of \begin{math} |y|^{-\Re s}w_{n}(y) \end{math} therefore
		permits termwise integration. Symmetry eliminates the~odd powers. For~the remaining terms,
		the~beta integral and~the formula for~the binomial coefficients give
		\begin{equation*}
			\int_{-1}^{1} |y|^{2k - s}w_{n}(y) \, dy
			= c_{n}(s) \frac{(b)_{k}}{(a + 1/2)_{k}}, \qquad
			\frac{(2a)_{2k}}{(2k)!} = \frac{(a)_{k}(a + 1/2)_{k}}{k!(1/2)_{k}}.
		\end{equation*}
		Here \begin{math} (z)_{k} = \prod_{i = 0}^{k - 1}(z + i) \end{math}. By summing the~above
		series and applying Euler's transformation \cite[(15.8.1)]{DLMF} for\nobreakspace \begin{math} 0 \le t^{2} < 1 \end{math} with third
		parameter\nobreakspace \begin{math} 1/2 \end{math}, we obtain
		\begin{align*}
			f(t) &= c_{n}(s)(1 - t^{2})^{a + b - 1/2} \, {}_{2}F_{1}(a, b; 1/2; t^{2})\\
			&= c_{n}(s) \, {}_{2}F_{1}\!\left(\frac{s + 2 - n}{2}, \frac{s}{2}; \frac{1}{2}; t^{2} \right).
		\end{align*}
		For\nobreakspace each\nobreakspace \begin{math} 0 \le v < 1 \end{math}, the~series for\nobreakspace \begin{math} f(vu) \end{math}
		converges uniformly for\nobreakspace \begin{math} \lvert u \rvert \le 1 \end{math}. The~beta integral
		gives
		\begin{equation*}
			\int_{-1}^{1} u^{2k}w_{m}(u) \, du
			= \frac{\mathrm{B}(k + 1/2, (m - 1)/2)}{\mathrm{B}(1/2, (m - 1)/2)}
			= \frac{(1/2)_{k}}{(m/2)_{k}}.
		\end{equation*}
		Thus \begin{math} (1/2)_{k} \end{math} cancels the corresponding factor in~the denominator
		of~the series, proving\nobreakspace \eqref{eqn:2-4}.
	\end{proof}

	\begin{lemma}\label{lem:gap}
		Write $B=B(s)=\alpha(s)^2/(1+\alpha(s)^2)$, $P=1-B$,
		$Z=Pu+Bv$, $q=(7+s)/2$, $D=q/2$, and $\mu=(5-s)/2$.
		The normalized gap on the stationary branch is
		\begin{equation} \label{eqn:2-6}
			G_{s} = 2^{1 - q} \int_{0}^{\infty} \left\langle
			\frac{Z\cosh(\mu t) - 1}{(\cosh t - Z)^{q}} \right\rangle_{4, 3} \, dt .
		\end{equation}
		For $0<s<1$, $2/5<B<3/7$ and $B'<0$.
		The functions $B$ and $T(s)=2\Gamma(2D)G_s/\Gamma(D)^2$
		are real analytic across zero and on $(0,1)$, and
		\[
		T(0)>0,\qquad T'(s)\le -1/100\quad (0<s<7-2\sqrt{10}).
		\]
		The unique zero $\sigma$ of $T$ lies in $(0,7-2\sqrt{10})$.
		For $\Delta_s=L_s G_s$ we have $\Delta'_\sigma<0$.
		Moreover, with $x=B(0)$,
		\begin{equation} \label{eqn:2-7}
			\alpha(0)^{2} = \frac{x}{1 - x} < \frac{12}{17} < \left(\frac{841}{1000} \right)^{2}.
		\end{equation}
		
	\end{lemma}
	\begin{proof}
		In the normalization of \cite[Section~11.1]{DDW}, the constants at $P_\ast$ are
		\begin{align*}
			\mathsf{H}_{s} &= \PV \int_{\Sigma_{s}} \frac{1 - |Y|^{-\mu}}{|P_{\ast} - Y|^{7 + s}} \, d \mathcal{H}^{6}(Y),\\
			\mathsf{A}_{s}^{2} &= \int_{\Sigma_{s}} \frac{1 - \nu(P_{\ast}) \cdot \nu(Y)}{|P_{\ast} - Y|^{7 + s}} \, d \mathcal{H}^{6}(Y).
		\end{align*}
		Here the~exponent is\nobreakspace \begin{math} (7 - 2 - s)/2 = \mu \end{math}. Subtracting the
		two\nobreakspace integrals with a~common centered cutoff and passing to~the limit gives
		\begin{math} \mathsf{H}_{s} - \mathsf{A}_{s}^{2} = L_{s}G_{s} = \Delta_{s} \end{math}.
		Formula~\eqref{eqn:2-6} is \cite[(2.7)--(2.9)]{threshold}.
		Indeed the scalar product of the normals is $Bu+Pv$, so replacing it
		by $Z$ removes the term
		\[
		2^{1-q}(P-B)\int_0^\infty
		\left\langle\frac{(v-u)\cosh(\mu t)}{(\cosh t-Z)^q}\right\rangle_{4,3}\,dt
		= 2^{1-q}(P-B)G(s,B)=0
		\]
		by the stationary equation in that reference. Here $G(s,B)$ is that
		equation's residual, distinct from the normalized gap $G_s$.
		
		For $(m,n)=(4,3)$, the parameter $\lambda$ of \cite{threshold} is $B$,
		and their normalized gap is $G_s$. By Propositions~2.2--2.4, 6.1,
		6.2 and C.1 there, the stated range and monotonicity of $B$ hold,
		$T(0)>0$, and the zero is unique in the indicated range.
		The implicit equation is analytic across zero since $0<B(0)<1$
		and $G_\lambda(0,B(0))>0$ by \cite[(2.10)]{threshold}.
		Equations~(2.18)--(2.19) there give
		\[
		T(s)=\Theta(s,B(s)),\qquad
		\Theta(s,\lambda)=\frac{2^{2-q}\Gamma(q)}{\Gamma(q/2)^2}\Phi(s,\lambda).
		\]
		On $0<s<7-2\sqrt{10}$, Propositions~6.2 and 6.3 of
		\cite{threshold} give $\Phi_\lambda(s,B(s))>0$ and
		$\Theta_s(s,B(s))\le-1/100$. Consequently
		\[
		T'(s)=\Theta_s+\Theta_\lambda B'(s)\le -1/100 .
		\]
		Since\nobreakspace \begin{math} T(\sigma) = 0 \end{math} and
		\begin{math} L_{s} = |S^{3}||S^{2}|(1 - B)^{3/2}B \end{math}, it follows that
		\begin{equation*}
			\Delta_{s} > 0 \quad (0 \le s < \sigma), \qquad
			\Delta_{\sigma} = 0, \qquad
			\Delta'_{\sigma} = \frac{L_{\sigma} \Gamma(D_{\sigma})^{2}}{2 \Gamma(2D_{\sigma})}T'(\sigma) < 0,
			\qquad D_{\sigma} = (7 + \sigma)/4 .
		\end{equation*}
		We will need an upper\nobreakspace bound for~the limiting stationary aperture
		\begin{math} \alpha(0) = \lim_{s \downarrow 0} \alpha_{4, 3}(s) \end{math}.
		By\nobreakspace \cite[(C.2)]{threshold} for\nobreakspace \begin{math} (m, n) = (4, 3) \end{math}, the~number
		\begin{math} x = \alpha(0)^{2}/(1 + \alpha(0)^{2}) \end{math}
		satisfies\nobreakspace \begin{math} F(x) = 1 \end{math}, where
		\begin{math} F(t) = t^{3/2}(5 - 3t) \end{math}. Since
		\begin{math} F'(t) = \tfrac{15}{2} \sqrt{t}(1 - t) > 0 \end{math}
		for\nobreakspace \begin{math} 0 < t < 1 \end{math} and
		\begin{equation*}
			F(12/29)^{2} - 1 = \frac{12^{3}(5 \cdot 29 - 3 \cdot 12)^{2} - 29^{5}}{29^{5}}
			= \frac{19219}{29^{5}} > 0,
		\end{equation*}
		we have\nobreakspace \begin{math} x < 12/29 \end{math}. This gives $B(0)/(1-B(0))<12/17<0.841^2$, as asserted.
	\end{proof}
	
	\begin{proposition}\label{prop:2-1}
		The critical order satisfies $\sigma_{4,3}<1/4$.
	\end{proposition}
	\begin{proof}
		We give an analytic bound independent of the numerical enclosure
		in Appendix~\ref{app:A-1}. By Lemma~\ref{lem:gap} it suffices to
		show $T(1/4)<0$.
		Write $B=B(1/4)$ and $A=1-B$. Let\nobreakspace \begin{math} U, V \end{math} be~the independent
		first coordinates of\nobreakspace two points uniformly distributed
		on\nobreakspace \begin{math} S^{3}, S^{2} \end{math}, respectively.
		Set\nobreakspace \begin{math} Z = AU + BV \end{math} and
		\begin{math} M_{l} = \mathbb{E}[Z^{l}] \end{math}. For
		\begin{math} 2/5 \le B \le 3/7 \end{math}, we have
		\begin{equation*}
			C_{*} = \frac{2 \sqrt{2}}{\pi B A^{3/2}} \le \frac{39}{8}
		\end{equation*}
		since\nobreakspace \begin{math} BA^{3/2} \end{math} decreases on~this interval
		and\nobreakspace \begin{math} \pi > 3.14 \end{math}. For\nobreakspace each nonnegative even integer
		\begin{math} l \end{math}, integration first in\nobreakspace \begin{math} V \end{math} and then
		in\nobreakspace \begin{math} U \end{math} gives
		\begin{equation*}
			M_{l} = \frac{\mathbb{E}[(B + AU)^{l + 1}]}{B(l + 1)}
			= \frac{C_{*}}{l + 1} \int_{0}^{2A}(1 - t)^{l + 1} \sqrt{t} \sqrt{1 - t/(2A)} \, dt .
		\end{equation*}
		Indeed, $\mathbb{E}[(AU-B)^{l+1}]=-\mathbb{E}[(AU+B)^{l+1}]$ by symmetry. The~second
		equality uses the substitution \begin{math} t = A(1 - U) \end{math}. Dropping the~negative
		contribution from\nobreakspace \begin{math} t > 1 \end{math} and applying
		\begin{math} \sqrt{1 - t/(2A)} \le 1 - t/(4A) \end{math}, we obtain from~the beta integral
		\begin{equation*}
			M_{2k} \le F_{k} \frac{k + 23/16}{k + 7/4}, \qquad
			F_{k} = \frac{39}{8} \frac{\mathrm{B}(3/2, 2k + 2)}{2k + 1}
			= \frac{13}{10} \frac{(1/2)_{k} k!}{(7/4)_{k}(9/4)_{k}}.
		\end{equation*}
		Indeed, the~ratio of~the integral of~the subtracted term to~the first\nobreakspace integral is
		\begin{equation*}
			\frac{\mathrm{B}(5/2, 2k + 2)}{4A \, \mathrm{B}(3/2, 2k + 2)}
			= \frac{3}{16A(k + 7/4)} \ge \frac{5}{16(k + 7/4)}
		\end{equation*}
		since\nobreakspace \begin{math} A \le 3/5 \end{math}. The~identity for\nobreakspace \begin{math} F_{k} \end{math}
		follows from\nobreakspace \begin{math} F_{0} = 13/10 \end{math} and~the recurrence relation
		\begin{equation*}
			\frac{F_{k + 1}}{F_{k}} = \frac{(2k + 1)(2k + 2)}{(2k + 7/2)(2k + 9/2)}.
		\end{equation*}
		
		We can now show that the gap is negative at\nobreakspace \begin{math} s = 1/4 \end{math}. By~the series
		representation in\nobreakspace \cite[Proposition~2.3]{threshold} with\nobreakspace \begin{math} C = 29/16 \end{math},
		the~gap at~this order has the~same~sign as
		\begin{equation*}
			-1 + \sum_{k \ge 1} \frac{(C)_{k}^{2}}{k!(1/2)_{k}}M_{2k}(R_{k} - 1),
			\qquad R_{k} = \frac{k \Gamma(k + 5/2)\Gamma(k + 1/8)}{\Gamma(k + C)^{2}}.
		\end{equation*}
		We bound the~series by a~telescoping sum. For\nobreakspace \begin{math} k \ge 1 \end{math}, define
		\begin{equation*}
			T_{k} = \frac{13}{10} \frac{(C)_{k}^{2}}{(7/4)_{k}(9/4)_{k}} \frac{k + 23/16}{k + 7/4}, \qquad
			t_{k} = \frac{T_{k + 1}}{T_{k}}, \qquad r_{k} = \frac{R_{k + 1}}{R_{k}}.
		\end{equation*}
		With\nobreakspace \begin{math} x = 16(k - 1) \end{math} and
		\begin{math} D(x) = (x + 52)(x + 60)(x + 39) \end{math}, the~recurrence for~the gamma
		function gives
		\begin{equation*}
			t_{k} = \frac{(x + 45)^{2}(x + 55)}{D(x)}, \qquad
			r_{k} = \frac{(x + 32)(x + 56)(x + 18)}{(x + 16)(x + 45)^{2}} < 1 .
		\end{equation*}
		Indeed, \begin{math} r_{k} - 1 = (5/16 - 89k/256)/(k(k + C)^{2}) \end{math}. Stirling's
		formula gives\nobreakspace \begin{math} R_{k} \to 1 \end{math}, so \begin{math} R_{k} > 1 \end{math}.
		Thus the\nobreakspace \begin{math} k \end{math}th term of~the series is bounded\nobreakspace above
		by\nobreakspace \begin{math} T_{k}(R_{k} - 1) \end{math}. To estimate\nobreakspace \begin{math} R_{k} - 1 \end{math}
		after multiplication by\nobreakspace \begin{math} T_{k} \end{math}, set
		\begin{equation*}
			W_{k} = \frac{89}{96} \left(1 + \frac{7(x + 14)}{(x + 29)^{2}} \right), \qquad
			U_{k} = 1 + W_{k} - t_{k}W_{k + 1}.
		\end{equation*}
		We claim that\nobreakspace \begin{math} r_{k} U_{k} > U_{k + 1} \end{math}. To~see this, set
		\begin{math} P(x) = 96(x + 29)^{2}D(x)U_{k} \end{math}. Direct calculation gives
		\begin{align*}
			P(x) &= 96x^{5} + 20598x^{4} + 1730687x^{3} + 70938708x^{2}\\
			& \quad +1410618076x + 10792062435 .
		\end{align*}
		Multiplying \begin{math} r_{k}U_{k} - U_{k + 1} \end{math} by
		\begin{math} 96(x + 16)(x + 45)^{2}(x + 29)^{2}D(x)D(x + 16) > 0 \end{math}, we obtain
		\begin{align*}
			&(x + 32)(x + 56)(x + 18)P(x)D(x + 16)\\
			& \quad -(x + 16)(x + 29)^{2}D(x)P(x + 16) = \sum_{j = 0}^{8} a_{j} x^{j} .
		\end{align*}
		In ascending order, the coefficients are
		\[
		\begin{aligned}
			(a_0,a_1,a_2)&=(605800850909702400,58306744292626320,2216971587451568),\\
			(a_3,a_4,a_5)&=(55232504461395,1656465753537,48208740840),\\
			(a_6,a_7,a_8)&=(850172907,7619295,26938).
		\end{aligned}
		\]
		Since\nobreakspace \begin{math} x \ge 0 \end{math} and\nobreakspace \begin{math} U_{k}, R_{k} \to 1 \end{math}, we
		have \begin{math} U_{k}/R_{k} > U_{k + 1}/R_{k + 1} \to 1 \end{math}. In\nobreakspace particular,
		\begin{math} R_{k} < U_{k} \end{math}. Summing the inequalities gives
		\begin{equation*}
			\sum_{k = 1}^{N} T_{k}(R_{k} - 1) \le \sum_{k = 1}^{N} T_{k}(U_{k} - 1) = T_{1}W_{1} - T_{N + 1}W_{N + 1}
			\le T_{1}W_{1} = \frac{4707833}{4730880} < 1.
		\end{equation*}
		Thus the~gap is negative at\nobreakspace \begin{math} s = 1/4 \end{math}, and hence
		\begin{math} \sigma_{4, 3} < 1/4 \end{math}.
	\end{proof}
	
	We will use the~following result to construct the~minimizing hypersurfaces.
	\begin{corollary}\label{cor:2-1}
		For\nobreakspace every \begin{math} 0 < s \le \sigma_{4, 3} \end{math} and~either factor order
		in\nobreakspace \eqref{eqn:2-1}, the~curvature in\nobreakspace \eqref{eqn:2-2} is strictly negative at~every boundary
		point. This~includes the critical\nobreakspace order\nobreakspace \begin{math} s = \sigma_{4, 3} \end{math}.
	\end{corollary}
	We defer the~proof to Appendix~\ref{subsec:C-3}.
	
	\raggedbottom
	
	\section{The radial powers and their gap}\label{sec:3-1}
	By \textbf{Corollary~\ref{cor:2-1}}, both~comparison hypersurfaces have strictly negative
	nonlocal mean\nobreakspace curvature. To describe the~asymptotic behavior of~the minimizing hypersurfaces
	constructed below, we study radial solutions of~the Jacobi\nobreakspace equation on~the cone. We are
	particularly interested in~how the~gap between the two radial exponents closes as~the order
	approaches the~stability threshold.
	
	Let \begin{math} \Lambda_{s} = \Sigma_{s} \cap S^{6} \end{math} be~the link of~the
	stationary\nobreakspace cone and \begin{math} L_{s} = \mathcal{H}^{5}(\Lambda_{s}) \end{math} its~area.
	We write\nobreakspace \begin{math} r = \lvert X \rvert \end{math},
	\begin{math} \mu = (5 - s)/2 \end{math} and\nobreakspace \begin{math} Q = (7 + s)/2 \end{math}.
	For~either choice of a~continuous unit\nobreakspace normal, the Jacobi\nobreakspace operator is defined by
	\begin{equation*}
		J_{s} f(P) = \PV \int_{\Sigma_{s}}
		\frac{f(X) - \nu(P) \cdot \nu(X)f(P)}{|X - P|^{7 + s}} \, d \mathcal{H}^{6}(X).
	\end{equation*}
	
	We will use the~following second\nobreakspace variation formula both at~the critical\nobreakspace order and above it.
	
	\begin{lemma}\label{lem:3-1}
		Let\nobreakspace \begin{math} 0 < s < 1 \end{math}, and let\nobreakspace \begin{math} C_{s} \end{math} be~the
		stationary \begin{math} (4, 3) \end{math} cone with regular boundary
		\begin{math} \Sigma_{s} \end{math} and exterior unit\nobreakspace normal\nobreakspace \begin{math} \nu \end{math}.
		For\nobreakspace any \begin{math} v \in C_{c}^{\infty}(\Sigma_{s}) \end{math},
		let\nobreakspace \begin{math} \Omega \end{math} be a~ball containing its~support and extend
		\begin{math} v \nu \end{math} to a~smooth vector field\nobreakspace \begin{math} V \end{math} with
		compact\nobreakspace support in \begin{math} \Omega \setminus \{0\} \end{math}.
		If\nobreakspace \begin{math} T_{a} = I + aV \end{math} and
		\begin{math} \mathcal{P}(a) = P_{s}(T_{a}(C_{s}); \Omega) \end{math}, then we have
		\begin{equation*}
			\mathcal{P}''(0) = -2 \int_{\Sigma_{s}}vJ_{s}v \, d \mathcal{H}^{6} .
		\end{equation*}
	\end{lemma}
	\begin{proof}
		We use the second variation in \cite[Appendix~B]{DDW}. Our perimeter counts
		each unordered pair in opposite phases once, as in that formula.
		To apply it across the singular vertex, choose $\chi$ smooth and nonincreasing
		on\nobreakspace \begin{math} [0, \infty) \end{math}, identically one near\nobreakspace zero and zero
		on\nobreakspace \begin{math} [1, \infty) \end{math}. For\nobreakspace \begin{math} X = (x, y) \end{math}, define
		\begin{equation*}
			E_{\epsilon} = \{X:|y|^{2} - \alpha(s)^{2}|x|^{2} > \epsilon^{2} \chi(|X|/\epsilon)\},
			\qquad D_{\epsilon} = C_{s} \setminus E_{\epsilon} \subset B_{\epsilon} .
		\end{equation*}
		At a~boundary point where\nobreakspace \begin{math} \chi > 0 \end{math}, the two sides of~the defining
		inequality have unequal radial derivatives. The left\nobreakspace side has derivative
		\begin{math} 2 \epsilon^{2} \chi/\lvert X \rvert > 0 \end{math} and~the right\nobreakspace side has
		nonpositive derivative. All other boundary points belong to~the regular part of~the cone.
		This~proves that \begin{math} \partial E_{\epsilon} \end{math} is smooth, and scaling shows
		that~its area in\nobreakspace \begin{math} B_{\epsilon} \end{math}
		is\nobreakspace \begin{math} O(\epsilon^{6}) \end{math}.
		
		Both\nobreakspace phases and~their small deformations have locally finite classical perimeter. To~bound
		the fractional\nobreakspace perimeter in\nobreakspace \begin{math} \Omega \end{math} near~the diagonal, we use
		the~local \begin{math} L^{1} \end{math} estimate\nobreakspace \begin{math} C \lvert h \rvert \end{math}
		for~the difference between an~indicator and~its translate. The contribution near~the
		diagonal is then at\nobreakspace most \begin{math} C \int_{0}^{1} r^{-s} \, dr \end{math}, and~the
		kernel is integrable at\nobreakspace infinity.
		
		Choose\nobreakspace \begin{math} \epsilon \end{math} so small
		that\nobreakspace \begin{math} B_{2 \epsilon} \end{math} is disjoint from a~fixed~compact neighborhood
		of\nobreakspace \begin{math} \supp V \end{math} that~excludes the\nobreakspace origin. The~normal velocity on
		\begin{math} \partial E_{\epsilon} \end{math} equals \begin{math} v \end{math} where~the
		two~boundaries agree and vanishes near\nobreakspace \begin{math} B_{\epsilon} \end{math}. The~maps
		\begin{math} T_{a} \end{math}, for \begin{math} |a|\|DV\|_{\infty} < 1 \end{math}, are
		diffeomorphisms that parametrize the normal\nobreakspace graphs corresponding to~this velocity. Set
		\begin{math} \mathcal{P}_{\epsilon}(a) = P_{s}(T_{a}(E_{\epsilon}); \Omega) \end{math}.
		
		In the convention of \cite[Appendix~B]{DDW}, the term in addition to the
		Jacobi form is the integral of $-v^{2}$ times the product of the classical
		and nonlocal mean curvatures. The former is bounded on $\supp v$.
		For the latter, subtract the vanishing curvature of the cone.
		Only the region removed in smoothing contributes to the difference, whose
		absolute value is at most
		\begin{equation*}
			2 \int_{D_{\epsilon}}|P - Y|^{-7 - s} \, dY = O(\epsilon^{7}).
		\end{equation*}
		The Jacobi\nobreakspace integrals have identical principal parts near\nobreakspace \begin{math} P \end{math}.
		Their~difference is\nobreakspace \begin{math} O(\epsilon^{6}) \end{math} by~the area estimate
		in\nobreakspace \begin{math} B_{\epsilon} \end{math} and~the fixed separation of~this ball from~the
		support of~the variation. The~integrals converge at\nobreakspace infinity since
		\begin{math} \int_{1}^{\infty} r^{5 - 7 - s} \, dr < \infty \end{math}. Substituting
		these~estimates into~the second\nobreakspace variation formula gives
		\begin{equation*}
			\mathcal{P}_{\epsilon}''(0) = -2 \int_{\Sigma_{s}}vJ_{s}v \, d \mathcal{H}^{6} + O(\epsilon^{6}).
		\end{equation*}
		
		To compare the~second derivatives, write
		\begin{math} W_{\epsilon}(X) = \int_{D_{\epsilon}}|X - Y|^{-7 - s} \, dY \end{math} outside
		\begin{math} D_{\epsilon} \end{math}. Subtracting the~perimeter increments leaves only the
		interaction of\nobreakspace \begin{math} D_{\epsilon} \end{math} with~the moving region. Since~the
		entire moving region lies in\nobreakspace \begin{math} \Omega \end{math}, we obtain by expanding
		the~indicators
		\begin{align*}
			&\mathcal{P}(a) - \mathcal{P}(0) - \mathcal{P}_{\epsilon}(a) + \mathcal{P}_{\epsilon}(0)\\
			& \quad = -2 \int_{\supp V}(\chi_{T_{a}(C_{s})} - \chi_{C_{s}})W_{\epsilon} \, dX\\
			& \quad = -2 \int_{C_{s} \cap \supp V}
			\bigl[W_{\epsilon}(T_{a}X)\det DT_{a}(X) - W_{\epsilon}(X) \bigr] \, dX .
		\end{align*}
		The last\nobreakspace equality holds because \begin{math} T_{a} \end{math} fixes the~complement
		of\nobreakspace \begin{math} \supp V \end{math}. Differentiation under~the integral sign gives
		\begin{math} \lvert D^{j}W_{\epsilon} \rvert \le C_{j} \epsilon^{7} \end{math}
		for\nobreakspace \begin{math} 0 \le j \le 2 \end{math} on~the fixed neighborhood chosen above. Thus the
		second\nobreakspace derivative of~the last expression is\nobreakspace \begin{math} O(\epsilon^{7}) \end{math}.
		Letting \begin{math} \epsilon \downarrow 0 \end{math} proves the~identity.
	\end{proof}
	
	We next examine how the Jacobi\nobreakspace operator acts on~radial powers.
	\begin{proposition}\label{prop:3-1}
		Let \begin{math} 0 < s \le \sigma_{4, 3} = \sigma \end{math}.
		For\nobreakspace \begin{math} -1 - s < g < 6 \end{math}, the
		coefficient\nobreakspace \begin{math} c_{s}(g) \end{math} is defined by
		\begin{math} J_{s}(r^{-g}) = c_{s}(g)r^{-g - 1 - s} \end{math}. For\nobreakspace all these~orders
		the~paired formula\nobreakspace \eqref{eqn:3-1} holds,
		with\nobreakspace \begin{math} \Delta_{s} = L_{s}G_{s} \end{math},
		\begin{math} \Delta_{\sigma} = 0 \end{math} and\nobreakspace \begin{math} \Delta_{s} > 0 \end{math}
		for\nobreakspace \begin{math} s < \sigma \end{math}. Its~kernel satisfies
		\begin{align*}
			0 < k_{s}(t) \le C
			\begin{cases}|t|^{-2 - s}, &\textnormal{if }0 < |t| \le 1,\\ e^{-Q|t|}, &\textnormal{if }|t| \ge 1, \end{cases}
			\qquad Q = (7 + s)/2,
		\end{align*}
		where\nobreakspace \begin{math} C \end{math} is a~positive constant independent
		of\nobreakspace \begin{math} s \end{math}. If\nobreakspace \begin{math} 0 < s < \sigma \end{math}, the coefficient
		has exactly two~real zeros, \begin{math} \gamma(s) \end{math}
		and\nobreakspace \begin{math} \gamma_{+}(s) \end{math}. Both~are simple, \begin{math} c_{s} \end{math}
		is negative between them, and
		\begin{equation*}
			\tfrac{3}{2} < \gamma(s) < \mu, \qquad \gamma_{+}(s) = 2 \mu - \gamma(s), \qquad
			0 < \delta(s) := \gamma_{+}(s) - \gamma(s) < 2 - s .
		\end{equation*}
		The smaller root is continuous in the order and has finite one-sided limits at
		$0$ and $\sigma$. As $s\uparrow\sigma$ we have
		$\gamma(s)\to\mu(\sigma)$ and $\delta(s)\asymp\sqrt{\sigma-s}$.
		For $0<s<\sigma$ the growth exponent $p=1+\gamma$ satisfies
		$5/2<p<(7-s)/2<(8-s)/2$.
	\end{proposition}
	
	\begin{proof}
		Set\nobreakspace \begin{math} u = s/2 \end{math}, \begin{math} A = (1 + \alpha(s)^{2})^{-1} \end{math}
		and\nobreakspace \begin{math} B = B(s) = 1 - A \end{math}. We recall from
		\textbf{Proposition~\ref{prop:2-1}} and~the preceding identities for~the Hardy\nobreakspace gap
		that\nobreakspace \begin{math} s < 1/4 \end{math} and\nobreakspace \begin{math} 2/5 < B < 3/7 \end{math}. The~gap
		satisfies\nobreakspace \begin{math} \Delta_{s} > 0 \end{math}
		for\nobreakspace \begin{math} 0 \le s < \sigma \end{math}
		and\nobreakspace \begin{math} \Delta_{\sigma} = 0 \end{math} with
		\begin{math} \Delta'_{\sigma} < 0 \end{math}. Here\nobreakspace \begin{math} B(0) \end{math}
		and\nobreakspace \begin{math} \Delta_{0} \end{math} denote only the~continuous limits at\nobreakspace zero.
		In\nobreakspace particular, \begin{math} 2/5 \le B(0) \le 3/7 \end{math}.
		
		\smallskip\noindent\textbf{Step 1.} We first derive an integral representation for the radial coefficient.
		Fix \begin{math} P = (\sqrt{A} e_{4}, \sqrt{B} e_{3}) \end{math} on~the link,
		with\nobreakspace \begin{math} e_{j} \end{math} a~unit vector in\nobreakspace \begin{math} \R^{j} \end{math}. For~the
		radial power, the integrability conditions at\nobreakspace zero and infinity reduce to
		\begin{equation*}
			\int_{0}^{1/2}r^{5 - g} \, dr + \int_{2}^{\infty} r^{-2 - s - g} \, dr < \infty
			\quad \Longleftrightarrow \quad -1 - s < g < 6 .
		\end{equation*}
		Near\nobreakspace \begin{math} P \end{math} we use tangent coordinates. On~each centered disk the
		linear\nobreakspace term integrates to\nobreakspace zero by symmetry, and~the quadratic remainder contributes at\nobreakspace most
		\begin{math} C \rho^{2} \rho^{5} \rho^{-7 - s} \, d \rho = C \rho^{-s} \, d \rho \end{math}.
		Changing \begin{math} X \end{math} to\nobreakspace \begin{math} rX \end{math} in~the integral and using
		rotational invariance on~the link gives
		\begin{math} J_{s}(| \cdot |^{-g})(rP) = r^{-g - 1 - s}c_{s}(g) \end{math}.
		At $g=\mu$, the common principal value cutoff in the definition of
		the gap gives directly
		\[
		c_s(\mu)=\PV\int_{\Sigma_s}
		\frac{|X|^{-\mu}-\nu(P)\cdot\nu(X)}{|X-P|^{7+s}}\,
		d\mathcal H^6(X)=-L_s G_s=-\Delta_s .
		\]
		
		In~the coordinates\nobreakspace \begin{math} X = e^{t} \omega \end{math}, the~surface element is
		\begin{math} e^{6t}dt \, d \mathcal{H}^{5}(\omega) \end{math} and~the squared distance
		satisfies \begin{math} |P - X|^{2} = 2e^{t}(\cosh t - P \cdot \omega) \end{math}. The
		identity\nobreakspace \begin{math} 6 - Q = \mu \end{math} leaves
		a~factor\nobreakspace \begin{math} e^{(\mu - g)t} \end{math} in~the radial term. Subtracting
		the~expression for\nobreakspace \begin{math} g = \mu \end{math} cancels the~term involving the~normal
		vectors. The~angular kernel is even, so we can pair the~terms at\nobreakspace \begin{math} t \end{math}
		and\nobreakspace \begin{math} -t \end{math}. Their~sum is
		\begin{math} 2[\cosh((\mu - g)t) - 1] \end{math}. Thus
		\begin{equation} \label{eqn:3-1}
			\begin{aligned}
				k_{s}(t) &= \int_{\Lambda_{s}}[2(\cosh t - P \cdot \omega)]^{-Q} \, d \mathcal{H}^{5}(\omega),\\
				c_{s}(g) &= -\Delta_{s} + 2 \int_{0}^{\infty}[\cosh((\mu - g)t) - 1]k_{s}(t) \, dt .
			\end{aligned}
		\end{equation}
		To justify this calculation, we first use the~cutoff
		\begin{math} \lvert P - X \rvert /\sqrt{\lvert X \rvert } > \varepsilon \end{math}, which
		is even in\nobreakspace \begin{math} t \end{math}. If~the two~cutoffs differ, then
		\begin{math} \lvert X - P \rvert = O(\varepsilon) \end{math} and
		\begin{math} |\sqrt{|X|} - 1| \le ||X| - 1| \le |X - P| = O(\varepsilon) \end{math}.
		The~shell has thickness \begin{math} O(\varepsilon^{2}) \end{math}. In tangent coordinates
		\begin{math} X = P + (\rho \theta, \phi(\rho \theta)) \end{math}
		with\nobreakspace \begin{math} \phi = O(\rho^{2}) \end{math}, \begin{math} D \phi = O(\rho) \end{math},
		we have \begin{math} \partial_{\rho} \lvert X - P \rvert = 1 + O(\rho^{2}) \end{math} and
		\begin{math} dS = (1 + O(\rho^{2})) \rho^{5}d \rho \, d \theta \end{math}. Hence the~shell
		contributes at\nobreakspace most
		\begin{math} C \varepsilon^{5} \varepsilon^{2} \varepsilon \, \varepsilon^{-7 - s}
			= C \varepsilon^{1 - s} \end{math}. In local\nobreakspace coordinates\nobreakspace \begin{math} v \end{math} on~the
		five-dimensional link, the~base of~the power in~the denominator is comparable
		to\nobreakspace \begin{math} t^{2} + |v|^{2} \end{math} near~the singularity. Hence
		\begin{math} k_{s}(t) \le C|t|^{-2 - s} \end{math}
		for\nobreakspace \begin{math} \lvert t \rvert \le 1 \end{math} by scaling \begin{math} v \end{math}.
		For\nobreakspace \begin{math} \lvert t \rvert \ge 1 \end{math}, we have
		\begin{math} k_{s}(t) \le C e^{-Q \lvert t \rvert } \end{math}. Both~radii stay bounded
		away from\nobreakspace zero, so the~constants in~these estimates are uniform for
		\begin{math} 0 \le s \le \sigma \end{math}. These~estimates justify differentiation
		under~the integral sign with respect to\nobreakspace \begin{math} g \end{math} on compact subsets
		of\nobreakspace \begin{math} \lvert g - \mu \rvert < Q \end{math}. By\nobreakspace \eqref{eqn:3-1}, the coefficient
		is symmetric about \begin{math} \mu \end{math} and
		\begin{math} c_{s}'(g) = -2 \int_{0}^{\infty} t\sinh((\mu - g)t)k_{s}(t) \, dt < 0 \end{math}
		for\nobreakspace all\nobreakspace \begin{math} g < \mu \end{math}.
		
		\smallskip\noindent\textbf{Step 2.} We next show that the radial coefficient is positive at\nobreakspace \begin{math} g = 3/2 \end{math}.
		Write \begin{math} \omega = (\sqrt{A} \, \xi, \sqrt{B} \, \zeta) \in \Lambda_{s} \end{math}
		and set\nobreakspace \begin{math} U = \xi \cdot e_{4} \end{math} and
		\begin{math} V = \zeta \cdot e_{3} \end{math}. Since
		\begin{math} P \cdot \omega = AU + BV = :Z \end{math}, for\nobreakspace every integrable
		\begin{math} f \end{math} we have
		\begin{equation*}
			\frac{1}{L_{s}} \int_{\Lambda_{s}} f(P \cdot \omega) \, d \mathcal{H}^{5}(\omega)
			= \int_{-1}^{1}\!\int_{-1}^{1} f(AU + BV) \, w_{4}(U)w_{3}(V) \, dV \, dU
			= \langle f(Z) \rangle_{4, 3}.
		\end{equation*}
		In\nobreakspace \eqref{eqn:2-6}, take\nobreakspace \begin{math} P = A \end{math} and\nobreakspace \begin{math} q = Q \end{math}.
		Substituting the~resulting expression for\nobreakspace \begin{math} \Delta_{s}/L_{s} \end{math}
		into\nobreakspace \eqref{eqn:3-1} gives
		\begin{equation} \label{eqn:3-2}
			-\frac{c_{s}(g)}{L_{s}} = 2^{1 - Q} \int_{0}^{\infty}
			\left\langle \frac{Z\cosh(\mu t) - \cosh((\mu - g)t)}{(\cosh t - Z)^{Q}} \right\rangle_{4, 3} \, dt .
		\end{equation}
		Here replacing the normal correlation $BU+AV$ by $Z$ uses
		stationarity, precisely as in \eqref{eqn:2-6}. The power-dependent
		term comes from subtracting the integral in \eqref{eqn:3-1}.
		Set \begin{math} K = \sqrt{\pi} \, \Gamma(1 + u)/(2 \Gamma(Q)) \end{math} and
		take\nobreakspace \begin{math} g = 3/2 \end{math} in\nobreakspace \eqref{eqn:3-2}.
		Let\nobreakspace \begin{math} \mathbb{E} \end{math} denote the~angular average and set
		\begin{math} M_{2k} = \mathbb{E}[Z^{2k}] \end{math}. The~joint density
		of\nobreakspace \begin{math} A(1 - U) = x \end{math} and\nobreakspace \begin{math} B(1 - V) = y \end{math} is bounded
		by \begin{math} \sqrt{2x}/(\pi BA^{3/2}) \end{math} for\nobreakspace \begin{math} x, y \ge 0 \end{math}.
		Since\nobreakspace \begin{math} Z = 1 - x - y \end{math}, we bound the~density
		at\nobreakspace \begin{math} z \in [0, 1] \end{math} by integrating this~estimate over
		\begin{math} 0 \le x \le 1 - z \end{math}. Thus, by symmetry,
		\begin{equation*}
			M_{2k} \le \frac{4 \sqrt{2}}{3 \pi BA^{3/2}} \, h_{k}, \qquad
			h_{k} = \mathrm{B}(5/2, 2k + 1).
		\end{equation*}
		Define \begin{math} I = c_{s}(3/2)/(L_{s}K) \end{math} using\nobreakspace \eqref{eqn:3-2}. We first
		verify that the quotient in\nobreakspace \eqref{eqn:3-2} is absolutely integrable
		in\nobreakspace \begin{math} t \end{math} and~the angular variables.
		For\nobreakspace \begin{math} 0 < t < 1 \end{math}, the~numerator
		is\nobreakspace \begin{math} O(1 - Z + t^{2}) \end{math} and
		\begin{math} \cosh t - Z \ge (1 - Z + t^{2})/2 \end{math}. The density\nobreakspace estimate therefore
		bounds the~integral near~the singularity by a~constant multiple of
		\begin{equation*}
			\int_{0}^{1}\!\int_{0}^{1} w^{3/2}(w + t^{2})^{1 - Q} \, dw \, dt
			\le C_{Q} \int_{0}^{1} w^{3 - Q} \, dw < \infty,
		\end{equation*}
		where we have used the~changes of variables \begin{math} w = 1 - Z \end{math}
		and\nobreakspace \begin{math} t = \sqrt{w} \, v \end{math} and~the fact
		that\nobreakspace \begin{math} Q < 4 \end{math}. At\nobreakspace infinity, the~integrand is
		\begin{math} O(e^{-(Q - \mu)t}) \end{math}.
		
		For\nobreakspace \begin{math} a = 9/4 \end{math}, \begin{math} b = 5/4 + u \end{math}
		and\nobreakspace \begin{math} k \ge 1 \end{math}, the coefficients are defined by
		\begin{equation*}
			\omega_{k} = \frac{(1 + u)_{k - 1}}{(k - 1)!}, \qquad
			p_{k} = (k + 1/2)(k + 3/2) \omega_{k}, \qquad
			R_{k} = \frac{\Gamma(k + a)\Gamma(k + b)}
			{\Gamma(k + 1/2)\Gamma(k + 1)\Gamma(1 + u)p_{k}},
		\end{equation*}
		where \begin{math} (v)_{j} = \Gamma(v + j)/\Gamma(v) \end{math}. We claim that
		\begin{equation*}
			I = \frac{\Gamma(a)\Gamma(b)}{\sqrt{\pi} \, \Gamma(1 + u)}
			-\sum_{k = 1}^{\infty} p_{k}(1 - R_{k})M_{2k}.
		\end{equation*}
		For fixed\nobreakspace \begin{math} \lvert Z \rvert < 1 \end{math}, first average the~integrand
		at\nobreakspace \begin{math} Z \end{math} and\nobreakspace \begin{math} -Z \end{math}. Symmetry leaves its
		expectation unchanged. Expand \begin{math} (1 - Z/\cosh t)^{-Q} \end{math} and~the
		corresponding expression with~the opposite sign. After multiplication by~the numerator and
		averaging, only the~even powers remain. We may integrate term by~term
		in\nobreakspace \begin{math} t \end{math} since~the sum of~the absolute values is bounded by
		\begin{math} C(1 - \lvert Z \rvert )^{-Q}\cosh(\mu t)\cosh^{-Q}t \end{math}. By evenness
		and~the substitution \begin{math} y = e^{2t} \end{math} on~the whole line, we obtain
		\begin{equation*}
			J(v, h) = \int_{0}^{\infty} \frac{\cosh(ht)}{\cosh^{v} t} \, dt
			= 2^{v - 2} \frac{\Gamma((v + h)/2)\Gamma((v - h)/2)}{\Gamma(v)}
			\quad \textnormal{if }v > \lvert h \rvert .
		\end{equation*}
		For~the term of~degree \begin{math} 2k - 1 \end{math} multiplied
		by\nobreakspace \begin{math} Z \end{math} and~the term of~degree \begin{math} 2k \end{math}, the
		duplication formula gives, respectively,
		\begin{align*}
			\frac{2^{1 - Q}}{K} \frac{(Q)_{2k - 1}}{(2k - 1)!}J(Q + 2k - 1, \mu)
			&= \frac{\Gamma(k + 5/2)\Gamma(k + u)}
			{\Gamma(k + 1/2)\Gamma(k)\Gamma(1 + u)} = p_{k},\\
			\frac{2^{1 - Q}}{K} \frac{(Q)_{2k}}{(2k)!}J(Q + 2k, \mu - 3/2)
			&= \frac{\Gamma(k + a)\Gamma(k + b)}
			{\Gamma(k + 1/2)\Gamma(k + 1)\Gamma(1 + u)} = p_{k}R_{k} .
		\end{align*}
		The constant\nobreakspace term is obtained by taking\nobreakspace \begin{math} k = 0 \end{math} in~the second
		quotient.
		
		By~the recurrence formula for~the gamma function and~the asymptotic relation
		\begin{math} \Gamma(k + x)/\Gamma(k + y) \sim k^{x - y} \end{math}, we have
		\begin{equation*}
			R_{k} \longrightarrow 1, \qquad
			\frac{R_{k + 1}}{R_{k}} = 1 +
			\frac{(5/16 - 5u/4)k - 5u/2}{(k + 1)(k + 5/2)(k + u)}.
		\end{equation*}
		In\nobreakspace particular, \begin{math} \lvert R_{k + 1} - R_{k} \rvert = O(k^{-2}) \end{math}. Summing
		gives\nobreakspace \begin{math} 1 - R_{k} = O(k^{-1}) \end{math}.
		Since\nobreakspace \begin{math} p_{k} = O(k^{2 + u}) \end{math} and
		\begin{math} M_{2k} = O(k^{-5/2}) \end{math} by~the beta integral estimate, we have
		\begin{math} \sum_{k \ge 1}p_{k} \lvert 1 - R_{k} \rvert M_{2k} < \infty \end{math}
		for\nobreakspace \begin{math} u < 1/2 \end{math}. We may therefore take the~angular average term by~term
		in~the integrated series, proving the~identity for\nobreakspace \begin{math} I \end{math}. Write
		\begin{math} C_{u} = \max (5/16 - 5u/4, 0) \end{math}.
		Since\nobreakspace \begin{math} \log x \le x - 1 \end{math} for\nobreakspace \begin{math} x > 0 \end{math},
		\begin{equation*}
			1 - R_{k} \le -\log R_{k}
			= \sum_{j = k}^{\infty} \log (R_{j + 1}/R_{j})
			\le C_{u} \sum_{j = k}^{\infty} \frac{1}{(j + 1)(j + 2)}
			= \frac{C_{u}}{k + 1}.
		\end{equation*}
		To estimate the~sum, we apply the duplication formula again and obtain
		\begin{equation*}
			\frac{p_{k}h_{k}}{k + 1} =
			\frac{\Gamma(5/2)}{2^{5/2}} \omega_{k}
			\frac{\Gamma(k + 5/2)\Gamma(k + 1)}
			{(k + 1)\Gamma(k + 7/4)\Gamma(k + 9/4)}
			\le \frac{\Gamma(5/2)}{2^{5/2}} \omega_{k}
			\frac{\Gamma(k)}{\Gamma(k + 3/2)}.
		\end{equation*}
		In\nobreakspace fact, the~ratio of~the left-hand side to~the right-hand side is
		\begin{equation*}
			\frac{k(k + 3/2)}{(k + 1)(k + 5/4)}
			\frac{\Gamma(k + 3/2)^{2}}{\Gamma(k + 5/4)\Gamma(k + 7/4)} < 1
		\end{equation*}
		by~the logarithmic convexity of~the gamma function. The~beta integral and Tonelli's theorem
		give
		\begin{equation*}
			\sum_{k = 1}^{\infty} \omega_{k} \frac{\Gamma(k)}{\Gamma(k + 3/2)}
			= \frac{1}{\Gamma(3/2)} \int_{0}^{1}(1 - t)^{1/2}
			\sum_{k = 1}^{\infty} \omega_{k}t^{k - 1} \, dt
			= \frac{1}{\Gamma(3/2)(1/2 - u)}.
		\end{equation*}
		Here we have used the~fact that the sum of~the series
		is $(1-t)^{-1-u}$. Substituting the density bound, we use
		\[
		\frac{4\sqrt2}{3\pi BA^{3/2}}\,
		\frac{\Gamma(5/2)}{2^{5/2}\Gamma(3/2)}
		=\frac1{2\pi BA^{3/2}},\qquad
		\frac{C_u}{1/2-u}=\frac58\,\frac{1-4u}{1-2u}\le\frac58
		\quad(0\le u<1/8)
		\]
		to obtain
		\begin{equation*}
			\sum_{k = 1}^{\infty} p_{k}(1 - R_{k})M_{2k}
			\le \frac{1}{2 \pi BA^{3/2}} \frac{C_{u}}{1/2 - u}
			\le \frac{5}{16 \pi BA^{3/2}} \le \frac{245 \sqrt{7}}{384 \pi}.
		\end{equation*}
		The last\nobreakspace inequality follows since\nobreakspace \begin{math} B(1 - B)^{3/2} \end{math} decreases
		on\nobreakspace \begin{math} [2/5, 3/7] \end{math} and equals \begin{math} 24/(49 \sqrt{7}) \end{math}
		at~the right\nobreakspace endpoint.
		
		Logarithmic convexity of~the gamma function gives
		\begin{math} \Gamma(5/4 + u)/\Gamma(1 + u) \ge \Gamma(5/4) \end{math} and
		\begin{math} \Gamma(7/4)^{2} \le \Gamma(3/2)\Gamma(2) = \sqrt{\pi}/2 \end{math}.
		The~reflection formula gives
		\begin{math} \Gamma(5/4)\Gamma(7/4) = 3 \pi \sqrt{2}/16 \end{math}. Combining
		these~estimates, we obtain
		\begin{equation*}
			\frac{\Gamma(a)\Gamma(b)}{\sqrt{\pi} \, \Gamma(1 + u)}
			\ge \frac{5 \Gamma(5/4)^{2}}{4 \sqrt{\pi}} \ge \frac{45 \pi}{256}.
		\end{equation*}
		Since\nobreakspace \begin{math} \pi > 157/50 \end{math} and\nobreakspace \begin{math} \sqrt{7} < 8/3 \end{math}, we
		obtain
		\begin{equation*}
			\frac{c_{s}(3/2)}{L_{s}K}
			\ge \frac{45 \pi}{256} - \frac{245 \sqrt{7}}{384 \pi} > \frac{1}{200}.
		\end{equation*}
		
		\smallskip\noindent\textbf{Step 3.} We finally determine the two\nobreakspace roots and study their limiting behavior.
		For\nobreakspace \begin{math} 0 < s < \sigma \end{math} the~preceding lower\nobreakspace bound, together with
		\begin{math} c_{s}(\mu) = -\Delta_{s} < 0 \end{math}, gives a~root between
		\begin{math} 3/2 \end{math} and\nobreakspace \begin{math} \mu \end{math}. By~strict monotonicity this
		is~the only root in~that interval. Symmetry gives the~other root, and~the derivative
		formula from\nobreakspace \eqref{eqn:3-1} shows that both are simple. The coefficient is negative
		between the~roots, whose difference is
		\begin{math} 2(\mu - \gamma) < 2(\mu - 3/2) = 2 - s \end{math}.
		
		The kernel\nobreakspace \begin{math} k_{s}(t) \end{math} for fixed\nobreakspace \begin{math} t > 0 \end{math} depends
		continuously on\nobreakspace \begin{math} s \end{math}. In~fixed coordinates on~the two~spheres, the
		area\nobreakspace element of~the link is\nobreakspace \begin{math} A^{3/2}B \end{math} times the~product of~the
		spherical area elements. Applying the~bounds at\nobreakspace zero and infinity to\nobreakspace \eqref{eqn:3-1} gives
		continuity of\nobreakspace \begin{math} c_{s}(g) \end{math} and~its derivatives
		in\nobreakspace \begin{math} g \end{math} on compact subsets of~the exponent range, including
		the~limiting orders \begin{math} s = 0, \sigma \end{math}. If
		\begin{math} s_{j} \longrightarrow s \end{math} with~the limit in~the interior of~the
		interval, every limit\nobreakspace point of\nobreakspace \begin{math} \gamma(s_{j}) \end{math} belongs
		to\nobreakspace \begin{math} [3/2, \mu(s)] \end{math} and solves \begin{math} c_{s}(g) = 0 \end{math}.
		The~only such zero is\nobreakspace \begin{math} \gamma(s) \end{math}, which proves continuity of~the
		smaller\nobreakspace root. At\nobreakspace \begin{math} s = 0 \end{math}, define \begin{math} c_{0} \end{math} by
		evaluating\nobreakspace \eqref{eqn:3-1} at~the limiting parameters. The lower\nobreakspace bound
		at\nobreakspace \begin{math} 3/2 \end{math} persists because \begin{math} L_{s}K \end{math} has a~finite
		positive limit. Hence \begin{math} c_{0}(3/2) > 0 \end{math} and
		\begin{math} c_{0}(5/2) = -\Delta_{0} < 0 \end{math}. Thus,
		as\nobreakspace \begin{math} s \downarrow 0 \end{math}, the~only possible limit\nobreakspace point of~the
		smaller\nobreakspace root is~the unique zero of\nobreakspace \begin{math} c_{0} \end{math}
		in\nobreakspace \begin{math} (3/2, 5/2) \end{math}.
		
		At\nobreakspace \begin{math} s = \sigma \end{math} the Hardy\nobreakspace gap vanishes, while the~integrand
		in\nobreakspace \eqref{eqn:3-1} is positive for\nobreakspace all\nobreakspace \begin{math} t > 0 \end{math}
		whenever\nobreakspace \begin{math} g \ne \mu(\sigma) \end{math}. The two\nobreakspace roots therefore have the\nobreakspace same
		limit\nobreakspace \begin{math} \mu(\sigma) \end{math}. To~find their~rate of approach,
		set\nobreakspace \begin{math} d_{s} = \mu - \gamma \end{math}, take\nobreakspace \begin{math} g = \gamma \end{math}
		and expand \begin{math} \cosh(d_{s}t) \end{math}. This~gives
		\begin{equation*}
			\Delta_{s} = \tfrac{1}{2} M_{2, s}d_{s}^{2} + O(d_{s}^{4}), \qquad
			M_{2, s} = 2 \int_{0}^{\infty} t^{2}k_{s}(t) \, dt \longrightarrow M_{2, \sigma} > 0 .
		\end{equation*}
		The fourth-order remainder is bounded by
		\begin{math} Cd_{s}^{4}t^{4}e^{\lvert d_{s} \rvert t}k_{s}(t) \end{math}, which is
		uniformly integrable for sufficiently small\nobreakspace \begin{math} d_{s} \end{math}. Since
		\begin{math} \Delta_{s} = (-\Delta'_{\sigma})(\sigma - s) + o(\sigma - s) \end{math} with
		\begin{math} -\Delta'_{\sigma} > 0 \end{math}, we conclude that
		\begin{equation*}
			\lim_{s \uparrow \sigma} \frac{\delta(s)}{\sqrt{\sigma - s}}
			= \lim_{s \uparrow \sigma} \frac{2d_{s}}{\sqrt{\sigma - s}}
			= 2 \sqrt{\frac{-2 \Delta'_{\sigma}}{M_{2, \sigma}}}.
		\end{equation*}
	\end{proof}
	
	\section{Minimizing caps on the two sides of the cone}\label{sec:4-1}
	
	In~this section, \begin{math} c \end{math} denotes the~cone slope in a~given chamber.
	Depending on~the order of~the factors, the~slope is either\nobreakspace \begin{math} \alpha(s) \end{math}
	or\nobreakspace \begin{math} \alpha(s)^{-1} \end{math}. In~the comparison profile we
	write\nobreakspace \begin{math} b = c^{2} \end{math} and use\nobreakspace \begin{math} k = b/d \end{math} for~the
	coefficient of\nobreakspace \begin{math} r^{2} \end{math} in\nobreakspace \begin{math} (1 + kr^{2})^{-d} \end{math}.
	We first prove that the cone minimizes the fractional\nobreakspace perimeter by constructing
	a~calibration from dilations of~the two~strict comparison caps. We then construct
	a~stationary cap on each\nobreakspace side and obtain a~lower bound for~its distance from~the cone.
	
	\begin{definition}\label{def:4-1}
		Let\nobreakspace \begin{math} 0 < s < 1 \end{math} and let\nobreakspace \begin{math} C(\alpha) \end{math} be~the
		stationary Lawson\nobreakspace cone in\nobreakspace \begin{math} \R^{4} \times \R^{3} \end{math},
		\begin{math} \alpha > 0 \end{math}. For\nobreakspace each choice
		\begin{math} (m, n, c) = (4, 3, \alpha), (3, 4, 1/\alpha) \end{math}, set
		\begin{math} C(c) = \{\lvert z \rvert > c \lvert x \rvert \} \end{math}. We call
		two\nobreakspace functions \emph{signed comparison profiles} if, in each\nobreakspace order, the corresponding
		function\nobreakspace \begin{math} g(\lvert x \rvert ) \end{math} is smooth, positive and radial
		on\nobreakspace \begin{math} \R^{m} \end{math}, satisfies\nobreakspace \begin{math} g(0) = 1 \end{math} and has~the
		following properties.
		\begin{enumerate}
			\item The Euclidean Hessian of\nobreakspace \begin{math} g(\lvert x \rvert )^{2} \end{math} is bounded.
			\item For each\nobreakspace \begin{math} r \ge 0 \end{math}, \begin{math} g_{\lambda}(r) = \lambda g(r/\lambda) \end{math} increases strictly from\nobreakspace \begin{math} cr \end{math} to\nobreakspace \begin{math} +\infty \end{math} as\nobreakspace \begin{math} \lambda \end{math} ranges from\nobreakspace \begin{math} 0 \end{math} to\nobreakspace \begin{math} +\infty \end{math}.
			\item For the phase \begin{math} G = \{\lvert z \rvert > g(\lvert x \rvert )\} \end{math}, we have\nobreakspace \begin{math} H_{s}[G](P) < 0 \end{math} for all\nobreakspace \begin{math} P \in \partial G \end{math}, where the sign of the curvature is chosen as in\nobreakspace \eqref{eqn:2-2}.
		\end{enumerate}
		We call \begin{math} \eta > 0 \end{math} a~lower separation exponent if
		\begin{math} g(r) - cr \ge a(1 + r)^{-\eta} \end{math} for\nobreakspace some
		constant\nobreakspace \begin{math} a > 0 \end{math} and for\nobreakspace all\nobreakspace \begin{math} r \ge 0 \end{math}. Both
		\begin{math} a \end{math} and\nobreakspace \begin{math} \eta \end{math} may depend on~the chamber.
	\end{definition}
	
	\begin{proposition}\label{prop:4-1}
		For \begin{math} 0 < s \le \sigma_{4, 3} \end{math},
		set\nobreakspace \begin{math} d = (3 - s)/4 \end{math}. Take\nobreakspace \begin{math} b = \alpha(s)^{2} \end{math}
		for\nobreakspace \begin{math} (4, 3) \end{math} and \begin{math} b = \alpha(s)^{-2} \end{math}
		for\nobreakspace \begin{math} (3, 4) \end{math}. Then the~function
		\begin{equation*}
			g_{b}(r) = \sqrt{br^{2} + (1 + br^{2}/d)^{-d}}
		\end{equation*}
		is a~signed comparison profile in\nobreakspace either case, with lower separation
		exponent\nobreakspace \begin{math} \mu = (5 - s)/2 \end{math} in~the sense of
		\textbf{Definition~\ref{def:4-1}}.
	\end{proposition}
	\begin{proof}
		Since\nobreakspace \begin{math} s < 1 \end{math}, we have\nobreakspace \begin{math} d > 0 \end{math}.
		Write\nobreakspace \begin{math} c = \sqrt{b} \end{math}, \begin{math} k = b/d \end{math}
		and\nobreakspace \begin{math} w = k|x|^{2} \end{math}. By definition, the~profile is smooth, positive
		and equal to\nobreakspace one at the\nobreakspace origin. Since
		\begin{equation*}
			D^{2}(g_{b}^{2}) = 2bI - 2dk(1 + w)^{-d - 1}I
			+4d(d + 1)k^{2}(1 + w)^{-d - 2}x \otimes x,
		\end{equation*}
		the~square of~the profile has bounded Hessian. Next, fix\nobreakspace \begin{math} r \end{math}. We
		claim that
		\begin{equation*}
			[\lambda g_{b}(r/\lambda)]^{2} = br^{2} + \lambda^{2}(1 + kr^{2}/\lambda^{2})^{-d}
		\end{equation*}
		increases strictly from\nobreakspace \begin{math} br^{2} \end{math} to\nobreakspace infinity. Indeed, setting
		\begin{math} v = kr^{2}/\lambda^{2} \end{math} and differentiating gives
		\begin{equation*}
			\partial_{\lambda}[\lambda g_{b}(r/\lambda)]^{2}
			= 2 \lambda(1 + v)^{-d - 1}[1 + (d + 1)v] > 0 .
		\end{equation*}
		The~curvature has~the required sign by \textbf{Corollary~\ref{cor:2-1}}. For~the lower
		separation estimate, note that
		\begin{equation*}
			g_{b}(r) - cr = \frac{(1 + kr^{2})^{-d}}{g_{b}(r) + cr}
			\sim \frac{k^{-d}}{2c}r^{-2d - 1} \qquad \textnormal{as }r \longrightarrow \infty.
		\end{equation*}
		Since\nobreakspace \begin{math} 2d + 1 = \mu \end{math} and~the above difference is positive and
		continuous, we obtain the~desired estimate on~the whole
		interval\nobreakspace \begin{math} [0, \infty) \end{math}.
	\end{proof}
	
	\begin{proposition}\label{prop:4-2}
		Suppose there are~two signed comparison profiles as\nobreakspace in \textbf{Definition~\ref{def:4-1}}.
		In~every bounded open\nobreakspace set, the~cone \begin{math} C(\alpha) \end{math} uniquely minimizes
		the fractional\nobreakspace perimeter with~its own exterior\nobreakspace data, up\nobreakspace to sets of measure\nobreakspace zero. The\nobreakspace same
		holds for~its complement. For~either order of~the factors, set
		\begin{math} K_{t} = \{\lvert z \rvert > t \lvert x \rvert \} \end{math}. Then
		for\nobreakspace all\nobreakspace \begin{math} R > 0 \end{math}, \begin{math} V \in \R^{7} \end{math}
		and\nobreakspace \begin{math} 0 < t \le T \end{math}, we have
		\begin{align*}
			\int_{B_{R}} \lvert \chi_{K_{t}}(X + V) - \chi_{K_{t}}(X) \rvert \, dX
			&\le C_{T} \min (R^{6} \lvert V \rvert , R^{7}),\\
			P_{s}(K_{t}; B_{R}) + P_{s}(B_{R}; B_{R}) &\le C_{T, s}R^{7 - s}.
		\end{align*}
	\end{proposition}
	\begin{proof}
		We use the~definition of fractional\nobreakspace perimeter in Section~\ref{sec:1-1}.
		Write\nobreakspace \begin{math} C = C(\alpha) \end{math} and denote the~caps in~the two~chambers
		by\nobreakspace \begin{math} G_{+} \end{math} and\nobreakspace \begin{math} G_{-} \end{math} in~the original
		coordinates. At each\nobreakspace point outside \begin{math} \partial C \end{math}, strict monotonicity
		of~the dilates implies that the equation
		\begin{math} \lvert z \rvert = \lambda g(\lvert x \rvert /\lambda) \end{math} in~the
		coordinates of~the corresponding chamber has a~unique
		solution\nobreakspace \begin{math} \lambda > 0 \end{math}. Set\nobreakspace \begin{math} \Phi = \lambda \end{math}
		in\nobreakspace \begin{math} C \end{math}, \begin{math} \Phi = -\lambda \end{math} in~the opposite
		chamber and\nobreakspace \begin{math} \Phi = 0 \end{math} on\nobreakspace \begin{math} \partial C \end{math}.
		By~strict monotonicity, for\nobreakspace \begin{math} a > 0 \end{math} we have
		\begin{equation*}
			\{\Phi > a\} = aG_{+}, \quad \{\Phi < -a\} = aG_{-}, \quad
			\{\Phi > -a\} = (\overline{aG_{-}})^{c}, \quad
			\{\Phi < a\} = (\overline{aG_{+}})^{c}.
		\end{equation*}
		All four sets are open. At~level zero the~strict superlevel and sublevel sets are~the
		two~open chambers themselves, so \begin{math} \Phi \end{math} is continuous. In~the
		coordinates of~either chamber, a~section of a~level~set in~the second\nobreakspace factor is a~sphere or
		a~point. Fubini's theorem thus gives measure\nobreakspace zero for\nobreakspace every level\nobreakspace set. We use the
		calibration of\nobreakspace \cite{Cabre} and put
		\begin{equation*}
			K_{\epsilon}(V) = \mathbf{1}_{\{|V| > \epsilon\}}|V|^{-7 - s}, \quad
			\zeta(X, Y) = \sgn (\Phi(X) - \Phi(Y)), \quad
			h_{\epsilon}(X) = \int \zeta(X, Y)K_{\epsilon}(X - Y) \, dY.
		\end{equation*}
		In~the coordinates of~the chamber containing the~leaf
		\begin{math} F_{\lambda}(x, z) = |z|^{2} - \lambda^{2}g(|x|/\lambda)^{2} = 0 \end{math}, we
		have~the bounds
		\begin{equation*}
			\|D^{2}F_{\lambda}\|_{\infty} \le 2 + \|D^{2}(g^{2})\|_{\infty}, \qquad
			|\nabla F_{\lambda}(X)| \ge 2|z| \ge 2c|X|/\sqrt{1 + c^{2}}.
		\end{equation*}
		Taylor's formula confines the~directions in~which the~phase bounded by~the leaf and~its
		tangent halfspace differ at\nobreakspace \begin{math} X + \rho \omega \end{math} to~the band
		\begin{math} \lvert \omega \cdot \nu(X) \rvert \le C \rho/\lvert X \rvert \end{math}.
		Its~measure is at\nobreakspace most \begin{math} C \min (1, \rho/\lvert X \rvert ) \end{math},
		as\nobreakspace follows from \begin{math} d \omega = (1 - t^{2})^{2}dt \, d \omega_{5} \end{math} with
		\begin{math} t = \omega \cdot \nu(X) \end{math}. Reflection makes the~signed integral
		for~the tangent halfspace zero. Subtracting this~integral leaves the~estimate
		\begin{equation*}
			|h_{\epsilon}(X)| \le C \left(|X|^{-1} \int_{0}^{|X|} \rho^{-s} \, d \rho
			+\int_{|X|}^{\infty} \rho^{-1 - s} \, d \rho \right) \le C_{0}(s)|X|^{-s}.
		\end{equation*}
		For \begin{math} X \notin \partial C \end{math}, the level\nobreakspace set
		through\nobreakspace \begin{math} X \end{math} has measure\nobreakspace zero. Thus
		\begin{math} h_{\epsilon}(X) \end{math} is precisely the~truncated exterior-minus-interior
		curvature of~the corresponding superlevel set and converges to~its
		principal\nobreakspace value\nobreakspace \begin{math} h(X) \end{math}. Since
		\begin{math} \int_{B_{R}}|X|^{-s} \, dX = |S^{6}|R^{7 - s}/(7 - s) \end{math}, dominated
		convergence gives \begin{math} h_{\epsilon} \longrightarrow h \end{math}
		in\nobreakspace \begin{math} L^{1}(B_{R}) \end{math}. By scaling and~the assumed signs of~the
		curvatures, \begin{math} h < 0 \end{math} in\nobreakspace \begin{math} C \end{math}
		and\nobreakspace \begin{math} h > 0 \end{math} in~the opposite chamber.
		
		We next prove the two estimates in~the proposition. If~the characteristic function
		of\nobreakspace \begin{math} K_{t} \end{math} changes under translation, then we must have
		\begin{math} \big||z| - t|x|\big| \le (1 + T)|V| \end{math}. Integrating first
		in\nobreakspace \begin{math} \lvert z \rvert \le R \end{math} over~an interval of~length at\nobreakspace most
		\begin{math} 2(1 + T) \lvert V \rvert \end{math}, then
		in\nobreakspace \begin{math} \lvert x \rvert \le R \end{math}, we see that the change
		in\nobreakspace \begin{math} B_{R} \end{math} is bounded
		by\nobreakspace \begin{math} C_{T}R^{m + n - 1} \lvert V \rvert \end{math}.
		For\nobreakspace \begin{math} B_{R} \end{math} itself, the~points which leave the~ball under~the
		translation lie in a~shell of thickness \begin{math} \min (R, \lvert V \rvert ) \end{math}.
		For either\nobreakspace \begin{math} A = K_{t} \end{math} or\nobreakspace \begin{math} A = B_{R} \end{math}
		the~change is also bounded by\nobreakspace \begin{math} \lvert B_{R} \rvert \end{math}. Hence, by
		symmetry, we obtain
		\begin{align*}
			P_{s}(A; B_{R}) &\le \int_{\R^{7}}|V|^{-7 - s}
			\int_{B_{R}}|\chi_{A}(X + V) - \chi_{A}(X)| \, dX \, dV\\
			&\le C_{T} \left(R^{6} \int_{0}^{R} \rho^{-s} \, d \rho +
			R^{7} \int_{R}^{\infty} \rho^{-1 - s} \, d \rho \right) \le C_{T, s}R^{7 - s}.
		\end{align*}
		In particular $P_s(C;B_R)$ and $P_s(B_R;B_R)$ are finite.
		The radial integrals with $R=1$ give integrability of
		$\min(1,|V|)|V|^{-7-s}$. Thus $\Phi$ satisfies the calibration
		hypotheses of \cite[Definition~2.1]{Cabre}. For clarity, its strict
		signs yield the quantitative comparison
		\[
		P_s(F;B_R)-P_s(C;B_R)
		\ge \int_{B_R}(\chi_F-\chi_C)h\,dX
		=\int_{F\triangle C}|h|\,dX
		\]
		whenever $F=C$ off $B_R$. Indeed
		$|\chi_F(X)-\chi_F(Y)|\ge\zeta(X,Y)(\chi_F(X)-\chi_F(Y))$,
		with equality for $C$. Subtract, integrate with $K_\epsilon$ and
		use antisymmetry. Monotone convergence of the two truncated perimeters
		and $L^1$ convergence of $h_\epsilon$ give the inequality.
		Since $|h|>0$ almost everywhere, this proves uniqueness as in
		\cite[Theorem~2.4(a),(b)]{Cabre}.
		
		If~we restrict the~variations to a~bounded open\nobreakspace set
		\begin{math} \Omega \subset B_{R} \end{math}, the~perimeter differences
		in\nobreakspace \begin{math} \Omega \end{math} and in\nobreakspace \begin{math} B_{R} \end{math} are identical. All
		pairs with~both points outside \begin{math} \Omega \end{math} cancel. The~same~conclusion
		holds for~the complement, since taking complements preserves the fractional\nobreakspace perimeter.
	\end{proof}
	
	\begin{proposition}\label{prop:4-3}
		Assume the~existence of~signed comparison profiles in~the sense of
		\textbf{Definition~\ref{def:4-1}}. In\nobreakspace either chamber, order the~factors so as~to write
		the~chamber as \begin{math} C(c) = \{\lvert z \rvert > c \lvert x \rvert \} \end{math},
		where\nobreakspace \begin{math} c = \alpha \end{math} or\nobreakspace \begin{math} 1/\alpha \end{math}. Then there
		exists an~entire minimizing set
		\begin{math} E = \{\lvert z \rvert > h(\lvert x \rvert )\} \end{math} with smooth boundary
		and with radial profile \begin{math} x \mapsto h(\lvert x \rvert ) \end{math} smooth
		on\nobreakspace \begin{math} \R^{m} \end{math}. The~profile satisfies\nobreakspace \begin{math} h(0) = 1 \end{math}
		and\nobreakspace \begin{math} h(r) > cr \end{math}. As~the radius increases, \begin{math} h \end{math}
		is nondecreasing and~the quotient \begin{math} h(r)/r \end{math} is nonincreasing with
		limit\nobreakspace \begin{math} c \end{math} at\nobreakspace infinity. The~dilates of~the cap foliate
		\begin{math} C(c) \end{math}. As~the scale tends to\nobreakspace zero, they converge smoothly on compact
		annuli to~the boundary of~the chamber. In\nobreakspace particular, the~cap is stationary and
		satisfies\nobreakspace \begin{math} H_{s}[E] = 0 \end{math} on~its boundary.
	\end{proposition}
	\begin{proof}
		We will need the~sign of~the curvature on either\nobreakspace side of~the stationary slope.
		Write\nobreakspace \begin{math} P(D; U) = P_{s}(D; U) \end{math} and
		\begin{math} p_{t} = (e_{m}, t e_{n})/\sqrt{1 + t^{2}} \end{math}. Scaling the~formula of
		\textbf{Lemma~\ref{lem:2-1}} to~the unit point, we obtain for~the
		order\nobreakspace \begin{math} (4, 3) \end{math}
		\begin{equation*}
			\sgn H_{s}[C(t)](p_{t}) = -\sgn J(s, t^{2}) = \sgn (t - c),
		\end{equation*}
		because \begin{math} (1 + b)^{(7 + s)/2}J(s, b) \end{math} decreases strictly through zero
		at\nobreakspace \begin{math} b = \alpha(s)^{2} \end{math}. For\nobreakspace \begin{math} (3, 4) \end{math} the~sign
		follows by~taking the~complement of~the cone of reciprocal slope and equals
		\begin{math} -\sgn (1/t - \alpha(s)) = \sgn (t - c) \end{math}.
		
		\smallskip\noindent\emph{Ordered approximations.}
		Let\nobreakspace \begin{math} b_{j} \downarrow c \end{math} with\nobreakspace \begin{math} b_{j} > c \end{math}, and
		put \begin{math} \Omega_{j} = B_{1}^{m} \times B_{b_{j}}^{n} \end{math}. In minimizing
		\begin{math} P(\cdot; \Omega_{j}) \end{math} we restrict the competitors to subsets
		of\nobreakspace \begin{math} K_{j} = C(b_{j}) \end{math} that~agree with\nobreakspace \begin{math} K_{j} \end{math}
		off \begin{math} \Omega_{j} \end{math}. The~cone gives a~uniform upper\nobreakspace bound for~the
		infima. Indeed, \textbf{Proposition~\ref{prop:4-2}} bounds
		\begin{math} P(K_{j}; \Omega_{j}) \end{math} uniformly because
		\begin{math} \Omega_{j} \subset B_{\sqrt{1 + b_{1}^{2}}} \end{math}.
		
		For\nobreakspace each indicator the~square of~the \begin{math} H^{s/2}(\Omega_{j}) \end{math} seminorm
		is at\nobreakspace most twice the~relative perimeter. On~this bounded Lipschitz domain the~embedding
		into\nobreakspace \begin{math} L^{2} \end{math} is compact, so from a~minimizing sequence we can extract
		a~subsequence converging almost\nobreakspace everywhere. The~limit is admissible, and Fatou's lemma
		proves that it minimizes. Call this~minimizer \begin{math} E_{j} \end{math}.
		
		To compare two~such minimizers, consider two~sets \begin{math} A, B \end{math} of~finite
		perimeter in a~ball or box \begin{math} U \end{math}. Ordering their characteristic
		functions pointwise gives
		\begin{align*}
			&P(A; U) + P(B; U) - P(A \cap B; U) - P(A \cup B; U)\\
			& \qquad = 2 \int_{A \setminus B} \int_{B \setminus A}
			\frac{\mathbf{1}_{\{X \in U\ {\rm or}\ Y \in U\}}}{|X - Y|^{7 + s}} \, dY \, dX \ge 0.
		\end{align*}
		Indeed, before multiplication by\nobreakspace \begin{math} 1/2 \end{math}, the~difference of~the
		numerators is~two on~the indicated pairs and~their reversals, and zero elsewhere.
		If\nobreakspace \begin{math} A, B \end{math} minimize under the\nobreakspace same constraint
		with\nobreakspace \begin{math} A \subset B \end{math} off \begin{math} U \end{math}, the intersection
		and union are competitors for\nobreakspace \begin{math} A \end{math} and\nobreakspace \begin{math} B \end{math},
		respectively. Equality must therefore hold. Since
		\begin{math} A \setminus B \subset U \end{math}, either\nobreakspace \begin{math} A \subset B \end{math}
		or\nobreakspace \begin{math} B \subset A \end{math} up\nobreakspace to sets of measure\nobreakspace zero.
		
		We apply the~ordering argument to~two rearrangements. In~one we replace
		the\nobreakspace \begin{math} x \end{math}-sections of\nobreakspace \begin{math} E_{j} \end{math} by~balls of~equal
		volume centered at the\nobreakspace origin, and in~the other we do the\nobreakspace same with
		the\nobreakspace \begin{math} z \end{math}-sections of\nobreakspace \begin{math} E_{j}^{c} \end{math}. The~free
		sections in~the first rearrangement lie
		in\nobreakspace \begin{math} B_{\lvert z \rvert /b_{j}}^{m} \end{math}
		for\nobreakspace \begin{math} \lvert z \rvert < b_{j} \end{math}. Those in~the second contain
		\begin{math} B_{b_{j} \lvert x \rvert }^{n} \end{math} and lie
		in\nobreakspace \begin{math} B_{b_{j}}^{n} \end{math} for\nobreakspace \begin{math} \lvert x \rvert < 1 \end{math}.
		All remaining sections are prescribed balls. Both rearrangements thus preserve
		the~constraint, the exterior\nobreakspace data and
		\begin{math} \lvert E_{j} \cap \Omega_{j} \rvert \end{math}. For~the perimeter comparison
		we use the~identity, valid for\nobreakspace any two~sections \begin{math} A, B \end{math},
		\begin{equation*}
			\lvert \chi_{A}(x) - \chi_{B}(y) \rvert = \chi_{A}(x) + \chi_{B}(y) - 2\chi_{A}(x)\chi_{B}(y).
		\end{equation*}
		Temporarily replace the~kernel by
		\begin{math} K_{\epsilon}(V) = (|V|^{2} + \epsilon^{2})^{-(7 + s)/2} \end{math} and fix the
		coordinates in~the other factor. In~the section variables the regularized kernel is
		nonnegative, radial, nonincreasing and integrable. All sections, prescribed or free, have
		finite volume. Integration over~both full section spaces makes the first\nobreakspace two terms
		invariant under centering. By~the Riesz rearrangement inequality, a~special case
		of\nobreakspace \cite{BLL}, centering can only increase the~integral of~the product.
		
		To compare relative perimeters, integrate the \emph{difference} of~the two~integrands
		over~all pairs. This~difference vanishes when~both points lie outside
		\begin{math} \Omega_{j} \end{math} and has absolute integral at\nobreakspace most
		\begin{math} 2|\Omega_{j}|\|K_{\epsilon}\|_{L^{1}(\R^{7})} \end{math}. Fubini's theorem
		therefore applies. Letting \begin{math} \epsilon \downarrow 0 \end{math} and using monotone
		convergence for\nobreakspace each relative perimeter proves that~neither rearrangement increases
		the~perimeter.
		
		Both rearrangements of\nobreakspace \begin{math} E_{j} \end{math} are consequently minimizers.
		The~ordering identity makes each~comparable with\nobreakspace \begin{math} E_{j} \end{math} by
		inclusion, and equality of~the volumes in\nobreakspace \begin{math} \Omega_{j} \end{math} forces
		equality of~the sets almost\nobreakspace everywhere.
		
		Since the\nobreakspace \begin{math} x \end{math}-sections are centered,
		\begin{math} \chi_{E_{j}} \end{math} is almost\nobreakspace everywhere independent of~the direction
		of\nobreakspace \begin{math} x \end{math}. The~centered complementary \begin{math} z \end{math}-sections
		give the~same~conclusion for~the direction of\nobreakspace \begin{math} z \end{math}. Averaging
		successively over~the two~directions gives a representative depending only on~the radii.
		Write\nobreakspace \begin{math} r = \lvert x \rvert \end{math}
		and\nobreakspace \begin{math} t = \lvert z \rvert \end{math}. The~resulting indicator equals both
		\begin{math} \mathbf{1}_{r < R(t)} \end{math} and
		\begin{math} \mathbf{1}_{t > g_{j}(r)} \end{math} for
		almost\nobreakspace every\nobreakspace \begin{math} (r, t) \end{math}. By~Fubini's theorem,
		\begin{equation*}
			g_{j}(r)^{n} = n \int_{0}^{\infty} \mathbf{1}_{R(t) \le r} \, t^{n - 1} \, dt
			\qquad \textnormal{for almost every }r.
		\end{equation*}
		The right\nobreakspace side is nondecreasing in\nobreakspace \begin{math} r \end{math}. Taking its
		\begin{math} n \end{math}th root gives a nondecreasing representative for~which
		the~constraint implies\nobreakspace \begin{math} g_{j}(r) \ge b_{j}r \end{math} almost\nobreakspace everywhere.
		The~inequality holds at~every positive \begin{math} r \end{math} by monotonicity and
		passage to~the limit from~the left.
		
		For\nobreakspace \begin{math} \lambda > 1 \end{math}, the~dilate
		\begin{math} D = \lambda E_{j} \end{math} minimizes under the\nobreakspace same constraint
		in\nobreakspace \begin{math} \lambda\Omega_{j} \end{math}, since\nobreakspace \begin{math} K_{j} \end{math} is
		homogeneous and~the perimeter scales. Cancellation of~the common contributions to~the
		perimeter gives minimality in\nobreakspace \begin{math} \Omega_{j} \end{math} as\nobreakspace well. Since
		\begin{math} D \subset K_{j} = E_{j} \end{math} outside \begin{math} \Omega_{j} \end{math},
		the two minimizers are ordered by inclusion. To determine which contains the~other, note
		that
		\begin{equation*}
			\lvert K_{j} \setminus D \rvert = \lambda^{7} \lvert K_{j} \setminus E_{j} \rvert \ge \lvert K_{j} \setminus E_{j} \rvert ,
		\end{equation*}
		and~both volumes are finite. If\nobreakspace \begin{math} E_{j} \subset D \end{math}, then the~reverse
		inequality for~the volumes also holds, which implies that\nobreakspace \begin{math} D = E_{j} \end{math}
		almost\nobreakspace everywhere. In\nobreakspace either case, we have\nobreakspace \begin{math} D \subset E_{j} \end{math} up\nobreakspace to
		sets of measure\nobreakspace zero. For\nobreakspace each\nobreakspace \begin{math} \lambda > 1 \end{math} this~implies
		\begin{math} g_{j}(\lambda r) \le \lambda g_{j}(r) \end{math} for
		almost\nobreakspace every\nobreakspace \begin{math} r > 0 \end{math}. For\nobreakspace any
		given\nobreakspace \begin{math} 0 < u < v \end{math}, we take
		\begin{math} \lambda_{i} \downarrow v/u \end{math} from above and choose
		\begin{math} r_{i} \in (v/\lambda_{i}, u) \end{math} outside the exceptional set
		for\nobreakspace \begin{math} \lambda_{i} \end{math}. Then we have
		\begin{equation*}
			g_{j}(v) \le g_{j}(\lambda_{i} r_{i}) \le \lambda_{i} g_{j}(r_{i}) \le \lambda_{i} g_{j}(u).
		\end{equation*}
		Passing to~the limit shows that\nobreakspace \begin{math} g_{j}(r)/r \end{math} is nonincreasing
		and~that
		\begin{equation} \label{eqn:4-1}
			0 \le g_{j}(v) - g_{j}(u) \le \frac{g_{j}(u)}{u}(v - u), \qquad 0 < u < v.
		\end{equation}
		In\nobreakspace particular, \begin{math} g_{j} \end{math} is locally Lipschitz
		on\nobreakspace \begin{math} (0, \infty) \end{math}. By continuity and~the exterior\nobreakspace data, we
		have\nobreakspace \begin{math} g_{j}(r) = b_{j}r \end{math} for\nobreakspace \begin{math} r \ge 1 \end{math}, which
		implies that\nobreakspace \begin{math} g_{j}(r) \le b_{j} \end{math}
		for\nobreakspace \begin{math} 0 < r \le 1 \end{math}.
		
		\smallskip\noindent\emph{Passing the constraint to the limit.}
		We will use the~following comparison twice when rescaling the~minimizers. Suppose
		that\nobreakspace \begin{math} D_{i} \subset K_{i} \end{math} are minimizers of~finite perimeter
		under~the constraint \begin{math} K_{i} \end{math} in bounded domains exhausting the~whole
		space. Assume that \begin{math} D_{i} \longrightarrow D \end{math},
		\begin{math} K_{i} \longrightarrow K \end{math} almost\nobreakspace everywhere, and
		\begin{math} P(K_{i}; U) \longrightarrow P(K; U) < \infty \end{math} on
		each\nobreakspace ball\nobreakspace \begin{math} U \end{math}. For~each~fixed ball\nobreakspace \begin{math} U \end{math} and~all
		large\nobreakspace \begin{math} i \end{math}, removing \begin{math} D_{i} \cap U \end{math} is
		admissible and gives
		\begin{equation*}
			P(D_{i}; U) \le P(D_{i} \setminus U; U) \le P(U; U) < \infty .
		\end{equation*}
		Here minimality in\nobreakspace \begin{math} U \end{math} follows by cancellation of~the finite
		contribution from pairs with~both points outside \begin{math} U \end{math} in~the original
		comparison domain, and~the last bound is~the ball estimate of
		\textbf{Proposition~\ref{prop:4-2}} after translation to~the center
		of\nobreakspace \begin{math} U \end{math}. Hence, by~Fatou's lemma, we
		have\nobreakspace \begin{math} P(D; U) < \infty \end{math}. For\nobreakspace \begin{math} F \subset K \end{math}
		of~finite perimeter in\nobreakspace \begin{math} U \end{math} with\nobreakspace \begin{math} F = D \end{math} off
		\begin{math} U \end{math}, let\nobreakspace \begin{math} A_{i} = F \cap K_{i} \end{math}. By~the lattice
		inequality and Fatou's lemma applied to
		\begin{math} F \cup K_{i} \longrightarrow K \end{math}, we have
		\begin{equation*}
			\limsup_{i} P(A_{i}; U) \le P(F; U) + \lim_{i} P(K_{i}; U) - P(K; U) = P(F; U).
		\end{equation*}
		We now take the~competitor equal to\nobreakspace \begin{math} A_{i} \end{math}
		in\nobreakspace \begin{math} U \end{math} and to\nobreakspace \begin{math} D_{i} \end{math} outside. Then the~change
		in\nobreakspace \begin{math} P(A_{i}; U) \end{math} is bounded by
		\begin{equation*}
			\int_{U^{c}}|\chi_{A_{i}} - \chi_{D_{i}}|(Y) \int_{U}|X - Y|^{-7 - s} \, dX \, dY \longrightarrow 0,
		\end{equation*}
		by dominated convergence, since\nobreakspace \begin{math} P(U; U) < \infty \end{math}. Thus
		\begin{math} P(D; U) \le P(F; U) \end{math}. In~the case of~the cones
		\begin{math} K_{i} = C(b_{i}) \longrightarrow C(c) \end{math}, the~map
		\begin{math} T_{i}(x, z) = (x, b_{i} z/c) \end{math} transforms the~kernel to
		\begin{math} (b_{i}/c)^{2n}|T_{i}(X - Y)|^{-7 - s} \end{math}. It converges
		to\nobreakspace \begin{math} |X - Y|^{-7 - s} \end{math} and is bounded by a~fixed multiple of~it.
		Since\nobreakspace \begin{math} T_{i}^{-1}U \end{math} stays in a~fixed~ball
		and\nobreakspace \begin{math} \lvert \partial U \rvert = 0 \end{math}, by~the dominated convergence
		theorem we obtain the~desired convergence of~the perimeters. The\nobreakspace same calculation applies
		to \begin{math} U_{i} = \Omega_{i} = T_{i}(B_{1}^{m} \times B_{c}^{n}) \end{math}.
		
		\smallskip\noindent\emph{The tip scale.}
		Set\nobreakspace \begin{math} t_{j} = g_{j}(0 +) \end{math}
		and\nobreakspace \begin{math} P_{j} = (0, t_{j} e_{n}) \end{math}. We first show that both\nobreakspace phases have
		positive measure in every\nobreakspace ball\nobreakspace \begin{math} B_{\epsilon}(P_{j}) \end{math}.
		Choose\nobreakspace \begin{math} 0 < r < \epsilon/4 \end{math} with
		\begin{math} g_{j}(r) < t_{j} + \epsilon/4 \end{math}. The~point
		\begin{math} (r e_{m}, (t_{j} + \epsilon/2)e_{n}) \end{math} lies in~the interior
		of\nobreakspace \begin{math} E_{j} \end{math}. For\nobreakspace \begin{math} t_{j} > 0 \end{math}
		and\nobreakspace \begin{math} \epsilon < t_{j} \end{math}, the~point
		\begin{math} (r e_{m}, (t_{j} - \epsilon/2)e_{n}) \end{math} lies in~the interior
		of\nobreakspace \begin{math} E_{j}^{c} \end{math}. For\nobreakspace \begin{math} t_{j} = 0 \end{math},
		use\nobreakspace \begin{math} (r e_{m}, 0) \end{math} and
		\begin{math} g_{j}(r) \ge b_{j}r > 0 \end{math}. To~apply the one-sided density\nobreakspace estimate,
		it suffices to consider competitors obtained by removing subsets of~the minimizer. Define
		\begin{equation*}
			\mathcal{L}(A, B) = \int_{A} \int_{B}|X - Y|^{-7 - s} \, dY \, dX .
		\end{equation*}
		For\nobreakspace any measurable \begin{math} A \subset E_{j} \cap \Omega_{j} \end{math}, since~the
		competitor \begin{math} E_{j} \setminus A \end{math} is admissible, we have
		\begin{equation*}
			0 \le P(E_{j} \setminus A; \Omega_{j}) - P(E_{j}; \Omega_{j})
			= \mathcal{L}(A, E_{j} \setminus A) - \mathcal{L}(A, E_{j}^{c}).
		\end{equation*}
		The~last interaction is finite since it is bounded
		by\nobreakspace \begin{math} P(E_{j}; \Omega_{j}) \end{math}. This is precisely the variational
		subsolution condition\nobreakspace \cite[Definition~2.3, (2.2)]{CRS}. In\nobreakspace particular, for
		\begin{math} A = E_{j} \cap B_{r}(P_{j}) \end{math} with
		\begin{math} B_{r}(P_{j}) \subset \Omega_{j} \end{math}, we have
		\begin{math} \mathcal{L}(A, A^{c}) \le 2 \mathcal{L}(A, B_{r}(P_{j})^{c}) \end{math},
		the~comparison used in\nobreakspace \cite[proof of Lemma~4.2]{CRS}. The two-phase observation
		at\nobreakspace \begin{math} P_{j} \end{math} holds for arbitrarily small\nobreakspace radii and therefore for\nobreakspace every
		radius. Since\nobreakspace \begin{math} P_{j} \end{math} is a~boundary point in~this sense,
		by\nobreakspace \cite[Theorem~4.1]{CRS} we obtain
		\begin{equation*}
			\lvert E_{j} \cap B_{r}(P_{j}) \rvert \ge c_{1} r^{7} \qquad \textnormal{if }B_{r}(P_{j}) \subset \Omega_{j},
		\end{equation*}
		where\nobreakspace \begin{math} c_{1} > 0 \end{math} depends only on\nobreakspace \begin{math} s \end{math} and~the
		dimension. The~same~estimate holds if~we dilate the~set, the~box and~the ball by the\nobreakspace same
		factor.
		
		We prove by contradiction that the height at the\nobreakspace origin is positive.
		Suppose\nobreakspace \begin{math} t_{j} = 0 \end{math}. Then
		\begin{math} L = \lim_{r \downarrow 0}g_{j}(r)/r \in [b_{j}, \infty] \end{math}.
		If\nobreakspace \begin{math} L = \infty \end{math}, then for\nobreakspace each\nobreakspace \begin{math} M \end{math} the~set lies
		in\nobreakspace \begin{math} C(M) \end{math} near the\nobreakspace origin. Hence
		\begin{equation*}
			\limsup_{r \downarrow 0}r^{-7} \lvert E_{j} \cap B_{r} \rvert \le \lvert C(M) \cap B_{1} \rvert \longrightarrow 0
			\quad \textnormal{as }M \longrightarrow \infty.
		\end{equation*}
		Since\nobreakspace \begin{math} P_{j} = 0 \end{math} lies in\nobreakspace \begin{math} \Omega_{j} \end{math}, this
		contradicts the density\nobreakspace estimate. On~the other hand, if\nobreakspace \begin{math} L \end{math} is
		finite, then we have \begin{math} g_{j}(\rho r)/\rho \longrightarrow Lr \end{math}
		for\nobreakspace every\nobreakspace \begin{math} r > 0 \end{math}. The~dilates \begin{math} \rho^{-1}E_{j} \end{math}
		therefore converge almost\nobreakspace everywhere to\nobreakspace \begin{math} C(L) \end{math}
		as\nobreakspace \begin{math} \rho \downarrow 0 \end{math}. The~boxes
		\begin{math} \rho^{-1}\Omega_{j} \end{math} exhaust space and~the constraint remains
		\begin{math} C(b_{j}) \end{math}. By~the preceding comparison result,
		\begin{math} C(L) \end{math} minimizes under~this constraint in every\nobreakspace ball. Since~all
		removals are admissible, by the\nobreakspace same variational
		inequality\nobreakspace \begin{math} C(L)^{c} \end{math} is~a supersolution with respect to additions,
		as\nobreakspace in\nobreakspace \cite[Definition~2.3, (2.1)]{CRS}. At\nobreakspace \begin{math} p_{L} \end{math} the~cone boundary
		is smooth and\nobreakspace \begin{math} C(L)^{c} \end{math} contains an~interior tangent\nobreakspace ball. After
		translating, rotating and dilating this~ball to~the unit\nobreakspace ball in\nobreakspace \cite[Theorem~5.1]{CRS},
		we obtain in~our curvature convention
		\begin{equation} \label{eqn:4-2}
			H_{s}[C(L)](p_{L}) = -H_{s}[C(L)^{c}](p_{L}) \le 0 .
		\end{equation}
		Since\nobreakspace \begin{math} L \ge b_{j} > c \end{math}, this contradicts the~strict positivity
		of~the curvature proved above. Hence we have\nobreakspace \begin{math} t_{j} > 0 \end{math}.
		
		In~view of\nobreakspace \eqref{eqn:4-1} and \begin{math} g_{j}(r) \le b_{1} \max (1, r) \end{math},
		by~the Arzel\`a--Ascoli theorem we can choose a~subsequence which converges locally
		uniformly on\nobreakspace \begin{math} (0, \infty) \end{math}. The~indicators then converge
		almost\nobreakspace everywhere by~Fubini's theorem. Let\nobreakspace \begin{math} E_{*} \end{math} denote the~limit
		and let \begin{math} \Omega_{*} = B_{1}^{m} \times B_{c}^{n} \end{math}. Outside
		\begin{math} \Omega_{*} \end{math} we have\nobreakspace \begin{math} E_{*} = C(c) \end{math}
		almost\nobreakspace everywhere because the~boxes shrink to\nobreakspace \begin{math} \Omega_{*} \end{math} up\nobreakspace to
		their~null boundaries. Fatou's lemma for~the integrands including the~indicators of~the
		domains of~pairs yields
		\begin{equation*}
			P(E_{*}; \Omega_{*}) \le \liminf_{j} P(E_{j}; \Omega_{j})
			\le \lim_{j} P(C(b_{j}); \Omega_{j}) = P(C(c); \Omega_{*}).
		\end{equation*}
		By \textbf{Proposition~\ref{prop:4-2}}, we have\nobreakspace \begin{math} E_{*} = C(c) \end{math}
		almost\nobreakspace everywhere. Since \begin{math} t_{j} \le g_{j}(r) \longrightarrow cr \end{math} for
		almost\nobreakspace every\nobreakspace \begin{math} r > 0 \end{math}, we obtain\nobreakspace \begin{math} t_{j} \to 0 \end{math}
		along~this subsequence. We retain the\nobreakspace same notation for~the subsequence.
		
		We now rescale the~minimizers. Let \begin{math} h_{j}(r) = g_{j}(t_{j}r)/t_{j} \end{math}.
		The~tip of\nobreakspace \begin{math} D_{j} = t_{j}^{-1}E_{j} \end{math} lies
		at\nobreakspace \begin{math} P_{0} = (0, e_{n}) \end{math}. We fix\nobreakspace \begin{math} \rho_{0} > 0 \end{math}
		such\nobreakspace that \begin{math} 1 - \rho_{0} > b_{1} \rho_{0} \end{math}. Then for\nobreakspace all sufficiently
		large\nobreakspace \begin{math} j \end{math}, we have \begin{math} t_{j}^{-1} > \rho_{0} \end{math} and
		\begin{math} b_{j}/t_{j} > 1 + \rho_{0} \end{math}. Hence for\nobreakspace every
		\begin{math} 0 < \rho \le \rho_{0} \end{math} the
		ball\nobreakspace \begin{math} B_{\rho}(P_{0}) \end{math} lies inside \begin{math} C(b_{j}) \end{math}
		and~the scaled comparison box. By~the density\nobreakspace estimate, we have
		\begin{equation*}
			c_{1} \rho^{7} \le |D_{j} \cap B_{\rho}(P_{0})| \le |B_{1}^{m}||B_{1}^{n}|k^{m} \rho^{7}
			\quad \textnormal{if }h_{j}(k \rho) > 1 + \rho .
		\end{equation*}
		Indeed the intersection then lies in
		\begin{math} B_{k \rho}^{m}(0) \times B_{\rho}^{n}(e_{n}) \end{math},
		since\nobreakspace \begin{math} \lvert z \rvert \le 1 + \rho \end{math}
		and\nobreakspace \begin{math} h_{j} \end{math} is nondecreasing. We choose\nobreakspace \begin{math} k \end{math}
		so\nobreakspace that the coefficient on~the right-hand side is less\nobreakspace than\nobreakspace \begin{math} c_{1} \end{math}.
		By\nobreakspace \eqref{eqn:4-1}, we have
		\begin{equation*}
			1 \le h_{j}(k \rho) \le 1 + \rho, \qquad
			h_{j}(r) \le (1 + \rho) \max \{1, r/(k \rho)\}.
		\end{equation*}
		By~fixing \begin{math} \rho = \rho_{0} \end{math} in~the second inequality, we obtain
		a~uniform bound for~the heights on~each bounded interval. On~the other hand, letting
		\begin{math} \rho \end{math} vary in~the first\nobreakspace inequality, we obtain
		\begin{math} 0 \le h_{j}(r) - 1 \le r/k \end{math}
		for\nobreakspace \begin{math} 0 < r \le k \rho_{0} \end{math}. The~profiles are locally equi-Lipschitz
		on\nobreakspace \begin{math} (0, \infty) \end{math} by\nobreakspace \eqref{eqn:4-1}. A~subsequence converges there
		locally uniformly to\nobreakspace \begin{math} h \end{math}, and~the first\nobreakspace inequality
		implies\nobreakspace \begin{math} h(0 +) = 1 \end{math}. With\nobreakspace \begin{math} h(0) = 1 \end{math} the~limit
		\begin{math} E = \{\lvert z \rvert > h(\lvert x \rvert )\} \end{math} lies
		in\nobreakspace \begin{math} C(c) \end{math} since\nobreakspace \begin{math} h_{j}(r) \ge b_{j}r \end{math}.
		The~indicators converge almost\nobreakspace everywhere as\nobreakspace before. The~scaled boxes exhaust space
		by\nobreakspace \begin{math} t_{j} \to 0 \end{math}, so the~comparison
		with\nobreakspace \begin{math} K_{j} = C(b_{j}) \end{math} proves constrained minimality
		of\nobreakspace \begin{math} E \end{math} in every\nobreakspace ball. For\nobreakspace any competitor
		\begin{math} F = E \end{math} off a~ball\nobreakspace \begin{math} U \end{math}, by~the minimality
		of~the cone and~the lattice inequality we have
		\begin{equation*}
			P(E; U) \le P(F \cap C(c); U)
			\le P(F; U) + P(C(c); U) - P(F \cup C(c); U) \le P(F; U).
		\end{equation*}
		It follows that the limit also minimizes the~perimeter with respect to~any change in
		a~bounded open\nobreakspace subset of\nobreakspace \begin{math} U \end{math}.
		
		\smallskip\noindent\emph{The end and the foliation.}
		The two monotonicity properties of\nobreakspace \begin{math} h \end{math}
		on\nobreakspace \begin{math} (0, \infty) \end{math} imply that
		\begin{math} h(r)/r \downarrow L \in [c, h(1)] \end{math} as~the radius tends to\nobreakspace infinity.
		In\nobreakspace fact, \begin{math} h(Rr)/R \longrightarrow Lr \end{math}
		for\nobreakspace every\nobreakspace \begin{math} r > 0 \end{math}, so the~indicators
		of\nobreakspace \begin{math} R^{-1}E \end{math} converge almost\nobreakspace everywhere and in
		\begin{math} L^{1}_{\mathrm{loc}} \end{math} to\nobreakspace \begin{math} \chi_{C(L)} \end{math}.
		Scaling preserves minimality in every\nobreakspace ball. Applying\nobreakspace \cite[Theorem~3.3]{CRS} in each\nobreakspace ball
		shows that the limiting cone \begin{math} C(L) \end{math} also minimizes.
		
		At~any smooth boundary point of a~minimizer, each\nobreakspace phase minimizes and admits an~interior
		tangent\nobreakspace ball. We can apply\nobreakspace \cite[Theorem~5.1]{CRS} to each\nobreakspace phase as\nobreakspace in\nobreakspace \eqref{eqn:4-2},
		obtaining both \begin{math} H_{s} \ge 0 \end{math}
		and\nobreakspace \begin{math} -H_{s} \ge 0 \end{math}. The~curvature must vanish there. In\nobreakspace particular,
		\begin{math} H_{s}[C(L)](p_{L}) = 0 \end{math}, which forces \begin{math} L = c \end{math}
		by~the sign computation at~the start of~the proof. For\nobreakspace \begin{math} r > 0 \end{math},
		passage to~the limit in\nobreakspace \eqref{eqn:4-1} gives a~local Lipschitz bound
		for\nobreakspace \begin{math} h \end{math}. Near a~boundary
		point\nobreakspace \begin{math} (x, h(\lvert x \rvert ) \tau) \end{math}
		with\nobreakspace \begin{math} \lvert \tau \rvert = 1 \end{math},
		write\nobreakspace \begin{math} z = z' + t \tau \end{math} with\nobreakspace \begin{math} z' \perp \tau \end{math}.
		In~these coordinates the~boundary is~the Lipschitz graph
		\begin{equation*}
			t = \sqrt{h(|x|)^{2} - |z'|^{2}},
		\end{equation*}
		since\nobreakspace \begin{math} h \ge 1 \end{math} and\nobreakspace \begin{math} \lvert z' \rvert \end{math} is
		small. After rescaling a~small~ball to~the unit\nobreakspace ball, we can apply\nobreakspace \cite[Theorem~1.1]{FV}
		to~the minimizer with locally Lipschitz boundary. The~boundary is smooth, and~the Lipschitz
		bound keeps its tangent\nobreakspace planes transverse to~the graph direction. Restriction of~the
		smooth\nobreakspace graph to\nobreakspace \begin{math} z' = 0 \end{math} proves smoothness
		of\nobreakspace \begin{math} h \end{math} at positive radii.
		
		At a~tip point\nobreakspace \begin{math} (0, \tau) \end{math}
		with\nobreakspace \begin{math} \lvert \tau \rvert = 1 \end{math}, the complementary phase admits
		the~interior tangent\nobreakspace ball \begin{math} B_{1}(0) \subset E^{c} \end{math}. Tangency follows
		from\nobreakspace \begin{math} h \ge h(0) = 1 \end{math}. Since~the complement minimizes,
		\cite[Corollary~6.2]{CRS} applies to\nobreakspace \begin{math} E^{c} \end{math} and gives a~local
		Lipschitz graph, hence a~smooth one by\nobreakspace \cite[Theorem~1.1]{FV}. The normal\nobreakspace line
		is\nobreakspace \begin{math} \R(0, \tau) \end{math} by tangency to~the ball.
		Near\nobreakspace \begin{math} (0, \tau) \end{math} the~boundary is therefore a~smooth~graph in
		the\nobreakspace \begin{math} \tau \end{math} direction, whose restriction
		to\nobreakspace \begin{math} z \in \R \tau \end{math}
		is\nobreakspace \begin{math} z = h(\lvert x \rvert ) \tau \end{math}. This~proves smoothness
		of\nobreakspace \begin{math} x \mapsto h(\lvert x \rvert ) \end{math} at\nobreakspace \begin{math} x = 0 \end{math}.
		
		The~foliation follows from~the ordering of~the dilates. For
		\begin{math} 0 < \lambda_{1} < \lambda_{2} \end{math} the monotonicity of~the quotient
		implies
		\begin{equation*}
			\lambda_{2}h(r/\lambda_{2}) \ge \lambda_{1} h(r/\lambda_{1}) \ge cr
			\qquad \textnormal{for all }r > 0.
		\end{equation*}
		At\nobreakspace zero the~three heights are \begin{math} \lambda_{2}, \lambda_{1}, 0 \end{math}, so by
		continuity each~inclusion in
		\begin{math} \lambda_{2}E \subset \lambda_{1}E \subset C(c) \end{math} is strict on~an open
		region. Suppose that\nobreakspace \begin{math} P \end{math} is a~common boundary point of\nobreakspace two of~these
		ordered sets \begin{math} D \subset F \end{math}. The~minimum radius of a~cap is positive,
		so the~point differs from the\nobreakspace origin. Both~boundaries are smooth there and have zero
		curvature by minimality. We would then have
		\begin{equation*}
			0 = H_{s}[D](P) - H_{s}[F](P) = 2 \int_{F \setminus D}|Y - P|^{-7 - s} \, dY > 0 .
		\end{equation*}
		Indeed the~identity holds on~each truncation, and monotone convergence applies to~the
		nonnegative difference, which is strictly positive on~the open region just found. This is~a
		contradiction. In particular, $h(r)>cr$ for every $r\ge0$. The heights
		\begin{math} \lambda h(r/\lambda) \end{math} are then strictly ordered and continuous
		in\nobreakspace \begin{math} \lambda \end{math}. They converge to\nobreakspace \begin{math} cr \end{math} as
		\begin{math} \lambda \downarrow 0 \end{math} by~the quotient limit
		for\nobreakspace \begin{math} r > 0 \end{math} and directly for\nobreakspace \begin{math} r = 0 \end{math}, and tend
		to\nobreakspace infinity as \begin{math} \lambda \longrightarrow \infty \end{math}
		since\nobreakspace \begin{math} h \ge 1 \end{math}. It follows that the corresponding leaves foliate
		\begin{math} C(c) \end{math}.
		
		It remains to~prove smooth convergence on compact annuli. For\nobreakspace any radial
		interval\nobreakspace \begin{math} 0 < a \le r \le b \end{math}, we have
		\begin{equation*}
			0 \le \lambda h(r/\lambda) - cr \le b \left(\frac{h(a/\lambda)}{a/\lambda} - c \right) = :d_{\lambda} \longrightarrow 0.
		\end{equation*}
		Fix an~annulus \begin{math} A \le \lvert X \rvert \le B \end{math}
		with\nobreakspace \begin{math} A > 0 \end{math} and choose\nobreakspace \begin{math} a > 0 \end{math} so\nobreakspace that
		\begin{math} a \sqrt{1 + c^{2}} < A/2 \end{math}. As
		\begin{math} \lambda h(a/\lambda) \longrightarrow ca \end{math}, for sufficiently
		small\nobreakspace \begin{math} \lambda \end{math} and all\nobreakspace \begin{math} r \le a \end{math} we have
		\begin{math} r^{2} + [\lambda h(r/\lambda)]^{2} \le a^{2} + [\lambda h(a/\lambda)]^{2} < A^{2} \end{math}.
		Thus \begin{math} a < r \le B \end{math} throughout the~portion of~the leaf in~the annulus.
		
		Apply these~estimates on a~slightly larger annulus. There
		\begin{math} h_{\lambda}(r) = \lambda h(r/\lambda) \end{math} is bounded\nobreakspace below
		by\nobreakspace \begin{math} ca \end{math}, and~the Lipschitz constant
		of\nobreakspace \begin{math} h_{\lambda} \end{math} is bounded uniformly
		by\nobreakspace \begin{math} h_{\lambda}(a)/a \end{math} in~view of\nobreakspace \eqref{eqn:4-1}. The square-root
		graph above admits charts of uniform radius with a~common Lipschitz
		bound $D$. We obtain uniform higher derivative bounds directly in these
		charts from the quantitative graph estimates of
		\cite[Theorem~1.5 in the preprint]{Fall}. We explain the localization,
		since a leaf need only be a graph in the chosen direction near the target.
		
		Translate the center to zero, rotate and dilate by a fixed factor so that
		the phase $\mathcal E$ in $B^{6}_{4}\times(-H,H)$ lies below the graph
		of a smooth function $u$, with $u(0)=0$, $|\nabla u|\le D$ and $H>4D+2$.
		This is possible by choosing the horizontal radius sufficiently small
		relative to the uniform chart height. Multiply $u$ by a smooth cutoff
		supported in $B^{6}_{4}$ and equal to one on $B^{6}_{3}$, and write
		$F=\{(x,t):t<u(x)\}$ for the resulting global subgraph. For
		$|x|<2$, $|q|\le 2D+1$ put
		\[
		\Psi(x,q)=2\int_{\R^7}
		\frac{\chi_{\mathcal E}(Y)-\chi_F(Y)}{|(x,q)-Y|^{7+s}}\,dY .
		\]
		The integrand vanishes for $|Y-(x,q)|<1$. In particular, for each
		multi-index $\ell$,
		\[
		|D^\ell\Psi|\le C_{\ell,s}\int_1^\infty t^{-1-s-|\ell|}\,dt
		=\frac{C_{\ell,s}}{s+|\ell|}.
		\]
		Stationarity of $\mathcal E$ therefore gives
		$H_s[F](x,u(x))=\Psi(x,u(x))=:f(x)$. With
		$\varsigma=(1+s)/2$ and $N=6$, the kernel exponent in
		\cite[(1.13)--(1.19)]{Fall} is $N+2\varsigma=7+s$.
		Indeed, integrating along the vertical lines yields
		\[
		2\,\PV\int_{\R^6}
		\frac{\displaystyle\int_0^{(u(x)-u(y))/|x-y|}
			(1+\tau^2)^{-(7+s)/2}\,d\tau}{|x-y|^{6+s}}\,dy=f(x).
		\]
		For each smooth graph the tangent half-space cancels on symmetric
		truncations and the local remainder is bounded radially by
		$C_u t^{-s}\,dt$. Testing and antisymmetrizing therefore gives the
		weak equation required in that theorem. No uniform second derivative
		bound has been used here.
		
		Both $u$ and $f$ have uniformly bounded Lipschitz norms in $B^{6}_{2}$.
		Part~(i) of the theorem gives a uniform $C^{2,\theta}$ bound in $B^{6}_{1}$
		for $0<\theta<s$. Fix $\theta<\min\{s,1-s\}$.
		If $u$ has a uniform $C^{k,\theta}$ bound on a disk, so does
		$f=\Psi(\cdot,u)$ by the chain rule. Part~(ii), applied on smaller
		disks, gives $C^{k+1,s+\theta}$ bounds because
		$2\varsigma+\theta=1+s+\theta<2$. For a disk of radius $2a$
		centered at $x_0$, the rescaled graph
		$[u(x_0+a x)-u(x_0)]/a$ has right hand side $a^s f(x_0+a x)$.
		Thus the constants remain uniform over the leaves at every fixed
		step. Iteration and restriction to $z'=0$, $x=r\sigma$ bound every
		derivative of $h_\lambda$ on compact intervals of positive radii.
		
		Compactness in\nobreakspace \begin{math} C^{k} \end{math} and uniform convergence of~the heights
		identify every subsequential limit with~the cone. The~single radial\nobreakspace graph on~the larger
		annulus ensures multiplicity one. This~proves smooth convergence on compact annuli.
	\end{proof}
	
	\begin{proposition}[Curvature under a deformation]\label{prop:4-variation}
		Let $0<s<1$ and $N\ge2$. In $\R^N$, let $S_t=\partial E_t$ be a smooth family of
		properly embedded boundaries with velocity $V_t$, exterior normal $\nu_t$
		and a smooth target $P_t\in S_t$. Assume on a compact interval about zero that
		\begin{equation*}
			\lim_{R \longrightarrow \infty} \sup_{t} \int_{S_{t} \cap \{|Q - P_{t}| > R\}}
			\frac{|\dot P_{t}|+|V_{t}(Q)|}{|Q - P_{t}|^{N + s}} \, d \sigma_{t}(Q) = 0.
		\end{equation*}
		Writing $S=S_0$, $P=P_0$, $V=V_0$ and $\nu=\nu_0$, we have
		\begin{equation*}
			\left.\frac{d}{dt}H_{s}[E_{t}](P_{t}) \right|_{t = 0}
			= 2 \PV \int_{S} \frac{(\dot P_{0} - V(Q)) \cdot \nu(Q)}{|P - Q|^{N + s}} \, d \sigma(Q).
		\end{equation*}
		In particular, if $V=f\nu$ and $\dot P_0=V(P)$, this derivative equals
		$-2J_S f(P)$, with kernel exponent $N+s$.
		The formula also holds for families smooth off
		$A=\{0\}\times\R^{N-7}\subset\R^7\times\R^{N-7}$, $N=7,8$,
		with regular targets off $A$. In this case integrate over the regular
		part and assume that on each compact set $K$ the velocities are bounded
		near $A$ and, uniformly in $t$,
		\[
		\mathcal H^{N-1}(S_t\cap K\cap\{\operatorname{dist}(Q,A)<h\})
		\le C_K h^6\quad(0<h<1).
		\]
		For the local assertion, fix a uniformly regular $C^2$ chart $X$ with
		target $X(0)$ and a smooth spatial cutoff supported in the chart
		neighborhood, equal to one around the target and meeting only one sheet.
		Let $H_{\rm loc}(f)$ be the curvature integral with this cutoff for the
		perturbed chart $X+f$, evaluated at $(X+f)(0)$, with the same choice of
		interior side. For small $f$ in $C^2$, this functional is smooth
		in $f$, and for each integer $j\ge 1$,
		\[
		|D^jH_{\rm loc}(f)[g_1,\ldots,g_j]|
		\le C_j\prod_{i=1}^j\|g_i\|_{C^2}.
		\]
		Here regularity means uniform upper bounds on the chart norm and a
		positive lower bound on the least singular value of $DX$, on a disk
		small enough for a common graph representation. The constants may also
		depend on the cutoff and the distance from the target to its transition
		region. A dilation by $L$ multiplies the estimates in scaled variables
		by $L^{-s}$. If reflection in the target height preserves the phase and
		the cutoff and transforms $g$ into $-g$, then $DH_{\rm loc}(0)g=0$.
	\end{proposition}
	\begin{proof}
		Choose a smooth
		radial\nobreakspace kernel\nobreakspace \begin{math} K \end{math} equal to\nobreakspace \begin{math} r^{-N - s} \end{math} on
		\begin{math} 2 \epsilon \le r \le R \end{math} and vanishing
		on\nobreakspace \begin{math} r \le \epsilon \end{math} and\nobreakspace \begin{math} r \ge 2R \end{math}, with
		\begin{math} \lvert K \rvert + r \lvert K' \rvert \le Cr^{-N - s} \end{math}.
		Put $K_t(Q)=K(|Q-P_t|)$ and $D_t=1-2\chi_{E_t}$.
		In the smooth case take $\xi_h=1$. In the case with singular set $A$,
		use a fixed spatial cutoff $\xi_h$ equal to zero within distance $h$
		of $A$ and one beyond $2h$, with $|\nabla\xi_h|\le C/h$.
		The transport formula off $A$, followed by integration by parts in
		the moving kernel, gives
		\begin{align*}
			\frac{d}{dt}\int D_t\xi_h K_t\,dQ
			&=-2\int_{S_t}\xi_hK_t V_t\cdot\nu_t\,d\sigma_t
			-\int D_t\xi_h\dot P_t\cdot\nabla K_t\,dQ\\
			&=2\int_{S_t}\xi_hK_t(\dot P_t-V_t)\cdot\nu_t\,d\sigma_t
			+\int D_tK_t\dot P_t\cdot\nabla\xi_h\,dQ .
		\end{align*}
		For fixed $\epsilon,R$ the kernels are bounded and supported in a common
		compact set. There the $2h$-tube has volume $O(h^7)$. Thus the last
		term is $O(h^{-1}h^7)=O(h^6)$ and removing the cutoff in the
		surface integral costs $O(h^6)$ by hypothesis. The errors are uniform
		in $t$, so integration in $t$ and passage to the limit give the
		identity for $K$ also in this case.
		
		At\nobreakspace infinity the~omitted curvature is\nobreakspace \begin{math} O(R^{-s}) \end{math} and~the omitted
		derivative tends uniformly to\nobreakspace zero by hypothesis. Near~the target
		write\nobreakspace \begin{math} Q - P = (w, l(w)) \end{math} in tangent coordinates,
		with\nobreakspace \begin{math} l = O(|w|^{2}) \end{math}
		and\nobreakspace \begin{math} Dl = O(\lvert w \rvert ) \end{math}. Subtraction of~the tangent halfspace
		bounds the~curvature error by \begin{math} C \int_{0}^{2 \epsilon}r^{-s} \, dr \end{math}.
		For~the derivative we use \begin{math} (\dot P_{0} - V(P)) \cdot \nu(P) = 0 \end{math} and
		\begin{math} |Q - P| = |w| + O(|w|^{3}) \end{math} to~obtain, for\nobreakspace some linear
		form\nobreakspace \begin{math} L \end{math},
		\begin{equation*}
			(\dot P_{0} - V(Q)) \cdot \nu(Q) \, K(|Q - P|) \, d \sigma(Q)
			= \bigl[L(w)K(|w|) + O(|w|^{2 - N - s}) \bigr]dw .
		\end{equation*}
		The first\nobreakspace term is odd, and~the second satisfies the\nobreakspace same integrable bound. The~ambient ball
		cutoff differs from~the tangent cutoff in a~shell of thickness
		\begin{math} O(\epsilon^{3}) \end{math}, contributing
		\begin{math} O(\epsilon^{2 - s}) \end{math}. These~estimates are uniform on compact smooth
		families, so we can pass to~the limit in~the fundamental theorem of calculus to~obtain
		the~formula.
		For normal velocity the numerator in the derivative is
		$f(P)\nu(P)\cdot\nu(Q)-f(Q)$, giving the stated sign.
		
		\textit{Local differentiation in a surface chart.} We use the exterior-minus-interior
		convention. In ambient dimension\nobreakspace \begin{math} N \end{math}
		put\nobreakspace \begin{math} d = N + s \end{math}. In a~unit chart
		let\nobreakspace \begin{math} X_{f} = X + f \end{math} parametrize
		\begin{math} \partial E_{f} \end{math} with target
		\begin{math} P_{f} = X_{f}(0) \end{math}, where\nobreakspace \begin{math} f \end{math} is
		a~small\nobreakspace \begin{math} C^{2} \end{math} vector field in~the chart variables and~the interior
		side varies continuously with\nobreakspace \begin{math} f \end{math}. We assume uniform
		\begin{math} C^{2} \end{math} bounds on\nobreakspace \begin{math} X \end{math} and a~uniform positive
		lower\nobreakspace bound for~the least singular value of\nobreakspace \begin{math} DX \end{math}. On~a sufficiently
		small chart the~chord lengths are comparable to parameter distances, also
		for\nobreakspace \begin{math} X_{f} \end{math}. Choose
		\begin{math} \chi_{0} \in C_{c}^{\infty} \end{math} supported in~this neighborhood with
		support meeting only this~sheet. Require it to~be one on a~ball containing all targets
		in~its interior. Set \begin{math} D_{f} = 1 - 2\chi_{E_{f}} \end{math} and
		\begin{equation*}
			H_{\rm loc}(f) = \PV \int_{\R^{N}}D_{f}(Y)\chi_{0}(Y)|Y - P_{f}|^{-d} \, dY,
			\qquad F_{f}(Y) = (Y - P_{f})|Y - P_{f}|^{-d}.
		\end{equation*}
		We have \begin{math} \operatorname{div} F_{f} = -s|Y - P_{f}|^{-d} \end{math}. Apply
		the~divergence theorem in each\nobreakspace phase outside \begin{math} B_{\epsilon}(P_{f}) \end{math}
		and take the~limit to~find
		\begin{align*}
			sH_{\rm loc}(f)
			= {} &2 \int_{\partial E_{f}}\chi_{0}(Y) F_{f}(Y) \cdot \nu_{f}(Y) \, d \sigma_{f}(Y)\\
			&+\int_{\R^{N}} D_{f}(Y) \nabla \chi_{0}(Y) \cdot F_{f}(Y) \, dY .
		\end{align*}
		The~weights \begin{math} -1, 1 \end{math} act on opposite boundary normals. Division by~the
		negative coefficient in~the divergence gives the factor\nobreakspace \begin{math} 2 \end{math} for~the
		exterior normal\nobreakspace \begin{math} \nu_{f} \end{math}. On~the inner sphere reflection cancels
		the~signed integral of~the tangent halfspace. The~graph height in tangent coordinates
		is\nobreakspace \begin{math} O(\epsilon^{2}) \end{math}, leaving exceptional directions of spherical
		measure \begin{math} O(\epsilon) \end{math}. Thus the~inner sphere contributes an~error of
		at\nobreakspace most
		\begin{math} C \epsilon^{N - 1} \epsilon^{1 - d} \epsilon = C \epsilon^{1 - s} \end{math}.
		Subtracting the\nobreakspace same halfspace bounds the~omitted volume integral by
		\begin{math} C \int_{0}^{\epsilon} u^{-s} \, du \end{math}.
		
		To differentiate the~surface integral, write
		\begin{math} w = \ell \omega \in \R^{N - 1} \end{math} and
		\begin{math} \nu_{f} \, d \sigma_{f} = n_{f}(w) \, dw \end{math}, where~the entries
		of\nobreakspace \begin{math} n_{f} \end{math} are signed minors of\nobreakspace \begin{math} DX_{f} \end{math}.
		The~identities
		\begin{align*}
			X_{f}(w) - P_{f} &= \ell A_{f}, \qquad
			A_{f} = \int_{0}^{1} DX_{f}(tw) \omega \, dt,\\
			X_{f}(w) - P_{f} - DX_{f}(w)w &= \ell^{2} B_{f}, \qquad
			B_{f} = -\int_{0}^{1} tD^{2}X_{f}(tw)[\omega, \omega] \, dt
		\end{align*}
		follow by integrating along~the ray. Since\nobreakspace \begin{math} DX_{f}(w)w \end{math} is tangent
		for\nobreakspace each\nobreakspace \begin{math} f \end{math}, its~scalar product
		with\nobreakspace \begin{math} n_{f}(w) \end{math} is already zero before differentiation. Including the
		area\nobreakspace element, the~surface integrand becomes
		\begin{equation*}
			\ell^{-s}\chi_{0}(X_{f}(w)) \, B_{f} \cdot n_{f}(w) \, |A_{f}|^{-d} \, d \ell \, d \omega .
		\end{equation*}
		We have\nobreakspace \begin{math} \lvert A_{f} \rvert \asymp 1 \end{math}. The~maps
		\begin{math} A_{f}, B_{f} \end{math} are affine in\nobreakspace \begin{math} f \end{math} with
		derivatives in~the direction\nobreakspace \begin{math} g \end{math} bounded
		by\nobreakspace \begin{math} C\|g\|_{C^{2}} \end{math}. At\nobreakspace \begin{math} a \ne 0 \end{math} the first\nobreakspace two
		derivatives of\nobreakspace \begin{math} K(a) = |a|^{-d} \end{math} are
		\begin{align*}
			DK(a)b &= -d|a|^{-d - 2}a \cdot b,\\
			D^{2}K(a)[b, c] &= d(d + 2)|a|^{-d - 4}(a \cdot b)(a \cdot c)
			-d|a|^{-d - 2}b \cdot c .
		\end{align*}
		Evaluate the~kernel derivatives at\nobreakspace \begin{math} A_{f} \end{math}.
		Since\nobreakspace \begin{math} n_{f} \end{math} is polynomial in~the derivatives of~the
		parametrization, the product\nobreakspace rule bounds the first\nobreakspace derivative of~the density by
		\begin{math} C \ell^{-s}\|g\|_{C^{2}} \end{math} and~the mixed derivative by
		\begin{math} C \ell^{-s}\|g\|_{C^{2}}\|k\|_{C^{2}} \end{math}. Both~bounds are integrable
		for\nobreakspace \begin{math} 0 < s < 1 \end{math}.
		
		For~the volume integral containing \begin{math} \nabla \chi_{0} \end{math}, pass to~graph
		coordinates\nobreakspace \begin{math} X(w) = (w, l(w)) \end{math} by a~rotation and~a reparametrization
		independent of\nobreakspace \begin{math} f \end{math}. Near~the sheet extend
		\begin{math} f(w) \end{math} constantly in~the last\nobreakspace coordinate, then multiply the~extension
		by a~smooth~cutoff supported in~the chart and equal to\nobreakspace one near~the portion under
		consideration. The~resulting field\nobreakspace \begin{math} \widetilde{f} \end{math} satisfies
		\begin{math} \|\widetilde{f}\|_{C^{1}} \le C\|f\|_{C^{1}} \end{math}. By~the contraction
		principle and~the inverse function theorem, the~map
		\begin{math} T_{f}(Y) = Y + \widetilde{f}(Y) \end{math} is~a diffeomorphism for
		small\nobreakspace \begin{math} f \end{math}. It carries the~reference phase
		to\nobreakspace \begin{math} E_{f} \end{math} on~the support of\nobreakspace \begin{math} \nabla \chi_{0} \end{math}.
		In~these variables the~sign is fixed
		and\nobreakspace \begin{math} \lvert T_{f}(Y) - P_{f} \rvert \end{math} stays bounded away from\nobreakspace zero
		wherever a~cutoff derivative occurs. On a~fixed~compact set, the~kernel formulas and~the
		polynomial expression for\nobreakspace \begin{math} \det DT_{f} \end{math} bound the~first and mixed
		derivatives of~the integrand by\nobreakspace \begin{math} C\|g\|_{C^{1}} \end{math} and
		\begin{math} C\|g\|_{C^{1}}\|k\|_{C^{1}} \end{math}, respectively.
		
		More generally, for fixed $j\ge 1$ the derivatives of order at most
		$j$ of $a\mapsto |a|^{-d}$ are bounded on the compact annulus
		containing every $A_f$. Each differentiation of the surface density
		hits a smooth factor with affine argument or a minor of $DX_f$.
		Each direction occurs once. For the surface and the pulled back
		volume densities $I_1,I_2$, respectively, this gives
		\[
		|D^j I_1[g_1,\ldots,g_j]|\le C_j\ell^{-s}\prod_i\|g_i\|_{C^2},
		\qquad
		|D^j I_2[g_1,\ldots,g_j]|\le C_j\prod_i\|g_i\|_{C^1}.
		\]
		The latter bound has fixed compact support and
		$\int_0^1\ell^{-s}d\ell=(1-s)^{-1}$. Dominated convergence at
		each order and the bound one order higher give the asserted
		continuous Fr\'echet derivatives.
		Under dilation by\nobreakspace \begin{math} L \end{math} the volume\nobreakspace element and kernel together
		contribute \begin{math} L^{N} L^{-N - s} \end{math}. If reflection in~the target height
		preserves the~reference phase and cutoff while taking\nobreakspace \begin{math} g \end{math}
		to\nobreakspace \begin{math} -g \end{math}, then
		\begin{math} H_{\rm loc}(\theta g) = H_{\rm loc}(-\theta g) \end{math}. Hence the
		first\nobreakspace derivative at\nobreakspace zero vanishes.
	\end{proof}
	
	\begin{lemma}\label{lem:4-1}
		Let\nobreakspace \begin{math} E \end{math} be~the cap of \textbf{Proposition~\ref{prop:4-3}}, with
		boundary \begin{math} S \end{math}, outward unit\nobreakspace normal\nobreakspace \begin{math} \nu \end{math} and
		area\nobreakspace measure \begin{math} d \sigma \end{math}. The~inward dilation speed
		\begin{math} v(P) = -P \cdot \nu(P) \end{math} is strictly positive and satisfies
		\begin{equation*}
			J_{S} v(P) = 0, \qquad J_{S} f(P) = \PV \int_{S}
			\frac{f(Q) - (\nu(P) \cdot \nu(Q))f(P)}{|Q - P|^{7 + s}} \, d \sigma(Q).
		\end{equation*}
		More generally, \begin{math} J_{S}(P \cdot \nu) = 0 \end{math} holds for~either choice
		of~normal on~any smooth properly embedded stationary boundary
		\begin{math} S \subset \R^{7} \end{math} satisfying
		\begin{math} \mathcal{H}^{6}(S \cap B_{R}) \le CR^{6} \end{math} for
		large\nobreakspace \begin{math} R \end{math}.
	\end{lemma}
	\begin{proof}
		Since\nobreakspace \begin{math} h(r)/r \end{math} is nonincreasing,
		\begin{math} h - rh' = -r^{2}(h/r)' \ge 0 \end{math} for\nobreakspace \begin{math} r > 0 \end{math}. At
		\begin{math} P = (r \sigma, h(r) \tau) \end{math}, smoothness at~the tip
		and\nobreakspace \begin{math} h(0) = 1 \end{math} imply
		\begin{equation*}
			\nu = \frac{(h'\sigma, -\tau)}{\sqrt{1 + h'^{2}}}, \qquad
			v = \frac{h - rh'}{\sqrt{1 + h'^{2}}} \ge 0, \qquad v(0, \tau) = 1 .
		\end{equation*}
		We use \textbf{Proposition~\ref{prop:4-variation}} with a target
		whose tangential velocity has been cancelled.
		
		We now assume that\nobreakspace \begin{math} S = \partial E \end{math} is stationary and satisfies
		the~above area\nobreakspace bound. We choose a~smooth~curve \begin{math} Q_{t} \in S \end{math}
		with\nobreakspace \begin{math} Q_{0} = P \end{math}, \begin{math} \dot Q_{0} = -P^\top \end{math},
		where\nobreakspace \begin{math} P^\top \end{math} is~the tangential projection
		of\nobreakspace \begin{math} P \end{math}. We take\nobreakspace \begin{math} E_{t} = (1 + t)E \end{math}
		and\nobreakspace \begin{math} P_{t} = (1 + t)Q_{t} \end{math}. Then we have
		\begin{equation*}
			H_{s}[E_{t}](P_{t}) = (1 + t)^{-s}H_{s}[E](Q_{t}) = 0, \qquad
			V(Q) = Q, \quad \dot P_{0} = (P \cdot \nu(P)) \nu(P).
		\end{equation*}
		Area growth and~the linear velocity bound control the~tail by
		\begin{math} C \sum_{k \ge 0}(2^{k}R)^{-s} \end{math}. Differentiation gives
		\begin{math} J_{S}(P \cdot \nu) = 0 \end{math}. The\nobreakspace same identity holds for~the opposite
		normal.
		
		Smooth convergence on rescaled annuli gives the~required area\nobreakspace bound for~the minimizing cap.
		To~prove strict positivity, suppose\nobreakspace \begin{math} v(P) = 0 \end{math}.
		Then\nobreakspace \begin{math} \nabla_{S}v(P) = 0 \end{math}
		and\nobreakspace \begin{math} v(Q) = O(|Q - P|^{2}) \end{math} near\nobreakspace \begin{math} P \end{math}.
		The~integral
		\begin{equation*}
			0 = J_{S}v(P) = \int_{S} v(Q)|Q - P|^{-7 - s} \, d \sigma(Q)
		\end{equation*}
		is absolutely convergent and strictly positive since\nobreakspace \begin{math} v = 1 \end{math} at~the
		tip. This contradicts the Jacobi\nobreakspace equation. Hence we must have\nobreakspace \begin{math} v > 0 \end{math}
		everywhere.
	\end{proof}
	
	\begin{lemma}\label{lem:4-2}
		In\nobreakspace either chamber of slope\nobreakspace \begin{math} c \end{math}, suppose
		\begin{math} E = \{\lvert z \rvert > h(\lvert x \rvert )\} \end{math} and
		\begin{math} G = \{\lvert z \rvert > g(\lvert x \rvert )\} \end{math} have smooth positive
		radial profiles with\nobreakspace \begin{math} h(0) = g(0) = 1 \end{math},
		\begin{math} h(r) > cr \end{math}, \begin{math} H_{s}[E] = 0 \end{math}
		and\nobreakspace \begin{math} H_{s}[G] < 0 \end{math} on~their respective boundaries.
		For\nobreakspace \begin{math} \eta > 0 \end{math} and\nobreakspace \begin{math} a \ge 0 \end{math}, set
		\begin{math} w(r) = (1 + r)^{-\eta}(\log (2 + r))^{a} \end{math}. If
		\begin{math} g(r) - cr \ge d \, w(r) \end{math} for\nobreakspace some \begin{math} d > 0 \end{math},
		then
		\begin{equation*}
			\limsup_{r \longrightarrow \infty} \frac{h(r) - cr}{w(r)} > 0 .
		\end{equation*}
		In\nobreakspace particular, the~above conclusion holds with\nobreakspace \begin{math} a = 0 \end{math} for~the cap of
		Proposition~\ref{prop:4-3} and a signed comparison profile of lower separation
		exponent $\eta$ in Definition~\ref{def:4-1}.
	\end{lemma}
	\begin{proof}
		If~the conclusion fails, positivity implies\nobreakspace \begin{math} h(r) - cr = o(w(r)) \end{math}.
		Write \begin{math} g_{\lambda}(r) = \lambda g(r/\lambda) \end{math} for~the dilated
		profiles, where\nobreakspace \begin{math} \lambda > 0 \end{math}.
		For\nobreakspace \begin{math} \lambda \ge 1 \end{math}, the~inequality
		\begin{math} \log (2 + r) \le \log (2 + r/\lambda) + \log \lambda \end{math} gives
		\begin{equation*}
			g_{\lambda}(r) - cr = \lambda[g(r/\lambda) - cr/\lambda]
			\ge \frac{d \lambda}{(1 + \log \lambda/\log 2)^{a}} \, w(r).
		\end{equation*}
		The coefficient on~the right-hand side tends to\nobreakspace infinity. By continuity and~the assumed
		limit, however, \begin{math} (h(r) - cr)/w(r) \end{math} is bounded. Hence
		\begin{math} g_{\lambda} \ge h \end{math} for large\nobreakspace \begin{math} \lambda \end{math}. By
		continuity this~ordering holds at~the infimum \begin{math} \lambda_{0} \end{math} of~all
		such scales, and\nobreakspace \begin{math} \lambda_{0} \ge 1 \end{math} by~the heights at\nobreakspace zero. On
		\begin{math} [\lambda_{0}/2, \lambda_{0}] \end{math},
		\begin{math} w(r/\lambda) \ge Cw(r) \end{math} uniformly in\nobreakspace \begin{math} r \end{math}, by
		the~same~estimate for\nobreakspace \begin{math} \lambda \ge 1 \end{math} and
		\begin{math} 1 + r/\lambda \le 2(1 + r) \end{math}
		for\nobreakspace \begin{math} \lambda \le 1 \end{math}. The~ordering is then strict for\nobreakspace all sufficiently
		large\nobreakspace \begin{math} r \end{math}, uniformly on~this interval of~scales. By compactness, the
		two profiles must touch at a~finite~radius when~the scale
		is\nobreakspace \begin{math} \lambda_{0} \end{math}. Otherwise, we could decrease the~scale,
		contradicting the~definition of~the infimum.
		
		Let\nobreakspace \begin{math} P \end{math} be a~point of contact. The~ordering of~the profiles gives
		\begin{math} D = \lambda_{0}G \subset E \end{math}. We substitute
		\begin{math} Y = \lambda_{0}Y^{\prime} \end{math} in~the truncated curvature
		of\nobreakspace \begin{math} D \end{math}, subtract the~truncated curvatures and pass to~the limit by
		monotone convergence applied to~the difference. This~gives
		\begin{equation*}
			0 > \lambda_{0}^{-s}H_{s}[G](P/\lambda_{0})
			= H_{s}[D](P) - H_{s}[E](P)
			= 2 \int_{E \setminus D}|Y - P|^{-7 - s} \, dY \ge 0 ,
		\end{equation*}
		which is~a contradiction.
	\end{proof}
	
	\medskip\noindent\hypertarget{anchor:4-1}{\emph{Meridian coordinates and area.}}
	For~later use, we write
	\begin{math} S = \{(t \sigma, h(t) \tau):t \ge 0, \ (\sigma, \tau) \in S^{m - 1} \times S^{n - 1}\} \end{math},
	\begin{math} h(0) = 1 \end{math}, and let\nobreakspace \begin{math} c \end{math} denote the~cone slope.
	For\nobreakspace \begin{math} 0 < u < v \end{math}, the two monotonicity properties give
	\begin{equation*}
		0 \le h(v) - h(u) \le (h(u)/u)(v - u).
	\end{equation*}
	In\nobreakspace particular, the~smooth meridian has~no vertical tangent at positive radius
	and\nobreakspace \begin{math} h' \ge 0 \end{math}. Its coordinates parallel and perpendicular to~the
	cone\nobreakspace ray and~its distance from the\nobreakspace origin are
	\begin{equation*}
		(\ell, b_{\perp}) = \frac{(t + ch, \ h - ct)}{\sqrt{1 + c^{2}}}, \qquad
		R = \sqrt{t^{2} + h^{2}} \ge 1 .
	\end{equation*}
	At~the link point \begin{math} (\sigma, c \tau)/\sqrt{1 + c^{2}} \end{math} the~meridian
	normal is \begin{math} n = (-c \sigma, \tau)/\sqrt{1 + c^{2}} \end{math}. It is orthogonal
	to~the radial vector and satisfies
	\begin{math} \sqrt{1 + c^{2}} \, n \cdot (v, w) = -c \sigma \cdot v + \tau \cdot w = 0 \end{math}
	whenever\nobreakspace \begin{math} v \perp \sigma \end{math} and\nobreakspace \begin{math} w \perp \tau \end{math}.
	Hence \begin{math} b_{\perp} \end{math} measures displacement along~the normal to~the full
	cone. Since \begin{math} \ell' = (1 + ch')/\sqrt{1 + c^{2}} > 0 \end{math},
	\begin{math} R' = (t + hh')/R > 0 \end{math} for\nobreakspace \begin{math} t > 0 \end{math}, and
	\begin{math} R, \ell \longrightarrow \infty \end{math}, the~core is compact and~the end is
	a~single normal\nobreakspace graph. The~three mutually orthogonal tangent factors of~the parametrization
	have lengths \begin{math} \sqrt{1 + (h')^{2}}, t, h(t) \end{math}, with multiplicities
	\begin{math} 1, m - 1, n - 1 \end{math}. The~orbit at\nobreakspace \begin{math} t = 0 \end{math} has
	dimension\nobreakspace \begin{math} n - 1 < 6 \end{math} and contributes zero area.
	For\nobreakspace \begin{math} R(t_{T}) = T \ge 1 \end{math} and
	\begin{math} c_{mn} = |S^{m - 1}||S^{n - 1}| \end{math}, we then have
	\begin{align*}
		\mathcal{H}^{6}(S \cap B_{T})
		&= c_{mn} \int_{0}^{t_{T}} t^{m - 1}h^{n - 1} \sqrt{1 + (h')^{2}} \, dt\\
		&\le c_{mn}T^{5}[t_{T} + h(t_{T}) - h(0)] \le 2c_{mn}T^{6} .
	\end{align*}
	
	\section{The complex radial coefficient and the stationary end}\label{sec:5-1}
	We study the~asymptotic behavior of a~stationary end in~the
	variable\nobreakspace \begin{math} t = \log \lvert X \rvert \end{math}, in~which dilations act by
	translation. The~poles of~the reciprocal Jacobi\nobreakspace symbol determine the first\nobreakspace two terms in~the
	expansion of~the end. At~the critical\nobreakspace order the two simple poles coalesce into a~double
	pole.
	
	\begin{proposition}\label{prop:5-1}
		For \begin{math} 0 < s \le \sigma_{4, 3} \end{math},
		let\nobreakspace \begin{math} Q = (7 + s)/2 \end{math}, \begin{math} \mu = (5 - s)/2 \end{math},
		\begin{math} \Delta_{s} = -c_{s}(\mu) \end{math}, \begin{math} \ell_{j} = Q + 2j \end{math}
		and \begin{math} P(\kappa) = -2c_{s}(\kappa - 1) \end{math}. The~radial coefficient of
		\textbf{Proposition~\ref{prop:3-1}} extends holomorphically
		to\nobreakspace \begin{math} -1 - s < \Re \eta < 6 \end{math}.
		For\nobreakspace \begin{math} \lvert \Re z \rvert < Q \end{math}, we have
		\begin{equation*}
			c_{s}(\mu - z) = -\Delta_{s} +
			2 \sum_{j \ge 0} \frac{a_{j} z^{2}}{\ell_{j}(\ell_{j}^{2} - z^{2})}, \qquad
			a_{j} \ge 0, \quad a_{0} > 0, \quad \sum_{j \ge 0}a_{j}/\ell_{j}^{3} < \infty.
		\end{equation*}
		The~only zeros in~the strip are~the simple real roots
		\begin{math} \gamma, \gamma_{+} = 5 - s - \gamma \end{math}
		for\nobreakspace \begin{math} s < \sigma_{4, 3} \end{math} and~the double\nobreakspace root
		\begin{math} \gamma = \gamma_{+} = \mu \end{math}
		for\nobreakspace \begin{math} s = \sigma_{4, 3} \end{math}. Uniformly
		for\nobreakspace \begin{math} \varrho \end{math} in~any compact subinterval
		of\nobreakspace \begin{math} (-s, 7) \end{math}, as
		\begin{math} \lvert \tau \rvert \longrightarrow \infty \end{math} we have
		\begin{equation*}
			P(\varrho + i \tau) = d_{s}|\tau|^{1 + s} + O(1 + |\tau|^{s}), \qquad d_{s} > 0.
		\end{equation*}
		If~the interval contains neither \begin{math} 1 + \gamma \end{math} nor
		\begin{math} 1 + \gamma_{+} \end{math}, then
		\begin{math} \lvert 1/P(\varrho + i \tau) \rvert \le C(1 + \lvert \tau \rvert )^{-1 - s} \end{math}
		for\nobreakspace every real \begin{math} \tau \end{math}.
	\end{proposition}
	\begin{proof}
		By \textbf{Propositions~\ref{prop:2-1}} and~\textbf{\ref{prop:3-1}},
		\begin{math} \Delta_{s} = L_{s}G_{s} \end{math} is positive below the~threshold and
		vanishes at~the threshold. The~link \begin{math} \Lambda = \Sigma_{s} \cap S^{6} \end{math}
		is a~product of~round spheres. Denote its area\nobreakspace measure by\nobreakspace \begin{math} dS \end{math}
		and~its area by\nobreakspace \begin{math} L \end{math}. For\nobreakspace \begin{math} \xi \in \Lambda \end{math},
		define
		\begin{equation*}
			k(t) = k_{s}(t) = \int_\Lambda[2(\cosh t - \xi \cdot \omega)]^{-Q} \, dS(\omega),
			\qquad t \ne 0 .
		\end{equation*}
		Rotations of~the two\nobreakspace factors act transitively on~the link, so \begin{math} k \end{math} is
		independent of\nobreakspace \begin{math} \xi \end{math}. It is even in\nobreakspace \begin{math} t \end{math} and
		satisfies \begin{math} k(t) = O(e^{-Q \lvert t \rvert }) \end{math}
		for\nobreakspace \begin{math} \lvert t \rvert \ge 1 \end{math}.
		
		Choose local\nobreakspace coordinates\nobreakspace \begin{math} w \in \R^{5} \end{math} centered
		at\nobreakspace \begin{math} \xi \end{math} with orthonormal coordinate vectors at~that point. By
		\begin{math} 2(1 - \xi \cdot \omega) = |\xi - \omega|^{2} \end{math}, the denominator
		before raising to a~power is \begin{math} t^{2} + |w|^{2} + O(t^{4} + |w|^{3}) \end{math},
		and~the area\nobreakspace element is \begin{math} dS = (1 + O(\lvert w \rvert )) \, dw \end{math}. On
		a~fixed small chart the denominator is comparable
		to\nobreakspace \begin{math} t^{2} + |w|^{2} \end{math}. The mean\nobreakspace value theorem bounds the~difference
		between the~local integrand and~its quadratic approximation by
		\begin{math} C(|t|+|w|)(t^{2} + |w|^{2})^{-Q} \end{math}. The substitution
		\begin{math} w = \lvert t \rvert y \end{math} gives an~integrated error
		of\nobreakspace \begin{math} O(|t|^{6 - 2Q}) \end{math} since\nobreakspace \begin{math} 2Q > 6 \end{math}. The
		contributions from~the rest of~the link and from~the model integral outside the~chart
		are~both \begin{math} O(1) \end{math}. Thus
		\begin{equation*}
			k(t) = K_{0}|t|^{-2 - s} + O(|t|^{-1 - s}), \qquad
			K_{0} = \int_{\R^{5}}(1 + |y|^{2})^{-Q} \, dy > 0.
		\end{equation*}
		
		The~real interval\nobreakspace \begin{math} \lvert z \rvert < Q \end{math} corresponds
		to\nobreakspace \begin{math} -1 - s < \mu - z < 6 \end{math}. On~this interval the~paired
		formula\nobreakspace \eqref{eqn:3-1} of \textbf{Proposition~\ref{prop:3-1}} for
		\begin{math} 0 < s \le \sigma_{4, 3} \end{math} reads
		\begin{equation*}
			c_{s}(\mu - z) = -\Delta_{s} + 2 \int_{0}^{\infty}(\cosh(zt) - 1)k(t) \, dt .
		\end{equation*}
		The\nobreakspace same integral is holomorphic in~the strip
		\begin{math} \lvert \Re z \rvert < Q \end{math}. On compact subsets the~integrand is
		uniformly \begin{math} O(t^{-s}) \end{math} near\nobreakspace zero and decays exponentially at\nobreakspace infinity.
		Since\nobreakspace \begin{math} \mu - Q = -1 - s \end{math} and\nobreakspace \begin{math} \mu + Q = 6 \end{math},
		this is~the required continuation in\nobreakspace \begin{math} \eta = \mu - z \end{math}.
		
		For\nobreakspace \begin{math} t > 0 \end{math} put\nobreakspace \begin{math} u = e^{-t} \end{math}. Removing the
		factor\nobreakspace \begin{math} u^{Q} \end{math} from~the kernel leaves the~Gegenbauer generating
		function \begin{math} (1 - 2xu + u^{2})^{-Q} \end{math} with
		\begin{math} x = \xi \cdot \omega \end{math}. Its~series converges uniformly
		for\nobreakspace \begin{math} -1 \le x \le 1 \end{math} at each\nobreakspace fixed\nobreakspace \begin{math} u < 1 \end{math}
		by~Cauchy's estimates on a~circle \begin{math} u < \lvert v \rvert < 1 \end{math}. Such
		a~circle lies inside the~disk of analyticity because both~roots
		of\nobreakspace \begin{math} 1 - 2xv + v^{2} \end{math} lie
		on\nobreakspace \begin{math} \lvert v \rvert = 1 \end{math}. For
		parameter\nobreakspace \begin{math} \lambda = 5/2 \end{math}, the~connection formula gives the
		coefficient of \begin{math} C_{n - 2h}^{(\lambda)} \end{math}
		in\nobreakspace \begin{math} C_{n}^{(Q)} \end{math} as
		\begin{equation*}
			\frac{\lambda + n - 2h}{\lambda}
			\frac{(Q)_{n - h}}{(\lambda + 1)_{n - h}}
			\frac{(Q - \lambda)_{h}}{h!}, \qquad 0 \le 2h \le n ,
		\end{equation*}
		where\nobreakspace \begin{math} (x)_{j} \end{math} denotes the~rising factorial. In\nobreakspace particular,
		\begin{math} Q > \lambda > 0 \end{math} ensures positivity of~every coefficient in~this
		expansion. See\nobreakspace \cite[equation 18.18.16]{DLMF} for~the Gegenbauer connection formula.
		
		Let\nobreakspace \begin{math} Y_{jh} \end{math} range over~an orthonormal basis of~real spherical
		harmonics of~degree \begin{math} j \end{math} on\nobreakspace \begin{math} S^{6} \end{math} with respect
		to surface measure. With \begin{math} \lambda = (7 - 2)/2 = 5/2 \end{math} the~addition
		theorem takes the~form
		\begin{equation*}
			C_{j}^{(\lambda)}(\xi \cdot \omega) = c_{j} \sum_{h} Y_{jh}(\xi)Y_{jh}(\omega),
			\qquad c_{j} > 0 .
		\end{equation*}
		Positivity of~the constant can also be read off~the diagonal. There the left\nobreakspace side is
		\begin{math} (2 \lambda)_{j}/j! > 0 \end{math}, while on~the right the sum\nobreakspace of\nobreakspace squares is
		constant by rotation invariance and integrates to~the dimension of~the space of harmonics.
		Now integrate over~the link. By transitivity the~result is independent
		of\nobreakspace \begin{math} \xi \in \Lambda \end{math}. Averaging over~the link
		in\nobreakspace \begin{math} \xi \end{math} therefore gives
		\begin{equation*}
			\int_\Lambda C_{j}^{(\lambda)}(\xi \cdot \omega) \, d \omega
			= \frac{c_{j}}{L} \sum_{h} \left(\int_\Lambda Y_{jh}(\omega) \, d \omega \right)^{2} \ge 0 .
		\end{equation*}
		The~connection coefficients are positive, and~the odd degrees drop out by antipodal
		symmetry. The constant\nobreakspace term comes from\nobreakspace \begin{math} C_{0}^{(Q)} = 1 \end{math}. We thus
		have
		\begin{equation*}
			k(t) = \sum_{j \ge 0} a_{j} e^{-\ell_{j}t}, \qquad
			\ell_{j} = Q + 2j, \quad a_{j} \ge 0, \quad a_{0} = L > 0.
		\end{equation*}
		
		Tonelli's theorem gives
		\begin{math} 2 \sum_{j} a_{j}/\ell_{j}^{3} = \int_{0}^{\infty} t^{2}k(t) \, dt < \infty \end{math}.
		For\nobreakspace \begin{math} \lvert \Re z \rvert < Q \end{math} we may therefore integrate
		the~expansion against \begin{math} \cosh(zt) - 1 \end{math}, since~the product of~its
		absolute value with\nobreakspace \begin{math} k(t) \end{math} is integrable. As
		\begin{equation*}
			\int_{0}^{\infty} e^{-\ell t}(\cosh(zt) - 1) \, dt = \frac{z^{2}}{\ell(\ell^{2} - z^{2})}
			\qquad \textnormal{for all } \ell \ge Q,
		\end{equation*}
		we have
		\begin{equation} \label{eqn:5-1}
			c_{s}(\mu - z) = M(z^{2}) - \Delta_{s}, \qquad
			M(w) = 2 \sum_{j \ge 0} \frac{a_{j} w}{\ell_{j}(\ell_{j}^{2} - w)} .
		\end{equation}
		This~series converges locally uniformly off~the poles \begin{math} \ell_{j}^{2} \end{math}.
		For\nobreakspace \begin{math} \Im w \ne 0 \end{math},
		\begin{equation*}
			\Im M(w) = 2\Im w
			\sum_{j \ge 0} \frac{a_{j}\ell_{j}}{|\ell_{j}^{2} - w|^{2}},
		\end{equation*}
		and~the sum is positive. Thus at a~zero, \begin{math} z^{2} \end{math} must be real.
		For\nobreakspace \begin{math} w < 0 \end{math} we have\nobreakspace \begin{math} M(w) < 0 \end{math}, so
		\begin{math} z \end{math} itself must be real. Below the~threshold,
		\textbf{Proposition~\ref{prop:3-1}} gives the~location and simplicity of~the roots. At~the
		threshold, \begin{math} M(w) > 0 \end{math} for\nobreakspace \begin{math} 0 < w < Q^{2} \end{math} and
		\begin{math} M'(0) = 2 \sum_{j} a_{j}/\ell_{j}^{3} > 0 \end{math}. Thus the~only zero
		is\nobreakspace \begin{math} z = 0 \end{math}, of multiplicity two.
		
		For\nobreakspace \begin{math} B = \mu + 1 - \varrho \end{math} in a~compact subset
		of\nobreakspace \begin{math} (-Q, Q) \end{math}
		and\nobreakspace \begin{math} T = \lvert \tau \rvert \ge 1 \end{math}, we have
		on\nobreakspace \begin{math} 0 < t < 1 \end{math}
		\begin{equation*}
			1 - \cosh((B - i \tau)t) = 1 - \cos (\tau t) + O(t \min (1, Tt)),
		\end{equation*}
		since \begin{math} \cosh(Bt) - 1 = O(t^{2}) \end{math} and
		\begin{math} \lvert \sinh(Bt) \sin (\tau t) \rvert \lesssim t \min (1, Tt) \end{math}. By
		\begin{math} 1 - \cos (\tau t)\lesssim \min (1, Tt) \end{math} and~the expansion
		of\nobreakspace \begin{math} k \end{math}, the~error in replacing
		\begin{math} 4[1 - \cosh((B - i \tau)t)]k(t) \end{math} by
		\begin{math} 4K_{0}(1 - \cos (\tau t))t^{-2 - s} \end{math} integrates to at\nobreakspace most
		\begin{equation*}
			C \int_{0}^{1}t^{-1 - s} \min (1, Tt) \, dt
			\le CT^{s} \int_{0}^{\infty} v^{-1 - s} \min (1, v) \, dv = O(T^{s}).
		\end{equation*}
		On\nobreakspace \begin{math} t > 1 \end{math} both~integrals are uniformly bounded
		since\nobreakspace \begin{math} k(t) = O(e^{-Qt}) \end{math}. Substituting
		\begin{math} v = Tt \end{math} in~the leading\nobreakspace term gives
		\begin{equation} \label{eqn:5-2}
			P(\varrho + i \tau) = d_{s}|\tau|^{1 + s} + O(1 + |\tau|^{s}), \qquad
			d_{s} = 4K_{0} \int_{0}^{\infty}(1 - \cos v)v^{-2 - s} \, dv > 0 .
		\end{equation}
		The~integral is finite since\nobreakspace \begin{math} 0 < s < 1 \end{math}, which proves the~uniform
		asymptotic formula. Now restrict the~real parts to a~compact set avoiding the~real zeros
		of\nobreakspace \begin{math} P \end{math}. On compact frequency intervals the~reciprocal is bounded by
		continuity and~the classification of~the zeros. At~higher frequencies the~bound follows
		from~the asymptotic formula.
	\end{proof}
	
	\begin{proposition}\label{prop:5-2}
		Let \begin{math} 0 < s \le \sigma_{4, 3} \end{math} and use the~roots
		\begin{math} \gamma, \gamma_{+} \end{math} of \textbf{Proposition~\ref{prop:5-1}}.
		In\nobreakspace either order of~the factors, suppose that a~phase is stationary outside a~ball and~its
		end is a~single \begin{math} O(4) \times O(3) \end{math}-invariant angular graph converging
		smoothly with multiplicity one to~the regular cone on rescaled annuli. Then, for~either
		choice of~the normal to~the cone, the~signed displacement \begin{math} b(r) \end{math}
		at~the cone radius\nobreakspace \begin{math} r \end{math} admits unique coefficients
		\begin{math} A, B \in \R \end{math} such\nobreakspace that
		\begin{align*}
			(r \partial_{r})^{j}[b(r) - b_{0}(r)] &= O_{j, e}(r^{-2 \gamma - 1 + e}),\\
			b_{0}(r) &= \begin{cases}
				Ar^{-\gamma} + Br^{-\gamma_{+}}, &\textnormal{if }s < \sigma_{4, 3},\\
				r^{-\mu}(A + B \log r), &\textnormal{if }s = \sigma_{4, 3},
			\end{cases}
		\end{align*}
		for\nobreakspace every sufficiently small\nobreakspace \begin{math} e > 0 \end{math} and~every integer
		\begin{math} j \ge 0 \end{math}.
		
		For~each~fixed \begin{math} 0 < s \le \sigma_{4, 3} \end{math}, the~following angular
		estimates hold independently of~the preceding assumptions on~the end. In\nobreakspace either ordering
		of~the factors, let\nobreakspace \begin{math} \theta \end{math} denote the~polar angle measured from~the
		first\nobreakspace factor and\nobreakspace \begin{math} \theta_{0} \end{math} the~stationary angle.
		Write\nobreakspace \begin{math} t = \log \lvert X \rvert \end{math} and
		let\nobreakspace \begin{math} F(u)(t) \end{math} be \begin{math} e^{st} \end{math} times the
		exterior-minus-interior curvature of
		\begin{math} \{\theta > \theta_{0} - u(\log \lvert X \rvert )\} \end{math} at a~boundary
		point of radius\nobreakspace \begin{math} e^{t} \end{math}. Set\nobreakspace \begin{math} P = DF(0) \end{math}
		and\nobreakspace \begin{math} N(u) = F(u) - Pu \end{math}. For\nobreakspace \begin{math} -s < b < 7 \end{math},
		define \begin{math} \|w\|_{H_{b}^{j}} = \|e^{bt}w\|_{H^{j}(\R)} \end{math}. For\nobreakspace every
		integer \begin{math} j \ge 0 \end{math} and every\nobreakspace compact interval of~such weights there
		are\nobreakspace \begin{math} K, C, \epsilon > 0 \end{math}, with\nobreakspace \begin{math} K \end{math} an~integer,
		such\nobreakspace that the~following estimates hold for\nobreakspace all\nobreakspace \begin{math} b \end{math} in~the interval
		and all\nobreakspace \begin{math} u \in C_{b}^{K}(\R) \end{math} with
		\begin{math} \|u\|_{C_{b}^{K}} < \epsilon \end{math}. Writing
		\begin{math} M(t) = \|u\|_{C^{K}([t - 2, t + 2])} \end{math}, we have
		\begin{align*}
			\|DF(u) - P\|_{H_{b}^{j + 1 + s} \longrightarrow H_{b}^{j}} &\le C\|u\|_{C_{b}^{K}},\\
			|\partial_{t}^{j}N(u)(t)| &\le C \left[M(t)^{2} +
			\int_{-\infty}^{-1}e^{7h}M(t + h)^{2} \, dh +
			\int_{1}^{\infty} e^{-sh}M(t + h)^{2} \, dh \right].
		\end{align*}
		Here $C_b^K$ denotes the space of functions with bounded continuous derivatives through order $K$,
		with the unweighted norm. In the estimate for $N$ alone one may assume
		only that $\|u\|_{C_b^1}$ is sufficiently small and allow the constant
		to depend on a bound for $\|u\|_{C_b^K}$. Throughout the given range
		of $s$ we have
		\begin{math} P(e^{-\zeta t}) = -2c_{s}(\zeta - 1)e^{-\zeta t} \end{math}
		for\nobreakspace \begin{math} -s < \Re \zeta < 7 \end{math}.
	\end{proposition}
	\begin{proof}
		By \textbf{Proposition~\ref{prop:2-1}}, we have
		\[0 < s \le \sigma_{4, 3} < 1/4.\]
		
		Interchanging the~factors if\nobreakspace necessary, we may take the~chamber corresponding to~larger
		polar angles. Passing to~the opposite phase reverses the~sign of~the curvature and
		preserves the~zero curvature equation. In ambient polar\nobreakspace coordinates,
		write\nobreakspace \begin{math} m + n = 7 \end{math},
		\begin{math} \omega = (\sigma, \tau) \in S^{m - 1} \times S^{n - 1} \end{math},
		\begin{math} t = \log \lvert X \rvert \end{math} and
		\begin{equation*}
			\xi(u, \omega) = (\cos (\theta_{0} - u) \sigma, \sin (\theta_{0} - u) \tau),
			\qquad L(u) = \cos^{m - 1} (\theta_{0} - u) \sin^{n - 1} (\theta_{0} - u).
		\end{equation*}
		The stationary\nobreakspace cone has angle\nobreakspace \begin{math} \theta_{0} \end{math}. For~an angular
		displacement \begin{math} u(t) \end{math} we define \begin{math} F(u)(t) \end{math} by
		evaluating the~curvature of~the outer angular phase at
		\begin{math} e^{t} \xi(u(t), \omega_{0}) \end{math} and multiplying
		by\nobreakspace \begin{math} e^{st} \end{math}. Rescaling the~annulus
		\begin{math} e^{t_{*} - 2} < \lvert X \rvert < e^{t_{*} + 2} \end{math}
		by\nobreakspace \begin{math} e^{-t_{*}} \end{math} gives the~angular displacement
		\begin{math} u(t_{*} + \cdot) \end{math} on\nobreakspace \begin{math} [-2, 2] \end{math}, including
		the~endpoints. The~cone is transverse to~the angular coordinate. Applying the~implicit
		function theorem on slightly larger annuli, where convergence is smooth, gives
		\begin{math} \partial_{t}^{k} u(t) \to 0 \end{math} for\nobreakspace every\nobreakspace \begin{math} k \end{math}
		on~the original end.
		
		\smallskip\noindent\emph{The operator on the logarithmic line.}
		Let\nobreakspace \begin{math} v \end{math} be a~smooth variation with bounded derivatives. For
		fixed\nobreakspace \begin{math} t \end{math} decompose \begin{math} v \end{math} into~its
		value\nobreakspace \begin{math} v(t) \end{math} and~the difference
		\begin{math} w(\tau) = v(\tau) - v(t) \end{math}. The~constant contributes
		\begin{math} v(t)DF(u)1 \end{math}. The~variation \begin{math} w \end{math} leaves
		the target fixed. The punctured version of Proposition~\ref{prop:4-variation}
		applies. Indeed bounded angular slopes give velocity $O(|Y|)$ and area
		$O(R^6)$ on shells of radius $R$. Summing at zero gives
		$\sum_{k\ge0}O((2^{-k}\epsilon)^6)=O(\epsilon^6)$, and the velocity
		tail is bounded by $C\sum_{k\ge0}(2^kR)^{-s}$. Only the angular
		endpoint at the source moves. In coordinates $h,\theta,\omega$ at relative
		radius\nobreakspace \begin{math} e^{h} \end{math}, the volume\nobreakspace element is
		\begin{equation*}
			e^{7h} \cos^{m - 1} \theta \, \sin^{n - 1} \theta \, dh \, d \theta \, d \omega .
		\end{equation*}
		The~lower endpoint of~the outer phase moves at~speed \begin{math} -w(t + h) \end{math}.
		Equivalently, in~the rescaled coordinates the~boundary area density is
		\begin{math} e^{6h}L(u(t + h)) \sqrt{1 + u'(t + h)^{2}} \end{math} and~the exterior
		normal\nobreakspace component of~the source velocity is
		\begin{math} e^{h} w(t + h)/\sqrt{1 + u'(t + h)^{2}} \end{math}. Indeed, in~the radial and
		increasing angular directions the~meridian tangent has
		components\nobreakspace \begin{math} (1, -u') \end{math} and~the unnormalized exterior normal has
		components\nobreakspace \begin{math} (-u', -1) \end{math}. Multiplying the~area density by~the normal
		velocity cancels the~square roots. Including the factor\nobreakspace \begin{math} -2 \end{math} in~front
		of~the phase indicator gives
		\begin{equation*}
			DF(u)v = \PV \int_{\R} K_{u}(t, h)
			[v(t) - v(t + h)] \, dh + V_{u}(t)v(t), \qquad V_{u} = DF(u)1,
		\end{equation*}
		\begin{equation*}
			K_{u}(t, h) = 2e^{7h}L(u(t + h)) \int_{S^{m - 1} \times S^{n - 1}}
			|\xi(u(t), \omega_{0}) - e^{h} \xi(u(t + h), \omega)|^{-7 - s} \, d \omega .
		\end{equation*}
		Symmetric truncation in\nobreakspace \begin{math} h \end{math} gives the\nobreakspace same principal\nobreakspace value. In~the
		local\nobreakspace coordinates\nobreakspace \begin{math} y \end{math} introduced below, the leading\nobreakspace term is
		a~multiple of\nobreakspace \begin{math} h \end{math} times a~kernel even in\nobreakspace \begin{math} h \end{math}.
		The~integral of~this odd\nobreakspace term over a~centered tangent ellipsoid vanishes with~either
		a~smaller concentric ellipsoid or a~symmetric slab removed. The~remainder is bounded by
		\begin{math} C(\lvert h \rvert + \lvert y \rvert )^{-5 - s} \end{math}, which is integrable
		in~six variables. The~shell estimate below shows that~replacing the~actual cutoff by~its
		tangent approximation changes the~integral by \begin{math} O(\epsilon^{1 - s}) \end{math}.
		
		At $u=0$ the outward speed is $f(X)=|X|v(\log|X|)$.
		For smooth $v$ compactly supported in the logarithmic radius the same
		area bounds and Proposition~\ref{prop:4-variation} give
		$\dot H_s=-2J_\Sigma f$.
		
		We first use \begin{math} v(t) = e^{-\zeta t} \end{math} in~this identity with a~smooth
		radial\nobreakspace cutoff supported in\nobreakspace \begin{math} \epsilon < \lvert X \rvert < 2R \end{math} and
		identically one on\nobreakspace \begin{math} 2 \epsilon < \lvert X \rvert < R \end{math}. For targets
		of~unit radius, removing this~cutoff changes the~source terms alone. The~modulus
		\begin{math} r^{1 - \Re \zeta} \end{math} of~the speed and~the
		factor\nobreakspace \begin{math} r^{5} \end{math} in~the radial measure give the~following error\nobreakspace bound
		on either\nobreakspace side,
		\begin{equation*}
			C \left(\int_{0}^{2 \epsilon}r^{6 - \Re \zeta} \, dr + \int_{R}^{\infty} r^{-1 - s - \Re \zeta} \, dr \right) \longrightarrow 0
			\qquad \textnormal{for all }-s < \Re \zeta < 7.
		\end{equation*}
		This convergence is locally uniform in\nobreakspace \begin{math} \zeta \end{math}. At~the target,
		cancellation of~the odd tangent term leaves a~remainder bounded radially
		by\nobreakspace \begin{math} C r^{-s} \, dr \end{math} in tangent distance\nobreakspace \begin{math} r \end{math}.
		The~local \begin{math} C^{2} \end{math} bounds on\nobreakspace \begin{math} |X|^{1 - \zeta} \end{math}
		make this~estimate uniform on compact subsets of~the strip. Holomorphy now extends
		the~identity from real \begin{math} \zeta \end{math} to~the full strip, and translation
		invariance in\nobreakspace \begin{math} t \end{math} gives
		\begin{math} P(e^{-\zeta t}) = -2c_{s}(\zeta - 1)e^{-\zeta t} \end{math}.
		
		\smallskip\noindent\emph{The nonlinear error.}
		Fix\nobreakspace \begin{math} j \ge 0 \end{math}. We may take\nobreakspace \begin{math} K = j + 4 \end{math} in~the
		estimates below. For small\nobreakspace \begin{math} \|u\|_{C_{b}^{K}} \end{math}
		and\nobreakspace \begin{math} 0 < \lvert h \rvert < h_{0} \end{math}
		with\nobreakspace \begin{math} h_{0} > 0 \end{math} sufficiently small, the~leading part of~the local
		kernel is
		\begin{equation*}
			K_{u}(t, h) = a_{s}(1 + u'(t)^{2})^{-(2 + s)/2}|h|^{-2 - s} + R_{u}(t, h),
			\quad a_{s} = 2 \pi^{5/2} \Gamma((2 + s)/2)/\Gamma((7 + s)/2).
		\end{equation*}
		We claim that \begin{math} \partial_{t}^{\ell}(R_{u} - R_{0}) \end{math} is bounded by
		\begin{math} C_{j}\|u\|_{C_{b}^{K}}|h|^{-1 - s} \end{math}
		for\nobreakspace \begin{math} \ell \le j \end{math}. On~each orbit sphere introduce local\nobreakspace coordinates by
		writing a~point as \begin{math} \sqrt{1 - |y_{i}|^{2}} \, \omega_{0, i} + y_{i} \end{math},
		with \begin{math} y_{i} \perp \omega_{0, i} \end{math}. Set
		\begin{math} \theta = \theta_{0} - u(t) \end{math} and
		\begin{math} \theta_{h} = \theta_{0} - u(t + h) \end{math}. The~squared
		distance\nobreakspace \begin{math} D \end{math} in\nobreakspace \begin{math} K_{u} \end{math} is given by
		\begin{align*}
			D = {} &(1 - e^{h})^{2} + 2e^{h}[1 - \cos (\theta_{h} - \theta)]\\
			&+2e^{h} \cos \theta \cos \theta_{h}(1 - \sqrt{1 - |y_{1}|^{2}})\\
			&+2e^{h} \sin \theta \sin \theta_{h}(1 - \sqrt{1 - |y_{2}|^{2}}).
		\end{align*}
		For \begin{math} y = (y_{1}, y_{2}) \in \R^{5} \end{math} its~quadratic
		part\nobreakspace \begin{math} D_{2} \end{math} is
		\begin{equation*}
			(1 + u'^{2})h^{2} + \cos^{2} (\theta_{0} - u)|y_{1}|^{2} +
			\sin^{2} (\theta_{0} - u)|y_{2}|^{2} .
		\end{equation*}
		With\nobreakspace \begin{math} d = \lvert h \rvert + \lvert y \rvert \end{math}, we
		have\nobreakspace \begin{math} D, D_{2} \asymp d^{2} \end{math},
		\begin{math} D - D_{2} = O(d^{3}) \end{math}, since
		\begin{math} \theta_{h} - \theta = -hu'(t) + O(h^{2}) \end{math}. The~density
		\begin{math} 2e^{7h}L(u(t + h))\prod_{i}(1 - |y_{i}|^{2})^{-1/2} \end{math} differs
		from\nobreakspace \begin{math} 2L(u(t)) \end{math} by\nobreakspace \begin{math} O(d) \end{math}. These error\nobreakspace bounds
		persist after \begin{math} \ell \le j \end{math} derivatives in\nobreakspace \begin{math} t \end{math},
		also along~the path \begin{math} \rho u \end{math},
		\begin{math} 0 \le \rho \le 1 \end{math}. One~additional \begin{math} \rho \end{math}
		derivative introduces a~factor\nobreakspace \begin{math} \|u\|_{C_{b}^{K}} \end{math} by~the
		product\nobreakspace rule. For~the denominator, we use
		\begin{equation*}
			D^{-Q} - D_{2}^{-Q} = -Q(D - D_{2}) \int_{0}^{1}[(1 - v)D_{2} + vD]^{-Q - 1} \, dv .
		\end{equation*}
		Each~derivative of~the convex combination in~the denominator
		is\nobreakspace \begin{math} O(d^{2}) \end{math}. The~resulting error in~the integrand is therefore
		\begin{math} O(d^{1 - 2Q}) \end{math}, with the\nobreakspace same small factor after
		a\nobreakspace \begin{math} \rho \end{math} derivative. Scaling the two \begin{math} y \end{math}
		factors by \begin{math} \cos (\theta_{0} - u) \end{math} and
		\begin{math} \sin (\theta_{0} - u) \end{math} absorbs \begin{math} L(u) \end{math} into~the
		Jacobian. With\nobreakspace \begin{math} A = (1 + u'^{2})h^{2} \end{math}, the~quadratic contribution
		and~the error\nobreakspace bound are
		\begin{align*}
			2 \int_{\R^{5}}(A + |y|^{2})^{-(7 + s)/2} \, dy
			&= A^{-(2 + s)/2} \frac{2 \pi^{5/2} \Gamma((2 + s)/2)}{\Gamma((7 + s)/2)},\\
			\int_{\R^{5}}(|h|+|y|)(h^{2} + |y|^{2})^{-(7 + s)/2} \, dy
			&\le C_{0}(s)|h|^{-1 - s}.
		\end{align*}
		The second\nobreakspace estimate follows from\nobreakspace \begin{math} y = \lvert h \rvert v \end{math}. By applying
		this~estimate along \begin{math} \rho u \end{math},
		\begin{math} 0 \le \rho \le 1 \end{math}, we obtain the
		factor\nobreakspace \begin{math} \|u\|_{C_{b}^{K}} \end{math} in~the difference of~the remainders.
		Outside the~orbit chart the~terms are smooth and bounded
		near\nobreakspace \begin{math} h = 0 \end{math}. For\nobreakspace \begin{math} h < -1 \end{math} the~distance
		in\nobreakspace \begin{math} K_{u} \end{math} stays bounded\nobreakspace below, and for\nobreakspace \begin{math} h > 1 \end{math}
		it is comparable to\nobreakspace \begin{math} e^{h} \end{math}. The kernel\nobreakspace \begin{math} K_{u} \end{math}
		and~its derivatives of~any fixed\nobreakspace order in\nobreakspace \begin{math} t \end{math} are then bounded
		by\nobreakspace \begin{math} Ce^{7h} \end{math} on~the left and
		\begin{math} Ce^{7h}e^{-(7 + s)h} = Ce^{-sh} \end{math} on~the right. Differentiating along
		\begin{math} \rho u \end{math} supplies the\nobreakspace same small factor for~their differences
		from\nobreakspace \begin{math} K_{0} \end{math}.
		
		Take a smooth spatial cutoff supported in a small neighborhood of
		the unit target, identically one on a smaller neighborhood containing
		the perturbed targets. The chart with source variables $(h,y)$ is
		$X_u(h,y)=e^h\xi(u(t+h),\omega(y))$. The quadratic form $D_2$ gives
		a uniform lower bound for the least singular value of the differential.
		Consequently \textbf{Proposition~\ref{prop:4-variation}} applies.
		For example, writing $X=X_{\rho u}$, the mixed term with two
		displacement variations $Y_1,Y_2$ satisfies
		\[
		\partial_t D^2 H_{\rm loc}(X)[Y_1,Y_2]
		=D^3 H_{\rm loc}(X)[X_t,Y_1,Y_2]
		+\sum_{i=1}^2 D^2 H_{\rm loc}(X)[\partial_tY_i,Y_{3-i}],
		\]
		where we view the functional as a function of the chart. Iteration
		distributes each derivative among the chart and the directions.
		Proposition~\ref{prop:4-variation} bounds each resulting term
		by the product of their $C^2$ norms.
		In~the angular chart, \begin{math} X \end{math} depends smoothly on~the displacement.
		The~sine and cosine formulas bound the\nobreakspace \begin{math} C^{2} \end{math} norms of~the first and
		second variations by\nobreakspace \begin{math} C\|v\|_{C^{2}} \end{math} and
		\begin{math} C\|v\|_{C^{2}}\|w\|_{C^{2}} \end{math}, respectively. Each differentiation
		in\nobreakspace \begin{math} t \end{math} requires at\nobreakspace most one~further derivative of~the displacement.
		In~the first\nobreakspace variation, changing from~the tangent ellipsoid to~the ambient ball affects
		only a~shell of width\nobreakspace \begin{math} O(\epsilon^{2}) \end{math} and introduces an~error of
		\begin{math} O(\epsilon^{5} \epsilon^{2} \epsilon^{1 - 7 - s}) = O(\epsilon^{1 - s}) \end{math}.
		
		Outside the~chart the~kernel is nonsingular. Derivatives with respect to~the polar endpoint
		at~the source and~the direction of~the target obey the\nobreakspace same tail bounds as~the kernel,
		\begin{math} Ce^{7h} \end{math} on~the left and\nobreakspace \begin{math} Ce^{-sh} \end{math} on~the
		right. On~the intervening compact region outside the~chart, the~kernel and~all the
		derivatives used here are bounded.
		
		Thus $j$ differentiations in $t$ of the local expression require
		at most $j+2$ derivatives of $u$. These integrable bounds justify two
		differentiations in~the deformation parameter, also along
		\begin{math} u + \epsilon v \end{math} with\nobreakspace \begin{math} u, v \in C_{b}^{K} \end{math}.
		Integrating \begin{math} D^{2}F(\rho u)[u, 1] \end{math} yields
		\begin{math} \|V_{u} - V_{0}\|_{C_{b}^{j}} \le C_{j}\|u\|_{C_{b}^{K}} \end{math}.
		For\nobreakspace \begin{math} N(u) = F(u) - Pu \end{math}, Taylor's formula at the\nobreakspace origin and~the
		identity\nobreakspace \begin{math} F(0) = 0 \end{math} give
		\begin{equation} \label{eqn:5-3}
			|\partial_{t}^{j} N(u)(t)| \le C_{j} \left[M(t)^{2} +
			\int_{h < -1}e^{7h}M(t + h)^{2} \, dh +
			\int_{h > 1}e^{-sh}M(t + h)^{2} \, dh \right].
		\end{equation}
		Here \begin{math} M(t) = \|u\|_{C^{K}([t - 2, t + 2])} \end{math}. In~each tail we bound
		the~product of~the source and target factors by~half the~sum of~their squares. The
		exponential weights are integrable, so the~target terms are absorbed
		in\nobreakspace \begin{math} C_{j} M(t)^{2} \end{math}.
		
		For\nobreakspace \eqref{eqn:5-3} alone, it suffices to take\nobreakspace \begin{math} \|u\|_{C_{b}^{1}} \end{math}
		small and allow \begin{math} C_{j} \end{math} to~depend on~an upper\nobreakspace bound
		for\nobreakspace \begin{math} \|u\|_{C_{b}^{K}} \end{math}. Small first derivatives keep the~chart
		nondegenerate. After differentiation of \begin{math} D^{2}F(\rho u)[u, u] \end{math},
		two factors of $u$ or its derivatives remain. They are controlled
		by $M(t)$ and $M(t+h)$, with all additional factors absorbed into
		the constant. In particular $F:C_b^{j+4}\to C_b^j$ is twice differentiable near zero.
		The local chart bounds for three variations and $\int_{-\infty}^{-1} e^{7h}\,dh+\int_1^\infty e^{-sh}\,dh<\infty$
		bound its third variation by $C_j$ times the product of the three $C_b^{j+4}$ norms, giving norm continuity.
		To justify the transport formula also for finite regularity, take $u_\epsilon=\rho_\epsilon*u$ in log radius with a standard mollifier. Then
		$\|u_\epsilon-u\|_{C_b^{j+3}}\le C\epsilon\|u\|_{C_b^{j+4}}$ by the mean value theorem, and $\|u_\epsilon\|_{C_b^{j+4}}\le\|u\|_{C_b^{j+4}}$.
		The local variations through $j$ derivatives use only $C^{j+2}$ convergence of the charts. The two displayed exponential majorants give convergence in the tails.
		Thus the formula passes to $u$, including its $t$ derivatives through order $j$.
		
		The~kernel estimates also give, uniformly for\nobreakspace \begin{math} b \end{math} in compact subsets
		of\nobreakspace \begin{math} (-s, 7) \end{math},
		\begin{equation} \label{eqn:5-4}
			\|DF(u) - P\|_{H_{b}^{j + 1 + s} \longrightarrow H_{b}^{j}} \le C_{j}\|u\|_{C_{b}^{K}}.
		\end{equation}
		Consider first \begin{math} \lvert h \rvert < h_{0} \end{math}. The~difference of~the
		leading coefficients is
		\begin{math} m(t) = a_{s}[(1 + u'(t)^{2})^{-(2 + s)/2} - 1] \end{math} and satisfies
		\begin{math} \|m\|_{C_{b}^{j}} \le C_{j}\|u\|_{C_{b}^{K}} \end{math}. Prior to conjugation
		the corresponding term is
		\begin{equation*}
			m(t) \int_{0}^{h_{0}}
			\frac{2v(t) - v(t + h) - v(t - h)}{h^{2 + s}} \, dh .
		\end{equation*}
		For~the Fourier multiplier of~the integral and~the first differences in~the remainder,
		respectively, we have
		\begin{align*}
			2 \int_{0}^{h_{0}}(1 - \cos (\tau h))h^{-2 - s} \, dh
			&\le 2|\tau|^{1 + s} \int_{0}^{\infty}(1 - \cos v)v^{-2 - s} \, dv,\\
			\int_{|h| < h_{0}}|h|^{-1 - s}\|v(\cdot +h) - v\|_{2} \, dh
			&\le 2\|v'\|_{2} \int_{0}^{h_{0}} h^{-s} \, dh .
		\end{align*}
		By~the first\nobreakspace inequality and Plancherel's theorem, the~integral operator maps
		\begin{math} H^{j + 1 + s} \end{math} boundedly into\nobreakspace \begin{math} H^{j} \end{math}. For~the
		remainder we expand each~derivative through order\nobreakspace \begin{math} j \end{math} by~the
		product\nobreakspace rule. In~the second inequality we may then replace \begin{math} v \end{math} by~any
		of~its derivatives of\nobreakspace order at\nobreakspace most \begin{math} j \end{math}. The~bounds
		on\nobreakspace \begin{math} R_{u} - R_{0} \end{math} supply the\nobreakspace same small
		factor\nobreakspace \begin{math} \|u\|_{C_{b}^{K}} \end{math} as\nobreakspace in the leading\nobreakspace term.
		
		For clarity, if $w(t)=e^{bt}v(t)$, conjugation replaces the paired
		second difference of $w$ by
		\[
		2w(t)-e^{-bh}w(t+h)-e^{bh}w(t-h).
		\]
		Its difference from the ordinary second difference is
		$bh[w(t+h)-w(t-h)]+c_+(h)w(t+h)+c_-(h)w(t-h)$,
		where $|c_\pm(h)|\le C h^2$ by Taylor's formula. The $H^j$ norm of this correction is bounded by
		$C h^2\|w\|_{H^{j+1}}$, using translation invariance. For the
		remainder kernel one needs only
		$\|w-e^{-bh}w(\cdot+h)\|_{H^j}\le C|h|\|w\|_{H^{j+1}}$.
		In each case the resulting majorant is $C|h|^{-s}$.
		Young's inequality applies to the translated tails because
		\begin{equation*}
			\int_{-\infty}^{-1}e^{(7 - b)h} \, dh +
			\int_{1}^{\infty} e^{-(s + b)h} \, dh < \infty \qquad \textnormal{for all }-s < b < 7.
		\end{equation*}
		In~the intermediate range \begin{math} h_{0} \le \lvert h \rvert \le 1 \end{math}
		the~separation of~the rescaled radii is at\nobreakspace least \begin{math} 1 - e^{-h_{0}} \end{math}.
		This~bounds the~kernel differences through order\nobreakspace \begin{math} j \end{math} by
		\begin{math} C_{j, h_{0}}\|u\|_{C_{b}^{K}} \end{math}. Applying the product\nobreakspace rule through
		order\nobreakspace \begin{math} j \end{math} to~the local and tail\nobreakspace terms proves\nobreakspace \eqref{eqn:5-4} for
		compactly supported smooth\nobreakspace functions and hence, by density, in\nobreakspace general.
		
		\smallskip\noindent\emph{The first positive decay exponent.}
		We first modify \begin{math} u \end{math} with a~smooth~cutoff, setting it equal to\nobreakspace zero
		on\nobreakspace \begin{math} t < T \end{math} and retaining the~original end
		on\nobreakspace \begin{math} t > T + 1 \end{math}. The~larger we take\nobreakspace \begin{math} T \end{math},
		the~smaller we can make the~global \begin{math} C^{K} \end{math} norm. The~modified phase
		differs from~the stationary one~only in a~bounded core. Hence the~forcing
		\begin{math} f = F(u) \end{math} and~its logarithmic derivatives of~every fixed\nobreakspace order
		are\nobreakspace \begin{math} O(e^{-7t}) \end{math} at\nobreakspace \begin{math} +\infty \end{math}.
		At\nobreakspace \begin{math} -\infty \end{math} we compare with~the stationary\nobreakspace cone. Only sources away
		from the\nobreakspace origin enter, and~the corresponding bound is\nobreakspace \begin{math} O(e^{st}) \end{math}.
		On~the right, for\nobreakspace example, the~difference is at\nobreakspace most
		\begin{equation*}
			2e^{st} \int_{|Y| < e^{T + 2}}
			|e^{t} \xi(u(t), \omega_{0}) - Y|^{-7 - s} \, dY \le C_{T} e^{-7t},
			\qquad t > T + 4.
		\end{equation*}
		The~same~estimate holds for derivatives of~any fixed\nobreakspace order in\nobreakspace \begin{math} t \end{math}.
		On~the left the~target lies on~the original cone. The~modified sources all have radius
		above \begin{math} e^{T} \end{math}, so differentiation leaves the
		factor\nobreakspace \begin{math} e^{st} \end{math} intact. This
		proves\nobreakspace \begin{math} f \in H_{b}^{j} \end{math} for\nobreakspace \begin{math} -s < b < 7 \end{math}.
		
		With~the initial weight\nobreakspace \begin{math} b_{0} = -s/2 \end{math}, the
		function\nobreakspace \begin{math} e^{b_{0}t}u \end{math} and~its derivatives through
		order\nobreakspace \begin{math} j + 2 \end{math} lie in\nobreakspace \begin{math} L^{2} \end{math}. Indeed, they
		vanish on~the left by construction and are\nobreakspace \begin{math} O(e^{b_{0}t}) \end{math} on~the
		right. This~proves \begin{math} u \in H_{b_{0}}^{j + 1 + s} \end{math} without assuming
		a~positive decay rate.
		
		Choose\nobreakspace \begin{math} a < p = 1 + \gamma \end{math} close to\nobreakspace \begin{math} p \end{math} and
		set\nobreakspace \begin{math} p_{+} = 1 + \gamma_{+} \end{math}. On a~band slightly wider
		than\nobreakspace \begin{math} [b_{0}, a] \end{math}, \textbf{Proposition~\ref{prop:5-1}} gives
		\begin{math} \lvert 1/P(b + i \tau) \rvert \lesssim(1 + \lvert \tau \rvert )^{-1 - s} \end{math}.
		Denote the translation-invariant operator by\nobreakspace \begin{math} P \end{math} and~its symbol
		by\nobreakspace \begin{math} P(\zeta) \end{math}. With~the Fourier convention
		\begin{math} \mathcal{F}w(\tau) = \int_{\R}e^{i \tau t}w(t) \, dt \end{math} we claim that
		\begin{equation*}
			\mathcal{F}(e^{bt}Pv)(\tau) = P(b + i \tau) \, \mathcal{F}(e^{bt}v)(\tau).
		\end{equation*}
		First let\nobreakspace \begin{math} v \end{math} be smooth and compactly supported. A~translation
		by\nobreakspace \begin{math} h \end{math} contributes the
		factor\nobreakspace \begin{math} e^{-(b + i \tau)h} \end{math}. Pairing the~leading kernel
		at\nobreakspace \begin{math} \pm h \end{math} leaves a~second difference of weighted
		\begin{math} L^{1} \end{math} norm\nobreakspace \begin{math} O_{v}(h^{2}) \end{math}. In~the remainder
		the~first difference is\nobreakspace \begin{math} O_{v}(\lvert h \rvert ) \end{math}, and~the preceding
		weight bounds ensure that the translated tails are integrable. The~formula for exponential
		modes therefore determines the~multiplier. By\nobreakspace \eqref{eqn:5-2} and Plancherel's theorem
		the~identity extends by density to\nobreakspace \begin{math} H_{b}^{j + 1 + s} \end{math}.
		For\nobreakspace \begin{math} b \in [b_{0}, a] \end{math} the~reciprocal bound gives a~bounded inverse
		\begin{equation*}
			G_{b} y = e^{-bt} \mathcal{F}^{-1}\!\left[
			\frac{\mathcal{F}(e^{b \, \cdot}y)(\tau)}{P(b + i \tau)} \right],
			\qquad \|G_{b} y\|_{H_{b}^{j + 1 + s}} \le C\|y\|_{H_{b}^{j}}.
		\end{equation*}
		To compare the~inverses, let\nobreakspace \begin{math} y \in C_{c}^{\infty} \end{math}. The~bilateral
		transform \begin{math} \widehat{y}(\zeta) = \int e^{\zeta t}y(t) \, dt \end{math} is
		entire, and repeated integration\nobreakspace by\nobreakspace parts gives the~uniform bound
		\begin{math} C_{N, y}(1 + \lvert \Im \zeta \rvert )^{-N} \end{math} on~the band. Integrate
		\begin{math} e^{-\zeta t} \widehat{y}(\zeta)/P(\zeta) \end{math} around a~rectangle whose
		vertical sides have real parts \begin{math} b_{0} \end{math} and\nobreakspace \begin{math} a \end{math}.
		The~horizontal integrals tend to\nobreakspace zero as~their heights tend
		to\nobreakspace \begin{math} \pm \infty \end{math}. Since~the rectangle encloses no poles,
		\begin{math} G_{b_{0}}y = G_{a} y \end{math}. We denote these~compatible inverses
		by\nobreakspace \begin{math} G \end{math}.
		
		For a compactly supported smooth argument $v$, define
		\[
		E_uv=\int_0^1(DF(\rho u)-P)v\,d\rho .
		\]
		By \eqref{eqn:5-4} this extends with norm at most
		$C\|u\|_{C_b^K}/2$ from $H_b^{j+1+s}$ to $H_b^j$ for each of
		$b=b_0,a$. These extensions and the two inverses agree on the
		intersections of their respective domains. In fact, for either
		$\ell=j$ or $\ell=j+1+s$, $C_c^\infty$ is dense in
		$H_{b_0}^\ell\cap H_a^\ell$ with the sum of the two norms.
		Multiplication by a cutoff $\chi(t/R)$, equal to one near the origin,
		commutes with both weights. Its $H^\ell$ operator norm is uniformly
		bounded for $R\ge1$ by the product rule at consecutive integer
		orders and interpolation. Thus it converges strongly to the identity
		in each weighted space by density. After truncation one can mollify
		on a fixed compact interval where both weighted norms are equivalent
		to the usual one. Finally convergence in either weighted norm implies
		local distributional convergence, which identifies the two limits.
		
		Since\nobreakspace \begin{math} F(0) = 0 \end{math}, we have\nobreakspace \begin{math} f = Pu + E_{u}u \end{math} in
		weight\nobreakspace \begin{math} b_{0} \end{math}. To~see that the extension agrees with~the geometric
		formula, fix\nobreakspace \begin{math} \rho u \end{math} in\nobreakspace \begin{math} DF(\rho u) \end{math} and
		replace the~argument \begin{math} u \end{math} by\nobreakspace \begin{math} u_{R} \end{math}, equal
		to\nobreakspace \begin{math} u \end{math} up\nobreakspace to\nobreakspace \begin{math} R \end{math} and smoothly cut off beyond
		\begin{math} R + 1 \end{math}. The truncations converge
		in\nobreakspace \begin{math} H_{b_{0}}^{j + 2} \end{math}.
		For\nobreakspace \begin{math} \lvert t \rvert \le A < R - 1 \end{math} the~target contributions cancel
		and
		\begin{equation*}
			|DF(\rho u)(u - u_{R})(t)| \le C\|u\|_{\infty} \int_{R - A}^{\infty} e^{-sh} \, dh
			\longrightarrow 0
		\end{equation*}
		uniformly in\nobreakspace \begin{math} \rho \end{math}. The~weighted limits therefore agree locally
		with~the geometric formulas. Integrating the~identity
		\begin{math} \partial_{\rho} F(\rho u) = DF(\rho u)u \end{math} from\nobreakspace zero to\nobreakspace one proves
		the~asserted equation.
		
		By\nobreakspace \eqref{eqn:5-4}, taking\nobreakspace \begin{math} T \end{math} sufficiently large ensures
		that\nobreakspace \begin{math} \|GE_{u}\| < 1/2 \end{math} for~both weights.
		Since\nobreakspace \begin{math} f \end{math} belongs to~both data spaces, the~common series
		\begin{equation*}
			\sum_{k = 0}^{\infty}(-GE_{u})^{k}Gf
		\end{equation*}
		converges in\nobreakspace both spaces to the\nobreakspace same local\nobreakspace limit. Uniqueness in~the space with
		weight\nobreakspace \begin{math} b_{0} \end{math} identifies this~limit with\nobreakspace \begin{math} u \end{math}.
		In particular $u\in H_a^{j+1+s}$. For a prescribed integer $k\ge0$
		choose $j$ with $j+1+s>k+1/2$ and then take $T$ large enough for
		this $j$. Sobolev embedding in one dimension bounds
		$e^{at}\partial_t^k u=(\partial_t-a)^k(e^{at}u)$ uniformly.
		The cutoffs agree with the given end for $t>T+1$, so this gives
		$\partial_t^k u=O_k(e^{-at})$ there.
		
		\smallskip\noindent\emph{The residues.}
		Fix one modified angular displacement $u$ with sufficiently small
		$C_b^1$ norm.
		For\nobreakspace each\nobreakspace \begin{math} K \end{math} we have \begin{math} M(t) \le C_{K} e^{-at} \end{math}
		globally by~the preceding decay, since~all later cutoffs coincide with~this one~for
		sufficiently large\nobreakspace \begin{math} t \end{math}. Hence\nobreakspace \eqref{eqn:5-3} applies at~every fixed
		derivative order. At\nobreakspace \begin{math} +\infty \end{math} the~sum of~its two~tails is bounded by
		\begin{equation*}
			Ce^{-2at} \left(\int_{-\infty}^{-1}e^{(7 - 2a)h} \, dh +
			\int_{1}^{\infty} e^{-(s + 2a)h} \, dh \right) = O(e^{-2at}),
		\end{equation*}
		since\nobreakspace \begin{math} a > 0 \end{math} and
		\begin{math} 2a < 2p \le 2 + 2 \mu = 7 - s < 7 \end{math} by
		\textbf{Proposition~\ref{prop:3-1}}. At\nobreakspace \begin{math} -\infty \end{math} the
		function\nobreakspace \begin{math} M \end{math} vanishes sufficiently far to~the left, leaving only
		the~right tail, bounded by
		\begin{math} Ce^{st} \int_{\R}e^{-sy}M(y)^{2} \, dy = O(e^{st}) \end{math}.
		The~same~estimates hold for\nobreakspace every fixed derivative of\nobreakspace \begin{math} N(u) \end{math}.
		
		The~bilateral Laplace transform of\nobreakspace \begin{math} g = f - N(u) \end{math} is consequently
		holomorphic in\nobreakspace \begin{math} -s < \Re \zeta < 2a \end{math} and, by repeated
		integration\nobreakspace by\nobreakspace parts, decays faster than~any power on vertical lines in compact substrips.
		Since \begin{math} 2p - p_{+} = 3 \gamma - 4 + s > 0 \end{math}, we may
		take\nobreakspace \begin{math} a = p - e/4 \end{math} with\nobreakspace \begin{math} e > 0 \end{math} so small
		that\nobreakspace \begin{math} p_{+} < 2p - e < 2a \end{math}. Choose\nobreakspace \begin{math} 0 < b < a \end{math}
		for~the initial line of inversion. The~cutoff and~the positive-weight estimate give
		\begin{equation*}
			\int_{\R}e^{bt} \lvert u(t) \rvert \, dt
			\le C_{T} + C \int_{T}^{\infty} e^{-(a - b)t} \, dt < \infty .
		\end{equation*}
		Set \begin{math} \widehat{g}(\zeta) = \int_{\R}e^{\zeta t}g(t) \, dt \end{math}. Fourier
		inversion applied to \begin{math} e^{bt}Pu = e^{bt}g \end{math} gives
		\begin{equation*}
			u(t) = \frac{1}{2 \pi i} \int_{b - i\infty}^{b + i\infty}
			e^{-\zeta t} \frac{\widehat{g}(\zeta)}{P(\zeta)} \, d \zeta .
		\end{equation*}
		We move the~line of integration to\nobreakspace \begin{math} 2p - e \end{math}. The~original line
		traversed upward and~the new line traversed downward enclose the~poles clockwise.
		The~horizontal integrals at imaginary parts \begin{math} \pm T \end{math} tend to\nobreakspace zero as
		\begin{math} T \longrightarrow \infty \end{math} by\nobreakspace \eqref{eqn:5-2} and~the uniform rapid
		decay of\nobreakspace \begin{math} \widehat{g} \end{math} in~the narrower strip. This~remains true
		with~any fixed power of\nobreakspace \begin{math} \zeta \end{math} inserted. Rapid decay also bounds
		the~new integral and~its \begin{math} t \end{math} derivatives of~any fixed\nobreakspace order
		by\nobreakspace \begin{math} O(e^{-(2p - e)t}) \end{math}.
		For\nobreakspace \begin{math} s < \sigma_{4, 3} \end{math}, the~negative sum of~the residues is
		\begin{equation*}
			-\frac{\widehat{g}(p)}{P'(p)}e^{-pt}
			-\frac{\widehat{g}(p_{+})}{P'(p_{+})}e^{-p_{+}t}.
		\end{equation*}
		At\nobreakspace \begin{math} s = \sigma_{4, 3} \end{math} we
		have\nobreakspace \begin{math} p = p_{+} = 1 + \mu \end{math}. By\nobreakspace \eqref{eqn:5-1},
		\begin{equation*}
			P(p + v) = -c_{s}''(\mu)v^{2} + O(v^{4}), \qquad
			c_{s}''(\mu) = 4 \sum_{j \ge 0}a_{j}/\ell_{j}^{3} > 0.
		\end{equation*}
		Consequently, \begin{math} 1/P(p + v) = -1/(c_{s}''(\mu)v^{2}) + O(1) \end{math}. Since
		\begin{equation*}
			e^{-(p + v)t} \widehat{g}(p + v)
			= e^{-pt} \bigl[\widehat{g}(p) + v(\widehat{g}'(p) - t \widehat{g}(p)) + O_{t}(v^{2}) \bigr],
		\end{equation*}
		the~negative residue equals
		\begin{math} e^{-pt}[\widehat{g}'(p) - t \widehat{g}(p)]/c_{s}''(\mu) \end{math}.
		Conjugation gives real coefficients in\nobreakspace either case. To identify them, subtract
		two~expansions and multiply by\nobreakspace \begin{math} e^{pt} \end{math}. At simple\nobreakspace roots the~limit
		determines the~slow coefficient. Multiplication of~the remaining difference
		by\nobreakspace \begin{math} e^{p_{+}t} \end{math} then determines the~fast one. At a~double~root
		an~affine polynomial in\nobreakspace \begin{math} t \end{math} tends to\nobreakspace zero and hence has~both
		coefficients zero. This~also proves independence of\nobreakspace \begin{math} e \end{math} and~the
		cutoff, as~the cutoffs agree at\nobreakspace infinity.
		
		To~pass back to~the cone radius, use the~identities valid for~either normal,
		\begin{equation*}
			r = e^{t} \cos u(t), \quad b(r) = \pm e^{t} \sin u(t), \quad
			r \partial_{r} = (1 - u'(t)\tan u(t))^{-1} \partial_{t} .
		\end{equation*}
		Every~fixed derivative of\nobreakspace \begin{math} u \end{math}
		is\nobreakspace \begin{math} O((1 + t)e^{-pt}) \end{math}. The change\nobreakspace of\nobreakspace variables is therefore
		invertible at\nobreakspace infinity, with \begin{math} t - \log r = O((1 + t)^{2}e^{-2pt}) \end{math}
		and the~same~estimate for~each~fixed derivative. Replacing \begin{math} \sin u \end{math}
		by\nobreakspace \begin{math} u \end{math} and\nobreakspace \begin{math} t \end{math}
		by\nobreakspace \begin{math} \log r \end{math} in\nobreakspace \begin{math} e^{t} u(t) \end{math} introduces an~error
		of \begin{math} O(r^{1 - 3p}(1 + \log r)^{3}) \end{math}. The~displayed identity gives
		the~same~bound after Euler differentiation. The~remaining angular error contributes
		\begin{math} O(r^{1 - 2p + e}) \end{math}.
	\end{proof}
	
	\begin{lemma}\label{lem:5-1}
		Let \begin{math} 0 < s < \sigma_{4, 3} \end{math} be fixed
		with\nobreakspace \begin{math} \gamma > 3/2 \end{math}. Assume that~there exist signed comparison
		profiles as\nobreakspace in \textbf{Definition~\ref{def:4-1}}, each~with a~lower separation
		exponent\nobreakspace \begin{math} 0 < \eta < \gamma_{+} \end{math},
		where\nobreakspace \begin{math} \gamma_{+} \end{math} is~the larger root of
		\textbf{Proposition~\ref{prop:3-1}}. In\nobreakspace either chamber the~normalized cap of
		\textbf{Proposition~\ref{prop:4-3}} has~the expansion of
		\textbf{Proposition~\ref{prop:5-2}} with strictly positive
		coefficient\nobreakspace \begin{math} A \end{math} when~its displacement is measured into~the chamber.
	\end{lemma}
	\begin{proof}
		By Proposition~\ref{prop:4-3}, $h'\ge0$ and the dilates converge smoothly
		on annuli. As $\rho\to\infty$, $R=(\rho^2+h(\rho)^2)^{1/2}\to\infty$,
		and $dR/d\rho=(\rho+hh')/R>0$ for $\rho>0$. Each large sphere thus
		meets the end in a single orbit. This gives the smooth angular graph
		required in Proposition~\ref{prop:5-2}.
		With\nobreakspace \begin{math} \rho = \lvert x \rvert \end{math} and~the normal pointing into~the
		chamber, we obtain
		\begin{equation*}
			h(\rho) - c \rho = \sqrt{1 + c^{2}} \, b(r) > 0, \qquad
			r = \frac{\rho + ch(\rho)}{\sqrt{1 + c^{2}}} \asymp \rho .
		\end{equation*}
		Thus \begin{math} A = \lim_{r \longrightarrow \infty}r^{\gamma} b(r) \ge 0 \end{math}.
		If\nobreakspace \begin{math} A = 0 \end{math}, then \begin{math} b(r) = O(r^{-\gamma_{+}}) \end{math}
		since \begin{math} 2 \gamma + 1 - \gamma_{+} = 3 \gamma - 4 + s > 0 \end{math}. This
		contradicts \textbf{Lemma~\ref{lem:4-2}} with\nobreakspace \begin{math} a = 0 \end{math}
		and\nobreakspace \begin{math} \eta < \gamma_{+} \end{math}.
	\end{proof}
	
	\section{Finite trace matching on the cylinder}\label{sec:6-1}
	We now assume\nobreakspace \begin{math} s < \sigma_{4, 3} \end{math}. The~first coefficient in~the
	expansion of \textbf{Proposition~\ref{prop:5-2}} is strictly positive for~the caps in
	\textbf{Lemma~\ref{lem:5-1}}. Dilating a~cap by a~factor\nobreakspace \begin{math} \lambda \end{math}
	changes the two coefficients to \begin{math} A_{\pm} \lambda^{1 + \gamma} \end{math} and
	\begin{math} B_{\pm} \lambda^{1 + \gamma_{+}} \end{math}, respectively. Thus the~first
	coefficient determines the~second. We seek a~Jacobi~field on~the cylinder whose two\nobreakspace traces
	satisfy this~relation up\nobreakspace to an~error of prescribed order.
	For~each~fixed\nobreakspace \begin{math} s \end{math}, finitely many corrections suffice.
	
	\begin{lemma}[Products with a line]\label{lem:6-product}
		Let $0<s<1$, let $A\subset\R^7$ have smooth boundary $S$ near
		$P\in S$, and set $c_v=\int_\R(1+t^2)^{-(8+s)/2}\,dt$. Then
		\[
		H_s[A\times\R](P,z)=c_v H_s[A](P).
		\]
		Let $S$ be smooth up to a set of zero surface measure and $f$ be
		independent of height, $C^2$ near $P$, with both terms of its
		Jacobi integral absolutely integrable away from $P$. Then
		\[
		J_{S\times\R}f(P,z)=c_vJ_S f(P),\qquad
		J_{S\times\R}(zf)(P,z)=zc_vJ_S f(P),
		\]
		where the second identity assumes absolute convergence away from the
		target also for the height multiple.
	\end{lemma}
	\begin{proof}
		By translation in height it suffices to compute the first two integrals
		at $z=0$. Denote the interior tangent half-space to $A$ at $P$
		by\nobreakspace \begin{math} T \end{math} and put\nobreakspace \begin{math} D = \chi_{T} - \chi_{A} \end{math}.
		In~the ball of radius\nobreakspace \begin{math} r \end{math} centered at\nobreakspace \begin{math} P \end{math}
		the~height difference between the~boundaries is\nobreakspace \begin{math} O(r^{2}) \end{math}. Hence
		\begin{equation*}
			\int_{|Y - P| < 1}|D(Y)| \, |Y - P|^{-7 - s} \, dY
			\le C \sum_{k \ge 0}2^{k(7 + s)}2^{-8k} < \infty .
		\end{equation*}
		The~tangent halfspace contributes zero curvature, so Fubini's theorem
		with\nobreakspace \begin{math} t = \lvert P - Y \rvert v \end{math} gives
		\begin{equation*}
			H_{s}[A \times \R](P, 0)
			= 2 \iint \frac{D(Y) \, dY \, dt}{(|P - Y|^{2} + t^{2})^{(8 + s)/2}}
			= c_{v} H_{s}[A](P), \qquad
			c_{v} = \int_{\R}(1 + v^{2})^{-(8 + s)/2} \, dv .
		\end{equation*}
		
		For the Jacobi operator use tangent polar coordinates centered at $X=P$.
		Write
		\begin{equation*}
			Y = X + \rho \omega + g(\rho \omega) \nu(X), \qquad g = O(\rho^{2}), \quad Dg = O(\rho).
		\end{equation*}
		In\nobreakspace particular \begin{math} d = \lvert X - Y \rvert = \rho + O(\rho^{3}) \end{math} and
		\begin{math} \partial_{\rho} d = 1 + O(\rho^{2}) \end{math}, so
		\begin{equation*}
			[f(Y) - \nu(X) \cdot \nu(Y)f(X)] \, dS(Y)
			= [d \nabla_{S} f(X) \cdot \omega + O(d^{2})]d^{5} \, dd \, d \omega .
		\end{equation*}
		Integration in\nobreakspace \begin{math} \omega \end{math} cancels the linear\nobreakspace term for~either cutoff,
		\begin{math} d > \epsilon \end{math} or
		\begin{math} d^{2} + t^{2} > \epsilon^{2} \end{math}, with\nobreakspace \begin{math} t \end{math}
		denoting the~vertical offset. The~remaining integrals differ by at\nobreakspace most
		\begin{equation*}
			C \int_{0}^{\epsilon} d^{7} \int_{\R}(d^{2} + t^{2})^{-(8 + s)/2} \, dt \, dd
			= Cc_{v} \int_{0}^{\epsilon} d^{-s} \, dd \to 0, \qquad
			c_{v} = \int_{\R}(1 + t^{2})^{-(8 + s)/2} \, dt .
		\end{equation*}
		Vertical integration gives \begin{math} J_{S \times \R}f = c_{v} J_{S} f \end{math}.
		For the last identity the additional numerator is $t f(Y)$.
		At each positive ball truncation it integrates to zero by oddness in
		$t$, so its principal value is zero.
	\end{proof}
	
	\begin{proposition}\label{prop:6-1}
		
		On~the regular part of a~rotational Lawson\nobreakspace cone
		\begin{math} \Sigma \subset \R^{7} \end{math} with homogeneous unit\nobreakspace normal, assume that
		\begin{math} J_{\Sigma} r^{-\gamma} = J_{\Sigma} r^{-\gamma_{+}} = 0 \end{math},
		where\nobreakspace \begin{math} r \end{math} denotes distance to~the vertex. For
		fixed\nobreakspace \begin{math} 0 < s < 1 \end{math} and
		\begin{math} 3/2 < \gamma < \mu = (5 - s)/2 \end{math}, set
		\begin{equation*}
			p = 1 + \gamma, \quad \gamma_{+} = 2 \mu - \gamma, \quad \delta = \gamma_{+}-\gamma,
			\quad q = 1 + \delta/p, \quad \theta = \delta \gamma/p .
		\end{equation*}
		Let \begin{math} N = 1 + \lfloor2/\delta\rfloor \end{math} and choose
		\begin{math} 2 \gamma/p < \kappa < \min (2, N \theta) \end{math}.
		For\nobreakspace \begin{math} A_{\pm}, a > 0 \end{math}, \begin{math} B_{\pm} \in \R \end{math}
		and\nobreakspace \begin{math} Z = 2 + \lvert z \rvert \end{math}, there exist smooth scales
		\begin{math} \lambda \end{math} on~both large-height ends and a~smooth rotational
		Jacobi\nobreakspace field\nobreakspace \begin{math} h_{c} \end{math} on~the regular cylinder
		\begin{math} \Sigma \times \R \end{math}. The~scales increase
		with\nobreakspace \begin{math} \lvert z \rvert \end{math} and satisfy
		\begin{math} \lambda^{p} \asymp Z \end{math},
		\begin{math} \lvert \lambda' \rvert \asymp \lambda/Z \end{math},
		\begin{math} \lvert \partial_{z}^{j} \lambda \rvert \lesssim_{j} \lambda Z^{-j} \end{math}
		for\nobreakspace \begin{math} j \ge 1 \end{math}. In~the
		region\nobreakspace \begin{math} \lvert z \rvert \le Cr \end{math}, as
		\begin{math} r \longrightarrow \infty \end{math}, we have
		\begin{equation*}
			h_{c} = azr^{-\gamma} + O_{\mathrm{sc}}(r^{1 - \gamma - \theta}(1 + \log r)^{N}),
			\qquad \partial_{z} h_{c} = r^{-\gamma}(a + O(r^{-\theta}(1 + \log r)^{N})).
		\end{equation*}
		In~the central region, \begin{math} O_{\mathrm{sc}} \end{math} also bounds derivatives
		of~any fixed\nobreakspace order scaled by\nobreakspace \begin{math} r \end{math} in~the variables
		\begin{math} r, z \end{math}. On~the two~ends at~large heights, define
		\begin{equation*}
			h_{\ell} = \pm(A_{\pm} \lambda^{p}r^{-\gamma}
			+B_{\pm} \lambda^{p + \delta}r^{-\gamma_{+}}), \qquad D = h_{c} - h_{\ell} .
		\end{equation*}
		For~each~fixed\nobreakspace \begin{math} c < 1/2 \end{math} and
		all\nobreakspace \begin{math} 0 < r \le cZ \end{math}, we have
		\begin{equation*}
			D = E(z)r^{-\gamma_{+}} + O_{\mathrm{sc}}(Z^{q - 2}r^{2 - \gamma_{+}}), \qquad E = O_{\mathrm{sc}}(Z^{q - \kappa}).
		\end{equation*}
		The~estimates persist under~any fixed number of
		\begin{math} r \partial_{r}, Z \partial_{z} \end{math} derivatives. In\nobreakspace particular,
		the~integral of\nobreakspace \begin{math} \lvert D \rvert r^{5} \end{math}
		on\nobreakspace \begin{math} [0, M \lambda] \end{math} is
		\begin{math} O_{M}(\lambda^{7}Z^{-\kappa} + \lambda^{9}/Z^{2}) \end{math}
		for~each~fixed\nobreakspace \begin{math} M \end{math}. The~same~estimate holds for\nobreakspace each scaled
		derivative of $D$. On bounded height intervals, for every $i,j\ge0$,
		\[
		|(r\partial_r)^i\partial_z^j h_c(r,z)|\le C_{i,j}(r^{-\gamma_+}+r^{-\gamma})
		\qquad(0<r\le1).
		\]
		In particular all these fields are locally integrable with respect
		to $r^5\,dr$ uniformly on each such interval.
		
		The~Kelvin identity used here holds on any\nobreakspace \begin{math} m \end{math}-dimensional cone
		hypersurface \begin{math} S \end{math} with a~link of~finite area and a~homogeneous
		unit\nobreakspace normal. Set\nobreakspace \begin{math} I(Y) = Y/|Y|^{2} \end{math} and
		\begin{math} \mathfrak{K} f(Y) = |Y|^{-(m - 1 - s)} f(IY) \end{math}.
		Suppose\nobreakspace \begin{math} P \ne 0 \end{math} is a~regular point, \begin{math} f \end{math}
		is\nobreakspace \begin{math} C^{2} \end{math} near\nobreakspace \begin{math} I(P) \end{math} and~the source integrals
		for\nobreakspace \begin{math} f, \mathfrak{K}f \end{math} converge absolutely away from~their targets.
		Then
		\begin{equation*}
			J_{S}(\mathfrak{K} f)(P) = |P|^{-(m + 1 + s)}(J_{S}f)(I(P)).
		\end{equation*}
		
	\end{proposition}
	
	\begin{proof}
		
		We first observe that\nobreakspace \begin{math} 0 < \delta < 2 \end{math},
		\begin{math} 2 \gamma/p < 2 \end{math} and \begin{math} N \theta > 2 \gamma/p \end{math},
		since\nobreakspace \begin{math} N \delta > 2 \end{math}. For~the degrees
		\begin{math} b_{j} = q - j \theta \end{math}, \begin{math} 0 \le j < N \end{math}, we have
		\begin{equation*}
			-1 < q - 2 \gamma/p \le b_{j} \le q < 1 + \delta.
		\end{equation*}
		Indeed, \begin{math} (N - 1)\delta \le 2 \end{math} implies
		\begin{math} j \theta \le 2 \gamma/p \end{math}, and
		\begin{math} q - 2 \gamma/p = -1 + (2 + \delta)/p \end{math}. If~the signed coefficient
		of~the slowly decaying term is \begin{math} A = \pm A_{\pm} \lambda^{p} \end{math}, then
		the coefficient of~the rapidly decaying term must be
		\begin{align*}
			F(A) =
			\begin{cases}
				b_{+} A^{q} &\textnormal{if }A > 0,\\
				-b_{-} |A|^{q} &\textnormal{if }A < 0 ,
			\end{cases}
		\end{align*}
		where \begin{math} b_{\pm} = B_{\pm}/A_{\pm}^{q} \end{math}. To enforce this~relation we
		correct the two\nobreakspace traces simultaneously on~the ends.
		
		For\nobreakspace \begin{math} -1 < b < 1 + \delta \end{math}
		and\nobreakspace \begin{math} L_{z} = 1 + \log Z \end{math}, let\nobreakspace \begin{math} U \end{math} be smooth and
		satisfy \begin{math} U = O_{\mathrm{sc}}(Z^{b} L_{z}^{m}) \end{math}, in~the sense that
		\begin{math} \lvert \partial_{z}^{k} U \rvert \lesssim_{k} Z^{b - k}L_{z}^{m} \end{math}
		for\nobreakspace every\nobreakspace \begin{math} k \ge 0 \end{math}, where\nobreakspace \begin{math} m \ge 0 \end{math}. Define
		\begin{align*}
			K_{r}(t) = (r^{2} + t^{2})^{-(1 + \delta)/2}, \quad C_{\delta} = \int_{\R} K_{1}(t) \, dt,
			\quad d_{b}(t) =
			\begin{cases}
				K_{0}(t) &\textnormal{if }b \ge \delta, \ \lvert t \rvert \ge 1,\\
				0 &\textnormal{otherwise},
			\end{cases}
		\end{align*}
		\begin{equation*}
			r^{\gamma} H_{b}[U](r, z) = C_{\delta}^{-1} \int_{\R} U(t)[K_{r}(z - t) - d_{b}(t)] \, dt .
		\end{equation*}
		The term\nobreakspace \begin{math} r^{-\delta}U(z) \end{math}
		in\nobreakspace \begin{math} r^{\gamma} H_{b}[U] \end{math} produces the~fast term
		\begin{math} r^{-\gamma_{+}}U(z) \end{math} in~the field. Subtract it to compute the~slow
		trace. For~this trace and for~the field in~the central region we obtain
		\begin{align*}
			T_{b}U(z) &= \lim_{r \downarrow 0} \bigl[r^{\gamma} H_{b}[U](r, z) - r^{-\delta}U(z) \bigr]
			= O_{\mathrm{sc}}(Z^{b - \delta}L_{z}^{m + 1}),\\
			r^{\gamma} H_{b}[U](r, z) &= O_{\mathrm{sc}}(r^{b - \delta}(1 + \log r)^{m + 1})
			\qquad (|z| \le Cr, \ r \ge 2).
		\end{align*}
		Let\nobreakspace \begin{math} \chi \end{math} be a~smooth even cutoff supported
		in\nobreakspace \begin{math} (-1/2, 1/2) \end{math} with value one
		on\nobreakspace \begin{math} [-1/4, 1/4] \end{math}. For\nobreakspace each\nobreakspace \begin{math} R > 0 \end{math},
		the~identity \begin{math} \int_{\R} K_{r} = C_{\delta} r^{-\delta} \end{math} and~the
		oddness of~the linear\nobreakspace term with cutoff \begin{math} \chi((t - z)/R) \end{math} about
		\begin{math} z \end{math} give
		\begin{align*}
			&C_{\delta} \bigl[r^{\gamma} H_{b}[U](r, z) - r^{-\delta}U(z) \bigr]\\
			&= \int_{\R} \bigl\{[U(t) - U(z) - (t - z)U'(z)\chi((t - z)/R)]K_{r}(z - t)
			-U(t)d_{b}(t) \bigr\} \, dt .
		\end{align*}
		Keep the~last subtraction inside the~integral, as
		\begin{math} \int U(t)d_{b}(t) \, dt \end{math} may diverge on~its own. At
		scale\nobreakspace \begin{math} R = Z \end{math} the~limit to compute is
		\begin{equation*}
			C_{\delta} T_{b}U(z) = \int_{\R} \left[
			\frac{U(t) - U(z) - (t - z)U'(z)\chi((t - z)/Z)}{|t - z|^{1 + \delta}}
			-U(t)d_{b}(t) \right]dt .
		\end{equation*}
		The appropriate scales are\nobreakspace \begin{math} R = Z \end{math} for the\nobreakspace trace
		and\nobreakspace \begin{math} R = r \end{math} for~the central region. At~the point of differentiation
		we may freeze either scale, because the~odd subtraction integrates to\nobreakspace zero for\nobreakspace every choice
		of~scale. On\nobreakspace \begin{math} \lvert t \rvert > 4(1 + C)R \end{math} the mean\nobreakspace value theorem
		yields, for \begin{math} 0 \le \rho \le R \end{math},
		\begin{align*}
			|K_{\rho}(z - t) - d_{b}(t)|\lesssim
			\begin{cases}
				|t|^{-1 - \delta} &\textnormal{if }b < \delta,\\
				R|t|^{-2 - \delta} &\textnormal{if }b \ge \delta.
			\end{cases}
		\end{align*}
		By homogeneity these~bounds hold for\nobreakspace all\nobreakspace \begin{math} R \end{math}-scaled derivatives
		in\nobreakspace \begin{math} z, \rho \end{math}. Since\nobreakspace \begin{math} b < 1 + \delta \end{math},
		integration against \begin{math} \lvert U(t) \rvert \end{math} gives a~bound of
		\begin{math} O(R^{b - \delta}(1 + \log R)^{m}) \end{math}, also valid for~the term
		containing \begin{math} U(z) \end{math} in the\nobreakspace trace.
		On\nobreakspace \begin{math} \lvert t \rvert \le 4(1 + C)R \end{math} we have
		\begin{equation*}
			\int \lvert U(t) \rvert \, dt\lesssim R^{1 + b}(1 + \log R)^{m}, \qquad
			\int \lvert U(t) \rvert d_{b}(t) \, dt\lesssim R^{b - \delta}(1 + \log R)^{m + 1},
		\end{equation*}
		by\nobreakspace \begin{math} b > -1 \end{math} and, for~the second\nobreakspace integral, the~bound on
		\begin{math} \int_{1}^{4(1 + C)R}t^{b - 1 - \delta} \, dt \end{math}
		when\nobreakspace \begin{math} b \ge \delta \end{math}. The~central kernel everywhere and the\nobreakspace trace
		kernel on\nobreakspace \begin{math} \lvert t - z \rvert \ge R/8 \end{math} are
		\begin{math} O(R^{-1 - \delta}) \end{math} with scaled derivatives. To estimate
		the~singular part, we split only the~first fraction, using a~smooth~cutoff inside
		\begin{math} \lvert t - z \rvert \le R/4 \end{math}, equal to\nobreakspace one
		on\nobreakspace \begin{math} \lvert t - z \rvert \le R/8 \end{math}. Holding
		\begin{math} t - z \end{math} fixed there, Taylor's formula bounds the~numerator and~all
		scaled derivatives by \begin{math} C_{k} R^{b - 2}(1 + \log R)^{m} |t - z|^{2} \end{math}.
		For~the limit\nobreakspace \begin{math} r \downarrow 0 \end{math} we use
		\begin{math} K_{r}(t - z) \le |t - z|^{-1 - \delta} \end{math} on~this region. Since
		\begin{math} \int_{0}^{R} u^{1 - \delta}du = R^{2 - \delta}/(2 - \delta) \end{math},
		the~local contribution is bounded by
		\begin{math} O(R^{b - \delta}(1 + \log R)^{m}) \end{math}. On~the transition region the
		derivatives of~the smooth\nobreakspace cutoff of\nobreakspace order\nobreakspace \begin{math} i \end{math} cost at\nobreakspace most
		\begin{math} C_{i}R^{-i} \end{math}. Since~the above estimates and~the estimates for~the
		tails are uniform for\nobreakspace \begin{math} 0 < r \le R \end{math}, we can apply the~dominated
		convergence theorem and differentiate with respect to\nobreakspace \begin{math} z \end{math} on compact
		intervals. This~proves both~estimates. In\nobreakspace particular, in~the limiting
		case\nobreakspace \begin{math} b = \delta \end{math}, the~additional logarithm comes from~the
		subtraction.
		
		We now construct the corrections successively. Start
		with\nobreakspace \begin{math} A_{-1} = az \end{math} and a~smooth \begin{math} U_{0} \end{math}
		that~equals \begin{math} F(az) \end{math} for
		large\nobreakspace \begin{math} \lvert z \rvert \end{math}. For\nobreakspace \begin{math} 0 \le j < N \end{math},
		define
		\begin{equation*}
			A_{j} = A_{j - 1} + T_{b_{j}}U_{j}, \qquad
			U_{j + 1} = F(A_{j}) - F(A_{j - 1}) \quad \textnormal{for large } \lvert z \rvert ,
		\end{equation*}
		extending \begin{math} U_{j + 1} \end{math} smoothly by a~cutoff. Indeed, if
		\begin{math} U_{j} = O_{\mathrm{sc}}(Z^{b_{j}}L_{z}^{j}) \end{math}, then, since
		\begin{math} b_{j} - \delta = 1 - (j + 1) \theta \end{math},
		\begin{equation*}
			A_{j} - A_{j - 1} = O_{\mathrm{sc}}(Z^{1 - (j + 1) \theta}L_{z}^{j + 1}).
		\end{equation*}
		The finite sum of the increments gives
		$A_j/(az)=1+O_{\mathrm{sc}}(Z^{-\theta}L_z)$ on the ends, with
		$L_z=1+\log Z$. Hence, by taking the next cutoff sufficiently far out,
		each $A(\tau)=(1-\tau)A_{j-1}+\tau A_j$ has the sign of $z$,
		$|A(\tau)|\asymp Z$ and
		$|\partial_z^k A(\tau)|\lesssim_k Z^{1-k}$ uniformly in $0\le\tau\le1$.
		For each term in the $k$th derivative of $F'(A(\tau))$ the bound is
		\[
		|F^{(m+1)}(A(\tau))|
		\prod_{\ell=1}^m|\partial_z^{k_\ell}A(\tau)|
		\lesssim Z^{q-1-m}Z^{m-k}=Z^{q-1-k},
		\qquad \sum_{\ell=1}^m k_\ell=k .
		\]
		It follows that
		\begin{equation*}
			U_{j + 1} = (A_{j} - A_{j - 1}) \int_{0}^{1} F'(A_{j - 1} + t(A_{j} - A_{j - 1})) \, dt
			= O_{\mathrm{sc}}(Z^{q - (j + 1) \theta}L_{z}^{j + 1}),
		\end{equation*}
		which completes the~induction. Set
		\begin{equation*}
			A = A_{N - 1}, \qquad B = \sum_{j = 0}^{N - 1}U_{j}, \qquad
			h_{c} = azr^{-\gamma} + \sum_{j = 0}^{N - 1} H_{b_{j}}[U_{j}].
		\end{equation*}
		In~the central region the\nobreakspace \begin{math} j \end{math}th summand, together with~its scaled
		derivatives, is
		\begin{math} O(r^{1 - \gamma - (j + 1) \theta}(1 + \log r)^{j + 1}) \end{math} because
		\begin{math} b_{j} - \delta = 1 - (j + 1) \theta \end{math}. Summing gives the~central
		estimates, with~an additional factor\nobreakspace \begin{math} r^{-1} \end{math}
		for\nobreakspace \begin{math} \partial_{z} \end{math} without scaling. We also have
		\begin{math} B = O_{\mathrm{sc}}(Z^{q}) \end{math} by boundedness of~each
		\begin{math} Z^{-j \theta}L_{z}^{j} \end{math}.
		
		Beyond the~finitely many extension intervals, \begin{math} U_{0} = F(A_{-1}) \end{math} and
		\begin{math} U_{j} = F(A_{j - 1}) - F(A_{j - 2}) \end{math}
		for\nobreakspace \begin{math} 1 \le j \le N \end{math}. The cancellations in~the sum give
		\begin{math} B = F(A_{N - 2}) \end{math} there. The~strict
		inequality\nobreakspace \begin{math} \kappa < N \theta \end{math} leaves room to~absorb
		\begin{math} L_{z}^{N} \end{math} in~the estimate
		\begin{equation*}
			B - F(A) = -U_{N} = O_{\mathrm{sc}}(Z^{q - \kappa}).
		\end{equation*}
		From \begin{math} A' = a + O(Z^{-\theta}L_{z}) = a + o(1) \end{math} we see that the scale
		\begin{math} \lambda = (\lvert A \rvert /A_{\pm})^{1/p} \end{math} satisfies
		\begin{math} \lambda'/\lambda = A'/(pA) \sim 1/(pz) \end{math}.
		For\nobreakspace \begin{math} i \ge 1 \end{math}, repeated differentiation expresses
		\begin{math} \partial_{z}^{i} \lambda/\lambda \end{math} as a~finite linear combination of
		products of \begin{math} \partial_{z}^{k}A/A \end{math}, the~positive orders
		\begin{math} k \end{math} adding up\nobreakspace to\nobreakspace \begin{math} i \end{math}. The
		estimates\nobreakspace \begin{math} \lvert A \rvert \asymp Z \end{math} and
		\begin{math} \lvert \partial_{z}^{k} A \rvert \lesssim_{k} Z^{1 - k} \end{math} bound
		each~product by\nobreakspace \begin{math} O_{i}(Z^{-i}) \end{math}. Finally, the
		identity\nobreakspace \begin{math} pq = p + \delta \end{math} gives precisely the~signed coefficients
		of\nobreakspace \begin{math} h_{\ell} \end{math}, namely \begin{math} A, F(A) \end{math}.
		
		To check the Jacobi equation we use the convention of
		\cite[Appendix~B]{DDW}. On a cone hypersurface $S$ of dimension $m$ it gives
		\begin{equation*}
			J_{S} f(P) = \PV \int_{S}
			\frac{f(Y) - (\nu(P) \cdot \nu(Y))f(P)}{|P - Y|^{m + 1 + s}} \, d \sigma(Y).
		\end{equation*}
		Set $w=r^{-\gamma}$ and $\mathcal C=\Sigma\times\R$.
		By \textbf{Lemma~\ref{lem:6-product}} and $J_\Sigma w=0$,
		\[
		J_{\mathcal C}w=0,\qquad J_{\mathcal C}(zw)=0 .
		\]
		We verify the required absolute integrability below.
		
		\hypertarget{anchor:6-1}{For inversion on a~cone}, let\nobreakspace \begin{math} m = \dim S \end{math},
		\begin{math} h = m + 1 + s \end{math}, \begin{math} k = m - 1 - s \end{math},
		\begin{math} I(Y) = Y/|Y|^{2} \end{math} and\nobreakspace \begin{math} P' = I(P) \end{math}. The~surface
		and distance factors are
		\begin{equation*}
			d \sigma(IY) = |Y|^{-2m}d \sigma(Y), \qquad
			|P - IY| = \frac{|P|}{|Y|}|P' - Y|, \qquad \nu(IY) = \nu(Y).
		\end{equation*}
		With\nobreakspace \begin{math} \hat{Y} = Y/\lvert Y \rvert \end{math} we have
		\begin{math} DI = |Y|^{-2}(\mathrm{Id} - 2 \hat{Y} \otimes \hat{Y}) \end{math},
		and $\nu$ is constant on rays. In the Jacobi integral put
		$Q=IY$. Then $\mathfrak Kf(Q)=|Y|^k f(Y)$ and
		\[
		|P-Q|^{-h}d\sigma(Q)
		=|P|^{-h}|Y|^{h-2m}|P'-Y|^{-h}d\sigma(Y)
		=|P|^{-h}|Y|^{-k}|P'-Y|^{-h}d\sigma(Y).
		\]
		Since $\mathfrak Kf(P)=|P'|^k f(P')$, we obtain
		\begin{equation*}
			|P|^{h}J_{S}(\mathfrak{K}f)(P) = J_{S} f(P') + f(P') \PV \int_{S}
			\nu(P') \cdot \nu(Y) \frac{1 - (|P'|/|Y|)^{k}}{|P' - Y|^{h}} \, d \sigma(Y).
		\end{equation*}
		By dilation we may assume that\nobreakspace \begin{math} \lvert P' \rvert = 1 \end{math}. We denote
		the~last integrand by\nobreakspace \begin{math} G(Y) \end{math}.
		Since\nobreakspace \begin{math} h + k = 2m \end{math}, we have
		\begin{equation*}
			G(IY)|Y|^{-2m}
			= \frac{\nu(P') \cdot \nu(Y)}{|P' - Y|^{h}}(1 - |Y|^{k})|Y|^{-k} = -G(Y).
		\end{equation*}
		The~region defined by\nobreakspace \begin{math} a < \lvert Y \rvert < 1/a \end{math} and
		\begin{math} \lvert P' - Y \rvert /\sqrt{\lvert Y \rvert } > \epsilon \end{math} is
		invariant under \begin{math} I \end{math}, so the~integral over it vanishes. The~radial
		bounds at\nobreakspace zero and infinity are
		\begin{math} O(\rho^{m - 1} + \rho^{m - 1 - k}) = O(\rho^{m - 1} + \rho^{s}) \end{math} and
		\begin{math} O(\rho^{m - 1 - h} + \rho^{m - 1 - h - k}) = O(\rho^{-2 - s} + \rho^{-m - 1}) \end{math},
		respectively. Both~are integrable for\nobreakspace every\nobreakspace \begin{math} m \ge 1 \end{math}.
		Near\nobreakspace \begin{math} P' \end{math} the~inverted and invariant cutoffs each~differ from~the
		corresponding ball cutoff only in a~shell of thickness
		\begin{math} O_{P}(\epsilon^{2}) \end{math}. On~this shell the~numerator
		is\nobreakspace \begin{math} O_{P}(\epsilon) \end{math}, so the~shell contributes at\nobreakspace most
		\begin{math} O_{P}(\epsilon^{m + 1} \epsilon \, \epsilon^{-h}) = O_{P}(\epsilon^{1 - s}) \end{math}.
		Hence \begin{math} J_{S}(\mathfrak{K}f)(P) = |P|^{-h}J_{S}f(P') \end{math} whenever
		the~endpoint integrals converge.
		
		On~the cylinder \begin{math} m = 7 \end{math} and\nobreakspace \begin{math} k = 6 - s \end{math},
		and~the horizontal radius of\nobreakspace \begin{math} I(Y) \end{math}
		is\nobreakspace \begin{math} r/|Y|^{2} \end{math}. Since
		\begin{math} 2 \gamma - k = -1 - \delta \end{math}, we obtain
		\begin{math} \mathfrak{K} w = r^{-\gamma}(r^{2} + z^{2})^{-(1 + \delta)/2} \end{math},
		the~kernel in\nobreakspace \begin{math} H_{b}[U] \end{math} with pole at\nobreakspace zero. Translation gives
		the~kernel \begin{math} W_{t} = r^{-\gamma}K_{r}(z - t) \end{math} with pole at~any
		prescribed height\nobreakspace \begin{math} t \end{math}. To~verify integrability at~the pole, write
		\begin{equation*}
			r = R \sin \varphi, \qquad z - t = R \cos \varphi, \qquad
			d \sigma = R^{6} \sin^{5} \varphi \, dR \, d \varphi \, dS_\Lambda ,
		\end{equation*}
		where\nobreakspace \begin{math} 0 < \varphi < \pi \end{math} and\nobreakspace \begin{math} dS_\Lambda \end{math}
		denotes area\nobreakspace measure on~the link \begin{math} \Sigma \cap S^{6} \end{math}. The~condition
		\begin{math} \gamma < 6 \end{math} makes \begin{math} \sin^{5 - \gamma} \varphi \end{math}
		integrable, giving on\nobreakspace \begin{math} u < R < 2u \end{math}
		\begin{align*}
			\int \lvert W_{t} \rvert \, d \sigma &\le C u^{6 - \gamma - \delta} = C u^{6 - \gamma_{+}},\\
			\int \lvert w \rvert \, d \sigma &\le C u^{7 - \gamma}, \qquad
			\int \lvert zw \rvert \, d \sigma \le C(\lvert t \rvert + 2u)u^{7 - \gamma}.
		\end{align*}
		For fixed\nobreakspace \begin{math} t \end{math} the~bounds sum over~the dyadic annuli at\nobreakspace zero
		by\nobreakspace \begin{math} \gamma_{+} < 6 \end{math}. At\nobreakspace infinity the~extra Jacobi
		weight\nobreakspace \begin{math} O(u^{-8 - s}) \end{math} gives a~bound of
		\begin{math} O(u^{-\gamma - s}) \end{math} even for~the last\nobreakspace term
		when\nobreakspace \begin{math} u > 1 + \lvert t \rvert \end{math}. This~justifies passing to~the limits
		at both\nobreakspace endpoints for\nobreakspace \begin{math} w, zw \end{math} and for~the Kelvin\nobreakspace transform
		of\nobreakspace \begin{math} w \end{math}. A~translation along~the axis yields
		\begin{math} J_{\mathcal{C}}W_{t} = 0 \end{math}.
		
		To superpose the~translates, write
		\begin{equation*}
			G_{t}(Y) = r_{Y}^{-\gamma}[K_{r_{Y}}(z_{Y} - t) - d_{b}(t)].
		\end{equation*}
		The~subtracted term is a~scalar multiple of\nobreakspace \begin{math} w \end{math}.
		For\nobreakspace any\nobreakspace \begin{math} C^{2} \end{math} field the~linear part is odd in~the seven tangent
		variables. The~tangent coordinates used above give the~following bound for~the integral
		of~the remainder over a~ball of radius\nobreakspace \begin{math} \epsilon \end{math},
		\begin{equation*}
			C \int_{0}^{\epsilon} u^{6 + 2 - 8 - s} \, du = O(\epsilon^{1 - s}).
		\end{equation*}
		At a~regular target, \begin{math} J_{\mathcal{C}} \end{math} is therefore continuous with
		respect to~the local \begin{math} C^{2} \end{math} norm and~the weighted integral
		\begin{math} \int \lvert f(Y) \rvert (1 + \lvert Y \rvert )^{-8 - s} \, d \sigma(Y) \end{math}
		taken together. When\nobreakspace \begin{math} \lvert t \rvert \ge 2 \end{math}
		and\nobreakspace \begin{math} \lvert Y \rvert \le \lvert t \rvert /2 \end{math}, the~bracket is
		\begin{math} O(|t|^{-1 - \delta}) \end{math} for\nobreakspace \begin{math} b < \delta \end{math} and
		\begin{math} O(|Y||t|^{-2 - \delta}) \end{math} otherwise. The~weighted integral of
		\begin{math} r_{Y}^{-\gamma}(1 + \lvert Y \rvert ) \end{math} converges, with at\nobreakspace most
		\begin{math} O(R^{-\gamma - s}) \end{math} from~each dyadic shell of
		radius\nobreakspace \begin{math} R \ge 1 \end{math}.
		For\nobreakspace \begin{math} \lvert Y \rvert > \lvert t \rvert /2 \end{math} the substitution
		\begin{math} Y = \lvert t \rvert Y' \end{math} gives
		\begin{equation*}
			C|t|^{7 - 8 - s - \gamma - 1 - \delta} = C|t|^{-\gamma - 2 - \delta - s},
		\end{equation*}
		since~the annular bounds give integrability at~the scaled poles and~the rescaled weight is
		bounded by\nobreakspace \begin{math} |Y'|^{-8 - s} \end{math}. On compact regular charts the~decay for
		large\nobreakspace \begin{math} \lvert t \rvert \end{math} agrees with~that in~the inner\nobreakspace region through
		two derivatives. Indeed, for\nobreakspace \begin{math} \lvert Y \rvert \le \lvert t \rvert /2 \end{math}
		and\nobreakspace \begin{math} b \ge \delta \end{math} the~bracket is
		\begin{equation*}
			|t|^{-1 - \delta} \left[\left(1 - \frac{2z_{Y}}{t} + \frac{|Y|^{2}}{t^{2}} \right)^{-(1 + \delta)/2} - 1 \right].
		\end{equation*}
		The~expression raised to a~power is bounded\nobreakspace below by\nobreakspace \begin{math} 1/4 \end{math}. On
		each\nobreakspace compact chart the~bracket and~its derivatives of~every fixed\nobreakspace order
		are\nobreakspace \begin{math} O(|t|^{-1}) \end{math}. For\nobreakspace \begin{math} b < \delta \end{math}
		the~same~argument without the subtraction gives\nobreakspace \begin{math} O(1) \end{math}. In\nobreakspace particular
		the~lifts are smooth in~each regular chart. For bounded \begin{math} t \end{math}, local
		smoothness and~the estimates at~the translated pole give uniform bounds in\nobreakspace both norms.
		
		These~bounds in\nobreakspace \begin{math} t \end{math} are integrable against
		\begin{math} \lvert U(t) \rvert \end{math} because \begin{math} b < 1 + \delta \end{math}
		and~the subtraction applies for\nobreakspace \begin{math} b \ge \delta \end{math}. Fubini's theorem
		therefore applies to~the superposition at each\nobreakspace fixed ball cutoff. Removing the~cutoff of
		radius\nobreakspace \begin{math} \epsilon \end{math} introduces an~error bounded
		by\nobreakspace \begin{math} C \epsilon^{1 - s} \end{math} times the~integral of~the local
		\begin{math} C^{2} \end{math} norm against \begin{math} \lvert U \rvert \end{math}. It
		follows that
		\begin{equation*}
			J_{\mathcal{C}} H_{b}[U](P) =
			C_{\delta}^{-1} \int_{\R} U(t) J_{\mathcal{C}}G_{t}(P) \, dt = 0 .
		\end{equation*}
		Thus \begin{math} h_{c} \end{math} is a~Jacobi~field.
		
		Near~the axis the subtractions \begin{math} d_{b_{j}} \end{math} in~the lifts cancel those
		in~the slow traces. The\nobreakspace trace formula expresses the~error
		\begin{math} r^{\gamma} h_{c} - A - r^{-\delta}B \end{math} as
		\begin{equation*}
			\frac{1}{C_{\delta}} \int_{\R}
			[B(z + t) - B(z) - tB'(z)\chi(t/Z)][K_{r}(t) - K_{0}(t)] \, dt.
		\end{equation*}
		For\nobreakspace each\nobreakspace \begin{math} j \end{math}, subtract the\nobreakspace trace integral from~the integral at~finite
		\begin{math} r \end{math}, keeping the~cutoff scale\nobreakspace \begin{math} Z \end{math} fixed.
		The~terms \begin{math} U_{j}(z + t)d_{b_{j}}(z + t) \end{math} cancel before integration,
		and~the remaining numerators add to~the displayed numerator. The linear\nobreakspace term has zero
		integral on symmetric truncated intervals, including
		for\nobreakspace \begin{math} \delta \ge 1 \end{math}. After this subtraction the~bracket vanishes to
		second\nobreakspace order, so the~integral converges at\nobreakspace zero since\nobreakspace \begin{math} \delta < 2 \end{math}.
		For\nobreakspace \begin{math} \lvert t \rvert \le Z/4 \end{math} Taylor's formula bounds the~bracket
		by\nobreakspace \begin{math} CZ^{q - 2}t^{2} \end{math}.
		For\nobreakspace \begin{math} \lvert t \rvert > Z/4 \end{math}, \begin{math} r \le cZ \end{math}, by~the
		mean\nobreakspace value theorem we have
		\begin{math} |K_{r} - K_{0}| \le Cr^{2}|t|^{-3 - \delta} \end{math}, and~the bracket
		is\nobreakspace \begin{math} O((Z + \lvert t \rvert )^{q}) \end{math}. Hence we obtain the~following
		bounds for~the two\nobreakspace integrals
		\begin{align*}
			CZ^{q - 2} \int_{\R}t^{2}|K_{r}(t) - K_{0}(t)| \, dt
			&= CZ^{q - 2}r^{2 - \delta} \int_{\R}v^{2}|K_{1}(v) - K_{0}(v)| \, dv,\\
			Cr^{2} \int_{|t| > Z/4}(Z + |t|)^{q}|t|^{-3 - \delta} \, dt
			&\le Cr^{2}Z^{q - 2 - \delta} \le CZ^{q - 2}r^{2 - \delta}.
		\end{align*}
		The first\nobreakspace integral in\nobreakspace \begin{math} v \end{math} converges at\nobreakspace zero because
		\begin{math} \delta < 2 \end{math} and at\nobreakspace infinity because
		\begin{math} \delta > 0 \end{math}. For~the second we
		use\nobreakspace \begin{math} q < 2 + \delta \end{math}. For\nobreakspace \begin{math} t \ne 0 \end{math} and
		each\nobreakspace fixed\nobreakspace \begin{math} i, j \ge 0 \end{math}, we have
		\begin{equation*}
			|(r \partial_{r})^{i} \partial_{t}^{j}(K_{r} - K_{0})(t)|
			\le C_{ij}|t|^{-1 - \delta - j} \min \{1, r^{2}/t^{2}\}.
		\end{equation*}
		On\nobreakspace \begin{math} \lvert t \rvert \ge r \end{math} write
		\begin{math} K_{r} - K_{0} = |t|^{-1 - \delta}[(1 + (r/t)^{2})^{-(1 + \delta)/2} - 1] \end{math}.
		The~expression in brackets is\nobreakspace \begin{math} (r/t)^{2} \end{math} times a~smooth~function
		of\nobreakspace \begin{math} (r/t)^{2} \in [0, 1] \end{math}.
		On\nobreakspace \begin{math} \lvert t \rvert < r \end{math} rescale \begin{math} t \end{math}
		by\nobreakspace \begin{math} r \end{math}. The derivatives of\nobreakspace \begin{math} K_{r} \end{math} are then
		bounded by \begin{math} C_{ij}r^{-1 - \delta - j} \end{math} and~those
		of\nobreakspace \begin{math} K_{0} \end{math} by \begin{math} C_{ij}|t|^{-1 - \delta - j} \end{math}.
		
		To differentiate in\nobreakspace \begin{math} z \end{math}, insert a~smooth~cutoff equal to\nobreakspace one
		on\nobreakspace \begin{math} \lvert t \rvert \le Z/8 \end{math} and vanishing
		on\nobreakspace \begin{math} \lvert t \rvert \ge Z/4 \end{math}. In~the inner\nobreakspace region keep
		\begin{math} t \end{math} fixed. The\nobreakspace \begin{math} j \end{math}th derivative of~the
		Taylor\nobreakspace remainder is bounded by\nobreakspace \begin{math} C_{j}Z^{q - 2 - j}t^{2} \end{math} because
		\begin{math} \lvert \partial_{z}^{j + 2}B \rvert \lesssim_{j} Z^{q - 2 - j} \end{math}
		there. In~the outer\nobreakspace region hold \begin{math} u = z + t \end{math} fixed to~avoid
		differentiating \begin{math} B(u) \end{math} near\nobreakspace zero. Each differentiation of~the kernel
		or cutoff gains a~factor\nobreakspace \begin{math} O(Z^{-1}) \end{math}
		since\nobreakspace \begin{math} \lvert t \rvert \ge Z/8 \end{math}. The coefficients
		at\nobreakspace \begin{math} z \end{math} satisfy
		\begin{math} \lvert \partial_{z}^{j} B(z) \rvert \lesssim_{j} Z^{q - j} \end{math}. Thus
		the~bounds persist through any~fixed number of~scaled derivatives.
		
		Multiplication by\nobreakspace \begin{math} r^{-\gamma} \end{math} gives the~expansion at~the axis
		with\nobreakspace \begin{math} E = B - F(A) \end{math}. For fixed\nobreakspace \begin{math} M \end{math} we have
		\begin{math} M \lambda/Z = O_{M}(Z^{1/p - 1}) \to 0 \end{math}
		since\nobreakspace \begin{math} p > 1 \end{math}. We may therefore integrate the~expansion and~its
		differentiated bounds on \begin{math} 0 < r \le M \lambda \end{math} for
		large\nobreakspace \begin{math} Z \end{math} against \begin{math} r^{5} \, dr \end{math}. The~relations
		\begin{math} \gamma_{+} < 6 \end{math} and
		\begin{math} Z^{q} \asymp \lambda^{1 + \gamma_{+}} \end{math} give bounds by constant
		multiples of
		\begin{equation*}
			Z^{q - \kappa} \lambda^{6 - \gamma_{+}} \asymp \lambda^{7}Z^{-\kappa},
			\qquad Z^{q - 2} \lambda^{8 - \gamma_{+}} \asymp \lambda^{9}Z^{-2}.
		\end{equation*}
		For $z$ on a bounded interval use the difference formula above
		with a fixed smooth cutoff. On $|t|\le1$ the Taylor remainder
		and its $z$-derivatives are $O(t^2)$ near zero. Its integral
		against $(r\partial_r)^i(K_r-K_0)$ is $O(r^{2-\delta})$
		by the same rescaling. Off a neighborhood of zero the integrand
		is bounded by $C_{i,j}r^2(1+|t|)^{q-3-\delta}$, which is integrable.
		The trace coefficients and their derivatives are bounded on this
		interval. Multiplication by $r^{-\gamma}$ and addition of the two
		trace terms give the asserted estimate. Integrability follows from
		$\gamma_+<6$.
		
	\end{proof}
	
	\section{Ordered exterior graph barriers}\label{sec:7-1}
	We construct two~ordered barriers outside a sufficiently large\nobreakspace ball. First we join
	the~central portions of~the stationary caps to~the Jacobi\nobreakspace field on~the cylinder from
	Section~\ref{sec:6-1}. We then estimate the~curvature error and use a~positive comparison
	field to~obtain the~barriers.
	
	\begin{definition}\label{def:7-1}
		Set\nobreakspace \begin{math} \mu = (5 - s)/2 \end{math} and
		choose\nobreakspace \begin{math} 3/2 < \gamma < \mu \end{math}. Define the~remaining parameters
		by\nobreakspace \begin{math} p = 1 + \gamma \end{math},
		\begin{math} \gamma_{+} = 2 \mu - \gamma \end{math},
		\begin{math} \delta = \gamma_{+}-\gamma \end{math}
		and\nobreakspace \begin{math} q = 1 + \delta/p \end{math}, with\nobreakspace \begin{math} 0 < s < 1 \end{math}.
		Choose
		\begin{equation*}
			\gamma < \beta < \min (\mu, 2 \gamma - 1), \qquad
			0 < e < \min (1/4, 2 \gamma - 1 - \beta, 2 \gamma + 1 - \gamma_{+}).
		\end{equation*}
		This~choice is possible because \begin{math} \gamma < \mu \end{math},
		\begin{math} \gamma > 1 \end{math} and
		\begin{math} 2 \gamma + 1 - \gamma_{+} = 3 \gamma - 4 + s > 1/2 \end{math}. We impose
		the~following assumptions on~the cone and~the two~caps.
		
		\begin{enumerate}
			\item The cone \begin{math} C = \{\lvert y \rvert > \alpha \lvert x \rvert \} \subset \R^{4} \times \R^{3} \end{math}, \begin{math} \alpha > 0 \end{math}, is stationary. On \begin{math} \Sigma = \partial C \setminus \{0\} \end{math} we use the homogeneous normal into\nobreakspace \begin{math} C \end{math} and the radius\nobreakspace \begin{math} r = \lvert X \rvert \end{math}. For \begin{math} \eta \in \{\gamma, \beta, \gamma_{+}\} \end{math}, we assume that the coefficient in \begin{math} J_{\Sigma} r^{-\eta} = c_{s}(\eta)r^{-\eta - 1 - s} \end{math} satisfies \begin{math} c_{s}(\gamma) = c_{s}(\gamma_{+}) = 0 \end{math} and\nobreakspace \begin{math} c_{s}(\beta) < 0 \end{math}.
			\item In each\nobreakspace chamber there is a smooth properly embedded stationary cap \begin{math} S_{\pm} \end{math} without boundary, bounding a phase, invariant under \begin{math} O(4) \times O(3) \end{math}, with compact\nobreakspace core, one\nobreakspace end, positive minimum radius and area growth \begin{math} O(R^{6}) \end{math}. Its nested dilates foliate the chamber and converge smoothly on rescaled annuli to the cone as the scale decreases to zero. With the inward orientation, we have\nobreakspace \begin{math} P \cdot \nu(P) > 0 \end{math}.
			\item With respect to the common normal to\nobreakspace \begin{math} \Sigma \end{math}, the signed heights of the two ends satisfy
			\begin{equation*}
				h_{\pm}(r) = \pm(A_{\pm} r^{-\gamma} + B_{\pm} r^{-\gamma_{+}}) + O_{\mathrm{sc}}(r^{-2 \gamma - 1 + e}), \qquad A_{\pm} > 0.
			\end{equation*}
			The~error estimate holds through six scaled derivatives.
		\end{enumerate}
		
		Here we say that a~surface is stationary if~its exterior-minus-interior curvature for~the
		fractional\nobreakspace perimeter vanishes without a~volume constraint. We use ambient-ball
		principal\nobreakspace values at regular points, the~subgraph convention
		for\nobreakspace \begin{math} H_{s}[u] \end{math}, and~the Jacobi\nobreakspace operator of Section~\ref{sec:3-1} with
		kernel\nobreakspace \begin{math} |P - Q|^{-N - s} \end{math} in ambient
		dimension\nobreakspace \begin{math} N \end{math}. Its~fields are\nobreakspace \begin{math} C^{2} \end{math} near~the
		target with both\nobreakspace terms absolutely integrable away from it, including at singularities.
		On~the cylinder the~normal is\nobreakspace \begin{math} (\nu_{\Sigma}, 0) \end{math} and~the singular
		set is~the vertical axis.
		
		For completeness, at a unit target the radial integrals controlling each
		source power at the vertex and at infinity are
		$\int_0^{1/2}r^{5-\eta}dr$ and $\int_2^\infty r^{-2-s-\eta}dr$,
		respectively. Both converge since
		$0<\gamma<\beta<\mu<\gamma_+<7/2$. The normal term is
		bounded near the vertex and its tail is integrable. Near the target
		the odd linear term cancels and the quadratic remainder is integrable
		since $\int_0^1 t^{-s}dt<\infty$.
	\end{definition}
	
	\begin{lemma}[Concave cutoff]\label{lem:7-cutoff}
		Let $S$ be a smooth properly embedded noncompact hypersurface without
		boundary in $\R^7$, equipped with a smooth unit normal,
		and $0<s<1$. Suppose $v,f$ are smooth positive functions on $S$
		satisfying $\int_S(1+v+f)(1+|Q|)^{-7-s}\,d\sigma(Q)<\infty$,
		with $J_Sv=0$, $J_S f<0$ outside a compact set and $b=f/v\to0$
		at infinity. There is a positive smooth $\psi=vF(b)$, invariant
		under every common symmetry of $v,f$, with $J_S\psi<0$ everywhere.
		At large radii $\psi=f$ and $J_S\psi\le J_Sf$. Both $\psi$ and
		$-J_S\psi$ are bounded below by positive constants on each compact set.
	\end{lemma}
	\begin{proof}
		Choose $R$ so that $S\cap B_R$ is nonempty and $J_S f<0$ on
		$S\setminus B_R$. By
		properness we may take \begin{math} 0 < b_{*} < \min_{S \cap \overline{B}_{R}}b \end{math}.
		Define \begin{math} F(t) = \int_{0}^{t} \eta(u) \, du \end{math}
		with\nobreakspace \begin{math} \eta \end{math} smooth and nonincreasing, equal to\nobreakspace one near\nobreakspace zero,
		positive below \begin{math} b_{*} \end{math} and zero
		on\nobreakspace \begin{math} [b_{*}, \infty) \end{math}. This~makes \begin{math} F \end{math} concave.
		Using $f=vb$ and $J_Sv=0$, subtract the tangent line to $F$ at $b(P)$ to get
		\begin{align*}
			J_S\psi(P)-F'(b(P))J_S f(P)
			&=\int_S\frac{v(Q)D_F(P,Q)}{|P-Q|^{7+s}}\,d\sigma(Q),\\
			D_F(P,Q)&=F(b(Q))-F(b(P))\\
			&\quad-F'(b(P))(b(Q)-b(P))\le0 .
		\end{align*}
		Indeed, the evaluation terms cancel after also subtracting
		$[F(b(P))-b(P)F'(b(P))]J_Sv(P)=0$.
		The integrand is absolutely integrable since $D_F=O_P(|P-Q|^2)$
		near the target and $0\le F(t)\le t$ for $t\ge0$.
		If $b(P)<b_*$, then $P\notin B_R$, $F'(b(P))>0$, and $J_Sf(P)<0$.
		Otherwise $F'(b(P))=0$ and $D_F(P,Q)<0$ for all sufficiently distant
		$Q$. For large $|P|$, $F(b(P))=b(P)$ and $F'(b(P))=1$, as required.
		Continuity of $J_S\psi$ follows by subtracting the odd linear term
		locally, with a uniform $O(\epsilon^{1-s})$ error on compact target
		sets, and by dominated convergence elsewhere. Compactness gives the
		claimed lower bounds.
	\end{proof}
	
	\begin{proposition}\label{prop:7-1}
		Under~the assumptions in \textbf{Definition~\ref{def:7-1}}, there exist smooth
		\begin{math} O(4) \times O(3) \end{math}-invariant graphs
		\begin{math} L < u_{0} < U \end{math} on\nobreakspace \begin{math} \R^{7} \end{math}.
		With\nobreakspace \begin{math} r = \lvert X \rvert \end{math}, we have
		\begin{equation*}
			\lvert \nabla u_{0} \rvert \le C(1 + r)^{p - 1}, \qquad U - L \le C(1 + r)^{\gamma - \beta}, \qquad
			H_{s}[L] \le -c r^{-1 - \beta - s}, \quad H_{s}[U] \ge c r^{-1 - \beta - s}
		\end{equation*}
		where~the curvature estimates hold outside a~ball. Both~barriers
		are\nobreakspace \begin{math} O((1 + r)^{p}) \end{math}. Moreover, they
		are\nobreakspace \begin{math} \ge c_{K}r^{p} \end{math} on compact angular subcones of~the positive
		chamber and\nobreakspace \begin{math} \le -c_{K}r^{p} \end{math} on~those of~the negative chamber
		for\nobreakspace all sufficiently large\nobreakspace \begin{math} r \end{math}. In~each large dyadic base annulus
		both are\nobreakspace \begin{math} O(r) \end{math} on the\nobreakspace same conical tube of
		width\nobreakspace \begin{math} c r^{1 - \gamma} \end{math} and volume
		\begin{math} \ge c'r^{8 - p} \end{math}.
	\end{proposition}
	\begin{proof}
		Apply \textbf{Proposition~\ref{prop:6-1}} with\nobreakspace \begin{math} a = 1 \end{math} and~any
		admissible \begin{math} \kappa \end{math}.
		Write\nobreakspace \begin{math} Z = 2 + \lvert z \rvert \end{math},
		\begin{math} \rho(r) = r^{-1 - \beta - s} \end{math}
		and\nobreakspace \begin{math} r = \lvert X \rvert \end{math} on~the core. On~the conical ends
		\begin{math} r \end{math} denotes the~footpoint radius, which is comparable
		to\nobreakspace \begin{math} \lvert X \rvert \end{math}. We use
		\begin{equation*}
			\lambda^{p} \asymp Z, \quad 1 + \beta + e < 2 \gamma < \kappa p, \quad
			2p < 7, \quad 2 \beta + 1 < 6, \quad \gamma_{+} < 7/2 .
		\end{equation*}
		
		\textit{A positive cap field.} On~either stationary cap, let
		\begin{math} v(Q) = Q \cdot \nu_{S}(Q) > 0 \end{math} for~the inward orientation. The
		stationary-boundary assertion of \textbf{Lemma~\ref{lem:4-1}} applies by smoothness,
		properness and~the estimate
		\begin{math} \lvert S \cap B_{T} \rvert \lesssim T^{6} \end{math} in
		\textbf{Definition~\ref{def:7-1}}. Thus \begin{math} J_{S}v = 0 \end{math}. For~this
		calculation choose the normal\nobreakspace \begin{math} n \end{math} to~the cone pointing into~the
		chamber containing the~cap. The~leading coefficient of~the cap height is
		then\nobreakspace \begin{math} A_{\pm} > 0 \end{math}. On~the end
		\begin{math} Q = r \omega + h(r)n \end{math} we have
		\begin{equation*}
			\nu_{S} = \frac{n - h'\omega}{\sqrt{1 + (h')^{2}}}, \qquad
			v = \frac{h - rh'}{\sqrt{1 + (h')^{2}}} \sim A r^{-\gamma},
			\qquad A = (1 + \gamma)A_{\pm} > 0 .
		\end{equation*}
		Fix\nobreakspace \begin{math} B > 0 \end{math}. Choose a~smooth positive invariant
		function\nobreakspace \begin{math} b \end{math} on\nobreakspace \begin{math} S \end{math} that~agrees on~the end with
		\begin{equation*}
			b(Q) = Br^{-\beta}/v(Q) \sim (B/A)r^{\gamma - \beta} \longrightarrow 0 .
		\end{equation*}
		Set \begin{math} f_{R}(Y) = R^{\beta}(vb)(RY) \end{math}. Then
		\begin{math} |f_{R}(Y)|\lesssim |Y|^{-\beta} \end{math}, and
		\begin{math} f_{R} \longrightarrow B|Y|^{-\beta} \end{math}
		in\nobreakspace \begin{math} C^{2} \end{math} on compact annuli. Indeed, the~rescaled end converges
		to~the cone, and on~this end \begin{math} vb \end{math} is exactly a~power of~the cone
		radius. For\nobreakspace \begin{math} \lvert P \rvert = R \end{math} we claim
		\begin{equation*}
			R^{1 + s + \beta}J_{S}(vb)(P) = J_{S/R}f_{R}(P/R) \longrightarrow Bc_{s}(\beta) < 0.
		\end{equation*}
		The area\nobreakspace bound \begin{math} \lvert (S/R) \cap B_{u} \rvert \lesssim u^{6} \end{math}
		permits summation over shells at~the vertex and at\nobreakspace infinity. At~the target we subtract
		the~odd linear\nobreakspace term. The~three discarded integrals are bounded, respectively, by
		\begin{equation*}
			C \sum_{k \ge 0}(2^{-k} \epsilon)^{6 - \beta}, \qquad
			C \sum_{k \ge 0}(2^{k}T)^{-1 - s}, \qquad C \int_{0}^{\epsilon} u^{-s} \, du .
		\end{equation*}
		The two sums vanish in\nobreakspace the\nobreakspace limit by\nobreakspace \begin{math} \beta < 6 \end{math}
		and\nobreakspace \begin{math} s > 0 \end{math}, respectively. The~integral tends to\nobreakspace zero
		by\nobreakspace \begin{math} s < 1 \end{math}. On~the remaining compact annuli, the~charts and fields
		converge in\nobreakspace \begin{math} C^{2} \end{math}. The~normalized targets can accumulate only
		on the unit link, where the limit is constant. In particular
		$J_S(vb)\le -c|P|^{-1-s-\beta}$ for all sufficiently large $|P|$.
		Both $v$ and $vb$ are bounded, so the area growth gives absolute
		convergence away from the target. Applying
		\textbf{Lemma~\ref{lem:7-cutoff}} to $f=vb$ yields a smooth positive
		invariant field $\psi_M$ such that for all sufficiently large $M$
		\begin{equation*}
			-J_{S} \psi_{M}(P) \ge c \langle P \rangle^{-1 - s - \beta}, \qquad
			\psi_{M}(Q) = Br^{-\beta} \quad \textnormal{for all }r \ge 2M.
		\end{equation*}
		
		\textit{The joined slices.}
		We construct the epigraph first. For each cap choose the phase
		towards which its inward normal points. Since dilations foliate
		the chamber, every ray in the chamber meets the cap once, and
		$Q\cdot\nu_S(Q)>0$ puts the larger radii in the chosen phase.
		Hence the ball about the origin of radius $\min_S|Q|$ lies in
		its complement. We take the complement of the positive phase at
		large positive heights and the negative phase itself at large negative
		heights. In both cases the exterior normal approaches the common
		normal $\nu_\Sigma$ pointing into $C$.
		
		In~the variable\nobreakspace \begin{math} u = r/\lambda(z) \end{math} choose a~smooth~cutoff
		\begin{math} \chi(u) \end{math} increasing from\nobreakspace zero on\nobreakspace \begin{math} u \le 2M \end{math}
		to\nobreakspace one on\nobreakspace \begin{math} u \ge 4M \end{math}. At~the two~ends we write
		\begin{equation*}
			h_{\mathrm{cap}} = \lambda h_{\pm}(u), \quad R = h_{\mathrm{cap}} - h_{\ell}, \qquad
			h = h_{\mathrm{cap}} + \chi D, \quad R^{*} = \chi R .
		\end{equation*}
		We leave the~central part of~the cap unchanged. For\nobreakspace \begin{math} u \ge 4M \end{math} we
		have\nobreakspace \begin{math} h = h_{c} + R^{*} \end{math}, and\nobreakspace \begin{math} R^{*} \end{math} extends
		by\nobreakspace zero to~the axis. By dilation and
		\begin{math} Z^{q} \asymp \lambda^{1 + \gamma_{+}} \end{math}, we have
		\begin{equation*}
			|R^{*}|_{\mathrm{sc}}\lesssim \lambda^{2p - e}r^{-2 \gamma - 1 + e}, \qquad
			|D|_{\mathrm{sc}}\lesssim Zr^{-\gamma}
			[(\lambda/r)^{\delta}(r/Z)^{2} + Z^{-\kappa}]
			\quad \textnormal{for all }M \lambda \le r \le cZ.
		\end{equation*}
		The first\nobreakspace bound holds on~the entire end. We take scaled derivatives
		\begin{math} r \partial_{r}, Z \partial_{z} \end{math} through total order six. The~error
		from dilating the~cap is \begin{math} \lambda(r/\lambda)^{-2 \gamma - 1 + e} \end{math}.
		In~the estimate of \textbf{Proposition~\ref{prop:6-1}}, dividing the two\nobreakspace terms
		by\nobreakspace \begin{math} Zr^{-\gamma} \end{math} gives the~bounds
		\begin{equation*}
			Z^{q - 1}r^{-\delta} \bigl[(r/Z)^{2} + Z^{-\kappa} \bigr]
			\lesssim (\lambda/r)^{\delta} \bigl[(r/Z)^{2} + Z^{-\kappa} \bigr].
		\end{equation*}
		The~same~estimates hold with~the scaled derivatives since
		\begin{math} Z^{j} \lvert \partial_{z}^{j} \lambda \rvert \lesssim_{j} \lambda \end{math}.
		On~the collar,
		\begin{math} Z \partial_{z}|_{u} = Z \partial_{z}|_{r} + (Z \lambda'/\lambda)r \partial_{r} \end{math},
		which gives
		\begin{math} \|\chi D/\lambda\|_{C^{6}(u, Z \partial_{z})}\lesssim_{M}(\lambda/Z)^{2} + Z^{-\kappa} \end{math}.
		To specify the phase as well as its boundary, let
		$a_0=(1+\alpha^2)^{-1/2}$ and $b_0=\alpha a_0$. The normal
		coordinates in the orbit quadrant are given by
		\[
		r=a_0|x|+b_0|y|,\qquad \tau=-b_0|x|+a_0|y| .
		\]
		This change is a rotation. In particular $r\ge\min(a_0,b_0)|X|$,
		and the two factor radii $a_0r-b_0\tau$, $b_0r+a_0\tau$ are
		positive when $|\tau|/r<\min(\alpha,\alpha^{-1})$.
		Choose $M$ large enough that the original cap outside $r=M\lambda$
		is a single end and the entire compact core has $r<M\lambda$.
		For $M\lambda\le r\le cZ$ the bounds above give
		$|h|/r\le C(\lambda/r)^p$. For $r\ge cZ$ the central estimate
		and the bound on $R^*$ give $|h|/r=O_c(r^{-\gamma})$.
		After increasing $M$ and the starting height, both ratios are less
		than $\frac12\min(\alpha,\alpha^{-1})$. Thus on these ends the
		selected epigraph slice is precisely $\tau<h(r,z)$, which agrees
		with the original selected slice on $M\lambda\le r\le2M\lambda$
		and has no additional boundary on either factor axis. This also
		proves embeddedness across the collar.
		
		For bounded heights choose a smooth cutoff $\zeta_0(z)$ that is
		one on both large-height ends and vanishes where the scales are
		undefined. Outside a fixed base ball containing the transition
		cores put $h=h_c+\zeta_0R$ and use the same side $\tau<h$.
		On the overlap $r\ge4M\lambda$ this agrees with the previous
		construction where $\zeta_0=1$. Extend $R^*$ in height by the
		same cutoff, setting it to zero when $\zeta_0=0$.
		Only a bounded subset of space remains unspecified. Any invariant
		measurable filling there suffices until we extend the graph smoothly
		below. On each of the two fixed height transition intervals the
		boundedness of $\lambda$ and its first three derivatives gives
		\begin{equation*}
			r^{i + j} \big|\partial_{r}^{i} \partial_{z}^{j}(\zeta_{0} R/r) \big|
			\le C \sum_{k = 0}^{j}\|\zeta_{0}^{(k)}\|_{\infty} r^{-2 \gamma - 2 + e + j},
			\qquad i + j \le 3.
		\end{equation*}
		Even if~all three derivatives fall on~the cutoff, the~largest power
		is\nobreakspace \begin{math} 1 - 2 \gamma + e < 0 \end{math}. The construction preserves rotational
		symmetry.
		
		\emph{Curvature at a moving target.}
		We apply Proposition~\ref{prop:4-variation} in scaled charts.
		In particular,
		\[
		|(DH_{\rm loc}(f)-DH_{\rm loc}(0))g|
		=\left|\int_0^1D^2H_{\rm loc}(\tau f)[f,g]\,d\tau\right|
		\lesssim\|f\|_{C^2}\|g\|_{C^2}.
		\]
		A chart of size $L$ contributes the additional factor $L^{-s}$.
		For the cone cylinder first use normal speeds $f$ cut off near
		the axis and at infinity. The area within distance $h$ of the axis
		per unit height is $|\Lambda_s|\int_0^h y^5\,dy=|\Lambda_s|h^6/6$,
		and the area in $B_T$ is $O(T^7)$. Thus the singular-set and tail
		hypotheses hold and $\dot H=-2J_Sf$. We now justify removing the cutoffs.
		For\nobreakspace \begin{math} h_{c}, h_{\ell}, R^{*} \end{math} the~separated linear terms are
		absolutely convergent. For~the fields evaluated at~the source height, the~integrals
		of~their absolute values on~dyadic shells about the\nobreakspace origin of
		radius\nobreakspace \begin{math} T \ge 2 \end{math} are bounded by
		\begin{equation*}
			CT \int_{0}^{2T}(Ty^{-\gamma} + T^{q}y^{-\gamma_{+}} + y^{1 - \gamma} + y)y^{5} \, dy
			\lesssim T^{8 - \gamma} + T^{7 + q - \gamma_{+}} + T^{8} .
		\end{equation*}
		Here\nobreakspace \begin{math} y \end{math} denotes the~source radius
		and\nobreakspace \begin{math} \lvert R^{*} \rvert \lesssim y \end{math} on~its support. The~kernel
		contributes \begin{math} T^{-8 - s} \end{math} and
		\begin{math} q - 1 - \gamma_{+} = -\gamma - \delta(1 - 1/p) < 0 \end{math}. If instead we
		fix the~height at\nobreakspace \begin{math} z \end{math}, we obtain
		\begin{equation*}
			\int_{\mathcal{C} \cap B_{2T}} \lvert h_{\ell}(y, z) \rvert \, d \sigma
			\lesssim T \int_{0}^{2T}(Zy^{-\gamma} + Z^{q}y^{-\gamma_{+}})y^{5} \, dy
			\lesssim ZT^{7 - \gamma} + Z^{q}T^{7 - \gamma_{+}}.
		\end{equation*}
		With~the factor\nobreakspace \begin{math} T^{-8 - s} \end{math} either power is dyadically summable.
		Near~the axis at bounded heights the~integrals converge by
		\textbf{Proposition~\ref{prop:6-1}}. Orient the regular cylinder
		$\mathcal C=\Sigma\times\R$ as the boundary of $C^c\times\R$,
		with normal pointing into $C$. By \textbf{Lemma~\ref{lem:6-product}}
		the products of the stationary phases with $\R$ are stationary.
		The same lemma gives $J_{S\times\R}f=c_v J_S f$ for
		height-independent fields on either a cap or the regular cone.
		For~the bounded field\nobreakspace \begin{math} \psi_{M} \end{math} the~horizontal tail beyond
		\begin{math} R \end{math} is bounded by
		\begin{equation*}
			C_{P}\|\psi_{M}\|_{\infty} \sum_{k \ge 0}(2^{k}R)^{6}(2^{k}R)^{-7 - s}
			\le C_{P, s}R^{-1 - s}.
		\end{equation*}
		More generally, for\nobreakspace \begin{math} j = 0, 2 \end{math} and\nobreakspace \begin{math} i = 0, 1 \end{math}
		we use
		\begin{equation*}
			\int_{\R}|t|^{j}(d^{2} + t^{2})^{-(8 + s + i)/2} \, dt = C_{ijs}d^{-7 - s - i + j}
		\end{equation*}
		by substituting \begin{math} t = d \, u \end{math}.
		
		We next estimate the contribution of~slices separated from~the target. For a~height
		difference\nobreakspace \begin{math} t \end{math}, choose a~scale\nobreakspace \begin{math} u \ge 1 \end{math} with
		\begin{math} 2 + \lvert z + t \rvert \lesssim u \end{math} and separation
		$\gtrsim u+y$. The radial integral on the cone is
		\begin{equation*}
			I_{u}(a, b) = \int_{0}^{\infty} y^{5 - a}(u + y)^{-b} \, dy
			= u^{6 - a - b}\mathrm{B}(6 - a, a + b - 6), \qquad a < 6 < a + b .
		\end{equation*}
		Write \begin{math} T_{i}(a) = I_{u}(a, 8 + s + i) \end{math}. The~polar and central
		estimates bound the~height on~the smooth end by
		\begin{math} O(uy^{-\gamma} + y^{1 - \gamma}) \end{math}. Taylor's formula in~the normal
		strip gives a~factor \begin{math} (u + y)^{-1} + y^{-1} \end{math} times the~square of~the
		height, since~the derivative of~the area\nobreakspace factor is\nobreakspace \begin{math} O(y^{-1}) \end{math}.
		The~bounds below include integration in\nobreakspace \begin{math} y \end{math} at~fixed height.
		The~constants may depend on\nobreakspace \begin{math} M \end{math}.
		\[
		\begin{array}{c|l|c}
			&\textnormal{upper bound up to a constant} &\textnormal{power of }u\\ \hline
			\textnormal{linear strip, kernel derivative }i &uT_{i}(\gamma) + T_{i}(\gamma - 1) &-1 - \gamma - s - i\\
			\textnormal{quadratic strip} &u^{2}T_{0}(2 \gamma + 1) + T_{0}(2 \gamma - 1) &-1 - 2 \gamma - s\\
			R^{*} &u^{2}T_{0}(2 \gamma + 1 - e) &-1 - 2 \gamma - s + e\\
			\textnormal{cap core and its formal strips} &u^{7/p}u^{-8 - s} &7/p - 8 - s .
		\end{array}
		\]
		Indeed, the~integral of~each model power over~the core
		is\nobreakspace \begin{math} O(\lambda^{7}) \end{math}, since
		\begin{math} \int_{0}^{M \lambda} \lambda^{1 + h}y^{5 - h} \, dy = O_{M}(\lambda^{7}) \end{math}
		for \begin{math} h = \gamma, \gamma_{+} < 6 \end{math}. The~same~bound holds for~the volume
		of~the actual core by dilation and for~the integral of~the absolute value
		of\nobreakspace \begin{math} D \end{math} by \textbf{Proposition~\ref{prop:6-1}}. At bounded heights all
		these~quantities are uniformly bounded. For a~term on~the core, differentiation of~the
		kernel introduces an additional factor $u^{-1}$. For $a>0$, a
		bound $C u^{-1-a}$ at fixed height integrates to $C U^{-a}/a$
		on $u\ge U$ when $u=|t|$ on a single half-line, and to at most
		$C C_1 U^{-a}$ when $u=U$ on an interval of length $C_1 U$.
		
		\textit{Near the cap core, \begin{math} r < M_{1} \lambda \end{math}.} We first
		fix\nobreakspace \begin{math} M_{1} > 8M \end{math} sufficiently large, as specified below. Write
		\begin{math} \lambda = \lambda(z) \end{math},
		\begin{math} \varepsilon = \lambda/Z \end{math} and
		\begin{math} a(\tau) = \lambda(z + \lambda \tau)/\lambda \end{math}.
		If\nobreakspace \begin{math} Y(v) \end{math} parametrizes a~compact chart of~the unscaled cap, then
		\begin{math} (a(\tau)Y(v), \tau) \end{math} parametrizes the~scaled slice. On bounded
		\begin{math} \tau \end{math}-intervals the~scale estimates give
		\begin{equation*}
			|a'(0)| \le C \varepsilon, \qquad
			a(\tau) - 1 - a'(0) \tau = \int_{0}^{\tau}(\tau - u)a''(u) \, du,
			\qquad \|a - 1 - a'(0) \tau\|_{C^{2}} \le C \varepsilon^{2} .
		\end{equation*}
		Reflection in\nobreakspace \begin{math} \tau \end{math} cancels the~linear variation of~the local
		curvature in~the direction \begin{math} (a'(0) \tau Y(v), 0) \end{math}. Taylor's formula
		on~the unit chart thus bounds the~error by
		\begin{math} C \lambda^{-s}(\varepsilon^{2} + |a'(0)|^{2}) \end{math}. For~points on~the
		smooth end separated from~the target and satisfying
		\begin{math} \lvert t \rvert \le Z/2 \end{math},
		write\nobreakspace \begin{math} \tau = t/\lambda \end{math}, \begin{math} \xi = y/\lambda \end{math} and
		\begin{math} a(w) = \lambda(z + \lambda w)/\lambda \end{math}.
		On\nobreakspace \begin{math} \lvert w \rvert \le \lvert \tau \rvert \end{math} we
		have\nobreakspace \begin{math} a \asymp 1 \end{math} and
		\begin{math} \lvert \partial_{w}^{k}a \rvert \le C \varepsilon^{k} \end{math}
		for\nobreakspace \begin{math} k = 1, 2 \end{math}. The~scaled cap height is
		\begin{math} b_{w} = a(w)h_{\pm}(\xi/a(w)) \end{math}, so
		\begin{math} \lvert \partial_{w}^{k}b_{w} \rvert \le C \varepsilon^{k} \xi^{-\gamma} \end{math}
		for\nobreakspace \begin{math} k = 0, 1, 2 \end{math} on~its smooth end. With\nobreakspace \begin{math} n \end{math}
		the~cone normal, \begin{math} \omega \end{math} a~link direction and
		\begin{math} J(v) = \det(I + vD_{\Sigma} n) \end{math}, define
		\begin{equation*}
			I_{\tau}(w) = \int_{0}^{b_{w}}K_{\tau}(\xi \omega + vn)J(v) \, dv .
		\end{equation*}
		Choose the~cutoff even in\nobreakspace \begin{math} \tau \end{math}. The
		kernel\nobreakspace \begin{math} K_{\tau} \end{math} at vertical offset \begin{math} \tau \end{math}
		includes this smooth\nobreakspace cutoff, which vanishes on a~fixed~ball around the~scaled target and
		equals one~outside the~ball of twice\nobreakspace the\nobreakspace radius. On~its support the
		distance\nobreakspace \begin{math} d \end{math} from~the target satisfies
		\begin{math} d\gtrsim_{M_{1}} \xi + \lvert \tau \rvert \end{math}. The~kernel and Jacobian
		bounds there are \begin{math} \lvert K_{\tau} \rvert \lesssim d^{-8 - s} \end{math},
		\begin{math} \lvert \partial_{n} K_{\tau} \rvert \lesssim d^{-9 - s} \end{math} and
		\begin{math} \lvert J \rvert + \xi \lvert J' \rvert \lesssim1 \end{math}. Differentiating
		the~strip integral twice gives
		\begin{equation*}
			I_{\tau}''(w)
			= b_{w}''(K_{\tau} J)(b_{w}) + (b_{w}')^{2} \partial_{v}(K_{\tau} J)(b_{w}).
		\end{equation*}
		In\nobreakspace particular,
		\begin{math} \lvert I_{\tau}''(w) \rvert \lesssim \varepsilon^{2}[\xi^{-\gamma} + \xi^{-2 \gamma}(d^{-1} + \xi^{-1})]d^{-8 - s} \end{math}.
		Inserting a~smooth~cutoff in\nobreakspace \begin{math} \xi/a(w) \end{math} produces only terms of
		the~same~order on~the bounded transition annulus. Pairing opposite offsets bounds the~strip
		difference by
		\begin{math} \tau^{2} \sup_{\lvert w \rvert \le \lvert \tau \rvert } \lvert I_{\tau}''(w) \rvert \end{math}.
		Its~integral is therefore at\nobreakspace most
		\begin{equation*}
			C \varepsilon^{2} \int_{1}^{\infty} \xi^{5 - \gamma}
			\int_{\R} \tau^{2}(\xi + \lvert \tau \rvert )^{-8 - s} \, d \tau \, d \xi
			= C_{0}(s) \varepsilon^{2} \int_{1}^{\infty} \xi^{-\gamma - s} \, d \xi .
		\end{equation*}
		
		We can pair the contributions from~the core without a~normal parametrization. With
		a~smooth~cutoff in a~fixed scaled ball, the~signed volume of~the core integrated against
		a~separated kernel takes the~form
		\begin{equation*}
			I(\sigma; t) = \lambda(\sigma)^{7} \int K_{t}(\lambda(\sigma)Y) \, dT(Y)
		\end{equation*}
		for a~fixed finite signed measure \begin{math} T \end{math}. Each~formal core power has
		the\nobreakspace same scaling, since
		\begin{math} \int_{0}^{M \lambda} \lambda^{1 + \eta}y^{5 - \eta}dy = O_{M}(\lambda^{7}) \end{math}
		for \begin{math} \eta = \gamma, \gamma_{+} < 6 \end{math}. Writing
		\begin{math} D_{Y} = Y \cdot \nabla_{Y} \end{math}, we see that differentiating twice
		in~height amounts to applying the~operator
		\begin{equation*}
			(\lambda'/\lambda)'(7 + D_{Y}) + (\lambda'/\lambda)^{2}(7 + D_{Y})^{2}
		\end{equation*}
		to~the kernel under~the integral. Both coefficients are\nobreakspace \begin{math} O(Z^{-2}) \end{math},
		and on separated sources the~factors introduced by~these scaled derivatives of~the kernel
		are bounded. For a~target on~the core, its~separated contribution is therefore bounded by
		\begin{equation*}
			\frac{C \lambda^{7}}{Z^{2}} \int_{\R} \frac{t^{2} \, dt}{(\lambda + \lvert t \rvert )^{8 + s}}
			= \frac{C_{0}(s) \lambda^{2 - s}}{Z^{2}}
			= C_{0}(s) \lambda^{-s} \varepsilon^{2} ,
		\end{equation*}
		by\nobreakspace \begin{math} t = \lambda v \end{math}.
		
		By~the scaled estimate on~the collar, the~local error due to~the addition
		of\nobreakspace \begin{math} \chi D \end{math} is bounded by
		\begin{math} O(\lambda^{-s}(\varepsilon^{2} + Z^{-\kappa})) \end{math} for bounded
		\begin{math} r/\lambda \end{math}. The~same~estimate holds for~the change in~the remote
		kernel due to~the displacement of~the target, since~the displacement is
		\begin{math} O(\lambda(\varepsilon^{2} + Z^{-\kappa})) \end{math} and~the integrated kernel
		gradient is \begin{math} O(\lambda^{-1 - s}) \end{math}.
		For\nobreakspace \begin{math} \lvert t \rvert \le Z/2 \end{math}, we
		write\nobreakspace \begin{math} Z_{t} = 2 + \lvert z + t \rvert \end{math}. Then
		\begin{math} Z/2 \le Z_{t} \le 3Z/2 \end{math} and
		\begin{math} c_{1} \lambda \le \lambda(z + t) \le C_{1} \lambda \end{math} for
		fixed\nobreakspace \begin{math} c_{1}, C_{1} > 0 \end{math}.
		Let\nobreakspace \begin{math} 0 < c_{2} < 1/4 \end{math}. For\nobreakspace \begin{math} y \le c_{2}Z \end{math}
		on~the support of~the joining term we have
		\begin{equation*}
			2Mc_{1} \lambda \le 2M \lambda(z + t) \le y \le 2c_{2} Z_{t}, \qquad
			\lvert D(y, z + t) \rvert \lesssim Z^{-1}y^{2 - \gamma} + Z^{1 - \kappa}y^{-\gamma}.
		\end{equation*}
		Here we used \textbf{Proposition~\ref{prop:6-1}} with\nobreakspace \begin{math} c = 2c_{2} \end{math}
		and \begin{math} \lambda(z + t)/y \le 1 \end{math}. We integrate first
		in\nobreakspace \begin{math} t \end{math} and then against \begin{math} y^{5}dy \end{math}. The~cutoff
		separates small\nobreakspace \begin{math} y \asymp \lambda \end{math}
		by\nobreakspace \begin{math} c_{0} \lambda \end{math}, and for\nobreakspace \begin{math} y \end{math} larger\nobreakspace than
		a~fixed multiple of\nobreakspace \begin{math} M_{1} \lambda \end{math} horizontal separation is
		comparable to\nobreakspace \begin{math} y \end{math}. In\nobreakspace either case the~vertical integral is bounded by
		\begin{math} C_{M_{1}} \int_{\R} (y + \lvert t \rvert )^{-8 - s} \, dt = C_{M_{1}, s}y^{-7 - s} \end{math}.
		Consequently the contribution is bounded by a~constant times
		\begin{equation*}
			Z^{-1} \int_{2Mc_{1} \lambda}^{c_{2} Z}y^{-\gamma - s}dy +
			Z^{1 - \kappa} \int_{2Mc_{1} \lambda}^{c_{2} Z}y^{-2 - \gamma - s}dy
			\lesssim \lambda^{-2 \gamma - s} + \lambda^{-s}Z^{-\kappa}.
		\end{equation*}
		In~the table of~slice estimates take\nobreakspace \begin{math} u = \lvert t \rvert \end{math}
		for\nobreakspace \begin{math} \lvert t \rvert \ge Z/2 \end{math}, and\nobreakspace \begin{math} u = Z \end{math}
		for\nobreakspace \begin{math} \lvert t \rvert \le Z/2 \end{math}, \begin{math} y\gtrsim Z \end{math}.
		The~rows for~the linear\nobreakspace term and~the core bound their~combined contribution by
		\begin{math} O(Z^{-\gamma - s} + Z^{7/p - 7 - s}) = O(\lambda^{-2 \gamma - s}) \end{math}
		since \begin{math} p(\gamma + s) > 2 \gamma + s \end{math}
		and\nobreakspace \begin{math} 2p < 7 \end{math}. As\nobreakspace \begin{math} r \asymp \lambda \end{math}, the~total
		contribution is\nobreakspace \begin{math} o(\rho) \end{math}.
		
		\textit{Between the core and the central region, \begin{math} M_{1} \lambda \le r \le cZ \end{math}.}
		We choose\nobreakspace \begin{math} M_{1} > 8M \end{math} so\nobreakspace that the~target chart lies beyond
		\begin{math} 4M \lambda(z + t) \end{math}
		for\nobreakspace \begin{math} \lvert t \rvert \lesssim r \end{math} and~the cores
		for\nobreakspace \begin{math} \lvert t \rvert \le Z/2 \end{math} stay separated
		by\nobreakspace \begin{math} \gtrsim r \end{math}. Here
		\begin{math} \lambda(z + t) \asymp \lambda(z) \end{math}. We fix the~original cap at
		height\nobreakspace \begin{math} z \end{math} and compare the two curvatures at~their respective points
		of evaluation. We linearize about \begin{math} \mathcal{C} \end{math}
		using\nobreakspace \begin{math} h_{c} + R^{*} \end{math} for~the moving phase and
		\begin{math} h_{\ell}(\cdot, z) + R^{*}(\cdot, z) \end{math} for~the frozen one. Both~agree
		with~the actual heights near~their targets. In~order to~obtain the~linear terms, we first
		cut the~fields off near~the axis and at\nobreakspace infinity, leaving the~target chart unchanged.
		The~preceding moving-point identity applies to~these compactly supported variations.
		The~local derivatives are unchanged as~the cutoffs are removed, and~the separated
		derivatives converge by~the absolute integral bounds above. The two reference curvatures
		vanish by~the product identity. By \textbf{Proposition~\ref{prop:6-1}} and~the two~radial
		equations, we have
		\begin{equation*}
			J_{\mathcal{C}}h_{c} = 0, \qquad J_{\mathcal{C}}(h_{\ell}(\cdot, z)) = c_{v} J_{\Sigma}(h_{\ell}(\cdot, z)) = 0 .
		\end{equation*}
		The~remaining linear\nobreakspace term is therefore
		\begin{math} -2(J_{\mathcal{C}} - c_{v} J_{\Sigma})R^{*} \end{math},
		with\nobreakspace \begin{math} J_{\Sigma} \end{math} acting at~fixed height.
		
		To estimate the~nonlinear terms, choose a~remote cutoff \begin{math} \zeta \end{math} about
		the~cone footpoint \begin{math} P \end{math}, even in~height and vanishing on a~ball
		of~radius comparable to\nobreakspace \begin{math} r \end{math} containing both~targets. For a~target
		displacement \begin{math} a \end{math}, set
		\begin{math} P_{a} = P + a \nu_{\Sigma} \end{math},
		\begin{math} K_{a} = \zeta|P_{a} - Y|^{-8 - s} \end{math} and
		\begin{math} A(a) = \int (1 - 2\chi_{E_{0}})K_{a} \end{math},
		where\nobreakspace \begin{math} E_{0} = C^{c} \times \R \end{math}. Let
		\begin{math} \mathfrak{m} = (\chi_{E} - \chi_{E_{0}})dY \end{math} and
		let\nobreakspace \begin{math} h \end{math} denote either\nobreakspace \begin{math} h_{c} + R^{*} \end{math} or~its
		frozen counterpart \begin{math} h_{\ell} + R^{*}(\cdot, z) \end{math}. Adding and
		subtracting \begin{math} h \, d \sigma \end{math} gives the~exact remote remainder
		\begin{equation*}
			A(a) - A(0) - aA'(0) - 2 \int_{\mathcal{C}}h(K_{a} - K_{0})d \sigma
			-2 \langle \mathfrak{m} - h \, d \sigma, K_{a} \rangle .
		\end{equation*}
		The~first three terms account for~the displacement of~the target alone. The two\nobreakspace integrals
		give the~mixed error and~the error due to~the source displacement, respectively.
		On\nobreakspace \begin{math} \supp \zeta \end{math} we have
		\begin{math} \lvert Y - P_{a} \rvert \gtrsim \lvert Y - P \rvert \gtrsim r \end{math}
		for\nobreakspace all intermediate target displacements \begin{math} a \end{math} because
		\begin{math} \lvert a \rvert /r\lesssim M_{1}^{-p} \end{math}. Differentiating
		the~separated kernel twice gives
		\begin{equation*}
			|A''(a)| \le C \int_{|Y - P| \ge c_{0}r}|Y - P|^{-10 - s} \, dY
			= C'\int_{c_{0}r}^{\infty} u^{-3 - s} \, du \le C''r^{-2 - s}.
		\end{equation*}
		Indeed the~remote curvature equals
		\begin{math} A(a) - 2 \langle \mathfrak{m}, K_{a} \rangle \end{math}, and~its constant and
		linear terms for~the formal graph are\nobreakspace \begin{math} A(0) \end{math} and
		\begin{math} aA'(0) - 2 \int_{\mathcal{C}} hK_{0} \, d \sigma \end{math}. The~exact
		difference above therefore uses the~genuine phase even on~the core.
		
		For the $R^*$ term put $K_t(X,Y)=(|X-Y|^2+t^2)^{-(8+s)/2}$
		with $X$ the cone footpoint. Apply \textbf{Lemma~\ref{lem:6-product}}
		to the frozen field $R^*(\cdot,z)$. Both cylinder operators can now
		be truncated by the same ambient ball. The target terms cancel,
		and pairing positive and negative $t$ gives the integrand
		\[
		[R^*(Y,z+t)+R^*(Y,z-t)-2R^*(Y,z)]K_t(X,Y)\qquad(t>0).
		\]
		The estimate below proves absolute integrability at $t=0$, so the
		paired integral has the required principal value.
		For\nobreakspace \begin{math} \lvert t \rvert \le Z/2 \end{math} the~numerator is bounded\nobreakspace above by
		\begin{math} Ct^{2}Z^{-2} \lambda^{2p - e}y^{-2 \gamma - 1 + e} \end{math}, including
		on~the cutoff collar. Since \begin{math} Z^{-2} \lambda^{2p - e}\lesssim1 \end{math}, the
		second\nobreakspace moment gives the~integral bound
		\begin{equation*}
			C \int_{\Sigma} y^{-2 \gamma - 1 + e}|X - Y|^{-5 - s}d \sigma(Y)
			\lesssim r^{-2 \gamma - s + e}, \qquad y = |Y|.
		\end{equation*}
		After scaling by\nobreakspace \begin{math} r \end{math}, the~radial exponents at~the vertex, target and
		infinity are\nobreakspace \begin{math} 4 - 2 \gamma + e > -1 \end{math}, \begin{math} -s > -1 \end{math}
		and \begin{math} -1 - 2 \gamma + e - s < -1 \end{math}, respectively. On~the unit target
		chart set\nobreakspace \begin{math} \Theta = Zr^{-p} \end{math}, \begin{math} \eta = r/Z \end{math} and
		\begin{math} B(x, v) = \lambda(z + rv)h_{\pm}(rx/\lambda(z + rv))/r \end{math}
		for\nobreakspace \begin{math} x \asymp 1 \end{math}, \begin{math} \lvert v \rvert \le c_{0} \end{math}.
		The differentiated cap expansion and~the scale estimates give
		\begin{math} \lvert \partial_{x}^{i} \partial_{v}^{j} B \rvert \lesssim \Theta \eta^{j} \end{math}
		for\nobreakspace \begin{math} i + j \le 4 \end{math}. In
		\begin{equation*}
			B(x, v) - B(x, 0) = vB_{v}(x, 0) + \int_{0}^{v}(v - u)B_{vv}(x, u) \, du,
		\end{equation*}
		the odd\nobreakspace term has \begin{math} C^{2} \end{math} norm\nobreakspace \begin{math} O(\Theta \eta) \end{math}
		and~the integral has \begin{math} C^{2} \end{math}
		norm\nobreakspace \begin{math} O(\Theta \eta^{2}) \end{math} by differentiation. By~the matching
		estimate, \begin{math} \|D/r\|_{C^{2}}\lesssim \Theta \eta^{2} \end{math}, since
		\begin{math} r \ge M_{1} \lambda \end{math}, \begin{math} \lambda^{p} \asymp Z \end{math},
		and
		\begin{equation*}
			Z^{-\kappa}\lesssim \lambda^{-p \kappa} \le \lambda^{-2 \gamma}
			\asymp (\lambda/Z)^{2}\lesssim(r/Z)^{2} .
		\end{equation*}
		At~the frozen slice \begin{math} B(x, 0) \end{math} the~derivative of~the nonlinear
		remainder is\nobreakspace \begin{math} O(\Theta) \end{math} and annihilates
		\begin{math} vB_{v}(x, 0) \end{math} by reflection. The~local bound on~the
		second\nobreakspace derivative gives a~total error of
		\begin{equation*}
			O \bigl(r^{-s}[\Theta(\Theta \eta^{2}) + (\Theta \eta)^{2}] \bigr) = O(r^{-2 \gamma - s}).
		\end{equation*}
		
		We now compare the~remote integrals at offsets
		\begin{math} \lvert t \rvert \le Z/2 \end{math}.
		Fix\nobreakspace \begin{math} 0 < c_{*} < 1/2 \end{math} and
		take\nobreakspace \begin{math} r \le c_{*}Z/16 \end{math}. Consider first the~core and~the part of~the
		end with\nobreakspace \begin{math} y \le c_{*}Z/4 \end{math}. For~larger \begin{math} y \end{math} we
		use the~table of~slice estimates. Write\nobreakspace \begin{math} \sigma = z + t \end{math},
		\begin{math} \lambda_{\sigma} = \lambda(\sigma) \asymp \lambda \end{math},
		\begin{math} \chi_{\sigma} = \chi(y/\lambda_{\sigma}) \end{math} and
		\begin{math} b = b(y, \sigma) = h_{\mathrm{cap}}(y, \sigma) \end{math}. On~the support
		of\nobreakspace \begin{math} \chi_{\sigma} \end{math} in~this region,
		\begin{equation*}
			|\partial_\sigma^j b|\lesssim Z^{1-j}y^{-\gamma}\quad(0\le j\le2),\qquad
			|D(y,\sigma)|\lesssim y^{2-\gamma}/Z\lesssim Zy^{-\gamma}.
		\end{equation*}
		Indeed $Z/2\le 2+|\sigma|\le 3Z/2$ and
		$Z^{-\kappa}\lesssim(\lambda/Z)^2\lesssim(y/Z)^2$.
		All these inequalities hold uniformly when $\sigma$ varies
		between $z-|t|$ and $z+|t|$. In particular,
		the~frozen target displacement \begin{math} a = b(r, z) \end{math} and~its change
		\begin{math} \Delta = D(r, z) \end{math} satisfy
		\begin{equation*}
			\lvert a \rvert + \lvert \Delta \rvert \lesssim Zr^{-\gamma}, \qquad \lvert \Delta \rvert \lesssim r^{2 - \gamma}/Z .
		\end{equation*}
		The~estimate on\nobreakspace \begin{math} A'' \end{math} bounds the~difference of~the pure target
		remainders by
		\begin{math} C(\lvert a \rvert + \lvert \Delta \rvert ) \lvert \Delta \rvert r^{-2 - s}\lesssim r^{-2 \gamma - s} \end{math}.
		
		Fix the~kernel at~offset \begin{math} t \end{math} and vary \begin{math} \sigma \end{math}
		between \begin{math} z - \lvert t \rvert \end{math}
		and\nobreakspace \begin{math} z + \lvert t \rvert \end{math}. On~the support of~the remote cutoff or~its
		derivatives the~separation along~the normal strip is at\nobreakspace least
		\begin{math} c \, d \end{math}, where\nobreakspace \begin{math} d = r + y + \lvert t \rvert \end{math}.
		Indeed, the~cutoff keeps the~source at distance\nobreakspace \begin{math} \gtrsim r \end{math} from~the
		footpoint, and~the target displacement is small compared with~this distance.
		For\nobreakspace \begin{math} y \gg r \end{math} the~relative width of~the strip is small, so
		the~horizontal separation is comparable to\nobreakspace \begin{math} y \end{math}. Differentiating
		the~cutoff costs \begin{math} O(r^{-1}) \end{math} only
		where\nobreakspace \begin{math} d \asymp r \end{math}. On~the core
		take\nobreakspace \begin{math} d = r + \lvert t \rvert \end{math}.
		
		Denote by\nobreakspace \begin{math} m_{\sigma} \end{math} the~signed difference between the~joined and
		reference phase indicators times horizontal volume.
		Write\nobreakspace \begin{math} m^{0}_{\sigma} \end{math} for~the analogous difference for~the genuine
		cap slice in~the chosen orientation. Dilation bounds their~absolute integrals on~the core
		by\nobreakspace \begin{math} O_{M}(\lambda^{7}) \end{math}. For\nobreakspace \begin{math} y \le c_{*}Z/4 \end{math}
		the~strip on~the end has thickness \begin{math} O(Zy^{-\gamma}) \end{math}. Moving
		the~target from\nobreakspace \begin{math} a \end{math} to\nobreakspace \begin{math} a + \Delta \end{math} in
		\begin{math} \langle m_{\sigma}, K_{a} \rangle \end{math} and applying the~zeroth vertical
		moment gives an~error of at\nobreakspace most
		\begin{equation*}
			C|\Delta |\bigl[\lambda^{7} r^{-8 - s} + Z I_{r}(\gamma, 8 + s) \bigr]
			\lesssim r^{-2 \gamma - s} \bigl[(\lambda/r)^{6 - \gamma} + 1 \bigr],
		\end{equation*}
		using \begin{math} \lambda^{7}/Z \asymp \lambda^{6 - \gamma} \end{math}. We may henceforth
		use the~frozen \begin{math} a \end{math} on~this part of~the slice.
		
		To estimate the~source and mixed terms together, write
		\begin{math} L_{f} = f \, d \sigma_{\Sigma} \end{math} and
		\begin{align*}
			J(v) &= \det(I + vD_{\Sigma} \nu_{\Sigma}(Y)),\\
			S_{a}(f) &= \int_{0}^{f} K_{a}(Y + v \nu_{\Sigma}(Y))J(v) \, dv, \qquad
			E_{a}(f) = S_{a}(f) - fK_{0}(Y).
		\end{align*}
		The~height offset \begin{math} t \end{math} is understood in\nobreakspace both kernels. We
		use\nobreakspace \begin{math} S_{a} \end{math} only on~the end,
		with\nobreakspace \begin{math} Y \in \Sigma \end{math} and\nobreakspace \begin{math} y = \lvert Y \rvert \end{math}.
		The~signed integration accounts for~either orientation of~the strip. In expressions
		containing \begin{math} \chi_{\sigma} \end{math}, we extend \begin{math} b \end{math}
		smoothly by\nobreakspace zero below \begin{math} M \lambda_{\sigma} \end{math}, leaving it unchanged
		above \begin{math} 2M \lambda_{\sigma} \end{math}. Since
		\begin{math} h_{\ell} + R^{*} = (1 - \chi_{\sigma})h_{\ell} + \chi_{\sigma} b \end{math}
		and\nobreakspace \begin{math} h_{c} = h_{\ell} + D \end{math}, the~combined remainder, apart from~the
		factor\nobreakspace \begin{math} -2 \end{math}, is exactly
		\begin{align*}
			&\langle m_{\sigma}, K_{a} \rangle - \langle L_{h_{c} + R^{*}}, K_{0} \rangle \\
			& \quad = T_{\sigma} + \int_{\Sigma}
			\bigl[\chi_{\sigma} E_{a}(b) + E_{a}(b + \chi_{\sigma} D) - E_{a}(b)
			-(1 - \chi_{\sigma})D K_{0} \bigr] \, d \sigma_{\Sigma},\\
			T_{\sigma} &= \langle m^{0}_{\sigma}, K_{a} \rangle - \int_{\Sigma}\chi_{\sigma} S_{a}(b) \, d \sigma_{\Sigma}
			-\langle (1 - \chi_{\sigma})L_{h_{\ell}}, K_{0} \rangle .
		\end{align*}
		Here the~difference involving \begin{math} \chi_{\sigma} D \end{math} is zero below
		\begin{math} 2M \lambda_{\sigma} \end{math}. The~identity follows by~adding the~strip
		between \begin{math} b \end{math} and\nobreakspace \begin{math} b + \chi_{\sigma} D \end{math}
		to\nobreakspace \begin{math} m^{0}_{\sigma} \end{math}. For~the frozen phase, we
		take\nobreakspace \begin{math} \sigma = z \end{math} and omit the~terms containing
		\begin{math} D \end{math}. The~identity holds for~the full slice, and~the split
		at\nobreakspace \begin{math} y = c_{*}Z/4 \end{math} applies to~its strip integrals.
		
		In\nobreakspace \begin{math} T_{\sigma} \end{math}, the~sum of~the first\nobreakspace two terms and~the last\nobreakspace term
		each~have the~form
		\begin{math} \lambda_{\sigma}^{7} \int K(\lambda_{\sigma} Y) \, dT(Y) \end{math} for~fixed
		finite signed measures supported in\nobreakspace \begin{math} B_{C_{M}} \end{math}. To~verify this~for
		the~first difference, let\nobreakspace \begin{math} m^{0} \end{math} denote the~unscaled signed cap
		volume relative to~the cone with the\nobreakspace same orientation. For a~compactly supported
		function\nobreakspace \begin{math} \varphi \end{math}, define
		\begin{equation*}
			\langle T, \varphi \rangle
			= \int \varphi \, dm^{0} - \int_{\Sigma} \chi(y)
			\int_{0}^{h_{\pm}(y)} \varphi(Y + v \nu_{\Sigma}(Y))J(v) \, dv \, d \sigma_{\Sigma}(Y),
		\end{equation*}
		where~the inner integral is used only where\nobreakspace \begin{math} \chi \ne 0 \end{math}. Beyond
		the~collar the two signed volumes agree, so \begin{math} T \end{math} has compact\nobreakspace support
		and finite total variation. Under \begin{math} Y \mapsto \lambda_{\sigma} Y \end{math} and
		\begin{math} v \mapsto \lambda_{\sigma} v \end{math} the determinant
		\begin{math} J \end{math} is unchanged, whereas
		\begin{math} dv \, d \sigma_{\Sigma} \end{math} acquires the~factor
		\begin{math} \lambda_{\sigma}^{7} \end{math}. For~the last\nobreakspace term use the~measure with
		density \begin{math} (1 - \chi(y))h_{\ell}(y, z) \end{math} at~unit scale, namely
		\begin{math} (1 - \chi(y))[\pm(A_{\pm} y^{-\gamma} + B_{\pm} y^{-\gamma_{+}})] \end{math}.
		Its~absolute integral is finite since \begin{math} \gamma, \gamma_{+} < 6 \end{math}.
		Since~the kernels are even in\nobreakspace \begin{math} t \end{math}, pairing
		\begin{math} t, -t \end{math} and applying the~dilation calculation
		for\nobreakspace \begin{math} I(\sigma; t) \end{math} bounds their~total by
		\begin{equation*}
			C \lambda^{7} Z^{-2}r^{-5 - s}\lesssim r^{-2 \gamma - s}(\lambda/r)^{5 - 2 \gamma}.
		\end{equation*}
		By \textbf{Proposition~\ref{prop:6-1}}, the last\nobreakspace term containing
		\begin{math} (1 - \chi_{\sigma})D \end{math} is bounded by
		\begin{equation*}
			C_{M}(\lambda^{9}/Z^{2} + \lambda^{7}Z^{-\kappa})r^{-7 - s}
			\lesssim r^{-2 \gamma - s}(\lambda/r)^{7 - 2 \gamma},
		\end{equation*}
		since \begin{math} \kappa p > 2 \gamma \end{math}. More explicitly,
		\begin{math} \lambda^{7}/Z^{2} \asymp \lambda^{5 - 2 \gamma} \end{math},
		\begin{math} \lambda^{9}/Z^{2} \asymp \lambda^{7 - 2 \gamma} \end{math} and
		\begin{math} \lambda^{7} Z^{-\kappa}\lesssim \lambda^{7 - 2 \gamma} \end{math}.
		Both~exponents \begin{math} 5 - 2 \gamma \end{math}
		and\nobreakspace \begin{math} 7 - 2 \gamma \end{math} are positive.
		
		For~the remaining terms, we have
		\begin{math} \lvert J \rvert + y \lvert J' \rvert \lesssim1 \end{math} since~each principal
		curvature of~the cone is\nobreakspace \begin{math} O(y^{-1}) \end{math}
		and\nobreakspace \begin{math} \lvert v \rvert /y \end{math} is small. By differentiation at~the strip
		endpoint,
		\begin{equation*}
			\lvert E_{a}'(0) \rvert = \lvert K_{a}(Y) - K_{0}(Y) \rvert \lesssim \lvert a \rvert d^{-9 - s}, \qquad
			\lvert E_{a}''(v) \rvert = \lvert \partial_{v}[K_{a}(Y + v \nu_{\Sigma})J(v)] \rvert 
			\lesssim y^{-1}d^{-8 - s}.
		\end{equation*}
		Consequently, for\nobreakspace \begin{math} j = 0, 1, 2 \end{math},
		\begin{equation*}
			|\partial_{\sigma}^{j} E_{a}(b)|
			\lesssim Z^{-j} \bigl[|a|Zy^{-\gamma}d^{-9 - s}
			+Z^{2}y^{-2 \gamma - 1}d^{-8 - s} \bigr].
		\end{equation*}
		For\nobreakspace \begin{math} j = 2 \end{math} use
		\begin{math} E_{a}''(b)b_{\sigma}^{2} + E_{a}'(b)b_{\sigma \sigma} \end{math} and
		\begin{math} \lvert E_{a}'(b) \rvert \le \lvert E_{a}'(0) \rvert + \lvert b \rvert \sup \lvert E_{a}'' \rvert \end{math}.
		Multiplication by\nobreakspace \begin{math} \chi_{\sigma} \end{math} preserves the~bounds since
		\begin{math} \lvert \partial_{\sigma}^{j}\chi_{\sigma} \rvert \lesssim Z^{-j} \end{math}
		by~the scale estimates. Pairing \begin{math} t, -t \end{math} bounds the~difference
		from~the frozen slice by\nobreakspace \begin{math} t^{2} \end{math} times the~supremum of~the
		second\nobreakspace derivative. The~second vertical moment then bounds the~integral by
		\begin{equation*}
			C \bigl[r^{-\gamma}I_{r}(\gamma, 6 + s) + I_{r}(2 \gamma + 1, 5 + s) \bigr]
			\lesssim r^{-2 \gamma - s}.
		\end{equation*}
		Finally, the mean\nobreakspace value theorem and~the estimates for\nobreakspace \begin{math} D \end{math}
		and\nobreakspace \begin{math} b \end{math} give
		\begin{equation*}
			\lvert E_{a}(b + \chi_{\sigma} D) - E_{a}(b) \rvert 
			\lesssim r^{-\gamma}y^{2 - \gamma}d^{-9 - s} + y^{1 - 2 \gamma}d^{-8 - s}.
		\end{equation*}
		The~zeroth moment gives the upper\nobreakspace bound
		\begin{equation*}
			C \bigl[r^{-\gamma}I_{r}(\gamma - 2, 8 + s) + I_{r}(2 \gamma - 1, 7 + s) \bigr]
			\lesssim r^{-2 \gamma - s}.
		\end{equation*}
		All radial integrals \begin{math} I_{r}(a', b') \end{math} above satisfy
		\begin{math} a' \le 2 \gamma + 1 < 6 < a' + b' \end{math}. In~the table of estimates
		for~the slices, if\nobreakspace \begin{math} \lvert t \rvert \ge Z/2 \end{math}, then we
		take\nobreakspace \begin{math} u = \lvert t \rvert \end{math}.
		For\nobreakspace \begin{math} \lvert t \rvert \le Z/2 \end{math}
		and\nobreakspace \begin{math} y \ge c_{*}Z/4 \end{math}, we take\nobreakspace \begin{math} u = Z \end{math}. Then we
		have \begin{math} y - r \ge 3y/4\gtrsim Z + y \end{math}. The~remaining targets
		satisfy\nobreakspace \begin{math} Z \le 16r/c_{*} \end{math} and belong to~the central region below.
		The\nobreakspace \begin{math} R^{*} \end{math} row also bounds the~part of~the paired Jacobi\nobreakspace integral
		with\nobreakspace \begin{math} \lvert t \rvert > Z/2 \end{math}, for~both moving and frozen heights.
		The~quadratic, \begin{math} R^{*} \end{math} and core rows and~the differentiated linear
		row times the~target height are together bounded by
		\begin{equation*}
			C \bigl[Z^{-2 \gamma - s + e} + Z^{7/p - 7 - s}
			+(Zr^{-\gamma}) Z^{-1 - \gamma - s} \bigr] = o(\rho).
		\end{equation*}
		
		Indeed \begin{math} Z\gtrsim r \end{math} in~this region,
		\begin{math} 7/p - 7 < -2 \gamma \end{math} by\nobreakspace \begin{math} 2p < 7 \end{math} and
		\begin{math} 1 + \beta < 2 \gamma - e \end{math}. The last\nobreakspace term is
		\begin{math} r^{-\gamma}Z^{-\gamma - s}\lesssim r^{-2 \gamma - s} \end{math}.
		
		\textit{Central region, \begin{math} \lvert z \rvert \le Cr \end{math}.} Here
		\begin{math} J_{\mathcal{C}}h_{c} = 0 \end{math}. On~the local\nobreakspace chart,
		\begin{math} h_{c}/r = O_{C^{2}}(r^{-\gamma}(1 + \log r)^{N}) \end{math} by
		\textbf{Proposition~\ref{prop:6-1}}. The differentiated cap estimate and~the fixed height
		cutoff give
		\begin{equation*}
			r^{i + j} \lvert \partial_{r}^{i} \partial_{z}^{j}(R^{*}/r) \rvert 
			\lesssim r^{-2 \gamma - 2 + e + j}Z^{2 - e/p - j}, \qquad i + j \le 3 .
		\end{equation*}
		For\nobreakspace \begin{math} j = 0, 1 \end{math} we use\nobreakspace \begin{math} Z\lesssim r \end{math} and
		for\nobreakspace \begin{math} j = 2 \end{math} we use\nobreakspace \begin{math} Z \ge 2 \end{math}. Thus
		\begin{math} R^{*}/r = O_{C^{2}}(r^{-2 \gamma + e}) \end{math}. The~local linear remainder
		and~the quadratic error are~both
		\begin{math} O(r^{-2 \gamma - s + e}(1 + \log r)^{2N}) \end{math}. For~the remote
		target\nobreakspace term remaining after linearization of\nobreakspace \begin{math} R^{*} \end{math}, differentiating
		the~separated kernel once gives
		\begin{equation*}
			\lvert A'(0) \rvert \le C \int_{c_{0}r}^{\infty} u^{-2 - s} \, du \le C'r^{-1 - s}, \qquad
			\lvert R^{*}(X, z) A'(0) \rvert \le Cr^{1 - 2 \gamma + e}r^{-1 - s}.
		\end{equation*}
		For~the remaining remote terms, we take\nobreakspace \begin{math} u = r \end{math}
		when\nobreakspace \begin{math} \lvert t \rvert \lesssim r \end{math},
		and\nobreakspace \begin{math} u = \lvert t \rvert \end{math} otherwise. By~the table of estimates
		for~the slices, the~source and mixed errors and~the pure target Taylor term are bounded by
		\begin{equation*}
			C \bigl[r^{-2 \gamma - s + e} + r^{7/p - 7 - s}
			+r^{1 - \gamma}r^{-1 - \gamma - s} + r^{2 - 2 \gamma}r^{-2 - s} \bigr].
		\end{equation*}
		We have\nobreakspace \begin{math} 2p < 7 \end{math} and hence
		\begin{math} 7/p - 7 + 2 \gamma = \gamma(2 - 7/p) < 0 \end{math}. Also,
		\begin{math} 1 + \beta + e < 2 \gamma \end{math} implies
		\begin{math} r^{1 + \beta - 2 \gamma + e}(1 + \log r)^{2N} \to 0 \end{math}. Thus all three
		curvature bounds are\nobreakspace \begin{math} o(\rho) \end{math}.
		
		\textit{The graph and its offsets.} We now show that the resulting surface is a~graph.
		With~the chosen exterior orientation, the~normal speed of a~cap slice
		\begin{math} \lambda(z)Q \end{math} is\nobreakspace \begin{math} \lambda'(z)v(Q) \end{math} on~the
		positive end and \begin{math} -\lambda'(z)v(Q) \end{math} on~the negative end. It is
		positive and comparable to \begin{math} \lambda/Z \asymp r^{-\gamma} \end{math} on bounded
		scaled cores by compactness and\nobreakspace \begin{math} v > 0 \end{math}. On a~slice
		\begin{math} r \omega + h(r, z) \nu_{\Sigma} \end{math} this~speed is
		\begin{math} h_{z}/\sqrt{1 + h_{r}^{2}} \end{math}, since~the horizontal unit\nobreakspace normal is
		\begin{math} (\nu_{\Sigma} - h_{r} \omega)/\sqrt{1 + h_{r}^{2}} \end{math}. In
		\begin{math} M \lambda \le r \le cZ \end{math}, the~fast term
		in\nobreakspace \begin{math} (h_{\ell})_{z} \end{math} is
		\begin{math} O((\lambda/r)^{\delta} r^{-\gamma}) \end{math}, and
		\begin{equation*}
			\lvert D_{z} \rvert \lesssim r^{-\gamma}[(\lambda/r)^{\delta}(r/Z)^{2} + Z^{-\kappa}].
		\end{equation*}
		The leading\nobreakspace term in\nobreakspace \begin{math} (h_{\ell})_{z} \end{math} is
		\begin{math} \pm p A_{\pm} \lambda^{p - 1} \lambda' r^{-\gamma} \asymp r^{-\gamma} \end{math}.
		Moreover, we have
		\begin{equation*}
			\lvert \partial_{z} R \rvert \lesssim Z^{-1} \lambda^{2p - e}r^{-2 \gamma - 1 + e}
			\lesssim r^{-\gamma}(\lambda/r)^{p - e}.
		\end{equation*}
		For large\nobreakspace \begin{math} M \end{math} the~errors are small compared with~the leading\nobreakspace term.
		The~derivative of\nobreakspace \begin{math} \chi D \end{math} on~the collar is likewise small by
		the\nobreakspace \begin{math} Z \partial_{z} \end{math} bound.
		In\nobreakspace \begin{math} \lvert z \rvert \le Cr \end{math} we have
		\begin{math} (h_{c})_{z} = (1 + o(1))r^{-\gamma} \end{math} and
		\begin{math} (R^{*})_{z} = o(r^{-\gamma}) \end{math}. Boundedness
		of\nobreakspace \begin{math} h_{r} \end{math} now shows that the slices cross each\nobreakspace fixed exterior
		vertical line in the\nobreakspace same direction with normal speed
		\begin{math} V_{n} \asymp r^{-\gamma} \end{math}. Indeed, the~exterior unit\nobreakspace normal in~space
		and height is \begin{math} (n_{h}, -V_{n})/\sqrt{1 + V_{n}^{2}} \end{math},
		where\nobreakspace \begin{math} n_{h} \end{math} is~the exterior unit\nobreakspace normal to~the horizontal slice.
		Its~vertical component is strictly negative.
		
		Let $d_0>0$ be smaller than the minimum radius of either unit cap
		and than $M$. The ball $B_{d_0\lambda(z)}$ is unchanged by the
		joining because $r\le |X|$ on normal coordinates. Thus each
		fixed horizontal point belongs to the selected epigraph slice
		for all sufficiently large positive $z$ and lies outside it
		for all sufficiently large negative $z$. This uses
		$\lambda(z)\asymp Z^{1/p}\to\infty$.
		On each exterior vertical line all boundary crossings therefore
		lie in a compact height interval. They form a closed set and
		transversality makes every crossing isolated, so there are finitely
		many. Each crossing increases
		the~phase indicator by~one, so the~number of crossings
		is\nobreakspace \begin{math} 1 - 0 = 1 \end{math}. The~unique crossing defines
		\begin{math} u_{0} \end{math} with
		\begin{math} \lvert \nabla u_{0} \rvert \lesssim r^{\gamma} \end{math}. We extend
		this~function smoothly across a~ball\nobreakspace \begin{math} B_{R_{0}} \end{math} in~the base,
		preserving rotational symmetry. The~change in curvature is at\nobreakspace most
		\begin{equation*}
			2 \int_{B_{R_{0}}} \int_{\R}(|X - Y|^{2} + t^{2})^{-(8 + s)/2} \, dt \, dY
			= O(r^{-7 - s}) = o(\rho).
		\end{equation*}
		
		Transport the~field to~the graph\nobreakspace \begin{math} S_{0} \end{math} by setting
		\begin{math} \Phi = \lambda^{-\beta} \psi_{M} \end{math} on~the caps and
		\begin{math} \Phi = Br^{-\beta} \end{math} on~their ends. Across the~filling, use
		a~radial~cutoff to interpolate smoothly to a~positive constant, keeping the~field positive
		and rotationally invariant.
		
		In~balls of radius\nobreakspace \begin{math} c_{0}r \end{math}, the~rescaled charts satisfy uniform
		\begin{math} C^{3} \end{math} bounds and we have
		\begin{math} \lvert \nabla^{j} \Phi \rvert \lesssim r^{-\beta - j} \end{math},
		\begin{math} j \le 2 \end{math}. For bounded \begin{math} r/\lambda \end{math} this~follows
		from convergence of~the cap and collar charts. When
		\begin{math} r/\lambda \longrightarrow \infty \end{math}
		and\nobreakspace \begin{math} r\lesssim Z \end{math}, the~scaled height is
		\begin{math} O_{\mathrm{sc}}((\lambda/r)^{p}) \end{math}.
		When\nobreakspace \begin{math} Z\lesssim r \end{math}, the~first three scaled derivatives
		of\nobreakspace \begin{math} R^{*}/r \end{math} are bounded by
		\begin{math} Cr^{-2 \gamma - 2 + e + j}Z^{2 - e/p - j} \end{math}
		for\nobreakspace \begin{math} 0 \le j \le 3 \end{math}, a~quantity tending to\nobreakspace zero. Compactness of~the
		cap core and~the unit link gives a~single sheet in~each chart, since
		\begin{math} \lambda(z + r \tau)/r\lesssim \lambda(z)/r + r^{1/p - 1} \end{math} for
		bounded \begin{math} \tau \end{math}.
		
		The~preceding estimate concerns the~epigraph. For~the subgraph
		\begin{math} E_{0} = \{z < u_{0}(X)\} \end{math} we have
		\begin{math} H_{s}[E_{0}] = -H_{s}[E_{0}^{c}] \end{math}, so the~same~bound holds in
		absolute value. Let\nobreakspace \begin{math} P(X) = (X, u_{0}(X)) \end{math} and let
		\begin{math} \nu = (\nu_{h}, \nu_{z}) \end{math} be~the upward normal.
		Write\nobreakspace \begin{math} T_{t}(P) = P + tW(P) \end{math}, \begin{math} W = \Phi \nu \end{math}.
		The~horizontal projection of~the displaced point is\nobreakspace \begin{math} X + tV(X) \end{math},
		where \begin{math} V = (\Phi \nu_{h}) \circ P \end{math}. Since
		\begin{equation*}
			\lvert D_{X} V \rvert \lesssim (1 + r)^{-1 - \beta}(1 + r^{\gamma}),
		\end{equation*}
		the right-hand side of\nobreakspace \begin{math} X = Y - tV(X) \end{math} defines a~contraction
		for\nobreakspace \begin{math} \lvert t \rvert \le t_{0} \end{math} sufficiently small. Consequently
		\begin{math} T_{t}(S_{0}) \end{math} is a~graph\nobreakspace \begin{math} u_{t} \end{math}. The~normal
		changes by \begin{math} O(\lvert t \rvert (1 + r)^{-1 - \beta}) \end{math}. We then have
		\begin{math} \nu_{t, z}\gtrsim(1 + r)^{-\gamma} \end{math} and, taking the~scalar product
		of~the velocity at~fixed base\nobreakspace point with\nobreakspace \begin{math} \nu_{t} \end{math},
		\begin{equation*}
			0 < \partial_{t} u_{t} = \frac{\Phi \, \nu \cdot \nu_{t}}{\nu_{t, z}}\lesssim (1 + r)^{\gamma - \beta}.
		\end{equation*}
		
		The~fields \begin{math} W = \Phi \nu \end{math} and\nobreakspace \begin{math} \nabla_{S_{0}}W \end{math}
		are bounded globally. Hence \begin{math} T_{t} \end{math} has bounded area distortion,
		uniformly in\nobreakspace \begin{math} \lvert t \rvert \le t_{0} \end{math}. Each~horizontal slice
		of\nobreakspace \begin{math} S_{0} \end{math} outside the~compact filling has area
		\begin{math} O(H^{6}) \end{math} in\nobreakspace \begin{math} B_{H}^{7} \end{math} by~the cap and cone
		charts. Its~normal speed in~height is bounded, so integrating the~slice areas over a~height
		interval of length\nobreakspace \begin{math} O(H) \end{math} yields\nobreakspace \begin{math} O(H^{7}) \end{math}.
		For a~fixed moving target \begin{math} P_{t} = T_{t}(P) \end{math}, all
		large\nobreakspace \begin{math} R \end{math} and ambient balls centered
		at\nobreakspace \begin{math} P_{t} \end{math}, we then have
		\begin{equation*}
			\sup_{|t| \le t_{0}} \sum_{k \ge 0}
			(2^{k}R)^{-8 - s} \,
			\mathcal{H}^{7} \bigl(T_{t}(S_{0}) \cap B_{2^{k + 1}R}(P_{t}) \bigr)
			\le C_{P} \sum_{k \ge 0}(2^{k}R)^{-1 - s} \le C_{P, s}R^{-1 - s}.
		\end{equation*}
		Boundedness of \begin{math} V_{t}(T_{t}(Q)) = W(Q) \end{math} gives the~uniform tail
		condition. The first\nobreakspace variation formula now yields
		\begin{equation*}
			\frac{d}{dt}H_{s}[u_{t}](T_{t}(P)) =
			2 \PV \int_{T_{t}(S_{0})}
			\frac{(W(P) - W(Q)) \cdot \nu_{t}(T_{t}(Q))}
			{|T_{t}(P) - T_{t}(Q)|^{8 + s}} \, d \sigma_{t}(T_{t}(Q)).
		\end{equation*}
		Given any~sequence of targets tending to\nobreakspace infinity and~any sequence of parameters
		\begin{math} \lvert t \rvert \le t_{0} \end{math}, pass to a~subsequence, translate
		the~target height to\nobreakspace zero and rescale by\nobreakspace \begin{math} L \end{math} as\nobreakspace in the~table below.
		\[
		\begin{array}{c|c|c|c}
			& L & \textnormal{limiting surface} & \textnormal{limiting velocity }L^{\beta} W\\ \hline
			r/\lambda\ \textnormal{bounded} & \lambda & S_{\pm} \times \R & \psi_{M} \nu_{\infty}\\
			r/\lambda \longrightarrow \infty\ \textnormal{or bounded height} & r & \Sigma \times \R & B|Y|^{-\beta} \nu_{\infty} .
		\end{array}
		\]
		Here\nobreakspace \begin{math} Y \end{math} is~the horizontal source coordinate in\nobreakspace the\nobreakspace limit, and~the
		limiting normals are oriented by subsequential convergence. In\nobreakspace both cases
		\begin{math} L \asymp r \end{math} along~the sequence and
		\begin{math} L \longrightarrow \infty \end{math}. We fix a~compact regular source region
		\begin{math} \epsilon \le \lvert Y \rvert \le H \end{math},
		\begin{math} \lvert \tau \rvert \le H \end{math} in rescaled horizontal and vertical
		coordinates. If\nobreakspace \begin{math} L = \lambda(z) \end{math},
		then\nobreakspace \begin{math} HL/Z \to 0 \end{math}, so \begin{math} z + L \tau \end{math} stays on
		the\nobreakspace same positive or negative end and
		\begin{math} a = \lambda(z + L \tau)/L = 1 + O_{H}(L/Z) \end{math}. The~rescaled horizontal
		maps are\nobreakspace \begin{math} P \mapsto aP \end{math}, \begin{math} P \in S_{\pm} \end{math},
		on~the core, and
		\begin{equation*}
			(u, \omega) \mapsto u \omega +
			[a h_{\pm}(u/a) + \chi(u/a)D(Lu, z + L \tau)/L] \nu_{\Sigma}(\omega)
		\end{equation*}
		on~the conical end, including the~collar. For bounded
		\begin{math} \lvert Y \rvert \end{math}, the~matching estimate gives convergence
		of\nobreakspace \begin{math} \chi D/L \end{math} and~its first\nobreakspace two derivatives to\nobreakspace zero. The two
		parametrizations cover the~slice and agree where they overlap, so the~cap occurs with
		multiplicity one in\nobreakspace the\nobreakspace limit.
		
		In~the cone case\nobreakspace \begin{math} L = r \end{math} and
		\begin{equation*}
			\sup_{|\tau| \le H} \frac{(2 + |z + L \tau|)^{1/p}}{L}
			\le C_{H} \left[\frac{(2 + |z|)^{1/p}}{L} + L^{1/p - 1} \right] \longrightarrow 0 .
		\end{equation*}
		The~rescaled core and collar thus lie in\nobreakspace \begin{math} \lvert Y \rvert < \epsilon \end{math}
		for large\nobreakspace \begin{math} L \end{math}. Over~the prescribed region the construction consists
		of\nobreakspace one graph over \begin{math} \Sigma \times \R \end{math}, since~the filling is confined
		to a~bounded physical radius. The~offset \begin{math} T_{t} \end{math} is injective, so the
		parametrizations also cover the corresponding images.
		
		On compact regular charts, the\nobreakspace same scaled estimates give convergence of~the rescaled
		original graph through three derivatives and of~its normals through two. In~the cap case
		\begin{math} L^{\beta} \Phi = a^{-\beta} \psi_{M} \end{math} in~the transported
		coordinates, with\nobreakspace \begin{math} a \to 1 \end{math} in\nobreakspace \begin{math} C^{2} \end{math}. In~the
		cone case the~footpoint coordinates give
		\begin{math} L^{\beta} \Phi = B(y/L)^{-\beta} \end{math}. Thus
		\begin{math} L^{\beta} W \end{math} converges in\nobreakspace \begin{math} C^{2} \end{math} in\nobreakspace either
		case. The~rescaled displacement is \begin{math} tL^{-1 - \beta}(L^{\beta} W) \end{math},
		giving convergence of~the offset parametrizations in\nobreakspace \begin{math} C^{2} \end{math}
		uniformly in\nobreakspace \begin{math} t \end{math}. This is enough to subtract the~tangent term in~the
		first\nobreakspace variation formula.
		
		Set \begin{math} \widehat{W} = L^{\beta} W \end{math} and
		\begin{math} \widehat{P} = (T_{t}(P) - (0, z))/L \end{math}, and use hats also for~the
		rescaled source and area. Pulling back by\nobreakspace \begin{math} T_{t} \end{math} distorts area by
		a~uniformly bounded factor in~view of
		\begin{math} \lvert \nabla W \rvert \lesssim(1 + r)^{-1 - \beta} \end{math}. On~an exterior
		horizontal slice \begin{math} S_{z'} \end{math} of~the original graph, cap dilation and~the
		conical charts give \begin{math} \lvert S_{z'} \cap B_{H} \rvert \lesssim H^{6} \end{math},
		while the~bound on~slice speed gives
		\begin{math} d \sigma_{0}\lesssim d \sigma_{z'} \, dz' \end{math}. Hence
		\begin{equation*}
			\int_{S_{z'} \cap B_{H}}|Q_{h}|^{-a} \, d \sigma_{z'}
			\lesssim \sum_{k \ge 0}(2^{-k}H)^{6 - a}\lesssim H^{6 - a}
			\qquad \textnormal{for }a = 0, \beta.
		\end{equation*}
		After rescaling, the~integral of\nobreakspace \begin{math} 1 + \lvert \widehat{W} \rvert \end{math} over
		sources with \begin{math} \lvert \widehat{Q}_{h} \rvert < \epsilon \end{math} and
		\begin{math} \lvert \widehat{Q}_{z} \rvert < T \end{math} is at\nobreakspace most
		\begin{math} C_{T}[(\epsilon + C/L)^{6 - \beta} + (\epsilon + C/L)^{6}] + O(L^{\beta - 7}) \end{math}.
		The~bounded offset accounts for\nobreakspace \begin{math} C/L \end{math} and~the compact filling for~the
		last\nobreakspace term. The~rescaled target remains a~positive horizontal distance from~the axis. On
		a~shell \begin{math} \lvert \widehat{Q} - \widehat{P} \rvert \asymp H \ge 2 \end{math} both
		the slice radius and~the length of~the height interval are\nobreakspace \begin{math} O(H) \end{math}, so
		the~same~estimate bounds the~weighted integral by
		\begin{math} O(H^{7} + H^{7 - \beta}) \end{math}. Multiplication
		by\nobreakspace \begin{math} H^{-8 - s} \end{math} gives a~uniformly vanishing dyadic tail. Near~the
		moving target, subtraction of~the odd linear\nobreakspace term leaves an~error of
		\begin{math} O(\int_{0}^{\epsilon} u^{-s} \, du) = O(\epsilon^{1 - s}) \end{math} uniformly
		by the\nobreakspace \begin{math} C^{2} \end{math} bounds. These~three estimates give convergence of~the
		full derivative,
		\begin{align*}
			L^{1 + s + \beta} \frac{d}{dt}H_{s}[u_{t}](T_{t}(P))
			\longrightarrow
			\begin{cases}
				-2c_{v} J_{S_{\pm}} \psi_{M}(P_{\infty}) > 0, &\textnormal{if }L = \lambda,\\
				-2c_{v} Bc_{s}(\beta) > 0, &\textnormal{if }L = r .
			\end{cases}
		\end{align*}
		In~the cap case\nobreakspace \begin{math} P_{\infty} \end{math} is~the horizontal cap target.
		Since\nobreakspace \begin{math} r/\lambda \end{math} stays bounded away from\nobreakspace zero, the~continuous
		positive limiting derivative has a~positive minimum on~each such compact range. In~the cone
		case the~normalized target radius is~one. It follows that
		\begin{math} \frac{d}{dt}H_{s}[u_{t}](T_{t}(P)) \ge c \rho(r) \end{math} uniformly for
		large\nobreakspace \begin{math} r \end{math} and\nobreakspace \begin{math} \lvert t \rvert \le t_{0} \end{math}.
		Indeed, a~sequence violating this~bound would have a~subsequence contradicting one of~the
		two~limits. Since \begin{math} H_{s}[u_{0}] = o(\rho) \end{math}, integrating
		from\nobreakspace \begin{math} 0 \end{math} to\nobreakspace \begin{math} \pm t_{0} \end{math} proves the~curvature
		inequalities for\nobreakspace \begin{math} L = u_{-t_{0}} \end{math}
		and\nobreakspace \begin{math} U = u_{t_{0}} \end{math}. Integrating the~height derivative gives
		the~claimed bound on\nobreakspace \begin{math} U - L \end{math}.
		
		The~positive minimum radius of each\nobreakspace cap gives \begin{math} \lambda\lesssim r \end{math} and
		hence \begin{math} \lvert z \rvert \lesssim r^{p} \end{math} on~the ends and in~the central
		region. On a~compact angular subcone of a~chamber the~ratio
		\begin{math} r/\lambda \end{math} stays bounded. If~it diverged along a~sequence,
		the~relative distance of~the slices from\nobreakspace \begin{math} \Sigma \end{math} would tend to\nobreakspace zero.
		At bounded scaled radii the~slices converge to~the cap in~their own chamber, so
		\begin{math} \pm z \asymp r^{p} \end{math} on~the corresponding subcone.
		
		At\nobreakspace \begin{math} z = \pm r \end{math} the~signed heights over \begin{math} \Sigma \end{math}
		are \begin{math} \pm r^{1 - \gamma} + o(r^{1 - \gamma}) \end{math}. Monotonicity
		gives\nobreakspace \begin{math} \lvert u_{0} \rvert \lesssim r \end{math} between those heights. For
		$a_0=(1+\alpha^2)^{-1/2}$ and $b_0=\alpha a_0$, the rotation
		introduced above has unit Jacobian. Thus
		\begin{equation*}
			dX = (a_{0}r - b_{0} \tau)^{3}(b_{0}r + a_{0} \tau)^{2}
			\, dr \, d \tau \, d \omega_{3} \, d \omega_{2} .
		\end{equation*}
		For\nobreakspace \begin{math} 4R/3 < r < 5R/3 \end{math} and
		\begin{math} \lvert \tau \rvert < cr^{1 - \gamma} \end{math} the~strip is contained in
		\begin{math} B_{2R} \setminus B_{R} \end{math} because
		\begin{math} |X|^{2} = r^{2} + \tau^{2} \end{math}. Its~volume is
		\begin{math} \gtrsim R^{5} R R^{1 - \gamma} = R^{8 - p} \end{math}. The~height offsets are
		\begin{math} O(R^{\gamma - \beta}) \end{math}, so both~barriers
		are\nobreakspace \begin{math} O(R) \end{math} on~the entire strip.
	\end{proof}
	
	\section{Exhaustion between two exterior barriers}\label{sec:8-1}
	The barriers satisfy the curvature inequalities outside a fixed ball.
	We solve the variational problem on expanding balls and seek a bound
	independent of their radii.
	
	Fix $0<s<1$. For $X,Y\in\R^n$, write
	\begin{equation*}
		d = \lvert X - Y \rvert , \quad \delta h = h(X) - h(Y), \quad D_{h} = \delta h/d, \quad
		d \mu = d^{-n - s} \, dX \, dY .
	\end{equation*}
	Set \begin{math} G(t) = \int_{0}^{t}(1 + z^{2})^{-(n + 1 + s)/2} \, dz \end{math} and
	\begin{math} g_{\infty} = G(+\infty) \end{math}. Then\nobreakspace \begin{math} G \end{math} is odd
	and\nobreakspace \begin{math} 0 < G' \le 1 \end{math}. For\nobreakspace any measurable real-valued
	function\nobreakspace \begin{math} v \end{math} and~any \begin{math} h \in W^{s, 1}(\R^{n}) \end{math},
	we follow\nobreakspace \cite[(1.6)]{CL} and define the~weak graph operator by
	\begin{equation*}
		\langle \mathcal{H}_{s} v, h \rangle = \iint G(D_{v})\delta h \, d \mu, \qquad
		\lvert \langle \mathcal{H}_{s} v, h \rangle \rvert \le g_{\infty}[h]_{s, 1; \R^{n}}.
	\end{equation*}
	
	For~smooth \begin{math} v \end{math}, the~identities in\nobreakspace \cite[(1.5)--(1.6)]{CL} give
	\begin{equation*}
		H_{s}[v](X) = 2 \, \PV \int_{\R^{n}} G(D_{v})d^{-n - s} \, dY, \qquad
		\langle \mathcal{H}_{s} v, h \rangle = \int_{\R^{n}}H_{s}[v]h \, dX
	\end{equation*}
	for\nobreakspace every compactly supported \begin{math} h \in W^{s, 1}(\R^{n}) \end{math}, with~no growth
	restriction on\nobreakspace \begin{math} v \end{math}. Reflection about \begin{math} (X, v(X)) \end{math}
	shows that the signed integral of~the tangent half-space vanishes for~both ambient and
	horizontal truncations. On compact\nobreakspace sets the~subgraph and~the half-space differ along
	vertical sections of~length at\nobreakspace most \begin{math} Cd^{2} \end{math}
	for\nobreakspace \begin{math} d < 1 \end{math}. The contribution of~this difference
	on\nobreakspace \begin{math} d < \epsilon \end{math} is bounded in absolute value by
	\begin{equation*}
		C \int_{0}^{\epsilon} t^{n - 1}t^{2}t^{-n - 1 - s} \, dt
		= C \epsilon^{1 - s}/(1 - s).
	\end{equation*}
	Thus the two principal\nobreakspace values agree. For\nobreakspace \begin{math} d > \epsilon \end{math}, integration
	in~the vertical coordinate\nobreakspace \begin{math} z = v(X) + d \tau \end{math} gives
	\begin{equation*}
		\int_{\R} \sgn (\tau + D_{v})(1 + \tau^{2})^{-(n + 1 + s)/2} \, d \tau = 2G(D_{v}).
	\end{equation*}
	For uniform control of~the truncated curvature on compact\nobreakspace sets, combine this local\nobreakspace estimate
	with~the bound\nobreakspace \begin{math} g_{\infty} \end{math} for\nobreakspace \begin{math} d \ge 1 \end{math}. After
	multiplication by\nobreakspace \begin{math} h \end{math} and interchange of\nobreakspace \begin{math} X, Y \end{math}
	in~one copy of~the integral, we have~the integrable majorant
	\begin{math} g_{\infty} \lvert \delta h \rvert \end{math} with respect
	to\nobreakspace \begin{math} d \mu \end{math}. The~weak identity follows by dominated convergence.
	
	\begin{lemma}\label{lem:8-1}
		Let\nobreakspace \begin{math} n \ge 2 \end{math}, \begin{math} 0 < s < 1 \end{math}
		and\nobreakspace \begin{math} 1 < p < n + 1 \end{math}. Suppose
		that\nobreakspace \begin{math} D \subset \R^{n} \end{math} and
		\begin{math} v:\R^{n} \longrightarrow \R \end{math} are measurable.
		Write\nobreakspace \begin{math} B_{R} = B_{R}(0) \end{math}. Fix\nobreakspace \begin{math} \eta, C > 0 \end{math} and
		suppose that for\nobreakspace some \begin{math} R \end{math} with
		\begin{math} R^{1 - p} \le \eta/2 \end{math},
		\[
		\begin{gathered}
			\min \{|D \cap B_{R}|, |D^{c} \cap B_{R}|\} \ge \eta R^{n},\\
			\|w_{R} - v\|_{L^{\infty}(B_{R})} \le CR, \qquad
			\|\nabla w_{R}\|_{L^{\infty}(B_{R})} \le CR^{p - 1}
		\end{gathered}
		\]
		for\nobreakspace some Lipschitz function\nobreakspace \begin{math} w_{R} \end{math} on\nobreakspace \begin{math} B_{R} \end{math}.
		Then
		\begin{equation*}
			Q_{v, R}(D) := 2 \int_{(D \cap B_{R}) \times (D^{c} \cap B_{R})}[g_{\infty} - G(D_{v})] \, d \mu
			\  \ge \ cR^{n + 2 - 2p - s}.
		\end{equation*}
		Here\nobreakspace \begin{math} c > 0 \end{math} depends only
		on\nobreakspace \begin{math} n, s, p, \eta, C \end{math}. If~the hypotheses hold for\nobreakspace every sufficiently
		large\nobreakspace \begin{math} R \end{math} and\nobreakspace \begin{math} 2p < n + 2 - s \end{math}, then
		\begin{math} Q_{v}(D) := 2 \int_{D \times D^{c}}[g_{\infty} - G(D_{v})] \, d \mu = \infty \end{math}.
	\end{lemma}
	\begin{proof}
		Set\nobreakspace \begin{math} D_{+} = D \cap B_{R} \end{math},
		\begin{math} D_{-} = B_{R} \setminus D \end{math} and
		\begin{math} m = R^{n + 1 - p} \le \eta R^{n}/2 \end{math}, where~the inequality follows
		from~the hypothesis. The~quantiles
		\[
		\begin{gathered}
			a = \inf \{t:\lvert D_{+} \cap \{w_{R} \le t\} \rvert \ge m\},\\
			b = \sup \{t:\lvert D_{-} \cap \{w_{R} \ge t\} \rvert \ge m\}
		\end{gathered}
		\]
		are finite because \begin{math} w_{R} \end{math} is bounded. By continuity of measure from
		above, the two regions at\nobreakspace \begin{math} a, b \end{math} each~have measure at\nobreakspace least
		\begin{math} m \end{math}. With strict inequalities, continuity from below gives an
		upper\nobreakspace bound of\nobreakspace \begin{math} m \end{math} for\nobreakspace each measure.
		
		Suppose\nobreakspace \begin{math} a > b \end{math} and truncate at~the two~quantiles by setting
		\begin{math} w = \min \{(w_{R} - b)_{+}, a - b\} \end{math}. Each of~the level sets
		corresponding to\nobreakspace \begin{math} 0 \end{math} and\nobreakspace \begin{math} a - b \end{math} has measure
		at\nobreakspace least \begin{math} \eta R^{n}/2 \end{math}. The~gradient vanishes almost\nobreakspace everywhere
		outside the intermediate set\nobreakspace \begin{math} \{b < w_{R} < a\} \end{math}, whose measure is
		at\nobreakspace most \begin{math} 2m \end{math} by considering its intersections
		with $D_\pm$. Indeed the $D_+$ portion lies in $\{w_R<a\}$
		and the $D_-$ portion lies in $\{w_R>b\}$.
		Writing $\bar w$ for the mean of $w$, the two extreme level sets
		contribute at least
		$(\eta R^n/2)(\bar w+a-b-\bar w)$ to its mean absolute deviation
		integrated over the ball. Hence the $L^1$ Poincar\'e inequality
		on convex domains \cite{AD} gives
		\[
		(\eta R^n/2)(a-b)\le\int_{B_R}|w-\bar w|
		\le C_nR\int_{B_R}|\nabla w|\le 2C_nC m R^p.
		\]
		Since $mR^{p-n}=R$, this gives $a-b\le (4C_nC/\eta)R$.
		If $a\le b$, the bound for $(a-b)_+$ is automatic.
		For almost every $(X,Y)$ in the product of the two quantile regions,
		\[
		d+(\delta v)_+\le 2R+(a-b)_++2CR\le C'R .
		\]
		For $A=1+t_+$, the interval $[A,2A]$ lies above $t$. Therefore
		\[
		g_\infty-G(t)\ge A(1+4A^2)^{-(n+1+s)/2}
		\ge 5^{-(n+1+s)/2}A^{-n-s}.
		\]
		Since the product has measure at least $m^2$, its contribution is
		at least
		\begin{equation*}
			c m^{2} R^{-n - s} = cR^{n + 2 - 2p - s},
		\end{equation*}
		since \begin{math} d(1 + (D_{v})_{+}) = d + (\delta v)_{+} \end{math}. Nonnegativity of~the
		integrand and \begin{math} Q_{v}(D) \ge Q_{v, R}(D) \end{math} give the~last assertion.
	\end{proof}
	
	\begin{theorem}\label{thm:8-1}
		Let \begin{math} n = 7, \ 0 < s < 1, \ 1 < p < (8 - s)/2 \end{math}, and
		let\nobreakspace \begin{math} K \end{math} be a~ball centered at\nobreakspace zero. Suppose that
		\begin{math} L, U \in C^{\infty}(\R^{7}) \end{math} satisfy\nobreakspace \begin{math} L \le U \end{math}
		everywhere and \begin{math} \mathcal{H}_{s} L \le 0 \le \mathcal{H}_{s} U \end{math} weakly
		outside \begin{math} \overline{K} \end{math}. Assume also that the following estimates hold
		for~fixed constants \begin{math} c, C, R_{0} > 0 \end{math}.
		\begin{enumerate}
			\item On each sufficiently large\nobreakspace ball\nobreakspace \begin{math} B_{R} \end{math} there exists a Lipschitz function\nobreakspace \begin{math} w_{R} \end{math} such that
			\begin{equation*}
				\max_{g = L, U}\|g - w_{R}\|_{L^{\infty}(B_{R})} \le CR, \qquad
				\|\nabla w_{R}\|_{L^{\infty}(B_{R})} \le CR^{p - 1}.
			\end{equation*}
			\item At \begin{math} R_{i} = 4^{i} R_{0}, \ i \ge 0 \end{math}, the sets
			\begin{equation*}
				A_{i} = \{R_{i} < \lvert X \rvert < 2R_{i}:\ \lvert L(X) \rvert + \lvert U(X) \rvert \le CR_{i}\}
				\quad \textnormal{satisfy} \quad \lvert A_{i} \rvert \ge c R_{i}^{8 - p}.
			\end{equation*}
		\end{enumerate}
		Then there exist \begin{math} u \in C^{\infty}(\R^{7}) \end{math}
		and\nobreakspace \begin{math} C_{*} < \infty \end{math} such\nobreakspace that\nobreakspace \begin{math} u(0) = 0 \end{math},
		\begin{math} L - C_{*} \le u \le U + C_{*} \end{math},
		and\nobreakspace \begin{math} E = \{z < u(X)\} \end{math} minimizes \begin{math} s \end{math}-perimeter
		in every\nobreakspace ball for~its exterior\nobreakspace data. The~graph inherits every~common compact group of
		orthogonal symmetries of\nobreakspace \begin{math} L, U \end{math}.
		
		Let\nobreakspace \begin{math} C \end{math} be~an open cone
		with\nobreakspace \begin{math} \lvert \partial C \rvert = 0 \end{math} and both\nobreakspace chambers nonempty. If
		for\nobreakspace every unit direction in~the corresponding chamber we have
		\begin{equation*}
			L(R \omega)/R \longrightarrow +\infty \quad \textnormal{if } \omega \in C, \qquad
			U(R \omega)/R \longrightarrow -\infty \quad \textnormal{if } \omega \notin \overline{C},
		\end{equation*}
		then\nobreakspace \begin{math} u \end{math} is nonaffine and
		\begin{math} \chi_{R^{-1}E} \longrightarrow \chi_{C \times \R} \end{math} in
		\begin{math} L^{1}_{\mathrm{loc}} \end{math} as
		\begin{math} R \longrightarrow \infty \end{math}.
	\end{theorem}
	
	\begin{proof}
		For\nobreakspace each integer \begin{math} T \end{math} with
		\begin{math} \overline{K} \subset B_{T} \end{math}, consider the~Dirichlet problem
		\begin{equation*}
			\mathcal{H}_{s} u_{T} = 0 \quad \textnormal{in }B_{T}, \qquad
			u_{T} = (L + U)/2 \quad \textnormal{on }B_{T}^{c} .
		\end{equation*}
		For existence and uniqueness we apply\nobreakspace \cite[Theorems~1.3, 1.4 and~1.10]{CL}. The
		kernel\nobreakspace \begin{math} G' \end{math} is even, continuous, strictly positive and bounded
		by~one, with \begin{math} \int_{0}^{\infty} tG'(t) \, dt = 1/(n + s - 1) \end{math}.
		Each\nobreakspace ball\nobreakspace \begin{math} B \end{math} has Lipschitz boundary, and
		\begin{equation*}
			J_{B} = \int_{B \times B^{c}}d \mu \le
			\frac{\lvert S^{n - 1} \rvert }{s} \int_{B} \operatorname{dist}(X, \partial B)^{-s} \, dX < \infty
		\end{equation*}
		by polar integration since $s<1$. For $\varphi=(L+U)/2$ and any
		bounded exterior collar $D$ of $B_T$, one has
		\[
		\int_{B_T}\int_D\frac{|\varphi(Y)|}{|X-Y|^{7+s}}\,dY\,dX
		\le J_{B_T}\|\varphi\|_{L^\infty(D)}<\infty.
		\]
		Thus the local tail condition \cite[(1.13)]{CL} holds even though
		the data may grow superlinearly at infinity. Theorems~1.3 and~1.4
		of \cite{CL} give a unique variational minimizer in $W^{s,1}(B_T)$
		bounded on $B_T$. By \cite[Theorem~1.10 and Corollary~2.22]{CL}
		it solves the weak equation, is smooth in $B_T$, and its subgraph
		locally minimizes in $B_T\times\R$. Uniqueness gives all common
		symmetries of $L$ and $U$.
		
		On~any ball\nobreakspace \begin{math} B \end{math}, the~zero extension of a~bounded
		function\nobreakspace \begin{math} h \in W^{s, 1}(B) \end{math} satisfies
		\begin{equation*}
			[h]_{s, 1; \R^{n}} \le [h]_{s, 1; B} + 2J_{B}\|h\|_{\infty}, \qquad
			[h]_{s, 1; B} = \int_{B^{2}}|\delta h| \, d \mu .
		\end{equation*}
		For\nobreakspace \begin{math} B \subseteq B_{T} \end{math} this~extension is therefore an~admissible
		test\nobreakspace function by\nobreakspace \cite[Lemma~2.17 and Corollary~2.18]{CL}. Testing the~weak inequalities
		outside \begin{math} \overline{K} \end{math} with nonnegative smooth\nobreakspace functions and using
		the~preceding identity gives\nobreakspace \begin{math} H_{s}[U] \ge 0 \end{math}
		and\nobreakspace \begin{math} H_{s}[L] \le 0 \end{math} almost\nobreakspace everywhere off \begin{math} K \end{math}.
		
		To estimate the~excursions of~the solution above the~upper barrier and below the~lower one,
		set
		\begin{equation*}
			M_{T} = \max \{\|(u_{T} - U)_{+}\|_{L^{\infty}(K)}, \|(L - u_{T})_{+}\|_{L^{\infty}(K)}\}.
		\end{equation*}
		Let\nobreakspace \begin{math} e = (u_{T} - U)_{+} \end{math}. By Lipschitz truncation and~the choice of
		exterior\nobreakspace data, both \begin{math} e \end{math} and\nobreakspace \begin{math} (e - M_{T})_{+} \end{math}
		are admissible test\nobreakspace functions on\nobreakspace \begin{math} B_{T} \end{math}. Testing the~difference
		of~the operators at\nobreakspace \begin{math} u_{T} \end{math} and\nobreakspace \begin{math} U \end{math}
		with\nobreakspace \begin{math} h = (e - M_{T})_{+} \end{math} gives
		\begin{equation*}
			0 \le \iint [G(D_{u_{T}}) - G(D_{U})]\delta h \, d \mu
			= -\int H_{s}[U]h \le 0 ,
		\end{equation*}
		since\nobreakspace \begin{math} h = 0 \end{math} almost\nobreakspace everywhere on\nobreakspace \begin{math} K \end{math}.
		Wherever \begin{math} \delta h \ne 0 \end{math}, the~integrand is strictly positive
		by~strict monotonicity of\nobreakspace \begin{math} G \end{math}. Thus \begin{math} h \end{math} is
		constant almost\nobreakspace everywhere and vanishes outside \begin{math} B_{T} \end{math}. By oddness
		we may apply the~same~argument to\nobreakspace \begin{math} -u_{T}, -U, -L \end{math}, obtaining
		\begin{math} L - M_{T} \le u_{T} \le U + M_{T} \end{math} almost\nobreakspace everywhere.
		
		It remains to~bound the~error independently of~the radius.
		Assume\nobreakspace \begin{math} M = M_{T} \ge 1 \end{math}. By oddness we can replace
		\begin{math} (u_{T}, L, U, w_{R}) \end{math} by
		\begin{math} (-u_{T}, -U, -L, -w_{R}) \end{math} to arrange that
		\begin{math} M = \|e\|_{L^{\infty}(K)} \end{math},
		where\nobreakspace \begin{math} e = (u_{T} - U)_{+} \end{math}. The~constants will be the\nobreakspace same for
		both\nobreakspace signs. Testing the~difference of~the operators against \begin{math} e \end{math}
		yields
		\begin{equation*}
			0 \le E_{T} = \iint [G(D_{u_{T}}) - G(D_{U})]\delta e \, d \mu
			= -\int H_{s}[U] e \le M \int_{K} \lvert H_{s}[U] \rvert \le C_{0} M .
		\end{equation*}
		The~integrand is nonnegative because \begin{math} G \end{math} is increasing and taking the
		positive\nobreakspace part preserves order.
		
		Write\nobreakspace \begin{math} m_{i} \end{math} for~the mean of\nobreakspace \begin{math} e/M \end{math} over
		\begin{math} A_{i} \end{math}. On \begin{math} A_{i} \times A_{i + 1} \end{math}
		the~distance and~the difference quotient satisfy
		\begin{math} 2R_{i} \le d \le 10R_{i} \end{math}
		and\nobreakspace \begin{math} \lvert D_{U} \rvert \le 5C/2 \end{math}.
		Whenever\nobreakspace \begin{math} \delta e \end{math} is nonzero, it has~the sign
		of\nobreakspace \begin{math} \delta(u_{T} - U) \end{math} and magnitude at\nobreakspace most
		\begin{math} \min (M, \lvert \delta(u_{T} - U) \rvert ) \end{math}. In~the integral
		of\nobreakspace \begin{math} G' \end{math} starting at\nobreakspace \begin{math} D_{U} \end{math} we need only
		the~first unit of~the interval, or~the entire interval if~it is shorter.
		There\nobreakspace \begin{math} G' \end{math} has a~uniform positive lower\nobreakspace bound. We obtain
		\begin{equation*}
			[G(D_{u_{T}}) - G(D_{U})]\delta e
			\ge c|\delta e|\min (1, |\delta e|/d) \ge c \frac{|\delta e|^{2}}{R_{i} + M}.
		\end{equation*}
		Jensen's inequality gives
		\begin{equation*}
			\int_{A_{i} \times A_{i + 1}}|\delta e|^{2} \, dX \, dY
			\ge |A_{i}||A_{i + 1}|M^{2}|m_{i} - m_{i + 1}|^{2}.
		\end{equation*}
		Since \begin{math} d^{-7 - s} \ge (10R_{i})^{-7 - s} \end{math} there and
		\begin{math} |A_{i}||A_{i + 1}| \ge c^{2} 4^{8 - p}R_{i}^{16 - 2p} \end{math},
		\begin{equation*}
			C_{0} M \ge E_{T} \ge c R_{i}^{9 - 2p - s} \frac{M^{2}}{R_{i} + M}|m_{i} - m_{i + 1}|^{2} .
		\end{equation*}
		For $R_i\ge1$, $M\ge1$, we have $(R_i+M)/M\le2R_i$.
		Set $\epsilon=(8-2p-s)/2>0$. Dividing the preceding inequality
		by $cR_i^{9-2p-s}M^2/(R_i+M)$ gives
		$|m_i-m_{i+1}|\le C R_i^{-\epsilon}$.
		Since $e=0$ off $B_T$, $m_i=0$ whenever $R_i\ge T$.
		Telescoping therefore gives
		\[
		m_I\le C\sum_{i\ge I}R_i^{-\epsilon}
		=\frac{C R_I^{-\epsilon}}{1-4^{-\epsilon}}<\frac14
		\]
		for a fixed large $I$ independent of $T$ and of the choice of sign.
		
		Fix\nobreakspace \begin{math} R \end{math} large\nobreakspace enough that
		\begin{math} K \cup A_{I} \subset B_{R/2} \end{math} and
		take\nobreakspace \begin{math} T > R \end{math}. Choose\nobreakspace \begin{math} X^{+} \in K \end{math}
		and\nobreakspace \begin{math} X^{-} \in A_{I} \end{math} with\nobreakspace \begin{math} e(X^{+}) > 7M/8 \end{math}
		and\nobreakspace \begin{math} e(X^{-}) < M/4 \end{math}. The~ambient balls of
		radius\nobreakspace \begin{math} R/2 \end{math} centered at
		\begin{math} (X^{\pm}, u_{T}(X^{\pm})) \end{math} are compactly contained in~the minimizing
		cylinder \begin{math} B_{T} \times \R \end{math}, with centers on~the smooth\nobreakspace graph.
		By\nobreakspace \cite[Theorem~4.1]{CRS}, the~subgraph in~the first ball and~its complement in~the second
		each~have volume at\nobreakspace least \begin{math} cR^{8} \end{math}. Each~vertical section has length
		at\nobreakspace most \begin{math} R \end{math}. Thus the~sections of positive length project onto
		two~subsets of\nobreakspace \begin{math} B_{R} \end{math}, each of measure at\nobreakspace least
		\begin{math} cR^{7} \end{math}, on~which the~following inequalities hold, respectively.
		\begin{equation*}
			u_{T}(X) \ge u_{T}(X^{+}) - R/2, \qquad u_{T}(X) \le u_{T}(X^{-}) + R/2 .
		\end{equation*}
		Set \begin{math} d_{R} = R/2 + \operatorname{osc}_{B_{R}}U \end{math}.
		If\nobreakspace \begin{math} M > 12d_{R} \end{math}, then on~these two~subsets, respectively,
		\begin{equation*}
			e(X) > 7M/8 - d_{R} > 2M/3, \qquad e(X) < M/4 + d_{R} < M/3.
		\end{equation*}
		For $D_t=\{e>t\}$ and $M/3<t<2M/3$, these projected sets lie
		in $D_t$ and $D_t^c$, respectively. Their lower density $\eta$
		depends only on the ambient dimension and $s$. Thus, whenever
		$R$ is large enough for $R^{1-p}\le\eta/2$ and the approximation
		hypothesis, \textbf{Lemma~\ref{lem:8-1}} applied to $v=U$ yields
		$Q_{U,R}(D_t)\ge cR^{9-2p-s}$ with $c$ independent of $T,R,M,t$.
		
		On~the other hand, if\nobreakspace \begin{math} \delta e > 0 \end{math}, then we have
		\begin{math} \delta e \le d(D_{u_{T}})_{+}+\lvert \delta U \rvert \end{math}. Since
		\begin{equation*}
			a_{+}(g_{\infty} - G(a)) \le \int_{0}^{\infty} zG'(z) \, dz = \frac{1}{n + s - 1},
		\end{equation*}
		by exchanging \begin{math} X, Y \end{math} when\nobreakspace \begin{math} \delta e < 0 \end{math}, we
		obtain
		\begin{equation*}
			0 \le g_{\infty} \lvert \delta e \rvert - G(D_{u_{T}})\delta e
			\le d/(n + s - 1) + 2g_{\infty} \lvert \delta U \rvert .
		\end{equation*}
		This upper\nobreakspace bound has integral at\nobreakspace most
		\begin{equation*}
			C(1 + \|\nabla U\|_{L^{\infty}(B_{R})})|B_{R}| \, |S^{6}|
			\int_{0}^{2R} t^{-s} \, dt = :C_{R} < \infty
		\end{equation*}
		against \begin{math} d \mu \end{math} on\nobreakspace \begin{math} B_{R}^{2} \end{math}, independently
		of\nobreakspace \begin{math} T \end{math} and\nobreakspace \begin{math} M \end{math}.
		Since\nobreakspace \begin{math} 0 \le e \le M \end{math}, we have
		\begin{equation*}
			\int_{0}^{M} \mathbf{1}_{\{e(Y) \le t < e(X)\}} \, dt = (\delta e)_{+},
			\quad
			(\delta e)_{+}+(-\delta e)_{+} = \lvert \delta e \rvert .
		\end{equation*}
		Integrating \begin{math} \mathbf{1}_{\{e(Y) \le t < e(X)\}} \end{math}
		in\nobreakspace \begin{math} t \end{math} and using symmetry, Tonelli's theorem and positivity of~the
		integrand in\nobreakspace \begin{math} E_{T} \end{math} gives
		\begin{align*}
			c M R^{9 - 2p - s} &\le \int_{0}^{M} Q_{U, R}(D_{t}) \, dt\\
			&= \int_{B_{R}^{2}} \bigl[g_{\infty}|\delta e| - G(D_{U})\delta e \bigr] \, d \mu\\
			&\le E_{T} + C_{R} \le C_{0}M + C_{R} .
		\end{align*}
		Now fix $R$ satisfying the above geometric and approximation
		requirements and so large that $cR^{9-2p-s}>C_0+1$, with $c$
		including the factor $1/3$ from the length of the middle range of
		levels. This choice is independent of $M,T$.
		For $T>R$, if $M\ge1$ and $M>12d_R$, the last inequality forces
		$M\le C_R$. Otherwise $M\le\max(1,12d_R)$. Taking the larger of
		the bounds for the two signs and including the finitely many
		integers $T\le R$ gives $\sup_T M_T<\infty$.
		
		Returning to the original orientation, fix $r>0$ and take $T>2r$.
		By the trapping estimate,
		\[
		\|u_T\|_{L^\infty(B_r)}
		\le \max\{\|L\|_{L^\infty(B_r)},\|U\|_{L^\infty(B_r)}\}+\sup_T M_T=:D_r .
		\]
		The subgraph minimizes locally in $B_{2r}\times\R$. Hence the gradient
		estimate of Cabr\'e and Cozzi \cite[Theorem 1.1]{CC} gives
		\[
		\|\nabla u_T\|_{L^\infty(B_r)}
		\le C(7,s)\left(1+\frac{2D_r}{r}\right)^{8+s}.
		\]
		By Arzel\`a--Ascoli and a diagonal choice, a subsequence converges
		locally uniformly to a locally Lipschitz function $u$. For every
		$h\in C_c^\infty(\R^7)$ the integrand in the weak equation is bounded by
		$g_\infty|\delta h|\in L^1(d\mu)$, so dominated convergence gives
		$\langle\mathcal H_s u,h\rangle=0$. By \cite[Theorem 1.10]{CL},
		$u$ is smooth and its subgraph minimizes in every ball.
		Every common symmetry and both barrier inequalities pass to the
		limit pointwise. The vertical
		translation that~subtracts \begin{math} u(0) \end{math} gives the~stated normalization
		and~the bounds with \begin{math} C_{*} = \sup_{T} M_{T} + \lvert u(0) \rvert \end{math}.
		
		Under~the stated directional limits, fix\nobreakspace \begin{math} X \ne 0 \end{math} off~the cone
		boundary. The~preceding estimates show that\nobreakspace \begin{math} u(RX)/R \end{math} tends to
		positive or negative infinity according to~the chamber. Indeed, use the
		direction\nobreakspace \begin{math} \theta = X/\lvert X \rvert \end{math} and
		radius\nobreakspace \begin{math} R \lvert X \rvert \end{math}. This~rules out affine solutions.
		Since~the cone boundary has measure\nobreakspace zero, the~claimed convergence of~the characteristic
		functions follows by dominated convergence on~each bounded cylinder.
	\end{proof}
	
	\begin{theorem}\label{thm:8-2}
		Under~the hypotheses of \textbf{Definition~\ref{def:7-1}}, there exists
		an\nobreakspace \begin{math} O(4) \times O(3) \end{math}-invariant smooth nonaffine graph
		\begin{math} u:\R^{7} \longrightarrow \R \end{math} with\nobreakspace \begin{math} u(0) = 0 \end{math}.
		Its~subgraph minimizes fractional \begin{math} s \end{math}-perimeter in every\nobreakspace ball
		in\nobreakspace \begin{math} \R^{8} \end{math} among all measurable sets with the\nobreakspace same exterior\nobreakspace data.
		The~dilates of~the normalized subgraph by\nobreakspace \begin{math} R^{-1} \end{math} converge in~local
		measure to\nobreakspace \begin{math} C \times \R \end{math} as
		\begin{math} R \longrightarrow \infty \end{math}. Moreover,
		with\nobreakspace \begin{math} p = 1 + \gamma \end{math}, we have
		\begin{equation*}
			\lvert u(X) \rvert \le C(1 + \lvert X \rvert )^{p}, \qquad
			ju(R \theta) \ge c_{K} R^{p} \quad \textnormal{if } \theta \in K, \ R \ge R_{K}
		\end{equation*}
		for~every~compact set\nobreakspace \begin{math} K \end{math} of~unit directions in chamber
		\begin{math} j = \pm 1 \end{math}.
	\end{theorem}
	\begin{proof}
		By \textbf{Proposition~\ref{prop:7-1}} and~the weak identity above,
		\begin{math} L, U \end{math} satisfy the~required weak inequalities outside a~ball. We take
		\begin{math} p = 1 + \gamma < (7 - s)/2 \end{math}
		and\nobreakspace \begin{math} w_{R} = u_{0}|_{B_{R}} \end{math}.
		Since\nobreakspace \begin{math} \beta > \gamma \end{math}, by the\nobreakspace same proposition we have
		\begin{equation*}
			\max_{g = L, U}\|g - w_{R}\|_{L^{\infty}(B_{R})} \le C, \qquad
			\|\nabla w_{R}\|_{L^{\infty}(B_{R})} \le CR^{p - 1}.
		\end{equation*}
		Choose\nobreakspace \begin{math} R_{0} \end{math} sufficiently large and dyadic.
		Each\nobreakspace \begin{math} 4^{i}R_{0} \end{math} is then dyadic, so the~common tube in
		\textbf{Proposition~\ref{prop:7-1}} gives the~required lower\nobreakspace bound
		for\nobreakspace \begin{math} \lvert A_{i} \rvert \end{math}. The~cone boundary is smooth off the\nobreakspace origin
		and hence has measure\nobreakspace zero. Since~the signed growth estimates imply the directional limits
		for\nobreakspace \begin{math} p > 1 \end{math}, we may apply \textbf{Theorem~\ref{thm:8-1}}. Both~height
		bounds follow from \begin{math} L - C_{*} \le u \le U + C_{*} \end{math}, because on
		each\nobreakspace compact angular subset \begin{math} C_{*} \le c_{K} R^{p}/2 \end{math} for\nobreakspace all
		sufficiently large\nobreakspace \begin{math} R \end{math}.
	\end{proof}

	\section{The double Jacobi root at the threshold}\label{sec:9-1}
	At~the endpoint of~the stability interval, the two radial powers coincide. We determine the
	two Jacobi\nobreakspace fields associated with~this double\nobreakspace root and use the logarithmic\nobreakspace term to construct
	a~comparison cap in each\nobreakspace chamber.
	
	Throughout Sections~\ref{sec:9-1}--\ref{sec:13-1} we set
	$s=\sigma_{4,3}$ and $\alpha=\alpha_{4,3}(s)$. For brevity, we denote
	\begin{math} C_{s} \end{math}, \begin{math} \Sigma_{s} \end{math},
	\begin{math} \Lambda_{s} \end{math} and\nobreakspace \begin{math} L_{s} \end{math}
	by\nobreakspace \begin{math} C \end{math}, \begin{math} \Sigma \end{math},
	\begin{math} \Lambda \end{math} and\nobreakspace \begin{math} L \end{math}, respectively.
	Let\nobreakspace \begin{math} d \ell \end{math} denote the~induced area\nobreakspace measure on~the link.
	Set\nobreakspace \begin{math} q = (7 + s)/2 \end{math}, \begin{math} \mu = (5 - s)/2 \end{math}
	and\nobreakspace \begin{math} p = 1 + \mu \end{math}.
	By\nobreakspace \cite[Theorem~1(3) and Proposition~6.1]{threshold},
	\begin{math} s = \sigma_{4, 3} \end{math} is~the zero of~the normalized gap on~the
	stationary\nobreakspace branch. In~the notation of Section~\ref{sec:2-1}, we thus
	have\nobreakspace \begin{math} G_{s} = 0 \end{math} and
	\begin{math} \Delta_{s} = L_{s}G_{s} = 0 \end{math}.
	
	\begin{lemma}\label{lem:9-1}
		For~either order of~the factors, the~canonical cap in\nobreakspace \eqref{eqn:2-1} has strictly negative
		curvature everywhere. Moreover, if\nobreakspace \begin{math} p = 1 + \mu \end{math}, then
		\begin{equation*}
			2 < \mu < 5/2, \qquad 2p < 7, \qquad 3p/2 - 2 \mu > 1/4, \qquad 7 - 2 \mu - 7/p > 0 .
		\end{equation*}
	\end{lemma}
	\begin{proof}
		Apply \textbf{Corollary~\ref{cor:2-1}} at\nobreakspace \begin{math} s = \sigma_{4, 3} \end{math}
		with~the two~choices of~slope \begin{math} a = \alpha, \alpha^{-1} \end{math} and
		with\nobreakspace \begin{math} b = a^{2} \end{math} in~each case. This~gives the first\nobreakspace assertion.
		Since\nobreakspace \begin{math} 0 < s < 1 \end{math} and\nobreakspace \begin{math} \mu = (5 - s)/2 \end{math}, we
		have\nobreakspace \begin{math} 2 < \mu < 5/2 \end{math}. The~definition
		\begin{math} p = 1 + \mu \end{math} then gives
		\begin{equation*}
			7 - 2p = s > 0, \qquad
			\tfrac{3}{2}p - 2 \mu = \tfrac{3 - \mu}{2} > \tfrac{1}{4}, \qquad
			7 - 2 \mu - \tfrac{7}{p} = \tfrac{\mu(5 - 2 \mu)}{p} = \tfrac{\mu s}{p} > 0 .
		\end{equation*}
	\end{proof}
	
	On the regular cone let $J=J_s$ be the operator of Section~\ref{sec:3-1},
	$K(P,Y)=|P-Y|^{-7-s}$ and $dS=d\mathcal H^6|_{\Sigma}$. For $w(r)=r^{-\mu}$
	and $\xi\in\Lambda$ write, as in \cite[Section~11.1]{DDW},
	\[
	\mathsf H_s=\PV\int_\Sigma(1-w(|Y|))K(\xi,Y)\,dS_Y,\qquad
	\mathsf A_s^2=\int_\Sigma(1-n(\xi)\cdot n(Y))K(\xi,Y)\,dS_Y.
	\]
	Subtracting at a common cutoff and using Proposition~\ref{prop:3-1} gives
	\begin{equation}\label{eqn:9-1}
		Jw(\xi)=\mathsf A_s^2-\mathsf H_s=-\Delta_s=-L_sG_s=0 .
	\end{equation}
	By homogeneity, $Jw=0$ on $\Sigma$ for either choice of normal.
	\begin{proposition}\label{prop:9-1}
		At $s=\sigma_{4,3}$ let $\mu=(5-s)/2$ and $w(r)=r^{-\mu}$. For $-1-s<g<6$,
		define \begin{math} c_{s}(g) \end{math} by
		\begin{math} J(r^{-g}) = c_{s}(g)r^{-g - 1 - s} \end{math}.
		Then\nobreakspace \begin{math} c_{s}(g) > 0 \end{math} for\nobreakspace every\nobreakspace \begin{math} g \ne \mu \end{math},
		and\nobreakspace \begin{math} \mu \end{math} is a~double zero. In\nobreakspace particular, both
		\begin{math} w \end{math} and\nobreakspace \begin{math} w \log r \end{math} solve
		\begin{math} Jf = 0 \end{math}. More generally, let\nobreakspace \begin{math} t = \log r \end{math}
		and\nobreakspace \begin{math} wF = w(r)F(t) \end{math}. If
		\begin{math} F:\R \longrightarrow \mathbb{C} \end{math} is smooth and satisfies
		\begin{math} \lvert F(t) \rvert \le C e^{a \lvert t \rvert } \end{math} for\nobreakspace some
		\begin{math} 0 < a < q \end{math}, then we have
		\begin{align}
			J(wF)(r \xi) &= r^{-\mu - 1 - s} \int_{0}^{\infty}
			[F(t + h) + F(t - h) - 2F(t)]k(h) \dd h, \label{eqn:9-2}\\
			k(h) &= k_{s}(h) = \int_\Lambda[2(\cosh h - \xi \cdot \omega)]^{-q} \dd \mathcal{H}^{5}(\omega).
			\notag
		\end{align}
		Here\nobreakspace \begin{math} k \end{math} is positive and even,
		\begin{math} k(h) \le C|h|^{-2 - s} \end{math}
		for\nobreakspace \begin{math} 0 < \lvert h \rvert \le 1 \end{math},
		\begin{math} k(h) \le Ce^{-q \lvert h \rvert } \end{math}
		for\nobreakspace \begin{math} \lvert h \rvert \ge 1 \end{math}, and
		$c_s''(\mu)=M_2=2\int_0^\infty h^2 k(h)\,dh>0$.
		The second variation of $C$ is positive on every nonzero real
		$f\in C_c^\infty(\Sigma)$, but its infimum under the normalization
		$\int_\Sigma f^2r^{-1-s}\,dS=1$ is zero.
	\end{proposition}
	\begin{proof}
		By\nobreakspace \eqref{eqn:9-1}, subtracting \begin{math} F(t)Jw \end{math}
		from\nobreakspace \begin{math} J(wF) \end{math} reduces the~numerator to
		\begin{math} w(\lvert Y \rvert )[F(\log \lvert Y \rvert ) - F(t)] \end{math}. The
		substitution \begin{math} Y = re^{h} \omega \end{math} gives
		\begin{equation*}
			w(\lvert Y \rvert )K(r \xi, Y) \dd S(Y)
			= r^{-\mu - 1 - s}[2(\cosh h - \xi \cdot \omega)]^{-q} \dd h \, d \ell(\omega)
		\end{equation*}
		since $6-\mu-q=0$. Set $P=r\xi$. The cutoff
		$|P-Y|>\varepsilon\sqrt{|Y|/r}$ is even in $h$, because
		$|P-Y|^2/(r|Y|)=2(\cosh h-\xi\cdot\omega)$.
		Where this cutoff and the ball cutoff differ, the triangle
		inequality first gives $|P-Y|=O_r(\varepsilon)$, hence
		\[
		\big||P-Y|-\varepsilon\big|
		\le\varepsilon\big|\sqrt{|Y|/r}-1\big|
		\le \varepsilon |P-Y|/r=O_r(\varepsilon^2).
		\]
		The distance function has tangential gradient $1+O_r(\varepsilon)$
		there, and its level sets have area $O_r(\varepsilon^5)$
		in a smooth chart. The numerator after subtraction is
		$O_{r,F}(\varepsilon)$, so the integral over the difference is
		$O_{r,F}(\varepsilon^{5+2+1-7-s})=O_{r,F}(\varepsilon^{1-s})$.
		We may therefore pair $h$ with $-h$. The estimates on $k_s$
		in \textbf{Proposition~\ref{prop:3-1}} bound
		the~paired integrand by\nobreakspace \begin{math} O_{t}(h^{-s}) \end{math} at\nobreakspace zero and
		\begin{math} O_{t}(e^{-(q - a)h}) \end{math} at\nobreakspace infinity, proving\nobreakspace \eqref{eqn:9-2}.
		The~second difference vanishes in\nobreakspace particular for\nobreakspace \begin{math} F(t) = 1, t \end{math}.
		With\nobreakspace \begin{math} \Delta_{s} = 0 \end{math}, formula\nobreakspace \eqref{eqn:3-1}
		gives\nobreakspace \begin{math} c_{s}(g) > 0 \end{math} for\nobreakspace \begin{math} g \ne \mu \end{math}, as\nobreakspace well
		as\nobreakspace \begin{math} c_{s}'(\mu) = 0 \end{math} and
		\begin{math} c_{s}''(\mu) = 2 \int_{0}^{\infty} h^{2}k(h) \dd h > 0 \end{math}.
		
		For real $f\in C_c^\infty(\Sigma)$ put $v=f/w$. The potential in $J$ is
		$\mathsf A_s^2r^{-1-s}$ by scaling. Symmetrization with the cutoff $|P-Y|>\varepsilon$
		gives
		\[
		-\int_\Sigma fJf\,dS
		=\tfrac12\iint_{\Sigma^2}(f(P)-f(Y))^2 K(P,Y)\,dS(P)dS(Y)
		-\mathsf A_s^2\int_\Sigma f^2 r^{-1-s}\,dS .
		\]
		Indeed, the odd tangent term cancels and the integrated local remainder is
		$O(\varepsilon^{1-s})$ uniformly on the support of $f$. The Hardy identity
		\cite[Proposition~11.1, (11.1)--(11.2)]{DDW} applies with dimension seven,
		ground state $w$, and the same factor $1/2$ in the energy. Using \eqref{eqn:9-1} gives
		\begin{equation} \label{eqn:9-3}
			Q(f) = -\int_{\Sigma} fJf \, dS
			= \tfrac{1}{2} \iint_{\Sigma^{2}}w(P)w(Y)(v(P) - v(Y))^{2}K(P, Y) \, dS(P)dS(Y).
		\end{equation}
		If\nobreakspace \begin{math} Q(f) = 0 \end{math}, positivity of\nobreakspace \begin{math} w(P)w(Y)K(P, Y) \end{math}
		off~the diagonal implies that\nobreakspace \begin{math} v \end{math} is constant almost\nobreakspace everywhere.
		Compact\nobreakspace support forces this~constant to~be zero. The~Hardy constant
		in\nobreakspace \cite[Proposition~11.1]{DDW} is sharp for~this same class of test\nobreakspace functions. Subtracting
		\begin{math} \mathsf{A}_{s}^{2} \end{math} from~the Hardy quotient gives
		\begin{equation*}
			\inf_{0 \ne f \in C_{c}^{\infty}(\Sigma)}
			\frac{Q(f)}{\int_{\Sigma} f^{2}r^{-1 - s} \, dS} = \mathsf{H}_{s} - \mathsf{A}_{s}^{2} = 0 .
		\end{equation*}
		Since $\mathcal P''(0)=2Q(f)$ by \textbf{Lemma~\ref{lem:3-1}},
		this proves the second variation assertion.
	\end{proof}
	\subsection{The curvature of an inward logarithmic displacement}\label{subsec:9-1}
	\begin{proposition}\label{prop:9-2}
		Assume that\nobreakspace \begin{math} s = \sigma_{4, 3} \end{math} and
		let\nobreakspace \begin{math} \mu = (5 - s)/2 \end{math}. Let\nobreakspace \begin{math} D \end{math} be~either open
		phase of~the stationary\nobreakspace cone and let\nobreakspace \begin{math} n \end{math} be~its outward unit\nobreakspace normal.
		For\nobreakspace \begin{math} 0 < \eta < 1 \end{math}, consider
		a~smooth~function\nobreakspace \begin{math} F \ge 0 \end{math} on\nobreakspace \begin{math} \R \end{math} which is
		equal to\nobreakspace zero on\nobreakspace \begin{math} (-\infty, 1] \end{math} and
		to\nobreakspace \begin{math} t^{\eta} \end{math} on\nobreakspace \begin{math} [2, \infty) \end{math}. For\nobreakspace any fixed,
		sufficiently small\nobreakspace \begin{math} a > 0 \end{math}, the~inward normal\nobreakspace graph
		\begin{equation*}
			P_{a} = P - a f(\lvert P \rvert )n(P), \qquad f(r) = r^{-\mu}F(\log r), \qquad P \in \Sigma,
		\end{equation*}
		bounds a~set\nobreakspace \begin{math} D_{a} \subset D \end{math}. As
		\begin{math} r = \lvert P \rvert \longrightarrow \infty \end{math} it satisfies
		\begin{equation*}
			H_{s}[D_{a}](P_{a}) = aM_{2} \eta(\eta - 1)r^{-\mu - 1 - s}(\log r)^{\eta - 2}(1 + o(1)),
			\qquad M_{2} > 0 .
		\end{equation*}
		Moreover, for\nobreakspace \begin{math} t = \log r \end{math} the Jacobi\nobreakspace operator satisfies
		\begin{equation} \label{eqn:9-4}
			r^{\mu + 1 + s} Jf(r) = \tfrac{1}{2} M_{2} \eta(\eta - 1)(\log r)^{\eta - 2}
			+O((\log r)^{\eta - 4}).
		\end{equation}
		A~change in\nobreakspace \begin{math} D_{a} \end{math} inside a~fixed bounded\nobreakspace set leaves the
		leading\nobreakspace term of~this expansion unchanged. More generally, suppose
		that\nobreakspace \begin{math} h \end{math} is smooth, vanishes near\nobreakspace zero and satisfies
		\begin{equation*}
			\lvert h^{(j)}(r) \rvert \le C(1 + r)^{-\mu - j}(1 + \log (2 + r))^{\eta}, \qquad 0 \le j \le 3.
		\end{equation*}
		Let\nobreakspace \begin{math} N \end{math} be a~smooth extension of~the cone normal, homogeneous
		of~degree zero away from~the vertex. Set\nobreakspace \begin{math} V_{h} = -hN \end{math}, and choose
		\begin{math} a_{0}\|DV_{h}\|_{\infty} < 1/2 \end{math}. Then, uniformly
		for\nobreakspace \begin{math} \lvert a \rvert \le a_{0} \end{math}, with
		\begin{math} D_{a, h} = (I + aV_{h})(D) \end{math} and
		\begin{math} P_{a, h} = P - ah(\lvert P \rvert )n(P) \end{math}, we have
		\begin{equation*}
			H_{s}[D_{a, h}](P_{a, h})
			= 2aJ_{\Sigma} h(P) + O\!\left(a^{2}[r^{-6 - s}
			+r^{-2 - 2 \mu - s}(1 + \log r)^{2 \eta}] \right).
		\end{equation*}
		For~two fields \begin{math} V_{i} = -h_{i}N \end{math} with the\nobreakspace same derivative bounds and
		vanishing near\nobreakspace zero, let\nobreakspace \begin{math} T = I + aV_{1} + bV_{2} \end{math} and
		\begin{math} \mathcal{H}(a, b; r) = H_{s}[T(D)](T(P)) \end{math}
		for\nobreakspace \begin{math} \lvert P \rvert = r \end{math}. On~every bounded parameter rectangle where
		\begin{math} \|DT - I\|_{\infty} < 1/2 \end{math}, we have
		\begin{equation} \label{eqn:9-5}
			|\partial_{ab} \mathcal{H}|+|\partial_{bb} \mathcal{H}|
			\le C \bigl[r^{-6 - s} + r^{-2 - 2 \mu - s}(1 + \log r)^{2 \eta} \bigr]
			\qquad (r \gg 1).
		\end{equation}
		
	\end{proposition}
	\begin{proof}
		Since
		\begin{math} \lvert F(t) \rvert \le C(1 + \lvert t \rvert )^{\eta} \le C_{q} e^{q \lvert t \rvert /2} \end{math},
		we may apply\nobreakspace \eqref{eqn:9-2}. To estimate the~integral, observe that
		for\nobreakspace \begin{math} 0 < h < t/2 \end{math} and sufficiently large\nobreakspace \begin{math} t \end{math},
		\begin{equation*}
			F(t + h) + F(t - h) - 2F(t) = \eta(\eta - 1)t^{\eta - 2}h^{2} + O(t^{\eta - 4}h^{4}).
		\end{equation*}
		Indeed, when\nobreakspace \begin{math} t \ge 4 \end{math}, we may apply Taylor's formula through degree
		three on\nobreakspace \begin{math} [t/2, 3t/2] \end{math}. On~the other hand,
		if\nobreakspace \begin{math} h \ge t/2 \end{math}, then the~three values of\nobreakspace \begin{math} F \end{math}
		are bounded by\nobreakspace \begin{math} C(1 + h)^{\eta} \end{math}. Since
		\begin{math} k(h) \le C e^{-qh} \end{math} for\nobreakspace \begin{math} h \ge 1 \end{math}, the
		contribution of~this tail is\nobreakspace \begin{math} O(e^{-qt/4}) \end{math}, including the~tail
		of~the second\nobreakspace moment times \begin{math} t^{\eta - 2} \end{math}. Since
		\begin{math} h^{4} k(h) \le Ch^{2 - s} \end{math} on\nobreakspace \begin{math} (0, 1) \end{math} and
		\begin{math} h^{4} k(h) \le Ch^{4}e^{-qh} \end{math}
		on\nobreakspace \begin{math} (1, \infty) \end{math}, the~fourth moment is finite. By~the evenness of~the
		kernel, we have \begin{math} \int_{0}^{\infty} h^{2} k(h) \dd h = M_{2}/2 \end{math}. This
		proves\nobreakspace \eqref{eqn:9-4}. Since\nobreakspace \begin{math} 0 < \eta < 1 \end{math}, the coefficient
		in\nobreakspace \eqref{eqn:9-4} is negative. We show that the curvature is also negative at large\nobreakspace radii
		in\nobreakspace both chambers.
		
		A~cutoff in a~tubular neighborhood of~the link gives a~smooth extension
		of\nobreakspace \begin{math} n \end{math} from\nobreakspace \begin{math} \Lambda \end{math}
		to\nobreakspace \begin{math} S^{6} \end{math}. Extend this~field radially to
		obtain\nobreakspace \begin{math} N \end{math}. Set
		\begin{math} V(Y) = -h(\lvert Y \rvert )N(Y) \end{math} with\nobreakspace \begin{math} V = 0 \end{math}
		near\nobreakspace zero, and write\nobreakspace \begin{math} T_{a} = I + aV \end{math}
		and\nobreakspace \begin{math} D_{a, h} = T_{a}(D) \end{math}.
		For\nobreakspace \begin{math} \lvert a \rvert \le a_{0} \end{math} the map\nobreakspace \begin{math} T_{a} \end{math}
		is globally bi-Lipschitz and has a~smooth inverse. In\nobreakspace fact,
		\begin{math} T_{a}^{-1}(Z) \end{math} is~the solution
		of\nobreakspace \begin{math} Y = Z - aV(Y) \end{math} by~the contraction mapping theorem.
		
		For~the inward speed \begin{math} h = f \ge 0 \end{math}
		let\nobreakspace \begin{math} D_{a} = D_{a, f} \end{math}. The~compact smooth link admits a~normal tube
		of~width at\nobreakspace least \begin{math} cr \end{math} on~each annulus of~size
		\begin{math} r \end{math}. The~bound \begin{math} \sup_{r} f(r)/r < \infty \end{math} keeps
		each~boundary trajectory \begin{math} P - \tau f(\lvert P \rvert )n(P) \end{math},
		\begin{math} 0 \le \tau \le a \end{math}, inside this~tube for
		small\nobreakspace \begin{math} a \end{math}. These trajectories sweep out~only the~inward strip.
		Outside it the~isotopy preserves the~phase, so \begin{math} D_{a} \subset D \end{math}.
		
		We estimate the~quadratic remainder in~the curvature expansion using the~following weights
		and derivative bounds.
		\begin{equation*}
			b_{j}(r) = (1 + r)^{-\mu - j}(1 + \log (2 + r))^{\eta}, \qquad \lvert D^{j}V(Y) \rvert \le C b_{j}(\lvert Y \rvert ) \quad \textnormal{for all }0 \le j \le 3.
		\end{equation*}
		Let\nobreakspace \begin{math} R = \lvert P \rvert \end{math}, \begin{math} P_{a} = T_{a}(P) \end{math}
		and \begin{math} B_{a} = \operatorname{cof}(I + aDV)n \end{math}. The~divergence of
		\begin{math} (Y - P_{a})|Y - P_{a}|^{-7 - s} \end{math} is
		\begin{math} -s|Y - P_{a}|^{-7 - s} \end{math}, and~the two~phases have opposite outward
		normals. The~divergence theorem therefore gives
		\begin{equation} \label{eqn:9-6}
			H_{s}[D_{a, h}](P_{a}) = \frac{2}{s} \int_{\Sigma}
			\frac{(T_{a}(Y) - P_{a}) \cdot B_{a}(Y)}{|T_{a}(Y) - P_{a}|^{7 + s}} \dd S(Y).
		\end{equation}
		On~the inner sphere about \begin{math} P_{a} \end{math} the~tangent half-space contributes
		zero by symmetry, leaving an~error of \begin{math} O(\epsilon^{1 - s}) \end{math} from~the
		quadratic deviation. The~outer sphere contributes
		\begin{math} O(R_{\rm out}^{-s}) \end{math}. The~small sphere about the~vertex stays away
		from\nobreakspace \begin{math} P_{a} \end{math}, so its contribution tends to\nobreakspace zero with~its radius.
		
		We estimate both~variations together. For~the map\nobreakspace \begin{math} T \end{math}
		in\nobreakspace \eqref{eqn:9-5}, set\nobreakspace \begin{math} T_{\tau} = T + \tau U \end{math}
		with\nobreakspace \begin{math} U = V_{1}, V_{2} \end{math} or\nobreakspace \begin{math} V_{1} + V_{2} \end{math}.
		In\nobreakspace particular, we may take\nobreakspace \begin{math} T = T_{a} \end{math}
		and\nobreakspace \begin{math} U = V \end{math}. Formula\nobreakspace \eqref{eqn:9-6} applies
		with\nobreakspace \begin{math} T_{\tau} \end{math} and
		\begin{math} \operatorname{cof}(DT_{\tau})n \end{math}. For
		small\nobreakspace \begin{math} \lvert \tau \rvert \end{math}
		and\nobreakspace \begin{math} d = \lvert Y - P \rvert \end{math}, we have
		\begin{math} \lvert T_{\tau}(Y) - T_{\tau}(P) \rvert \asymp d \end{math}. Writing
		\begin{math} r = \lvert Y \rvert \end{math}, we bound the~absolute value of~the
		second\nobreakspace derivative of~the integrand with respect to\nobreakspace \begin{math} \tau \end{math} by
		\begin{equation*}
			C d^{-6 - s} \left(b_{1}(r) + \frac{|U(Y) - U(P)|}{d} \right)^{2} .
		\end{equation*}
		In fact the chord $Z_\tau=T_\tau(Y)-T_\tau(P)$ is affine in $\tau$ and
		$\partial_\tau Z_\tau=U(Y)-U(P)$. For $0\le i\le2$ we have
		\[
		|\partial_\tau^i(Z_\tau|Z_\tau|^{-7-s})|
		\le C d^{-6-s}\bigl(|U(Y)-U(P)|/d\bigr)^i ,
		\qquad |\partial_\tau^i\operatorname{cof}(DT_\tau)|\le C b_1(r)^i .
		\]
		The second estimate follows by multilinearity of each minor. For $r<R/2$ we integrate
		with respect to\nobreakspace \begin{math} r^{5} \dd r \end{math}.
		Since\nobreakspace \begin{math} 2 < \mu < 5/2 \end{math}, we have
		\begin{equation*}
			\int_{0}^{R/2} r^{5} b_{1}(r)^{2} \dd r = O(1), \qquad
			R^{-2} \int_{0}^{R/2}r^{5}(b_{0}(r)^{2} + b_{0}(R)^{2}) \dd r = O(1).
		\end{equation*}
		The first\nobreakspace estimate follows because the~exponent of~the radial\nobreakspace variable at\nobreakspace infinity
		is\nobreakspace \begin{math} 3 - 2 \mu < -1 \end{math}. For~the second, the~integral divided
		by\nobreakspace \begin{math} R^{2} \end{math} is bounded by
		\begin{math} C[1 + R^{4 - 2 \mu}(1 + \log R)^{2 \eta}] \end{math}. Thus the inner\nobreakspace region
		contributes \begin{math} O(R^{-6 - s}) \end{math}. If\nobreakspace \begin{math} r > 2R \end{math},
		then\nobreakspace \begin{math} d \asymp r \end{math} and~the source and target terms are bounded by
		\begin{equation*}
			C \int_{2R}^{\infty} \bigl[r^{-1 - s}b_{1}(r)^{2}
			+r^{-3 - s}(b_{0}(r)^{2} + b_{0}(R)^{2}) \bigr] \dd r
			\le C R^{-s}b_{1}(R)^{2} .
		\end{equation*}
		Here we used that\nobreakspace \begin{math} b_{0}(r) \end{math} and\nobreakspace \begin{math} b_{1}(r) \end{math}
		decrease for sufficiently large\nobreakspace \begin{math} r \end{math} and~that
		\begin{math} b_{0}(R) = (1 + R)b_{1}(R) \end{math}. When~the radii are comparable
		and\nobreakspace \begin{math} d \ge cR \end{math}, the~measure is\nobreakspace \begin{math} O(R^{6}) \end{math},
		which gives the~same~bound.
		
		It remains to estimate the~integral in~a neighborhood of~the target. In~this chart, we
		write \begin{math} X_{\tau}(u) = T_{\tau}(RZ(u))/R \end{math},
		where\nobreakspace \begin{math} u \in \R^{6} \end{math} and\nobreakspace \begin{math} Z \end{math} parametrizes
		the~cone near\nobreakspace \begin{math} Z(0) = P/R \end{math}. Let\nobreakspace \begin{math} n_{\tau}(u) \end{math}
		denote the~oriented area vector of\nobreakspace \begin{math} X_{\tau} \end{math}. Since~the area vector
		is perpendicular to~the tangent\nobreakspace space, we have
		\begin{equation*}
			[X_{\tau}(u) - X_{\tau}(0)] \cdot n_{\tau}(u)
			= -\int_{0}^{1} vD^{2}X_{\tau}(vu)[u, u] \cdot n_{\tau}(u) \, dv .
		\end{equation*}
		Since \begin{math} \|\partial_{\tau} X_{\tau}\|_{C^{2}} \le Cb_{1}(R) \end{math} and
		\begin{math} \lvert \partial_{\tau}^{j} n_{\tau} \rvert \le Cb_{1}(R)^{j} \end{math}
		for\nobreakspace \begin{math} j \le 2 \end{math}, the\nobreakspace \begin{math} j \end{math}th derivative of~the
		scaled integrand is bounded by \begin{math} Cb_{1}(R)^{j}|u|^{-5 - s} \end{math}, which is
		integrable in\nobreakspace dimension six. Multiplying by\nobreakspace \begin{math} R^{-s} \end{math} and combining
		the~above estimates, we obtain
		\begin{equation*}
			|D_{U}^{2} \mathcal{H}| \le C \bigl(R^{-6 - s} + R^{-s}b_{1}(R)^{2} \bigr).
		\end{equation*}
		Since
		\begin{math} 2 \partial_{ab} = D_{V_{1} + V_{2}}^{2} - D_{V_{1}}^{2} - D_{V_{2}}^{2} \end{math},
		we obtain\nobreakspace \eqref{eqn:9-5}.
		
		For the first variation at a regular target we use
		Proposition~\ref{prop:4-variation} with singular set $\{0\}$.
		The field $V$ vanishes near zero, so the area there is
		$|\Lambda|\epsilon^6/6$ in $B_\epsilon$. On dyadic shells of radius $T$ the
		deformed area is $O(T^6)$ uniformly in $a$ by the bi-Lipschitz
		bounds, and the velocity is bounded. The tail is therefore
		$O(\sum_{k\ge0}(2^kT)^{-1-s})$. Stationarity and the inward
		speed $h$ give
		\[
		H_s[D](P)=0,\qquad
		\left.\frac{d}{da}H_s[D_{a,h}](P_a)\right|_{0}
		=2\PV\int_\Sigma
		\frac{h(|Y|)-h(|P|)n(P)\cdot n(Y)}{|P-Y|^{7+s}}\,dS_Y
		=2J_\Sigma h(P).
		\]
		By~Taylor's formula, we then have
		\begin{equation*}
			H_{s}[D_{a, h}](P_{a}) = 2a J_{\Sigma} h(P) + O \bigl(a^{2}[R^{-6 - s} + R^{-s}b_{1}(R)^{2}] \bigr).
		\end{equation*}
		For\nobreakspace \begin{math} r \ge e^{2} \end{math}, write\nobreakspace \begin{math} D_{t} = d/dt \end{math},
		\begin{math} t = \log r \end{math}. Successive differentiation gives
		\begin{equation*}
			f^{(j)}(r) = r^{-\mu - j}
			\Bigl[\prod_{i = 0}^{j - 1}(D_{t} - \mu - i) \Bigr]t^{\eta},
			\qquad |f^{(j)}(r)| \le C_{j} r^{-\mu - j}(1 + t)^{\eta} \quad \textnormal{for all }0 \le j \le 3.
		\end{equation*}
		The derivatives are bounded on\nobreakspace \begin{math} [e, e^{2}] \end{math} and vanish
		on\nobreakspace \begin{math} (0, e] \end{math}, so we may take\nobreakspace \begin{math} h = f \end{math} in~the
		preceding estimate. Since\nobreakspace \begin{math} 2 + 2 \mu > 6 \end{math}, the~quadratic error is
		\begin{math} O(a^{2}R^{-6 - s}) = o(aR^{-\mu - 1 - s}(\log R)^{\eta - 2}) \end{math} for
		fixed\nobreakspace \begin{math} a > 0 \end{math}. Combining this~bound with\nobreakspace \eqref{eqn:9-4} gives
		the~asserted curvature expansion. Changing a~phase inside a~fixed~ball of~volume
		\begin{math} V_{0} \end{math} alters the~curvature at\nobreakspace \begin{math} P_{a} \end{math} by
		at\nobreakspace most \begin{math} 2V_{0}(R/2)^{-7 - s} \end{math} for large\nobreakspace \begin{math} R \end{math}.
		
	\end{proof}
	
	\subsection{Comparison caps with logarithmic separation}\label{subsec:9-2}
	
	\begin{proposition}\label{prop:9-3}
		Suppose\nobreakspace \begin{math} s = \sigma_{4, 3} \end{math}. Choose either order of~the factors and
		let\nobreakspace \begin{math} c = \sqrt{b} \end{math} be~the corresponding cone slope. In~this notation
		the~profile in\nobreakspace \eqref{eqn:2-1} is
		\begin{math} g(\rho) = [c^{2} \rho^{2} + (1 + c^{2} \rho^{2}/d)^{-d}]^{1/2} \end{math},
		where\nobreakspace \begin{math} d = (3 - s)/4 \end{math}. The~canonical cap has strictly negative
		curvature by \textbf{Lemma~\ref{lem:9-1}}. Given\nobreakspace \begin{math} 0 < \eta < 1 \end{math}, we
		can find a~smooth positive radial profile \begin{math} g_{\epsilon} \end{math} that~agrees
		with\nobreakspace \begin{math} g \end{math} near~the tip and whose phase still has strictly negative
		curvature everywhere. The~squared radial height has bounded Hessian.
		For\nobreakspace \begin{math} \rho > 0 \end{math} we have
		\begin{math} g'_{\epsilon}(\rho) > 0 \end{math}, and on~the closed half-line
		\begin{math} \rho \ge 0 \end{math} we have
		\begin{equation*}
			g_{\epsilon}(0) = 1, \qquad
			g_{\epsilon}(\rho) - c \rho \ge C_{\epsilon}(1 + \rho)^{-\mu}(\log (2 + \rho))^{\eta}, \qquad C_{\epsilon} > 0 .
		\end{equation*}
		For~each~fixed radius, the~dilates of~this profile increase strictly
		from\nobreakspace \begin{math} c \rho \end{math} to\nobreakspace infinity.
	\end{proposition}
	\begin{proof}
		
		We treat both\nobreakspace chambers at\nobreakspace once. For~the factor order\nobreakspace \begin{math} (4, 3) \end{math},
		take\nobreakspace \begin{math} D = C \end{math} and\nobreakspace \begin{math} c = \alpha \end{math}. The
		change\nobreakspace of\nobreakspace variables \begin{math} (x, z) \mapsto (z, x) \end{math} sends the~other chamber
		\begin{math} \lvert z \rvert < \alpha \lvert x \rvert \end{math} to
		\begin{math} \lvert z' \rvert > \alpha^{-1} \lvert x' \rvert \end{math}. For~the factor
		order\nobreakspace \begin{math} (3, 4) \end{math}, we therefore take this~chamber
		and\nobreakspace \begin{math} c = \alpha^{-1} \end{math}. In\nobreakspace either order, increasing the~second
		meridian coordinate while holding the~first fixed points into\nobreakspace \begin{math} D \end{math}.
		The coefficient of\nobreakspace \begin{math} \rho^{2} \end{math} inside the~negative power
		in\nobreakspace \eqref{eqn:2-1} is\nobreakspace \begin{math} b/d = c^{2}/d \end{math}. In meridian coordinates
		\begin{math} (\rho, v) = (\lvert x \rvert , \lvert z \rvert ) \end{math},
		set\nobreakspace \begin{math} l = \sqrt{1 + c^{2}} \end{math}. Let\nobreakspace \begin{math} r \end{math} denote
		the~Euclidean radius on~the cone. For~an inward normal displacement
		\begin{math} h \end{math}, the coordinates satisfy
		\begin{equation*}
			\rho = (r - ch)/l, \qquad v = (cr + h)/l, \qquad
			r = (\rho + cv)/l, \qquad h = (v - c \rho)/l.
		\end{equation*}
		On~the canonical cap \begin{math} g \end{math} the~radius
		\begin{math} r(\rho) = (\rho + cg(\rho))/l \end{math} is strictly increasing. Indeed,
		the~radicand has derivative
		\begin{math} 2c^{2} \rho[1 - (1 + c^{2} \rho^{2}/d)^{-d - 1}] \end{math}, positive
		for\nobreakspace \begin{math} \rho > 0 \end{math}. Write\nobreakspace \begin{math} h_{0}(r) \end{math} for~the
		normal\nobreakspace height at large\nobreakspace radii. Rationalizing \begin{math} g - c \rho \end{math} yields
		\begin{math} (1 + c^{2} \rho^{2}/d)^{-d}/(g + c \rho) \end{math}, a~positive constant times
		\begin{math} \rho^{-\mu}(1 + O(\rho^{-2})) \end{math}
		since\nobreakspace \begin{math} \mu = 2d + 1 \end{math}. The~error retains its~order under~the first
		three logarithmic derivatives, as~one sees by writing
		\begin{math} g = c \rho \sqrt{1 + (1 + c^{2} \rho^{2}/d)^{-d}/(c^{2} \rho^{2})} \end{math}
		and differentiating the~smooth powers of~the bounded factors. Thus
		\begin{math} r = l \rho + O(\rho^{-\mu}) \end{math} and
		\begin{math} dr/d \rho = l + O(\rho^{-\mu - 1}) \end{math}. The chain\nobreakspace rule gives
		\begin{math} \lvert h_{0}^{(j)}(r) \rvert \le C_{j}r^{-\mu - j} \end{math}
		for\nobreakspace \begin{math} 0 \le j \le 3 \end{math}. In\nobreakspace particular,
		\begin{math} h_{0}(r) \sim c_{0}r^{-\mu} \end{math} with\nobreakspace \begin{math} c_{0} > 0 \end{math}.
		
		We cut off~the two displacements on separate annuli. Take\nobreakspace \begin{math} L \end{math} large
		and multiply \begin{math} h_{0} \end{math} by a~fixed smooth\nobreakspace function
		of\nobreakspace \begin{math} r/L \end{math} that~vanishes for\nobreakspace \begin{math} r < L \end{math} and equals
		one for\nobreakspace \begin{math} r > 2L \end{math}. The~resulting extension \begin{math} h \end{math}
		satisfies the\nobreakspace same derivative estimates on~the transition annulus, with constants
		independent of\nobreakspace \begin{math} L \end{math}.
		
		For\nobreakspace \begin{math} r > 8L \end{math} put
		\begin{math} f = \chi(r/L)r^{-\mu}(\log r)^{\eta} \end{math},
		where\nobreakspace \begin{math} \chi \end{math} is a~fixed smooth nonnegative cutoff equal to\nobreakspace zero
		on\nobreakspace \begin{math} (-\infty, 8] \end{math} and~one on\nobreakspace \begin{math} [16, \infty) \end{math}.
		Extend \begin{math} f \end{math} by\nobreakspace zero to\nobreakspace \begin{math} r \le 8L \end{math}. On~the second
		transition annulus, \begin{math} L^{-j} \le 16^{j}r^{-j} \end{math}. By~the product\nobreakspace rule
		the~bounds in \textbf{Proposition~\ref{prop:9-2}} are therefore uniform
		in\nobreakspace \begin{math} L \end{math}.
		
		Replace the normal\nobreakspace height by\nobreakspace \begin{math} h_{0} + \epsilon f \end{math}
		for\nobreakspace \begin{math} r > 2L \end{math} and keep the~original cap inside. The two heights agree
		on~an annulus. For small\nobreakspace \begin{math} \epsilon \ge 0 \end{math} the two pieces form
		a~smooth surface, since~the meridian coordinates have derivatives
		\begin{math} (1 - c(h_{0}' + \epsilon f'))/l \end{math} and
		\begin{math} (c + h_{0}' + \epsilon f')/l \end{math}, both~positive
		when\nobreakspace \begin{math} L \end{math} is large and\nobreakspace \begin{math} \epsilon \end{math} is small.
		Off~the end the~profile is unchanged. The~resulting radial
		threshold\nobreakspace \begin{math} g_{\epsilon} \end{math} thus has~the claimed monotonicity.
		
		To compare the two curvatures at large\nobreakspace radii uniformly for
		small\nobreakspace \begin{math} \epsilon \end{math}, we vary the two displacements independently. Extend
		the~outward cone normal from~the link to a~smooth angular field\nobreakspace \begin{math} N \end{math}
		as\nobreakspace in \textbf{Proposition~\ref{prop:9-2}}, and set\nobreakspace \begin{math} V = -hN \end{math}
		and\nobreakspace \begin{math} W = -fN \end{math}. On~the cone
		consider\nobreakspace \begin{math} T_{a, b} = I + aV + bW \end{math}
		for\nobreakspace \begin{math} 0 \le a \le 1 \end{math} and
		\begin{math} 0 \le b \le \epsilon_{0} \end{math}. We can take\nobreakspace \begin{math} L \end{math}
		large and\nobreakspace \begin{math} \epsilon_{0} \end{math} small\nobreakspace enough that
		\begin{math} \|aDV + bDW\|_{\infty} < 1/2 \end{math} throughout this~rectangle, since
		\begin{math} \|DV\|_{\infty} = O(L^{-\mu - 1}) \end{math}. Both~fields vanish near~the
		vertex, and~the derivative bound makes \begin{math} T_{a, b} \end{math} a diffeomorphism.
		
		Denote the~curvature of\nobreakspace \begin{math} T_{a, b}(D) \end{math}
		at\nobreakspace \begin{math} T_{a, b}(P) \end{math} by \begin{math} \mathcal{H}(a, b; R) \end{math}
		for\nobreakspace \begin{math} P \end{math} on~the cone at radius\nobreakspace \begin{math} R \end{math}. To estimate
		the~curvature difference as \begin{math} R \longrightarrow \infty \end{math}, write
		\begin{equation*}
			A(R) = R^{-6 - s} + R^{-2 - 2 \mu - s}(1 + \log R)^{2 \eta}.
		\end{equation*}
		Both \begin{math} h \end{math} and\nobreakspace \begin{math} f \end{math} vanish near\nobreakspace zero and satisfy
		the~derivative bounds in \textbf{Proposition~\ref{prop:9-2}}. Hence\nobreakspace \eqref{eqn:9-5} gives
		\begin{math} \lvert \partial_{ab} \mathcal{H} \rvert + \lvert \partial_{bb} \mathcal{H} \rvert \le C A(R) \end{math}
		uniformly on~the rectangle.
		
		For\nobreakspace each \begin{math} 0 \le t \le \epsilon \end{math}, we integrate the~mixed derivative
		with respect to\nobreakspace \begin{math} a \end{math} and then the~pure derivative with respect
		to\nobreakspace \begin{math} b \end{math} to~obtain
		\begin{equation*}
			\partial_{b} \mathcal{H}(1, t) - \partial_{b} \mathcal{H}(0, 0)
			= \int_{0}^{1} \partial_{ab} \mathcal{H}(v, t) \dd v
			+\int_{0}^{t} \partial_{bb} \mathcal{H}(0, v) \dd v.
		\end{equation*}
		The two\nobreakspace integrals together have absolute value at\nobreakspace most
		\begin{math} C(1 + t)A(R) \end{math}. The~inward variation gives
		\begin{math} \partial_{b} \mathcal{H}(0, 0) = 2J_{\Sigma} f(P) \end{math} by
		\textbf{Proposition~\ref{prop:9-2}}, so
		\begin{equation*}
			\mathcal{H}(1, \epsilon; R) - \mathcal{H}(1, 0; R)
			= 2 \epsilon J_{\Sigma} f(P) + O(\epsilon A(R)).
		\end{equation*}
		For fixed $L$ this $f$ differs from the function in
		\textbf{Proposition~\ref{prop:9-2}} by a smooth compactly supported function $g$.
		When $\supp g\subset B_{R/2}$ and $|P|=R$ the target term vanishes and
		\[
		|J_\Sigma g(P)|\le (2/R)^{7+s}\|g\|_{L^1(\Sigma)} .
		\]
		Thus the leading term and the error in \eqref{eqn:9-4} are unchanged.
		
		For\nobreakspace \begin{math} a = 1 \end{math} the~auxiliary cone graphs coincide with~the caps outside
		a~ball of radius\nobreakspace \begin{math} 4L \end{math}, enlarging \begin{math} L \end{math}
		if\nobreakspace necessary, because the~meridians coincide for\nobreakspace \begin{math} r > 2L \end{math}.
		The~difference of~their signed indicators inside the~ball is independent
		of\nobreakspace \begin{math} b \end{math}. Indeed, \begin{math} f \end{math} vanishes
		for\nobreakspace \begin{math} r < 8L \end{math}, and~the bounds on~the end maps limit their displacement
		to\nobreakspace \begin{math} o(L) \end{math} there and farther out. Write\nobreakspace \begin{math} K_{0} \end{math}
		for~this bounded difference, supported in\nobreakspace \begin{math} B_{4L} \end{math}.
		At\nobreakspace \begin{math} P_{0} = T_{1, 0}(P) \end{math} and
		\begin{math} P_{\epsilon} = T_{1, \epsilon}(P) \end{math} the~correction to~the curvature
		difference is
		\begin{equation*}
			\int K_{0}(Y) \bigl[|P_{\epsilon} - Y|^{-7 - s} - |P_{0} - Y|^{-7 - s} \bigr] \, dY
			= O(\epsilon |f(R)| R^{-8 - s}).
		\end{equation*}
		Indeed
		\begin{math} \lvert P_{\epsilon} - P_{0} \rvert = \epsilon \lvert f(R) \rvert \end{math}.
		Since\nobreakspace \begin{math} 2 + 2 \mu > 6 \end{math}, both~this error
		and\nobreakspace \begin{math} \epsilon A(R) \end{math} are
		\begin{math} O(\epsilon R^{-6 - s}) \end{math}. By\nobreakspace \eqref{eqn:9-4},
		with\nobreakspace \begin{math} t = \log R \end{math}, the~actual curvature difference divided by
		\begin{math} \epsilon R^{-\mu - 1 - s}t^{\eta - 2} \end{math} is
		\begin{equation*}
			M_{2} \eta(\eta - 1) + O(t^{-2} + R^{\mu - 5}t^{2 - \eta})
			\longrightarrow M_{2} \eta(\eta - 1) < 0
		\end{equation*}
		uniformly for \begin{math} 0 < \epsilon \le \epsilon_{0} \end{math}.
		
		Choose\nobreakspace \begin{math} R_{*} \end{math} so large that~this difference is negative
		for\nobreakspace every\nobreakspace \begin{math} R > R_{*} \end{math} and
		\begin{math} 0 < \epsilon \le \epsilon_{0} \end{math}. The~original cap has strictly
		negative curvature, so the~desired sign holds for\nobreakspace all such \begin{math} R \end{math},
		independently of~the eventual choice of\nobreakspace \begin{math} \epsilon \end{math}.
		
		On~the remaining compact part the~original curvature has a~strictly negative maximum. We
		claim that the curvature converges uniformly on~this compact part
		as\nobreakspace \begin{math} \epsilon \to 0 \end{math}. Indeed, we can cover this~part by finitely many
		smooth tangent charts with uniformly bounded second derivatives. By subtracting the
		contribution of~the tangent half-space, we obtain the~uniform
		bound\nobreakspace \begin{math} O(\delta^{1 - s}) \end{math} for~the integral over radii
		less\nobreakspace than\nobreakspace \begin{math} \delta \end{math}. The~integrals with radii
		in\nobreakspace \begin{math} [\delta, D_{0}] \end{math} converge uniformly on~the compact targets by
		continuous changes of surface charts or by convergence of~the signed indicators
		in\nobreakspace \begin{math} L^{1} \end{math} on bounded sets and continuity of~the truncated translated
		kernel in\nobreakspace \begin{math} L^{1} \end{math}. The~integral over radii greater
		than\nobreakspace \begin{math} D_{0} \end{math} is bounded by\nobreakspace \begin{math} O(D_{0}^{-s}) \end{math}.
		If\nobreakspace \begin{math} \epsilon > 0 \end{math} is sufficiently small, then the~curvature is
		strictly negative on~the whole cap.
		
		The~ordering of~the dilates can be read off from~the radial derivative. For~the canonical
		cap, let \begin{math} D(\rho) = 1 + c^{2} \rho^{2}/d \end{math}. Differentiation of
		\begin{math} g^{2} = c^{2} \rho^{2} + D^{-d} \end{math} yields
		\begin{equation*}
			gg' = c^{2} \rho(1 - D^{-d - 1}), \qquad
			g - \rho g' = \frac{D^{-d} + c^{2} \rho^{2}D^{-d - 1}}{g} > 0
			\quad (\rho \ge 0).
		\end{equation*}
		On~the perturbed end we instead put \begin{math} k = h_{0} + \epsilon f \end{math} and use
		the~meridian identities
		\begin{equation*}
			v \rho' - \rho v' = k - rk', \qquad
			g_{\epsilon} - \rho g_{\epsilon}' = \frac{k - rk'}{\rho'}, \qquad \rho' > 0 .
		\end{equation*}
		At\nobreakspace \begin{math} \epsilon = 0 \end{math} the~last identity and~the derivative of~the
		canonical profile give \begin{math} h_{0} - rh_{0}' > 0 \end{math} throughout the~end. At
		large\nobreakspace radii the corresponding expression for~the perturbation is positive as\nobreakspace well, since
		\begin{math} f - r f' = r^{-\mu}[(1 + \mu)(\log r)^{\eta} - \eta(\log r)^{\eta - 1}] > 0 \end{math}.
		On~the compact transition region\nobreakspace \begin{math} h_{0} - rh_{0}' \end{math} has a~positive
		minimum and\nobreakspace \begin{math} \lvert f - rf' \rvert \end{math} is bounded. We can therefore
		choose\nobreakspace \begin{math} \epsilon > 0 \end{math} small\nobreakspace enough to~keep
		\begin{math} \epsilon \lvert f - rf' \rvert \end{math} below half that~minimum on~the
		transition region.
		
		This~proves the~strict ordering of~the dilates, for
		\begin{math} \partial_{\lambda}(\lambda g_{\epsilon}(\rho/\lambda)) = (g_{\epsilon} - tg_{\epsilon}')(t) \end{math}
		with\nobreakspace \begin{math} t = \rho/\lambda \end{math}. The~limits at~the two~ends of~the scale
		interval follow from \begin{math} g_{\epsilon}(\rho)/\rho \longrightarrow c \end{math}
		at\nobreakspace infinity and\nobreakspace \begin{math} g_{\epsilon}(0) = 1 \end{math}. The
		case\nobreakspace \begin{math} \rho = 0 \end{math} is immediate.
		
		On~the end, \begin{math} g_{\epsilon} - c \rho = l(h_{0} + \epsilon f) \end{math}
		and\nobreakspace \begin{math} \rho \sim r/l \end{math} give the~claimed separation. On~the compact part,
		the~ratio of~the separation to~the stated positive weight has a~positive minimum. To
		compute the derivatives on~the end, put \begin{math} k = h_{0} + \epsilon f \end{math} and
		differentiate \begin{math} v \end{math} and\nobreakspace \begin{math} \rho \end{math}. This~gives
		\begin{equation*}
			g_{\epsilon}' = \frac{c + k'}{1 - ck'}, \qquad g_{\epsilon}'' = \frac{l^{3}k''}{(1 - ck')^{3}}.
		\end{equation*}
		Since\nobreakspace \begin{math} k' = o(1) \end{math},
		\begin{math} k'' = O(r^{-\mu - 2}(1 + \log r)^{\eta}) \end{math} and
		\begin{math} g_{\epsilon} \asymp \rho \asymp r \end{math}, both~Hessian eigenvalues
		of\nobreakspace \begin{math} g_{\epsilon}^{2} \end{math}, namely
		\begin{math} 2(g_{\epsilon}')^{2} + 2g_{\epsilon} g_{\epsilon}'' \end{math} and
		\begin{math} 2g_{\epsilon} g_{\epsilon}'/\rho \end{math}, are bounded. On~the compact part
		the~squared height is smooth, including at~the tip.
		
	\end{proof}
	\section{The logarithmic coefficient of the minimizing caps}\label{sec:10-1}
	We now study the logarithmic\nobreakspace term in~the expansion of \textbf{Proposition~\ref{prop:5-2}}
	at~the double\nobreakspace root. We prove that~its coefficient is strictly positive on~each minimizing
	leaf by comparing the~leaves with~the profiles constructed in
	\textbf{Proposition~\ref{prop:9-3}}.
	
	\begin{proposition}\label{prop:10-1}
		At $s=\sigma_{4,3}$, suppose that in either chamber a phase is stationary outside a ball and its end is
		a~single \begin{math} O(4) \times O(3) \end{math}-invariant angular graph converging
		smoothly with multiplicity one to~the regular cone under annular rescaling.
		Let\nobreakspace \begin{math} b(r) \end{math} denote the normal\nobreakspace height of~this end, measured into~the
		chamber at~cone radius\nobreakspace \begin{math} r \end{math}. Then there exist unique constants
		\begin{math} A, B \in \R \end{math} such\nobreakspace that
		\begin{equation*}
			(r \partial_{r})^{j}[b(r) - r^{-\mu}(A + B \log r)]
			= O_{\epsilon, j}(r^{-2 \mu - 1 + \epsilon})
			\quad (j \ge 0, \ \epsilon > 0\textnormal{ small}).
		\end{equation*}
		For an end strictly inside the chamber, $B\ge0$ and, if $B=0$, also $A\ge0$.
		
		In~factor order\nobreakspace \begin{math} (4, 3) \end{math} let\nobreakspace \begin{math} c = \alpha(s) \end{math},
		and in order\nobreakspace \begin{math} (3, 4) \end{math} let\nobreakspace \begin{math} c = 1/\alpha(s) \end{math},
		so\nobreakspace that the~chamber is\nobreakspace \begin{math} \lvert z \rvert > c \lvert x \rvert \end{math}. Assume
		further that the phase is of~the form\nobreakspace \begin{math} \lvert z \rvert > h(\rho) \end{math},
		\begin{math} \rho = \lvert x \rvert \end{math}, that~its boundary is smooth and stationary,
		and that\nobreakspace \begin{math} h(0) = 1 \end{math} and\nobreakspace \begin{math} h(\rho) > c \rho \end{math}.
		Suppose\nobreakspace \begin{math} \lvert z \rvert > g(\rho) \end{math} has strictly negative curvature
		everywhere, where $x\mapsto g(|x|)$ is smooth, $g(0)=1$ and
		\begin{math} g(\rho) - c \rho \ge d(1 + \rho)^{-\mu}(\log (2 + \rho))^{\eta} \end{math}
		for\nobreakspace all\nobreakspace \begin{math} \rho \ge 0 \end{math}, with\nobreakspace \begin{math} d > 0 \end{math},
		\begin{math} \eta \ge 0 \end{math}. Then\nobreakspace \begin{math} B > 0 \end{math}
		if\nobreakspace \begin{math} \eta > 0 \end{math}, and\nobreakspace \begin{math} (A, B) \ne (0, 0) \end{math}
		if\nobreakspace \begin{math} \eta = 0 \end{math}.
	\end{proposition}
	\begin{proof}
		We first apply \textbf{Proposition~\ref{prop:5-2}}
		at\nobreakspace \begin{math} s = \sigma_{4, 3} \end{math} with~the normal pointing into~the chamber. The
		double\nobreakspace root of~the angular symbol in \textbf{Proposition~\ref{prop:5-1}}
		is\nobreakspace \begin{math} p = 1 + \mu \end{math}, corresponding to~the normal power
		\begin{math} r^{1 - p} = r^{-\mu} \end{math}. Since
		\begin{equation*}
			B = \lim_{r \longrightarrow \infty} \frac{r^{\mu} b(r)}{\log r},
			\qquad A = \lim_{r \longrightarrow \infty} \bigl(r^{\mu} b(r) - B \log r \bigr),
		\end{equation*}
		it follows that the two coefficients are unique and have~the asserted signs
		when\nobreakspace \begin{math} b > 0 \end{math}.
		
		For~the global profile \begin{math} h \end{math}, work in~the meridian plane, where~the
		unit\nobreakspace normal to~the cone pointing into~the chamber is
		\begin{math} (-c, 1)/\sqrt{1 + c^{2}} \end{math}. We obtain
		\begin{equation*}
			\rho = \frac{r - cb(r)}{\sqrt{1 + c^{2}}},
			\qquad h(\rho) - c \rho = \sqrt{1 + c^{2}} \, b(r).
		\end{equation*}
		Since $b'=O(r^{-1-\mu}\log r)$, this parametrization covers all large
		$\rho$ exactly once. Write $\ell=\sqrt{1+c^2}$ and
		$w(\rho)=(1+\rho)^{-\mu}(\log(2+\rho))^\eta$. Then $r/\rho\to\ell$ and
		\[
		\frac{h(\rho)-c\rho}{w(\rho)}
		=\ell\left(\frac{1+\rho}{r}\right)^\mu
		\frac{A+B\log r+O(r^{-1-\mu+\epsilon})}{(\log(2+\rho))^\eta}.
		\]
		The quotient tends to zero if $\eta>0$ and $B=0$, or if $\eta=0$ and $A=B=0$.
		For a smooth profile $h$, both alternatives contradict \textbf{Lemma~\ref{lem:4-2}}.
		For a merely smooth boundary we give the short modification of that argument.
		Write\nobreakspace \begin{math} E \end{math} and\nobreakspace \begin{math} G \end{math} for~the phases with profiles
		\begin{math} h \end{math} and\nobreakspace \begin{math} g \end{math}, respectively. For\nobreakspace any unit vectors
		\begin{math} e_{m}, e_{n} \end{math} in~the two\nobreakspace factors, varying the~second radius alone
		shows that \begin{math} (\rho e_{m}, h(\rho)e_{n}) \in \partial E \end{math}. Were
		\begin{math} h \end{math} unbounded on a~compact~interval, some sequence of~these boundary
		points would tend to\nobreakspace infinity with bounded first radius, contrary to convergence of~the
		rescaled end to the cone. We may therefore define the upper envelope by
		\[
		h^*(\rho)=\lim_{\delta\downarrow0}
		\sup_{\substack{t\ge0\\|t-\rho|<\delta}} h(t).
		\]
		The~envelope \begin{math} h^{*} \end{math} is finite and upper semicontinuous,
		with\nobreakspace \begin{math} h^{*} \ge h \end{math}. Closedness of~the boundary implies
		\begin{math} (\rho e_{m}, h^{*}(\rho)e_{n}) \in \partial E \end{math}.
		For\nobreakspace each\nobreakspace \begin{math} \epsilon > 0 \end{math} the~bound
		\begin{math} h(t) \le ct + \epsilon w(t) \end{math} for large\nobreakspace \begin{math} t \end{math}
		passes to\nobreakspace \begin{math} h^{*} \end{math} by continuity of~the right-hand side. Thus
		\begin{math} h^{*}(\rho) - c \rho = o(w(\rho)) \end{math}.
		
		Put $g_\lambda(\rho)=\lambda g(\rho/\lambda)$. We have
		\[
		\frac{1+\rho}{1+\rho/\lambda}\ge\min(1,\lambda),\qquad
		\log(2+\rho)\le\log(2+\rho/\lambda)+\max(0,\log\lambda),
		\]
		since $2+\rho\le\max(1,\lambda)(2+\rho/\lambda)$.
		Inserting these inequalities in
		$g_\lambda(\rho)-c\rho\ge d\lambda w(\rho/\lambda)$ gives
		\[
		\frac{g_\lambda(\rho)-c\rho}{d\,w(\rho)}
		\ge
		\begin{cases}
			\lambda^{1+\mu},&0<\lambda\le1,\\
			\lambda(1+\log\lambda/\log 2)^{-\eta},&\lambda\ge1 .
		\end{cases}
		\]
		This lower bound tends to infinity as $\lambda\to\infty$ and stays positive
		uniformly on each compact interval of positive scales. Thus $g_\lambda\ge h^*$
		for all large $\lambda$, and the ordering persists at the infimum $\lambda_0$
		of admissible scales by continuity in $\lambda$. Here $\lambda_0\ge h^*(0)\ge1$.
		For $\lambda\in[\lambda_0/2,\lambda_0]$ the inequality is strict outside a fixed
		compact interval of radii, since $h^*-c\rho=o(w)$. On that interval the
		nonnegative lower semicontinuous function $g_{\lambda_0}-h^*$ must attain zero.
		A positive minimum would allow us to reduce $\lambda$ by uniform continuity.
		At a zero, the boundary property of $h^*$ gives $P\in\partial D\cap\partial E$
		for $D=\lambda_0G\subset E$. Subtracting the truncated curvatures and applying
		monotone convergence to the difference gives
		\begin{equation*}
			0 > \lambda_{0}^{-s}H_{s}[G](P/\lambda_{0})
			= H_{s}[D](P) - H_{s}[E](P)
			= 2 \int_{E \setminus D}|Y - P|^{-7 - s} \, dY \ge 0 ,
		\end{equation*}
		which is~a contradiction.
	\end{proof}
	
	\begin{proposition}\label{prop:10-2}
		In each\nobreakspace ball, \begin{math} C \end{math} uniquely minimizes the~perimeter among sets with
		the\nobreakspace same exterior\nobreakspace data. The~signed profiles in \textbf{Proposition~\ref{prop:9-3}} satisfy
		\textbf{Definition~\ref{def:4-1}}. In each\nobreakspace chamber, take the~normalized minimizing cap
		\begin{math} S_{j} = \{\lvert z \rvert = h(\lvert x \rvert )\} \end{math} of
		\textbf{Proposition~\ref{prop:4-3}} with~the factors in~the corresponding order. This~cap
		is smooth, rotation invariant and stationary, with\nobreakspace \begin{math} h(0) = 1 \end{math}
		and\nobreakspace \begin{math} h' \ge 0 \end{math}. Its~dilates foliate the~chamber. The normal\nobreakspace height,
		measured into~that chamber, satisfies
		\begin{equation*}
			h_{j}^{\mathrm{in}}(r) = r^{-\mu}(A_{j} + B_{j} \log r) + O_{\epsilon}(r^{-2 \mu - 1 + \epsilon}), \qquad B_{j} > 0.
		\end{equation*}
		Applying any~fixed number of Euler\nobreakspace derivatives preserves the~bound on~the remainder.
	\end{proposition}
	\begin{proof}
		In each factor order choose $0<\eta<1$. The profiles in
		\textbf{Proposition~\ref{prop:9-3}} satisfy \textbf{Definition~\ref{def:4-1}}.
		Propositions~\ref{prop:4-2} and~\ref{prop:4-3} give uniqueness of the
		cone minimizer for its exterior data and supply the normalized
		smooth stationary leaves. They also give the monotonicity, foliation and smooth
		convergence on~annuli. The~ambient meridian radius
		\begin{math} R(\rho) = (\rho^{2} + h(\rho)^{2})^{1/2} \end{math} tends to\nobreakspace infinity and
		satisfies \begin{math} R' = (\rho + hh')/R > 0 \end{math}
		for\nobreakspace \begin{math} \rho > 0 \end{math} since\nobreakspace \begin{math} h' \ge 0 \end{math}. Each
		sufficiently large sphere thus meets the~end in a~single rotation orbit. This~identifies
		the~end as~an angular graph of multiplicity one, with normal parametrization given by~the
		\hyperlink{anchor:4-1}{meridian formulas}. We can apply
		\textbf{Proposition~\ref{prop:10-1}} with~the global comparison of
		\textbf{Proposition~\ref{prop:9-3}} in the\nobreakspace same chamber. The~exponent in~the logarithmic
		lower\nobreakspace bound on~the separation is\nobreakspace \begin{math} \eta > 0 \end{math}, whence
		\begin{math} B_{j} > 0 \end{math}.
	\end{proof}
	\section{Critical Jacobi fields on the cylinder}\label{sec:11-1}
	To~match the logarithmic expansion of~the minimizing caps, we need a~Jacobi~field on~the
	cylinder with~two prescribed traces. We first construct the~elementary Jacobi\nobreakspace fields from
	which we will obtain these~traces.
	
	\begin{proposition}\label{prop:11-1}
		Let $s=\sigma_{4,3}$ and $\mu=(5-s)/2$. On the regular
		cylinder $\mathcal C=\Sigma\times\R$, we
		write\nobreakspace \begin{math} P = (X, z) \end{math}, \begin{math} r = \lvert X \rvert \end{math},
		\begin{math} w = r^{-\mu} \end{math} and
		\begin{math} \mathcal{J} = J_{\mathcal{C}} \end{math} with
		\begin{math} \nu(P) = (\nu_{\Sigma}(X), 0) \end{math}. Then the~following functions are
		Jacobi\nobreakspace fields.
		\begin{equation*}
			w, \quad w \log r, \quad zw, \quad zw \log r, \quad W_{a} = \frac{w(r)}{\sqrt{r^{2} + (z - a)^{2}}} \quad (a \in \R).
		\end{equation*}
		If\nobreakspace \begin{math} \rho \in L^{1}(\R) \end{math} has compact\nobreakspace support, then
		\begin{math} H_{\rho} = \int W_{a} \rho(a) \, da \end{math} is also a~Jacobi~field. For
		\begin{math} \rho \in C_{c}^{\infty}(\R) \end{math}, the~following expansion holds
		uniformly in\nobreakspace \begin{math} z \end{math} as\nobreakspace \begin{math} r \downarrow 0 \end{math}.
		\begin{equation*}
			\frac{H_{\rho}(X, z)}{w(r)}
			= 2 \rho(z) \log (1/r) + B_{\rho}(z) + O_{\rho}(r^{2}(1 + \lvert \log r \rvert )),
		\end{equation*}
		where
		\begin{equation*}
			B_{\rho}(z) = 2 \log 2 \, \rho(z) +
			\int_{\lvert u \rvert < 1} \frac{\rho(z + u) - \rho(z)}{\lvert u \rvert } \, du +
			\int_{\lvert u \rvert \ge 1} \frac{\rho(z + u)}{\lvert u \rvert } \, du .
		\end{equation*}
		The~same~estimate holds after taking any~fixed number of\nobreakspace \begin{math} z \end{math}
		derivatives, with constants depending on~the order of differentiation and
		on\nobreakspace \begin{math} \rho \end{math}.
	\end{proposition}
	\begin{proof}
		For $v=w,w\log r$ the product identities of \textbf{Lemma~\ref{lem:6-product}}
		and \textbf{Proposition~\ref{prop:9-1}} give
		\[
		\mathcal Jv=c_vJ_\Sigma v=0,\qquad
		\mathcal J(zv)=zc_vJ_\Sigma v=0,\qquad
		c_v=\int_\R(1+b^2)^{-(8+s)/2}\,db.
		\]
		To verify the tail hypotheses of the lemma,
		write\nobreakspace \begin{math} R = \lvert (Y, y) \rvert \end{math},
		\begin{math} \lvert Y \rvert = R \sin \theta \end{math}. The~cylinder measure is
		\begin{math} R^{6}(\sin \theta)^{5} \, dR \, d \theta \, d \ell \end{math}. Both~fields
		and~their height multiples are bounded by
		\begin{math} R^{-\mu}(1 + R)(\sin \theta)^{-\mu}(1 + \lvert \log R \rvert + \lvert \log \sin \theta \rvert ) \end{math}.
		This~bound is integrable against the~cylinder measure with
		weight\nobreakspace \begin{math} (1 + R)^{-8 - s} \end{math},
		since\nobreakspace \begin{math} 2 < \mu < 5/2 \end{math}. To~obtain the~field with a~pole on~the axis,
		we apply the \hyperlink{anchor:6-1}{Kelvin identity} proved in
		\textbf{Proposition~\ref{prop:6-1}}. The~argument requires only conical scaling of~the
		surface measure and normals, inversion of~the kernel and~the stated integrability. All
		three properties hold at~the critical\nobreakspace order. In~our
		case\nobreakspace \begin{math} I(P) = P/|P|^{2} \end{math}, \begin{math} k = 6 - s \end{math}, and
		\begin{equation*}
			\mathcal{J} \bigl(|P|^{-k}w(I(P)) \bigr)
			= |P|^{-8 - s}(\mathcal{J} w)(I(P)) = 0, \qquad
			|P|^{-k}w(I(P)) = r^{-\mu}|P|^{2 \mu - k} = \frac{r^{-\mu}}{|P|}.
		\end{equation*}
		Here we used \begin{math} 2 \mu = 5 - s \end{math}. In polar\nobreakspace coordinates the~angular
		dependence of~the field is given by \begin{math} (\sin \theta)^{-\mu} \end{math} and~the
		radial exponent is\nobreakspace \begin{math} -\mu - 1 \end{math}. The radial\nobreakspace integral is bounded
		near~the pole by \begin{math} C \int_{0}^{1} R^{5 - \mu} \, dR \end{math}, with a~bound of
		\begin{math} C \int_{1}^{\infty} R^{-3 - \mu - s} \, dR \end{math} for~the weighted tail.
		Vertical translates of~this field give \begin{math} W_{a} \end{math}.
		
		Let\nobreakspace \begin{math} a \end{math} vary over a~bounded interval. The
		field\nobreakspace \begin{math} W_{a} \end{math} and~its first\nobreakspace two derivatives are uniformly bounded on
		compact smooth neighborhoods of a~fixed observation point
		with\nobreakspace \begin{math} r > 0 \end{math}. To~check uniform integrability with
		weight\nobreakspace \begin{math} (1 + \lvert Q \rvert )^{-8 - s} \end{math}, translate the~radial and
		angular\nobreakspace integral at~the pole on bounded sets. Beyond a~large~ball the~translated radius is
		comparable to\nobreakspace \begin{math} \lvert Q \rvert \end{math}. For
		\begin{math} \supp \rho \subset [-A, A] \end{math} these~local and weighted estimates give
		\begin{equation*}
			\int_{-A}^{A}|\rho(a)|\left(\|W_{a}\|_{C^{2}(B_{c}(P) \cap \mathcal{C})}
			+\int_{\mathcal{C}}|W_{a}(Q)|(1 + |Q|)^{-8 - s} \, dS(Q) \right)da \le C_{A, P, c}\|\rho\|_{1}
		\end{equation*}
		whenever\nobreakspace \begin{math} B_{2c}(P) \end{math} is disjoint from~the axis. We may now
		interchange the~integrals by~Fubini's theorem with a~ball cutoff. Subtracting the~odd
		linear\nobreakspace term in tangent coordinates leaves an~error of at\nobreakspace most
		\begin{math} C_{A, P, c}\|\rho\|_{1} \varepsilon^{1 - s} \end{math} when we remove
		the~cutoff. This~proves \begin{math} \mathcal{J} H_{\rho} = 0 \end{math} for\nobreakspace every
		compactly supported \begin{math} L^{1} \end{math} density.
		
		To compute the\nobreakspace trace in\nobreakspace \begin{math} H_{\rho}/w \end{math}, make the change\nobreakspace of\nobreakspace variables
		\begin{math} a = z + u \end{math}. On\nobreakspace \begin{math} \lvert u \rvert < 1 \end{math}, subtract
		\begin{math} \rho(z) + u \rho'(z) \end{math} from~the numerator. The odd\nobreakspace term integrates
		to\nobreakspace zero by symmetry, and~the constant\nobreakspace term contributes
		\begin{math} 2 \rho(z) \operatorname{arsinh}(1/r) = 2 \rho(z) \log (2/r) + O(r^{2}\|\rho\|_{\infty}) \end{math}.
		For~the remaining terms we use
		\begin{equation*}
			0 \le \frac{1}{|u|} - \frac{1}{\sqrt{u^{2} + r^{2}}}
			= \frac{r^{2}}{|u|\sqrt{u^{2} + r^{2}}(|u| + \sqrt{u^{2} + r^{2}})}
			\le \min \left(\frac{1}{|u|}, \frac{r^{2}}{2|u|^{3}} \right).
		\end{equation*}
		Taylor's formula gives \begin{math} O(\|\rho''\|_{\infty} u^{2}) \end{math} for~the
		numerator of~the inner integral. The~preceding kernel bound thus allows us to replace
		the~kernel by\nobreakspace \begin{math} 1/\lvert u \rvert \end{math} at a~cost in the\nobreakspace trace of at\nobreakspace most
		\begin{equation*}
			C\|\rho''\|_{\infty} \left(\int_{0}^{r} u \, du + r^{2} \int_{r}^{1} \frac{du}{u} \right)
			+C\|\rho\|_{\infty} r^{2} \int_{1}^{\infty} \frac{du}{u^{3}} = O_{\rho}(r^{2}(1 + |\log r|)).
		\end{equation*}
		Restoring the odd\nobreakspace term identifies the~constant coefficient
		as\nobreakspace \begin{math} B_{\rho}(z) \end{math}. The~argument is uniform
		in\nobreakspace \begin{math} z \end{math} and applies with\nobreakspace \begin{math} \rho \end{math} replaced
		by\nobreakspace \begin{math} \rho^{(j)} \end{math} to estimate the derivatives.
	\end{proof}
	
	\section{Joining the critical leaves and estimating the curvature}\label{sec:12-1}
	We estimate the~curvature of~the graph obtained by joining the~minimizing leaves to~the
	cylinder field. At~the critical\nobreakspace order the two radial roots coincide. To~see why both
	coefficients must be matched, consider a~cap whose leading\nobreakspace term at\nobreakspace infinity is
	\begin{math} u^{-\mu}(A + B \log u) \end{math}. At radius\nobreakspace \begin{math} r \end{math} the
	contribution of~this term after dilation by\nobreakspace \begin{math} \lambda \end{math} is
	\begin{equation*}
		\lambda^{1 + \mu}r^{-\mu}
		\bigl(A + B \log r - B \log \lambda\bigr).
	\end{equation*}
	Matching the coefficient of\nobreakspace \begin{math} \log r \end{math} determines the~scale. We must
	then match the constant\nobreakspace term up\nobreakspace to an~error of~the prescribed order
	in\nobreakspace \begin{math} \lvert z \rvert \end{math}. \textbf{Proposition~\ref{prop:12-1}} constructs
	the~required Jacobi\nobreakspace field on~the cylinder. \textbf{Proposition~\ref{prop:12-2}} supplies
	a~positive field on each\nobreakspace cap. We join the~slices in \textbf{Proposition~\ref{prop:12-3}} and
	use these~fields to~prove that the two~offsets have opposite curvature signs in
	\textbf{Proposition~\ref{prop:12-4}}.
	
	\subsection{The finite trace of the cylinder field}\label{subsec:12-1}
	
	\begin{proposition}\label{prop:12-1}
		Let\nobreakspace \begin{math} s = \sigma_{4, 3} \end{math}, \begin{math} \mu = (5 - s)/2 \end{math},
		\begin{math} A_{j} \in \R \end{math}, \begin{math} B_{j} > 0 \end{math}
		(\begin{math} j = \pm 1 \end{math}), \begin{math} 0 < \kappa < 2 \end{math},
		\begin{math} p = 1 + \mu \end{math} and\nobreakspace \begin{math} b = 1/\mu \end{math}.
		Since\nobreakspace \begin{math} 2 < \mu < 5/2 \end{math}, we have\nobreakspace \begin{math} 0 < b < 1 \end{math}
		and\nobreakspace \begin{math} 5 - \mu > -1 \end{math}. There exists a~real
		Jacobi\nobreakspace field\nobreakspace \begin{math} H = r^{-\mu}U \end{math} on~the regular cylinder. For\nobreakspace each
		sufficiently large\nobreakspace \begin{math} Z_{0} = \lvert z \rvert \end{math}
		and\nobreakspace \begin{math} j = \sgn z \end{math}, there exist smooth positive scales
		\begin{equation*}
			a_{j} \sim Z_{0}(\log Z_{0})^{b}, \quad \lambda_{j} = (a_{j}/B_{j})^{1/p}, \quad
			\lambda_{j}' \sim \lambda_{j}/(pZ_{0}), \quad \lvert \lambda_{j}^{(n)} \rvert \le C_{n} \lambda_{j} Z_{0}^{-n} \quad \textnormal{for all }n \ge 1.
		\end{equation*}
		Here the~primes and~the superscripts in parentheses denote derivatives with respect
		to\nobreakspace \begin{math} Z_{0} \end{math}. The logarithmic coefficient
		\begin{math} \displaystyle \lim_{r \downarrow 0}U(r, z)/\log r \end{math}
		is\nobreakspace \begin{math} j a_{j} \end{math}. For\nobreakspace \begin{math} 0 < r \le Z_{0}/2 \end{math},
		\begin{equation*}
			\frac{U}{ja_{j}} = \log (r/\lambda_{j}) + A_{j}/B_{j} + O \bigl(Z_{0}^{-\kappa} + (r/Z_{0})^{2} \bigr),
		\end{equation*}
		where the~same~estimate holds for~the remainder after taking any~fixed number of
		\begin{math} r \partial_{r}, Z_{0} \partial_{Z_{0}} \end{math} derivatives. In\nobreakspace particular,
		the~error in~the normalized finite trace is \begin{math} O(Z_{0}^{-\kappa}) \end{math}.
		For\nobreakspace all fixed\nobreakspace \begin{math} C, K > 0 \end{math} and\nobreakspace \begin{math} i, l \ge 0 \end{math},
		\begin{align*}
			\lvert \partial_{r}^{i} \partial_{z}^{l} H \rvert &\le C_{C, i, l} r^{1 - \mu - i - l} \log^{b + 1} (2 + r) & &(\lvert z \rvert \le Cr, \ r \ge 2),\\
			\partial_{z} H &\ge c_{K}r^{-\mu} & &(Z_{0} \le 2r \log^{K} (2 + r), \ r \gg_{K}1),\\
			\partial_{z} H &> 0 & &(M \lambda_{j} \le r \le Z_{0}/2, \ M\textnormal{ fixed sufficiently large}, \ Z_{0} \gg_{M}1).
		\end{align*}
		We can take $U$ to be an axially symmetric harmonic function on the complement
		of the $z$-axis in $\R^3$, with $r$ the distance to that axis, admitting
		a smooth harmonic extension across the segment $|z|\le1$. On
		bounded height intervals,
		\begin{math} \lvert (r \partial_{r})^{i} \partial_{z}^{l} U \rvert \le C_{i, l}(1 + \lvert \log r \rvert ) \end{math}
		for\nobreakspace \begin{math} 0 < r \le 1 \end{math}, and~the corresponding derivatives
		of\nobreakspace \begin{math} H \end{math} are integrable on bounded cylinders. At~every regular
		\begin{math} P \end{math} and\nobreakspace \begin{math} \epsilon > 0 \end{math},
		\begin{math} (|H(Q)|+|H(P)|)|P - Q|^{-8 - s} \end{math} is integrable on
		\begin{math} \mathcal{C} \setminus B_{\epsilon}(P) \end{math}.
	\end{proposition}
	\begin{proof}
		\textit{Two homogeneous solutions.} Put $R=(r^2+z^2)^{1/2}$, $x=z/R$,
		$\beta=1-\delta$ and $c_\beta=2\sin(\pi\beta)/\pi$.
		The Ferrers function of the first kind of degree $\beta$ and order zero is given by
		$P_\beta(-x)={}_2F_1(-\beta,1+\beta;1;(1+x)/2)$
		\cite[Eq.~14.3.1]{DLMF}.
		For\nobreakspace \begin{math} -1 < \beta < 0 \end{math}, set\nobreakspace \begin{math} \xi = (1 + x)/2 \end{math}.
		The substitution \begin{math} y = Rt \end{math} and~the binomial series give
		\begin{align*}
			R^{-\beta} I_{\beta}(r, z)
			&= R^{-\beta} \int_{0}^{\infty} \frac{y^{\beta} \, dy}{\sqrt{r^{2} + (z - y)^{2}}}\\
			&= \sum_{n \ge 0} \frac{(1/2)_{n}}{n!}(4 \xi)^{n}
			\mathrm{B}(1 + \beta + n, n - \beta) = -\frac{2}{c_{\beta}}P_{\beta}(-x).
		\end{align*}
		Indeed, the parameter\nobreakspace \begin{math} 4 \xi t/(1 + t)^{2} \end{math} in~the expansion belongs
		to\nobreakspace \begin{math} [0, \xi] \end{math} with\nobreakspace \begin{math} \xi < 1 \end{math},
		and\nobreakspace \begin{math} t^{\beta}/(1 + t) \end{math} is integrable. The~last identity follows from
		$(2n)!=4^n n!(1/2)_n$ and
		\[
		\mathrm B(1+\beta+n,n-\beta)
		=-\frac{2}{c_\beta}\frac{(1+\beta)_n(-\beta)_n}{(2n)!},
		\]
		by the gamma reflection formula. The potential
		\begin{math} I_{\beta} \end{math} is harmonic in~three dimensions off~the axis. By~the
		locally uniform convergence of~the series and~its derivatives and by analytic continuation,
		the~same~conclusion holds for \begin{math} R^{\beta} P_{\beta}(-x) \end{math}
		for\nobreakspace every\nobreakspace \begin{math} \beta \end{math}. By \textbf{Proposition~\ref{prop:11-1}} the
		superposition \begin{math} wI_{\beta} \end{math} of translated Kelvin fields satisfies the
		Jacobi\nobreakspace equation. For~the truncation and analytic continuation, use polar\nobreakspace coordinates
		\begin{math} r = R \sin \vartheta \end{math}. The logarithmic expansion below converges and
		gives
		\begin{math} \lvert \partial_{\beta}^{j} P_{\beta}(\pm x) \rvert \le C_{j}(1 + \lvert \log \sin \vartheta \rvert ) \end{math}
		on compact subsets of\nobreakspace \begin{math} -1 < \Re \beta < 3/2 \end{math}. The~estimates reduce
		to~the two\nobreakspace integrals
		\begin{equation*}
			\int_{0}^{\infty} \frac{R^{6 + \Re \beta - \mu}(1 + \lvert \log R \rvert )^{N}}{(1 + R)^{8 + s}} \, dR < \infty, \quad
			\int_{0}^{\pi}(\sin \vartheta)^{5 - \mu}(1 + \lvert \log \sin \vartheta \rvert ) \, d\vartheta < \infty .
		\end{equation*}
		For~real \begin{math} -1 < \beta < 0 \end{math} the~full integral dominates each~truncation
		by positivity. Every~chart compactly contained in\nobreakspace \begin{math} r > 0 \end{math} stays away
		from~the poles on~the axis, so the~integral and~its first\nobreakspace two spatial derivatives converge
		uniformly there for~real \begin{math} -1 < \beta < 0 \end{math}. In~the cylinder operator
		\begin{math} \mathcal{J} f = \PV \int_{\mathcal{C}}[f(Q) - \nu(P) \cdot \nu(Q)f(P)]|P - Q|^{-8 - s} \, dS(Q) \end{math},
		we cancel the~odd linear\nobreakspace term in tangent coordinates. The~error from
		\begin{math} \lvert Q - P \rvert < \varepsilon \end{math} is then
		\begin{math} O_{P}(\|f\|_{C^{2}} \varepsilon^{1 - s}) \end{math}. Away from~the chart we
		can pass to~the limit under~the integral by~the tail estimate. The~identity theorem and
		reflection now give the Jacobi\nobreakspace equation for
		\begin{math} wR^{\beta} P_{\beta}(\pm x) \end{math} in~the whole strip.
		
		Write \begin{math} C_{0} = \gamma_{E} - \log2 \end{math} and
		\begin{math} \psi = \Gamma'/\Gamma \end{math}. The~odd and even fields and~their respective
		finite coefficients are
		\begin{align*}
			V_{o} &= R^{\beta}[P_{\beta}(-x) - P_{\beta}(x)]/c_{\beta} + z/\delta, &
			T_{o} &= \psi(1 + \beta) - \tfrac \pi2\tan (\pi \beta/2) + 1/\delta,\\
			V_{e} &= R^{\beta}[P_{\beta}(-x) + P_{\beta}(x)]/c_{\beta}, &
			T_{e} &= \psi(1 + \beta) + \tfrac \pi2\cot(\pi \beta/2).
		\end{align*}
		At\nobreakspace \begin{math} \delta = 0 \end{math} we have\nobreakspace \begin{math} P_{1}(x) = x \end{math}, so all
		four singularities are removable there. In\nobreakspace \begin{math} 0 < \Re \delta < 2 \end{math}, only
		the~even expressions have a~pole, at\nobreakspace \begin{math} \delta = 1 \end{math}.
		For\nobreakspace \begin{math} z = Z_{0} > 0 \end{math}, write\nobreakspace \begin{math} v = \log Z_{0} \end{math},
		\begin{math} u = r/Z_{0} \le 1/2 \end{math}. Then
		\begin{align*}
			V_{o}/Z_{0} &= e^{-\delta v}[\log u + C_{0} + T_{o} + E_{o}] + (1 - e^{-\delta v})/\delta,\\
			V_{e}/Z_{0} &= e^{-\delta v}[\log u + C_{0} + T_{e} + E_{e}].
		\end{align*}
		We write\nobreakspace \begin{math} h = (1 - x)/2 \end{math}. For
		\begin{math} \beta \notin \mathbb{Z} \end{math}, the~sum of~the two~numerator parameters
		\begin{math} -\beta, 1 + \beta \end{math} is\nobreakspace \begin{math} 1 \end{math}. By
		\cite[Eq.~15.8.10]{DLMF} with $m=0$,
		argument \begin{math} 1 - h \in (0, 1) \end{math} and\nobreakspace \begin{math} \Gamma(1) = 1 \end{math}
		(so the regularized and ordinary functions agree), and by~gamma reflection, we have
		\begin{align*}
			P_{\beta}(-x)/c_{\beta} &= \tfrac{1}{2} P_{\beta}(x) \log h + D_{\beta}(h),\\
			D_{\beta}(h) &= \tfrac{1}{2} \sum_{n \ge 0}
			\frac{(-\beta)_{n}(1 + \beta)_{n}}{(n!)^{2}}
			[\psi(n - \beta) + \psi(n + 1 + \beta) - 2 \psi(n + 1)]h^{n} .
		\end{align*}
		By~the bound for~the ratio of consecutive coefficients and~the recurrence relation for~the
		digamma function, the~series converges locally uniformly away from integral values of~the
		parameter. For\nobreakspace \begin{math} P_{\beta}(\pm x) \end{math} the logarithmic bounds extend
		across integer degrees by~Cauchy's formula in\nobreakspace \begin{math} \beta \end{math}, since~the
		hypergeometric series is entire in\nobreakspace \begin{math} \beta \end{math}
		for\nobreakspace each\nobreakspace \begin{math} \lvert x \rvert < 1 \end{math}. Taking the logarithmic derivative
		of~the reflection formula, we obtain
		\begin{equation*}
			D_{\beta}(0) = \gamma_{E} + \psi(1 + \beta) + \frac{\cos (\pi \beta)}{c_{\beta}}.
		\end{equation*}
		Using \begin{math} \tfrac{1}{2} \log h = \log u - \log2 + O(u^{2}) \end{math} and
		\begin{math} (\cos (\pi \beta) - 1)/c_{\beta} = -\tfrac \pi2\tan (\pi \beta/2) \end{math},
		\begin{math} (\cos (\pi \beta) + 1)/c_{\beta} = \tfrac \pi2\cot(\pi \beta/2) \end{math}, we
		recover the~stated formula for\nobreakspace \begin{math} T_{o}, T_{e} \end{math}. The coefficient
		of\nobreakspace \begin{math} \log u \end{math} in\nobreakspace either remainder is
		\begin{equation*}
			A(\delta, t) = (1 + t)^{(1 - \delta)/2}P_{1 - \delta}((1 + t)^{-1/2}) - 1, \qquad t = u^{2}.
		\end{equation*}
		By~the identities \begin{math} P_{1 - \delta}(1) = 1 \end{math}
		and\nobreakspace \begin{math} P_{1}(x) = x \end{math}, we have
		\begin{math} A(\delta, 0) = A(0, t) = 0 \end{math}. Hence the~convergent power\nobreakspace series
		of~this coefficient is divisible by\nobreakspace \begin{math} \delta t \end{math}. The nonlogarithmic
		remainder vanishes at\nobreakspace \begin{math} t = 0 \end{math} and is divisible
		by $t$. The apparent pole of the odd remainder at $\delta=0$ cancels,
		since $\delta/c_\beta\to1/2$ and
		\[
		\lim_{\delta\to0}\delta(1+u^2)^{\beta/2}
		\frac{P_\beta(-x)-P_\beta(x)}{c_\beta}
		=-(1+u^2)^{1/2}x=-1.
		\]
		This is the pole removed by adding $1/\delta$ in $T_o$. The numerator
		of~the even field vanishes at\nobreakspace \begin{math} \delta = 0 \end{math}. Thus
		\begin{equation*}
			E_{\ell} = u^{2}[B_{\ell}(\delta, u^{2}) + \delta C_{\ell}(\delta, u^{2}) \log u], \qquad \ell = o, e ,
		\end{equation*}
		where~the coefficients and~any fixed number of~their derivatives are analytic and bounded
		on compact neighborhoods of~the parameter paths below that~avoid the~poles.
		
		\smallskip\noindent\textit{Integral equations for the two~traces.}
		For $z=jZ_0$, superpose $V_o,V_e$ with distributions $G_o,G_e$ in the
		parameter $\delta$. Write $g_i(v)=\langle G_i,e^{-v\delta}\rangle$ for $i=o,e$
		and $g_j=g_o+jg_e$ for $j=\pm1$. The coefficient of $\log r$ after division
		by $jZ_0$ is $g_j$. We seek $g_j\sim v^b$. The primitive in the odd field
		contributes $\int_0^v g_o(t)\,dt\sim v^{1+b}/(1+b)$, so
		$-v g_j+\int_0^v g_o(t)\,dt\sim-v^{1+b}/p$ because $(1+b)^{-1}=1-1/p$.
		This accounts for the leading part of $-\log\lambda_j$.
		For the full constant term we must realize, up to an exponentially small error,
		\[
		C+\int_0^v g_o(t)\,dt
		= k v g_j-\langle G_o,T_o e^{-v\delta}\rangle
		-j\langle G_e,T_e e^{-v\delta}\rangle
		-c_j g_j-\frac{g_j\log g_j}{p},
		\]
		where $k=(1+b)^{-1}$, $c_j=C_0-A_j/B_j-(\log B_j)/p$, and the same
		constant $C$ is allowed for both signs because $zw$ is a Jacobi field.
		Indeed, substitution into the two expansions above gives the desired
		constant $g_j[A_j/B_j-(v+\log g_j-\log B_j)/p]$. We first construct complex
		distributions, then estimate the error introduced by taking real parts.
		Two conjugate integration paths avoid the pole of $T_e$ at $\delta=1$.
		
		Choose \begin{math} \max (1, \kappa) < K_{0} < K_{2} < K_{1} < 2 \end{math}
		and\nobreakspace \begin{math} 0 < \theta < \pi/2 \end{math},
		\begin{math} 0 < r_{0} < r_{1} < 1 \end{math} so\nobreakspace that
		\begin{math} d = r_{0} \cos \theta > \kappa/2 \end{math}. On~each ray
		\begin{math} \delta = e^{\pm i \theta}t \end{math},
		\begin{math} 0 \le t \le K_{1}/\cos \theta \end{math}, we take convolutions
		in\nobreakspace \begin{math} \delta \end{math} up\nobreakspace to the~endpoint and use the~norm
		\begin{equation*}
			\|h \, 1_{*} + f \, d \delta\|_{c} = |h| + \int e^{-ct}|f(e^{\pm i \theta}t)| \, dt .
		\end{equation*}
		Here\nobreakspace \begin{math} 1_{*} \end{math} denotes the~unit atom at the\nobreakspace origin. The~direct sum
		of\nobreakspace \begin{math} \mathbb{C}1_{*} \end{math} and~the weighted \begin{math} L^{1} \end{math}
		space of densities on~either ray is complete in~this norm. Truncation preserves
		associativity of convolution. Indeed, if a~sum of nonnegative ray parameters lies before
		the~endpoint, every~partial sum does too. Submultiplicativity of~the norm follows from
		Fubini's theorem and \begin{math} e^{-c(t + t')} = e^{-ct}e^{-ct'} \end{math}.
		
		On~the ray \begin{math} \delta = e^{i \phi}t \end{math}
		with\nobreakspace \begin{math} \phi = \pm \theta \end{math}, we use the~principal logarithm and write
		\begin{math} d \delta = e^{i \phi}dt \end{math} and
		\begin{math} \partial_{\delta} = e^{-i \phi} \partial_{t} \end{math}. In~this oriented
		coordinate let\nobreakspace \begin{math} I^{\alpha} \end{math} denote convolution with~the density
		\begin{math} K_{\alpha}(\delta) = \delta^{\alpha - 1}/\Gamma(\alpha) \end{math}
		for\nobreakspace \begin{math} \alpha > 0 \end{math}. The substitution
		\begin{math} y = \delta u \end{math} reduces the convolution of\nobreakspace two such kernels to~the
		beta integral, giving
		\begin{math} I^{\alpha} I^{\alpha'} = I^{\alpha + \alpha'} \end{math}.
		For\nobreakspace \begin{math} 0 < b < 1 \end{math} we take the distributional derivative after extending
		by\nobreakspace zero at~the left\nobreakspace endpoint. Then
		\begin{equation*}
			D^{b} = \partial_{\delta} I^{1 - b}, \qquad I^{b}D^{b}H = H, \qquad P_{T}H = I^{b}(TD^{b}H).
		\end{equation*}
		Here $H$ denotes an auxiliary measure on the ray. With
		$\langle \partial_\delta U,\varphi\rangle=-\langle U,\partial_\delta\varphi\rangle$
		and densities paired against $d\delta$, the derivative of the constant
		density on the forward ray is $1_*$. For a test function supported before
		the right endpoint the convolution identity gives
		\[
		I^b D^bH=\partial_\delta(K_b*K_{1-b}*H)=\partial_\delta I^1H=H .
		\]
		In this computation all kernels and measures are supported on the forward
		ray, so every integration against a compactly supported test function takes
		place on a bounded parameter triangle. The two powers at its edges have
		exponents $b-1,-b>-1$, which justifies Fubini's theorem with the derivative
		on the test function.
		
		For\nobreakspace \begin{math} T = T_{o}, T_{e} \end{math} write
		\begin{math} G = I^{1 - b}H \in L^{1}_{\rm loc} \end{math}. Local integrability follows
		because \begin{math} |\delta|^{-b} \end{math} is integrable at\nobreakspace zero
		and\nobreakspace \begin{math} H \end{math} is a~finite measure on~the segment. Pairing
		\begin{math} P_{T}H - TH \end{math} with a~smooth
		test\nobreakspace function\nobreakspace \begin{math} \varphi \end{math} supported before the right\nobreakspace endpoint and using
		\begin{math} D^{b}H = \partial_{\delta} G \end{math} gives
		\begin{equation*}
			-\int_{0}^{\infty} G(y) \, \partial_{y}\!\int_{y}^{\infty}
			K_{b}(\delta - y)(T(y) - T(\delta))\varphi(\delta) \, d \delta \, dy ,
		\end{equation*}
		where~the integrals run along~the ray and may both~stop at~the endpoint. The~kernel in~the
		inner integral vanishes on~the diagonal. Near~the diagonal the~kernel
		is\nobreakspace \begin{math} O(|\delta - y|^{b}) \end{math} and~its derivative is
		\begin{math} O(|\delta - y|^{b - 1}) \end{math}. These~bounds justify differentiation
		under~the integral and~the change of\nobreakspace order by~Fubini's theorem. Retaining the contribution
		of~the atom at\nobreakspace zero, we obtain
		\begin{equation*}
			P_{T}H = T H - \int_{0}^{\delta} \partial_{y}[K_{b}(\delta - y)(T(y) - T(\delta))](I^{1 - b}H)(y) \, dy .
		\end{equation*}
		In~terms of arclength, the~absolute value of~the integral is bounded by
		\begin{equation*}
			C \int_{[0, t)}\!\int_{u}^{t}(t - y)^{b - 1}(y - u)^{-b} \, dy \, d \lvert H \rvert (u)
			= C \, \mathrm{B}(b, 1 - b) \lvert H \rvert ([0, t)).
		\end{equation*}
		Integration against \begin{math} e^{-ct}dt \end{math} bounds the~norm of~the remainder
		by\nobreakspace \begin{math} C\|H\|_{c}/c \end{math}. Hence
		\begin{math} \|P_{T}\|_{c} \le \|T\|_{\infty} + C/c \end{math}.
		
		For~each~pair indexed by\nobreakspace \begin{math} j = \pm 1 \end{math},
		write\nobreakspace \begin{math} H_{o} = (H_{+}+H_{-})/2 \end{math},
		\begin{math} H_{e} = (H_{+}-H_{-})/2 \end{math} and use the\nobreakspace same convention
		for\nobreakspace \begin{math} S \end{math}. Let\nobreakspace \begin{math} L = 1 \end{math} and
		$N=-\log\delta-\gamma_E$ denote densities. Products outside $P_T$ in the
		following system are convolutions, and multiplication by $T$ in $P_T$ is
		pointwise. The unknowns $H_j$ have atom $1_*$ at zero.
		The operator $D$ below averages a density along the ray and is distinct
		from the fractional derivative $D^b$. Consider the system
		\begin{align*}
			S_{j} &= L[P_{T_{o}}H_{o} + jP_{T_{e}}H_{e} + c_{j}H_{j} + H_{j} \log_{*}H_{j}/p] + (b/p)NH_{j},\\
			H_e &= S_e/k,\qquad H_o=1_*+[S_o-(1+b)D S_o]/k,\\
			(Df)(\delta)&=\delta^{-1}\int_0^\delta f(y)\,dy
			=t^{-1}\int_0^t f(e^{i\phi}u)\,du\qquad(\delta=e^{i\phi}t).
		\end{align*}
		Here \begin{math} \log_{*}(1_{*} + E) = \sum_{n \ge 1}(-1)^{n + 1}E^{n}/n \end{math}.
		For any density $f$ the triangle inequality and Fubini's theorem give
		the following bound, with arguments now written in arclength.
		\begin{equation*}
			\lvert D(fH)(t) \rvert \le \int_{[0, t)} \frac{t - y}{t}(D \lvert f \rvert )(t - y) \, d \lvert H \rvert (y)
			\le ((D \lvert f \rvert )*\lvert H \rvert )(t).
		\end{equation*}
		The~small factor in~the contraction estimate comes
		from\nobreakspace \begin{math} L, N, D \lvert L \rvert , D \lvert N \rvert \end{math}, whose norms are
		at\nobreakspace most
		\begin{math} q_{c} = C \int_{0}^{\infty} e^{-ct}(1 + \lvert \log t \rvert )dt = O((1 + \log c)/c) \end{math}.
		On~the ball \begin{math} \max_{j}\|H_{j} - 1_{*}\|_{c} \le 1/2 \end{math} the logarithmic
		series and~its derivative are uniformly bounded. Writing each~difference of~powers as
		a~telescoping sum gives
		\begin{math} \|\log_{*}H - \log_{*} \widetilde{H}\|_{c} \le 2\|H - \widetilde{H}\|_{c} \end{math}.
		In particular $\|\log_*H\|_c\le\log2$ and
		\[
		\|H\log_* H-\widetilde H\log_*\widetilde H\|_c
		\le(\log2+3)\|H-\widetilde H\|_c .
		\]
		To bound $DS_j$ apply the preceding inequality for $D$ to each convolution
		with first factor $L$ or $N$. Denote the maximum of the two component norms
		by $\|\cdot\|$ and put $\Delta S=S(H)-S(\widetilde H)$. The bounds for
		$P_T$ and the logarithm imply
		\[
		\|S\|+\|DS\|\le Cq_c,\qquad
		\|\Delta S\|+\|D\Delta S\|\le Cq_c\|H-\widetilde H\|.
		\]
		These estimates also hold with $D|S_j|$ in the first bound.
		Since $H_j=H_o+jH_e$, the map defined by the system deviates from
		$(1_*,1_*)$ by at most $C' q_c$ and has Lipschitz constant at most $C' q_c$.
		Choose $c$ so that $C' q_c<1/2$. Iteration from $(1_*,1_*)$ gives conjugate
		fixed points on the two rays by the contraction mapping theorem.
		
		We first prove the bound\nobreakspace \begin{math} O(e^{-dv}) \end{math} for~the difference of~the
		Laplace transforms of~the iterates, then pass to~the limit. In~the sector
		\begin{math} \lvert \arg \delta \rvert \le \theta \end{math},
		\begin{math} 0 < \lvert \delta \rvert \le r_{1} \end{math}, the~iterates have a~common atom
		and holomorphic densities \begin{math} f_{n} = O_{n}(|\delta|^{-1/4}) \end{math}.
		Integration along straight segments preserves holomorphy. The~commutator is bounded on~the
		atom and gains one~power on~the densities, while for
		\begin{math} |f| \le C|\delta|^{-1/4} \end{math} the convolution powers satisfy
		\begin{equation*}
			|f^{*l}(\delta)| \le C^{l} \Gamma(3/4)^{l}|\delta|^{3l/4 - 1}/\Gamma(3l/4).
		\end{equation*}
		Thus the logarithmic series converges locally uniformly. The bound $f_n=O_n(|\delta|^{-1/4})$
		follows by induction since $|\log\delta|=O(|\delta|^{-1/4})$ and
		both convolution with an integrable power and the average $D$ preserve this
		bound. On the shortened rays up to radius $r_1$ both multipliers and their
		derivatives are bounded uniformly in the angle. Enlarge $c$ at the outset
		so the contraction bounds apply there too. The iteration restricted to a
		shortened ray uses only earlier points of that ray. For the sum $F_n$
		of the absolute values of the two density components, it follows that
		\[
		\int_{r_0}^{r_1}\int_{-\theta}^{\theta}
		F_n(te^{i\phi})\,d\phi\,dt\le 2\theta e^{cr_1}.
		\]
		We can therefore choose $\rho_n\in[r_0,r_1]$ with angular integral
		at most $2\theta e^{cr_1}/(r_1-r_0)$.
		
		For\nobreakspace \begin{math} m \ge 0 \end{math}, apply Cauchy's theorem to
		\begin{math} (-\delta)^{m} e^{-v \delta}f_{n}(\delta) \end{math} on~the truncated sector.
		The~bound \begin{math} O_{n}(|\delta|^{-1/4}) \end{math} makes the~integral over~the inner
		arc tend to\nobreakspace zero, leaving only the~outer arc for~the difference of~the radial integrals.
		On~the outer arc and~the remaining portions of both\nobreakspace rays we
		have\nobreakspace \begin{math} \Re \delta \ge d \end{math}. The two transforms therefore differ by
		at\nobreakspace most \begin{math} C_{m} e^{-dv} \end{math} after \begin{math} m \end{math} derivatives,
		since differentiation introduces the factor\nobreakspace \begin{math} (-\delta)^{m} \end{math}. Norm
		convergence on~each ray gives the~same~estimate for~the fixed points.
		
		\smallskip\noindent\textit{Solution of the~trace equations.}
		Choose a~smooth~cutoff \begin{math} \chi \end{math} on~the upper\nobreakspace ray equal to\nobreakspace one
		up\nobreakspace to\nobreakspace \begin{math} \Re \delta = K_{2} \end{math} and zero near~the endpoint. Use
		the~notation \begin{math} \mathcal{L} f(v) = \langle f, e^{-v \delta} \rangle \end{math}
		and set
		\begin{equation*}
			G_j=\chi D^bH_j,\qquad
			g_j=\mathcal L G_j,\qquad h_j=v^{-b}g_j .
		\end{equation*}
		Define $G_o,G_e$ and the corresponding transforms by the same sums
		and differences as for $H_o,H_e$. For $f=S_j$ the transform identities below
		hold up to $O_m(e^{-K_0 v})$ after $m$ derivatives in $v$.
		\[
		\begin{gathered}
			h_{j} = \mathcal{L} H_{j}, \qquad \mathcal{L}(P_{T} H_{j}) = v^{-b} \mathcal{L}(TG_{j}), \qquad
			\mathcal{L}(Df)(v) = \int_{v}^{\infty} \mathcal{L} f(t) \, \frac{dt}{t},\\
			\mathcal{L} L = 1/v, \qquad \mathcal{L} N = (\log v)/v .
		\end{gathered}
		\]
		First consider the full ray, with $v\cos\theta>c$. The gamma integral
		gives $\mathcal L(I^\alpha H)=v^{-\alpha}\mathcal LH$. Distributional
		differentiation after extension by zero includes the endpoint mass, so
		\[
		\mathcal L(D^b H)
		=v\mathcal L(I^{1-b}H)=v^b\mathcal LH,\qquad
		\mathcal L(P_T H)=v^{-b}\mathcal L(TD^b H).
		\]
		One can insert a smooth cutoff at arclength $R$ before differentiating.
		The term with the cutoff derivative tends to zero because $I^{1-b}H$
		is integrable against $e^{-ct}\,dt$. For the average $Df$, the integral
		of the absolute values in the change of order is bounded by
		\begin{equation*}
			\int_{0}^{\infty} |f(e^{i \theta}t)|\int_{v}^{\infty} e^{-ut \cos \theta} \frac{du}{u} \, dt
			= \int_{0}^{\infty} e^{-v t \cos \theta}(D|f|)(t) \, dt \le \|D|f|\|_{c} < \infty .
		\end{equation*}
		For~the last\nobreakspace inequality use the convolution bound for~the densities
		in\nobreakspace \begin{math} S \end{math}. Along~the open ray we have
		\begin{math} \int_{v}^{\infty} e^{-u \delta} \, du = e^{-v \delta}/\delta \end{math}
		and~the transform of~the primitive satisfies
		\begin{math} \mathcal{L}(\int_{0}^{\delta} f(y) \, dy)(u) = (\mathcal{L} f)(u)/u \end{math}.
		Applying the~first of~these identities to~the primitive gives the~rule
		for\nobreakspace \begin{math} Df \end{math}.
		
		Rotating the~contour through\nobreakspace \begin{math} \theta < \pi/2 \end{math} recovers the~gamma
		integral. The contribution from~the large arc decays exponentially and~that from~the small
		arc is \begin{math} O(\epsilon^{\alpha}) \end{math} for\nobreakspace \begin{math} \alpha > 0 \end{math}.
		We can differentiate at\nobreakspace \begin{math} \alpha = 1 \end{math} because
		\begin{math} 1 + \lvert \log \delta \rvert \end{math} is locally integrable and~the tail
		still decays exponentially. In\nobreakspace particular
		\begin{math} \mathcal{L}(\log \delta) = (-\gamma_{E} - \log v)/v \end{math}, proving
		the~formula for\nobreakspace \begin{math} N \end{math}. The~Laplace transform takes convolutions to
		products, and
		\begin{math} |\mathcal{L}(H_{j} - 1_{*})| \le \|H_{j} - 1_{*}\|_{c} \le 1/2 \end{math}
		permits termwise transformation of~the logarithmic series.
		
		To estimate the~truncation error we extend \begin{math} H \end{math} by\nobreakspace zero to~the full
		ray and take a~smooth extension of\nobreakspace \begin{math} T \end{math} with bounded value and
		first\nobreakspace derivative. The~norm of\nobreakspace \begin{math} H - 1_{*} \end{math} is unchanged, so the
		logarithmic series still converges. The expressions for\nobreakspace \begin{math} S \end{math}
		and\nobreakspace \begin{math} DS \end{math} on~the full ray agree with~the truncated expressions before
		the~endpoint, since~the convolutions involve only earlier points. The~norm bounds also hold
		on~the full ray. With\nobreakspace \begin{math} I^{1 - b}H \end{math} integrable against
		\begin{math} e^{-ct} \end{math}, the~part discarded from\nobreakspace \begin{math} D^{b}H \end{math} can
		be written as
		\begin{equation*}
			(1 - \chi)D^{b}H = \partial_{\delta}[(1 - \chi)I^{1 - b}H] + (\partial_{\delta} \chi)I^{1 - b}H .
		\end{equation*}
		This~term and~its product with\nobreakspace \begin{math} T \end{math} can both be written as
		\begin{math} A + \partial_{\delta} B \end{math}, with\nobreakspace \begin{math} A, B \end{math}
		integrable against the\nobreakspace same weight and supported in
		\begin{math} \Re \delta \ge K_{2} \end{math}. The~discarded density tails in~the other
		formulas satisfy the\nobreakspace same integrability and support conditions. For
		fixed\nobreakspace \begin{math} m \end{math} we integrate by~parts against
		\begin{math} (-\delta)^{m} e^{-v \delta} \end{math} and bound the~error by
		\begin{equation*}
			C_{m}(1 + v)e^{-K_{2}v} \int e^{-ct}(\lvert A \rvert + \lvert B \rvert ) \, dt,
		\end{equation*}
		since \begin{math} (1 + t)^{m} e^{ct - v(\Re \delta - K_{2})} \end{math} is bounded on~that
		support for \begin{math} v \cos \theta \ge c + 1 \end{math}. Any~fixed power
		of\nobreakspace \begin{math} v \end{math} can be absorbed in~the exponential estimate because
		\begin{math} K_{2} - K_{0} > 0 \end{math}. In\nobreakspace particular,
		\[
		h_j=1+o(1),\qquad h_j^{(m)}=o(1)\ (m\ge1),\qquad
		|\Im h_j^{(m)}|\le C_m e^{-dv}\ (m\ge0).
		\]
		Indeed, the atom contributes only the constant $1$, so the first two limits
		follow by dominated convergence. The last estimate follows by comparing the
		conjugate rays since $K_0>d$.
		
		Let \begin{math} P = \mathcal{L}(T_{o}G_{o}) \end{math},
		\begin{math} E = \mathcal{L}(T_{e}G_{e}) \end{math} and
		\begin{math} Y_{j} = v^{-b - 1}[P + jE + c_{j}g_{j} + g_{j} \log g_{j}/p] \end{math}, where
		\begin{math} \log g_{j} = b \log v + \log h_{j} \end{math}. Applying the~transform
		identities gives, up\nobreakspace to errors of\nobreakspace order\nobreakspace \begin{math} O_{m}(e^{-K_{0}v}) \end{math},
		\begin{equation*}
			\mathcal{L} S_{j} = v^{-1} \bigl[v^{-b}(P + jE) + c_{j}h_{j} + h_{j} \log h_{j}/p \bigr]
			+\frac{b \log v}{pv}h_{j} = Y_{j} .
		\end{equation*}
		With the\nobreakspace same exponential errors, the fixed\nobreakspace point equations give
		\begin{equation*}
			k h_{e} = Y_{e}, \qquad k(h_{o} - 1) = Y_{o} - (b + 1) \int_{v}^{\infty} Y_{o}(t) \, \frac{dt}{t}.
		\end{equation*}
		The~odd equation now determines the~required primitive. Indeed,
		\begin{align*}
			k h_{o}' - Y_{o}' &= (b + 1)Y_{o}/v + O(e^{-K_{0}v}),\\
			(b + 1)(k h_{o} - Y_{o}) + v(k h_{o}' - Y_{o}') &= h_{o} + O(ve^{-K_{0}v}),
		\end{align*}
		where\nobreakspace \begin{math} (b + 1)k = 1 \end{math}. Multiplying by\nobreakspace \begin{math} v^{b} \end{math},
		we obtain
		\begin{equation*}
			[v^{b + 1}(kh_{o} - Y_{o})]' = v^{b} h_{o} + O(v^{b + 1}e^{-K_{0}v}).
		\end{equation*}
		We have\nobreakspace \begin{math} v^{b}h_{o} = g_{o} \end{math}, where\nobreakspace \begin{math} g_{o} \end{math}
		extends continuously to\nobreakspace \begin{math} v = 0 \end{math} as~the transform of a~compactly
		supported distribution. The~difference
		\begin{math} v^{b + 1}(kh_{o} - Y_{o}) - \int_{0}^{v} g_{o}(t) \, dt \end{math} thus has
		a~finite limit\nobreakspace \begin{math} C \end{math} at\nobreakspace infinity. Integrating its~derivative
		up~to~infinity shows that the difference from\nobreakspace \begin{math} C \end{math} is
		\begin{math} O(v^{b + 1}e^{-K_{0}v}) \end{math}. The~same~estimate holds for~the even
		component \begin{math} v^{b + 1}(kh_{e} - Y_{e}) \end{math}. For~either sign
		of\nobreakspace \begin{math} j \end{math} we obtain
		\begin{math} v^{b + 1}(kh_{j} - Y_{j}) = C + \int_{0}^{v} g_{o}(t) \, dt + O(v^{b + 1}e^{-K_{0}v}) \end{math},
		with the\nobreakspace same error\nobreakspace bound after any~fixed number of derivatives. Define
		\begin{equation*}
			U^{+} = \langle G_{o}, V_{o} \rangle + \langle G_{e}, V_{e} \rangle + Cz, \qquad U = \Re U^{+} .
		\end{equation*}
		Each distribution $G_i$ acts on a smooth test factor $\phi$ by
		\[
		\langle G_i,\phi\rangle
		=-\int (I^{1-b}H_i)(\delta)\,\partial_\delta(\chi\phi)(\delta)\,d\delta .
		\]
		The uniform weighted integrability of $wV_i$ and $w\partial_\delta V_i$
		follows from the radial and angular bounds above. At $\delta=0$ use
		Cauchy's formula on a small circle with $-1<\Re\beta<3/2$ to bound the
		removable expressions. Away from this circle the denominators are bounded
		away from zero on the integration path. Thus Fubini's theorem applies to
		the truncated Jacobi operator. On a fixed chart about a regular target the
		$C^2$ bounds for both fields give a cutoff error bounded by
		$C_P\varepsilon^{1-s}\|I^{1-b}H_i\|_{L^1(\supp\chi)}$ after pairing.
		This proves $\mathcal J(wU)=0$, using also \textbf{Proposition~\ref{prop:11-1}}
		for $zw$. The same local bounds justify passing the three-dimensional
		Laplacian through the pairing, so $U$ is harmonic for $r>0$.
		
		On\nobreakspace \begin{math} z = jZ_{0} \end{math}, the logarithmic coefficient
		of\nobreakspace \begin{math} U^{+}/(jZ_{0}) \end{math} is\nobreakspace \begin{math} g_{j} \end{math}. Indeed, the~odd
		and even terms contribute \begin{math} g_{o} \end{math} and\nobreakspace \begin{math} jg_{e} \end{math}
		after the~division by\nobreakspace \begin{math} jZ_{0} \end{math}.
		Since\nobreakspace \begin{math} \log u = \log r - v \end{math} and~the primitive contributes
		\begin{math} \int_{0}^{v} g_{o}(t) \, dt \end{math}, the~constant after subtracting
		\begin{math} g_{j} \log r \end{math} is
		\begin{align*}
			-vg_{j} + C_{0}g_{j} + P + jE + C + \int_{0}^{v} g_{o}(t) \, dt
			&= g_{j} \left[\frac{A_{j}}{B_{j}} - \frac{v + \log g_{j} - \log B_{j}}{p} \right]
			+O(v^{b + 1}e^{-K_{0}v}).
		\end{align*}
		Here we used
		\begin{math} v^{b + 1}Y_{j} = P + jE + c_{j}g_{j} + g_{j} \log g_{j}/p \end{math},
		\begin{math} k - 1 = -1/p \end{math} and
		\begin{math} C_{0} - c_{j} = A_{j}/B_{j} + (\log B_{j})/p \end{math}.
		Write\nobreakspace \begin{math} g_{j} = x_{j}(1 + iy_{j}) \end{math} with
		\begin{math} x_{j} = \Re g_{j} \sim v^{b} \end{math}. Since
		\begin{math} y_{j} = \Im h_{j}/\Re h_{j} \end{math}, we obtain
		\begin{equation*}
			\frac{\Re(g_{j} \log g_{j})}{x_{j}} - \log x_{j}
			= \tfrac{1}{2} \log (1 + y_{j}^{2}) - y_{j} \arctan y_{j} = O(e^{-2dv}),
		\end{equation*}
		with the~same~bound for~fixed derivatives. For\nobreakspace \begin{math} a_{j} = Z_{0}x_{j} \end{math}
		and \begin{math} \lambda_{j} = (a_{j}/B_{j})^{1/p} \end{math} the~normalized real finite
		coefficient is therefore
		\begin{math} A_{j}/B_{j} - \log \lambda_{j} + O(e^{-\kappa v}) \end{math}, since
		\begin{math} \min (K_{0}, 2d) > \kappa \end{math}.
		
		Let\nobreakspace \begin{math} F \end{math} be~any test factor satisfying
		\begin{math} \lvert F \rvert + \lvert \partial_{\delta} F \rvert \le C \end{math} on~the
		ray. Integrating by~parts in \begin{math} G = \chi \partial_{\delta} I^{1 - b}H \end{math},
		we obtain for\nobreakspace \begin{math} v \gg 1 \end{math}
		\begin{equation*}
			\lvert \langle G, e^{-v \delta}F \rangle \rvert \le C v^{b}, \qquad
			\lvert \langle G, \delta e^{-v \delta}F \rangle \rvert \le C v^{b - 1}.
		\end{equation*}
		Indeed, by~the gamma integral and~the weighted norm, we have
		\begin{math} \int e^{-v\Re \delta/2} \lvert I^{1 - b}H \rvert \, \lvert d \delta \rvert \le C v^{b - 1} \end{math}.
		The contributions from differentiating the~test factors are bounded
		by\nobreakspace \begin{math} Cv \end{math} and\nobreakspace \begin{math} C \end{math}, respectively, since
		\begin{math} (1 + v \lvert \delta \rvert )e^{-v\Re \delta/2} \le C \end{math}. We apply
		these inequalities to\nobreakspace \begin{math} B_{\ell}, C_{\ell} \end{math} in~the two~angular
		remainders. After division by\nobreakspace \begin{math} x_{j} \end{math} the~total error is at\nobreakspace most
		\begin{equation*}
			Cu^{2}(1 + \lvert \log u \rvert /v) \le C(u^{2} + Z_{0}^{-4}).
		\end{equation*}
		For\nobreakspace \begin{math} u \ge Z_{0}^{-2} \end{math}
		use\nobreakspace \begin{math} \lvert \log u \rvert \le 2v \end{math}, and
		for\nobreakspace \begin{math} u < Z_{0}^{-2} \end{math} use
		\begin{math} u^{2} \lvert \log u \rvert \le 2vZ_{0}^{-4} \end{math}. The~same~estimates
		hold after any~fixed number of \begin{math} r \partial_{r} = u \partial_{u} \end{math} and
		\begin{math} Z_{0} \partial_{Z_{0}} = \partial_{v} - u \partial_{u} \end{math} derivatives,
		since~these preserve the~remainder factors or introduce bounded powers
		of\nobreakspace \begin{math} \delta \end{math}. This~proves the~collar expansion.
		
		\smallskip\noindent\textit{Removal of the singularity on the axis and estimates at~infinity.}
		Choose an~even \begin{math} \zeta \in C_{c}^{\infty}(\R) \end{math} equal to\nobreakspace one
		on\nobreakspace \begin{math} [-2, 2] \end{math} and supported in\nobreakspace \begin{math} [-A, A] \end{math},
		\begin{math} A > 2 \end{math}. Write
		\begin{math} K(y) = (r^{2} + (z - y)^{2})^{-1/2} \end{math}. To~remove the singularity
		on~the axis, we first use the~formula for\nobreakspace \begin{math} I_{\beta} \end{math}
		when\nobreakspace \begin{math} -1 < \beta < 0 \end{math}. For\nobreakspace \begin{math} R < 2 \end{math}
		and\nobreakspace \begin{math} r > 0 \end{math} we have
		\begin{align*}
			&\frac{R^{\beta} P_{\beta}(-x)}{c_{\beta}}
			+\frac{1}{2} \int_{0}^{\infty} \zeta(y)y^{\beta} K(y) \, dy\\
			&= -\frac{1}{2} \left[\int_{2}^{A}(1 - \zeta(y))y^{\beta} K(y) \, dy
			-\frac{A^{\beta}}{\beta} + \frac{zA^{\beta - 1}}{1 - \beta} \right]\\
			& \quad -\frac{1}{2} \int_{A}^{\infty} y^{\beta} \bigl[K(y) - y^{-1} - zy^{-2} \bigr] \, dy .
		\end{align*}
		The~bracketed kernel difference is\nobreakspace \begin{math} O(y^{-3}) \end{math} with~all fixed spatial
		derivatives on compact subsets of\nobreakspace \begin{math} R < 2 \end{math}, by Taylor\nobreakspace expansion
		in\nobreakspace \begin{math} 1/y \end{math}. The right\nobreakspace side therefore continues meromorphically
		to\nobreakspace \begin{math} -1 < \Re \beta < 3/2 \end{math} as a~smooth harmonic function of~the three
		spatial coordinates. Under \begin{math} z \mapsto -z \end{math} the~pole
		at\nobreakspace \begin{math} \beta = 1 \end{math} cancels in~the sum, and~the difference has pole
		\begin{math} -z/(1 - \beta) \end{math}, canceled by\nobreakspace \begin{math} z/\delta \end{math}
		in\nobreakspace \begin{math} V_{o} \end{math}. The~pole at\nobreakspace \begin{math} \beta = 0 \end{math} is off~the
		integration ray in the\nobreakspace \begin{math} \delta \end{math} plane.
		
		Pair the difference and sum with $G_o,G_e$, respectively. At $y=jZ_0$
		the sign from reflection gives
		\[
		\Re\langle jG_o+G_e,Z_0^{1-\delta}\rangle
		=jZ_0\Re g_j(\log Z_0).
		\]
		Consequently the correction
		to\nobreakspace \begin{math} U \end{math} is
		\begin{equation*}
			V(r, z) = \frac{1}{2} \int_{\R} \zeta(y)a(y)K(y) \, dy, \qquad
			a(jZ_{0}) = jZ_{0}\Re g_{j}(\log Z_{0}).
		\end{equation*}
		At\nobreakspace \begin{math} r > 0 \end{math} the order-one bound on~the distributions permits the
		interchange because \begin{math} y^{1 - K_{1}}(1 + \lvert \log y \rvert ) \end{math} is
		integrable at\nobreakspace zero when\nobreakspace \begin{math} K_{1} < 2 \end{math}. It follows
		that\nobreakspace \begin{math} U + V \end{math} has a~smooth harmonic extension across the~axis
		for\nobreakspace \begin{math} R < 2 \end{math}. Also \begin{math} \zeta a \in L_{c}^{1} \end{math}, so
		\begin{math} wV \end{math} solves the Jacobi\nobreakspace equation by
		\textbf{Proposition~\ref{prop:11-1}}.
		
		Away from\nobreakspace \begin{math} z = 0 \end{math}, split off a~smooth part of~the density supported
		in a~compact neighborhood of\nobreakspace \begin{math} z \end{math}, leaving a~part supported away
		from~that neighborhood. For~the smooth part\nobreakspace \begin{math} f \end{math} we can transfer
		the\nobreakspace \begin{math} z \end{math} derivatives to\nobreakspace \begin{math} f \end{math}. Since
		\begin{equation*}
			\left|(r \partial_{r})^{i}(r^{2} + t^{2})^{-1/2} \right| \le C_{i}(r^{2} + t^{2})^{-1/2}, \qquad
			\int_{-L}^{L} \frac{dt}{\sqrt{r^{2} + t^{2}}} = 2 \operatorname{arsinh}(L/r),
		\end{equation*}
		the~potential obeys the~same~estimate
		\begin{math} C_{i, l}(1 + \lvert \log r \rvert ) \end{math} as\nobreakspace in the~angular expansion.
		The~remaining part of~the density contributes a~term with bounded derivatives.
		Near\nobreakspace \begin{math} z = 0 \end{math} we use the~smoothness of\nobreakspace \begin{math} U + V \end{math}.
		Integrability on bounded cylinders then follows from
		\begin{math} \int_{0}^{1} r^{5 - \mu}(1 + \lvert \log r \rvert ) \, dr < \infty \end{math}.
		
		For large\nobreakspace \begin{math} R \end{math} the~bound
		\begin{math} \lvert \nabla^{n} V \rvert \le C_{n}R^{-1 - n} \end{math} shows that the
		correction changes the~normalized collar error by
		\begin{math} O(Z_{0}^{-2}v^{-b}) \end{math}, even after any~fixed number of
		Euler\nobreakspace derivatives. The~radial and angular integrals above control the~original field,
		including the subtracted pole through its primitive. Since
		$|V|\le\|\zeta a\|_1/(2r)$ and $r=R\sin\vartheta$, we have
		\[
		\int_{\mathcal C}\frac{|wV|}{(1+|Q|)^{8+s}}\,dS_Q
		\le C\|\zeta a\|_1
		\int_0^\pi\sin^{4-\mu}\vartheta\,d\vartheta
		\int_0^\infty\frac{R^{5-\mu}}{(1+R)^{8+s}}\,dR<\infty .
		\]
		Off $B_\epsilon(P)$ the Jacobi kernel is bounded by
		$C_{P,\epsilon}(1+|Q|)^{-8-s}$. From now on, write $U$
		for\nobreakspace \begin{math} U + V \end{math} and\nobreakspace \begin{math} H = r^{-\mu}U \end{math} for~the
		corrected field. The~evaluation term is bounded by
		\begin{math} C_{P, \epsilon} \lvert H(P) \rvert \int_{0}^{\infty} R^{6}(1 + R)^{-8 - s} \, dR < \infty \end{math},
		since in cylindrical polar\nobreakspace coordinates integration over~the link reduces
		\begin{math} dS \end{math} to a~constant times
		\begin{math} R^{6} \sin^{5} \vartheta \, dR \, d\vartheta \end{math}.
		
		Finally \begin{math} x_{j} = v^{b}\Re h_{j} \end{math} satisfies
		\begin{math} (\partial_{v} x_{j})/x_{j} = b/v + \Re(\partial_{v} h_{j})/\Re h_{j} = o(1) \end{math}
		and \begin{math} \partial_{v}^{m} x_{j} = O_{m}(x_{j}) \end{math}. Since
		\begin{math} Z_{0} \partial_{Z_{0}} = \partial_{v} \end{math} on~these coefficients, we
		have
		\begin{equation*}
			a_{j}' = x_{j} + \partial_{v} x_{j} \sim v^{b}, \qquad \frac{Z_{0} \lambda_{j}'}{\lambda_{j}} = \frac{1 + \partial_{v} x_{j}/x_{j}}{p} \longrightarrow \frac{1}{p}, \qquad
			Z_{0}^{n} \partial_{Z_{0}}^{n} \lambda_{j} = \prod_{m = 0}^{n - 1}(Z_{0} \partial_{Z_{0}} - m) \lambda_{j} = O_{n}(\lambda_{j}).
		\end{equation*}
		Since $a_j=B_j\lambda_j^p$, the identity
		$a_j\lambda_j'/\lambda_j=a_j'/p$ is exact. Differentiating at fixed $r$
		and using $dZ_0/dz=j$ therefore gives
		\begin{equation*}
			\partial_z U=a_j'\,[\log(r/\lambda_j)+A_j/B_j-1/p]
			+O(v^b[Z_0^{-\kappa}+u^2]).
		\end{equation*}
		For \begin{math} M \lambda_{j} \le r \le Z_{0}/2 \end{math}, we
		choose\nobreakspace \begin{math} \log M \end{math} larger\nobreakspace than the~bounds for~the error terms. If, in
		addition, \begin{math} Z_{0} \le 2r \log^{K} (2 + r) \end{math}, then
		\begin{math} \log (r/\lambda_{j}) \ge (1 - 1/p)v - O_{K}(\log v) \end{math}. This~proves
		the~stronger lower\nobreakspace bound in~this region.
		
		On\nobreakspace \begin{math} \lvert z \rvert \le Cr \end{math},
		\begin{math} \lvert x \rvert \le C/\sqrt{1 + C^{2}} < 1 \end{math}.
		With\nobreakspace \begin{math} v_{R} = \log R \end{math}, the~odd field is
		\begin{equation*}
			V_{o} = z \int_{0}^{v_{R}}e^{-\delta t}dt +
			R e^{-\delta v_{R}} \bigl([P_{\beta}(-x) - P_{\beta}(x)]/c_{\beta} + x/\delta \bigr).
		\end{equation*}
		The~bracket and~the even quotient have bounded angular and parameter derivatives on~this
		chart. By~the above estimate for~the test factors, the~real field is of~the form
		\begin{equation*}
			U = z \, \Re \left(C + \int_{0}^{v_{R}}g_{o}(t) \, dt \right) + R \Phi(v_{R}, x) + V, \qquad
			|\partial_{v_{R}}^{i} \partial_{x}^{l} \Phi| \le C_{C, i, l}v_{R}^{b} .
		\end{equation*}
		Here \begin{math} \partial_{r}, \partial_{z} \end{math} act
		on\nobreakspace \begin{math} (v_{R}, x) \end{math} by\nobreakspace \begin{math} R^{-1} \end{math} times bounded
		smooth coefficients. Since \begin{math} \Re g_{o}(v_{R}) \sim v_{R}^{b} \end{math}, we have
		\begin{align*}
			\partial_z U
			&=\Re\!\left(C+\int_0^{v_R}g_o(t)\,dt\right)
			+x^2\Re g_o(v_R)+O_C(v_R^b)
			\sim \frac{v_R^{b+1}}{b+1},\\
			|\partial_r^i\partial_z^l(wU)|
			&\le C_{C,i,l} r^{1-\mu-i-l}\log^{b+1}(2+r).
		\end{align*}
		Taking\nobreakspace \begin{math} C = 2 \end{math} gives the~estimate in~the remaining
		region\nobreakspace \begin{math} r \ge Z_{0}/2 \end{math}. Since\nobreakspace \begin{math} w > 0 \end{math} is
		independent of\nobreakspace \begin{math} z \end{math}, both inequalities
		for\nobreakspace \begin{math} \partial_{z} H \end{math} follow.
	\end{proof}
	
	\subsection{A positive field on each cap}\label{subsec:12-2}
	
	\begin{proposition}\label{prop:12-2}
		Set $s=\sigma_{4,3}$, $\mu=(5-s)/2$ and $w(r)=r^{-\mu}$.
		Let $S$ be smooth, orientable and properly embedded without boundary,
		with a~compact~core and one\nobreakspace end given by
		\begin{math} \Phi(P) = P + a(P) \nu_{\Sigma}(P) \end{math},
		\begin{math} r = \lvert P \rvert > R_{0} \end{math}. Assume that
		\begin{math} \lvert \nabla_{\Sigma}^{j} a \rvert \le C_{j} r^{-\mu - j}(1 + \log r) \end{math}
		for\nobreakspace \begin{math} 0 \le j \le 3 \end{math}. With
		\begin{math} J_{S}f(P) = \PV \int_{S}[f(Q) - \nu_{S}(P) \cdot \nu_{S}(Q)f(P)]|P - Q|^{-7 - s} \, dS(Q) \end{math},
		suppose that\nobreakspace \begin{math} J_{S}v = 0 \end{math} for
		a~smooth~function\nobreakspace \begin{math} v > 0 \end{math} with convergent tails such\nobreakspace that
		\begin{math} v(\Phi(P))/w(r) \longrightarrow \infty \end{math} uniformly. For\nobreakspace any
		fixed\nobreakspace \begin{math} 0 < \eta < 1 \end{math} and\nobreakspace \begin{math} 0 < \delta \le 1/8 \end{math},
		there exist \begin{math} L_{0} > 1 \end{math}, \begin{math} R_{1} > R_{0} \end{math} and
		a~smooth family of positive functions \begin{math} \psi_{L} \end{math}
		for\nobreakspace \begin{math} L \ge L_{0} \end{math} such\nobreakspace that for\nobreakspace \begin{math} r \ge R_{1} \end{math},
		\[
		\begin{gathered}
			\psi_{L}(\Phi(P)) = w(r) \bigl[(L + \log r)^{\eta} - L^{\eta} r^{-\delta} \bigr],
			\\
			-J_{S} \psi_{L}(\Phi(P)) \ge c r^{-\mu - 1 - s}
			\bigl[(L + \log r)^{\eta - 2} + L^{\eta} r^{-\delta} \bigr].
		\end{gathered}
		\]
		For~each~fixed compact\nobreakspace set\nobreakspace \begin{math} K \subset S \end{math}, both
		\begin{math} \psi_{L} \end{math} and\nobreakspace \begin{math} -J_{S} \psi_{L} \end{math} are
		bounded\nobreakspace below by\nobreakspace \begin{math} c_{K} L^{\eta} \end{math} on\nobreakspace \begin{math} K \end{math}.
		For\nobreakspace \begin{math} i, j \in \{0, 1, 2\} \end{math}, the~covariant \begin{math} j \end{math}th
		spatial derivatives of \begin{math} (L \partial_{L})^{i} \psi_{L} \end{math} are bounded
		by\nobreakspace \begin{math} C_{ij, K}L^{\eta} \end{math} on\nobreakspace \begin{math} K \end{math} and by
		\begin{math} C_{ij}r^{-\mu - j}(L + \log r)^{\eta} \end{math}
		for\nobreakspace \begin{math} r \ge R_{1} \end{math}. All constants may depend
		on\nobreakspace \begin{math} S, v, \eta, \delta \end{math}. If\nobreakspace \begin{math} S, a, v \end{math} are
		invariant under orthogonal transformations of~the factors, we may choose the~family with
		the\nobreakspace same symmetries.
		
	\end{proposition}
	
	\begin{proof}
		
		Let\nobreakspace \begin{math} t = \log r \end{math}, \begin{math} w(r) = r^{-\mu} \end{math}
		and\nobreakspace \begin{math} q = (7 + s)/2 \end{math}. We begin the construction by comparing the
		Jacobi\nobreakspace integrals on~the cap and~the cone. Let\nobreakspace \begin{math} u \end{math}
		on\nobreakspace \begin{math} S \end{math} and\nobreakspace \begin{math} U \end{math}
		on\nobreakspace \begin{math} \Sigma \end{math} agree under~the parametrization
		\begin{math} \Phi \end{math} outside a~fixed~compact set. Suppose that~their common
		pullback on~the end satisfies
		\begin{math} r^{j} \lvert \nabla_{\Sigma}^{j} U \rvert \le C B r^{-\mu}(1 + \log r)^{\eta} \end{math},
		\begin{math} 0 \le j \le 2 \end{math}. Assume also that
		\begin{math} \int_{S\textnormal{ core}} \lvert u \rvert + \int_{\Sigma\textnormal{ core}} \lvert U \rvert \le C B \end{math},
		where we use the~induced surface measures and take the~cores large\nobreakspace enough to contain
		the~regions where we extended the~functions independently. We claim that the following
		estimate holds for\nobreakspace all sufficiently large\nobreakspace \begin{math} r \end{math}. Its~constant is
		uniform over~any family for~which the~preceding bounds are uniform.
		\begin{equation} \label{eqn:12-1}
			\lvert J_{S}u(\Phi(P)) - J_{\Sigma} U(P) \rvert 
			\le C B r^{-\mu - 1 - s - 1/2}(1 + t)^{\eta} .
		\end{equation} First consider source points of~radius
		less\nobreakspace than\nobreakspace \begin{math} \sqrt{r} \end{math}. On~either surface, even in~the fixed\nobreakspace compact
		core, their~distance to~the target is comparable to\nobreakspace \begin{math} r \end{math}. Since~the
		end is a~graph with bounded scaled first\nobreakspace derivative, its~area is at\nobreakspace most
		\begin{math} C y^{6} \end{math} in~each shell
		\begin{math} y < \lvert P' \rvert < 2y \end{math}. Multiplying the~absolute contribution
		of~the source\nobreakspace term by\nobreakspace \begin{math} r^{\mu + 1 + s} \end{math} and summing over~the shells
		gives the~bound \begin{math} CB r^{-(6 - \mu)/2}(1 + t)^{\eta} \end{math},
		since\nobreakspace \begin{math} \mu < 6 \end{math}. The~same~argument bounds the target\nobreakspace term by
		\begin{math} CB r^{-3}(1 + t)^{\eta} \end{math}. These~estimates suffice because
		\begin{math} (6 - \mu)/2 > 1/2 \end{math}.
		
		Next consider source points with\nobreakspace \begin{math} \lvert P' \rvert \ge \sqrt{r} \end{math}
		outside a~chart of~radius comparable to\nobreakspace \begin{math} r \end{math} centered
		at\nobreakspace \begin{math} P \end{math}. We identify the~surfaces by\nobreakspace \begin{math} \Phi \end{math}.
		Outside the~chart we have
		\begin{math} \lvert P' - P \rvert \ge c(r + \lvert P' \rvert ) \end{math}, provided
		the~chart contains a~fixed relative neighborhood of\nobreakspace \begin{math} P \end{math}. The~area
		density, the~normal dot product and~the ratio of~the distance kernels change
		by\nobreakspace \begin{math} O(r^{-1}) \end{math}, with~an additive bound for~the normal dot product.
		Indeed, the~metric and normals differ by
		\begin{math} O(y^{-1 - \mu}(1 + \log y)) \end{math} at radius\nobreakspace \begin{math} y \end{math},
		with~the corresponding bound at~the target. The two position errors are
		\begin{math} O(y^{-\mu}(1 + \log y) + r^{-\mu}(1 + \log r)) \end{math}. We may choose
		the~normal on~the end to converge to~the cone normal, since reversing both~normals
		preserves their~dot product. Summing over~the shells gives
		\begin{equation*}
			\int_{\rm remote} (|U(P')|+|U(P)|)|P - P'|^{-7 - s} \, dS(P')
			\le CB r^{-\mu - 1 - s}(1 + t)^{\eta} .
		\end{equation*}
		Below \begin{math} 2r \end{math}, we estimate the~integral of~the absolute value of~the
		source field as\nobreakspace above, with upper endpoint \begin{math} 2r \end{math}. Beyond
		\begin{math} 2r \end{math}, we integrate
		\begin{math} y^{-2 - s - \mu}(1 + \log y)^{\eta} \end{math} for~the source
		and\nobreakspace \begin{math} y^{-2 - s} \end{math} for~the target.
		
		We compare the principal\nobreakspace values in a~unit chart centered at~the target after rescaling
		by\nobreakspace \begin{math} r \end{math}. Let\nobreakspace \begin{math} X_{i}(y) \end{math} parametrize the~cone and
		cap over the\nobreakspace same fixed\nobreakspace ball of tangent coordinates in\nobreakspace \begin{math} \R^{6} \end{math}. The
		two maps differ in\nobreakspace \begin{math} C^{3} \end{math} by\nobreakspace \begin{math} O(e_{r}) \end{math}, where
		\begin{math} e_{r} = r^{-1 - \mu}(1 + t) \end{math}. The~pullbacks
		of\nobreakspace \begin{math} u, U \end{math} coincide, and division by
		\begin{math} B r^{-\mu}(1 + t)^{\eta} \end{math} gives a~uniform
		\begin{math} C^{2} \end{math} bound. Put\nobreakspace \begin{math} T_{i} = DX_{i}(0) \end{math},
		let\nobreakspace \begin{math} d_{i}(y) \end{math} be~the surface Jacobian and write
		\begin{math} K_{i} = |X_{i}(y) - X_{i}(0)|^{-7 - s}d_{i}(y) \end{math}. Taylor\nobreakspace expansion
		in~these uniformly nondegenerate charts yields
		\begin{equation*}
			K_{i} = |T_{i} y|^{-7 - s}d_{i}(0) + E_{i}(y),
			\qquad |E_{1} - E_{0}| \le C e_{r} |y|^{-6 - s}.
		\end{equation*}
		In~the expansion \begin{math} X_{i}(y) - X_{i}(0) - T_{i} y = O(|y|^{2}) \end{math}
		the~remainders for~the two~charts differ by\nobreakspace \begin{math} O(e_{r} |y|^{2}) \end{math}.
		Similarly, \begin{math} d_{i}(y) - d_{i}(0) = O(\lvert y \rvert ) \end{math} with
		a~difference of\nobreakspace \begin{math} O(e_{r} \lvert y \rvert ) \end{math} between charts. The
		first\nobreakspace two derivatives of~the power kernel have orders
		\begin{math} |y|^{-8 - s}, |y|^{-9 - s} \end{math}, respectively. The~numerators share
		the\nobreakspace same odd linear\nobreakspace term, and~their remainders are\nobreakspace \begin{math} O(|y|^{2}) \end{math}.
		The~difference of~these remainders is~only \begin{math} O(e_{r}|y|^{2}) \end{math} because
		\begin{math} 1 - \nu_{i}(y) \cdot \nu_{i}(0) = |\nu_{i}(y) - \nu_{i}(0)|^{2}/2 \end{math}.
		
		Symmetric ellipsoidal truncation makes the~integral of~this linear\nobreakspace term against either
		frozen even\nobreakspace kernel vanish over~the coordinate ball. We can use
		\begin{math} \lvert T_{i} y \rvert > \varepsilon \end{math} in~place of~the geometric
		cutoff because the intervening shell has radial thickness
		\begin{math} O(\varepsilon^{2}) \end{math} and~the linear\nobreakspace term contributes
		\begin{math} O(\varepsilon^{1 - s}) \end{math} on~it. The~limit is unchanged. In~the
		rescaled and normalized coordinates we are left with a~difference of
		\begin{math} O(e_{r} \int_{0}^{1} \rho^{-s} \, d \rho) \end{math} between the~local
		integrals. This proves\nobreakspace \eqref{eqn:12-1}.
		
		Choose a~smooth~function\nobreakspace \begin{math} f > 0 \end{math} on\nobreakspace \begin{math} S \end{math} equal
		to \begin{math} w(1 - r^{-\delta}) \end{math} for\nobreakspace all sufficiently
		large\nobreakspace \begin{math} r \end{math}. On~the punctured cone we use the~same~formula, which is
		locally integrable since\nobreakspace \begin{math} \mu + \delta < 6 \end{math}. By
		\textbf{Proposition~\ref{prop:9-1}},
		\begin{equation*}
			J_{\Sigma}(w - r^{-\mu - \delta}) = -c_{s}(\mu + \delta)r^{-\mu - 1 - s - \delta}, \qquad c_{s}(\mu + \delta) > 0 .
		\end{equation*}
		The~transfer error in\nobreakspace \eqref{eqn:12-1} with\nobreakspace \begin{math} B = 1 \end{math} is smaller by
		a~factor \begin{math} O(r^{\delta - 1/2}(1 + \log r)^{\eta}) = o(1) \end{math}. It follows
		that\nobreakspace \begin{math} J_{S} f < 0 \end{math} outside a~fixed~compact set.
		
		We apply \textbf{Lemma~\ref{lem:7-cutoff}} to $f$ and $v$.
		Indeed, $f/v\to0$ since $v/w\to\infty$, the tails of $v$ converge by
		hypothesis, and those of $f$ are integrable by its decay and the shell
		area estimate. The lemma gives a smooth function $\psi_0$ equal to $f$ for all sufficiently
		large radii, with $\psi_0$ and $-J_S\psi_0$ strictly positive everywhere
		and bounded away from zero on each compact set.
		
		On~the end take a~smooth~cutoff \begin{math} \chi \end{math} supported
		in\nobreakspace \begin{math} t > 1 \end{math} beyond the~core. Choose it to~vanish up\nobreakspace to a~large
		fixed\nobreakspace radius and to~equal one~beyond twice that~radius. Extend the cutoff\nobreakspace term by\nobreakspace zero and
		set
		\begin{equation*}
			\psi_{L} = L^{\eta} \psi_{0} + \chi w[(L + t)^{\eta} - L^{\eta}].
		\end{equation*}
		The~function is positive. Where~the cutoff\nobreakspace term is nonzero, the~bracket is at\nobreakspace most
		\begin{math} \eta L^{\eta - 1}t \end{math} by~the mean\nobreakspace value theorem, and~its first\nobreakspace two
		derivatives in\nobreakspace \begin{math} t \end{math} are bounded
		by\nobreakspace \begin{math} C L^{\eta - 1} \end{math} for\nobreakspace \begin{math} L \ge 2 \end{math}.
		
		On~any fixed\nobreakspace compact set the cutoff\nobreakspace term contributes
		\begin{math} O_{K}(L^{\eta - 1}) \end{math} to~the Jacobi\nobreakspace integral. To~see this, subtract
		the~tangent term in~the local\nobreakspace part of\nobreakspace \begin{math} J_{S} \psi_{L} \end{math} and apply
		the\nobreakspace \begin{math} C^{2} \end{math} bounds. The~global bound for~the function gives an
		upper\nobreakspace bound of\nobreakspace \begin{math} C_{K} L^{\eta - 1} \end{math} for~the remaining weighted
		integral. Thus the~function and~its \begin{math} J_{S} \end{math} integral have~the
		asserted signs throughout the compact\nobreakspace set for\nobreakspace all sufficiently
		large\nobreakspace \begin{math} L \end{math}.
		
		For~the uniform estimate outside a~compact set, choose
		a~smooth~function\nobreakspace \begin{math} \ell(t) \end{math} equal to\nobreakspace \begin{math} t \end{math}
		for\nobreakspace \begin{math} t \ge 1 \end{math} and to\nobreakspace zero for\nobreakspace \begin{math} t \le 0 \end{math},
		with\nobreakspace \begin{math} \ell \ge 0 \end{math}. On~the cone take
		\begin{math} U = w[(L + \ell(t))^{\eta} - L^{\eta} e^{-\delta t}] \end{math}. The~integral
		of~the absolute value over~the core is at\nobreakspace most \begin{math} CL^{\eta} \end{math} for~both
		the~cone field and\nobreakspace \begin{math} \psi_{L} \end{math} on~the corresponding cap core. On~the
		end, the first\nobreakspace two scaled derivatives of~the cone field are bounded by
		\begin{math} CL^{\eta} r^{-\mu}(1 + t)^{\eta} \end{math}. Thus\nobreakspace \eqref{eqn:12-1} applies
		with\nobreakspace \begin{math} B = L^{\eta} \end{math}. The~radial identity in
		\textbf{Proposition~\ref{prop:9-1}} bounds
		\begin{math} r^{\mu + 1 + s}J_{\Sigma} U \end{math} from above by
		\begin{equation*}
			-c_{1}(L + t)^{\eta - 2} - c_{s}(\mu + \delta)L^{\eta} e^{-\delta t}
			+C L^{\eta} (1 + t)^{\eta} e^{-qt/2} .
		\end{equation*}
		Indeed, for\nobreakspace \begin{math} t - h \ge 1 \end{math} the~centered difference
		of\nobreakspace \begin{math} F(t) = (L + t)^{\eta} \end{math} is
		\begin{equation*}
			-\eta(1 - \eta) \int_{-h}^{h}(h - \lvert v \rvert )(L + t + v)^{\eta - 2} \, dv \le 0 .
		\end{equation*}
		If\nobreakspace \begin{math} 0 < h < 1 \end{math} and\nobreakspace \begin{math} t > 3 \end{math}, this~expression is
		at\nobreakspace most \begin{math} -c h^{2}(L + t)^{\eta - 2} \end{math}, and
		\begin{math} \int_{0}^{1} h^{2}k(h) \, dh > 0 \end{math}.
		For\nobreakspace \begin{math} h > t - 1 \end{math}, the~kernel decays exponentially
		and\nobreakspace \begin{math} \ell \end{math} grows at\nobreakspace most polynomially, so the~integral of~the
		difference is bounded by \begin{math} CL^{\eta}(1 + t)^{\eta} e^{-qt/2} \end{math}.
		Dividing this~error and~the error in\nobreakspace \eqref{eqn:12-1} by
		\begin{math} L^{\eta} e^{-\delta t} \end{math} in~radial units, we bound their~sum by
		\begin{equation*}
			C(1 + t)^{\eta} \bigl[e^{-(q/2 - \delta)t} + e^{-(1/2 - \delta)t} \bigr] = o(1)
		\end{equation*}
		uniformly in\nobreakspace \begin{math} L \end{math}. Taking\nobreakspace \begin{math} R_{1} \end{math} large\nobreakspace enough
		to~make the~sum less\nobreakspace than \begin{math} c_{s}(\mu + \delta)/2 \end{math} proves the~exterior
		inequality for all $L\ge2$. Increase $R_1$ if necessary so that the explicit
		end formula holds for $r\ge R_1>1$. Now fix $R_1$ and choose $L_0\ge2$
		using the compact estimates on the core through radius $R_1$.
		For $R_1\le r\le R_2<\infty$ the bounds
		\[
		\psi_L\ge R_2^{-\mu}(1-R_1^{-\delta})L^\eta,\qquad
		-J_S\psi_L\ge c R_2^{-\mu-1-s-\delta} L^\eta
		\]
		give the asserted uniform lower bounds on the rest of any fixed compact set.
		
		For~the derivative bounds, differentiate the~explicit formula on compact\nobreakspace sets and on~the
		end, using\nobreakspace \begin{math} L/(L + t) \le 1 \end{math} for\nobreakspace \begin{math} t > 1 \end{math}
		and~the boundedness of~the scaled spatial derivatives of\nobreakspace \begin{math} t \end{math} there.
		Dilation gives uniformly equivalent smooth normal charts. To preserve invariance under~the
		compact orthogonal factor group, average the~initial positive extension over~the group and
		choose the~cutoffs and continuations invariantly.
		
	\end{proof}
	
	\subsection{The curvature of the glued graph}\label{subsec:12-3}
	
	Joining the~leaves of~the two~chambers gives a~graph whose curvature we now estimate. We
	take\nobreakspace \begin{math} s = \sigma_{4, 3} \end{math}, \begin{math} \mu = (5 - s)/2 \end{math} and
	\begin{math} \mathcal{C} = \Sigma \times \R \end{math}, with
	\begin{math} \nu_{\mathcal{C}}(X, z) = (\nu_{\Sigma}(X), 0) \end{math} on~the regular part
	of~the cylinder. The Jacobi\nobreakspace operator on~the cylinder and~the corresponding tail condition
	are
	\begin{equation*}
		J_{\mathcal{C}}f(P) = \PV \!\int_{\mathcal{C}}
		\frac{f(Q) - \nu_{\mathcal{C}}(P) \cdot \nu_{\mathcal{C}}(Q)f(P)}
		{|P - Q|^{8 + s}} \, d \mathcal{H}^{7}(Q), \qquad
		\int_{\mathcal{C} \setminus B_{\delta}(P)}
		\frac{|f(Q)|+|f(P)|}{|P - Q|^{8 + s}} \, d \mathcal{H}^{7}(Q) < \infty
	\end{equation*}
	for~each~fixed regular \begin{math} P \end{math} and
	every\nobreakspace \begin{math} \delta > 0 \end{math}.
	
	\begin{proposition}\label{prop:12-3}
		At\nobreakspace \begin{math} s = \sigma_{4, 3} \end{math}, let\nobreakspace \begin{math} p = 1 + \mu \end{math},
		\begin{math} r = \lvert X \rvert \end{math} on~the cone
		and\nobreakspace \begin{math} Z = 2 + \lvert z \rvert \end{math}. We orient
		\begin{math} \mathcal{C} \end{math} into~the positive chamber and assume that the following
		\begin{math} O(4) \times O(3) \end{math}-invariant data are given.
		Write\nobreakspace \begin{math} O_{\mathrm{sc}} \end{math} for~bounds through six Euler\nobreakspace derivatives
		in~the radial\nobreakspace variable and, on~the ends, in~height
		(\begin{math} r \partial_{r}, Z \partial_{z} \end{math}).
		\begin{enumerate}
			\item Each\nobreakspace chamber is foliated by dilates of a proper smooth embedded stationary cap \begin{math} S_{j} \end{math}, \begin{math} j = \pm 1 \end{math}, with positive unsigned normal dilation speed, positive distance from zero, and area \begin{math} \le CT^{6} \end{math} in\nobreakspace \begin{math} B_{T} \end{math} for\nobreakspace \begin{math} T \ge 1 \end{math}. Its end is a single signed normal\nobreakspace graph
			\begin{equation*}
				h_{j}(u) = m_{j}(u) + O_{\mathrm{sc}}(u^{-2 \mu - 1 + e}), \qquad
				m_{j}(u) = j u^{-\mu}(A_{j} + B_{j} \log u), \quad B_{j} > 0, \quad 0 < e \le 1/4.
			\end{equation*}
			\item On each large-height end, \begin{math} j = \sgn z \end{math}, the positive smooth scale\nobreakspace \begin{math} \lambda \end{math} increases with\nobreakspace \begin{math} \lvert z \rvert \end{math} and satisfies
			\begin{equation*}
				\lambda^{p} \asymp Z(\log Z)^{1/\mu}, \qquad \lvert \lambda' \rvert \asymp \lambda/Z, \qquad
				\lvert \partial_{z}^{i} \lambda \rvert \le C_{i} \lambda Z^{-i} \quad \textnormal{for all }1 \le i \le 6.
			\end{equation*}
			Let \begin{math} h_{\ell} = \lambda m_{j}(r/\lambda) \end{math}. The~radial modes
			\begin{math} w, w \log r \end{math} are Jacobi\nobreakspace fields by
			\textbf{Proposition~\ref{prop:9-1}}.
			\item Let\nobreakspace \begin{math} h_{c} \end{math} be a smooth Jacobi\nobreakspace field on the regular cylinder with absolutely integrable source and evaluation tails. For some \begin{math} a \ge 0 \end{math}, \begin{math} 0 < c < 1/4 \end{math}, and\nobreakspace \begin{math} \kappa p > 2 \mu \end{math}, assume
			\begin{align*}
				|\partial_{r}^{i} \partial_{z}^{l} h_{c}| &\le C_{C, i, l}r^{1 - \mu - i - l} \log^{a} (2 + r)
				& &(|z| \le Cr, \ r \ge 2, \ i + l \le 6),\\
				D := h_{c} - h_{\ell} &= O_{\mathrm{sc}}\!\left(\lambda^{p} r^{-\mu}(\log Z)^{a}[(r/Z)^{2} + Z^{-\kappa}] \right)
				& &(0 < r \le cZ, \ Z \gg 1).
			\end{align*}
			Here\nobreakspace \begin{math} C \end{math} is arbitrary. On compact height intervals the~radial
			integrals
			\begin{math} \int_{0}^{1} \lvert \partial_{z}^{l} h_{c} \rvert r^{5} \, dr \end{math},
			\begin{math} 0 \le l \le 2 \end{math}, are uniformly bounded. Finally, for\nobreakspace some
			\begin{math} K > a + 2 \end{math}
			and\nobreakspace \begin{math} c_{1}, a_{1} > 0 \end{math},\begin{equation*}
				\partial_{z} h_{c} \ge c_{1}r^{-\mu} \log^{-a_{1}} (2 + r) \qquad (r \gg 1, \ Z \le 2r \log^{K} (2 + r)).
			\end{equation*}
		\end{enumerate}
		For every sufficiently large fixed $M$ there is a smooth invariant
		exterior graph admitting a smooth invariant extension
		\begin{math} u_{0} \end{math} to~the entire space. For\nobreakspace some \begin{math} b > 0 \end{math}
		and~all sufficiently large\nobreakspace \begin{math} \lvert X \rvert \end{math}, we have
		\begin{equation*}
			|H_{s}[u_{0}](X)| \le C|X|^{-\mu - 1 - s - 1/2}, \qquad
			|\nabla u_{0}(X)| \le C|X|^{\mu} \log^{b} (2 + |X|).
		\end{equation*}
		Before compact filling, the large-height slice equals \begin{math} \lambda S_{j} \end{math}
		through\nobreakspace \begin{math} r = 2M \lambda \end{math} and has height
		\begin{math} h_{c} + \lambda h_{j}(r/\lambda) - h_{\ell} \end{math}
		for $r\ge4M\lambda$. Slice normal speeds are bounded and each slice has area
		\begin{math} \le CT^{6} \end{math} in~the horizontal \begin{math} B_{T} \end{math}
		for\nobreakspace \begin{math} T \ge 1 \end{math}. On~fixed small conic charts rescaled by~the footpoint
		radius\nobreakspace \begin{math} r \gg 1 \end{math}, the displacement
		\begin{math} \widehat{h} = h/r \end{math} satisfies
		\begin{equation} \label{eqn:12-2}
			\|\widehat{h}\|_{C^{3}} \le C\begin{cases}r^{-1/8}, &\textnormal{if }Z \le r^{3/2},\\
				(r/\lambda)^{-1/8} + r^{-1/8}, &\textnormal{if }Z > r^{3/2}, \quad r/\lambda \ge M_{1} .\end{cases}
		\end{equation}
		for a~fixed\nobreakspace \begin{math} M_{1} > 8M \end{math}. When~the cap radius is bounded in~units
		of\nobreakspace \begin{math} \lambda \end{math}, we translate the~height and divide all lengths
		by\nobreakspace \begin{math} \lambda \end{math}. On compact cap charts, including the~collar, the
		parametrizations then converge in\nobreakspace \begin{math} C^{3} \end{math} to~the stationary cap
		cylinder. One~uniformly controlled chart contains the~whole surface in~the ambient ball of
		radius\nobreakspace \begin{math} c_{0} \lvert X \rvert \end{math} about each~large target, for\nobreakspace some
		\begin{math} c_{0} > 0 \end{math}. The~compact graph filling has finite area.
		
	\end{proposition}
	
	\begin{proof}
		
		By \textbf{Lemma~\ref{lem:9-1}}, \begin{math} 2 < \mu < 5/2 \end{math},
		\begin{math} 5 - 2 \mu = s \end{math}, \begin{math} p = 1 + \mu \end{math}
		and\nobreakspace \begin{math} 7/p - 7 < -2 \mu \end{math}.
		Write\nobreakspace \begin{math} \beta = \mu + 1/2 \end{math},
		\begin{math} \rho(r) = r^{-1 - \beta - s} \end{math}. We estimate the~curvature with
		respect to~the outward\nobreakspace normal of~the epigraph. The~identity
		\begin{math} H_{s}[\{z < u_{0}(X)\}] = -H_{s}[\{z > u_{0}(X)\}] \end{math} then gives
		the~desired bound for~the absolute value of~the curvature of~the subgraph. The~notation
		\begin{math} O_{L} \end{math} allows fixed powers of~the logarithms of~the scales and
		of\nobreakspace \begin{math} 1 + \lvert \log y \rvert \end{math} at~source
		radius\nobreakspace \begin{math} y \end{math}. In~radial integrals we control these~powers using
		\begin{math} \int_{0}^{1}v^{a - 1}|\log v|^{j} \, dv = j!/a^{j + 1} \end{math}
		for\nobreakspace \begin{math} a > 0 \end{math} and inversion on~the tail.
		
		\emph{The slices.} Let\nobreakspace \begin{math} u = r/\lambda \end{math},
		\begin{math} h_{\mathrm{cap}} = \lambda h_{j}(u) \end{math},
		\begin{math} R = h_{\mathrm{cap}} - h_{\ell} \end{math}
		and\nobreakspace \begin{math} R^{*} = \chi(u)R \end{math}, where\nobreakspace \begin{math} \chi \end{math} is smooth,
		zero on\nobreakspace \begin{math} u \le 2M \end{math} and~one on\nobreakspace \begin{math} u \ge 4M \end{math}. We
		choose\nobreakspace \begin{math} M \end{math} in~the region where~both caps are graphs. For sufficiently
		large\nobreakspace \begin{math} \lvert z \rvert \end{math}, we use\nobreakspace \begin{math} \lambda S_{j} \end{math}
		on~the core and
		\begin{equation} \label{eqn:12-3}
			X = r \omega + [h_{\mathrm{cap}}(r, z) + \chi(u)D(r, z)] \nu_{\Sigma}(\omega)
		\end{equation}
		on~the end. For\nobreakspace \begin{math} u \ge 4M \end{math} the~height
		is\nobreakspace \begin{math} h_{c} + R^{*} \end{math}. In~the linear integrals we extend
		\begin{math} R^{*} \end{math} by\nobreakspace zero through the~axis. We
		fix\nobreakspace \begin{math} Z_{b} \end{math} so large that the scale estimates hold
		for\nobreakspace \begin{math} \lvert z \rvert \ge Z_{b} \end{math}. We use the~above construction
		for\nobreakspace \begin{math} \lvert z \rvert \ge 2Z_{b} \end{math}.
		For\nobreakspace \begin{math} \lvert z \rvert \le 2Z_{b} \end{math}, since~the radius of~the footpoint
		in meridian coordinates is comparable to~the Euclidean radius, we can choose a~horizontal
		ball large\nobreakspace enough to contain \begin{math} r \le 4M \lambda(z) \end{math} throughout
		the~transition region \begin{math} Z_{b} \le \lvert z \rvert \le 2Z_{b} \end{math}. Outside
		this~ball we use\nobreakspace \begin{math} h_{c} + \zeta(z)R^{*} \end{math},
		with\nobreakspace \begin{math} 0 \le \zeta \le 1 \end{math}, \begin{math} \zeta = 0 \end{math} on~the
		central interval and\nobreakspace \begin{math} \zeta = 1 \end{math} on~the two~ends. In~all subsequent
		curvature integrals \begin{math} R^{*} \end{math} denotes this~global remainder
		\begin{math} \zeta(z)\chi(u)R \end{math}, extended by\nobreakspace zero on~the central interval and
		through the~axis. Its fixed-height transition derivatives are bounded by the\nobreakspace same radial
		powers, by~the product\nobreakspace rule on~the fixed transition intervals.
		
		Differentiation gives the~following bounds for\nobreakspace \begin{math} R^{*} \end{math} on~both ends
		and for\nobreakspace \begin{math} D \end{math} on\nobreakspace \begin{math} r \le cZ \end{math}.
		\begin{equation*}
			|R^{*}|_{\mathrm{sc}}\lesssim \lambda^{2p - e}r^{-2 \mu - 1 + e}, \qquad
			|D|_{\mathrm{sc}}\lesssim \lambda^{p} r^{-\mu}(\log Z)^{a}[(r/Z)^{2} + Z^{-\kappa}]
		\end{equation*}
		On\nobreakspace \begin{math} r \ge M \lambda \end{math} we may absorb
		\begin{math} Z^{-\kappa} \end{math} into\nobreakspace \begin{math} (r/Z)^{2} \end{math} since
		\begin{math} Z^{-\kappa}(Z/\lambda)^{2} = O_{L}(\lambda^{2 \mu - p \kappa}) = o(1) \end{math}.
		For\nobreakspace \begin{math} u \ge 4M \end{math} and\nobreakspace \begin{math} r \le cZ \end{math} the~height
		\begin{math} h = h_{\mathrm{cap}} + D \end{math} therefore satisfies
		\begin{equation*}
			\lvert h \rvert /r \le C u^{-p}(1 + \log u) + C(\log Z)^{a}[(\lambda/Z)^{2}u^{2 - p} + Z^{-\kappa}u^{-p}].
		\end{equation*}
		If\nobreakspace \begin{math} r \ge cZ \end{math}, then by\nobreakspace \begin{math} h = h_{c} + R^{*} \end{math}
		and~the central estimate with\nobreakspace \begin{math} C = 1/c \end{math}, we obtain
		\begin{math} \lvert h \rvert /r \le C r^{-\mu} \log^{a} (2 + r) + C u^{-2p + e} \end{math}.
		Since\nobreakspace \begin{math} p > 2 \end{math} and\nobreakspace \begin{math} \lambda/Z \end{math} decays as
		a~power, we can make \begin{math} \lvert h \rvert /r \end{math} uniformly small by choosing
		first \begin{math} M \end{math} and then\nobreakspace \begin{math} Z \end{math} sufficiently large.
		For~the signed orientation \begin{math} \nu_{\Sigma} \end{math} into~the positive chamber
		and~the slope \begin{math} \alpha = \alpha_{4, 3}(s) \end{math}, the two factor radii of
		a~slice point are
		\begin{equation*}
			\lvert x \rvert = (r - \alpha h)/\sqrt{1 + \alpha^{2}}, \qquad \lvert y \rvert = (\alpha r + h)/\sqrt{1 + \alpha^{2}}.
		\end{equation*}
		Both~radii are positive, so normalizing the two\nobreakspace factors recovers their~directions.
		The~formula
		\begin{math} r = (\lvert x \rvert + \alpha \lvert y \rvert )/\sqrt{1 + \alpha^{2}} \end{math}
		recovers the~unique footpoint radius. This~gives a~single normal\nobreakspace graph over~the entire
		outer\nobreakspace region. In~the coordinates
		\begin{math} X = r \omega + \tau \nu_{\Sigma}(\omega) \end{math} the~epigraph in each\nobreakspace slice
		occupies the~side \begin{math} \tau < h(r, z) \end{math} and agrees
		with\nobreakspace \begin{math} C^{c} \end{math} away from~the displaced wall. Choose the~inner cap phase
		to~match this~side on~the collar. Where\nobreakspace \begin{math} \chi = 0 \end{math} and
		\begin{math} h = h_{\mathrm{cap}} \end{math} the two descriptions agree. The~smallness
		bound below permits the\nobreakspace same recovery of~the footpoint on~the collar. On~the unmodified
		compact\nobreakspace core all footpoint radii in~cap units are less\nobreakspace than\nobreakspace \begin{math} 2M \end{math} for
		large\nobreakspace \begin{math} M \end{math}.
		
		We use the~foliation to determine the~phase in~the core. Denote
		by\nobreakspace \begin{math} L_{j}(X) \end{math} the~unique scale
		such\nobreakspace that\nobreakspace \begin{math} X \in L_{j}(X)S_{j} \end{math} in chamber \begin{math} j \end{math}.
		The map\nobreakspace \begin{math} (l, Q) \mapsto lQ \end{math} is bijective by~the foliation. It has
		a~smooth local inverse since\nobreakspace \begin{math} Q \cdot \nu_{j} \ne 0 \end{math}, so
		\begin{math} L_{j} \end{math} is smooth. At\nobreakspace \begin{math} X = \lambda Q \end{math},
		differentiating \begin{math} L_{j}(lQ) = l \end{math} and using the~constancy
		of\nobreakspace \begin{math} L_{j} \end{math} on~each leaf gives
		\begin{equation*}
			\nabla L_{j}(\lambda Q) = \frac{\nu_{j}(Q)}{Q \cdot \nu_{j}(Q)} .
		\end{equation*}
		On~the unperturbed collar orient \begin{math} \nu_{j} \end{math} toward increasing
		\begin{math} \tau \end{math}. There
		\begin{math} Q \cdot \nu_{j} = (h_{j} - u h_{j}')/\sqrt{1 + (h_{j}')^{2}} \end{math} has
		sign \begin{math} j \end{math} by\nobreakspace \begin{math} B_{j} > 0 \end{math} and~the differentiated
		end expansion for large\nobreakspace \begin{math} M \end{math}. Thus
		\begin{math} j(L_{j} - \lambda) \end{math} increases with\nobreakspace \begin{math} \tau \end{math}
		at~the leaf. The~side \begin{math} \tau < h_{\mathrm{cap}} \end{math} is characterized
		there by \begin{math} j(L_{j} - \lambda) < 0 \end{math}. We use this~inequality throughout
		the~core and take the~phase to~agree with\nobreakspace \begin{math} C^{c} \end{math} in~the opposite
		chamber.
		
		At~each finite point\nobreakspace \begin{math} X_{0} \end{math} of~the wall we
		have\nobreakspace \begin{math} L_{j}(X) \to 0 \end{math} as
		\begin{math} X \longrightarrow X_{0} \end{math} from chamber \begin{math} j \end{math}.
		At~the vertex this~follows from
		\begin{math} L_{j}(X) \le \lvert X \rvert /\operatorname{dist}(0, S_{j}) \end{math}.
		Otherwise, if \begin{math} X_{n} \longrightarrow X_{0} \ne 0 \end{math} and
		\begin{math} L_{j}(X_{n}) \ge \varepsilon \end{math}, we can pass to a~subsequence with
		\begin{math} L_{j}(X_{n}) \longrightarrow l > 0 \end{math}. Then the~points
		\begin{math} X_{n}/L_{j}(X_{n}) \in S_{j} \end{math} would converge to~the wall
		point\nobreakspace \begin{math} X_{0}/l \end{math}, contrary to properness
		of\nobreakspace \begin{math} S_{j} \end{math} in\nobreakspace \begin{math} \R^{7} \end{math} and~the inclusion
		of\nobreakspace \begin{math} S_{j} \end{math} in~the open chamber.
		
		In\nobreakspace particular, \begin{math} L_{j} < \lambda \end{math} near~the wall.
		When\nobreakspace \begin{math} j = +1 \end{math} the~phase includes both~this neighborhood in~the
		positive chamber and~the opposite chamber. When\nobreakspace \begin{math} j = -1 \end{math} it excludes
		both~this neighborhood in~the negative chamber and~the opposite chamber. In neither case
		does the~cone wall create an~additional boundary.
		
		These~choices on~the ends agree on~the overlaps with~the side
		\begin{math} \tau < h \end{math} prescribed in~the exterior of~all other slices. Inside
		the~remaining bounded cylinder choose any~measurable extension of~the phase, say
		\begin{math} C^{c} \end{math} in each\nobreakspace slice. This~temporary choice has~no effect on~the
		local estimates at~large targets. In\nobreakspace fact, a~fixed horizontal ball lies wholly inside
		the~phase at sufficiently large positive heights and wholly outside at sufficiently large
		negative heights, by
		\begin{math} L_{j}(X) \le \lvert X \rvert /\operatorname{dist}(0, S_{j}) \end{math} and~the
		fact that \begin{math} \lambda \longrightarrow \infty \end{math} on~both ends.
		
		Holding \begin{math} u \end{math} fixed gives
		\begin{math} Z \partial_{z}|_{u} = Z \partial_{z}|_{r} + (Z \lambda'/\lambda)r \partial_{r} \end{math}.
		The coefficients and~their first five Euler\nobreakspace derivatives are bounded, so on each\nobreakspace fixed cap
		collar we have
		\begin{equation*}
			\max_{i + j \le 3} \big|\partial_{u}^{i}(Z \partial_{z}|_{u})^{j}[D(\lambda u, z)/\lambda] \big|
			\lesssim_{M}(\log Z)^{a}[(\lambda/Z)^{2} + Z^{-\kappa}] = o(1).
		\end{equation*}
		With \begin{math} z = z_{0} + \lambda(z_{0})t \end{math} and\nobreakspace \begin{math} t \end{math} in
		a~bounded interval, the~scale estimates give
		\begin{math} \lambda(z)/\lambda(z_{0}) \to 1 \end{math} in\nobreakspace \begin{math} C^{3} \end{math}.
		This~proves convergence of~the core and collar charts to~the stationary cap cylinder.
		On~the collar we have~only a~small normal perturbation, with~the cutoffs constant at~both
		joins. We shall use the~fact that \begin{math} \lvert X \rvert \gtrsim \lambda \end{math}
		at~every actual target, so\nobreakspace that
		\begin{math} \log Z\lesssim \log (2 + \lvert X \rvert ) \end{math}.
		
		\emph{Curvature at a moving point.} We apply the local estimates in
		\textbf{Proposition~\ref{prop:4-variation}} on the fixed unit charts of the
		regular cone cylinder and on compact charts of the cap cylinders. Choose
		a~smooth~cutoff \begin{math} \chi_{0} \end{math} supported in~the rescaled chart, equal
		to\nobreakspace one near~the targets and even in~the vertical offset. Set
		\begin{equation*}
			H_{\mathrm{loc}}(f) = \PV \int (1 - 2\chi_{E_{f}}(Y))\chi_{0}(Y)|Y - X_{f}(0)|^{-8 - s} \, dY,
			\qquad X_{f} = X_{0} + f .
		\end{equation*}
		For~the remainder
		\begin{math} N(f) = H_{\mathrm{loc}}(f) - H_{\mathrm{loc}}(0) - DH_{\mathrm{loc}}(0)f \end{math}
		these~estimates give
		\begin{align*}
			|DH_{\mathrm{loc}}(f)g| &\le C\|g\|_{C^{2}},\\
			|D^{2}H_{\mathrm{loc}}(f)[g, k]| &\le C\|g\|_{C^{2}}\|k\|_{C^{2}}, \qquad
			|DN(f)g| \le C\|f\|_{C^{2}}\|g\|_{C^{2}}.
		\end{align*}
		Scaling a chart by $d$ contributes $d^{-s}$. We use the reflection
		symmetry only for horizontal variations that are odd in the vertical
		offset. On an even reference chart, reflection then interchanges the two
		signs of the variation and fixes the target, so its first variation vanishes.
		
		The outward normal of $C^c\times\R$ points into $C$.
		For an outward speed $h$ compactly supported away from the axis,
		the area within horizontal radius $\epsilon$ per unit height is
		$|\Lambda|\epsilon^6/6$ and shells of radius $T$ have area $O(T^7)$.
		The cylinder case of Proposition~\ref{prop:4-variation} thus gives
		$-2J_{\mathcal C}h(P)$ for the derivative at a moving target.
		The tail estimates below justify removing the cutoffs.
		
		For $S=\partial E$ a cap or a cone and at each regular target,
		\textbf{Lemma~\ref{lem:6-product}} gives
		\begin{equation} \label{eqn:12-4}
			J_{S \times \R}f = c_{v}J_{S} f, \qquad
			H_{s}[E \times \R] = c_{v}H_{s}[E], \qquad
			c_{v} = \int_{\R}(1 + t^{2})^{-(8 + s)/2} \, dt .
		\end{equation}
		Here\nobreakspace \begin{math} f \end{math} is independent of~height and
		is\nobreakspace \begin{math} C^{2} \end{math} near~the target, with absolutely convergent tails.
		In\nobreakspace particular, \begin{math} J_{\Sigma} h_{\ell} = 0 \end{math} by
		\textbf{Proposition~\ref{prop:9-1}}. It follows that the product of~each frozen stationary
		cap with\nobreakspace \begin{math} \R \end{math} is stationary.
		
		Near~the axis the~radial integrand of~the frozen model is bounded in absolute value by
		\begin{math} C_{z} y^{5 - \mu}(1 + \lvert \log y \rvert ) \, dy \end{math}. For~the tails,
		consider a~cylinder of~radius and height\nobreakspace \begin{math} T \end{math} centered at the\nobreakspace origin.
		We have \begin{math} \lambda^{p} = O_{L}(T) \end{math} in~the cylinder
		and\nobreakspace \begin{math} \lvert R^{*} \rvert \lesssim y \end{math} on~the support
		\begin{math} y \ge 2M \lambda \end{math} of~the correction. Over~this part of~the cylinder
		the~moving logarithmic height and\nobreakspace \begin{math} R^{*} \end{math} have absolute integrals
		bounded by\nobreakspace \begin{math} O_{L}(T^{8 - \mu}) \end{math} and\nobreakspace \begin{math} O(T^{8}) \end{math},
		respectively. Both~bounds are summable over dyadic shells against
		\begin{math} T^{-8 - s} \end{math}. Together with~the assumed integrability
		of\nobreakspace \begin{math} h_{c} \end{math}, these~estimates justify the~cutoff limit in~the linear
		integrals. On~the actual core we always integrate with respect to~volume. At horizontal
		separation \begin{math} d \end{math} the substitution \begin{math} t = dv \end{math} gives
		\begin{equation}\label{eqn:12-5}
			\int_\R |t|^j(d^2+t^2)^{-(8+s+i)/2}\,dt
			= d^{j-7-s-i}\,\mathrm B\!\left(\frac{j+1}{2},\frac{7+s+i-j}{2}\right)
		\end{equation}
		for $i\in\{0,1\}$ and $j\in\{0,2\}$. Here the beta integral follows by
		putting $v^2=x$ on $v>0$ and using symmetry.
		
		\emph{Estimates common to the three regions.}
		At the endpoint the paired modes are
		$w,w\log r$, and we track the powers of the radial and vertical scales separately.
		
		On~the ends put\nobreakspace \begin{math} \sigma = z + t \end{math} and
		\begin{math} \lambda_{\sigma} = \lambda(\sigma) \end{math}.
		Write\nobreakspace \begin{math} y = \lvert Y \rvert \end{math} for~the source radius
		on\nobreakspace \begin{math} \Sigma \end{math}. Whenever\nobreakspace \begin{math} \lvert t \rvert \le Z/2 \end{math}
		and\nobreakspace \begin{math} Z \end{math} is sufficiently large,
		\begin{math} \lambda_{\sigma} \asymp \lambda \end{math}.
		If $M\lambda_\sigma\le y\le cZ/4$, the estimate for $D$ and
		$Z^{-\kappa}(Z/\lambda_\sigma)^2=o(1)$ give
		$|D(y,\sigma)|\lesssim_L y^{2-\mu}/Z$. In the core this absorption need
		not hold, so we integrate both errors. With $D_\sigma=4M\lambda_\sigma$,
		\begin{align*}
			\int_0^{D_\sigma}|D(y,\sigma)|y^5\,dy
			&\lesssim_L\lambda^p\left(
			\frac{D_\sigma^{8-\mu}}{(8-\mu)Z^2}
			+\frac{D_\sigma^{6-\mu}}{(6-\mu)Z^\kappa}\right)\\
			&\lesssim_L\lambda^9/Z^2+\lambda^7/Z^\kappa
			\lesssim_L\lambda^{7-2\mu},
		\end{align*}
		because $9-2p=7-2\mu$ and $\kappa p>2\mu$. Also
		\[
		\int_0^{D_\sigma}|h_\ell(y,\sigma)|y^5\,dy
		=\lambda_\sigma^7\int_0^{4M}|m_j(u)|u^5\,du
		\lesssim_M\lambda_\sigma^7
		\]
		since $\mu<6$. Thus both the volume of a cap core and the absolute
		integrals of~its formal heights are \begin{math} O_{L}(\lambda_{\sigma}^{7}) \end{math}.
		For bounded heights, we use the~assumed uniform bounds for~the radial integrals.
		Consequently the~signed volume relative to\nobreakspace \begin{math} C^{c} \end{math} on~each
		bounded-height core and~the absolute integral of~its formal height are~both uniformly
		bounded. The~compact graph filling below changes large-target curvatures
		by\nobreakspace \begin{math} O(|X|^{-8 - s}) \end{math} since~its phase change has bounded volume and
		distance\nobreakspace \begin{math} \gtrsim \lvert X \rvert \end{math} from~the target.
		
		For\nobreakspace \begin{math} v \ge 1 \end{math} with
		\begin{math} 2 + \lvert \sigma \rvert \lesssim v \end{math} and separation
		\begin{math} \gtrsim v + y \end{math}, the~smooth strip height
		and\nobreakspace \begin{math} R^{*} \end{math} are bounded by
		\begin{math} O_{L}(vy^{-\mu} + y^{1 - \mu}) \end{math} and
		\begin{math} O_{L}(v^{2}y^{-2 \mu - 1 + e}) \end{math}, respectively, by~the two~bounds
		for\nobreakspace \begin{math} h_{c} \end{math} and~the cap expansion. These~bounds apply to~the frozen
		slice too when $Z\lesssim v$. For $a<6<a+b$, put
		\[
		I_v(a,b)=\int_0^\infty y^{5-a}(v+y)^{-b}\,dy
		=v^{6-a-b}\mathrm B(6-a,b-6+a)
		\]
		by $y=vx$. The bounds at fixed $t$, up to logarithms, are
		\[
		\begin{array}{c|c|c|c}
			\textnormal{linear strip, kernel derivative }i = 0, 1 &
			\textnormal{quadratic strip} &R^{*} &\textnormal{core}\\ \hline
			v^{-1 - \mu - s - i} &v^{-1 - 2 \mu - s} &v^{-1 - 2 \mu - s + e} &v^{7/p - 8 - s}.
		\end{array}
		\]
		For this computation put
		\[
		T_i(a)=I_v(a,8+s+i)
		=v^{-2-s-i-a}\mathrm B(6-a,2+s+i+a).
		\]
		On a normal strip the derivative of the area factor is $O(y^{-1})$.
		The derivative of the separated kernel costs a factor $O((v+y)^{-1})$,
		which is at most $O(y^{-1})$. Thus the first three columns follow from
		\begin{equation*}
			vT_{i}(\mu) + T_{i}(\mu - 1), \qquad
			v^{2}T_{0}(2 \mu + 1) + T_{0}(2 \mu - 1), \qquad
			v^{2}T_{0}(2 \mu + 1 - e).
		\end{equation*}
		The~last bound follows from
		\begin{math} \lambda_{\sigma}^{7}\lesssim_{L} v^{7/p} \end{math} and~the core estimates.
		The~largest radial exponent\nobreakspace \begin{math} a \end{math} in~that calculation
		is\nobreakspace \begin{math} 2 \mu + 1 = 6 - s < 6 \end{math}. After the substitution
		\begin{math} y = vx \end{math} in\nobreakspace \begin{math} I_{v}(a, b) \end{math}, the~logarithms
		of\nobreakspace \begin{math} x \end{math} are integrable at both\nobreakspace endpoints
		since\nobreakspace \begin{math} a < 6 < a + b \end{math}. All four powers are strictly below
		\begin{math} -1 \end{math}, so integration in\nobreakspace \begin{math} v \end{math}
		from\nobreakspace \begin{math} V \end{math} to\nobreakspace infinity, or over \begin{math} O(V) \end{math} offsets
		at\nobreakspace \begin{math} v = V \end{math}, introduces one~additional power
		of\nobreakspace \begin{math} V \end{math}, up\nobreakspace to logarithmic factors.
		
		Let \begin{math} c_{*} = \min (c/16, 1/64) \end{math}.
		For\nobreakspace \begin{math} r \le c_{*}Z \end{math}, we apply the~above estimates
		with\nobreakspace \begin{math} v = \lvert t \rvert \end{math}
		when\nobreakspace \begin{math} \lvert t \rvert \ge Z/2 \end{math} and with\nobreakspace \begin{math} v = Z \end{math}
		when\nobreakspace \begin{math} \lvert t \rvert \le Z/2 \end{math}, \begin{math} y \ge cZ/4 \end{math}.
		In~the latter case\nobreakspace \begin{math} y \ge 4r \end{math}, and in~the former the~vertical
		separation suffices for\nobreakspace \begin{math} y\lesssim \lvert t \rvert \end{math}. We refer
		to~these as~the far sources. For~the other separated sources, the~cutoff complementary
		to~the local\nobreakspace chart ensures separation
		\begin{math} \gtrsim r + y + \lvert t \rvert \end{math}. On bounded cap charts we
		take\nobreakspace \begin{math} r \asymp \lambda \end{math} in~these distance bounds.
		
		\emph{Cap charts, \begin{math} r/\lambda \end{math} bounded.} Freeze the~stationary cap at
		height\nobreakspace \begin{math} z \end{math} and put \begin{math} \varepsilon = \lambda/Z \end{math},
		\begin{math} \tau = t/\lambda \end{math} and
		\begin{math} A(w) = \lambda(z + \lambda w)/\lambda \end{math}. In~the range
		\begin{math} \lvert w \rvert \le \lvert \tau \rvert \end{math}
		and\nobreakspace \begin{math} \lvert t \rvert \le Z/2 \end{math} we have
		\begin{math} \lvert \partial_{w}^{k} A \rvert \lesssim \varepsilon^{k} \end{math}
		for\nobreakspace \begin{math} 0 \le k \le 2 \end{math}. In a~local~chart the
		linear\nobreakspace term\nobreakspace \begin{math} A'(0) \tau Y \end{math} in~the displacement of a~cap
		point\nobreakspace \begin{math} Y \end{math} is odd. The~rest of~the displacement, including
		\begin{math} \chi D/\lambda \end{math}, is \begin{math} O_{L}(\varepsilon^{2}) \end{math}
		in\nobreakspace \begin{math} C^{2} \end{math}. Reflection cancels the first\nobreakspace variation in~the odd
		direction, so Taylor's formula gives an~error of
		\begin{math} O_{L}(\lambda^{-s} \varepsilon^{2}) \end{math}. In~the remaining integral
		the~shift of~the target gives the~same~bound. The~shift is
		\begin{math} O_{L}(\lambda \varepsilon^{2}) \end{math} and~the integrated kernel gradient
		is \begin{math} O(\lambda^{-1 - s}) \end{math}.
		
		For the separated cap sources decompose the signed volume relative to
		$C^c$ into the end strip with weight $\chi(y/\lambda_\sigma)$ and its
		complement. The latter is supported in a ball of radius $C_M\lambda_\sigma$.
		This decomposition is made at each source height $\sigma$ before pairing
		the two offsets. In the scaled coordinate $\xi=y/\lambda$, set
		$f(w)=A(w)h_j(\xi/A(w))$ on the end. There
		\begin{equation*}
			\lvert \partial_{w}^{k}[A(w)h_{j}(\xi/A(w))] \rvert 
			\lesssim \varepsilon^{k} \xi^{-\mu}(1 + \log (2 + \xi)), \qquad 0 \le k \le 2 .
		\end{equation*}
		The first two derivatives of $\chi(\xi/A(w))$ are $O(\varepsilon)$ and
		$O(\varepsilon^2)$, respectively, since $\xi/A(w)$ stays bounded on their
		support. At fixed $\tau$ write $K_\tau$ for the separated kernel in cap
		units and $J_\xi$ for the normal Jacobian. For each cone direction consider
		\[
		F_t(w)=\chi(\xi/A(w))\int_0^{f(w)}
		K_\tau(Y+v\nu_\Sigma)J_\xi(v)\,dv,\qquad |Y|=\xi .
		\]
		The expression is set equal to zero where the cutoff vanishes.
		On the strip, with $d=1+\xi+|\tau|$, we have
		$|K_\tau|+d|\nabla K_\tau|\le C d^{-8-s}$ and
		$|J_\xi|+\xi |J_\xi'|\le C$. Differentiating twice in $w$ thus gives
		\[
		|F_t''(w)|\le C\varepsilon^2
		\xi^{-\mu}(1+\log(2+\xi))^2(1+\xi+|\tau|)^{-8-s}.
		\]
		Indeed the term quadratic in $f'$ gains a factor $O(\xi^{-1})$, and
		$\xi\ge1$ on the support by the choice of $M$. The same kernel occurs at
		$\pm\tau$. Hence $|F_t(\tau)+F_t(-\tau)-2F_t(0)|$ is bounded by
		$\tau^2\sup_{|w|\le|\tau|}|F_t''(w)|$. By \eqref{eqn:12-5} the integrated
		bound is at most
		\[
		C\lambda^{-s}\varepsilon^2
		\int_1^\infty \xi^{5-\mu}(1+\log(2+\xi))^2 (1+\xi)^{-5-s}\,d\xi
		\lesssim \lambda^{-s}\varepsilon^2 ,
		\]
		since $\mu+s>1$. The fixed cutoff $y\le cZ/4$ has no $w$ derivative.
		On the core the complementary signed measure is a dilation of a fixed
		finite signed measure $T$ with bounded support in cap units. Writing $K_t$
		now for the separated kernel in the original units, the contribution is
		\[
		\lambda_\sigma^7\int K_t(\lambda_\sigma Y)\,dT(Y).
		\]
		In fact the volume scales by $\lambda_\sigma^7$ and the cutoff argument
		$y/\lambda_\sigma$ is unchanged under this rescaling. The same formula
		holds for a formal height with the complementary cutoff, since the height
		scales by $\lambda_\sigma$ and the cone area by $\lambda_\sigma^6$.
		For $|t|\le Z/2$ the entire core has $y\le cZ/4$ when $Z$ is large.
		To pair the offsets we keep $t$ fixed in $K_t$ and vary only
		\begin{math} \sigma \end{math} over
		\begin{math} [z - \lvert t \rvert , z + \lvert t \rvert ] \end{math}. Writing
		\begin{math} \mathcal{D} = X \cdot \nabla_{X} \end{math}, we find that the
		second\nobreakspace derivative in\nobreakspace \begin{math} \sigma \end{math} acts
		on\nobreakspace \begin{math} K_{t}(X) \end{math} at \begin{math} X = \lambda_{\sigma} Y \end{math} by
		\begin{equation*}
			(\lambda_{\sigma}'/\lambda_{\sigma})'(7 + \mathcal{D})
			+(\lambda_{\sigma}'/\lambda_{\sigma})^{2}(7 + \mathcal{D})^{2}
		\end{equation*}
		inside the~integral with prefactor \begin{math} \lambda_{\sigma}^{7} \end{math}. Each
		coefficient is\nobreakspace \begin{math} O(Z^{-2}) \end{math}. On~the core,
		\begin{math} \lvert X \rvert \lesssim \lambda\lesssim r \end{math}, and~the separated
		kernel vanishes at distances less\nobreakspace than a~fixed fraction of\nobreakspace \begin{math} r \end{math}
		from~the target. Including the coefficients, we can therefore bound each~kernel by
		\begin{math} C Z^{-2}(r + \lvert t \rvert )^{-8 - s} \end{math}. Since~the cutoff is even
		in\nobreakspace \begin{math} t \end{math}, the~opposite offsets pair to~give the~estimate below, also
		needed for \begin{math} r \ge M_{1} \lambda \end{math}.
		\begin{equation*}
			C \lambda^{7} Z^{-2} \int_{\R} t^{2}(r + \lvert t \rvert )^{-8 - s} \, dt
			\lesssim_{L} r^{-2 \mu - s}(\lambda/r)^{5 - 2 \mu}.
		\end{equation*}
		Here
		\begin{math} \int_{\R} t^{2}(r + \lvert t \rvert )^{-8 - s} \, dt = C_{s} r^{-5 - s} \end{math}
		and \begin{math} \lambda^{7} Z^{-2}\lesssim_{L} \lambda^{5 - 2 \mu} \end{math},
		with\nobreakspace \begin{math} 5 - 2 \mu = s > 0 \end{math}. Finally, away from~the far sources, the
		contribution from~the correction \begin{math} \chi D \end{math} is bounded by
		\begin{math} C_{L} Z^{-1} \int_{c_{M} \lambda}^{\infty} y^{-\mu - s} \, dy\lesssim_{L} \lambda^{-2 \mu - s} \end{math}
		by~the zeroth moment estimate. For~the far sources, the~linear and core estimates yield
		a~bound of
		\begin{math} O_{L}(Z^{-\mu - s} + Z^{7/p - 7 - s}) = O_{L}(\lambda^{-2 \mu - s}) \end{math}
		since\nobreakspace \begin{math} p(\mu + s) > 2 \mu + s \end{math}
		and\nobreakspace \begin{math} 7/p - 7 < -2 \mu \end{math}. This~proves the~cap estimate.
		
		\emph{Frozen cap, \begin{math} M_{1} \lambda \le r \le c_{*}Z \end{math}.}
		Take\nobreakspace \begin{math} M_{1} > 8M \end{math} large\nobreakspace enough that the target chart misses the~cores
		whenever\nobreakspace \begin{math} \lvert t \rvert \le Z/2 \end{math}. The~scales are comparable
		for~these offsets. Assign the~formal height\nobreakspace \begin{math} h_{c} + R^{*} \end{math} to~the
		actual phase and \begin{math} h_{\ell} + R^{*}(\cdot, z) \end{math} to~the frozen phase.
		Since\nobreakspace \begin{math} r \ge 4M \lambda \end{math} at~the target, the~formal heights there
		are~the actual displacements. The~frozen product has zero curvature. Together with
		\begin{math} J_{\mathcal{C}}h_{c} = 0 \end{math} and
		\begin{math} J_{\Sigma} h_{\ell}(\cdot, z) = 0 \end{math}, this~gives the~following
		difference of~the full linear terms.
		\begin{equation*}
			-2(J_{\mathcal{C}} - c_{v}J_{\Sigma})R^{*}
			= -\int_{\Sigma} \int_{\R}
			\frac{R^{*}(y, z + t) + R^{*}(y, z - t) - 2R^{*}(y, z)}
			{(|X - Y|^{2} + t^{2})^{(8 + s)/2}} \, dt \, dS(Y).
		\end{equation*}
		The~evaluation terms drop out because the~normals do not depend on~height. The~preceding
		bounds give absolute convergence at\nobreakspace infinity. Local integrability of~the paired integrand
		follows from~the second\nobreakspace moment estimate below.
		For\nobreakspace \begin{math} \lvert t \rvert \le Z/2 \end{math} the~centered second difference
		of\nobreakspace \begin{math} R^{*} \end{math} is
		\begin{math} O_{L}(t^{2}Z^{-2} \lambda^{2p - e}y^{-2 \mu - 1 + e}) \end{math}. Using
		\begin{math} Z^{-2} \lambda^{2p - e}\lesssim_{L} 1 \end{math} in~the second\nobreakspace moment
		estimate, we bound the contribution of~these offsets to~the linear\nobreakspace term by
		\begin{equation*}
			C_{L} \int_{\Sigma} y^{-2 \mu - 1 + e}|X - Y|^{-5 - s} \, dS(Y)\lesssim_{L} r^{-2 \mu - s + e}.
		\end{equation*}
		At the\nobreakspace origin and at\nobreakspace \begin{math} X \end{math} the~radial exponents
		are\nobreakspace \begin{math} 4 - 2 \mu + e > -1 \end{math} and\nobreakspace \begin{math} -s > -1 \end{math},
		respectively. When\nobreakspace \begin{math} y > 2r \end{math} the
		bound\nobreakspace \begin{math} \lvert X - Y \rvert \ge y/2 \end{math} gives a~radial density at\nobreakspace most
		\begin{math} C y^{-1 - 2 \mu - s + e} \end{math}, integrable because
		\begin{math} 2 \mu + s = 5 > e \end{math}.
		
		For~the local nonlinear term set
		\begin{math} \Theta = (\lambda/r)^{p}(1 + \log (r/\lambda)) \end{math}
		and\nobreakspace \begin{math} \eta = r/Z \end{math}. The~bounds for\nobreakspace \begin{math} h/r \end{math} extend
		to~the scaled \begin{math} C^{2} \end{math} norm
		since\nobreakspace \begin{math} r \le c_{*}Z \end{math}. On~the unit chart given by
		\begin{math} B(x, v) = h_{\mathrm{cap}}(rx, z + rv)/r \end{math},
		\begin{math} x \asymp 1 \end{math}, \begin{math} \lvert v \rvert \le 1 \end{math}, we have
		\begin{math} \lvert \partial_{x}^{i} \partial_{v}^{k} B \rvert \lesssim \Theta \eta^{k} \end{math}
		for\nobreakspace \begin{math} i + k \le 4 \end{math}. Taylor\nobreakspace expansion
		of\nobreakspace \begin{math} B - B(x, 0) \end{math} gives an odd\nobreakspace part of\nobreakspace \begin{math} C^{2} \end{math}
		norm\nobreakspace \begin{math} O(\Theta \eta) \end{math}. The even\nobreakspace part and\nobreakspace \begin{math} D/r \end{math}
		are both $O_L(\Theta\eta^2)$ in $C^2$. More explicitly, the even part is
		$(B(x,v)+B(x,-v)-2B(x,0))/2$. The estimate for zero vertical derivatives follows by
		integrating $\partial_v^2 B$ twice, for one derivative by integrating it
		once, and for two derivatives directly. In all three cases two derivatives
		in $x$ suffice. Write the total increment as $A_o+A_e$, with $A_o$ the
		odd part of $B$ and $A_e$ the remaining terms, including $D/r$.
		Since $DN(B(x,0))A_o=0$ by reflection, Taylor's formula gives
		\begin{align*}
			r^{-s}|N(B(x,0)+A_o+A_e)-N(B(x,0))|
			&\lesssim r^{-s}\bigl(\Theta\|A_e\|_{C^2}
			+\|A_o+A_e\|_{C^2}^2\bigr)\\
			&\lesssim_L r^{-s}\Theta^2\eta^2
			\lesssim_L r^{-2\mu-s}.
		\end{align*}
		The last step uses $\lambda^{2p}/Z^2=(\lambda^p/Z)^2\lesssim_L1$.
		
		For the separated nonlinear terms take
		$K_a(Q)=(1-\chi_0(Q))|Q-P-a\nu_{\mathcal C}(P)|^{-8-s}$
		with\nobreakspace \begin{math} \chi_{0} \end{math} fixed about the~cone footpoint
		\begin{math} P \end{math}, even in~the height offset and equal to\nobreakspace one on a~ball of~radius
		comparable to\nobreakspace \begin{math} r \end{math} containing both~targets. With~this kernel,
		\begin{math} E_{0} = C^{c} \times \R \end{math},
		\begin{math} A(a) = \int (1 - 2\chi_{E_{0}})K_{a} \end{math} and
		\begin{math} d \mathfrak{m} = (\chi_{E} - \chi_{E_{0}}) \, dY \end{math}, the~remainder
		for~formal height\nobreakspace \begin{math} h \end{math} is
		\begin{equation*}
			A(a) - A(0) - aA'(0) - 2 \left(\langle \mathfrak{m}, K_{a} \rangle - \int_{\mathcal{C}}hK_{0} \, dS \right).
		\end{equation*}
		We write \begin{math} b = h_{\mathrm{cap}}(y, \sigma) \end{math},
		\begin{math} \chi_{\sigma} = \chi(y/\lambda_{\sigma}) \end{math},
		\begin{math} a = h_{\mathrm{cap}}(r, z) \end{math}
		and\nobreakspace \begin{math} \Delta = D(r, z) \end{math}. For~the moving phase the~target
		is\nobreakspace \begin{math} a + \Delta \end{math}. Since
		\begin{math} \lvert a \rvert + \lvert \Delta \rvert \lesssim_{L} Zr^{-\mu} \end{math} and
		\begin{math} \lvert \Delta \rvert \lesssim_{L} r^{2 - \mu}/Z \end{math}, the~pure target
		difference and~the shift in~the signed integral outside the~far sources are bounded by
		\begin{equation*}
			C_{L}|\Delta |\left[(|a|+|\Delta |)r^{-2 - s} + \lambda^{7}r^{-8 - s} + ZI_{r}(\mu, 8 + s) \right]
			\lesssim_{L} r^{-2 \mu - s}.
		\end{equation*}
		Here \begin{math} \lvert A'' \rvert \lesssim r^{-2 - s} \end{math}, and~the other two\nobreakspace terms
		use the~integrated kernel gradient on~the core and~the strip. In\nobreakspace fact
		\begin{math} I_{r}(\mu, 8 + s) = C r^{-2 - \mu - s} \end{math} and
		\begin{equation*}
			\lvert \Delta \rvert \lambda^{7}r^{-8 - s}
			\lesssim_{L} r^{-2 \mu - s}(\lambda/r)^{6 - \mu}
			\lesssim_{L} r^{-2 \mu - s}.
		\end{equation*}
		
		Fix the target at $a$. For convenience extend $b$ smoothly below the
		support of $\chi_\sigma$ by multiplying the end formula by a cutoff of
		$y/\lambda_\sigma$ equal to one above $2M$ and zero below $M$.
		The extension does not change any strip integral below. We
		evaluate \begin{math} K_{a} \end{math} and\nobreakspace \begin{math} K_{0} \end{math} at~the fixed
		height offset \begin{math} t \end{math} and suppress this~argument. Write
		\begin{math} S_{a}(f) = E_{a}(f) + fK_{0}(Y) \end{math}, where
		\begin{equation*}
			E_{a}(f) = \int_{0}^{f} \bigl[K_{a}(Y + v \nu_{\Sigma})\det(I + vD_{\Sigma} \nu_{\Sigma}) - K_{0}(Y) \bigr] \, dv .
		\end{equation*}
		Let\nobreakspace \begin{math} m^{0}_{\sigma} \end{math} denote the~signed volume difference between
		the~genuine cap at height\nobreakspace \begin{math} \sigma \end{math} and~the reference phase.
		The~joined slice differs from~the cap by~the strip from\nobreakspace \begin{math} b \end{math}
		to\nobreakspace \begin{math} b + \chi_{\sigma} D \end{math}. Since
		\begin{math} h_{c} + R^{*} = (1 - \chi_{\sigma})h_{\ell} + \chi_{\sigma} b + D \end{math},
		the contribution to~the expression in parentheses in~the remote remainder is
		\begin{align*}
			&\langle m^{0}_{\sigma}, K_{a} \rangle
			-\int_{\Sigma} [\chi_{\sigma} S_{a}(b) + (1 - \chi_{\sigma})h_{\ell} K_{0}] \, dS\\
			& \quad +\int_{\Sigma} \bigl[\chi_{\sigma} E_{a}(b)
			+E_{a}(b + \chi_{\sigma} D) - E_{a}(b) - (1 - \chi_{\sigma})D K_{0} \bigr] \, dS .
		\end{align*}
		We restrict every~term to~the near range \begin{math} y \le cZ/4 \end{math} at~fixed offset
		\begin{math} t \end{math}, where\nobreakspace \begin{math} y \end{math} in~the volume integral denotes
		the~meridian footpoint radius. Thus along~each normal segment the~volume and cone integrals
		have the\nobreakspace same endpoints. The~identical outer strips cancel in~the first\nobreakspace line, leaving only
		the core contribution, including the formal measure
		$(1-\chi_\sigma)h_\ell\,dS$. Both have the exact scaling used above, and
		their supports lie entirely in the near range. The same paired bound
		therefore applies. For the unpaired term involving $(1-\chi_\sigma)D$,
		the core integral estimate and the zeroth moment give
		\[
		O_L(\lambda^{7-2\mu}r^{-7-s})
		=O_L\bigl(r^{-2\mu-s}(\lambda/r)^{7-2\mu}\bigr)
		=O_L(r^{-2\mu-s}) .
		\]
		In the frozen slice $D=0$, so the two strip terms reduce to
		$\chi_zE_a(h_{\rm cap}(y,z))$.
		In \begin{math} \chi_{\sigma} E_{a}(b) \end{math} we subtract the~value
		at\nobreakspace \begin{math} \sigma = z \end{math} and pair the~opposite offsets. On~the support of~the
		cutoff we have
		\begin{math} \lvert \partial_{\sigma}^{j} b \rvert \lesssim_{L} Z^{1 - j}y^{-\mu} \end{math}
		and
		\begin{math} \lvert \partial_{\sigma}^{j}\chi_{\sigma} \rvert \lesssim Z^{-j} \end{math}
		for\nobreakspace \begin{math} 0 \le j \le 2 \end{math}.
		With\nobreakspace \begin{math} d = r + y + \lvert t \rvert \end{math}, the~bounds
		\begin{math} \lvert E_{a}'(0) \rvert \lesssim \lvert a \rvert d^{-9 - s} \end{math} and
		\begin{math} \lvert E_{a}'' \rvert \lesssim y^{-1}d^{-8 - s} \end{math} follow from
		\begin{math} \lvert K_{a} - K_{0} \rvert \lesssim \lvert a \rvert d^{-9 - s} \end{math},
		\begin{math} \lvert \partial_{\nu} K_{a} \rvert \lesssim d^{-9 - s} \end{math} and~the
		derivative bound\nobreakspace \begin{math} C/y \end{math} for~the normal Jacobian. Indeed on~the support
		of~the remote cutoff or~its derivatives the~distance is at\nobreakspace least a~fixed multiple
		of\nobreakspace \begin{math} r \end{math}, and for\nobreakspace \begin{math} y \gg r \end{math} the~strip has
		width\nobreakspace \begin{math} o_{M}(1)y \end{math}, uniformly as\nobreakspace \begin{math} M \end{math} increases
		and~the end threshold is enlarged. Derivatives of~the cutoff contribute a~factor
		of\nobreakspace order\nobreakspace \begin{math} O(r^{-1}) \end{math} only where\nobreakspace \begin{math} d \asymp r \end{math}.
		Set $B=Zy^{-\mu}$ and $D_0=y^{2-\mu}/Z\lesssim B$.
		At fixed $t$ differentiation gives
		\[
		\partial_\sigma^2(\chi_\sigma E_a(b))
		=\chi_\sigma''E_a(b)+2\chi_\sigma'E_a'(b)b'
		+\chi_\sigma\bigl(E_a''(b)(b')^2+E_a'(b)b''\bigr),
		\]
		where the primes on $b$ and $\chi_\sigma$ denote $\sigma$ derivatives.
		For $|v|\lesssim_L B$ in the strip,
		$|E_a'(v)|\lesssim_L |a|d^{-9-s}+B y^{-1}d^{-8-s}$.
		Using $E_a(0)=0$ and $|\chi_\sigma D|\lesssim_L D_0$ now yields
		\begin{align*}
			|\partial_{\sigma}^{2}(\chi_{\sigma} E_{a}(b))|
			&\lesssim_{L} Z^{-2} B \bigl(|a|d^{-9 - s} + B y^{-1}d^{-8 - s} \bigr),\\
			|E_{a}(b + \chi_{\sigma} D) - E_{a}(b)|
			&\lesssim_{L} D_{0} \bigl(|a|d^{-9 - s} + B y^{-1}d^{-8 - s} \bigr).
		\end{align*}
		In~the first\nobreakspace bound we hold \begin{math} K_{a} \end{math} fixed at~offset
		\begin{math} t \end{math}. The~kernel is the\nobreakspace same for both\nobreakspace signs of~the offset. The~paired
		increment is bounded by\nobreakspace \begin{math} t^{2} \end{math} times the~supremum of~the first\nobreakspace bound
		over \begin{math} [z - \lvert t \rvert , z + \lvert t \rvert ] \end{math}. We use the
		second\nobreakspace moment to integrate the first\nobreakspace bound and~the zeroth moment to integrate the~second.
		Since \begin{math} \lvert a \rvert \lesssim_{L} Zr^{-\mu} \end{math}, we obtain,
		respectively, the~following estimates up\nobreakspace to logarithmic factors.
		\begin{align*}
			r^{-\mu} I_{r}(\mu, 6 + s) + I_{r}(2 \mu + 1, 5 + s) &\lesssim r^{-2 \mu - s},\\
			r^{-\mu} I_{r}(\mu - 2, 8 + s) + I_{r}(2 \mu - 1, 7 + s) &\lesssim r^{-2 \mu - s}.
		\end{align*}
		In~each integral\nobreakspace \begin{math} a' < 6 < a' + b' \end{math} for~the arguments
		\begin{math} (a', b') \end{math}, since\nobreakspace \begin{math} 2 \mu + 1 = 6 - s \end{math}
		and\nobreakspace \begin{math} \mu > 2 \end{math}. For~the far sources, we use the~quadratic,
		\begin{math} R^{*} \end{math} and core bounds and multiply the differentiated linear bound
		by\nobreakspace \begin{math} O_{L}(Zr^{-\mu}) \end{math}. Including the~remaining linear difference
		in\nobreakspace \begin{math} R^{*} \end{math}, we obtain
		\begin{equation*}
			O_{L} \bigl(Z^{-2 \mu - s + e} + Z^{7/p - 7 - s} + r^{-\mu}Z^{-\mu - s} \bigr).
		\end{equation*}
		
		\emph{Central region, \begin{math} \lvert z \rvert \le r/c_{*} \end{math}.} In~the unit
		coordinates of~the local\nobreakspace chart, we have
		\begin{math} \|h_{c}/r\|_{C^{2}}\lesssim_{L} r^{-\mu} \end{math}. At
		each\nobreakspace point\nobreakspace \begin{math} (r', z') \end{math} of~the chart,
		\begin{math} r' \asymp r \end{math} and
		\begin{math} 2 \le Z' = 2 + \lvert z' \rvert \lesssim r \end{math}. On~the ends, since
		\begin{math} \lambda(z')^{p}\lesssim_{L} Z' \end{math},
		for\nobreakspace \begin{math} i + j \le 2 \end{math} we have
		\begin{equation*}
			r^{i + j - 1} \lvert (\partial_{r}^{i} \partial_{z}^{j}R^{*})(r', z') \rvert 
			\lesssim_{L} r^{-2p + e}(Z')^{2 - e/p}(r/Z')^{j}\lesssim_{L} r^{-2 \mu + e}.
		\end{equation*}
		For~the last\nobreakspace inequality we use
		\begin{math} r^{j}(Z')^{2 - j - e/p} \le r^{j}(Z')^{2 - j}\lesssim r^{2} \end{math}
		for\nobreakspace \begin{math} 0 \le j \le 2 \end{math}. On~the fixed transition intervals
		the~same~estimates follow from~the product\nobreakspace rule and~the bounded derivatives
		of\nobreakspace \begin{math} \lambda \end{math} and~the cutoff. In~the central
		interval\nobreakspace \begin{math} R^{*} = 0 \end{math}. Since
		\begin{math} J_{\mathcal{C}}h_{c} = 0 \end{math}, the two chart estimates bound both the
		local linear error and~the nonlinear remainder by
		\begin{math} O_{L}(r^{-2 \mu - s + e}) \end{math}.
		
		For~the separated sources use\nobreakspace \begin{math} v = r + \lvert t \rvert \end{math} in~the table.
		The~quadratic, \begin{math} R^{*} \end{math} and core bounds integrate to
		\begin{math} O_{L}(r^{-2 \mu - s + e} + r^{7/p - 7 - s}) \end{math}. Since
		\begin{math} \lvert a \rvert \lesssim_{L} r^{1 - \mu} \end{math} at~the target, we can
		bound the differentiated linear\nobreakspace term, the~pure target error and~the remaining evaluation
		term\nobreakspace \begin{math} A'(0)R^{*}(P) \end{math} together by
		\begin{equation*}
			C_{L} \left(|a|r^{-1 - \mu - s} + a^{2}r^{-2 - s} + r^{-1 - s}|R^{*}(P)| \right)
			\lesssim_{L} r^{-2 \mu - s + e}.
		\end{equation*}
		
		For clarity, in the cap region $r\asymp\lambda$ we have
		$\lambda^{-s}(\lambda/Z)^2\lesssim_L r^{-2\mu-s}$. In the intermediate
		region $\lambda\lesssim r\lesssim Z$ and the three far-source terms above
		are bounded by $O_L(r^{-2\mu-s+e})$ because $7/p-7<-2\mu$.
		The same bound holds in the central region. Since
		\[
		\frac{r^{-2\mu-s+e}}{\rho(r)}
		=r^{-(\mu-3/2-e)},\qquad \mu-3/2-e>1/4 ,
		\]
		and $\log Z\lesssim\log(2+r)$ for actual targets, all the curvature
		errors are $o(\rho(r))$.
		
		\emph{Transversality.} To establish transversality along exterior vertical lines, we first
		determine the~sign of~the normal speed on~the caps. The diffeomorphism
		\begin{math} (\ell, Q) \mapsto \ell Q \end{math} identifies \begin{math} S_{j} \end{math}
		by~radial projection with~the unit directions in~its chamber. Up\nobreakspace to exchanging the~factors,
		the~chamber is \begin{math} \{(x, y):\lvert y \rvert > c \lvert x \rvert \} \end{math}
		with\nobreakspace \begin{math} c > 0 \end{math}. Contracting \begin{math} x \end{math} to\nobreakspace zero and
		renormalizing retracts the~set of directions onto the~connected sphere
		\begin{math} \{(0, y):\lvert y \rvert = 1\} \end{math}.
		
		Orient \begin{math} \nu_{j} \end{math} toward increasing \begin{math} \tau \end{math}
		on~the end. The nonvanishing function\nobreakspace \begin{math} Q \cdot \nu_{j} \end{math} has sign
		\begin{math} j \end{math} there and hence sign \begin{math} j \end{math} on~all
		of\nobreakspace \begin{math} S_{j} \end{math} by connectedness.
		Since\nobreakspace \begin{math} \sgn \lambda' = j \end{math}, the~speed on each\nobreakspace compact cap chart
		satisfies
		\begin{equation*}
			V = \lambda'(z)Q \cdot \nu_{j} \ge c_{M} \lambda/Z
			\asymp_{M} |X|^{-\mu}(\log Z)^{1/\mu}.
		\end{equation*}
		In~the collar \begin{math} 2M \le u \le 4M \end{math}
		write\nobreakspace \begin{math} X = \lambda Q + e \end{math} at~fixed cap
		parameter\nobreakspace \begin{math} (u, \omega) \end{math}, with
		\begin{math} e = \chi(u)D(\lambda u, z) \nu_{\Sigma}(\omega) \end{math}. Set
		\begin{math} E_{Z} = (\log Z)^{a}[(\lambda/Z)^{2} + Z^{-\kappa}] = o(1) \end{math}.
		Combining the~collar bounds with
		\begin{math} \lvert \lambda' \rvert \lesssim \lambda/Z \end{math} gives
		\begin{equation*}
			\|e/\lambda\|_{C^{1}_{u, \omega}} \le C_{M} E_{Z}, \qquad
			|\partial_{z} e| \le C_{M} \bigl(|\partial_{z}D|+|u \lambda'\partial_{r}D|\bigr)
			\le C_{M}(\lambda/Z)E_{Z} .
		\end{equation*}
		Uniform nondegeneracy of~the scaled cap metric on~this fixed collar allows us to normalize
		the~wedge product of tangent vectors to~obtain
		\begin{math} \lvert \nu_{X} - \nu_{j} \rvert \le C_{M} E_{Z} \end{math}.
		Using\nobreakspace \begin{math} \lvert Q \rvert \le C_{M} \end{math} on~the collar gives
		\begin{equation*}
			|\partial_{z}X \cdot \nu_{X} - \lambda'Q \cdot \nu_{j}|
			\le |\partial_{z} e|+|\lambda'||Q| \, |\nu_{X} - \nu_{j}|
			\le C_{M}(\lambda/Z)E_{Z} = o(\lambda/Z).
		\end{equation*}
		On~the conic end, at fixed\nobreakspace \begin{math} r \end{math},
		\begin{equation*}
			\partial_{z} h_{\mathrm{cap}} = j \lambda' u^{-\mu}
			[p(A_{j} + B_{j} \log u) - B_{j}] + O(\lvert \lambda' \rvert u^{-2 \mu - 1 + e}) .
		\end{equation*}
		We choose\nobreakspace \begin{math} M \end{math} sufficiently large.
		For\nobreakspace \begin{math} Z > 2r \log^{K} (2 + r) \end{math}, this~derivative is
		\begin{math} \gtrsim(\lambda^{p}/Z)r^{-\mu}(1 + \log u) \end{math} and~the derivative
		of\nobreakspace \begin{math} \chi D \end{math} is bounded by
		\begin{equation*}
			C(\lambda^{p}/Z)r^{-\mu}(\log Z)^{a}[(r/Z)^{2} + Z^{-\kappa}]
			= o((\lambda^{p}/Z)r^{-\mu})
		\end{equation*}
		since\nobreakspace \begin{math} 2K > a \end{math}. In~the complementary region
		\begin{math} \lambda^{p} = O_{L}(r) \end{math}, so \begin{math} r \ge 4M \lambda \end{math}
		and
		\begin{equation*}
			\partial_{z} h = \partial_{z} h_{c} + O_{L}(r^{-2 \mu + e})
			\gtrsim r^{-\mu} \log^{-a_{1}} (2 + r).
		\end{equation*}
		Indeed
		\begin{math} \lvert \partial_{z}R^{*} \rvert \lesssim \lambda^{2p - e}r^{-2 \mu - 1 + e}/Z \end{math}
		on~the ends, with bounded cutoff derivatives on~the fixed transitions.
		
		\emph{Chart and area bounds.} The~following estimates concern \begin{math} h/r \end{math}
		and~its first three derivatives at scale\nobreakspace \begin{math} r \end{math}.
		For\nobreakspace \begin{math} Z\lesssim r \end{math}, differentiating \begin{math} R^{*}/r \end{math}
		once in~the vertical direction introduces a~factor of at\nobreakspace most
		\begin{math} O(1 + r/Z) \end{math}, including the~cutoffs at bounded heights.
		For\nobreakspace \begin{math} r\lesssim Z \end{math}, the~factors introduced by~scaled differentiation
		are bounded. We then have
		\[
		\begin{array}{c|l}
			Z\lesssim r & O_{L}(r^{-\mu}) +
			O_{L} \bigl(Z^{2 - e/p}r^{-2 \mu - 2 + e}(1 + r/Z)^{3}\bigr)\\
			r\lesssim Z\lesssim r^{3/2} & O_{L}(r^{3/2 - p}) \quad (\lambda^{p} = O_{L}(r^{3/2}))\\
			Z\gtrsim r^{3/2}, \ u \ge M_{1} &
			O(u^{-p}(1 + \log u)) + O \bigl(u^{-p}(\log Z)^{a}[(r/Z)^{2} + Z^{-\kappa}]\bigr).
		\end{array}
		\]
		To~check the~middle row, note that \begin{math} \lambda^{p} = O_{L}(r^{3/2}) \end{math}
		forces \begin{math} u \longrightarrow \infty \end{math}. In~the range
		\begin{math} r \le cZ \end{math} write \begin{math} h = h_{\mathrm{cap}} + D \end{math} and
		apply the differentiated collar bound to\nobreakspace \begin{math} D \end{math}. The differentiated cap
		term is \begin{math} O(u^{-p}(1 + \log u)) \end{math} and~the correction is
		\begin{math} O(u^{-p}(\log Z)^{a}[(r/Z)^{2} + Z^{-\kappa}]) \end{math} in~units
		of\nobreakspace \begin{math} r \end{math}. Each~vertical derivative in~the chart contributes a~bounded
		factor\nobreakspace \begin{math} r/Z = O(1) \end{math}, giving the~estimate
		\begin{math} O_{L}(\lambda^{p} r^{-p}) \end{math}.
		
		For\nobreakspace \begin{math} r \ge cZ \end{math} in~the middle row we
		have\nobreakspace \begin{math} Z \asymp r \end{math}. Apply the~central derivative bound
		for\nobreakspace \begin{math} h_{c} \end{math} and~the estimate for derivatives
		of\nobreakspace \begin{math} R^{*} \end{math} from~the first row
		to\nobreakspace \begin{math} h = h_{c} + R^{*} \end{math}. This~gives the~same~bound, and~the formulas
		for\nobreakspace \begin{math} h \end{math} agree wherever both~apply. The~estimates in~the first\nobreakspace two
		rows are\nobreakspace \begin{math} O(r^{-1/8}) \end{math}. In~the third row we use
		\begin{math} r/Z\lesssim r^{-1/2} \end{math} and
		\begin{math} \log Z\lesssim \log r \end{math} to conclude\nobreakspace \eqref{eqn:12-2}.
		
		In~a sufficiently small rescaled ball, \begin{math} r \end{math} stays comparable to~the
		radius at~the center. When\nobreakspace \begin{math} Z \gg r \end{math}, the~quantities
		\begin{math} Z \end{math} and\nobreakspace \begin{math} \lambda \end{math} also remain comparable
		to~their respective values at~the target. For\nobreakspace \begin{math} Z\lesssim r \end{math} the~first
		row suffices. On~the conic part we have \begin{math} V \asymp \partial_{z} h \end{math}
		because the~slope is small. With~the bounds on~the cap this~gives
		\begin{equation*}
			c r^{-\mu} \log^{-b} (2 + r) \le V \le C
		\end{equation*}
		for\nobreakspace some \begin{math} b \end{math}. To estimate the~slice area, note that~each conic shell
		of radius\nobreakspace \begin{math} y \end{math} has area \begin{math} O(y^{6}) \end{math}. The~core and
		collar have area \begin{math} O(\lambda^{6}) \end{math} and are absent
		from\nobreakspace \begin{math} \lvert X \rvert < c \lambda \end{math}. Summing the~shell contributions
		for\nobreakspace \begin{math} y\lesssim T \end{math} gives the~claim.
		
		When\nobreakspace \begin{math} r/\lambda \end{math} is bounded, proper embeddedness
		and\nobreakspace \begin{math} C^{3} \end{math} convergence on compact\nobreakspace sets give a~single chart on~an
		ambient ball of radius\nobreakspace \begin{math} c_{0} r \end{math}. The~rest of~the scaled cap outside
		a sufficiently large compact\nobreakspace set lies at~larger horizontal radii. In~the case
		\begin{math} r/\lambda \longrightarrow \infty \end{math} with\nobreakspace \begin{math} t \end{math}
		bounded, the~scale law gives
		\begin{math} \lambda(z + rt)/r\lesssim \lambda(z)/r + O_{L}(r^{1/p - 1}) = o(1) \end{math},
		by splitting at\nobreakspace \begin{math} \lvert z \rvert = 2r \end{math} and using a~bounded extension
		of~the scale over~the central interval. The~smooth link is compact, so other angular
		directions stay separated and~the surface in a~small ambient ball lies on~one conic graph.
		We can thus take\nobreakspace \begin{math} c_{0} \end{math} uniform in\nobreakspace both cases.
		
		\emph{The exterior graph.} Choose
		\begin{math} 0 < c_{0}' < \min \{M, \operatorname{dist}(0, S_{+}), \operatorname{dist}(0, S_{-})\} \end{math}.
		The ball\nobreakspace \begin{math} B_{c_{0}'\lambda} \end{math} lies in~the unmodified core, where
		\begin{math} L_{j}(X) \le \lvert X \rvert /\operatorname{dist}(0, S_{j}) < \lambda \end{math}
		in chamber \begin{math} j \end{math}. The~core prescription includes this~ball on~the
		positive end and excludes it on~the negative end. As
		\begin{math} \lambda \longrightarrow \infty \end{math} at~both ends, every~exterior
		vertical line must cross the~boundary. Transversality and~the common orientation of~the
		crossings give uniqueness. The~implicit function theorem makes the intersection
		height\nobreakspace \begin{math} u_{0} \end{math} smooth, and
		\begin{math} \lvert \nabla u_{0} \rvert = V^{-1} \end{math} because the~vertical component
		of~the unit\nobreakspace normal has magnitude \begin{math} V/\sqrt{1 + V^{2}} \end{math}.
		
		Multiply this~exterior height by a~smooth radial\nobreakspace cutoff that~vanishes on a~slightly larger
		horizontal ball and equals one~outside the~ball of~twice that~radius. The~graph over~the
		filled compact region has finite area. Over~this ball the~epigraph and~the temporary
		completion agree on~both height tails, so they differ only in a~bounded cylinder.
		This~justifies the estimate\nobreakspace \begin{math} O(r^{-8 - s}) \end{math} used above.
		
	\end{proof}
	
	\subsection{Ordered offsets with strict exterior signs}\label{subsec:12-4}
	
	\begin{proposition}\label{prop:12-4}
		Under the hypotheses of Proposition~\ref{prop:12-3} there is a
		simultaneous choice of the graph $u_0$ in that proposition and
		smooth invariant barriers $u_-<u_0<u_+$.
		For the given scales and caps, $u_0$ satisfies all the slice and
		regularity conclusions of that proposition. For some $b>0$ and all
		sufficiently large $R=|X|$ we have
		\begin{equation*}
			H_{s}[u_{-}] < 0 < H_{s}[u_{+}], \qquad \lvert u_{\pm}-u_{0} \rvert \le C \log^{b} (2 + R), \qquad
			\lvert \nabla u_{0} \rvert \le C(1 + R)^{\mu} \log^{b} (2 + R).
		\end{equation*}
		For $p=1+\mu$ and $Z=2+|u_0(X)|$ one has
		$Z(\log Z)^{1/\mu}\le CR^p$ at large $R$.
		Write $d_j(\theta)\theta$ for the unique intersection of the ray
		in direction $\theta$ with $S_j$. The function $d_j$ is positive and
		smooth. Uniformly on compact sets $K$ of
		unit directions in the open chamber $j$, as $R\to\infty$,
		\[
		jz\to+\infty,\qquad R/\lambda(z)=d_j(\theta)+o_K(1),
		\qquad z=u_0(R\theta).
		\]
		In particular $ju_\pm(R\theta)/R\to+\infty$ there.
		Moreover, for every sufficiently small $e'>0$, each sufficiently large
		annulus \begin{math} R < \lvert X \rvert < 2R \end{math} contains a~measurable set of
		measure at\nobreakspace least \begin{math} c_{e'}R^{7 - \mu - e'} \end{math} on~which
		\begin{math} \lvert u_{-} \rvert + \lvert u_{+} \rvert \le CR \end{math}.
	\end{proposition}
	
	\begin{proof}
		\emph{Dilation field.} Orient each cap by $v(Q)=Q\cdot\nu_{S_j}(Q)>0$,
		possible because the normal component of the dilation never vanishes.
		The radial projection $S_j\to S^6$ onto its open chamber is one-to-one
		and onto by the foliation, with nonsingular differential since $v>0$.
		Thus its inverse $\theta\mapsto d_j(\theta)\theta$ is smooth.
		The cap is the boundary of the region swept out by its dilates of
		factor larger than one. Indeed, a convergent sequence in that region
		has bounded dilation factors by the positive minimum distance from zero,
		and its normalized points have a subsequence converging in the cap by
		properness. Lemma~\ref{lem:4-1} now gives $J_{S_j}v=0$.
		
		Write $D_r=r\partial_r$ and $a=jh_j$ in the inward cone normal $\nu$.
		On the end $Q=r\omega+a\nu$,
		\[
		\nu_{S_j}=\frac{\nu-a'\omega}{\sqrt{1+(a')^2}},\qquad
		r^\mu v=\frac{r^\mu(a-D_ra)}{\sqrt{1+(a')^2}}
		=pB_j\log r+pA_j-B_j+o(1).
		\]
		Indeed $a'=O(r^{-p}(1+\log r))$, the remainder in the numerator
		is $O(r^{-p+e})$ and $pB_j>0$, fixing the sign of the normal.
		For $i\le3$, scaling on unit annuli gives
		$r^i|\nabla_\Sigma^i a|\le C_i\sum_{l\le i}|D_r^l a|
		\le C_i r^{-\mu}(1+\log r)$. Thus $v/w\to\infty$,
		and the bounded field $v$ has integrable tails since
		$\sum_{k\ge0}2^{6k}2^{-(7+s)k}<\infty$ by the area bound.
		For every factor symmetry $g$ the orientation gives
		$\nu_{S_j}(gQ)=g\nu_{S_j}(Q)$, so $v(gQ)=v(Q)$.
		Proposition~\ref{prop:12-2} therefore supplies invariant fields $\psi_L$
		on both caps.
		
		\emph{Transport to the graph.} Fix $0<\eta<1$ and $0<\delta<1/8000$
		for these fields. Extend the scales across the bounded height interval
		to a smooth positive function $\lambda(z)>1$
		that~agrees with~the prescribed scales on~both ends. In applying
		\textbf{Proposition~\ref{prop:12-3}}, choose\nobreakspace \begin{math} M \end{math} larger\nobreakspace than
		both~radii \begin{math} R_{1} \end{math} in \textbf{Proposition~\ref{prop:12-2}} and
		large\nobreakspace enough for~the slice estimates. We use the~resulting \begin{math} u_{0} \end{math}
		throughout the~proof. By starting both~ends at~larger heights, we may assume
		that\nobreakspace \begin{math} \log \lambda \end{math} exceeds both~values
		of\nobreakspace \begin{math} L_{0} \end{math}. For \begin{math} E_{0} = \{z < u_{0}(X)\} \end{math}
		the~identity \begin{math} H_{s}[E_{0}] = -H_{s}[E_{0}^{c}] \end{math} preserves
		the~absolute residual bound in \textbf{Proposition~\ref{prop:12-3}}.
		
		Let \begin{math} \Gamma = \partial E_{0} \end{math}, let\nobreakspace \begin{math} \nu \end{math} be~its
		upward normal, and set\nobreakspace \begin{math} L = \log \lambda \end{math} on~the large-height ends.
		On~the core we use the~horizontal Euclidean radius and on~the end the~comparable cone
		footpoint radius\nobreakspace \begin{math} r \end{math}. With~the normalization
		\begin{math} w(u) = u^{-\mu} \end{math}, we transport
		\begin{math} \lambda^{-\mu} \psi_{L} \end{math} by~the scaled cap parametrization on~the
		core and collar. On~the conic end set
		\begin{equation*}
			\Phi = r^{-\mu} \bigl[(\log r)^{\eta} - \chi(Z/r)L^{\eta}(\lambda/r)^{\delta} \bigr],
			\qquad 0 \le \chi \le 1, \quad \chi|_{[0, 2]} = 0, \quad \chi|_{[4, \infty)} = 1 .
		\end{equation*}
		For~a sufficiently large fixed collar, the~cap formula in
		\textbf{Proposition~\ref{prop:12-2}} agrees with~this expression since
		\begin{math} Z/\lambda \longrightarrow \infty \end{math}. Indeed,
		for\nobreakspace \begin{math} u = r/\lambda \end{math} on~this collar one~has
		\begin{equation*}
			\lambda^{-\mu} \psi_{L}
			= r^{-\mu} \bigl[(L + \log u)^{\eta} - L^{\eta} u^{-\delta} \bigr],
			\quad L + \log u = \log r, \qquad \chi(Z/r) = 1.
		\end{equation*}
		In~a neighborhood of\nobreakspace \begin{math} z = 0 \end{math} the~cutoff is zero for
		large\nobreakspace \begin{math} r \end{math}. In\nobreakspace particular the~absolute value
		in\nobreakspace \begin{math} Z \end{math} does not affect smoothness. On~the end,
		\begin{math} r/\lambda > 1 \end{math} gives\nobreakspace \begin{math} \Phi > 0 \end{math}. Choose
		a~smooth positive invariant extension to~the compact portion of~the graph.
		For\nobreakspace \begin{math} j \le 2 \end{math} we obtain
		\begin{equation*}
			r^{j} \lvert \nabla_{\Gamma}^{j} \Phi \rvert \lesssim r^{-\mu}(1 + \log r)^{\eta} .
		\end{equation*}
		On~the core we use the~bounds for~the cap derivatives. On~the end the~correction has
		nonzero \begin{math} z \end{math} derivatives only
		where\nobreakspace \begin{math} Z\gtrsim r \end{math}, so both
		\begin{math} r \lvert \lambda' \rvert /\lambda \end{math} and
		\begin{math} r^{2} \lvert \lambda'' \rvert /\lambda \end{math} are bounded there.
		
		\emph{Comparison of the Jacobi integrals.} Take the~height of~the target
		\begin{math} (X, z) \end{math} as~zero. Rescale lengths
		by\nobreakspace \begin{math} d = \lambda \end{math} if\nobreakspace \begin{math} r/\lambda \end{math} stays bounded
		and by\nobreakspace \begin{math} d = r \end{math} if
		\begin{math} r/\lambda \longrightarrow \infty \end{math}. Normalizing the~field by
		\begin{math} d^{\mu}/(\log d)^{\eta} \end{math} then multiplies the~value of~the
		Jacobi\nobreakspace integral by \begin{math} d^{\mu + 1 + s}/(\log d)^{\eta} \end{math}.
		Write\nobreakspace \begin{math} y, t \end{math} for~the rescaled horizontal radius and vertical offset,
		respectively.
		
		By \textbf{Proposition~\ref{prop:12-3}}, the~surface element in~the exterior is
		\begin{math} \sqrt{1 + V^{2}} \, d \sigma_{z} \, dz \end{math}
		with\nobreakspace \begin{math} \lvert V \rvert \le C \end{math}. Each\nobreakspace slice has area
		\begin{math} O(Y^{6}) \end{math} inside a~horizontal ball of
		radius\nobreakspace \begin{math} Y \end{math}. A~common bound for~our field and~the comparison fields is
		\begin{align*}
			C\begin{cases} y^{-\mu - \delta}, &\textnormal{if }y < 1,\\ y^{-\mu}(1 + \log y)^{\eta}, &\textnormal{if }y \ge 1 .\end{cases}
		\end{align*}
		For~the given field, we use
		\begin{math} 1 + \log (2 + dy) \le C(1 + \log d)(1 + \log^{+} y) \end{math}. If~we omit
		the~points at distances \begin{math} > B \end{math} and~those in~the tube
		\begin{math} y < B^{-1} \end{math}, \begin{math} \lvert t \rvert \le 2B \end{math} about
		the~axis, then the~resulting error, including the~evaluation term, is bounded by
		\begin{equation*}
			C \sum_{k \ge 0}(2^{k}B)^{7 - (8 + s)}
			+CB \sum_{k \ge 0}(2^{-k}/B)^{6 - \mu - \delta}
			+C d^{\mu - 7}\lesssim B^{-1/2} + d^{\mu - 7}.
		\end{equation*}
		To justify the estimate, sum the slice areas over dyadic $y$.
		Below $1$ the normalized source bound gives a geometric sum with exponent
		$6-\mu-\delta>0$, and on $1\le y\le T$ the majorant is bounded.
		Integration over $|t|\lesssim T$ gives $O(T^7)$ for $T\ge2$.
		In the omitted tube the target is uniformly separated from the sources,
		and the sum is $O(B^{-(5-\mu-\delta)})$. The fixed compact filling has
		normalized area $O(d^{-7})$ and its normalized field is $O(d^\mu)$.
		These estimates also hold after changing either cutoff radius by a fixed
		factor, so we may use smooth cutoffs.
		
		In bounded charts of~the rescaled cap we compare the~field with~the cylindrical
		field\nobreakspace \begin{math} L^{-\eta} \psi_{L} \end{math} frozen at~the target. On each\nobreakspace fixed
		interval\nobreakspace \begin{math} \lvert t \rvert \le B \end{math} the~limits
		\begin{math} \lambda(z + \lambda t)/\lambda(z) \to 1 \end{math} and
		\begin{math} \log \lambda(z + \lambda t) - L \to 0 \end{math} hold with~two derivatives.
		By the $C^3$ convergence in Proposition~\ref{prop:12-3} and the bounds for
		\begin{math} (L \partial_{L})^{i} \nabla^{j} \psi_{L} \end{math}, the parametrizations and
		fields differ by\nobreakspace \begin{math} o(1) \end{math} in\nobreakspace \begin{math} C^{2} \end{math} on compact
		charts. For~scaled radii in a~fixed range, \begin{math} u \end{math} stays bounded and
		\begin{math} Z/r \longrightarrow \infty \end{math} uniformly on~the conic portion. The
		transported cap formula therefore applies even beyond the~collar in~this comparison.
		
		Subtract the~odd linear\nobreakspace term in tangent coordinates at~the target. The~integral of~the
		radial majorant \begin{math} C \rho^{-s}d \rho \end{math} over
		\begin{math} (0, \epsilon) \end{math} is uniformly
		\begin{math} O(\epsilon^{1 - s}) \end{math}. Away from~this ball, the~chart estimates give
		convergence of~the smooth truncated integrals. We first let
		\begin{math} r \longrightarrow \infty \end{math} with\nobreakspace \begin{math} B \end{math} fixed, then
		let \begin{math} B \longrightarrow \infty \end{math}. The~normalized Jacobi\nobreakspace integrals
		differ by\nobreakspace \begin{math} o(1) \end{math}. The~frozen field meets the~regularity and tail
		conditions in Lemma~\ref{lem:6-product}, so \eqref{eqn:12-4} reduces its Jacobi operator
		to\nobreakspace \begin{math} c_{v} J_{S_{j}} \end{math}. Applying \textbf{Proposition~\ref{prop:12-2}}
		for\nobreakspace \begin{math} r/\lambda \le K \end{math} gives
		\begin{equation*}
			-J_{\Gamma} \Phi \ge c_{K} r^{-\mu - 1 - s}L^{\eta} .
		\end{equation*}
		
		Next suppose that \begin{math} r/\lambda \longrightarrow \infty \end{math}. Write
		\begin{math} \theta = \lambda(z)/r \end{math} and choose
		\begin{equation*}
			B = \min \{(\log r)^{6}, \theta^{-1/1000}\}, \qquad
			b_{z} = \mathbf{1}_{\{Z > r^{3/2}\}} .
		\end{equation*}
		On~the cylinder we compare with~the following radial field, expressed in~terms of~the
		original radius\nobreakspace \begin{math} Y \end{math},
		\begin{equation*}
			f_{z}(Y) = Y^{-\mu}F(\log Y) - b_{z}L^{\eta} \lambda^{\delta} Y^{-\mu - \delta},
		\end{equation*}
		where\nobreakspace \begin{math} F(t) = t^{\eta} \end{math} for\nobreakspace \begin{math} t \ge 2 \end{math}
		and $F$ is smooth, nonnegative and zero for $t\le1$.
		Its~normalized correction coefficient is
		\begin{math} b_{z}(L/\log r)^{\eta} \theta^{\delta} \le 1 \end{math}. On~the remaining
		region \begin{math} c/B \le y \le CB \end{math},
		\begin{math} \lvert t \rvert \le CB \end{math} the~geometry and field errors are controlled
		by~the following two~bounds.
		\[
		\begin{array}{c|cc}
			&\lambda(z + rt)/r & \textnormal{error factor in the field}\\ \hline
			Z > r^{3/2} & O(\theta) & O(Br^{-1/2})\\
			Z \le r^{3/2} & O(r^{-1/4}) & O(r^{-\delta/4}) .
		\end{array}
		\]
		In~the first row we have \begin{math} rB/Z \le Br^{-1/2} \end{math} and
		\begin{math} Z/(ry) \longrightarrow \infty \end{math}. The first\nobreakspace estimate bounds
		the~relative error from freezing the coefficient
		\begin{math} L^{\eta} \lambda^{\delta} \end{math}. In~the second row the~radius bound
		follows from~the scale law and \begin{math} Z + rB\lesssim r^{3/2} \end{math}. Indeed,
		\begin{math} (r^{3/2} \log^{1/\mu} r)^{1/p}/r = O(r^{-1/4}) \end{math}
		since\nobreakspace \begin{math} p > 3 \end{math}. Omitting the~correction introduces an~error of at\nobreakspace most
		\begin{math} CB^{6}r^{-\delta/4} \end{math} in~the normalized field, by
		\begin{math} y^{-\mu - \delta} \le C B^{\mu + \delta} \end{math}
		and\nobreakspace \begin{math} \mu + \delta < 6 \end{math}. Both~estimates for~the field differences hold
		through two derivatives on~the fixed target chart, since derivatives of~the correction can
		be nonzero there only if\nobreakspace \begin{math} Z\gtrsim r \end{math}.
		
		Let \begin{math} G = \theta^{1/8} + r^{-1/32} \end{math} and
		\begin{math} E = r^{-1/2} + r^{-\delta/4} \end{math}. Since
		\begin{math} B \theta \le \theta^{999/1000} \end{math} and
		\begin{math} Br^{-1/4} \le (\log r)^{6}r^{-1/4} \end{math}, the~estimates in~the table give
		\begin{math} ry/\lambda(z + rt) \longrightarrow \infty \end{math} uniformly on~the
		truncated region. This~region excludes the~cap cores, so we can compare the~fields at
		the\nobreakspace same cone footpoint. Write\nobreakspace \begin{math} y \end{math} for~its scaled radius. This~radius
		is comparable to~the scaled horizontal radius, so we may enlarge the~fixed cutoff factors
		as~needed. At~local radius\nobreakspace \begin{math} ry \end{math}, \eqref{eqn:12-2} bounds the~scaled
		chart error by \begin{math} C[(B \theta + Br^{-1/4})^{1/8} + (r/B)^{-1/8}] \end{math}. In
		passing to scale\nobreakspace \begin{math} r \end{math}, we introduce a~factor of at\nobreakspace most
		\begin{math} CB^{2} \end{math} for derivatives up\nobreakspace to order three. Hence the~errors in~the
		position, the~area and~the normal are\nobreakspace \begin{math} O(B^{3}G) \end{math}. The~normalized
		fields have size \begin{math} O(B^{6}) \end{math} and
		difference\nobreakspace \begin{math} O(B^{7} E) \end{math} at~equal footpoints. Off a~fixed target chart
		the surface\nobreakspace area is\nobreakspace \begin{math} O(B^{7}) \end{math}, the~kernel and~its first derivatives
		are bounded, and~the cutoff slopes are\nobreakspace \begin{math} O(B) \end{math}. For\nobreakspace instance,
		the~error from shifting the~cutoff is bounded by
		\begin{math} CB^{7} B^{6} B \cdot B^{3}G \end{math}, from changing the~field
		by\nobreakspace \begin{math} CB^{7} B^{7}E \end{math} and from changing the~kernel or area or normals
		by\nobreakspace \begin{math} CB^{7} B^{6} B^{3}G \end{math}. The~shifted points remain uniformly
		separated since\nobreakspace \begin{math} B^{3}G \to 0 \end{math}. Their~sum is bounded
		by\nobreakspace \begin{math} CB^{30}(G + E) \end{math}.
		
		On~the chart centered at~the target, with parameters \begin{math} v \in \R^{7} \end{math},
		we subtract the~odd linear\nobreakspace term using its~constant area density and even tangent kernel.
		The~field remainder and
		\begin{math} 1 - \nu(0) \cdot \nu(v) = |\nu(0) - \nu(v)|^{2}/2 \end{math}
		are\nobreakspace \begin{math} O(|v|^{2}) \end{math}, the~area error
		is\nobreakspace \begin{math} O(\lvert v \rvert ) \end{math} and~the squared-distance remainder
		is\nobreakspace \begin{math} O(|v|^{3}) \end{math}. Subtracting the\nobreakspace same expansions for~the two~charts
		bounds their~integral difference by
		\begin{math} C B^{30}(G + E) \int_{0}^{c} \rho^{-s} \, d \rho \end{math}. The~cutoffs
		defined by~the ambient and tangent\nobreakspace balls differ on a~shell of thickness
		\begin{math} O(\epsilon^{2}) \end{math}, which contributes an~error of
		\begin{math} O(\epsilon^{1 - s}) \end{math}. Including the two regions omitted above, we
		obtain a~total normalized error of
		\begin{align*}
			& O \bigl(B^{-1/2} + r^{\mu - 7} + B^{30}(G + E) \bigr)\\
			& \quad = O \bigl((\log r)^{-3} + \theta^{1/2000} + \theta^{1/8 - 30/1000}
			+(\log r)^{180}(r^{-1/32} + r^{-\delta/4}) + r^{\mu - 7} \bigr).
		\end{align*}
		By \eqref{eqn:9-4} of Proposition~\ref{prop:9-2}, Proposition~\ref{prop:9-1}
		and vertical integration,
		the~normalized negative Jacobi value of\nobreakspace \begin{math} f_{z} \end{math} is at\nobreakspace least
		\begin{math} c(\log r)^{-2} + c_{\delta} b_{z}(L/\log r)^{\eta} \theta^{\delta} \end{math},
		since \begin{math} c_{s}(\mu + \delta) > 0 \end{math}.
		When\nobreakspace \begin{math} b_{z} = 1 \end{math} the~scale law gives
		\begin{math} L/\log r\gtrsim1 \end{math} and we
		have\nobreakspace \begin{math} \delta < 1/2000 \end{math}. When\nobreakspace \begin{math} b_{z} = 0 \end{math} we
		have \begin{math} \theta\lesssim r^{-1/4} \end{math}. In~the first\nobreakspace case the~powers
		of\nobreakspace \begin{math} \theta \end{math} in~the error are
		\begin{math} o(\theta^{\delta}) \end{math} because \begin{math} 1/2000 > \delta \end{math}
		and \begin{math} 1/8 - 30/1000 > \delta \end{math}. In~the second\nobreakspace case they are
		\begin{math} o((\log r)^{-2}) \end{math}. The~other error terms are
		\begin{math} o((\log r)^{-2}) \end{math} for fixed\nobreakspace \begin{math} \delta \end{math}, so
		in\nobreakspace both cases the~ratio of~the error to~the lower\nobreakspace bound tends to\nobreakspace zero.
		
		Failure of uniformity would give a~sequence with
		\begin{math} r \longrightarrow \infty \end{math} along which
		\begin{math} -J_{\Gamma} \Phi/m_{*}(r) \end{math} is nonpositive or tends to\nobreakspace zero. After
		passage to a~subsequence, \begin{math} r/\lambda \end{math} stays bounded or tends
		to\nobreakspace infinity. The first\nobreakspace case contradicts the~estimate on~the compact part of~the cap,
		and~the second contradicts the~radial comparison. Thus, uniformly for~large targets,
		\begin{equation*}
			-J_{\Gamma} \Phi \ge c m_{*}(r), \qquad m_{*}(r) = r^{-\mu - 1 - s}(\log r)^{\eta - 2}.
		\end{equation*}
		
		\emph{The offsets.} Let \begin{math} P_{t} = P + t \Phi(P) \nu(P) \end{math} and denote
		its~horizontal projection by \begin{math} G_{t}(X) = X + t(\Phi \nu_{h})(X) \end{math}.
		The~surface derivative of\nobreakspace \begin{math} \Phi \nu \end{math} is
		\begin{math} O(r^{-1 - \mu}(1 + \log r)^{\eta}) \end{math} by~the bounds on~the derivatives
		of\nobreakspace \begin{math} \Phi \end{math} and~the estimate\nobreakspace \begin{math} O(r^{-1}) \end{math} for~the
		second fundamental form from~the scaled charts. Passing to derivatives on~the base
		introduces a~factor \begin{math} \sqrt{1 + |\nabla u_{0}|^{2}} \end{math}. The~slope bound
		in \textbf{Proposition~\ref{prop:12-3}} then gives
		\begin{math} \lvert D_{X}(\Phi \nu_{h}) \rvert \lesssim r^{-1}(1 + \log r)^{b + \eta} \end{math}
		outside a~compact set.
		
		For \begin{math} |t|\|D_{X}(\Phi \nu_{h})\|_{\infty} < 1 \end{math} the contraction mapping
		theorem gives a~unique global solution of
		\begin{math} q_{t} = X - t(\Phi \nu_{h})(q_{t}) \end{math}. Write
		\begin{math} P_{t}(q_{t}) = (X, u_{t}(X)) \end{math} and take the~scalar product of~its
		velocity with~the new upward normal. The~tangential component drops out, leaving
		\begin{equation*}
			(\nu_{t} \cdot e_{z}) \partial_{t}u_{t} = \Phi(q_{t}) \, \nu(q_{t}) \cdot \nu_{t}, \qquad
			\lvert \nu_{t} - \nu \rvert \lesssim \lvert t \rvert r^{-1 - \mu}(1 + \log r)^{\eta} = o(\nu \cdot e_{z}).
		\end{equation*}
		To compare the~normals at corresponding points in~the second\nobreakspace estimate, differentiate
		\begin{math} P_{t} \end{math} in~the scaled surface chart. The~slope estimate implies
		\begin{math} \nu \cdot e_{z}\gtrsim r^{-\mu}(1 + \log r)^{-b} \end{math}.
		Taking\nobreakspace \begin{math} \lvert t \rvert \end{math} small\nobreakspace enough ensures that
		\begin{math} \nu \cdot \nu_{t} \ge 1/2 \end{math} and
		\begin{math} \nu_{t} \cdot e_{z} \ge (\nu \cdot e_{z})/2 \end{math} continue to~hold on~the
		compact part. Boundedness of\nobreakspace \begin{math} \Phi \end{math} gives
		\begin{math} |q_{t} - X| \le |t|\|\Phi\|_{\infty} \end{math}, so the two radii are
		comparable at\nobreakspace infinity. We obtain
		\begin{math} 0 < \partial_{t}u_{t}\lesssim \Phi \sqrt{1 + |\nabla u_{0}|^{2}}\lesssim(1 + \log r)^{b + \eta} \end{math},
		with bounded speed on~the compact filling.
		
		To~expand the~curvature, write\nobreakspace \begin{math} W = \Phi \nu \end{math},
		\begin{math} Q_{t} = Q + tW(Q) \end{math},
		\begin{math} m(y) = (1 + y)^{-\mu}(1 + \log (2 + y))^{\eta} \end{math} and
		\begin{math} A_{t}(Q) \, d \sigma(Q) = \nu_{t}(Q_{t}) \, d \sigma_{t}(Q_{t}) \end{math}. We
		have \begin{math} \lvert W(Q) \rvert \lesssim m(y) \end{math} and
		\begin{math} \lvert D_{\Gamma} W(Q) \rvert \lesssim m(y)/(1 + y) \end{math} at horizontal
		radius\nobreakspace \begin{math} y \end{math}. The parametrizations have uniformly bounded area
		distortion and bounded displacements. The~slice area\nobreakspace bound
		and\nobreakspace \begin{math} \lvert V \rvert \le C \end{math} give an~area
		of\nobreakspace \begin{math} O_{P}(D^{7}) \end{math} in a~ball of radius\nobreakspace \begin{math} D \gg 1 \end{math}
		about \begin{math} P_{t} \end{math}, uniformly for small\nobreakspace \begin{math} t \end{math}.
		The~velocity tail is therefore bounded by
		$C_P\sum_{k\ge0}(2^kD)^{-1-s}\to0$. Thus
		\textbf{Proposition~\ref{prop:4-variation}} applied to
		$H(t)=H_s[E_t](P_t)$, where $E_t$ is the subgraph of $u_t$, gives
		\begin{equation*}
			H'(t) = 2 \PV \int_{\Gamma}
			\frac{(W(P) - W(Q)) \cdot A_{t}(Q)}{|P_{t} - Q_{t}|^{8 + s}} \, d \sigma(Q),
			\qquad H'(0) = -2J_{\Gamma} \Phi(P).
		\end{equation*}
		
		We estimate\nobreakspace \begin{math} H'(t) - H'(0) \end{math} separately on a~fixed parameter ball
		in~the unit chart about the~target and on~its complement. In~the chart we
		write\nobreakspace \begin{math} X_{t} = X_{0} + tW/r \end{math}, where
		\begin{math} \|W/r\|_{C^{2}} \le C m(r)/r = :a_{r} \end{math}. At
		parameter\nobreakspace \begin{math} v \in \R^{7} \end{math} the~scaled integrand, including the~area
		density, has~the form
		\begin{equation*}
			\ell_{t}(v)|DX_{t}(0)v|^{-8 - s} + O(a_{r}|v|^{-6 - s}),
		\end{equation*}
		where\nobreakspace \begin{math} \ell_{t} \end{math} is linear. The~velocity difference has a~linear part
		with remainder \begin{math} O(a_{r}|v|^{2}) \end{math}. The~area vector varies
		by\nobreakspace \begin{math} O(\lvert v \rvert ) \end{math} and~the chord differs
		from\nobreakspace \begin{math} DX_{t}(0)v \end{math} by\nobreakspace \begin{math} O(|v|^{2}) \end{math}. By~the
		product\nobreakspace rule, differentiation of~these remainders in\nobreakspace \begin{math} t \end{math} introduces
		another factor\nobreakspace \begin{math} O(a_{r}) \end{math}, since
		\begin{math} \lvert DX_{t}(0)v \rvert \asymp \lvert v \rvert \end{math}. The odd\nobreakspace term
		integrates to zero with the tangent cutoff. The two cutoffs differ in a
		shell of radial thickness $O(\epsilon^2)$ at distance comparable to
		$\epsilon$, so the difference is $O(a_r\,\epsilon^{6+2+1-8-s})
		=O(a_r\,\epsilon^{1-s})$. We can therefore bound the local difference by
		\begin{equation*}
			C \lvert t \rvert r^{-s}a_{r}^{2} \int_{0}^{1} \rho^{-s} \, d \rho
			\lesssim \lvert t \rvert m(r)^{2}r^{-2 - s}.
		\end{equation*}
		On~the complement,
		\begin{math} d = \lvert P - Q \rvert \gtrsim r + y + \lvert z_{Q} - z_{P} \rvert \end{math}.
		Applying the~cofactor formula and~the mean\nobreakspace value theorem gives
		\begin{equation*}
			|A_{t} - A_{0}|\lesssim |t|m(y)/(1 + y), \quad
			\big||P_{t} - Q_{t}|^{-8 - s} - d^{-8 - s} \big|\lesssim |t|(m(r) + m(y))d^{-9 - s}.
		\end{equation*}
		Consequently the~remote difference divided by\nobreakspace \begin{math} C \lvert t \rvert \end{math} is
		bounded by~the integral of
		\begin{equation*}
			(m(r) + m(y)) \left[\frac{m(y)}{1 + y} + \frac{m(r) + m(y)}{d} \right]d^{-8 - s}.
		\end{equation*}
		For\nobreakspace \begin{math} 0 \le A < 6 \end{math}, \begin{math} k = 0, 1 \end{math}, the~slice
		area\nobreakspace bound and integration in~height imply
		\begin{equation*}
			\int_{d\gtrsim r}(1 + y)^{-A}d^{-8 - s - k} \, d \sigma
			\lesssim r^{-8 - s - k} + \sum_{Y = 1, 2, 4, \ldots}Y^{6 - A}(r + Y)^{-7 - s - k}
			\lesssim r^{-1 - s - k - A}.
		\end{equation*}
		The first\nobreakspace term accounts for~the compact filling. The~sum includes
		\begin{math} y < 1 \end{math} at\nobreakspace \begin{math} Y = 1 \end{math}, and we split it
		at\nobreakspace \begin{math} Y = r \end{math}. Since
		\begin{math} m(y)\lesssim(1 + y)^{-\mu + s/4} \end{math}
		and\nobreakspace \begin{math} 2 \mu + 1 = 6 - s < 6 \end{math},
		write\nobreakspace \begin{math} \mu' = \mu - s/4 \end{math}. For\nobreakspace \begin{math} k = 0 \end{math} the
		two\nobreakspace terms use
		\begin{math} (A, \textnormal{prefactor}) = (1 + \mu', r^{-\mu'}), (1 + 2 \mu', 1) \end{math}.
		For\nobreakspace \begin{math} k = 1 \end{math} they use
		\begin{math} (0, r^{-2 \mu'}), (\mu', r^{-\mu'}), (2 \mu', 1) \end{math}. In~each
		case\nobreakspace \begin{math} A < 6 \end{math} and~the resulting power
		is\nobreakspace \begin{math} r^{-2 - 2 \mu' - s} \end{math}. The~same~bound holds locally. Hence
		\begin{math} \lvert H'(t) - H'(0) \rvert \lesssim \lvert t \rvert r^{-2 - 2 \mu - s + s/2} \end{math}.
		Integrating with respect to\nobreakspace \begin{math} t \end{math}, we obtain
		\begin{equation*}
			H_{s}[u_{t}](P_{t}) = H_{s}[u_{0}](P) - 2tJ_{\Gamma} \Phi(P) + O(t^{2}r^{-2 - 2 \mu - s + s/2}).
		\end{equation*}
		By \textbf{Proposition~\ref{prop:12-3}}, for fixed\nobreakspace \begin{math} t \end{math}, dividing the
		first\nobreakspace term and~the Taylor error by\nobreakspace \begin{math} m_{*}(r) \end{math} gives the~bound
		\begin{math} O((\log r)^{2 - \eta}[r^{-1/2} + t^{2}r^{-1 - \mu + s/2}]) = o(1) \end{math}
		for\nobreakspace each. The~barriers \begin{math} u_{-} = u_{-t} \end{math}
		and\nobreakspace \begin{math} u_{+} = u_{t} \end{math} thus have~the required curvature signs for\nobreakspace every
		fixed, sufficiently small\nobreakspace \begin{math} t > 0 \end{math}. Integration
		of\nobreakspace \begin{math} \partial_{t}u_{t} \end{math} gives the logarithmic displacement bound.
		
		\emph{Rays and annuli.} Put $R=|X|$, $z=u_0(X)$ and $Z=2+|z|$.
		At large heights the core has $R\ge\lambda\operatorname{dist}(0,S_j)$.
		On the modified end $R^2=r^2+h^2$ and $r\ge 2M\lambda$.
		Thus $Z(\log Z)^{1/\mu}\lesssim\lambda^p\lesssim R^p$ at large
		heights, and the claimed bound is immediate at bounded heights.
		
		Take $R\to\infty$ and $\theta\in K$. Pass to a subsequence with
		$\theta\to\theta_*\in K$. If $R/\lambda(z)$ tends to infinity on a
		further subsequence, the points are on the conic end, where
		\[
		r=\frac{|x|+\alpha |y|}{\sqrt{1+\alpha^2}}\asymp R,\qquad
		h/r\to0
		\]
		by \eqref{eqn:12-2}. This would place $\theta_*$ on the cone.
		Thus $R/\lambda(z)$ stays bounded above and away from zero, and
		$|z|\to\infty$. For any subsequential limit $d$ of this ratio with
		$\sgn z$ fixed, the compact slice convergence in Proposition~\ref{prop:12-3}
		gives $d\theta_*\in S_{\sgn z}$. Hence $\sgn z=j$ and
		$d=d_j(\theta_*)$. Continuity of $d_j$ proves the uniform assertion.
		On $K$, $Z(\log Z)^{1/\mu}\asymp R^p$, so $\log Z\le p\log R+O_K(1)$
		and $Z/R\gtrsim_K R^{p-1}(\log R)^{-1/\mu}\to\infty$.
		The logarithmic displacements leave both directional limits unchanged.
		
		In~the range \begin{math} 1.2R < r < 1.7R \end{math}
		and $r/2\le z\le r$ we have $|X|\asymp r$ for $X=r\omega+h(r,z)\nu$.
		Differentiating $u_0(X)=z$ and applying Proposition~\ref{prop:12-3} gives
		\[
		1=h_z\,\nabla u_0(X)\cdot\nu,\qquad
		|h_z|\ge |\nabla u_0(X)|^{-1}\gtrsim r^{-\mu}\log^{-b}(2+r).
		\]
		Thus $h_z$ keeps its sign and
		$|h(r,r)-h(r,r/2)|\gtrsim r^{1-\mu}\log^{-b}(2+r)$.
		We have\nobreakspace \begin{math} \lvert u_{0} \rvert \le r \end{math} across the~entire normal strip,
		with\nobreakspace \begin{math} h = o(r) \end{math} at~its endpoints by\nobreakspace \eqref{eqn:12-2}. Thus the~strip
		lies in~the required annulus. The~curvatures of~the cone
		are\nobreakspace \begin{math} O(1/r) \end{math}, making the~normal Jacobian comparable to\nobreakspace one.
		Integrating the~strip thickness against the area\nobreakspace measure on~the cone gives
		\begin{equation*}
			|\mathrm{strip}|\gtrsim\int_{1.2R}^{1.7R}r^5r^{1-\mu}\log^{-b}(2+r)\,dr
			\gtrsim_{e'}R^{7 - \mu - e'} .
		\end{equation*}
		The displacement estimate gives
		\begin{math} \lvert u_{-} \rvert + \lvert u_{+} \rvert \le CR \end{math} throughout
		the~strip.
	\end{proof}
	
	\section{The minimizing graph at the double root}\label{sec:13-1}
	We apply the~exhaustion theorem at~the critical\nobreakspace order. After verifying its~hypotheses
	for~the barriers constructed in~the preceding section, we determine the~growth of~the
	resulting minimizing graph at\nobreakspace infinity.
	
	\begin{theorem}\label{thm:13-1}
		Take\nobreakspace \begin{math} s = \sigma_{4, 3} \end{math} and
		\begin{math} C = C_{s} = \{(x, y):\lvert y \rvert > \alpha(s) \lvert x \rvert \} \end{math}.
		There exists a~nonaffine \begin{math} O(4) \times O(3) \end{math}-invariant function
		\begin{math} u \in C^{\infty}(\R^{7}) \end{math} with\nobreakspace \begin{math} u(0) = 0 \end{math}.
		Its~subgraph \begin{math} E \end{math} minimizes \begin{math} s \end{math}-perimeter in
		every\nobreakspace ball for~its exterior\nobreakspace data, and
		\begin{math} \chi_{R^{-1}E} \longrightarrow \chi_{C \times \R} \end{math} in
		$L^1_{\mathrm{loc}}(\R^8)$. More precisely, for the caps in
		Proposition~\ref{prop:10-2} one can choose the scales $\lambda_j$,
		the corresponding triple $L=u_-<u_0<u_+=U$ of
		Proposition~\ref{prop:12-4} and the minimizer $u$ together so that
		$L-C_*\le u\le U+C_*$ for some finite $C_*$. The middle graph
		has the slice geometry of Proposition~\ref{prop:12-3} for these
		same caps and scales, and the scales satisfy
		\begin{math} \lambda_{j}^{p} \sim B_{j}^{-1} \lvert z \rvert (\log \lvert z \rvert )^{1/\mu} \end{math}
		as \begin{math} z \longrightarrow j\infty \end{math},
		where\nobreakspace \begin{math} p = 1 + \mu \end{math} and\nobreakspace \begin{math} B_{j} \end{math} is~the
		coefficient of~the inward logarithmic cap height in \textbf{Proposition~\ref{prop:10-2}}.
	\end{theorem}
	\begin{proof}
		We divide the~proof into~three steps. Let\nobreakspace \begin{math} \mu = (5 - s)/2 \end{math}
		and\nobreakspace \begin{math} p = 1 + \mu \end{math}. We orient \begin{math} \Sigma \end{math}
		into\nobreakspace \begin{math} C \end{math}. At\nobreakspace \begin{math} s = \sigma_{4, 3} \end{math}, the two
		radial Jacobi\nobreakspace fields are \begin{math} r^{-\mu}, \ r^{-\mu} \log r \end{math}
		(\textbf{Proposition~\ref{prop:9-1}}).
		
		\smallskip\noindent\textbf{Step 1. The minimizing caps.}
		In chamber \begin{math} j = \pm 1 \end{math}, \textbf{Proposition~\ref{prop:10-2}} gives
		the~required foliation. The~height in~the inward normal\nobreakspace direction has~the expansion
		\begin{math} b = h_{j}^{\mathrm{in}}(r) = r^{-\mu}(A_{j} + B_{j} \log r) + O_{\mathrm{sc}}(r^{-2 \mu - 1 + e}) \end{math},
		\begin{math} B_{j} > 0 \end{math}, for small\nobreakspace \begin{math} 0 < e < 1/8 \end{math}.
		Its~signed height in~the common normal is\nobreakspace \begin{math} h_{j}(r) = jb \end{math}. By~the
		\hyperlink{anchor:4-1}{meridian formulas}, the~cap is proper,
		\begin{math} \lvert Q \rvert \ge 1 \end{math} and
		$|S_j\cap B_T|\le CT^6$.
		Lemma~\ref{lem:4-1} gives $Q\cdot\nu_{S_j}>0$ for the inward
		normal. These are the cap hypotheses of Proposition~\ref{prop:12-3}.
		
		\smallskip\noindent\textbf{Step 2. Matching the two coefficients.}
		In \textbf{Proposition~\ref{prop:12-1}} we use the coefficients
		\begin{math} A_{j} \end{math} and\nobreakspace \begin{math} B_{j} \end{math} of~the cap expansion and
		take\nobreakspace \begin{math} \kappa = 3/2 \end{math}, so
		\begin{math} \kappa p - 2 \mu = (3 - \mu)/2 > 0 \end{math}.
		Let\nobreakspace \begin{math} h_{c} = H \end{math} be~the Jacobi\nobreakspace field in~that proposition. We evaluate
		\begin{math} a_{j}, \lambda_{j} \end{math}
		at\nobreakspace \begin{math} Z_{0} = \lvert z \rvert \end{math} and
		write\nobreakspace \begin{math} Z = 2 + Z_{0} \end{math}. Then we have
		\begin{equation} \label{eqn:13-1}
			\begin{aligned}
				\lambda_{j}^{p} = a_{j}/B_{j} &= B_{j}^{-1} Z(\log Z)^{1/\mu}(1 + o(1)),\\
				\lvert \lambda_{j}' \rvert &\asymp \lambda_{j}/Z, \qquad
				\lvert \partial_{z}^{i} \lambda_{j} \rvert \le C_{i} \lambda_{j} Z^{-i} \quad (1 \le i \le 6).
			\end{aligned}
		\end{equation}
		For\nobreakspace \begin{math} 0 < r < Z/8 \end{math} on~the two~ends at~large heights, the~matching
		formula in~that proposition becomes
		\begin{equation*}
			\frac{h_{c}}{jB_{j} \lambda_{j}^{p} r^{-\mu}}
			-\log (r/\lambda_{j}) - A_{j}/B_{j}
			= O_{\mathrm{sc}} \bigl((r/Z)^{2} + Z^{-3/2} \bigr).
		\end{equation*}
		Indeed, we have\nobreakspace \begin{math} Z/8 \le Z_{0}/2 \end{math}
		for\nobreakspace \begin{math} Z_{0} \ge 1 \end{math}. Since
		\begin{equation*}
			Z \partial_{z} = j(1 + 2/Z_{0})Z_{0} \partial_{Z_{0}}, \qquad
			(Z_{0} \partial_{Z_{0}})^{k}(2/Z_{0}) = (-1)^{k} \, 2/Z_{0} ,
		\end{equation*}
		the~estimates hold through six Euler\nobreakspace derivatives. Multiplying by
		\begin{math} j B_{j} \lambda_{j}^{p} r^{-\mu} \end{math} and using\nobreakspace \eqref{eqn:13-1} gives
		the~bound for\nobreakspace \begin{math} D = h_{c} - h_{\ell} \end{math} in
		\textbf{Proposition~\ref{prop:12-3}} with\nobreakspace \begin{math} c = 1/8 \end{math}. On~the central
		charts we take\nobreakspace \begin{math} a = 1 + 1/\mu \end{math} and\nobreakspace \begin{math} K > a + 2 \end{math}.
		By \textbf{Proposition~\ref{prop:12-1}} we have
		\begin{math} \partial_{z} h_{c} \ge c_{K} r^{-\mu} \end{math} up\nobreakspace to
		\begin{math} Z \le 2r \log^{K} (2 + r) \end{math}
		since\nobreakspace \begin{math} Z_{0} \le Z \end{math}. This~implies the~required lower\nobreakspace bound
		with\nobreakspace \begin{math} a_{1} = 1 \end{math}. By the\nobreakspace same proposition, the~tails of~the
		Jacobi\nobreakspace integral converge absolutely. On bounded height intervals the~radial integrals
		near~the axis are bounded by a~constant times
		\begin{equation*}
			\int_{0}^{1} r^{5 - \mu}(1 + \lvert \log r \rvert ) \, dr = (6 - \mu)^{-1} + (6 - \mu)^{-2}.
		\end{equation*}
		This verifies the hypotheses of Proposition~\ref{prop:12-3}. Choose
		$L=u_-<u_0<u_+=U$ together by Proposition~\ref{prop:12-4}.
		Then $u_0$ has the slice description of Proposition~\ref{prop:12-3}
		for the scales \eqref{eqn:13-1}, and $H_s[L]<0<H_s[U]$ outside a ball
		with the outward subgraph normal.
		
		\smallskip\noindent\textbf{Step 3. Application of the exhaustion theorem.}
		Use $w_R=u_0|_{B_R}$ and choose $0<\xi<1/2$ small enough to use the
		annular estimate in \textbf{Proposition~\ref{prop:12-4}} with $e'=\xi$.
		The parameter in \textbf{Theorem~\ref{thm:8-1}} is
		$P=p+\xi=(7-s)/2+\xi$, so $1<P<(8-s)/2$.
		The weak identity in Section~\ref{sec:8-1} converts the pointwise signs
		into $\mathcal H_s L\le0\le\mathcal H_s U$ outside a sufficiently large
		ball $B_{R_0}$. For some $d>0$,
		\textbf{Proposition~\ref{prop:12-4}} gives the~following estimates for\nobreakspace all sufficiently
		large\nobreakspace \begin{math} R \end{math}.
		\begin{align*}
			\|\nabla w_{R}\|_{\infty} &\le CR^{\mu}(1 + \log R)^{d} \le C_{\xi} R^{P - 1},\\
			\max_{g = L, U}\|g - u_{0}\|_{L^{\infty}(B_{R})} &\le C(1 + \log R)^{d} \le C'R,\\
			|\{R < |X| < 2R:\ |L|+|U| \le CR\}| &\ge c_{\xi} R^{7 - \mu - \xi} = c_{\xi} R^{8 - P}.
		\end{align*}
		Here the bounds in the first two lines extend over the compact filling
		by smoothness. For the powers we used
		$(1+\log R)^d\le C_{\xi,d}R^\xi$ and
		$7-\mu-\xi=8-P$.
		The directional growth estimates in \textbf{Proposition~\ref{prop:12-4}}
		give $L(R\omega)/R\to+\infty$ in $C$ and $U(R\omega)/R\to-\infty$
		outside $\overline C$. The cone boundary has zero seven-dimensional measure
		by its smoothness away from zero. Enlarge $R_0$ so that the annular estimate
		holds at every $R=4^iR_0$, $i\ge0$. The barriers are invariant under the
		compact group $O(4)\times O(3)$. Thus \textbf{Theorem~\ref{thm:8-1}}
		gives a smooth invariant nonaffine minimizer, normalized at zero, with
		the asserted blow-down and with
		\begin{equation} \label{eqn:13-2}
			L - C_{*} \le u \le U + C_{*} \qquad \textnormal{on } \R^{7} .
		\end{equation}
	\end{proof}
	
	\begin{proposition}\label{prop:13-1}
		Let\nobreakspace \begin{math} s = \sigma_{4, 3} \end{math}, \begin{math} C = C_{s} \end{math},
		\begin{math} \mu = (5 - s)/2 > 2 \end{math} and
		\begin{math} T(R) = R^{1 + \mu}(\log R)^{-1/\mu} \end{math}
		for $R\ge2$. Fix the caps, scales, barrier triple and trapped
		minimizer $u$ furnished together by Theorem~\ref{thm:13-1}.
		Then
		\begin{equation*}
			\sup_{\lvert X \rvert = R} \lvert u(X) \rvert \le CT(R), \qquad
			\inf_{\theta \in K} j u(R \theta) \ge c_{K} T(R) \quad \textnormal{for all }R \ge R_{K}.
		\end{equation*}
		The first\nobreakspace bound holds for\nobreakspace all\nobreakspace \begin{math} R \ge 2 \end{math}. In~the second,
		\begin{math} K \end{math} is~any compact\nobreakspace set of~unit directions in chamber
		\begin{math} j \end{math} (\begin{math} j = 1 \end{math} in\nobreakspace \begin{math} C \end{math},
		\begin{math} j = -1 \end{math} outside \begin{math} \overline{C} \end{math}). More
		precisely, let\nobreakspace \begin{math} p = 1 + \mu \end{math}, \begin{math} b = 1/\mu \end{math} and
		let \begin{math} d_{j}(\theta) \theta \end{math} be~the unique point of~the normalized cap
		of \textbf{Proposition~\ref{prop:10-2}} on~that ray. Then, uniformly
		for\nobreakspace \begin{math} \theta \in K \end{math}, we have
		\begin{equation*}
			\frac{ju(R \theta)}{T(R)} \longrightarrow \frac{B_{j}}{p^{b} d_{j}(\theta)^{p}}.
		\end{equation*}
	\end{proposition}
	\begin{proof}
		Put $z=u_0(R\theta)$, $Z=2+|z|$ and $F(Z)=Z(\log Z)^b$.
		Proposition~\ref{prop:12-4} gives $F(Z)\le CR^p$ for large $R$.
		If $Z>R$ this gives $Z\le CT(R)$ by $\log Z\ge\log R$.
		If $Z\le R$ use $R=o(T(R))$. Compact radii are covered by continuity.
		
		On $K$ the same proposition gives $jz\to\infty$ and
		$R/\lambda_j(|z|)=d_j(\theta)+o_K(1)$. The radius $d_j$ is continuous
		by transversality and positive on $K$. Substituting
		$\lambda_j^p\sim B_j^{-1}F(Z)$ from Theorem~\ref{thm:13-1}, we get
		\begin{equation*}
			\frac{F(Z)}{R^{p}} = \frac{B_{j}}{d_{j}(\theta)^{p}} + o_{K}(1), \qquad
			\log Z + b \log \log Z = p \log R + O_{K}(1).
		\end{equation*}
		The second identity first gives $\log Z\le p\log R+O_K(1)$,
		then $\log Z=p\log R+O_K(\log\log R)$. Multiplying the first identity by
		\begin{math} (\log R/\log Z)^{b} \end{math} and using\nobreakspace \begin{math} 2/T(R) \to 0 \end{math},
		we obtain
		\begin{equation*}
			\frac{ju_{0}(R \theta)}{T(R)} = \frac{B_{j}}{p^{b} d_{j}(\theta)^{p}} + o_{K}(1).
		\end{equation*}
		Finally, by\nobreakspace \eqref{eqn:13-2} and \textbf{Proposition~\ref{prop:12-4}} we have
		\begin{math} \lvert u - u_{0} \rvert \le C_{*} + C \log^{d} (2 + R) = o(T(R)) \end{math}.
		The upper bound and the uniform limit follow for $u$, and the
		limiting coefficient has a positive minimum on every nonempty $K$.
	\end{proof}
	
	\section{Proof of the graph theorem}\label{sec:14-1}
	\begin{proof}[Proof of \textbf{Theorem~\ref{thm:1-1}}]
		Let\nobreakspace \begin{math} K_{1} = K \cap S^{6} \end{math} be~the compact\nobreakspace set of directions in
		a~closed angular subcone of chamber \begin{math} j = \pm 1 \end{math}. In proving
		the~angular estimate, we may assume that \begin{math} K_{1} \ne \varnothing \end{math}. We
		consider the~following two\nobreakspace cases.
		
		\noindent\textbf{Case 1.} At $s=\sigma_{4,3}$ take the graph from
		\textbf{Theorem~\ref{thm:13-1}}. Here $T(r)=A_s(r)$, so
		\textbf{Proposition~\ref{prop:13-1}} gives the upper bound on $|X|=r$
		and the lower bound for $ju_s(r\theta)$ on $K_1$.
		
		\noindent\textbf{Case 2.} For $0<s<\sigma_{4,3}$ we check the hypotheses
		of \textbf{Definition~\ref{def:7-1}}. By \textbf{Proposition~\ref{prop:3-1}},
		the radial roots satisfy $3/2<\gamma<\mu<\gamma_+=5-s-\gamma$.
		Choose $\gamma<\beta<\min(\mu,2\gamma-1)$. Then $c_s(\beta)<0$ and
		$2\gamma+1-\gamma_+=3\gamma-4+s>1/2$. Thus we may take
		\[
		0<e<\min\{1/4,2\gamma-1-\beta,2\gamma+1-\gamma_+\}
		\]
		small enough for \textbf{Proposition~\ref{prop:5-2}}.
		
		By \textbf{Corollary~\ref{cor:2-1}} and \textbf{Proposition~\ref{prop:4-1}}, the~comparison
		profiles have~the required signs and separation exponent\nobreakspace \begin{math} \mu \end{math}. In
		each\nobreakspace chamber \textbf{Proposition~\ref{prop:4-3}} gives a~stationary minimizing cap whose
		dilates foliate the~chamber and converge smoothly to~the cone on compact annuli. The
		\hyperlink{anchor:4-1}{meridian formulas} show that the cap has one\nobreakspace end, a~compact~core,
		minimum radius one~and area growth \begin{math} O(R^{6}) \end{math}. With~the inward
		orientation, \begin{math} Q \cdot \nu_{S_{j}} > 0 \end{math} by
		\textbf{Lemma~\ref{lem:4-1}}.
		
		Finally, since\nobreakspace \begin{math} \mu < \gamma_{+} \end{math}, we can apply
		\textbf{Lemma~\ref{lem:5-1}} to~both caps. With respect to~the common normal pointing
		into\nobreakspace \begin{math} C_{s} \end{math}, we have
		\begin{equation*}
			h_{j}(r) = j(A_{j}r^{-\gamma} + B_{j}r^{-\gamma_{+}})
			+O_{\mathrm{sc}}(r^{-2 \gamma - 1 + e}), \qquad A_{j} > 0.
		\end{equation*}
		The six scaled derivative bounds follow from the Euler derivative estimates
		in \textbf{Proposition~\ref{prop:5-2}}. Hence \textbf{Theorem~\ref{thm:8-2}}
		gives the graph with the stated symmetries, normalization and minimizing
		property. Its local convergence in measure is $L^1_{\rm loc}$ convergence
		for characteristic functions, whose $L^1$ distance on each ball equals
		the measure of the symmetric difference there. The upper bound follows
		from $(1+r)^{1+\gamma}\le(3/2)^{1+\gamma}A_s(r)$ for $r\ge2$.
		The~angular estimate on\nobreakspace \begin{math} K_{1} \end{math} gives
		\begin{math} ju_{s}(r \theta) \ge c_{K_{1}}A_{s}(r) \end{math} for\nobreakspace all sufficiently
		large\nobreakspace \begin{math} r \end{math}. This~completes the~proof.
	\end{proof}
	
	\begin{figure}[htbp]\centering
		\begin{minipage}[t]{0.48\linewidth}\centering
			{\small\bfseries Leading heights on the two axes}\par\smallskip
			\begin{adjustbox}{max width=\linewidth}
				\begin{tikzpicture}[x={(2.0cm,-0.48cm)},y={(1.25cm,0.76cm)},z={(0cm,0.94cm)},>=Latex,font=\small]
					\draw[black!35] (1.36,0,0)--(1.36,1.36,0)--(0,1.36,0);
					\draw[->] (0,0,0)--(1.69,0,0) node[right] {$|x|/R$};
					\draw[->] (0,0,0)--(0,1.67,0) node[right] {$|y|/R$};
					\draw[->] (0,0,-2.2)--(0,0,2.5) node[above] {$\widetilde z$};
					\draw[black!50,dashed] (0,0,0)--(1.35,1.125,0);
					\draw[very thick,teal!70!black] plot[variable=\t,domain=0:1.25,samples=60] (0,\t,{\t^3.4});
					\draw[very thick,orange!85!black] plot[variable=\t,domain=0:1.25,samples=60] (\t,0,{-\t^3.4});
					\node[teal!70!black,anchor=west] at (0,1.13,1.74) {$+t^p$};
					\node[orange!85!black,anchor=west] at (1.2,0,-1.69) {$-t^p$};
				\end{tikzpicture}
			\end{adjustbox}
		\end{minipage}\hfill
		\begin{minipage}[t]{0.48\linewidth}\centering
			{\small\bfseries Cylindrical blow-down}\par\smallskip
			\begin{adjustbox}{max width=\linewidth}
				\begin{tikzpicture}[x={(0.90cm,-0.16cm)},y={(0.52cm,0.26cm)},z={(0cm,0.72cm)},>=Latex,font=\small]
					\def\slope{(5/6)}
					\fill[blue!6] (0,0,-1.85)--(0,4.1,-1.85)--(4.55,4.1,-1.85)--(4.55,{4.55*\slope},-1.85)--cycle;
					\draw[->] (0,0,-1.85)--(4.95,0,-1.85) node[right]{$|x|$};
					
					\filldraw[fill=blue!18,fill opacity=0.75,draw=blue!55!black] (0,0,-1.85)--(4.55,{4.55*\slope},-1.85)--(4.55,{4.55*\slope},1.85)--(0,0,1.85)--cycle;
					\foreach \u in {1,2,3,4}{\draw[blue!45] (\u,{\u*\slope},-1.85)--(\u,{\u*\slope},1.85);}
					\foreach \h in {-1,0,1}{\draw[blue!45] (0,0,\h)--(4.55,{4.55*\slope},\h);}
					\draw[->] (0,0,-1.85)--(0,0,2.5) node[left]{$z$};\draw[orange!80!black,very thick] (0,0,0)--(4.55,{4.55*\slope},0);
					\draw[->,thin,gray!85] (0,0,-1.85)--(0,4.5,-1.85) node[below right=1pt,black,fill=white,inner sep=0.8pt]{$|y|$};
					\node[anchor=west] at (4.8,{4.55*\slope},0.8){$|y|=\alpha|x|$};
				\end{tikzpicture}
			\end{adjustbox}
		\end{minipage}
		\caption{The critical graph in orbit coordinates. On the left,
			$\widetilde z=z/(c_+T(R))$ above zero and
			$\widetilde z=z/(c_-T(R))$ below zero, where $c_j=B_jp^{-1/\mu}$.
			The two curves are the limiting axis heights at scaled radius $t$.
			The dashed line is the cone ray in the
			base. On the right, dilating all coordinates by the same factor leads in the limit to the vertical wall $|y|=\alpha|x|$. The limiting phase is
			$|y|>\alpha|x|$. The schematic plots use $p=17/5$ and $\alpha=5/6$.}\label{fig:14-1}
	\end{figure}
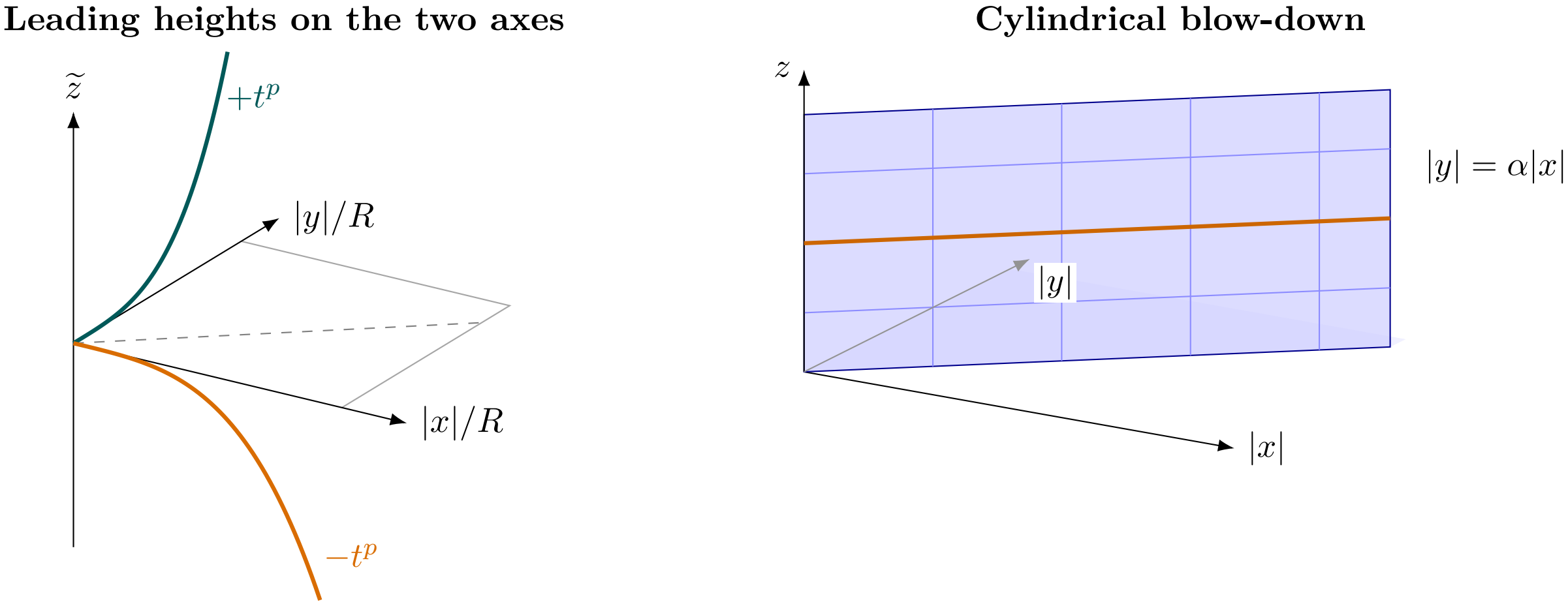
	
	To identify the two profiles in~the figure, recall from \textbf{Proposition~\ref{prop:10-2}}
	that each\nobreakspace cap used in \textbf{Proposition~\ref{prop:13-1}} has profile
	\begin{math} \lvert y \rvert = h(\lvert x \rvert ) \end{math}
	with\nobreakspace \begin{math} h(0) = 1 \end{math} when~the factors are taken in~the order appropriate
	to~that cap. With\nobreakspace \begin{math} p = 1 + \mu \end{math}, let
	\begin{math} c_{j} = B_{j}p^{-1/\mu} \end{math} for\nobreakspace \begin{math} j = \pm 1 \end{math}.
	The~ray through\nobreakspace \begin{math} (0, e_{3}) \end{math} in~the positive chamber meets its~cap at
	radius\nobreakspace \begin{math} 1 \end{math}, and~the ray through\nobreakspace \begin{math} (e_{4}, 0) \end{math}
	in~the negative chamber meets its~cap at radius\nobreakspace \begin{math} 1 \end{math}. Consequently,
	\begin{math} d_{+}(0, e_{3}) = d_{-}(e_{4}, 0) = 1 \end{math}, where~the vectors
	\begin{math} e_{3} \in \R^{3} \end{math} and\nobreakspace \begin{math} e_{4} \in \R^{4} \end{math} are
	unit vectors. For\nobreakspace any fixed\nobreakspace \begin{math} t > 0 \end{math}
	and\nobreakspace \begin{math} p = 1 + \mu \end{math}, we have
	\begin{equation*}
		\frac{T(tR)}{T(R)} = t^{p} \left(1 + \frac{\log t}{\log R} \right)^{-1/\mu} \longrightarrow t^{p}.
	\end{equation*}
	Apply \textbf{Proposition~\ref{prop:13-1}} at radius\nobreakspace \begin{math} tR \end{math} along
	both\nobreakspace rays. Multiplying by\nobreakspace \begin{math} T(tR)/T(R) \end{math} gives the~profiles on~the left
	of Figure~\ref{fig:14-1},
	\begin{equation*}
		\frac{u(0, tRe_{3})}{c_{+}T(R)} \longrightarrow t^{p}, \qquad
		\frac{u(tRe_{4}, 0)}{c_{-}T(R)} \longrightarrow -t^{p} .
	\end{equation*}
	Since\nobreakspace \begin{math} u(0) = 0 \end{math}, both~heights vanish at the\nobreakspace origin.
	
	\begin{lemma}\label{lem:14-1}
		If \begin{math} \sigma_{4, 3} < s < 1 \end{math}, then no set that~minimizes fractional
		\begin{math} s \end{math}-perimeter in every\nobreakspace ball of\nobreakspace \begin{math} \R^{8} \end{math} has
		\begin{math} C_{s} \times \R \end{math} as~a subsequential blow-down in~local measure.
	\end{lemma}
	\begin{proof}
		Suppose that $E_{R_k}=R_k^{-1}E$ converges locally in measure to
		$C_s\times\R$ for some entire minimizer $E$ and $R_k\to\infty$.
		If $F=E_R$ off a ball $B$ then $RF=E$ off $RB$. Scaling both variables
		in the perimeter gives a factor $R^{16}/R^{8+s}=R^{8-s}$ and hence
		\begin{equation*}
			P_{s}(E_{R}; B) = R^{s - 8}P_{s}(E; RB)
			\le R^{s - 8}P_{s}(RF; RB) = P_{s}(F; B).
		\end{equation*}
		Consequently each dilate minimizes in $B$. The assumed convergence is
		$L^1_{\rm loc}$ convergence of the indicators. Applying the compactness
		theorem \cite[Theorem~3.3]{CRS} after carrying $B$ to the unit ball shows
		that $C_s\times\R$ minimizes in every ball. The cylinder theorem
		\cite[Theorem~10.1]{CRS}, with base dimension seven, then gives local
		minimality of $C_s$ in $\R^7$.
		
		Fix \begin{math} v \in C_{c}^{\infty}(\Sigma_{s}) \end{math} and
		a~ball\nobreakspace \begin{math} \Omega \end{math} containing its~support. A~tubular neighborhood and
		a~cutoff on~the regular part give a~smooth extension of\nobreakspace \begin{math} v \nu \end{math}
		compactly supported in \begin{math} \Omega \setminus \{0\} \end{math}. The deformations in
		\textbf{Lemma~\ref{lem:3-1}} leave the~exterior of\nobreakspace \begin{math} \Omega \end{math} fixed.
		As\nobreakspace \begin{math} \mathcal{P} \end{math} attains its~minimum at\nobreakspace zero
		and\nobreakspace \begin{math} 0 < s < 1 \end{math}, the~lemma yields
		\begin{equation*}
			0 \le \mathcal{P}''(0) = -2 \int_{\Sigma_{s}}vJ_{s} v \, dS
			\qquad \textnormal{for every }v \in C_{c}^{\infty}(\Sigma_{s}).
		\end{equation*}
		The scalar products of the normals are unchanged under reversal.
		The last inequality therefore gives stability in the convention of
		\cite[Corollary~11.1]{DDW}, contradicting \cite[Theorem~1(3)]{threshold}
		for $s>\sigma_{4,3}$.
	\end{proof}

	\appendix
	\section{Analytic curvature estimates near the axes and at infinity}\label{app:A-1}
	We bound the curvatures of \eqref{eqn:2-2} on \(R\le 1/128\) and \(R\ge128\).
	The near-axis estimate compares the cap with a tangent quadric. At infinity we
	use the first variation at the cone, keeping a term that is strictly positive
	even when the Hardy gap vanishes. Appendices~\ref{app:B-1} and~\ref{app:C-1}
	treat the intervening compact interval.
	
	\subsection{Order bounds for the curvature and estimates at the axes}\label{subsec:A-1}
	
	All finite decimals in the estimates denote exact rationals. An interval
	calculation encloses the full range of its inputs, with all operations rounded
	outwards. In particular, a comparison of two balls certifies a strict inequality
	only if the upper endpoint of the smaller ball is below the lower endpoint of
	the larger. We use Arb arithmetic and quadrature~\cite{arb,arbint}. The script
	and the commands reproducing the bounds are specified in
	Appendix~\ref{subsec:C-2}.
	
	\begin{lemma}\label{lem:A-1}
		For\nobreakspace \begin{math} S = 0.233033 \end{math} we have
		\begin{equation*}
			0.23303 < \sigma < S < 0.234, \qquad
			0.8354 < \alpha(s) < 0.841 \quad \textnormal{for all }0 < s \le S.
		\end{equation*}
		For $0<s<1$, $0<\delta<1$ and $(1-\delta)^2+b\ge1$ with $b>0$,
		the absolute contribution from $[1-\delta,1]$ to \eqref{eqn:2-5}
		is at most $(c_3(s)+c_4(s))2^s\delta^{1+s}/(1+s)$.
	\end{lemma}
	\begin{proof}
		Put\nobreakspace \begin{math} q = (7 + S)/2 \end{math} and\nobreakspace \begin{math} \mu = (5 - S)/2 \end{math}.
		To~bound the~stationary slope from both\nobreakspace sides, set
		\begin{math} a_{0} = 0.835410199352842 \end{math} and
		\begin{equation*}
			\eta = 10^{-15}, \qquad \alpha_{\rm L} = a_{0} - \eta, \qquad \alpha_{\rm R} = a_{0} + \eta .
		\end{equation*}
		Let \(J\) be the residual in \eqref{eqn:2-5} and put
		\(\mathcal C_{43}(S)=-G_S\), with \(G_S\) as in \eqref{eqn:2-6}.
		The estimates to be verified are
		\begin{equation} \label{eqn:A-1}
			\begin{aligned}
				0.4 \eta &< J(S, \alpha_{\rm L}^{2}) < 0.5 \eta,\\
				0.4 \eta &< -J(S, \alpha_{\rm R}^{2}) < 0.5 \eta,\\
				1.7 \cdot 10^{-12} &< \mathcal{C}_{43}(S) < 2.3 \cdot 10^{-12}.
			\end{aligned}
		\end{equation}
		By Lemma~\ref{lem:2-1}, the first two signs place \(\alpha(S)\) between
		\(\alpha_{\rm L}\) and \(\alpha_{\rm R}\). By
		\cite[Propositions~6.1--6.3]{threshold}, both \(\sigma\) and \(S\) lie
		in \((0,7-2\sqrt{10})\), where \(T'(s)\le-1/100\) along the stationary
		branch as in Section~\ref{sec:2-1}. Thus
		\[
		T(S)=-2\Gamma(q)\mathcal C_{43}(S)/\Gamma(q/2)^2<0=T(\sigma)
		\quad\Longrightarrow\quad \sigma<S .
		\]
		Logarithmic convexity on \([3,4]\) gives \(\Gamma(q)\le6\), while
		\(\Gamma(q/2)\ge\int_1^2e^{-2}\,dt>1/8\). Hence
		\begin{equation*}
			0 < S - \sigma \le -100T(S) < 100 \cdot 12 \cdot 64 \cdot 2.3 \cdot 10^{-12} < 10^{-6}.
		\end{equation*}
		In\nobreakspace particular, \begin{math} \sigma > 0.23303 \end{math}. Monotonicity of~the stationary
		slope and\nobreakspace \eqref{eqn:2-7} now give
		\begin{equation*}
			0.8354 < \alpha_{\rm L} < \alpha(S) \le \alpha(s) \le \alpha(0) < 0.841
			\quad \textnormal{for all }0 < s \le S.
		\end{equation*}
		
		To prove \eqref{eqn:A-1}, fix \(s=S\). We first enclose the two residuals
		separately. Their signs locate the stationary slope. For the third inequality
		we evaluate the negative of the integral in \eqref{eqn:2-6} with the whole
		interval \([\alpha_{\rm L},\alpha_{\rm R}]\) as input. We use its identification
		with \(-G_S\) only at the stationary slope. Set
		\[
		P=(1+\alpha^2)^{-1},\quad B=1-P,\quad x=\cosh t-1,\quad
		V=\cosh(\mu t),\quad F=V\cosh t-1 .
		\]
		For\nobreakspace \begin{math} j = q - 1, q - 2 \end{math} define
		\begin{equation*}
			K_{j}(y) = (y + 2P)^{-j} \, {}_{2}F_{1}\!\left(j, \tfrac{3}{2}; 3; \tfrac{2P}{y + 2P} \right),
			\qquad D_{j} = \frac{K_{j}(x) - K_{j}(x + 2B)}{j}.
		\end{equation*}
		The substitution \begin{math} h = (1 - u)/2 \end{math} transforms the~weight
		on\nobreakspace \begin{math} S^{3} \end{math} into \begin{math} 8 \sqrt{h(1 - h)} \, dh/\pi \end{math}.
		Euler's integral~\cite[(15.6.1)]{DLMF}, in the ordinary normalization
		\({}_2F_1(a,b;c;z)=\Gamma(c)\mathbf F(a,b;c;z)\), gives
		\begin{equation*}
			K_{j}(y) = \frac{8}{\pi} \int_{0}^{1} \frac{\sqrt{h(1 - h)}}{(y + 2Ph)^{j}} \, dh .
		\end{equation*}
		Since\nobreakspace \begin{math} w_{3} = 1/2 \end{math} and
		\begin{math} \cosh t - Z = x + 2Ph + B(1 - v) \end{math}, integrating first
		in\nobreakspace \begin{math} v \end{math} gives
		\begin{equation*}
			\big \langle(\cosh t - Z)^{-j - 1} \big \rangle_{4, 3}
			= \frac{K_{j}(x) - K_{j}(x + 2B)}{2Bj} = \frac{D_{j}}{2B}.
		\end{equation*}
		The~identity \begin{math} ZV - 1 = F - V(\cosh t - Z) \end{math} gives the~following
		expression for~the radial integrand in\nobreakspace \eqref{eqn:2-6}.
		\begin{equation} \label{eqn:A-2}
			I(t) = \frac{2^{1 - q}}{2B} \bigl(FD_{q - 1} - VD_{q - 2}\bigr).
		\end{equation}
		
		To evaluate\nobreakspace \eqref{eqn:2-5}, we integrate over \begin{math} [0, 1 - \delta] \end{math} at
		a~precision of\nobreakspace \begin{math} p = 128 \end{math} bits,
		with $\delta=2^{16-p}$. For the general tail estimate in the statement,
		both hypergeometric factors in \eqref{eqn:2-4} are at most one.
		Indeed, in Euler's integral we
		have\nobreakspace \begin{math} 0 < s/2 < m/2 \end{math}, and~the factor
		\begin{math} (1 - v^{2}u)^{(n - 2 - s)/2} \end{math} lies in\nobreakspace \begin{math} [0, 1] \end{math}
		for\nobreakspace every\nobreakspace \begin{math} 0 \le u \le 1 \end{math}. The two bases in~the denominators exceed
		one on\nobreakspace \begin{math} 1 - \delta < v < 1 \end{math}. The~absolute value of~the integral
		over~the omitted interval is therefore at\nobreakspace most
		\begin{math} (c_{3}(s) + c_{4}(s))2^{s} \delta^{1 + s}/(1 + s) \end{math},
		since\nobreakspace \begin{math} 1 - v^{2} \le 2(1 - v) \end{math}.
		
		We next bound the~integrand in\nobreakspace \eqref{eqn:A-2}. On~every input interval,
		\begin{math} 2P > 1 \end{math}. As~both \begin{math} j = q - 1 \end{math}
		and\nobreakspace \begin{math} j = q - 2 \end{math} exceed \begin{math} 3/2 \end{math}, we obtain an
		upper\nobreakspace bound by dropping \begin{math} (1 - h)^{1/2} \end{math} from~the weight defining
		\begin{math} K_{j} \end{math} and extending the~integral to\nobreakspace \begin{math} h > 0 \end{math}.
		The substitution \begin{math} u = 2Ph/y \end{math} and~the inequality
		\(\mathrm B(3/2,z)\le\int_0^1(1-u)^{z-1}\,du=1/z\) for \(z>0\) give
		\begin{equation*}
			K_{j}(y) \le \frac{8}{\pi}(2P)^{-3/2}
			\mathrm{B}(3/2, j - 3/2)y^{3/2 - j}
			\le \frac{3y^{3/2 - j}}{j - 3/2}.
		\end{equation*}
		For\nobreakspace \begin{math} 0 < t < 1 \end{math} we have\nobreakspace \begin{math} x \ge t^{2}/2 \end{math},
		\begin{math} V < 6 \end{math} and
		\begin{math} 0 < F \le \cosh(3.4t) - 1 < 100t^{2} \end{math}.
		Since\nobreakspace \begin{math} 1/5 < s < 1/4 \end{math}, we have
		\begin{equation*}
			K_{q - 1}(x) \le \frac{3 \cdot 2^{1 + s/2}}{1 + s/2}t^{-2 - s} < 9t^{-2 - s}, \qquad
			K_{q - 2}(x) \le \frac{3 \cdot 2^{s/2}}{s/2}t^{-s} < 60t^{-s}.
		\end{equation*}
		Both~functions \begin{math} K_{j} \end{math} are decreasing. Together
		with\nobreakspace \begin{math} 2^{1 - q}/(2B) < 1 \end{math}, this~yields
		\begin{math} \lvert I(t) \rvert \le 10^{4}t^{-s} \end{math}.
		For\nobreakspace \begin{math} t \ge 32 \end{math}, write\nobreakspace \begin{math} D_{t} = \cosh t \end{math}. The
		two weights are even, so \begin{math} \langle Z \rangle_{4, 3} = 0 \end{math}.
		Using\nobreakspace \begin{math} \lvert Z \rvert \le 1 \end{math} and~the mean\nobreakspace value theorem, we obtain
		\begin{align*}
			\big|\langle Z(D_{t} - Z)^{-q} \rangle_{4, 3} \big|
			&= \big|\langle Z[(D_{t} - Z)^{-q} - D_{t}^{-q}] \rangle_{4, 3} \big| \le q(D_{t} - 1)^{-q - 1}.
		\end{align*}
		Since\nobreakspace \begin{math} D_{t} - 1 \ge e^{t}/4 \end{math},
		\begin{math} \cosh(\mu t) \le e^{\mu t} \end{math}
		and\nobreakspace \begin{math} q > q + 1 - \mu = 2 + s \end{math}, the two\nobreakspace terms of\nobreakspace \eqref{eqn:2-6}
		satisfy
		\begin{equation*}
			|I(t)| \le 2^{1 - q} \bigl[q4^{q + 1}e^{-(q + 1 - \mu)t} + 4^{q}e^{-qt} \bigr]
			\le 2 \cdot 10^{4}e^{-(2 + s)t} \qquad \textnormal{if }q < 4.
		\end{equation*}
		For \begin{math} \epsilon = 64^{-15} \end{math}, these~estimates bound the~total error
		outside \begin{math} [\epsilon, 32] \end{math} by
		\begin{equation} \label{eqn:A-3}
			E = \frac{10^{4} \epsilon^{1 - s}}{1 - s}
			+\frac{2 \cdot 10^{4} e^{-32(2 + s)}}{2 + s}.
		\end{equation}
		
		We evaluate the~integrals over finite intervals by complex ball quadrature in
		Arb\nobreakspace \cite{arb,arbint}. For~the gap we keep the\nobreakspace same precision and subdivide
		\begin{math} [\epsilon, 32] \end{math} at~the following points.
		\begin{equation*}
			64^{-j} \quad (j = 15, 14, \ldots, 0), \qquad 2, 4, 8, 16, 32.
		\end{equation*}
		To evaluate \(K_j(y)\) close to the singular endpoint, set
		\(z=2P/(y+2P)\), \(w=y/(y+2P)\), and \(h=3/2\). When \(|w|<3/5\)
		we use the connection formula~\cite[(15.8.4)]{DLMF} in the form
		\begin{align*}
			{}_{2}F_{1}(j, h; 3; z)
			&= \frac{2 \Gamma(h - j)}{\Gamma(3 - j)\Gamma(h)}
			{}_{2}F_{1}(j, h; j - h + 1; w)\\
			& \quad +\frac{2 \Gamma(j - h)}{\Gamma(j)\Gamma(h)}w^{h - j}
			{}_{2}F_{1}(3 - j, h; h - j + 1; w).
		\end{align*}
		Here \(h-j\) is nonintegral. On a complex quadrature box requiring
		analyticity, the power \(w^{h-j}\) must avoid the principal cut. This
		also excludes \(z\in[1,\infty)\). Otherwise, when the small-\(w\) test
		fails, we use the original Gauss function and check its cut directly.
		The principal powers of the denominator bases are checked in both cases.
		Each formula agrees with the real integrand on the corresponding real segment.
		To avoid cancellation for small \(t\), the code uses
		\begin{math} x = 2\sinh^{2}(t/2) \end{math} and
		\(F=2\sinh^2(\mu t/2)+xV\).
		
		At \(p=128\) bits the parameters of the quadrature are
		\[
		\begin{array}{lccc}
			&\text{absolute and relative tolerance}&\text{depth limit}&\text{evaluation limit}\\
			\texttt{aperture\_integral}&2^{40-p}&2p&100000\\
			\texttt{midpoint\_gap}&\eta/10&p&100000
		\end{array}
		\]
		The limits apply to each integral separately. Only the returned balls
		enter the proof. The command \verb|python3 bdg_range.py --coverage| checks
		finiteness and containment of zero in the imaginary component of each
		quadrature result. For the gap we sum the twenty real enclosures, enlarge
		by \([-E,E]\) from \eqref{eqn:A-3}, and change sign. The comparisons in
		\eqref{eqn:A-1} include both endpoint errors.
	\end{proof}
	
	To determine the~signs of~the two~curvatures near~the axes, we use the~vanishing of~the
	quadratic term in~the expansion of~the profile there.
	
	\begin{proposition}\label{prop:A-1}
		If\nobreakspace \begin{math} 0 < s \le \sigma \end{math}, then the~stationary slope satisfies
		\begin{math} 0.835 < \alpha(s) < 0.841 \end{math}. For
		\begin{math} 0 \le R \le 1/128 \end{math}, the~curvatures in\nobreakspace \eqref{eqn:2-2} satisfy
		\begin{equation*}
			H_{43}(s, R)/\pi^{3} < -0.134, \qquad H_{34}(s, R)/\pi^{3} < -0.047 .
		\end{equation*}
	\end{proposition}
	
	\begin{proof}
		
		We retain the~notation \begin{math} g = g_{b} \end{math},
		\begin{math} G = G_{mn} \end{math} and \begin{math} P = (Re_{m}, g(R)e_{n}) \end{math}
		from\nobreakspace \eqref{eqn:2-1}--\eqref{eqn:2-2}. By \textbf{Lemma~\ref{lem:A-1}},
		\begin{math} s < 0.234 \end{math} and \begin{math} 0.835 < \alpha(s) < 0.841 \end{math}.
		Thus \begin{math} 0.69 < d < 0.75 \end{math}, \begin{math} 0 < b < 1.44 \end{math}
		and\nobreakspace \begin{math} 0 < c < 2.1 \end{math} for~either order of~the factors.
		Let \(a=1/128\), \(q=(7+s)/2\), \(\eta(S)=(1+cS)^{-d}\), and
		\(T=g(R)\). The choice \(dc=b\) gives
		\[
		\frac{d}{dS}\bigl(bS+\eta(S)\bigr)=b[1-(1+cS)^{-1-d}]\ge0,\qquad
		g(R)^2=1+\tfrac12 b(1+d)cR^4+O(R^6).
		\]
		In particular \(g\ge1\).
		
		To compare the~cap with a~quadric, retain the term\nobreakspace \begin{math} b|x|^{2} \end{math}
		in\nobreakspace \begin{math} g(\lvert x \rvert )^{2} \end{math} and replace
		\begin{math} \eta(|x|^{2}) \end{math} by~its affine tangent
		at\nobreakspace \begin{math} x = Re_{m} \end{math}. Since
		\begin{math} \eta'(R^{2}) = -b(1 + cR^{2})^{-1 - d} \end{math}, the~resulting height has
		square
		\begin{equation*}
			h(x)^{2} = b|x|^{2} + \eta(R^{2}) - 2b \ell(x_{m} - R),
			\qquad \ell = R(1 + cR^{2})^{-1 - d}.
		\end{equation*}
		Thus \begin{math} h^{2} \end{math} and\nobreakspace \begin{math} g^{2} \end{math} agree to first\nobreakspace order
		at~the point of comparison. Set \begin{math} M_{0} = \eta(R^{2}) + 2bR \ell \end{math}
		and\nobreakspace \begin{math} C = M_{0} - b \ell^{2} \end{math}. Then
		\begin{math} h(x)^{2} = b|x - \ell e_{m}|^{2} + C \end{math}. Since
		\begin{math} y = cR^{2} \le ca^{2} < 2d - 1 \end{math}, we have
		\begin{equation*}
			M_{0} = \frac{1 + (1 + 2d)y}{(1 + y)^{1 + d}} \ge \frac{(1 + y)^{2}}{(1 + y)^{1 + d}} \ge 1,
			\qquad C \ge 1 - ba^{2} > 0 .
		\end{equation*}
		Let\nobreakspace \begin{math} E = \{\lvert z \rvert > h(x)\} \end{math},
		\begin{math} A = (n - s)/2 \end{math} and\nobreakspace \begin{math} B = m/2 \end{math}. Define
		
		\begin{equation*}
			I(t) = \int_{0}^{1}u^{A - 1}(1 - u)^{B - 1} \phi((1 + t)u - t) \, du, \quad
			\phi(v) = \sgn (v)|v|^{s}, \quad
			K = \frac{2^{1 - s} \Gamma((1 - s)/2)}{s \Gamma(A)\Gamma(B)} .
		\end{equation*}
		
		Expanding the~defining function\nobreakspace \begin{math} |z|^{2} - h(x)^{2} \end{math} along a~ray
		through\nobreakspace \begin{math} P \end{math} gives the linear\nobreakspace term
		\begin{math} 2t B_{0} \cdot \omega \end{math} and~the quadratic
		term\nobreakspace \begin{math} t^{2} Q(\omega) \end{math}, where
		\begin{math} B_{0} = (-b(R - \ell)e_{m}, Te_{n}) \end{math} and
		\begin{math} Q(\omega) = |\omega_{z}|^{2} - b|\omega_{x}|^{2} \end{math}. The~quadratic ray
		formula\nobreakspace \eqref{eqn:2-3}, with linear
		coefficient\nobreakspace \begin{math} 2B_{0} \cdot \omega \end{math} and quadratic
		coefficient\nobreakspace \begin{math} Q(\omega) \end{math}, gives
		\begin{equation*}
			H_{s}[E](P) = -\frac{2^{-s}}{s} \int_{S^{6}} \phi(Q(\omega))|B_{0} \cdot \omega|^{-s} \, d \omega.
		\end{equation*}
		Let\nobreakspace \begin{math} L = \lvert B_{0} \rvert \end{math}, \begin{math} e = B_{0}/L \end{math},
		\begin{math} M = \operatorname{diag}(-bI_{m}, I_{n}) \end{math},
		\begin{math} D = A + B = (7 - s)/2 \end{math} and\nobreakspace \begin{math} \gamma = s/2 \end{math}.
		Set\nobreakspace \begin{math} \kappa = bC/L^{2} \end{math}. Since
		\begin{math} T^{2} = C + b(R - \ell)^{2} \end{math}, we have
		\begin{math} 0 \le \kappa \le b \end{math}, including the~cone
		case\nobreakspace \begin{math} C = 0 \end{math}. For\nobreakspace \begin{math} D_{t} = I - tM \end{math} and real
		\begin{math} t \end{math} sufficiently close to\nobreakspace zero, a~direct calculation yields
		\begin{equation*}
			e^{T}D_{t}^{-1}e = \frac{1}{L^{2}} \left(\frac{b^{2}(R - \ell)^{2}}{1 + bt} + \frac{T^{2}}{1 - t} \right)
			= \frac{1 + \kappa t}{(1 - t)(1 + bt)} .
		\end{equation*}
		Put \begin{math} J_{s} = \int_{S^{6}}|e \cdot \omega|^{-s}d \omega \end{math}. We compute
		the~integral of \begin{math} |e \cdot X|^{-s} \exp (-X^{T}D_{t}X) \end{math} over
		\begin{math} \mathbb{R}^{7} \end{math} both in polar\nobreakspace coordinates and by~the substitution
		\begin{math} X = D_{t}^{-1/2}Y \end{math} followed by a~rotation. Dividing by~its value
		at\nobreakspace \begin{math} t = 0 \end{math}, which equals
		\begin{math} \Gamma(D)J_{s}/2 = \pi^{3} \Gamma((1 - s)/2) \end{math}, gives
		\begin{align*}
			\frac{1}{J_{s}} \int_{S^{6}} \frac{|e \cdot \omega|^{-s}}{(1 - tQ(\omega))^{D}} \, d \omega
			&= (\det D_{t})^{-1/2}(e^{T}D_{t}^{-1}e)^{-\gamma}\\
			&= (1 - t)^{-A}(1 + bt)^{-(B - \gamma)}(1 + \kappa t)^{-\gamma}.
		\end{align*}
		For \(a_1,a_2>0\), let \(\beta_{a_1,a_2}\) be the probability density
		\(u^{a_1-1}(1-u)^{a_2-1}/\mathrm B(a_1,a_2)\) on \((0,1)\).
		If \(D(u)=d_0(1-u)+d_1u\) with \(d_i>0\), the substitution
		\(v=d_1u/D(u)\) gives \(1-v=d_0(1-u)/D(u)\) and \(v'=d_0d_1/D(u)^2\).
		Consequently
		\[
		\int_0^1\beta_{a_1,a_2}(u)D(u)^{-a_1-a_2}\,du=d_1^{-a_1}d_0^{-a_2}.
		\]
		Let \begin{math} c_{*}(v) = b(1 - v) + \kappa v \end{math} and
		\begin{math} q_{*}(u, v) = u - (1 - u)c_{*}(v) \end{math}. Apply the~preceding identity
		first in\nobreakspace \begin{math} u \end{math} with
		\begin{math} (d_{0}, d_{1}) = (1 + tc_{*}(v), 1 - t) \end{math}, then
		in\nobreakspace \begin{math} v \end{math} with
		\begin{math} (d_{0}, d_{1}) = (1 + bt, 1 + \kappa t) \end{math}. This~gives
		\begin{equation*}
			\int_{0}^{1}\!\int_{0}^{1}
			\frac{\beta_{A, B}(u) \beta_{\gamma, B - \gamma}(v)}
			{(1 - tq_{*}(u, v))^{D}} \, du \, dv
			= (1 - t)^{-A}(1 + bt)^{-(B - \gamma)}(1 + \kappa t)^{-\gamma}.
		\end{equation*}
		The~arguments \begin{math} Q, q_{*} \end{math} both~take values
		in\nobreakspace \begin{math} [-b, 1] \end{math}.
		For\nobreakspace \begin{math} \lvert t \rvert \max (1, b) < 1 \end{math}, comparison of~the uniformly
		convergent binomial series shows that all their~moments agree under~the respective
		probability measures. Uniform polynomial approximation then gives equality of~the integrals
		of\nobreakspace \begin{math} \phi \end{math}. The~integral in\nobreakspace \begin{math} u \end{math} equals
		\begin{math} I(c_{*}(v))/\mathrm{B}(A, B) \end{math}, so the~ray formula becomes
		\begin{equation*}
			H_{s}[E](P)/\pi^{3} = -K L^{-s} \int_{0}^{1} I(c_{*}(v)) \beta_{\gamma, B - \gamma}(v) \, dv .
		\end{equation*}
		For fixed\nobreakspace \begin{math} u \in [0, 1] \end{math}, the~argument
		\begin{math} u - t(1 - u) \end{math} decreases as\nobreakspace \begin{math} t \end{math} increases.
		As\nobreakspace \begin{math} \phi \end{math} is increasing, this~gives
		\begin{math} I(c_{*}(v)) \ge I(b) \end{math} in~view
		of\nobreakspace \begin{math} c_{*}(v) \le b \end{math}. The~prefactor \begin{math} -K L^{-s} \end{math}
		reverses the~inequality. Since\nobreakspace \begin{math} L \ge 1 \end{math}, the~curvature divided
		by\nobreakspace \begin{math} \pi^{3} \end{math} is at\nobreakspace most \begin{math} \max (0, -KI(b)) \end{math}.
		
		\par\smallskip\noindent\textit{Uniform tangent curvature.} At~the point
		\begin{math} (e_{m}, \sqrt{b} \, e_{n}) \end{math} on~the cone we
		have\nobreakspace \begin{math} \kappa = 0 \end{math} in~the preceding calculation. By
		\textbf{Lemma~\ref{lem:2-1}} the~curvature also vanishes at~the reciprocal slope, obtained
		by interchanging the two\nobreakspace factors and taking the~complement. In\nobreakspace either order the~integral
		identity reads
		\begin{equation*}
			\int_{0}^{1} I(b(1 - v)) \beta_{\gamma, B - \gamma}(v) \, dv = 0.
		\end{equation*}
		The function\nobreakspace \begin{math} \phi \end{math} is absolutely continuous on bounded intervals and
		has derivative\nobreakspace \begin{math} s|t|^{s - 1} \end{math} away from\nobreakspace zero.
		For\nobreakspace \begin{math} 0 \le v \le b \end{math} define
		\begin{equation*}
			F(v) = s \int_{0}^{1}u^{A - 1}(1 - u)^{B} |(1 + v)u - v|^{s - 1} \, du .
		\end{equation*}
		By absolute continuity and Tonelli's theorem, we have
		\begin{math} I(l) - I(h) = \int_{l}^{h}F(v) \, dv \end{math}
		for\nobreakspace \begin{math} 0 \le l < h \le b \end{math}. Since\nobreakspace \begin{math} A > 1 \end{math}
		and\nobreakspace \begin{math} B > 0 \end{math}, the
		function\nobreakspace \begin{math} u^{A - 1}(1 - u)^{B} \end{math} attains its~maximum
		at\nobreakspace \begin{math} (A - 1)/(A + B - 1) \end{math}. Hence
		\begin{equation*}
			M = \left(\frac{A - 1}{A + B - 1} \right)^{A - 1} \left(\frac{B}{A + B - 1} \right)^{B},
			\qquad F(v) \le \frac{sM}{1 + v} \int_{-v}^{1} |z|^{s - 1}dz = M \frac{1 + v^{s}}{1 + v}.
		\end{equation*}
		Put\nobreakspace \begin{math} \rho = b/(1 + b) \end{math} and
		\begin{math} M_{1} = M(1 + \max (1, b^{s})) \end{math}. Integrating the~bound
		for\nobreakspace \begin{math} F \end{math} gives
		\begin{equation*}
			0 \le I(b(1 - v)) - I(b) \le -M_{1} \log (1 - \rho v)
			= M_{1} \sum_{k = 0}^{\infty} \frac{(\rho v)^{k + 1}}{k + 1}.
		\end{equation*}
		By~the cone identity and~the beta moment
		\begin{math} \int_{0}^{1} v^{k + 1} \beta_{\gamma, B - \gamma}(v) \, dv = (s/m)(1 + \gamma)_{k}/(1 + B)_{k} \end{math},
		we have
		\begin{equation*}
			0 \le -\frac{I(b)}{s} \le \frac{bM_{1}}{m(1 + b)} \sum_{k = 0}^{\infty}
			\frac{\rho^{k}(1 + \gamma)_{k}}{(1 + B)_{k}(k + 1)}
			\le \frac{b}{m} M_{1} S_{\rm ref} .
		\end{equation*}
		Since \begin{math} (1 + \gamma)_{k} \le (1 + B)_{k} \end{math}
		and\nobreakspace \begin{math} 0 < \rho < 1 \end{math}, we may take
		\begin{equation*}
			S_{\rm ref} = \frac{1}{1 + b} \left(\sum_{k = 0}^{20}
			\frac{\rho^{k}(1 + \gamma)_{k}}{(1 + B)_{k}(k + 1)}
			+\frac{\rho^{21}}{1 - \rho} \right).
		\end{equation*}
		It follows that the tangent curvature divided by\nobreakspace \begin{math} \pi^{3} \end{math} is
		bounded\nobreakspace above by
		\begin{equation*}
			T_{\rm ref} = \frac{2^{1 - s} \Gamma((1 - s)/2)}{\Gamma(A)\Gamma(B)}
			\frac{b}{m} M_{1} S_{\rm ref} .
		\end{equation*}
		The~estimate remains regular at\nobreakspace \begin{math} s = 0 \end{math}, although we have used
		the~ray integrals for~the cap and~the cone only for\nobreakspace \begin{math} s > 0 \end{math}.
		
		\par\smallskip\noindent\textit{Comparison of the two~layers.}
		Write\nobreakspace \begin{math} Y = (x, z) \end{math}, \begin{math} r = \lvert x \rvert \end{math},
		\begin{math} t = \lvert z \rvert \end{math} and
		\begin{math} \delta = g(r)^{2} - h(x)^{2} = \eta(r^{2}) - M_{0} + 2b \ell x_{m} \end{math}.
		Write \(\mathcal P\) and \(\mathcal N\) for the integrals of
		\(2\pi^{-3}|Y-P|^{-7-s}\) on \(E\setminus G\) and \(G\setminus E\),
		respectively. They are supported where \(\delta>0\) and \(\delta<0\).
		The difference of the signed densities is \(2(\chi_E-\chi_G)\), so
		\begin{equation*}
			\frac{H_{s}[G](P)}{\pi^{3}}
			= \frac{H_{s}[E](P)}{\pi^{3}} + \mathcal{P} - \mathcal{N}
			\le T_{\rm ref} + \mathcal{P} - \mathcal{N} .
		\end{equation*}
		Since~the surfaces have first-order contact at\nobreakspace \begin{math} P \end{math}, the~integral
		of~the absolute value near~that point is bounded by
		\begin{equation*}
			C \int_{0}^{\epsilon} u^{5 + 2 - 7 - s} \, du = \frac{C \epsilon^{1 - s}}{1 - s}.
		\end{equation*}
		The~integral at\nobreakspace infinity converges because \begin{math} s > 0 \end{math}.
		
		For\nobreakspace \begin{math} r \le 8R \end{math} the~largest eigenvalue of~the Hessian
		of\nobreakspace \begin{math} \eta(|x|^{2}) \end{math} is
		\begin{math} -2b[1 - (1 + 2d)cr^{2}](1 + cr^{2})^{-2 - d} \le 0 \end{math},
		since\nobreakspace \begin{math} (1 + 2d)c(8a)^{2} < 1 \end{math}. Concavity
		gives\nobreakspace \begin{math} \delta \le 0 \end{math}. For\nobreakspace \begin{math} r \ge 8R \end{math}, we
		use\nobreakspace \begin{math} M_{0} \ge 1 \end{math}, \begin{math} \ell \le R \end{math} and~the
		concavity of\nobreakspace \begin{math} (1 - y)^{d} \end{math}
		at\nobreakspace \begin{math} y = cr^{2}/(1 + cr^{2}) \end{math} to~obtain
		\begin{align*}
			\delta \le 2bRr - \frac{br^{2}}{1 + cr^{2}}
			\le \begin{cases}2bRr - br^{2}/4 \le 0, &\textnormal{if }8R \le r \le 1,\\
				2bar - b/4, &\textnormal{if }r \ge 1 .
			\end{cases}
		\end{align*}
		It follows that on~the positive layer we have\nobreakspace \begin{math} r \ge 1/(8a) = 16 \end{math}
		and~the difference of~the squared heights satisfies
		\begin{math} \delta \le 2bar \le 3ar \end{math}. Since
		\begin{math} t^{2} \le g^{2} \le br^{2} + 1 \le (1.44 + 16^{-2})r^{2} \end{math} there, we
		have \begin{math} t^{n - 2} \le (3/2)r^{n - 2} \end{math} and
		\begin{math} |Y - P|^{-7 - s} \le (r - a)^{-7 - s} \le 1.1r^{-7 - s} \end{math}. By~using
		\begin{math} 2t^{n - 1}dt = t^{n - 2}d(t^{2}) \end{math} and
		\begin{math} |S^{m - 1}||S^{n - 1}|/\pi^{3} = 8 \end{math}, we obtain
		\begin{equation*}
			\mathcal{P} \le 40a \int_{1/(8a)}^{\infty} r^{-2 - s}dr
			= \frac{40a(8a)^{1 + s}}{1 + s} \le 5/256 .
		\end{equation*}
		
		\par\smallskip\noindent\textit{Estimate of the negative layer.} Write
		\begin{math} x = Re_{m} + \rho \omega \end{math},
		\begin{math} u = \omega \cdot e_{m} \end{math} and
		\begin{math} D_{0} = (1 + ca^{2})^{-1 - d} \end{math}.
		For\nobreakspace \begin{math} 0 \le R \le a \end{math}, \begin{math} \rho \in [l, h] \end{math}
		and\nobreakspace \begin{math} u \in [u_{0}, u_{1}] \end{math}, we have
		\begin{equation*}
			p_{-} = ah \min (u_{0}, 0) \le R \rho u \le ah \max (u_{1}, 0) = p_{+}, \qquad \ell \rho u \le p_{+} .
		\end{equation*}
		It follows that
		\begin{math} |x|^{2} \ge Z = \max ((l - a)_{+}^{2}, l^{2} + 2p_{-}) \end{math} and
		\begin{math} ||x|^{2} - R^{2}| \le D_{*} = \max (|l^{2} + 2p_{-}|, |h^{2} + 2p_{+}|) \end{math}.
		Taylor's formula gives, for\nobreakspace some \begin{math} \xi \end{math} between
		\begin{math} R^{2} \end{math} and\nobreakspace \begin{math} |x|^{2} \end{math},
		\begin{align*}
			-\delta &= \eta(R^{2}) - 2b \ell \rho u - \eta(|x|^{2})\\
			&= b(1 + cR^{2})^{-1 - d} \rho^{2} - \tfrac{1}{2} b(1 + d)c(1 + c \xi)^{-2 - d}(|x|^{2} - R^{2})^{2} .
		\end{align*}
		Combining the two expressions, we obtain
		\begin{equation*}
			(-\delta)_{+} \ge W = \max \left(0, \, \eta(a^{2}) - 2bp_{+}-\eta(Z), \,
			bD_{0}l^{2} - \tfrac{1}{2} b(1 + d)cD_{*}^{2} \right).
		\end{equation*}
		Set \begin{math} T_{1} = \sqrt{1 + ba^{2}} \end{math} and
		\begin{math} H = \sqrt{T_{1}^{2} + bh^{2} + 2ba(1 - D_{0})h} \end{math}. Since
		\begin{math} h(x)^{2} = T^{2} + b \rho^{2} + 2b(R - \ell) \rho u \end{math}, the~heights
		of~all source points in~the negative layer lie in\nobreakspace \begin{math} [1, H] \end{math},
		and\nobreakspace \begin{math} 1 \le T \le T_{1} \end{math}. The~squared distance is at\nobreakspace most
		\begin{equation*}
			D_{h}(w) = h^{2} + (H - 1)^{2} + 2HT_{1}w
		\end{equation*}
		when \begin{math} 1 - \cos \theta \in [v, w] \end{math},
		where\nobreakspace \begin{math} \theta \end{math} is measured from\nobreakspace \begin{math} e_{n} \end{math} in~the
		second\nobreakspace factor. We omit \begin{math} \rho > 3 \end{math} and use the~grids
		\begin{math} \rho_{i} = 3(i/320)^{2} \end{math},
		\begin{math} v_{i} = 2(i/320)^{4} \end{math} (\begin{math} 0 \le i \le 320 \end{math})
		and\nobreakspace \begin{math} u_{k} = k/4 \end{math} (\begin{math} -4 \le k \le 4 \end{math}). Writing
		\begin{math} \zeta = t^{2} \end{math}, we obtain on~each cell
		\begin{equation*}
			\int_{g(r)^{2}}^{\max (g(r)^{2}, h(x)^{2})}
			\frac{\zeta^{(n - 2)/2} \, d \zeta}{(\rho^{2} + (\sqrt{\zeta} - T)^{2} + 2 \sqrt{\zeta} T(1 - \cos \theta))^{q}}
			\ge (-\delta)_{+}D_{h}(w)^{-q} \ge W D_{h}(w)^{-q}.
		\end{equation*}
		Since \begin{math} 2t^{n - 1}dt = \zeta^{(n - 2)/2}d \zeta \end{math}, integration over~the
		remaining variables yields
		\begin{equation*}
			\mathcal{N} \ge C_{mn} \sum
			(h - l)l^{m - 1} \left(\int_{u_{0}}^{u_{1}}w_{m}(u) \, du \right)W
			(w - v)[v(2 - w)]^{(n - 3)/2}D_{h}(w)^{-q}.
		\end{equation*}
		Here we sum over~all \begin{math} 320 \times 8 \times 320 \end{math} triples of intervals
		for \begin{math} \rho, u, 1 - \cos \theta \end{math}. The~angular density
		in\nobreakspace \begin{math} z \end{math}, apart from~its sphere area, is
		\begin{math} [v'(2 - v')]^{(n - 3)/2}dv' \end{math}
		for\nobreakspace \begin{math} v' = 1 - \cos \theta \end{math}. For\nobreakspace \begin{math} [v, w] \end{math}, we
		have \begin{math} v'(2 - v') \ge v(2 - w) \end{math}. If\nobreakspace \begin{math} n = 3 \end{math},
		then the~density is equal to\nobreakspace one, including on~the intervals adjacent to~the poles.
		The~constants \begin{math} C_{43} = 4 \end{math}
		and\nobreakspace \begin{math} C_{34} = 16/\pi \end{math} are~the respective values of
		\begin{math} |S^{m - 1}||S^{n - 2}|/\pi^{3} \end{math}. By integrating the~spherical
		surface measure, we see that the fraction
		\begin{math} \int_{-1}^{u} w_{m}(t) \, dt \end{math} of~the area of~the sphere
		is\nobreakspace \begin{math} (1 + u)/2 \end{math} when\nobreakspace \begin{math} m = 3 \end{math} and
		\begin{math} 1/2 + (\arcsin(u) + u \sqrt{1 - u^{2}})/\pi \end{math}
		when\nobreakspace \begin{math} m = 4 \end{math}.
		
		The command \verb|python3 bdg_range.py --tip| uses 100-bit ball arithmetic.
		For \(i=0,\dots,23\) it uses the full input box
		\[
		s\in[i/100,(i+1)/100],\qquad \alpha\in[0.835,0.841].
		\]
		We evaluate \(b=\alpha^2\) or \(b=\alpha^{-2}\) according to the phase.
		The boxes cover the stationary branch by Lemma~\ref{lem:A-1}. The endpoints
		\(s=0\) and \(s=0.24\) are used only in the regular bounds on \(T_{\rm ref}\)
		and the finite sum. If
		\begin{math} \underline{\mathcal{N}}_{i} \end{math} is~the lower endpoint for~the
		finite\nobreakspace sum and\nobreakspace \begin{math} \overline{T}_{i} \end{math} the~upper endpoint
		for\nobreakspace \begin{math} T_{\rm ref} \end{math}, we obtain
		\begin{equation*}
			-\frac{H_{s}[G](P)}{\pi^{3}} \ge
			\min_{0 \le i < 24} \left(\underline{\mathcal{N}}_{i} - \overline{T}_{i} - \frac{5}{256} \right).
		\end{equation*}
		For each radial cell \([l,h]\) the sum factors because \(W\) is
		independent of the second angle and \(D_h\) is independent of \(u\).
		Thus the routine multiplies the weighted sum of the eight values of \(W\)
		by the sum over the \(320\) angular cells in the second factor. It then
		multiplies by \((h-l)l^{m-1}\), sums over the \(320\) radial cells, and
		multiplies by \(C_{mn}\). For each row, \texttt{check\_tip\_range}
		verifies integer bounds
		\[
		L_{mn}\le\big\lfloor10^9\underline{\mathcal N}_i\big\rfloor,
		\qquad U_{mn}\ge\big\lceil10^9\overline T_i\big\rceil .
		\]
		The resulting bounds are listed below. {\scriptsize\setlength{\arraycolsep}{3pt}
			\[
			\begin{array}{rrrrr@{\qquad}rrrrr}
				\toprule
				i &L_{43} &U_{43} &L_{34} &U_{34} &i &L_{43} &U_{43} &L_{34} &U_{34}\\
				\midrule
				0 &442294045 &264134219 &432406730 &349561122 &12 &474595948 &307233622 &485505448 &409236113\\
				1 &444588605 &267243219 &436297632 &353912270 &13 &477803649 &311471941 &490631071 &415050433\\
				2 &446949990 &270437802 &440277513 &358364376 &14 &481099990 &315826633 &495878438 &421016299\\
				3 &449379711 &273711065 &444348592 &362920718 &15 &484487227 &320302175 &501250910 &427139308\\
				4 &451879301 &277065696 &448513212 &367584718 &16 &487967748 &324903264 &506752009 &433425324\\
				5 &454450364 &280504503 &452773790 &372359955 &17 &491543958 &329634837 &512385348 &439880502\\
				6 &457094558 &284030416 &457132824 &377250151 &18 &495218326 &334502090 &518154643 &446511308\\
				7 &459813598 &287646878 &461592898 &382259194 &19 &498993446 &339510485 &524063843 &453324529\\
				8 &462609259 &291361820 &466156678 &387391153 &20 &502872005 &344665779 &530116922 &460327311\\
				9 &465483377 &295175302 &470826922 &392650282 &21 &506856790 &349974030 &536318028 &467527152\\
				10 &468437865 &299089270 &475606483 &398041018 &22 &510950685 &355441630 &542671528 &474931957\\
				11 &471474709 &303107419 &480498309 &403568004 &23 &515156711 &361075321 &549181797 &482550054\\
				\bottomrule
			\end{array}
			\]}
		In\nobreakspace both orders, the~minimum of\nobreakspace \begin{math} L_{mn} - U_{mn} \end{math} occurs
		at\nobreakspace \begin{math} i = 23 \end{math}. Since \begin{math} 10^{9}(5/256) = 19531250 \end{math},
		subtraction gives\nobreakspace \begin{math} 134550140 \end{math} and\nobreakspace \begin{math} 47100493 \end{math},
		respectively. Dividing by\nobreakspace \begin{math} 10^{9} \end{math} proves the two strict
		inequalities.
		
	\end{proof}
	
	\subsection{The curvature expansion at a stationary cone}\label{subsec:A-2}
	We first give a boundary integral formula valid for both the cap and
	its rescalings, including the cone. It fixes the orientation in the
	computations below.
	
	\begin{lemma}\label{lem:A-2}
		Let \(0<s<1\), \(q=(7+s)/2\), and let \(m,n\) be either ordering of
		\(4,3\). For \(b,x,d>0\) and \(a\ge0\), set
		\[
		f(v)=\sqrt{bv^2+a(v^2+x)^{-d}},\qquad
		D_f=\{(y,z):|z|>f(|y|)\}.
		\]
		Fix \(R>0\), put \(T=f(R)\), \(P_f=(Re_m,Te_n)\), and let
		\(U=\omega\cdot e_m,\ V=\vartheta\cdot e_n\) for
		\((\omega,\vartheta)\in S^{m-1}\times S^{n-1}\). With the normalized
		average of Lemma~\ref{lem:2-1}, set
		\[
		\begin{aligned}
			D&=(v-R)^2+(f(v)-T)^2+2vR(1-U)+2f(v)T(1-V),\\
			N&=f(v)-(v-RU)f'(v)-TV,\\
			I(f)&=\int_0^\infty v^{m-1}f(v)^{n-1}
			\langle ND^{-q}\rangle_{m,n}\,dv .
		\end{aligned}
		\]
		The integral converges absolutely and
		\begin{equation}\label{eqn:A-div}
			-s H_s[D_f](P_f)
			=-2\int_{\partial D_f}\frac{(Y-P_f)\cdot\nu_{D_f}(Y)}{|Y-P_f|^{7+s}}\,dS_Y
			=16\pi^3 I(f),
		\end{equation}
		where \(\nu_{D_f}\) is the outward unit normal.
	\end{lemma}
	\begin{proof}
		Write \(Y=(v\omega,f(v)\vartheta)\) on the boundary. Then
		\[
		|Y-P_f|^2=D,\quad
		\nu_{D_f}\,dS_Y=(f'\omega,-\vartheta)v^{m-1}f^{n-1}\,dv\,d\omega\,d\vartheta,
		\quad (Y-P_f)\cdot(f'\omega,-\vartheta)=-N.
		\]
		Near \(P_f\) the normal component of \(Y-P_f\) is \(O(|Y-P_f|^2)\),
		giving the radial majorant \(Cr^{-s}\) in six surface dimensions.
		For large \(v\), \(f(v)=O(v)\) and \(f'(v)=O(1)\), so the majorant
		there is \(Cv^{5+1-7-s}\). At \(v=0\) we have either a smooth cap
		or a cone point at positive distance from \(P_f\).
		
		Apply the divergence theorem to \(X=(Y-P_f)|Y-P_f|^{-7-s}\) in
		each phase, giving the exterior weight \(+1\) and the interior weight
		\(-1\). Since \(\operatorname{div}X=-s|Y-P_f|^{-7-s}\), the two fluxes
		on the interface sum to \(-2X\cdot\nu_{D_f}\). On the sphere of radius
		\(h\) about \(P_f\), subtraction of the tangent halfspace leaves a
		fraction \(O(h)\) of its area and hence flux \(O(h^{1-s})\). The outer
		sphere of radius \(L\) contributes \(O(L^{-s})\). In the cone case an
		additional sphere about the vertex has flux \(O((h')^6)\) as its
		radius \(h'\) tends to zero. Passing to the limits and using
		\(|S^{m-1}||S^{n-1}|=8\pi^3\) proves \eqref{eqn:A-div}.
	\end{proof}
	
	At large radii the cap approaches the stationary cone. We keep the
	finite-radius correction to the radial Jacobi coefficient in the following
	expansion.
	
	\begin{proposition}\label{prop:A-2}
		Suppose that\nobreakspace \begin{math} 0 < s < 0.234 \end{math} and
		\begin{math} 0.835 < \alpha_{4, 3}(s) < 0.841 \end{math}. For~either order of~the factors,
		let\nobreakspace \begin{math} b, c, d \end{math} be defined as\nobreakspace in\nobreakspace \eqref{eqn:2-1}.
		Set\nobreakspace \begin{math} \alpha = \sqrt{b} \end{math}, \begin{math} k = 1 + b \end{math},
		\begin{math} q = (7 + s)/2 \end{math}, \begin{math} \mu = 2d + 1 \end{math}
		and\nobreakspace \begin{math} p = 2d + 2 \end{math}. For\nobreakspace \begin{math} R \ge 128 \end{math} define
		\begin{equation*}
			x = (cR^{2})^{-1}, \quad \varepsilon = c^{-d}R^{-p}, \quad
			\psi(r) = (r^{2} + x)^{-d}, \quad g(r)^{2} = br^{2} + a \psi(r).
		\end{equation*}
		For \begin{math} Y = (y, z) \in \R^{m} \times \R^{n} \end{math} let
		\begin{math} H(a) = H_{s}[\{\lvert z \rvert > g(\lvert y \rvert )\}](e_{m}, g(1)e_{n}) \end{math}
		in~the sign convention of\nobreakspace \eqref{eqn:2-2}. As\nobreakspace \begin{math} a \end{math} runs
		from\nobreakspace \begin{math} 0 \end{math} to\nobreakspace \begin{math} \varepsilon \end{math}, the~graph
		of\nobreakspace \begin{math} g \end{math} varies from~the stationary\nobreakspace cone to~the rescaled cap with
		profile \begin{math} R^{-1}g_{b}(Rr) \end{math}. Then
		\begin{math} H \in C^{2}([0, \varepsilon]) \end{math} with one-sided derivatives at~the
		endpoints, \begin{math} H(0) = 0 \end{math} and
		\begin{equation*}
			\lvert H''(a) \rvert \le 500000 + 1600 \log R .
		\end{equation*}
		For\nobreakspace \begin{math} \xi \end{math} on~the unit link \begin{math} \Lambda \end{math} of~the
		cone, equipped with area\nobreakspace measure \begin{math} d \ell \end{math}, let
		\begin{math} \Delta_{s} = L_{s} G_{s} \end{math} denote the Hardy\nobreakspace gap at~unit radius, where
		\begin{math} L_{s} = \mathcal{H}^{5}(\Lambda) \end{math}. Then
		\[
		\begin{aligned}
			-H'(0) &= \frac{\Delta_{s}(1 + x)^{-d} + \int_{0}^{\infty} D_{x}(h)k_{s}(h) \, dh}{\alpha k^{1 + s/2}},\\
			k_{s}(h) &= \int_\Lambda [2(\cosh h - \xi \cdot \omega)]^{-q} \, d \ell(\omega),
		\end{aligned}
		\]
		where for\nobreakspace \begin{math} z = e^{2h} \end{math},
		\begin{equation*}
			D_{x}(h) = 2(1 + x)^{-d} - (1 + xz)^{-d} - (1 + x/z)^{-d}
			\ge \frac{dx(1 - x)(z + z^{-1} - 2)}{(1 + x)^{d}[1 + x(z + z^{-1}) + x^{2}]} \ge 0 .
		\end{equation*}
		For use off the target, write $r=|y|$, $T=g(1)$,
		$V=\omega\cdot e_n$, $\omega\in S^{n-1}$, and put
		\[
		\begin{gathered}
			A=\partial_a g=\psi/(2g),\quad B=\partial_a^2g=-A^2/g,\quad
			A_t=A(1),\quad B_t=B(1),\\
			W=g\omega-Te_n,\quad W_a=A\omega-A_te_n,\quad S=A-A_tV,\\
			\ell^2=|y-e_m|^2+|W|^2,\qquad dM=dy\,g^{n-1}d\omega .
		\end{gathered}
		\]
		The first variation there has density $2S\ell^{-2q}\,dM$ and
		\begin{equation}\label{eqn:A-transport}
			\partial_a(2S\ell^{-2q}\,dM)
			=2\ell^{-2q}\left[(n-1)\frac{A}{g}S+B-B_tV
			-2qS\frac{W\cdot W_a}{\ell^2}\right]dM .
		\end{equation}
	\end{proposition}
	\begin{proof}
		On interchanging the factors and taking the complement, the two
		normal vectors in their scalar product both change sign. Thus both
		stationarity and the unnormalized gap from Section~\ref{sec:2-1} are
		preserved. In either order of the factors, at any unit point \(\xi\) on
		the stationary cone \(\partial C\),
		\[
		\Delta_s=\PV\int_{\partial C}
		\frac{\nu(\xi)\cdot\nu(Y)-|Y|^{-\mu}}{|Y-\xi|^{7+s}}\,d\mathcal H^6(Y),
		\qquad \mu=(5-s)/2.
		\]
		
		Throughout the~proof the~hypotheses give \begin{math} 0.825 \le \alpha < 1.22 \end{math},
		\begin{math} 0.69 < d \le 0.75 \end{math}, \begin{math} 0.90 < c < 2.2 \end{math},
		\begin{math} 3.5 < q < 3.62 \end{math} and\nobreakspace \begin{math} p > 3.38 \end{math}.
		Let\nobreakspace \begin{math} T = g(1) \end{math}. At~the endpoint \begin{math} \varepsilon \end{math}
		we have \begin{math} g(r) = R^{-1}g_{b}(Rr) \end{math}, which gives
		\begin{math} R^{-s}H(\varepsilon) \end{math} for~the curvature in~the original variables.
		At~the other endpoint, \begin{math} H(0) = 0 \end{math} by stationarity.
		
		\textit{Calculation of the first~derivative.} On~the cone, denote the~target point by
		\begin{math} P = (e_{m}, \alpha e_{n}) \end{math} and a~variable point by
		\begin{math} Y = (r \theta, \alpha r \omega) \end{math}. The~outward unit\nobreakspace normal and~the
		velocity of~the latter at\nobreakspace \begin{math} a = 0 \end{math} are
		\begin{equation*}
			\nu(Y) = (\alpha \theta, -\omega)/\sqrt{k}, \qquad
			\dot Y = (0, \psi(r) \omega/(2 \alpha r)).
		\end{equation*}
		Set \begin{math} F(r) = (1 + x/r^{2})^{-d} \end{math}. Then
		\begin{math} v(Y) = \dot Y \cdot \nu(Y) = -r^{-\mu}F(r)/(2 \alpha \sqrt{k}) \end{math} and
		\begin{math} \dot P = v(P) \nu(P) + F(1)P/(2k) \end{math}. We differentiate the~volume
		integral in translated coordinates to~obtain the~following identity, justifying the
		differentiation below.
		\begin{equation*}
			H'(0) = 2 \PV \int_{\partial C} \frac{(\dot P - \dot Y) \cdot \nu(Y)}{|Y - P|^{2q}} \, dS_{Y} .
		\end{equation*}
		Since \(Y\cdot\nu(Y)=0\) on the cone, Lemma~\ref{lem:A-2} with
		\(a=0\) and target radius one gives
		\[
		2\int_{\partial C}\frac{P\cdot\nu(Y)}{|Y-P|^{2q}}\,dS_Y=-sH(0)=0.
		\]
		Thus the component of \(\dot P\) parallel to \(P\) drops out.
		The remaining term is \(H'(0)=-2Jv(P)\) in the exterior-minus-interior
		convention, in agreement with \cite[Proposition~B.1]{DDW} after changing
		the curvature sign. Here
		\begin{equation*}
			Jv(P) = \PV \int_{\partial C} \frac{v(Y) - v(P) \nu(P) \cdot \nu(Y)}{|Y - P|^{2q}} \, dS_{Y} .
		\end{equation*}
		Dilation by\nobreakspace \begin{math} 1/\sqrt{k} \end{math} sends the~target
		to\nobreakspace \begin{math} \xi \end{math} and~the source to a~point of
		radius\nobreakspace \begin{math} u = r \end{math}. The~surface measure and~the kernel together
		contribute a~factor \begin{math} (\sqrt{k})^{6 - 2q} = (\sqrt{k})^{-1 - s} \end{math}.
		Combining this~factor with~the normal speed gives
		\begin{equation*}
			H'(0) = \frac{1}{\alpha k^{1 + s/2}}J(|Y|^{-\mu} F(|Y|))(\xi).
		\end{equation*}
		Subtracting \begin{math} F(1)J(|Y|^{-\mu})(\xi) = -F(1) \Delta_{s} \end{math} gives
		\begin{equation*}
			J(|Y|^{-\mu} F(|Y|))(\xi)
			= -F(1) \Delta_{s} +
			\PV \int_{\partial C} \frac{|Y|^{-\mu}[F(|Y|) - F(1)]}{|Y - \xi|^{2q}} \, dS_{Y} .
		\end{equation*}
		In~the last\nobreakspace integral put\nobreakspace \begin{math} u = e^{h} \end{math}.
		Since\nobreakspace \begin{math} 5 - \mu = q - 1 \end{math}, the~weighted radial\nobreakspace kernel becomes
		\begin{math} [2(\cosh h - \xi \cdot \omega)]^{-q}dh \end{math}, which is even. Pairing
		the~terms at\nobreakspace \begin{math} h, -h \end{math} leaves the~difference
		\begin{math} F(e^{h}) + F(e^{-h}) - 2F(1) = -D_{x}(h) \end{math} and proves the~formula
		for\nobreakspace \begin{math} -H'(0) \end{math}. For absolute convergence after pairing, use
		\begin{math} 2(\cosh h - \xi \cdot \omega) \ge h^{2} + |\xi - \omega|^{2} \end{math}.
		In~smooth local\nobreakspace coordinates near\nobreakspace \begin{math} \xi \end{math} on~the compact
		five-dimensional link, the contribution from~that neighborhood is at\nobreakspace most
		\begin{math} C \int_{0}^{\infty} u^{4}(h^{2} + u^{2})^{-q} \, du = C'|h|^{-2 - s} \end{math}.
		Away from~this neighborhood the contribution is\nobreakspace \begin{math} O(1) \end{math}
		as\nobreakspace \begin{math} h \to 0 \end{math}. Also \begin{math} k_{s}(h) = O(e^{-qh}) \end{math} as
		\begin{math} h \longrightarrow \infty \end{math}. By evenness,
		\begin{math} D_{x}(h) = O(h^{2}) \end{math} near\nobreakspace zero, and~this function remains bounded
		at\nobreakspace infinity. These~bounds prove absolute convergence.
		
		Radial inversion preserves the~cutoff
		\begin{math} \lvert Y - \xi \rvert /\sqrt{\lvert Y \rvert } > t \end{math} used for
		pairing. It differs from~the usual cutoff \begin{math} \lvert Y - \xi \rvert > t \end{math}
		only on a~shell of thickness \begin{math} O(t^{2}) \end{math} and surface measure
		\begin{math} O(t^{7}) \end{math}. There the~numerator times the~kernel
		is\nobreakspace \begin{math} O(t^{-6 - s}) \end{math}, so the two cutoffs give the\nobreakspace same principal\nobreakspace value.
		
		The~sign follows from concavity. Put\nobreakspace \begin{math} z = e^{2h} \end{math} and
		\begin{math} t_{\pm} = (1 + x)/(1 + xz^{\pm 1}) \end{math}.
		For\nobreakspace \begin{math} 0 < d < 1 \end{math} the~tangent line at~one gives
		\begin{math} t_{\pm}^{d} \le 1 + d(t_{\pm}-1) \end{math}, whence
		\begin{align*}
			(1 + x)^{d}D_{x}(h) &= 2 - t_{+}^{d} - t_{-}^{d} \ge d(2 - t_{+}-t_{-})\\
			&= \frac{dx(1 - x)(z + z^{-1} - 2)}{1 + x(z + z^{-1}) + x^{2}} \ge 0 .
		\end{align*}
		Here\nobreakspace \begin{math} x = (cR^{2})^{-1} < 1 \end{math}
		and\nobreakspace \begin{math} z + z^{-1} \ge 2 \end{math}.
		
		\textit{A uniform estimate for the second~derivative.} In~the
		coordinate\nobreakspace \begin{math} z - Te_{n} \end{math} the~spheres in~the second\nobreakspace factor move with
		normal speed \begin{math} A - A_{t}V \end{math}.
		We use the notation in the statement.
		In~these coordinates the~ball moves while the~kernel remains fixed. The~first shape
		derivative of~the volume integral is
		\begin{math} 2 \PV \int (A - A_{t}V)\ell^{-2q} dM \end{math}. This~agrees with~the earlier
		formula because at\nobreakspace \begin{math} a = 0 \end{math} we have
		\begin{math} dS_{Y} = \sqrt{k} \, dM \end{math}.
		
		Off the target, $\partial_a(\ell^2)=2W\cdot W_a$,
		$\partial_a S=B-B_tV$ and $\partial_a(dM)=(n-1)(A/g)dM$.
		The product rule now gives \eqref{eqn:A-transport}.
		Since \(|W|\le\ell\), the absolute value of the last term in brackets
		is at most \(2q|S||W_a|/\ell\). We use this identity only off a target
		patch. On the patch we subtract the tangent plane before differentiating.
		The amplitude satisfies \(d\varepsilon=bx^{d+1}\), so
		\[
		0\le g'=\frac{r[b-ad(r^2+x)^{-d-1}]}{g}\le\frac{g}{r},\qquad
		g\ge\alpha r,\quad a\psi\le\varepsilon x^{-d}=R^{-2},\quad
		|A_t|,|B_t|<1 .
		\]
		
		To isolate the~integral near~the target, write
		\begin{math} \zeta = (y - e_{m}, z') \in \R^{6} \end{math},
		where\nobreakspace \begin{math} z' \end{math} is orthogonal to\nobreakspace \begin{math} e_{n} \end{math}, and
		set\nobreakspace \begin{math} \rho = \lvert \zeta \rvert \end{math}
		and\nobreakspace \begin{math} w = z \cdot e_{n} - T \end{math}. Choose a~smooth radial\nobreakspace function
		\begin{math} 0 \le \eta(\rho) \le 1 \end{math} equal to\nobreakspace one
		up\nobreakspace to\nobreakspace \begin{math} 1/16 \end{math} and zero from\nobreakspace \begin{math} 1/8 \end{math} onwards,
		with\nobreakspace \begin{math} \lvert \eta' \rvert \le 32 \end{math}. Multiply it by a~smooth vertical
		cutoff \begin{math} 0 \le \chi(w) \le 1 \end{math} equal to\nobreakspace one
		for\nobreakspace \begin{math} \lvert w \rvert \le 1/2 \end{math} and zero
		for\nobreakspace \begin{math} \lvert w \rvert \ge 3/4 \end{math}.
		For\nobreakspace \begin{math} \rho \le 1/8 \end{math}, the~gradient estimate below
		gives\nobreakspace \begin{math} \lvert w \rvert < 0.375 \end{math} on~the upper branch of~the boundary,
		while \begin{math} w < -0.75 \end{math} on~the lower branch.
		With\nobreakspace \begin{math} y, \omega \end{math} fixed, the~derivative of~the cutoff along~the moving
		boundary is bounded by\nobreakspace \begin{math} 32A \end{math} and supported in
		\begin{math} 7/8 \le r \le 9/8 \end{math}. On~the complementary region where~either
		the~surface term or~the differentiated cutoff contributes, we
		have\nobreakspace \begin{math} \ell \ge 1/16 \end{math}.
		
		\textit{Estimate near the target.} On~the local upper branch, set
		\begin{math} h = b|y|^{2} + a \psi - |z'|^{2} \end{math}
		and\nobreakspace \begin{math} G = \sqrt{h} - T \end{math}. In~the
		ball\nobreakspace \begin{math} \rho \le 1/8 \end{math} we have\nobreakspace \begin{math} \sqrt{h} > 0.68 \end{math},
		\begin{math} \|\nabla h\| < 3.6 \end{math}, \begin{math} \|\nabla^{2} h\| < 3.2 \end{math}
		and also \begin{math} \psi < 1.24 \end{math},
		\begin{math} \|\nabla \psi\| < 2.2 \end{math},
		\begin{math} \|\nabla^{2} \psi\| < 6.1 \end{math}. Indeed,
		\begin{math} 7/8 \le \lvert y \rvert \le 9/8 \end{math},
		\begin{math} \lvert z' \rvert \le 1/8 \end{math} and
		\begin{math} a \le \varepsilon < 10^{-6} \end{math}. Differentiation
		of\nobreakspace \begin{math} (|y|^{2} + x)^{-d} \end{math} gives
		\begin{math} \|\nabla \psi\| \le 2d |y|^{-2d - 1} \end{math} and
		\begin{math} \|\nabla^{2} \psi\| \le 2d(2d + 1)|y|^{-2d - 2} \end{math}. Using the~formulas
		\begin{equation*}
			G_{a} = \psi/(2 \sqrt{h}) - A_{t}, \qquad G_{aa} = -\psi^{2}/(4 h^{3/2}) - B_{t}
		\end{equation*}
		we estimate the first\nobreakspace two derivatives with respect to\nobreakspace \begin{math} \zeta \end{math}
		as\nobreakspace follows. For \begin{math} p \in \{1/2, -1/2, -3/2\} \end{math}
		and\nobreakspace \begin{math} H = h^{p} \end{math}, we use
		\begin{equation*}
			\nabla H = ph^{p - 1} \nabla h, \qquad
			D^{2}H = ph^{p - 1}D^{2}h + p(p - 1)h^{p - 2} \nabla h \otimes \nabla h .
		\end{equation*}
		The~table gives upper\nobreakspace bounds for~the indicated norms. For~the Hessian, the product\nobreakspace rule
		gives
		\begin{math} \|D^{2}(fH)\| \le |f|\|D^{2}H\| + 2|\nabla f||\nabla H|+|H|\|D^{2} f\| \end{math}.
		\[
		\begin{array}{c|cc}
			fH & |\nabla (fH)| &\|D^{2}(fH)\|\\ \hline
			h^{1/2} &3 &14\\
			\tfrac{1}{2} \psi h^{-1/2} &6 &65\\
			-\tfrac{1}{4} \psi^{2} h^{-3/2} &20 &440
		\end{array}
		\]
		For example, in the last row the bounds on the absolute value,
		gradient and Hessian of \(f=-\psi^2/4\) are \(1.24^2/4\),
		\(1.24\cdot2.2/2\) and \((2.2^2+1.24\cdot6.1)/2\), respectively.
		Using \(h>0.68^2\) in the product estimate gives
		\(\|\nabla(fH)\|<19\) and \(\|D^2(fH)\|<412\).
		Subtracting the values at \(\zeta=0\) gives \(G,G_a,G_{aa}\) without
		changing any derivative bound.
		
		In~the vertical integral write\nobreakspace \begin{math} u = G/\rho \end{math},
		\begin{math} l = \nabla G(0) \cdot \zeta/\rho \end{math} and
		\begin{math} F(v) = \int_{0}^{v}(1 + t^{2})^{-q}dt \end{math}. The radial\nobreakspace cutoff makes
		the~integral of~the odd tangent\nobreakspace plane term vanish. In~the ambient ball of
		radius\nobreakspace \begin{math} t \end{math} the~error for~each~graph
		is\nobreakspace \begin{math} O(t^{1 - s}) \end{math}, as~one sees by integrating the~quadratic height
		bound above the tangent\nobreakspace plane in horizontal polar\nobreakspace coordinates. We can therefore subtract
		the~tangent term in~the vertical integral when computing the principal\nobreakspace value over ambient
		balls. To integrate the~local shape derivative we differentiate with respect
		to\nobreakspace \begin{math} a \end{math} the~expression
		\begin{equation*}
			2 \int \eta(\rho) \rho^{1 - 2q}\{F(u) - F(l)\} \, d \zeta .
		\end{equation*}
		Between zero and\nobreakspace \begin{math} G \end{math} the~vertical cutoff equals one. It vanishes
		on~the lower branch. Relative to~the halfspace \begin{math} w < 0 \end{math}, the~change
		in~the signed indicator therefore contributes twice the~oriented integral
		from\nobreakspace \begin{math} 0 \end{math} to\nobreakspace \begin{math} G \end{math}. The~halfspace term is
		independent of\nobreakspace \begin{math} a \end{math}. To compare the~graph and spherical coordinates,
		use the~identities on~the upper branch
		\begin{equation*}
			V = \frac{\sqrt{h}}{g}, \qquad G_{a} = A/V - A_{t}, \qquad
			dz' = Vg^{n - 1}d \omega .
		\end{equation*}
		In~graph coordinates the derivative\nobreakspace \begin{math} G_{a} \, d \zeta \end{math} thus equals
		\begin{math} (A - A_{t}V)dM \end{math}. The~local derivative agrees with~the spherical
		principal value also with the ambient cutoff. Indeed, writing
		\(\zeta=\rho\theta\), the tangent distance is
		\(\rho\sqrt{1+l(\theta)^2}\), and the graph distance differs from it by
		\(O(\rho^2)\). The two cutoffs at distance \(t\) differ on a shell
		of radial thickness \(O(t^2)\) and volume \(O(t^7)\).
		The linear part of \(G_a\) times the tangent kernel is odd and of size
		\(O(t^{-6-s})\) there, giving error \(O(t^{1-s})\).
		Off this shell the change in squared distance is \(O(\rho^3)\), while
		the nonlinear part of \(G_a\) is \(O(\rho^2)\). The resulting majorant is
		\[
		C\rho^5\bigl(\rho^2\rho^{-2q}+
		\rho\cdot\rho^3\rho^{-2q-2}\bigr)=2C\rho^{-s}.
		\]
		
		Taylor's formula and~the Hessian bounds above show that
		\begin{math} (u - l, \partial_{a}(u - l), \partial_{a}^{2}(u - l)) \end{math} are bounded
		componentwise by \begin{math} (7, 32.5, 220) \rho \end{math}. Also
		\begin{math} \lvert \partial_{a} u \rvert , \lvert \partial_{a} l \rvert \le 6 \end{math}
		and
		\begin{math} \lvert \partial_{a}^{2}u \rvert , \lvert \partial_{a}^{2}l \rvert \le 20 \end{math}.
		
		For \begin{math} F'(u) = (1 + u^{2})^{-q} \end{math} the~maximum
		of\nobreakspace \begin{math} \lvert F'' \rvert \end{math} occurs at
		\begin{math} \lvert u \rvert = (2q + 1)^{-1/2} \end{math}. Thus
		\begin{math} \lvert F'' \rvert \le 7.24/\sqrt{8} < 2.6 \end{math}. To~bound the~third
		derivative, put\nobreakspace \begin{math} t = u^{2} \end{math}. Bernoulli's inequality
		and\nobreakspace \begin{math} (1 + x)^{2} \ge 4x \end{math} give
		\begin{equation*}
			(1 + t)^{q + 2} \ge \bigl(1 + \tfrac{q + 2}{2}t \bigr)^{2} \ge 2(q + 2)t .
		\end{equation*}
		Since~the left-hand side is also at\nobreakspace least one,
		\begin{math} \lvert F'''(u) \rvert = 2q \lvert 1 - (2q + 1)t \rvert /(1 + t)^{q + 2} \le 2q < 7.24 \end{math}.
		Subtracting \begin{math} \partial_{a}^{2}F(l) \end{math} from
		\begin{math} \partial_{a}^{2}F(u) = F''(u)u_{a}^{2} + F'(u)u_{aa} \end{math} gives
		a~difference bounded by
		\begin{equation*}
			\{7.24 \cdot 7 \cdot 6^{2} + 2.6 \cdot 12 \cdot 32.5 + 2.6 \cdot 7 \cdot 20 + 220\} \rho
			< 3500 \rho .
		\end{equation*}
		Integration in polar\nobreakspace coordinates in~the six horizontal variables gives
		\begin{equation*}
			2 \lvert S^{5} \rvert \, 3500 \int_{0}^{1/8} \rho^{-s} \, d \rho
			\le 58000 .
		\end{equation*}
		
		\textit{Estimates for separated radii.}
		The first three terms in brackets in \eqref{eqn:A-transport} combine to
		\[
		(n-2)A^2/g-(n-1)(AA_t/g)V-B_tV
		\]
		because \(B=-A^2/g\). The last term is bounded in modulus by
		\(2q(A+A_t)^2/\ell\).
		If\nobreakspace \begin{math} 0 < r < 1/2 \end{math}, then\nobreakspace \begin{math} g < 0.611 \end{math},
		\begin{math} \ell \ge \sqrt{1.5}(1 - r) \end{math}, \begin{math} A > 2.04 \end{math},
		\begin{math} A_{t} < 0.607 \end{math}
		and\nobreakspace \begin{math} \lvert B_{t} \rvert < 0.446 \end{math}. Indeed,
		\begin{math} T - g \ge \alpha(1 - r) - R^{-1} \ge 0.98 \alpha(1 - r) \end{math} and
		\begin{math} \psi \ge (0.25 + 0.00007)^{-0.69} > 2.5 \end{math}. By combining the first\nobreakspace two
		terms with~their signs before taking absolute values, we find that the coefficient
		of\nobreakspace \begin{math} A^{2}/g \end{math} is bounded by
		\begin{equation*}
			2 + 3 \frac{0.607}{2.04} + \frac{0.446 \cdot 0.611}{2.04^{2}}
			+7.24 \left(1 + \frac{0.607}{2.04} \right)^{2} \frac{1.222}{\sqrt{1.5}} < 16 .
		\end{equation*}
		Multiplying by~the radial density gives
		\begin{math} 4r^{m - 1}g^{n - 4} \psi^{2} \end{math}, where
		\begin{math} r^{m - 1}g^{n - 4} = r^{3}/g \le r^{2}/0.825 \end{math} for~the
		order\nobreakspace \begin{math} (4, 3) \end{math} and~the corresponding expression equals
		\begin{math} r^{2} \end{math} for~the order\nobreakspace \begin{math} (3, 4) \end{math}. Thus the
		contribution is at\nobreakspace most
		\begin{equation*}
			590 \int_{0}^{1/2} (1 - r)^{-7.234}r^{2}(r^{2} + x)^{-3/2} \, dr
			\le 130000 + 1600 \log R.
		\end{equation*}
		Indeed, \begin{math} 2(8 \pi^{3})16 \cdot 1.5^{-3.5}/(4 \cdot 0.825) < 590 \end{math}.
		For\nobreakspace \begin{math} r \le \sqrt{x} \end{math} we bound
		\begin{math} r^{2}(r^{2} + x)^{-3/2} \end{math} by\nobreakspace \begin{math} r^{2}x^{-3/2} \end{math},
		and on~the remaining interval by\nobreakspace \begin{math} r^{-1} \end{math}. Subdividing further
		at\nobreakspace \begin{math} 1/8 \end{math} gives
		\begin{equation*}
			590(8/7)^{7.234} \left(\frac{1}{3} + \log \frac{1}{8 \sqrt{x}} \right)
			+590 \cdot 2^{7.234} \log4
			< 130000 + 1600 \log R,
		\end{equation*}
		since \begin{math} \sqrt{x} = 1/(\sqrt{c} R) \end{math}
		and\nobreakspace \begin{math} c < 2.2 \end{math}.
		
		For\nobreakspace \begin{math} r \ge 1/2 \end{math} we have
		\begin{math} g^{2}/r^{2} = b + a \psi/r^{2} \le 1.22^{2} + 4/128^{2} < 1.23^{2} \end{math}.
		Thus \begin{math} r^{m - 1}g^{n - 1} \le 1.23^{n - 1}r^{5} < 1.91r^{5} \end{math}
		for\nobreakspace \begin{math} n = 3, 4 \end{math}. If\nobreakspace \begin{math} r > 2 \end{math}, then
		\begin{math} g - T \ge \alpha(r - 1) - R^{-2}/(2 \alpha) > 0.99 \alpha(r - 1) \end{math}.
		In\nobreakspace this\nobreakspace case\nobreakspace \begin{math} A < 0.12 \end{math},
		\begin{math} \lvert B \rvert < 0.01 \end{math} and
		\begin{math} \ell \ge \sqrt{1.5}(r - 1) \end{math}. We can therefore bound the~expression
		in brackets in~the shape derivative by
		\begin{equation*}
			\frac{3 \cdot 0.12}{1.65}(0.12 + 0.607) + 0.01 + 0.446
			+\frac{7.24(0.12 + 0.607)^{2}}{\sqrt{1.5}} < 4 .
		\end{equation*}
		Since \begin{math} r^{m - 1}g^{n - 1} < 1.91r^{5} \end{math}
		and\nobreakspace \begin{math} r - 1 \ge 1 \end{math}, expanding
		\begin{math} r^{5} = ((r - 1) + 1)^{5} \end{math} gives the~following bound on~this
		contribution.
		\begin{equation*}
			16 \pi^{3} \cdot 1.91 \cdot 4 \cdot 1.5^{-3.5}
			\sum_{j = 0}^{5}\binom5j \frac{1}{6 - j} < 10000 .
		\end{equation*}
		
		Now suppose\nobreakspace \begin{math} 1/2 \le r \le 2 \end{math}.
		Write\nobreakspace \begin{math} \theta = y/r \end{math}, \begin{math} u = \theta \cdot e_{m} \end{math}
		and \begin{math} v = \omega \cdot e_{n} = V \end{math}. In~the spherical coordinates of
		\textbf{Lemma~\ref{lem:2-1}}, the~measure \begin{math} d \theta \, d \omega \end{math} has
		total\nobreakspace area \begin{math} |S^{3}||S^{2}| = 8 \pi^{3} \end{math} and normalized coordinate
		density \begin{math} w_{m}(u)w_{n}(v) \, du \, dv \end{math},
		where\nobreakspace \begin{math} w_{3} = 1/2 \end{math} and
		\begin{math} w_{4}(u) = 2 \sqrt{1 - u^{2}}/\pi \end{math}. Make the change\nobreakspace of\nobreakspace variables
		\begin{math} a_{1} = 2r(1 - u) \end{math}, \begin{math} a_{2} = 2gT(1 - v) \end{math} in
		\begin{math} \langle \, \cdot \, \rangle_{m, n} \end{math}. Under~the substitution
		\begin{math} \tau = 2L(1 - u) \end{math}, the transformed weights satisfy
		\begin{equation*}
			\frac{w_{3}(1 - \tau/(2L))}{2L} = \frac{1}{4L}, \qquad
			\frac{w_{4}(1 - \tau/(2L))}{2L}
			= \frac{\sqrt{\tau(1 - \tau/(4L))}}{\pi L^{3/2}}
			\le \frac{\sqrt{\tau}}{\pi L^{3/2}} \qquad \textnormal{for all }0 \le \tau \le 4L.
		\end{equation*}
		Since\nobreakspace \begin{math} gT \ge 0.825^{2}r \end{math}, the~product of~the two~weights is
		bounded\nobreakspace above by \begin{math} 0.142r^{-5/2} \sqrt{a_{i}} \end{math},
		where\nobreakspace \begin{math} i = 1 \end{math} for~the order\nobreakspace \begin{math} (4, 3) \end{math}
		and\nobreakspace \begin{math} i = 2 \end{math} for\nobreakspace \begin{math} (3, 4) \end{math}. Before rounding, the
		two constants are \begin{math} 1/(4 \pi \cdot 0.825^{2}) \end{math} and
		\begin{math} 1/(4 \pi \cdot 0.825^{3}) \end{math}, respectively. By writing
		\begin{math} w = a_{1} + a_{2} \end{math} and using
		\begin{math} \int_{0}^{w} \sqrt{a_{i}} \, da_{1} = 2w^{3/2}/3 \end{math} and
		\begin{math} \ell^{2} \ge (r - 1)^{2} + w \end{math}, we obtain
		\begin{equation*}
			\langle \ell^{-6 - s} \rangle_{m, n} \le 0.095r^{-5/2}|r - 1|^{-1 - s} \, \mathrm{B}(5/2, (1 + s)/2)
			\le 0.112r^{-5/2}|r - 1|^{-1 - s},
		\end{equation*}
		where \begin{math} \mathrm{B}(5/2, 1/2) = 3 \pi/8 \end{math}. On~the complementary region
		and on~the support of~the derivative of~the cutoff,
		\begin{math} \ell \ge \eta = 1/16 \end{math}. Thus
		\begin{align*}
			\langle \ell^{-6 - s} \mathbf{1}_{\ell \ge \eta} \rangle_{m, n}
			&\le 0.095r^{-5/2} \int_{0}^{\infty} w^{3/2} \max (w, \eta^{2})^{-3 - s/2} \, dw\\
			&= 0.095r^{-5/2} \eta^{-1 - s} \bigl(2/5 + 2/(1 + s) \bigr) \le 0.228r^{-5/2} \eta^{-1 - s}.
		\end{align*}
		
		Set\nobreakspace \begin{math} r_{*} = \min (r, 1) \end{math} and
		\[
		\begin{gathered}A_{0} = r_{*}^{-5/2}/1.65, \quad B_{0} = A_{0}^{2}/(0.825r_{*}),\\ E_{A} = 2.5 A_{0}/r_{*} + 0.61/(0.825 \sqrt{r}), \quad
			E_{B} = 6 B_{0}/r_{*} + 0.46/(0.825 \sqrt{r}).\end{gathered}
		\]
		The~bounds on\nobreakspace \begin{math} A, B \end{math} follow
		from\nobreakspace \begin{math} g \ge \alpha r \end{math}, \begin{math} \psi \le r^{-2d} \end{math}
		and~the definitions. For\nobreakspace \begin{math} t \end{math} between \begin{math} r \end{math}
		and\nobreakspace \begin{math} 1 \end{math}, the~inequality
		\begin{math} ad \le \varepsilon d = bx^{d + 1} \end{math} gives
		\begin{equation*}
			0 \le \frac{g'(t)}{g(t)} = \frac{t[b - ad(t^{2} + x)^{-d - 1}]}{g(t)^{2}} \le \frac{1}{t},
			\qquad \frac{\psi'(t)}{\psi(t)} = \frac{-2dt}{t^{2} + x}.
		\end{equation*}
		Since\nobreakspace \begin{math} A = \psi/(2g) \end{math}
		and\nobreakspace \begin{math} \lvert B \rvert = A^{2}/g \end{math}, logarithmic differentiation yields
		\begin{equation*}
			\lvert A' \rvert \le \frac{(2d + 1)A_{0}}{r_{*}} \le \frac{2.5A_{0}}{r_{*}}, \qquad
			\lvert B' \rvert \le \frac{(4d + 3)B_{0}}{r_{*}} \le \frac{6B_{0}}{r_{*}}.
		\end{equation*}
		In\nobreakspace particular,
		\begin{math} \lvert A - A_{t} V \rvert , \lvert A \omega - A_{t}e_{n} \rvert \le E_{A} \ell \end{math}
		and \begin{math} \lvert B - B_{t}V \rvert \le E_{B} \ell \end{math}, where we used
		\begin{math} \lvert \omega - e_{n} \rvert \le \ell/(0.825 \sqrt{r}) \end{math}. On~the
		complementary region we can thus bound the~expression in brackets
		by\nobreakspace \begin{math} C(r)\ell \end{math}, where
		\begin{equation*}
			C(r) = \frac{3A_{0} E_{A}}{0.825r} + E_{B} + 7.24 E_{A}^{2} + 32 A_{0} E_{A} \mathbf{1}_{[7/8, 9/8]}(r).
		\end{equation*}
		The last\nobreakspace term accounts for~the derivative of~the local cutoff. The~preceding local
		estimates bound all the~factors on~its support.
		
		On \([15/16,17/16]\) the indicator is one. Evaluation at the left
		endpoint gives \(A_0<0.713\), \(B_0<0.656\), \(E_A<2.663\),
		\(E_B<4.773\), and \(C(r)<126\). Hence the second angular bound gives
		\[
		16\pi^3\cdot1.91\cdot0.228\cdot16^{1.234}
		\cdot126\cdot(17/16)^{5/2}/8 <122000 .
		\]
		On~the rest of\nobreakspace \begin{math} [1/2, 2] \end{math},
		put\nobreakspace \begin{math} t = \lvert r - 1 \rvert \end{math} and
		\begin{math} I = \mathbf{1}_{t \le 1/8} \end{math}. Since
		\begin{math} A_{0} \le 0.607r_{*}^{-5/2} \end{math} and
		\begin{math} B_{0} \le 0.447r_{*}^{-6} \end{math}, we have
		\begin{math} E_{A} \le 1.52r_{*}^{-7/2} + 0.74r^{-1/2} \end{math} and
		\(E_B\le2.682r_*^{-7}+0.558r^{-1/2}\). Expanding \(C(r)\)
		and using \(r^2\le r^{3/2}\) on the left of \(1\), we obtain
		\begin{align*}
			r^{5/2}C(r) \le
			\begin{cases}
				23r^{-9/2} + 18r^{-3/2} + 5r^{3/2} + 44Ir^{-7/2}, &\textnormal{if }r < 1,\\
				(46 + 44I)r^{5/2}, &\textnormal{if }r > 1 .
			\end{cases}
		\end{align*}
		For~each~sign of\nobreakspace \begin{math} r - 1 \end{math} and each\nobreakspace fixed\nobreakspace \begin{math} I \end{math},
		the right-hand side is convex in\nobreakspace \begin{math} t \end{math}. On~each
		interval\nobreakspace \begin{math} (l, h) \end{math} below, let\nobreakspace \begin{math} A, B \end{math} be
		upper\nobreakspace bounds for~its one-sided endpoint values at\nobreakspace \begin{math} l, h \end{math},
		respectively. The~chord of slope\nobreakspace \begin{math} M = (B - A)/(h - l) \end{math} then gives
		\begin{align*}
			\int_{l}^{h} r^{5/2}C(r)t^{-5/4} \, dt
			&\le 4(A - lM)(l^{-1/4} - h^{-1/4})\\
			& \quad +\tfrac{4}{3} M(h^{3/4} - l^{3/4}) < K .
		\end{align*}
		Substituting these~bounds and using \begin{math} 1.1892 < 2^{1/4} < 1.1893 \end{math} gives
		\[
		\begin{array}{c|cc|rr|r}
			r &l &h &A &B &K\\ \midrule
			1 - t &1/16 &1/8 &111 &139 &158\\
			1 - t &1/8 &1/2 &69 &574 &496\\
			1 + t &1/16 &1/8 &105 &121 &144\\
			1 + t &1/8 &1 &62 &261 &333
		\end{array}
		\]
		Since \(t^{-1-s}\le t^{-5/4}\) and
		\(16\pi^3\cdot1.91\cdot0.112<107\), the four rows contribute at most
		\(107(158+496+144+333)<122000\).
		Adding the five estimates gives
		\begin{equation*}
			|H''(a)|\le(58+130+10+122+122)10^3+1600\log R
			<5\cdot10^5+1600\log R .
		\end{equation*}
		
		To justify the differentiations, fix\nobreakspace \begin{math} r > 0 \end{math} and consider
		the~integral with~the complementary cutoff outside the~target patch. In translated
		coordinates the~product of~this cutoff and~the kernel is smooth and independent
		of\nobreakspace \begin{math} a \end{math}. Even at\nobreakspace \begin{math} a = 0 \end{math} the~radius is positive,
		so differentiating the~volume integral gives the~boundary term with normal speed
		\begin{math} A - A_{t}V \end{math}. The~term in~the second\nobreakspace derivative due to variation
		of~the cutoff along~the moving sphere is already included in\nobreakspace \begin{math} C(r) \end{math}.
		
		For fixed\nobreakspace \begin{math} x > 0 \end{math} the factor\nobreakspace \begin{math} \psi \end{math} is bounded
		near~the vertex \begin{math} r = 0 \end{math}. In\nobreakspace particular, the right-hand side of
		\begin{math} g^{n - 1} \lvert A - A_{t}V \rvert \le g^{n - 2} \psi/2 + g^{n - 1} \end{math}
		is bounded there. The~estimate for separated radii supplies an~integrable bound at~the
		vertex for~the second\nobreakspace derivative. At\nobreakspace infinity the~signed kernel is integrable
		for\nobreakspace every\nobreakspace \begin{math} s > 0 \end{math} and~the first boundary derivative has radial
		majorant \begin{math} Cr^{5 - 2q} \end{math}. On~the target patch a~single radial majorant
		\begin{math} C \rho^{-s} \end{math} controls the~tangent remainder and~both its~first and
		second amplitude derivatives. Dominated convergence now permits both differentiations and
		gives continuity up\nobreakspace to the~endpoints, with one-sided derivatives there.
	\end{proof}
	
	\subsection{A common exterior radius}\label{subsec:A-3}
	We use the~expansion in \textbf{Proposition~\ref{prop:A-2}} to~find a~single exterior radius
	valid for~both orders of~the factors throughout the~stable interval. The~difficulty is~that
	the Hardy\nobreakspace gap tends to\nobreakspace zero as~the order approaches its~critical value.
	
	For~this reason we compare both\nobreakspace terms of~the first\nobreakspace variation with~the Taylor\nobreakspace remainder
	for\nobreakspace every\nobreakspace \begin{math} R \ge 128 \end{math}. The~command \verb|python3 bdg_range.py --tail|
	reproduces the~interval bounds.
	
	\smallskip\noindent\emph{Integration over the two spheres.}
	In\nobreakspace both radial calculations below, we list the~sphere radii in~the
	order\nobreakspace \begin{math} S^{3}, S^{2} \end{math}. Recall
	that\nobreakspace \begin{math} q = (7 + s)/2 > 2 \end{math} for\nobreakspace \begin{math} 0 < s < 1 \end{math}.
	The~coordinate densities in \textbf{Lemma~\ref{lem:2-1}} give
	\begin{equation*}
		\langle F \rangle_{4, 3} = \frac{1}{\pi} \int_{-1}^{1}\!\int_{-1}^{1}
		F(u, w) \sqrt{1 - u^{2}} \, dw \, du .
	\end{equation*}
	For\nobreakspace \begin{math} A > B \ge 0 \end{math} the~angular moment in~this formula is
	\begin{equation*}
		J_{l}(A, B) = \frac{2}{\pi} \int_{-1}^{1}(A - Bu)^{-l} \sqrt{1 - u^{2}} \, du
		= A^{-l}{}_{2}F_{1}\!\left(\frac{l}{2}, \frac{l + 1}{2}; 2; (B/A)^{2} \right).
	\end{equation*}
	Let\nobreakspace \begin{math} (a(v), t(v)) \end{math} denote the~source radii,
	\begin{math} (a_{0}, t_{0}) \end{math} the~target radii and\nobreakspace \begin{math} u, w \end{math}
	the~first coordinates. For positive radii away from~the target orbit, set
	\[
	\begin{gathered}
		B = 2aa_{0}, \quad C = 2tt_{0}, \quad b_{\pm} = (a - a_{0})^{2} + (t \pm t_{0})^{2}, \quad A_{\pm} = B + b_{\pm},\\
		D = B(1 - u) + (a - a_{0})^{2} + t^{2} + t_{0}^{2} - Cw, \qquad \mathcal{N} = a'(t - t_{0}w) - t'(a - a_{0}u),\\
		c_{\pm} = a'(t \pm t_{0}) - t'(a - a_{0}) + t'b_{\pm}/(2a), \qquad p = q - 1 .
	\end{gathered}
	\]
	For fixed\nobreakspace \begin{math} u \end{math}, write\nobreakspace \begin{math} d_{\pm} = A_{\pm}-Bu \end{math}.
	Then \begin{math} d_{+} \ge d_{-} \ge b_{-} > 0 \end{math}. The substitution
	\begin{math} w \mapsto D \end{math} followed by reversal of~the integration limits
	transforms \begin{math} dw/2 \end{math} into\nobreakspace \begin{math} dD/(2C) \end{math}. Since
	\begin{math} \mathcal{N}(d_{\pm}) = c_{\pm}-t'd_{\pm}/(2a) \end{math} and
	\begin{math} d \mathcal{N}/dD = a'/(2t) \end{math}, integration\nobreakspace by\nobreakspace parts gives
	\begin{equation*}
		\int_{d_{-}}^{d_{+}} \mathcal{N}(D)D^{-q} \, dD =
		\frac{\mathcal{N}(d_{-})d_{-}^{-p} - \mathcal{N}(d_{+})d_{+}^{-p}}{p} +
		\frac{a'(d_{-}^{1 - p} - d_{+}^{1 - p})}{2tp(p - 1)} .
	\end{equation*}
	Since \begin{math} \lvert (B/A)u \rvert \le B/A < 1 \end{math} uniformly
	on\nobreakspace \begin{math} [-1, 1] \end{math}, the~binomial series converges absolutely and uniformly,
	so we may integrate term by term. The odd moments vanish. Substituting
	$w=u^2$ gives
	\[
	\frac2\pi\int_{-1}^1 u^{2k}\sqrt{1-u^2}\,du
	=\frac{\mathrm B(k+1/2,3/2)}{\mathrm B(1/2,3/2)}
	=\frac{(1/2)_k}{(2)_k}.
	\]
	Thus the coefficient of $(B/A)^{2k}$ in $A^l J_l(A,B)$ is
	\begin{equation*}
		\frac{(l)_{2k}}{(2k)!} \frac{(1/2)_{k}}{(2)_{k}}
		= \frac{(l/2)_{k}((l + 1)/2)_{k}}{(2)_{k} k!}.
	\end{equation*}
	Writing \begin{math} J_{l}^{\pm} = J_{l}(A_{\pm}, B) \end{math} gives
	\begin{equation} \label{eqn:A-4}
		\langle \mathcal{N} D^{-q} \rangle_{4, 3}
		= \frac{c_{-}J_{p}^{-}-c_{+}J_{p}^{+}}{2Cp}
		+\left(-\frac{t'}{a} + \frac{a'}{t(p - 1)} \right) \frac{J_{p - 1}^{-}-J_{p - 1}^{+}}{4Cp}.
	\end{equation}
	
	\begin{proposition}\label{prop:A-3}
		If\nobreakspace \begin{math} 0 < s \le \sigma \end{math}, \begin{math} \mu = (5 - s)/2 \end{math}
		and\nobreakspace \begin{math} R \ge 128 \end{math}, then for~either order of~the factors we have
		\begin{equation*}
			H_{mn}(s, R) \le -\frac{2}{25}R^{-\mu - 3 - s} < 0 .
		\end{equation*}
	\end{proposition}
	\begin{proof}
		By \textbf{Lemma~\ref{lem:A-1}} we have\nobreakspace \begin{math} \sigma < 0.234 \end{math} and
		\begin{math} 0.8354 < \alpha_{4, 3}(s) < 0.841 \end{math}. In~the notation of
		\textbf{Proposition~\ref{prop:A-2}}, scaling and Taylor's formula give
		\begin{equation*}
			H_{mn}(s, R) = R^{-s}H(\varepsilon), \qquad
			H(\varepsilon) \le \varepsilon[H'(0) + M \varepsilon/2]
			\quad \textnormal{if } \lvert H'' \rvert \le M .
		\end{equation*}
		We first sharpen the~estimate for~the derivative of\nobreakspace \begin{math} T \end{math} in
		Section~\ref{sec:2-1}. Put \begin{math} u(s) = \alpha_{4, 3}(s) \end{math} and
		\begin{math} \lambda(s) = u(s)^{2}/(1 + u(s)^{2}) \end{math}, so\nobreakspace that
		\begin{math} T(s) = \Theta(s, \lambda(s)) \end{math}. With\nobreakspace \begin{math} B = s/2 \end{math}
		and\nobreakspace \begin{math} C = q/2 \end{math}, the~gap for~either order is
		\begin{equation*}
			\Delta_{s} = L G_{s} = \frac{L \Gamma(C)^{2}}{2 \Gamma(q)}T(s), \qquad
			L = \frac{8 \pi^{3}u(s)^{2}}{(1 + u(s)^{2})^{5/2}} .
		\end{equation*}
		Write \begin{math} Z_{\lambda}(u, v) = (1 - \lambda)u + \lambda v \end{math}. We
		first\nobreakspace estimate \begin{math} \partial_{s} \Theta \end{math} at
		fixed\nobreakspace \begin{math} \lambda \end{math} in~the strip
		\begin{math} 0 \le s \le 0.234 \end{math}, \begin{math} 2/5 \le \lambda \le 3/7 \end{math}.
		Set \begin{math} M_{2k} = \langle Z_{\lambda}^{2k} \rangle_{4, 3} \end{math}.
		Here \(0\le s\le0.234<7-2\sqrt{10}\) and the aperture strip is the
		one in \cite[(6.1)]{threshold} for \((4,3)\). By
		\cite[(6.9), Lemmas~6.2--6.3 and (6.15)]{threshold}, the series
		\[
		\Theta=-1+\sum_{k\ge1} M_{2k}a_k(R_k-1),\qquad
		a_k=\frac{4^k(C)_k^2}{(2k)!},\qquad
		R_k=\frac{k\Gamma(k+5/2)\Gamma(k+B)}{\Gamma(k+C)^2}
		\]
		can be differentiated termwise at fixed \(\lambda\). With
		\(\psi=\Gamma'/\Gamma\), the coefficient of \(M_{2k}\) in
		\(\partial_s\Theta\) is
		\[
		D_k=\frac{a_k}{2}
		\left[(R_k-1)(\psi(k+B)-\psi(C))-(\psi(k+C)-\psi(k+B))\right].
		\]
		We keep the estimates of \cite[proof of Proposition~6.3, (6.22)]{threshold}
		for \(k\ge3\). In detail, the proof of Lemma~6.3 there gives
		\(D_k\le0\) for \(3\le k\le9\), while
		\(a_k M_{2k}\le(9/5)k^{-(1-s)/2}\). Part~2 of Lemma~6.4 there
		therefore gives
		\[
		\sum_{k\ge10}M_{2k}(D_k)_+
		\le \frac{297}{1024}\frac95=\frac{2673}{5120}.
		\]
		Only the first two modes need sharpening. For them
		\(a_1=2C^2\), \(a_2=2C^2(C+1)^2/3\), and, with \(A=1-\lambda\),
		\begin{equation*}
			M_{2} = A^{2}/4 + \lambda^{2}/3 \ge 1/7, \qquad
			M_{4} = A^{4}/8 + A^{2} \lambda^{2}/2 + \lambda^{4}/5 .
		\end{equation*}
		Completing the square gives the first lower bound. The convexity of
		\(M_4\), an average of fourth powers of affine functions, gives the second
		via the tangent at \(5/12\),
		\[
		M_4\ge \frac{2767}{55296}-\frac{\lambda-5/12}{1152}
		\ge \frac{6455}{129024}>\frac1{20}.
		\]
		Thus for \(D_1,D_2<0\) we have
		\(\partial_s\Theta\le D_1/7+D_2/20+2673/5120\).
		The routine \texttt{\_check\_tail\_gap\_bound} evaluates \(D_1,D_2\)
		and \(\Gamma(C)\) with 150-bit ball arithmetic on
		\(j/1000\le s\le(j+1)/1000\), \(0\le j<234\).
		Let\nobreakspace \begin{math} U_{1}, U_{2} \end{math} be upper\nobreakspace bounds
		for\nobreakspace \begin{math} D_{1}, D_{2} \end{math} and\nobreakspace \begin{math} L_{\Gamma} \end{math} a~lower
		bound for\nobreakspace \begin{math} \Gamma(C) \end{math}. For\nobreakspace each\nobreakspace \begin{math} j_{0} \end{math} in~the
		table, we take the~extrema of~the ball endpoints over
		\begin{math} j_{0} \le j < j_{0} + 39 \end{math}, evaluating the expressions separately
		on~each of the\nobreakspace \begin{math} 39 \end{math} intervals.
		\[
		\begin{array}{r@{\quad}rrr}
			\toprule j_{0} &U_{1} &U_{2} &L_{\Gamma}\\ \midrule
			0 &-4.826 &-5.560 &0.919\\
			39 &-4.700 &-5.605 &0.921\\
			78 &-4.582 &-5.652 &0.923\\
			117 &-4.471 &-5.700 &0.926\\
			156 &-4.366 &-5.749 &0.928\\
			195 &-4.267 &-5.799 &0.931\\ \bottomrule
		\end{array}
		\]
		Even taking the two upper\nobreakspace bounds independently over~all rows gives
		\begin{math} \partial_{s} \Theta \le -4.267/7 - 5.560/20 + 2673/5120 < -0.33 \end{math}
		on the strip. By \cite[Proposition 6.2 and (6.9)]{threshold} and
		Lemma~\ref{lem:gap}, along the stationary branch
		\[
		\Theta_\lambda=\frac{2^{2-q}\Gamma(q)}{\Gamma(q/2)^2}\Phi_\lambda>0,
		\qquad \lambda'(s)<0,\qquad
		T'(s)=\Theta_s+\Theta_\lambda\lambda'(s)\le\Theta_s .
		\]
		Integrating up to $\sigma$ gives
		\(T(s)\ge0.33(\sigma-s)\) for \(0<s\le\sigma\). In view of
		\(2^{q-2}\Gamma(C)^2\cdot0.33\ge 2^{3/2}\cdot0.91^2\cdot0.33>0.73\),
		\[
		\Delta_s\ge\frac{0.73 L2^{1-q}}{\Gamma(q)}(\sigma-s).
		\]
		We record a uniform lower bound for its contribution to \(-H'(0)\).
		Indeed,
		\[
		L\ge \frac{8\pi^3(0.835)^2}{(1+0.841^2)^{5/2}}>40,\quad
		2^{1-q}>0.15,\quad
		\alpha k^{1+s/2}\le1.22(1+1.22^2)^{1.12}<4.
		\]
		Logarithmic convexity gives
		\(\Gamma(q)\le\Gamma(7/2)^{8-2q}6^{2q-7}<4\).
		Since \(x<7\cdot10^{-5}\), we have
		\begin{equation}\label{eqn:A-gap-factor}
			\frac{0.73 L2^{1-q}(1+x)^{-d}}{\Gamma(q)\alpha k^{1+s/2}}
			>\frac{0.73\cdot40\cdot0.15\cdot0.999}{16}>0.249 .
		\end{equation}
		
		For\nobreakspace \begin{math} 0 < s \le 0.20 \end{math} we use the~bound
		\begin{math} M = 500000 + 1600 \log R \end{math} from \textbf{Proposition~\ref{prop:A-2}}.
		Since\nobreakspace \begin{math} D_{x} \ge 0 \end{math} and\nobreakspace \begin{math} \sigma > 0.23303 \end{math}, we
		have
		\begin{equation*}
			-H'(0) \ge \mathfrak{p}_{s} = \frac{0.73L2^{1 - q}(0.23303 - s)(1 + x)^{-d}}
			{\Gamma(q) \alpha k^{1 + s/2}} .
		\end{equation*}
		To compare this~bound with~the Taylor\nobreakspace remainder, we estimate
		\begin{math} 2 \mathfrak{p}_{s}/(M \varepsilon) \end{math}
		at\nobreakspace \begin{math} R = 128 \end{math} on~each of~the twenty intervals
		\begin{math} [j/100, (j + 1)/100] \end{math}, \begin{math} 0 \le j < 20 \end{math}. In
		\texttt{\_range\_tail\_low} we enclose \begin{math} u(s) \end{math}
		in\nobreakspace \begin{math} [0.835, 0.841] \end{math}. For\nobreakspace \begin{math} \alpha \end{math} we use
		this~interval or~its reciprocal, computing \begin{math} L \end{math}
		from\nobreakspace \begin{math} u(s) \end{math} in\nobreakspace both cases. We work at a~precision
		of\nobreakspace \begin{math} 150 \end{math} bits and round down the~smallest lower endpoint in~each
		group \begin{math} j_{0} \le j < j_{0} + 5 \end{math} to~obtain
		\[
		\begin{array}{c@{\quad}rrrr}
			j_{0} &0 &5 &10 &15\\ \hline
			(4, 3) &16.777 &10.317 &5.444 &1.826\\
			(3, 4) &13.797 &8.335 &4.321 &1.423
		\end{array}
		\]
		The numerator of the ratio increases with \(R\) because \(x\) decreases.
		The denominator decreases since
		\(R^{p+1}(M(R)R^{-p})'=1600-pM(R)<0\). Thus the ratio exceeds
		\(1.42\) for all \(R\ge128\). By \eqref{eqn:A-gap-factor} we have
		\[
		-H(\varepsilon)\ge\varepsilon(1-1/1.42)\mathfrak p_s
		>\varepsilon(1-1/1.42)\,0.249(0.23303-0.20)>0.35\varepsilon x .
		\]
		
		Now suppose \begin{math} 0.20 \le s \le \sigma \end{math}.
		Set\nobreakspace \begin{math} K = 16 \end{math}, \begin{math} x_{0} = 1/(0.9 \cdot 128^{2}) \end{math}
		and
		\begin{equation*}
			C = C_{0} = \frac{d(1 - x_{0})}{(1 + x_{0})^{d}[1 + x_{0}(K^{2} + 1) + x_{0}^{2}]} .
		\end{equation*}
		Since\nobreakspace \begin{math} x \le x_{0} \end{math} and
		\begin{math} e^{2h} + e^{-2h} \le K^{2} + 1 \end{math}
		on\nobreakspace \begin{math} 0 < h < \log K \end{math}, it follows from
		\textbf{Proposition~\ref{prop:A-2}} that
		\begin{math} D_{x}(h) \ge Cx \, 4\sinh^{2}h \end{math} throughout this~interval.
		Put\nobreakspace \begin{math} A = 1/(1 + u(s)^{2}) \end{math}, \begin{math} B = 1 - A \end{math}
		and\nobreakspace \begin{math} Z = Au + Bv \end{math}. Rotating each\nobreakspace factor of~the link to~align
		\begin{math} \xi \end{math} with~the first coordinate direction gives
		\begin{equation*}
			\frac{1}{L} \int_\Lambda f(\xi \cdot \omega) \, d \ell(\omega)
			= \langle f(Au + Bv) \rangle_{4, 3}
			= \langle f(Bu + Av) \rangle_{3, 4}.
		\end{equation*}
		In the binomial expansion of \((1-Z/\cosh h)^{-q}\), the odd terms
		vanish by symmetry. The even terms are nonnegative, so Tonelli's theorem
		applies even at the singular endpoint. With \(t=\tanh^2 h\),
		\(dh=dt/[2\sqrt t(1-t)]\), \(\sinh^2 h=t/(1-t)\), we obtain
		\begin{align*}
			W_{j} &= \frac{(q)_{2j}}{(2j)!} \, 2^{-q} \int_{0}^{\infty} 4\sinh^{2} h \, (\cosh h)^{-q - 2j} \, dh\\
			&= \frac{(q)_{2j}}{(2j)!} \, 2^{1 - q}\mathrm{B}(3/2, (q + 2j - 2)/2).
		\end{align*}
		For\nobreakspace \begin{math} \rho = e^{h} \ge K \end{math}, the inequalities
		\begin{math} 1 + \rho^{2} - 2 \rho Z \ge \rho^{2}(1 - 1/K)^{2} \end{math} and
		\begin{math} (\rho - \rho^{-1})^{2} \le \rho^{2} \end{math} give the~following upper\nobreakspace bound
		for~the entire omitted integral divided by\nobreakspace \begin{math} L \end{math}.
		\begin{equation*}
			T = (1 - 1/K)^{-2q} \int_{K}^{\infty} \rho^{1 - q} \, d \rho = (1 - 1/K)^{-2q}K^{2 - q}/(q - 2).
		\end{equation*}
		The sum of the first \(65\) even terms on \(h\ge\log K\) is bounded
		by this same tail, by positivity. Subtracting the bound from the partial
		sum integrated on the whole half-line gives, in either order,
		\begin{equation*}
			\frac{\int D_{x} k_{s}}{\alpha k^{1 + s/2} x} \ge
			\frac{LC_{0}}{\alpha k^{1 + s/2}} \left(\sum_{j = 0}^{64} W_{j} \langle Z^{2j} \rangle_{4, 3} - T \right).
		\end{equation*}
		Starting from\nobreakspace \begin{math} X_{0} = Y_{0} = 1 \end{math} and
		\begin{math} W_{0} = 2^{1 - q} \Gamma(3/2)\Gamma((q - 2)/2)/\Gamma((q + 1)/2) \end{math},
		we use the recurrences
		\begin{align*}
			X_{j + 1} &= X_{j} A^{2}(j + 1/2)/(j + 2), \qquad
			Y_{j + 1} = Y_{j} B^{2}(j + 1/2)/(j + 3/2),\\
			W_{j + 1} &= W_{j}(q + 2j)(q + 2j - 2)/[(2j + 1)(2j + 2)],\\
			\langle Z^{2j} \rangle_{4, 3} &= \sum_{i = 0}^{j}\binom{2j}{2i}X_{i} Y_{j - i}.
		\end{align*}
		Indeed, \begin{math} X_{i} = A^{2i} \langle u^{2i} \rangle_{4} \end{math} and
		\begin{math} Y_{i} = B^{2i} \langle v^{2i} \rangle_{3} \end{math}, and by~the beta integral
		we have \begin{math} \langle t^{2i} \rangle_{j} = (1/2)_{i}/(j/2)_{i} \end{math}.
		The routine \texttt{\_range\_tail\_moments} adds these \(65\) terms
		at 150 bits over the single box
		\([0.20,0.234]\times[0.835,0.841]\) for \((s,\alpha_{4,3})\),
		using \(B=1-A\) and the same \(L\) for both phases.
		After subtraction of \(T\) and multiplication by \(LC_0/(\alpha k^{1+s/2})\),
		the lower endpoints exceed \(7.5556\) and \(3.5668\), respectively.
		Combining with \eqref{eqn:A-gap-factor} gives
		\begin{equation*}
			-H'(0) \ge h_{0}x + 0.249(\sigma - s), \qquad (h_{0}^{43}, h_{0}^{34}) = (7.4, 3.5).
		\end{equation*}
		The term \(h_0x\) remains positive at the double root. To retain
		a fixed fraction of it we next sharpen the bound on \(H''\).
		
		To~bound the~stationary slope on~each of~the three intervals of~orders, we evaluate
		\begin{math} J(s, u^{2}) \end{math} in\nobreakspace \eqref{eqn:2-5} using \texttt{aperture\_integral} at
		a~precision of\nobreakspace \begin{math} 100 \end{math} bits with absolute and relative tolerances
		\begin{math} 2^{-60} \end{math}. As\nobreakspace in \textbf{Lemma~\ref{lem:A-1}}, we integrate
		to\nobreakspace \begin{math} 1 - \delta \end{math} with\nobreakspace \begin{math} \delta = 2^{-84} \end{math} and add
		the~error \begin{math} (c_{3}(s) + c_{4}(s))2^{s} \delta^{1 + s}/(1 + s) \end{math}.
		This~gives
		\[
		\begin{array}{c|ccc}
			s &0.20 &0.225 &0.231\\
			u &0.837 &0.836 &0.8355\\ \hline
			10^{5} J(s, u^{2}) &(-41, -40) &(-20, -19) &(-2.3, -2.2).
		\end{array}
		\]
		More precisely, the~scaled enclosures lie within \begin{math} 10^{-9} \end{math}
		of\nobreakspace \begin{math} -40.933763831 \end{math}, \begin{math} -19.462097326 \end{math}
		and\nobreakspace \begin{math} -2.237214261 \end{math}, respectively. The~signs in~the last row give
		upper\nobreakspace bounds for~the stationary slope. Indeed, by \textbf{Lemma~\ref{lem:2-1}} the~function
		\begin{math} (1 + u^{2})^{q}J(s, u^{2}) \end{math} decreases strictly
		in\nobreakspace \begin{math} u \end{math} at fixed\nobreakspace order. Each\nobreakspace test value thus lies above the~stationary
		slope at~the left\nobreakspace endpoint of~the corresponding interval. The~slope decreases
		with\nobreakspace \begin{math} s \end{math} and is still greater than\nobreakspace \begin{math} 0.8354 \end{math}
		at\nobreakspace \begin{math} \sigma \end{math}, so the~three slope intervals below cover the~branch
		up\nobreakspace to\nobreakspace \begin{math} \sigma \end{math}. For~the last row the calculation uses the~full
		rectangle with\nobreakspace \begin{math} s \le 0.234 \end{math}. Only the~portion of~the
		stationary\nobreakspace branch with \begin{math} 0.231 \le s \le \sigma \end{math} enters the~proof.
		
		Write \(T=g(1)\), \(P_0=16\pi^3/s\). Apply Lemma~\ref{lem:A-2}
		to the rescaled profile of Proposition~\ref{prop:A-2} at target radius
		one. With \(u,v\) the two angular coordinates, \(H(a)=\int_0^\infty I(r,a)\,dr\),
		where
		\[
		\begin{aligned}
			I(r,a)&=-P_0 r^{m-1}g(r)^{n-1}\langle ND^{-q}\rangle_{m,n},\\
			N&=g-(r-u)g'-Tv,\\
			D&=(r-1)^2+(g-T)^2+2r(1-u)+2gT(1-v).
		\end{aligned}
		\]
		We estimate the second variation on four regions. On the core we return
		to the volume integral before differentiating to control the cone vertex.
		On the other regions we differentiate this radial formula.
		
		For~the core \begin{math} r \le r_{0} = 1/16 \end{math}
		write\nobreakspace \begin{math} y = r \theta \end{math}, \begin{math} e = e_{n} \end{math},
		\begin{math} u = \theta \cdot e_{m} \end{math}
		and\nobreakspace \begin{math} v = \omega \cdot e \end{math}, with~the usual surface measure on~each
		sphere. In~the translated coordinate\nobreakspace \begin{math} w = z - Te \end{math} the~integral
		over~the second\nobreakspace factor
		\begin{equation*}
			F_{y}(a) = \int_{\R^{n}}[2 \mathbf{1}_{|w + Te| < g(r)} - 1](|y - e_{m}|^{2} + |w|^{2})^{-q} \, dw
		\end{equation*}
		has a~smooth kernel because \begin{math} \lvert y - e_{m} \rvert \ge 1 - r_{0} \end{math}.
		The~condition \begin{math} 2q > n \end{math} ensures integrability at\nobreakspace infinity.
		With \(A=\psi/(2g)\), \(B=-A^2/g\), let \(A_t,B_t\) denote the
		values at the target. For fixed \(r>0\) the moving sphere
		\(W=g\omega-Te\) has velocity \(W_a=A\omega-A_t e\) and normal speed
		\(S=A-A_t v\). Using \eqref{eqn:A-transport} with \(D=\ell^2\), we get
		\[
		F_y''=2g^{n-1}\int_{S^{n-1}}D^{-q}
		\left[(n-2)\frac{A^2}{g}-(n-1)\frac{AA_t v}{g}-B_t v
		-2q S\frac{W\cdot W_a}{D}\right]d\omega .
		\]
		This holds also at \(a=0\) by a one-sided limit, since \(g\ge\alpha r\).
		The point \(r=0\) is null for the \(y\)-integral.
		
		Apply the~divergence identity to~the field \begin{math} (Y - P)|Y - P|^{-7 - s} \end{math}
		with signed density \begin{math} 2 \mathbf{1}_{\lvert z \rvert < g} - 1 \end{math} in~the
		cylinder \begin{math} \lvert y \rvert < r_{0} \end{math}. The~jump across the~interface
		contributes twice the~outward flux through the~boundary
		of\nobreakspace \begin{math} \lvert z \rvert < g \end{math}. On~the lateral boundary the
		normal\nobreakspace component of~the displacement is
		\begin{math} (Y - P) \cdot (\theta, 0) = r_{0} - u \end{math}. The~boundary integral at~the
		vertical truncation tends to\nobreakspace zero at~the rate \begin{math} O(|z|^{n - 2q}) \end{math},
		leaving
		\begin{equation*}
			\int_{0}^{r_{0}} I(r, a)dr
			= \int_{\lvert y \rvert < r_{0}}F_{y}(a)dy +
			\frac{r_{0}^{m - 1}}{s} \int_{S^{m - 1}}(r_{0} - u)F_{r_{0} \theta}(a)d \theta .
		\end{equation*}
		The factor $r_0-u$ is independent of $a$. On the core,
		$D\ge(1-r_0)^2$, $g$ is bounded and $\psi\le x^{-d}$, so
		\[
		|F_y'(a)|\le Cg^{n-1}(A+A_t)
		\le C\big(x^{-d}g^{n-2}+g^{n-1}\big)\le C_R .
		\]
		This bound and the integrable second derivative estimate below justify
		both differentiations of the right-hand side, including the lateral term.
		This avoids differentiating $I(r,a)$ at the vertex.
		
		Define \begin{math} g_{v} = (br_{0}^{2} + 128^{-2})^{1/2} \end{math} and
		\begin{math} D_{*} = (1 - r_{0})^{2} + (\alpha - g_{v})^{2} \end{math}. Since
		\begin{math} a \psi \le 128^{-2} \end{math} and
		\begin{math} 0.8354 \le \alpha_{4, 3} \le 0.837 \end{math} on~these intervals, we
		have\nobreakspace \begin{math} g \le g_{v} < 0.076 \end{math}, \begin{math} \alpha > g_{v} \end{math}
		and\nobreakspace \begin{math} D \ge D_{*} > 1 \end{math}. Also,
		\begin{math} \psi \ge (r_{0}^{2} + 0.00007)^{-0.69} > 44 \end{math},
		\begin{math} A > 44/(2 \cdot 0.076) \end{math}, \begin{math} A_{t} < 0.607 \end{math},
		\begin{math} \lvert B_{t} \rvert < 0.446 \end{math}
		and \(A_t/A<0.003\). For the last term in \(F_y''\) we have
		\(|W|\le\sqrt D\) and \(|S|,|W_a|\le A+A_t\).
		After factoring out
		\begin{math} A^{2}/g \end{math}, we bound the~absolute value of~the expression in brackets
		by~the sum of\nobreakspace \begin{math} n - 2 \end{math} and
		\begin{equation*}
			3 \cdot 0.003 + 0.446 \cdot 0.076(0.152/44)^{2} + 7.24(1.003)^{2} \cdot 0.076 < 0.57 .
		\end{equation*}
		The~identity \begin{math} 2g^{n - 1}A^{2}/g = g^{n - 4} \psi^{2}/2 \end{math} leaves
		an~angular factor of \begin{math} |S^{m - 1}||S^{n - 1}|/2 = 4 \pi^{3} \end{math} in~the
		upper\nobreakspace bound. For~the radial factor, the inequality\nobreakspace \begin{math} n - 4 \le 0 \end{math}
		allows us to~use the lower\nobreakspace bound\nobreakspace \begin{math} g \ge \alpha r \end{math} together with
		\begin{math} \psi \le r^{-2d} \end{math}. We obtain
		\begin{equation*}
			r^{m - 1}g^{n - 4} \psi^{2} \le \alpha^{n - 4}r^{s - 1}, \qquad
			K_{0} = 4 \pi^{3}[(n - 2) + 0.57]D_{*}^{-q} \alpha^{n - 4}.
		\end{equation*}
		The~exponent of~the radius is\nobreakspace \begin{math} m - 1 + n - 4 - 4d = s - 1 \end{math}.
		For\nobreakspace \begin{math} s \ge s_{L} > 0 \end{math} the
		bound\nobreakspace \begin{math} K_{0}r^{s_{L} - 1} \end{math} on~the volume density is integrable and
		holds up\nobreakspace to the one-sided limit at\nobreakspace \begin{math} a = 0 \end{math}. On~the lateral boundary
		it is uniform in\nobreakspace \begin{math} u \end{math}, so we need only the~mean absolute value of~the
		displacement factor. Cauchy--Schwarz gives
		\begin{math} \langle \lvert r_{0} - u \rvert \rangle_{m} \le r_{0} + \langle u^{2} \rangle_{m}^{1/2} = r_{0} + 1/\sqrt{m} \end{math}.
		Integration in\nobreakspace \begin{math} r \end{math} for~the volume and evaluation
		at\nobreakspace \begin{math} r_{0} \end{math} for~the boundary give the~total bound
		\begin{equation*}
			K_{0} \left[\frac{r_{0}^{s_{L}}}{s_{L}} + \frac{(r_{0} + 1/\sqrt{m})r_{0}^{s_{L} - 1}}{s_{L}} \right].
		\end{equation*}
		The~routine \texttt{\_range\_tail\_hessian} uses the~names \texttt{gv}, \texttt{sep} and
		\texttt{k0} for\nobreakspace \begin{math} g_{v}, D_{*}, K_{0} \end{math}, respectively. The~variable
		\texttt{core} holds the~sum of~the bounds for~the volume and lateral boundary terms.
		
		Since\nobreakspace \begin{math} R \ge 128 \end{math}, \begin{math} 0.2 \le s \le 0.234 \end{math}
		and\nobreakspace \begin{math} 4/5 < \alpha < 6/5 \end{math}, we have
		\begin{math} d \varepsilon = b \delta^{2d + 2} \end{math}
		for\nobreakspace \begin{math} \delta = \sqrt{x} \end{math},
		\begin{math} \varepsilon < 2^{-16} \end{math} and\nobreakspace \begin{math} P_{0} < 2500 \end{math}. Put
		\begin{math} B = \psi/(r^{2} + \delta^{2}) \end{math},
		\begin{math} A = \psi + dr^{2} B \end{math} and\nobreakspace \begin{math} M = b - daB \end{math}.
		Then\nobreakspace \begin{math} 0 \le M \le b \end{math} by
		\begin{math} d \varepsilon = b \delta^{2d + 2} \end{math}. Thus
		\begin{math} g' = rM/g \end{math}, \begin{math} g \ge \alpha r \end{math},
		\begin{math} 0 \le g' \le \alpha \end{math} and\nobreakspace \begin{math} g'/g \le 1/r \end{math}. We
		also have\nobreakspace \begin{math} g_{a} = \psi/(2g) \end{math} and
		\begin{math} g_{aa} = -\psi^{2}/(4g^{3}) \end{math}.
		
		\textit{Estimate near the target radius.} For
		\begin{math} \lvert r - 1 \rvert \le 2^{-20} \end{math}, we
		have\nobreakspace \begin{math} 0.835 < g < 1.2 \end{math}, \begin{math} \psi < 1.001 \end{math},
		\begin{math} \lvert g_{a} \rvert < 0.60 \end{math}
		and\nobreakspace \begin{math} \lvert g_{aa} \rvert < 0.44 \end{math}. The
		identity\nobreakspace \begin{math} g^{2} - r^{2}M = aA \end{math} gives
		\[
		0\le g''=\frac{aMA}{g^3}
		+\frac{2d(d+1)a r^2\psi}{g(r^2+\delta^2)^2}
		\le\frac{(1.7+2\cdot0.7\cdot1.7)\psi}{gr^2}\,a\le6a.
		\]
		Here \(M/g^2\le r^{-2}\) and \(A\le1.7\psi\).
		For\nobreakspace \begin{math} F = \psi^{j} g^{-l} \end{math}, \begin{math} j, l \ge 1 \end{math}
		and\nobreakspace \begin{math} \lambda = 2dj + l \end{math}, we have
		\begin{equation*}
			|F'| \le \frac{\lambda F}{r}, \qquad
			|F''| \le F \left(\frac{\lambda(\lambda + 1)}{r^{2}} + l \frac{|g''|}{g} \right).
		\end{equation*}
		In fact, writing \(b_0=2dj\), we have
		\[
		\frac{(\psi^j)'}{\psi^j}=-\frac{b_0r}{r^2+\delta^2},\qquad
		\frac{(\psi^j)''}{\psi^j}=
		\frac{b_0[(b_0+1)r^2-\delta^2]}{(r^2+\delta^2)^2}.
		\]
		Their absolute values are bounded by \(b_0/r\) and
		\(b_0(b_0+1)/r^2\), respectively. The product rule with
		\(0\le g'/g\le1/r\) gives the stated estimates.
		For \(g_a=\psi/(2g)\) and \(g_{aa}=-\psi^2/(4g^3)\) use
		\(\lambda\le2.4,5.8\), respectively, \(r>0.999\) and \(g''\le6\cdot2^{-16}\).
		This gives
		\begin{equation*}
			\lvert g_{a}' \rvert < 1.45, \qquad \lvert g_{a}'' \rvert < 5, \qquad
			\lvert g_{aa}' \rvert < 2.6, \qquad \lvert g_{aa}'' \rvert < 18 .
		\end{equation*}
		For\nobreakspace \begin{math} f = g, g_{a}, g_{aa} \end{math} the corresponding numerator is
		\begin{equation*}
			f(r) - f(1) - (r - 1)f'(r) - (1 - u)f'(r) + (1 - v)f(1).
		\end{equation*}
		Taylor's formula bounds the~sum of~the first three terms by
		\begin{math} \tfrac{1}{2}(r - 1)^{2} \sup \lvert f'' \rvert \end{math}. Comparing with
		\begin{math} D \ge (r - 1)^{2} + 1.99(1 - u) + 1.39(1 - v) \end{math} gives
		\begin{equation*}
			\lvert N \rvert \le D, \qquad \lvert N_{a} \rvert \le 3D, \qquad \lvert N_{aa} \rvert \le 10D .
		\end{equation*}
		For~the radial term\nobreakspace \begin{math} (g - T)^{2} \end{math}, the first\nobreakspace two amplitude
		derivatives are bounded by \begin{math} 2(1.2)(1.45)(r - 1)^{2} \end{math} and
		\begin{math} 2(1.45^{2} + 1.2 \cdot 2.6)(r - 1)^{2} \end{math}.
		For\nobreakspace \begin{math} 2gT(1 - v) \end{math}, the corresponding bounds are
		\begin{math} 4(1.2)(0.60)(1 - v) \end{math} and
		\begin{math} 4(0.60^{2} + 1.2 \cdot 0.44)(1 - v) \end{math}. It follows
		that\nobreakspace \begin{math} \lvert D_{a} \rvert \le 4D \end{math}
		and\nobreakspace \begin{math} \lvert D_{aa} \rvert \le 11D \end{math}.
		
		For \(U=r^{m-1}g^{n-1}\) and \(j=(n-1)/2\in\{1,3/2\}\),
		\[
		U_a=j r^{m-1}\psi g^{2j-2},\qquad
		U_{aa}=j(j-1)r^{m-1}\psi^2g^{2j-4}.
		\]
		The estimates on \(g,\psi,r\) give \(U\le2\), \(|U_a|\le2\),
		\(|U_{aa}|\le1\). Hence \(UN\) and its first two amplitude derivatives
		are bounded by \(2D,8D,33D\),
		respectively. The product\nobreakspace rule gives
		\begin{equation*}
			\lvert \partial_{a}^{2}(UN D^{-q}) \rvert 
			\le [33 + 2 \cdot 8q \cdot 4 + 2q(q + 1)4^{2} + 2q \cdot 11] D^{1 - q}
			< 900D^{1 - q}.
		\end{equation*}
		For\nobreakspace \begin{math} a_{1} = 2r(1 - u) \end{math}
		and\nobreakspace \begin{math} a_{2} = 2gT(1 - v) \end{math}, the~angular probability density with
		respect to\nobreakspace \begin{math} da_{1} \, da_{2} \end{math} is
		\begin{align*}
			\frac{w_{m}(u)w_{n}(v)}{4rgT}
			\le \frac{1}{4 \pi rgT}
			\begin{cases}
				\sqrt{a_{1}/r}, &\textnormal{if }(m, n) = (4, 3),\\
				\sqrt{a_{2}/(gT)}, &\textnormal{if }(m, n) = (3, 4).
			\end{cases}
		\end{align*}
		Indeed, \begin{math} w_{3} = 1/2 \end{math},
		\begin{math} w_{4}(u) = 2 \sqrt{1 - u^{2}}/\pi \end{math}
		and\nobreakspace \begin{math} 1 - u^{2} \le 2(1 - u) \end{math}, and the\nobreakspace same inequality holds
		for\nobreakspace \begin{math} v \end{math}. Since\nobreakspace \begin{math} r > 0.99 \end{math}
		and\nobreakspace \begin{math} gT > 0.835^{2} > 0.69 \end{math}, by
		\begin{math} 1/(4 \pi \cdot 0.99 \cdot 0.69^{3/2}) < 0.2 \end{math} we see that the density
		is bounded\nobreakspace above by\nobreakspace \begin{math} 0.2 \sqrt{a_{i}} \end{math},
		where\nobreakspace \begin{math} i = 1 \end{math} for\nobreakspace \begin{math} (4, 3) \end{math}
		and\nobreakspace \begin{math} i = 2 \end{math} for\nobreakspace \begin{math} (3, 4) \end{math}. Integrating first
		along \begin{math} a_{1} + a_{2} = w \end{math} and then over \begin{math} w > 0 \end{math}
		gives
		\begin{equation*}
			\langle D^{1 - q} \rangle_{m, n} \le
			0.2 \cdot \tfrac{2}{3}\mathrm{B}(5/2, s/2)|r - 1|^{-s}
			\le 2|r - 1|^{-s},
		\end{equation*}
		since \begin{math} \mathrm{B}(5/2, s/2) \le 2/s \le 10 \end{math}.
		Since\nobreakspace \begin{math} P_{0} < 2500 \end{math} and
		\begin{math} 1800 < 2100 \max (r^{-6}, r^{3/2}) \end{math},
		taking\nobreakspace \begin{math} \eta_{0} = 2^{-20} \end{math} gives
		\begin{equation*}
			\int_{|r - 1| < \eta_{0}}|I_{aa}| \, dr \le
			2500 \cdot 2100 \bigl[(1 - \eta_{0})^{-6} + (1 + \eta_{0})^{3/2} \bigr] \frac{\eta_{0}^{1 - s}}{1 - s}.
		\end{equation*}
		
		\textit{Estimate for large source radii.} If\nobreakspace \begin{math} r > 1024 \end{math}, then we have
		\begin{math} 0.8r \le g \le 1.5r \end{math}, \begin{math} T \le 1.5 \end{math} and
		\begin{math} D \ge (r - 1)^{2} > 0.99r^{2} \end{math}.
		Since\nobreakspace \begin{math} \psi \le 1 \end{math}, we have
		\begin{equation*}
			\lvert g_{a} \rvert \le r^{-1}, \quad \lvert g_{aa} \rvert \le r^{-3}, \quad
			\lvert g_{a}' \rvert \le 2.5r^{-2}, \quad \lvert g_{aa}' \rvert \le 6r^{-4}
		\end{equation*}
		by~the preceding bound for\nobreakspace \begin{math} F' \end{math}.
		From\nobreakspace \begin{math} N = aA/g + ug' - Tv \end{math}, \begin{math} A \le 2 \end{math},
		\begin{math} \lvert T_{a} \rvert < 0.607 \end{math}
		and\nobreakspace \begin{math} \lvert T_{aa} \rvert < 0.446 \end{math}, it follows that
		\begin{equation*}
			\lvert N \rvert \le 3, \qquad
			\lvert \partial_{a}^{j} N \rvert \le \lvert \partial_{a}^{j} g \rvert + (r + 1) \lvert \partial_{a}^{j} g' \rvert + \lvert \partial_{a}^{j} T \rvert < 1
			\quad \textnormal{for all }j = 1, 2.
		\end{equation*}
		For\nobreakspace \begin{math} W = g \omega - Te \end{math} we
		have\nobreakspace \begin{math} \lvert W \rvert \le \sqrt{D} \end{math} and
		\begin{math} \lvert W_{a} \rvert , \lvert W_{aa} \rvert \le 1 \end{math}. It follows that
		\begin{math} \lvert D_{a} \rvert /D, \lvert D_{aa} \rvert /D \le 2/\sqrt{D} + 2/D < 0.01 \end{math}.
		For\nobreakspace \begin{math} 0 \le j \le 2 \end{math}, differentiating the~powers
		of\nobreakspace \begin{math} D \end{math} and\nobreakspace \begin{math} g^{2} = br^{2} + a \psi \end{math} yields
		\begin{math} \lvert \partial_{a}^{j} D^{-q} \rvert \le 2r^{-2q} \end{math} and
		\begin{math} \lvert \partial_{a}^{j} U \rvert \le 4r^{5} \end{math}. The product\nobreakspace rule gives
		\begin{math} \lvert I_{aa} \rvert \le 2500 \cdot 9 \cdot 4 \cdot 3 \cdot 2 \, r^{-2 - s} \end{math}.
		In~the computation we use the~larger bound
		\begin{equation*}
			\int_{1024}^{\infty} \lvert I_{aa} \rvert \, dr
			\le 2500 \cdot 216 \, \frac{1024^{-6/5}}{6/5}
			< 112 < 2500 \cdot 20 \cdot 9 \cdot 9170 \, \frac{1024^{-11/5}}{11/5}.
		\end{equation*}
		The same majorants with larger constants apply to \(I\) and \(I_a\)
		on the strip and at large radii. On the remaining closed intervals the
		denominator is bounded away from zero. Thus differentiation under the
		integral is justified there and on the strip and tail, while the core
		has already been treated by the transport identity.
		
		On~the remaining radial intervals, apply\nobreakspace \eqref{eqn:A-4}
		with\nobreakspace \begin{math} (a, t) = (r, g) \end{math} or\nobreakspace \begin{math} (g, r) \end{math}.
		Since\nobreakspace \begin{math} a \end{math} and\nobreakspace \begin{math} t \end{math} now denote radii, we
		write\nobreakspace \begin{math} \tau \end{math} for~the amplitude denoted by\nobreakspace \begin{math} a \end{math}
		in \textbf{Proposition~\ref{prop:A-2}}. The two choices give
		\begin{math} \mathcal{N} = N \end{math} and\nobreakspace \begin{math} \mathcal{N} = -N \end{math},
		respectively. The~program computes the~second Taylor coefficient of
		\begin{math} a^{3}t^{2} \langle \mathcal{N} D^{-q} \rangle_{4, 3} \end{math} in~the
		amplitude, so the~sign does not affect the~bound. To evaluate this coefficient
		near\nobreakspace \begin{math} r = 1 \end{math}, put\nobreakspace \begin{math} x = (cR^{2})^{-1} \end{math},
		\begin{math} B_{0} = r^{2} + x \end{math}, \begin{math} e = r^{2} - 1 \end{math},
		\begin{math} z = e/B_{0} \end{math} and
		\begin{math} f(y) = by + \tau(y + x)^{-d} \end{math}. The~binomial expansion gives
		\[
		\begin{gathered} \frac{f(r^{2}) - f(1)}{e} = f_{1} = b - \tau d \psi B_{0}^{-1}{}_{2}F_{1}(1, d + 1; 2; z),\\ \frac{f'(r^{2}) - f_{1}}{e} = f_{2} = \tfrac{1}{2} \tau \psi B_{0}^{-2}d(d + 1){}_{2}F_{1}(1, d + 2; 3; z).\end{gathered}
		\]
		Indeed \(1+x=B_0(1-z)\), so the two hypergeometric functions result
		from removing the constant term and then the linear term of
		\((1-z)^{-d}\). Analytic continuation extends both identities to \(z<1\).
		When the radial cell satisfies \(\inf |r-1|>1/4\), the code forms
		\(D_1=(g-T)/(r-1)\) and \(D_2=(D_1-g')/(r-1)\) directly.
		Otherwise it uses
		\[
		D_1=\frac{(r+1)f_1}{g+T},\qquad
		D_2=\frac{-(r+1)^2f_2+f'(r^2)(D_1-T)/g}{g+T}.
		\]
		For the second identity subtract \(g'=rf'(r^2)/g\) from the first,
		use \(f_1=f'(r^2)-(r^2-1)f_2\), and note that
		\(g-rT=(r-1)(D_1-T)\).
		In~the angular identity\nobreakspace \eqref{eqn:A-4}, take\nobreakspace \begin{math} p = q - 1 \end{math}
		and\nobreakspace \begin{math} l = p, p - 1 \end{math}. For~either sign,
		set\nobreakspace \begin{math} A = A_{\pm} \end{math}, \begin{math} u_{1} = l/2 \end{math},
		\begin{math} u_{2} = (l + 1)/2 \end{math}, \begin{math} e_{l} = 3/2 - l \end{math} and
		\begin{math} z' = (A - B)(A + B)/A^{2} \end{math}. We use the~ordinary formula
		for\nobreakspace \begin{math} J_{l} \end{math} when~the program certifies
		\((B/A)^2<0.7\). Otherwise we use \cite[(15.8.4)]{DLMF},
		\begin{align*}
			A^{l}J_{l}(A, B)
			&= \frac{\Gamma(e_{l}) \, {}_{2}F_{1}(u_{1}, u_{2}; 1 - e_{l}; z')}{\Gamma(2 - u_{1})\Gamma(2 - u_{2})}\\
			& \quad +\frac{\Gamma(-e_{l})(z')^{e_{l}} \, {}_{2}F_{1}(2 - u_{1}, 2 - u_{2}; 1 + e_{l}; z')}{\Gamma(u_{1})\Gamma(u_{2})} .
		\end{align*}
		Here\nobreakspace \begin{math} 0 < z' < 1 \end{math} since each\nobreakspace compact cell stays away
		from\nobreakspace \begin{math} r = 1 \end{math}, and\nobreakspace \begin{math} e_{l} = -s/2 \end{math}
		or\nobreakspace \begin{math} -1 - s/2 \end{math} is nonintegral. In\nobreakspace both orders
		\begin{math} b_{-} = (r - 1)^{2}(1 + D_{1}^{2}) \end{math}
		and\nobreakspace \begin{math} b_{+} = b_{-}+4tt_{0} \end{math}.
		With\nobreakspace \begin{math} g' = rf'(r^{2})/g \end{math}, the two expressions
		for\nobreakspace \begin{math} c_{-} \end{math} in\nobreakspace \eqref{eqn:A-4} are
		\begin{equation*}
			(r - 1)^{2}D_{2} + \frac{f'(r^{2})b_{-}}{2g}, \qquad
			-(r - 1)^{2}D_{2} + \frac{b_{-}}{2g},
		\end{equation*}
		respectively, and \begin{math} c_{+} = c_{-}+2t_{0}(a' + t't/a) \end{math}.
		
		We use 112-bit ball arithmetic with outward rounding. We take the~intervals
		\begin{math} 0 \le x \le 1/(c128^{2}) \end{math} and
		\begin{math} 0 \le \tau \le c^{-d}128^{-2d - 2} \end{math} independently. For\nobreakspace each
		amplitude \begin{math} \tau \end{math}, we evaluate the~angular formula
		at\nobreakspace \begin{math} \tau + X \end{math} modulo \begin{math} X^{3} \end{math} in~the formal
		variable\nobreakspace \begin{math} X \end{math}. By~the chain\nobreakspace rule, the~resulting intervals enclose the
		Taylor\nobreakspace coefficients at\nobreakspace \begin{math} X = 0 \end{math}. If
		\begin{math} z = z_{0} + z_{1} X + z_{2} X^{2} \end{math}, then
		\begin{math} [X^{2}]F(z) = F'(z_{0})z_{2} + F''(z_{0})z_{1}^{2}/2 \end{math}. For~the Gauss
		function, \cite[(15.5.1)--(15.5.2)]{DLMF} gives the derivatives by
		shifting all three parameters by \(j=1,2\) and multiplying by
		\((a')_j(b')_j/(c')_j\).
		On~each source interval we double the upper\nobreakspace bound for~the absolute value of~the second
		coefficient, then multiply by\nobreakspace \begin{math} P_{0} \end{math} and~the interval length.
		Summing over~the intervals gives a~bound valid for\nobreakspace all\nobreakspace \begin{math} R \ge 128 \end{math}
		and \begin{math} 0 \le \tau \le \varepsilon \end{math}. The~geometry of~this compact region
		ensures that the denominators are positive. The~program also rejects any~nonfinite
		enclosure.
		
		The~source intervals have endpoints \begin{math} 2^{i} \end{math}
		for\nobreakspace \begin{math} -4 \le i \le -1 \end{math}, \begin{math} 1 - 2^{-i} \end{math}
		for\nobreakspace \begin{math} 2 \le i \le 20 \end{math}, \begin{math} 1 + 2^{-i} \end{math}
		for\nobreakspace \begin{math} 20 \ge i \ge 1 \end{math} and\nobreakspace \begin{math} 2^{i} \end{math}
		for\nobreakspace \begin{math} 1 \le i \le 10 \end{math}. We omit the~central strip from~the sum since we
		have estimated it separately. In~the three parameter boxes we subdivide each~remaining
		interval into\nobreakspace \begin{math} N = 128, 256, 512 \end{math} equal parts, respectively.
		The table gives an integer upper bound on \(M=\sup_{0\le a\le\varepsilon}|H''(a)|\)
		and a lower bound on the permissible size of \(M\). To see the latter,
		let \(s_U\) denote the right endpoint of the given order interval.
		Since \(x/\varepsilon=c^{d-1}R^{2d}\),
		\(\varepsilon\le0.9^{-0.75}R^{-3.38}<1.1R^{-3.38}\), and
		\(\sigma-s\ge(0.23303-s_U)_+\) on the stable portion of that interval,
		\[
		\frac{2[h_0x+0.249(\sigma-s)]}{\varepsilon}\ge
		2h_0c^{d-1}128^{2d}+
		\frac{2\cdot0.249}{1.1}(0.23303-s_U)_+128^{3.38}.
		\]
		The columns headed \emph{Allowed} round lower bounds on the right-hand
		side down to integers.
		
		\begin{center}\small\begin{tabular}{@{}llrrrr@{}}\toprule
				Order interval & Slope interval & $M_{43}$ & Allowed $43$ & $M_{34}$ & Allowed $34$\\\midrule
				$[0.20,0.225]$ & $[0.8354,0.837]$ & 50,259 & 60,564 & 13,561 & 52,887\\
				$[0.225,0.231]$ & $[0.8354,0.836]$ & 18,545 & 24,383 & 5,173 & 16,808\\
				$[0.231,0.234]$ & $[0.8354,0.8355]$ & 10,884 & 12,113 & 3,116 & 4,589\\\bottomrule\end{tabular}\end{center}
		
		We give the~details of~the summation in \texttt{\_range\_tail\_hessian}. There
		are\nobreakspace \begin{math} 3 + 19 + 19 + 10 = 51 \end{math} finite intervals outside the~central
		strip. In~the first\nobreakspace two columns of~the following table, \begin{math} s_{L} \end{math}
		denotes the left\nobreakspace endpoint of~the interval of~orders and\nobreakspace \begin{math} mn \end{math} denotes
		the~order of~the factors. The~next four columns are upper endpoints rounded
		up\nobreakspace to\nobreakspace \begin{math} 10^{-3} \end{math} for~the core including its~lateral boundary,
		the\nobreakspace \begin{math} 51N \end{math} remaining cells, the~strip and~the distant sources,
		respectively. The~last column is~the lower endpoint of~the allowance rounded down
		to\nobreakspace \begin{math} 10^{-3} \end{math}. {\small
			\[
			\begin{array}{crrrrrr}
				\toprule
				s_{L} &mn &\textnormal{Core} &\textnormal{Cells} &\textnormal{Strip} &\textnormal{Tail} &\textnormal{Allowance}\\ \midrule
				0.20 &43 &1588.228 &47930.215 &292.365 &447.198 &60564.413\\
				0.20 &34 &673.698 &12147.201 &292.365 &447.198 &52887.932\\
				0.225 &43 &1310.330 &16466.433 &320.202 &447.198 &24383.047\\
				0.225 &34 &550.474 &3854.742 &320.202 &447.198 &16808.446\\
				0.231 &43 &1253.586 &8847.190 &335.107 &447.198 &12113.436\\
				0.231 &34 &524.703 &1808.433 &335.107 &447.198 &4589.365\\ \bottomrule
			\end{array}
			\]}
		The tightest comparison occurs in phase \(43\) on the last interval.
		The four upper entries sum to \(10883.081<10884\), while the allowance
		exceeds \(12113\). For the six integer comparisons the smallest difference
		between nine times the allowance and ten times the upper bound is
		\(9\cdot12113-10\cdot10884=177>0\).
		Therefore \(M\varepsilon/2\le0.9[h_0x+0.249(\sigma-s)]\) and
		\begin{equation*}
			-H(\varepsilon) \ge 0.1h_{0} \varepsilon x \ge 0.35 \varepsilon x.
		\end{equation*}
		In\nobreakspace both cases \begin{math} \varepsilon x = c^{-d - 1}R^{-\mu - 3} \end{math} and
		\begin{math} c^{d + 1} \le \max (1, 2.2^{1.75}) < 4 \end{math}. Rescaling introduces the
		factor\nobreakspace \begin{math} R^{-s} \end{math} and gives the~desired curvature estimate in~the
		original variables.
		
	\end{proof}
	
	\begin{proposition}\label{prop:A-4}
		For either order of the factors let \(a,d>0\), \(b=a^2\), and
		\(c=b/d\). Define \(g_b,G_{mn}\) by \eqref{eqn:2-1} with \(d\)
		now independent of \(s\). Put
		\[
		C(a)=\{|y|>a|x|\},\qquad
		P=(Re_m,g_b(R)e_n),\qquad Q=(\rho e_m,a\rho e_n).
		\]
		For any \(0<s_0<1\) the difference
		\[
		H_s[G_{mn}](P)-H_s[C(a)](Q)
		\]
		extends jointly continuously to \(0\le s\le s_0\), \(R\ge0\),
		\(a,d,\rho>0\). In particular, \(H_{mn}\) on the stationary branch
		extends continuously to \([0,\sigma]\times[0,T]\) for every \(T<\infty\).
	\end{proposition}
	\begin{proof}
		Take \(a,d,\rho\) in compact subintervals of \((0,\infty)\) and
		\(0\le R\le T\). Use the same displacement \(W\) relative to the
		respective targets \(P,Q\). For
		\(F(x,y)=|y|^2-b|x|^2-(1+c|x|^2)^{-d}\) and
		\(F^0(x,y)=|y|^2-b|x|^2\), we have
		\begin{gather*}
			|\nabla F(P)|\ge 2g_b(R)\ge2,\qquad |\nabla F^0(Q)|\ge2a\rho,\\
			\sup_{a,d,\rho,R}\bigl(\|D^2F\|_{L^\infty(B_1(P))}
			+\|D^2F^0\|_{L^\infty(B_1(Q))}\bigr)<\infty .
		\end{gather*}
		Continuity of~the Hessians on~the indicated compact\nobreakspace sets of parameters and points gives
		uniform bounds even at\nobreakspace \begin{math} R = 0 \end{math}. Taylor's formula confines
		the~symmetric difference of each\nobreakspace phase and~its tangent halfspace to~the band
		\begin{math} \lvert \omega \cdot \nu \rvert \le C_{T}t \end{math} on~the sphere of
		radius\nobreakspace \begin{math} t \end{math}. The~band occupies a~fraction
		\begin{math} O_{T}(t) \end{math} of~the sphere. Subtracting the~tangent halfspace
		contribution separately in each phase, we obtain the uniform error
		\(C_T\int_0^\epsilon t^{-s_0}\,dt=C_T\epsilon^{1-s_0}/(1-s_0)\)
		near the origin. At large radii we have
		\begin{math} a^{2}r^{2} < g_{b}(r)^{2} = a^{2}r^{2} + (1 + cr^{2})^{-d} \le a^{2}r^{2} + 1 \le (ar + 1)^{2} \end{math},
		so \begin{math} 0 < g_{b}(r) - ar \le 1 \end{math}. On
		\begin{math} \lvert W \rvert = t \ge M \ge 1 \end{math}, even with~the bounded translations
		of~the targets, the two phases can differ only where
		\(\big||W_y|-a|W_x|\big|\le C_T\). Writing
		\((|W_x|,|W_y|)=t(\cos\theta,\sin\theta)\), the angular density
		is bounded and \((\sin\theta-a\cos\theta)'\ge\min(1,a)>0\)
		on \([0,\pi/2]\). Thus the fraction of the sphere occupied by the
		difference is \(O_T(t^{-1})\) and the tail is at most
		\(C_T\int_M^\infty t^{-2}\,dt=C_T/M\), including at \(s=0\).
		
		On the intervening annulus the kernels are uniformly bounded. As the
		parameters vary, the translated indicators converge pointwise off the
		limiting boundaries, which have measure zero. Dominated convergence there
		and the two uniform errors prove joint continuity for the difference.
		
		On the stationary branch take \(\rho=1\), \(d=(3-s)/4\) and
		\(a=\alpha(s)\) or \(1/\alpha(s)\). The slopes have positive
		limits at zero by \cite[Proposition~2.2 and Appendix~C]{threshold}.
		The cone curvature vanishes for \(s>0\) by Lemma~\ref{lem:2-1},
		so the difference gives the required extension of the cap curvature.
	\end{proof}
	
	\flushbottom
	
	\section{Complex bounds for the compact computation}\label{app:B-1}
	The~estimates of Appendix~\ref{app:A-1} cover radii near~the axes and at\nobreakspace infinity. Only
	a~compact~interval of~radii remains for~the two~curvatures. For~the interpolation estimate
	in Appendix~\ref{app:C-1} we derive complex bounds in~the order\nobreakspace \begin{math} s \end{math}
	and in~the logarithm \begin{math} t \end{math} of~the radius. We begin by finding a~disk
	in~the order variable on~which the~stationary slope is holomorphic.
	
	\begin{proposition}\label{prop:B-1}
		The~positive stationary slope\nobreakspace \begin{math} \alpha(s) \end{math}, defined
		for\nobreakspace \begin{math} 0 < s \le 0.234 \end{math}, has a~holomorphic extension to~a neighborhood
		of~the disk \begin{math} \lvert s - 0.117 \rvert \le 0.55 \end{math}. Throughout this
		closed\nobreakspace disk, \begin{math} \lvert \alpha(s) - 0.838 \rvert < 0.019 \end{math}.
	\end{proposition}
	
	\begin{proof}
		Write \begin{math} J_{*}(s, a) = J(s, a^{2}) \end{math} for~the residual
		in\nobreakspace \eqref{eqn:2-5}. For\nobreakspace \begin{math} 0 < s \le 0.234 \end{math}, the~residual has just
		one~positive real zero, the~stationary slope, by~the monotonicity established after
		that~equation. We shall use\nobreakspace \eqref{eqn:2-4} to evaluate the angular\nobreakspace integral for complex
		\begin{math} s \end{math}. All complex powers in~this appendix use the~principal logarithm
		of~the base.
		
		We first\nobreakspace estimate the~residual on~the larger bidisk
		\begin{math} \lvert s - 0.117 \rvert \le 0.80 \end{math},
		\begin{math} \lvert a - 0.838 \rvert \le 0.2 \end{math},
		with\nobreakspace \begin{math} 0 \le r < 1 \end{math} real. The~bounds
		\begin{math} -0.683 \le \Re s \le 0.917 \end{math},
		\begin{math} w_{3}, w_{4} \le 1 \end{math}
		and\nobreakspace \begin{math} \lvert v - ru \rvert \le 2 \end{math} give,
		for\nobreakspace every\nobreakspace \begin{math} \lvert u \rvert \le 1 \end{math},
		\begin{align*}
			\int_{-1}^{1}|v-ru|^{-\Re s}w_n(v)\,dv
			&\le\int_{-1}^{1}|t|^{-0.917}\,dt+2^{0.683}\\
			&=\frac{2}{0.083}+2^{0.683}<26.
		\end{align*}
		The first\nobreakspace term on~the right accounts for~the
		region\nobreakspace \begin{math} \lvert v - ru \rvert < 1 \end{math}. Integration
		in\nobreakspace \begin{math} u \end{math} with respect to\nobreakspace \begin{math} w_{m}(u) \, du \end{math} now
		gives\nobreakspace \begin{math} \lvert T_{m, n}(r) \rvert < 26 \end{math}. The~real parts of~the two
		denominator bases are bounded below by \(0.36\) and \(1\),
		respectively, since \(\Re(a^2)=(\Re a)^2-(\Im a)^2
		\ge0.638^2-0.2^2>0.36\) on the disk.
		Write\nobreakspace \begin{math} q = (7 + s)/2 \end{math}. The~phase factor in\nobreakspace either inverse power has
		modulus at\nobreakspace most \begin{math} \exp (0.4 \pi/2) < 2 \end{math}. Using also
		\begin{math} \Re q < 4 \end{math} and
		\begin{math} (1 - r^{2})^{\Re s} \le (1 - r)^{-0.683} \end{math}, we obtain
		\begin{equation*}
			\lvert J_{*}(s, a) \rvert \le 26 \cdot 2 \frac{0.36^{-4} + 1}{0.317} < 10^{4}.
		\end{equation*}
		For holomorphy we need an~integrable majorant on~a neighborhood of~the closed bidisk.
		The\nobreakspace same calculation on~the wider strip \begin{math} -0.70 < \Re s < 0.93 \end{math} gives
		the~angular bound \begin{math} 2/(1 - 0.93) + 2^{0.7} < 31 \end{math}. Before angular
		integration we can bound the~absolute value of~the integrand by a~constant times
		\begin{equation*}
			(1 - r)^{-0.70} \left(1 + |v - ru|^{-0.93} \right) .
		\end{equation*}
		Integration first in\nobreakspace \begin{math} v \end{math} shows that the majorant has finite integral.
		Off~the null set\nobreakspace \begin{math} v = ru \end{math} the~integrand is holomorphic
		in\nobreakspace \begin{math} (s, a) \end{math}, as~both denominator bases remain in~the right half-plane
		on~a neighborhood of~the closed bidisk. Joint holomorphy on~this neighborhood follows by
		holomorphic dependence under~the integral sign.
		
		The multiplier in
		\[
		K(s,a)=\frac{1-s}{0.883}J_*(s,a)
		\]
		is nonzero and has modulus at most \(1+0.80/0.883<2\) on the larger
		disk. It reduces the variation in \(s\) without changing the zeros.
		Write\nobreakspace \begin{math} s = 0.117 + 0.55z \end{math}
		and\nobreakspace \begin{math} a = 0.838 + 0.019w \end{math}. For~the expansion
		\begin{math} K(s, a) = \sum c_{ij}z^{i}w^{j} \end{math}, Cauchy's estimate gives
		\begin{math} \lvert c_{ij} \rvert \le 2 \cdot 10^{4}u^{i}v^{j} \end{math}
		with\nobreakspace \begin{math} u = 0.55/0.80 \end{math} and\nobreakspace \begin{math} v = 0.019/0.2 \end{math}.
		With\nobreakspace \begin{math} N = 60 \end{math}, \begin{math} L = 10 \end{math},
		\begin{math} \zeta = e^{2 \pi i/N} \end{math} and
		\begin{math} \eta = e^{2 \pi i/L} \end{math}, define
		\begin{equation*}
			b_{ij} = \frac{1}{NL} \sum_{k = 0}^{N - 1} \sum_{l = 0}^{L - 1}
			K(0.117 + 0.55 \zeta^{k}, 0.838 + 0.019 \eta^{l})\zeta^{-ki} \eta^{-lj}.
		\end{equation*}
		The coefficient estimate ensures absolute convergence on~the closed unit\nobreakspace bidisk.
		Interchange the~series with~the finite sums and average
		\begin{math} \zeta^{k(i' - i)} \end{math} over \begin{math} k \end{math}. This~average
		is~one when\nobreakspace \begin{math} N \end{math} divides \begin{math} i' - i \end{math} and zero
		otherwise. Averaging in~the other coordinate in the~same~way yields
		\begin{math} b_{ij} = \sum_{p, h \ge 0}c_{i + pN, j + hL} \end{math}
		for\nobreakspace \begin{math} 0 \le i < N \end{math}, \begin{math} 0 \le j < L \end{math}. Cauchy's
		estimate for~the complementary indices gives
		\begin{equation*}
			\sum_{i \ge N\ {\rm or}\ j \ge L} \lvert c_{ij} \rvert 
			\le E := 2 \cdot 10^{4} \frac{u^{N} + v^{L}}{(1 - u)(1 - v)} < 0.000017 .
		\end{equation*}
		Each~omitted Taylor coefficient enters exactly one~finite Fourier\nobreakspace coefficient. Thus on~the
		unit\nobreakspace bidisk the~polynomial \begin{math} \sum b_{ij}z^{i}w^{j} \end{math} approximates
		the~series to~within \begin{math} 2E \end{math}. We use \texttt{certify\_complex\_aperture}
		in \texttt{bdg\_range.py} to~verify the inequalities
		\begin{equation*}
			\lvert b_{01} \rvert > 0.0077075, \qquad \sum_{(i, j) \ne (0, 1)} \lvert b_{ij} \rvert < 0.007573 .
		\end{equation*}
		The\nobreakspace \begin{math} 600 \end{math} nodes all satisfy
		\begin{math} -0.433 \le \Re s \le 0.667 \end{math}. For\nobreakspace \begin{math} J_{*} \end{math} we
		use 105 bits of precision, setting both the absolute and relative tolerances
		to\nobreakspace \begin{math} 10^{-11} \end{math} and limiting the~depth to\nobreakspace \begin{math} 120 \end{math}
		and~the number of evaluations to\nobreakspace \begin{math} 100000 \end{math}. The~quadrature uses
		the~angular formula\nobreakspace \eqref{eqn:2-4} up\nobreakspace to\nobreakspace \begin{math} r = 1 - \delta \end{math},
		where\nobreakspace \begin{math} \delta = 2^{-85} \end{math}. Holomorphic continuation from~the real
		interval justifies the~angular formula at~these nodes. For\nobreakspace \begin{math} r < 1 \end{math}
		the~Gauss series converges locally uniformly in~the parameters, and~the gamma factors are
		regular. On~the omitted interval \begin{math} 1 - \delta \le r < 1 \end{math} the~real
		parts of~both denominator bases exceed one. The~angular bound is
		\begin{math} 2/(1 - 0.667) + 2^{0.433} < 7.5 \end{math}, while the~phase factors have
		modulus strictly less\nobreakspace than two. Integrating the~bound
		\begin{math} (1 - r^{2})^{\Re s} \le (1 - r)^{-0.44} \end{math} then gives a~tail of
		modulus at\nobreakspace most \begin{math} 30 \delta^{0.56}/0.56 \end{math}. The~real weights
		in the integral definition of \(T_{m,n}\) and the principal logarithm
		on the right half-plane give
		\(J_*(\bar s,\bar a)=\overline{J_*(s,a)}\). Conjugation acts on
		the indices by \((k,l)\mapsto(-k\bmod N,-l\bmod L)\).
		It fixes exactly the four pairs with
		\(k\in\{0,30\}\), \(l\in\{0,5\}\), giving
		\(4+(600-4)/2=302\) quadratures. Analytic boxes must avoid
		\([1,\infty)\) in the argument \(r^2\) of the Gauss function and
		the cuts of all principal powers. If the tests fail, the integrator
		subdivides or uses direct interval evaluation on a real subinterval.
		
		We add \begin{math} 30 \delta^{0.56}/0.56 \end{math} to~the error in~each of~the real and
		imaginary parts. Every~resulting enclosure of\nobreakspace \begin{math} J_{*} \end{math} is finite and
		has radius less\nobreakspace than\nobreakspace \begin{math} 10^{-8} \end{math}. Denote
		by\nobreakspace \begin{math} d_{ij} \end{math} the~finite Fourier\nobreakspace coefficients
		of\nobreakspace \begin{math} J_{*} \end{math}, summing first over \begin{math} k \end{math} and then
		over \begin{math} l \end{math} as\nobreakspace before. At~node \begin{math} k \end{math} the~multiplier
		is \begin{math} 1 - (0.55/0.883)\zeta^{k} \end{math}, so
		\begin{equation*}
			b_{ij} = d_{ij} - \frac{0.55}{0.883}d_{(i - 1)\bmod N, j}.
		\end{equation*}
		Ball arithmetic throughout this calculation yields
		\begin{equation*}
			|b_{01} + 0.0077075827| < 2 \cdot 10^{-10}, \qquad
			\left|\sum_{(i, j) \ne (0, 1)}|b_{ij}| - 0.0075720 \right| < 10^{-7}.
		\end{equation*}
		In\nobreakspace particular, both coefficient estimates hold.
		
		For\nobreakspace \begin{math} \lvert z \rvert \le 1 \end{math}
		and\nobreakspace \begin{math} \lvert w \rvert = 1 \end{math}, the~estimates above bound the~modulus
		of~the difference between \begin{math} K(s, a) \end{math}
		and\nobreakspace \begin{math} b_{01}w \end{math} by
		\begin{math} 0.007573 + 2E < \lvert b_{01} \rvert \end{math}. By~Rouch\'e's theorem, there
		is exactly one~zero in\nobreakspace \begin{math} \lvert w \rvert < 1 \end{math}, counted with
		multiplicity. This~zero is simple. The~local holomorphic branches coincide on overlaps
		since~the zero is unique. By compactness the~strict inequality on~the circle persists for
		a~slightly larger \begin{math} z \end{math}-disk.
		
		When\nobreakspace \begin{math} 0 < s \le 0.234 \end{math}, the~complex conjugate of~the zero is also
		a~zero in~the disk and hence coincides with it. The~disk for~the slope lies in~the right
		half-plane, so this~real zero is~the positive stationary slope.
		
	\end{proof}
	
	For~either order of~the factors, we now allow \begin{math} b \end{math} to~vary
	independently of~the stationarity condition. We consider the two profiles
	\begin{math} g(v) = [bv^{2} + (1 + bv^{2}/d)^{-d}]^{1/2} \end{math} and
	\begin{math} g_{0}(v) = \sqrt{b} \, v \end{math}, with\nobreakspace \begin{math} d = (3 - s)/4 \end{math}
	and\nobreakspace \begin{math} q = (7 + s)/2 \end{math}.
	\begin{proposition}\label{prop:B-2}
		Use \(D_f,P_f,T,U,V\) and \(I(f)\) from Lemma~\ref{lem:A-2}
		for \(f=g,g_0\). For \(g\) take \(x=1/c\), amplitude \(c^{-d}\)
		in that lemma, where \(c=b/d\). For \(g_0\) take amplitude zero.
		For real \(b,R>0\) and \(0<s<1\) define
		\begin{equation} \label{eqn:B-1}
			\mathcal{F}(s, b, R) = \pi^{-7/2} \Gamma(q)(1 + R^{2})^{q/2}
			\bigl(H_{s}[D_{g}](P_{g}) - H_{s}[D_{g_{0}}](P_{g_{0}}) \bigr).
		\end{equation}
		Then the real boundary identity reads
		\begin{equation}\label{eqn:B-2}
			H_s[D_f](P_f)=-\frac{16\pi^3}{s}I(f),\qquad
			I(f)=\int_0^\infty v^{m-1}f(v)^{n-1}\langle ND^{-q}\rangle_{m,n}\,dv .
		\end{equation}
		Let\nobreakspace \begin{math} b(a) = a^{2} \end{math} for~the order\nobreakspace \begin{math} (4, 3) \end{math}
		and\nobreakspace \begin{math} b(a) = a^{-2} \end{math} for~the order\nobreakspace \begin{math} (3, 4) \end{math}.
		For\nobreakspace \begin{math} R = e^{t} \end{math}, \begin{math} \mathcal{F}(s, b(a), e^{t}) \end{math}
		extends jointly holomorphically in\nobreakspace \begin{math} (s, a, t) \end{math} to~a neighborhood of
		\begin{equation*}
			\lvert s - 0.117 \rvert \le 0.55, \qquad \lvert a - 0.838 \rvert \le 0.019, \qquad \lvert \Im t \rvert \le 0.65.
		\end{equation*}
		More precisely, put $\beta=\sqrt b$, $R=\rho e^{i\vartheta}$,
		$\vartheta=\Im t$, $z=\Re s$ and $L=1+bv^2/d$.
		Let $I_s(f)$ be \eqref{eqn:B-2} integrated along
		$v=u e^{i\vartheta}$, $u>0$, with the principal powers. Both integrals
		are jointly holomorphic on this neighborhood, and
		\begin{equation}\label{eqn:B-3}
			|I_s(f)|\le10^5\ell^{-z},\qquad
			\ell=\begin{cases}\max(1,\rho),&f=g,\\ \rho,&f=g_0.\end{cases}
		\end{equation}
		The extension is given, with a removable singularity at $s=0$, by
		\begin{equation}\label{eqn:B-4}
			\mathcal F(s,b,R)=-\frac{16\Gamma(q)}{\sqrt\pi}
			(1+R^2)^{q/2}\frac{I_s(g)-I_s(g_0)}s .
		\end{equation}
		On the indicated closed domains we have $0.819\le|\beta|<1.23$,
		$|\arg\beta|<0.024$, $|\arg L|\le1.54$ and
		$|L|\ge\max(1,0.76u^2)$. The following bounds hold on the ray
		\begin{align*}
			0.55\max(1,u)&\le |g(v)|\le 1.25\sqrt{1+u^2},&
			|\arg(e^{-i\vartheta}g(v))|&<0.704,\\
			|g'(v)|&\le\min(1.6,7u),&
			|\Im g'(v)|-\tfrac12\Re g'(v)&<0.72 .
		\end{align*}
		For either profile,
		\[
		\Re(e^{-2i\vartheta}D)\ge
		0.30\big((u-\rho)^2+2u\rho(1-U)\big)+0.32|f(v)T|(1-V).
		\]
		For $V=\cos\phi$ we use the chord coordinate
		$\eta=2\sin(\phi/2)\eta_0$, $\eta_0\in S^{n-2}$. Its unnormalized
		surface density on $|\eta|<2$ is $(1-|\eta|^2/4)^{(n-3)/2}\le1$.
	\end{proposition}
	
	\begin{proof}
		Equation~\eqref{eqn:B-2} follows from \eqref{eqn:A-div}. To continue
		the integral in the parameters, we rotate the source ray together
		with the target and show that the kernel stays on the principal branch.
		
		\smallskip\noindent\emph{The profile on complex rays.}
		We now take \begin{math} \lvert s - 0.117 \rvert \le 0.55 \end{math},
		\begin{math} \lvert a - 0.838 \rvert \le 0.019 \end{math} and
		\begin{math} v = u e^{i\vartheta} \end{math}, \begin{math} u > 0 \end{math},
		\begin{math} \lvert \vartheta \rvert \le 0.65 \end{math}.
		For\nobreakspace \begin{math} \beta = a \end{math} or\nobreakspace \begin{math} 1/a \end{math},
		\begin{math} b = \beta^{2} \end{math}, \begin{math} d = (3 - s)/4 \end{math}
		and\nobreakspace \begin{math} c = b/d \end{math}, the two disks imply
		\[
		\begin{gathered}
			0.819 \le \lvert a \rvert \le 0.857, \quad 0.819 \le \lvert \beta \rvert < 1.23, \quad
			0.66 < \lvert b \rvert < 1.51,\\ \lvert \arg \beta \rvert \le \arcsin(0.019/0.838) < 0.024, \quad
			\lvert d - 0.72075 \rvert \le 0.1375, \quad 0.583 < \Re d \le \lvert d \rvert < 0.86,\\
			\lvert \arg d \rvert \le \arcsin(0.55/2.883) < 0.192, \quad \lvert \arg c \rvert < 0.24.
		\end{gathered}
		\]
		Since $|\arg(cv^2)|<0.24+1.30$ and $|c|>0.66/0.86>0.76$,
		adding one gives both asserted bounds for $L$.
		To isolate the~dependence on~the aperture, write\nobreakspace \begin{math} g(v) = H(\beta v) \end{math}.
		For\nobreakspace \begin{math} z = r e^{i \phi} \end{math}, \begin{math} r > 0 \end{math},
		\begin{math} \lvert \phi \rvert \le 0.675 \end{math} we use
		\begin{equation*}
			L = 1 + z^{2}/d, \qquad A = L^{-d}, \qquad W = A/L, \qquad
			H(z) = \sqrt{z^{2} + A}, \qquad H'(z) = z(1 - W)/H(z).
		\end{equation*}
		Here \begin{math} \lvert \arg(z^{2}/d) \rvert \le 1.35 + 0.192 < \pi/2 \end{math}, so
		\begin{math} \lvert L \rvert \ge \max (1, r^{2}/0.86) \end{math} and
		\begin{math} |A| \le e^{0.1375 \pi/2}|L|^{-0.58} < 1.242|L|^{-0.58} \end{math}. We claim
		that\nobreakspace \begin{math} \Re(H^{2}) > 0 \end{math} and
		\begin{align*}
			\lvert H \rvert &> 0.70 \max (1, r), & \lvert \arg H - \phi \rvert &< 0.68,\\
			\lvert H' \rvert &< 1.30, & \lvert \Im H' \rvert - \tfrac{1}{2}\Re H' &< 0.55 .
		\end{align*}
		For\nobreakspace \begin{math} r \le 0.1 \end{math}, Taylor's formula
		for\nobreakspace \begin{math} (1 + w)^{-d} \end{math} along~the segment from\nobreakspace \begin{math} 0 \end{math}
		to\nobreakspace \begin{math} w = z^{2}/d \end{math} gives cancellation of~the
		term\nobreakspace \begin{math} z^{2} \end{math}. Thus
		\begin{equation*}
			\lvert H^{2} - 1 \rvert \le \tfrac{1}{2} \cdot 0.86 \cdot 1.86 \cdot 1.242(0.01/0.58)^{2} < 0.0003.
		\end{equation*}
		It follows that
		\begin{math} \lvert \arg H \rvert \le \tfrac{1}{2} \arcsin(0.0003) \end{math} and
		\begin{math} \lvert H' \rvert \le 0.1(1 + 1.242)/\sqrt{1 - 0.0003} < 0.23 \end{math}, which
		proves the~claim in\nobreakspace this\nobreakspace case. For\nobreakspace \begin{math} r \ge 4 \end{math}, the~quantity
		\begin{math} E = A/z^{2} \end{math}
		satisfies\nobreakspace \begin{math} \lvert E \rvert < 0.015 \end{math}
		and\nobreakspace \begin{math} \lvert W \rvert < 0.013 \end{math} by~the preceding bounds
		on\nobreakspace \begin{math} L, A \end{math}. Since
		\begin{math} 2 \lvert \phi \rvert + \arcsin(0.015) < \pi/2 \end{math}, we
		have\nobreakspace \begin{math} \Re(H^{2}) > 0 \end{math} and\nobreakspace \begin{math} H = z \sqrt{1 + E} \end{math}
		on~the principal branches. Thus \begin{math} \lvert H \rvert \ge r \sqrt{0.985} \end{math},
		\begin{math} \lvert \arg H - \phi \rvert \le \tfrac{1}{2} \arcsin(0.015) \end{math} and
		\begin{equation*}
			\lvert H' - 1 \rvert \le \frac{0.013}{\sqrt{0.985}} +
			\frac{0.015}{2(0.985)^{3/2}} < 0.03
		\end{equation*}
		by integrating the~derivative of\nobreakspace \begin{math} (1 + E)^{-1/2} \end{math} along~the segment
		starting at\nobreakspace zero.
		
		For \(0.1\le r\le4\), first take the upper ray \(\phi=0.675\)
		and \(d=0.72075+0.1375 e^{i\pi t}\). The 96-bit calculation
		\texttt{check\_joint\_sector} starts with the box
		\([0.1,4]\times[0,2]\) in \((r,t)\). On each box it evaluates the
		principal power and square root with the analytic branch test and checks
		\[
		\begin{gathered}
			\Re H^2>0,\qquad \Im H^2>-\tan(0.01)\Re H^2,\qquad
			|H|>0.70\max(1,\sup r),\\
			|H'|<1.30,\qquad |\Im H'|-\tfrac12\Re H'<0.55 .
		\end{gathered}
		\]
		The first two inequalities give \(-0.005<\arg H<\pi/4\), hence
		\(|\arg H-\phi|<0.68\). If any test on \([l,h]\times[t_0,t_1]\)
		is inconclusive, the routine compares the computed midpoints of
		\((h-l)/l\) and \(t_1-t_0\). When the first is larger it splits \(r\)
		at the midpoint of the ball for \(\sqrt{lh}\). Otherwise it splits \(t\)
		at the midpoint of the ball for \((t_0+t_1)/2\). The new endpoint must
		be strictly interior and is shared by the two children. Thus these
		choices cannot leave a gap in the cover. The routine rejects an unresolved
		box at depth \(45\). Running \verb|--geometry| gives \(51{,}183\)
		accepted boxes of maximum depth \(22\). Conjugating \(z,d\) together
		gives the bounds on the lower ray.
		
		Fix\nobreakspace \begin{math} d \end{math} on~the boundary and apply the~minimum principle
		to\nobreakspace \begin{math} \Re(z^{2} + A) \end{math} on\nobreakspace \begin{math} 0.1 \le r \le 4 \end{math},
		\begin{math} \lvert \phi \rvert \le 0.675 \end{math}.
		For~each~fixed\nobreakspace \begin{math} z \end{math}, apply the\nobreakspace same principle in
		the\nobreakspace \begin{math} d \end{math}-disk. Positivity throughout the~domain follows, justifying
		the~principal square root. In the~same~order, apply the~maximum modulus principle
		to\nobreakspace \begin{math} 1/H, z/H, H' \end{math} and~the harmonic maximum principle to both\nobreakspace signs of
		\begin{math} \Im(\log H - \log z) \end{math} and to
		\begin{math} \pm \Im H' - \tfrac{1}{2}\Re H' \end{math}. This~proves the~claim throughout
		the~product domain.
		
		Since $|\arg(\beta v)|<0.674$, substitution gives the stated sector
		and size bounds for $g$. For the upper bound use
		$|g|^2\le1.51u^2+1.242$, and for the bound $7u$ use
		$1.51(1+1.242)/0.55<7$.
		Indeed, \begin{math} g' = \beta H' = bv(1 - W)/g \end{math}. For~the last\nobreakspace inequality, note
		that the linear functionals \begin{math} w \mapsto \pm \Im w - \tfrac{1}{2}\Re w \end{math}
		have norm\nobreakspace \begin{math} \sqrt{5}/2 \end{math}. Rotating \begin{math} H' \end{math}
		by\nobreakspace \begin{math} \arg \beta \end{math} changes their~values by at\nobreakspace most
		\begin{math} 1.30 \cdot 0.024 \sqrt{5}/2 \end{math}. After multiplication
		by\nobreakspace \begin{math} \lvert \beta \rvert \end{math}, the~total bound is
		\begin{math} 1.23(0.55 + 1.30 \cdot 0.024 \sqrt{5}/2) < 0.72 \end{math}. Finally
		\begin{math} \lvert cv^{2}/L \rvert \le 1 \end{math}, and
		\begin{align*}
			|g - vg'| &= \left|\frac{A}{g} \left(1 + d \frac{cv^{2}}{L} \right) \right|
			\le 1.242 \cdot 1.86/0.55 < 4.3,\\
			gg'' &= b(1 - W) + 2b(1 + d)cv^{2}W/L - (g')^{2},\\
			|g''|\max (1, u) &\le
			\frac{1.51(2.242 + 2 \cdot 1.86 \cdot 1.242) + 1.6^{2}}{0.55} < 25 .
		\end{align*}
		The~strict inequalities persist in~a neighborhood of~the domain by compactness on bounded
		annular sectors and~the uniform estimates for~small and large\nobreakspace \begin{math} r \end{math}.
		
		\smallskip\noindent\emph{The integral on complex rays.}
		We prove the denominator estimate and \eqref{eqn:B-3}.
		For either profile we have \(\pm\Im f'\le \tfrac12\Re f'+0.72\).
		For \(g_0\) this follows from \(g_0'=\beta\), \(|\arg\beta|<0.024\).
		The source and target are on the same ray, so the secant slope
		\[
		w=\frac{f(v)-T}{v-R}=\int_0^1f'(R+\tau(v-R))\,d\tau
		\]
		satisfies both linear inequalities, also at \(v=R\) by continuity.
		Writing \(a_1=\Re w\), we obtain
		\begin{equation*}
			\Re(w^{2}) \ge a_{1}^{2} - (a_{1}/2 + 0.72)^{2}
			= \tfrac{3}{4}(a_{1} - 0.48)^{2} - 0.6912 > -0.70 .
		\end{equation*}
		Moreover, we have
		\begin{math} \Re(e^{-2i\vartheta}f(v)T) \ge \cos (1.408) \lvert f(v)T \rvert > 0.16 \lvert f(v)T \rvert \end{math}.
		It follows that
		\begin{equation*}
			\begin{aligned}
				\Re(e^{-2i\vartheta}D)
				&=(1+\Re w^2)(u-\rho)^2+2u\rho(1-U)
				+2\Re(e^{-2i\vartheta}f(v)T)(1-V)\\
				&\ge0.30\big((u-\rho)^2+2u\rho(1-U)\big)+0.32|f(v)T|(1-V).
			\end{aligned}
		\end{equation*}
		Off~the diagonal, \begin{math} \lvert \arg D \rvert \le 1.3 + \pi/2 < \pi \end{math}. Thus
		\begin{math} |D^{-q}| \le 2.21|D|^{-\Re q} \end{math}, since
		\begin{math} e^{0.275(1.3 + \pi/2)} < 2.21 \end{math}.
		
		Introduce the~scaled quantities \begin{math} x = u/\ell \end{math},
		\begin{math} a_{*} = \rho/\ell \end{math},
		\begin{math} F = \lvert f(v) \rvert /\ell \end{math}
		and\nobreakspace \begin{math} T_{*} = \lvert T \rvert /\ell \end{math}. Let
		\begin{math} X = x \omega \in \R^{m} \end{math} with
		\begin{math} \omega \cdot e_{m} = U \end{math}
		and\nobreakspace \begin{math} p = \lvert X - a_{*}e_{m} \rvert \end{math}. Then
		\begin{equation*}
			p^{2} = (x - a_{*})^{2} + 2xa_{*}(1 - U), \qquad
			0.55 \le T_{*} \le 1.25 \sqrt{2}, \qquad
			\lvert N \rvert /\ell \le 4.3 + 1.6 + 1.25 \sqrt{2} < 8.
		\end{equation*}
		Here\nobreakspace \begin{math} N = f - vf' + RUf' - TV \end{math}. The~radial and surface factors
		contribute \begin{math} \ell^{6} \end{math}, the~numerator \begin{math} \ell \end{math}
		and~the kernel\nobreakspace \begin{math} \ell^{-7 - z} \end{math}. We may therefore divide the~integral
		by\nobreakspace \begin{math} \ell^{-z} \end{math} before estimating it.
		
		First suppose\nobreakspace \begin{math} p \le 1 \end{math}. Since\nobreakspace \begin{math} x \le 2 \end{math}, we
		have \(F/T_*\le1.25\sqrt5/0.55<5.1\).
		On the second sphere use chord coordinates
		\(\eta=2\sin(\phi/2)\,\eta_0\in\R^{n-1}\) with
		\(\eta_0\in S^{n-2}\). Thus \(|\eta|^2=2(1-V)\), and
		\(d|\eta|=\cos(\phi/2)d\phi\) gives
		\[
		(\sin\phi)^{n-2}\,d\phi\,d\eta_0
		=(1-|\eta|^2/4)^{(n-3)/2}d\eta\le d\eta .
		\]
		For
		fixed\nobreakspace \begin{math} X \end{math}, set \begin{math} Z = \sqrt{8FT_{*}/15} \, \eta \end{math}
		and\nobreakspace \begin{math} r^{2} = p^{2} + |Z|^{2} \end{math}. Then
		\begin{math} \lvert D \rvert \ge 0.30 \ell^{2} r^{2} \end{math}. With~the
		factor\nobreakspace \begin{math} F^{n - 1} \end{math} included, the~rescaled measure is bounded by
		\begin{equation*}
			(15F/(8T_{*}))^{(n - 1)/2} \frac{dX \, dZ}{8 \pi^{3}} \le 30 \frac{dX \, dZ}{8 \pi^{3}}.
		\end{equation*}
		If\nobreakspace \begin{math} r \le 1/2 \end{math} and\nobreakspace \begin{math} a_{*} = 1 \end{math},
		then\nobreakspace \begin{math} x \ge 1/2 \end{math}. Hence \begin{math} F \ge 0.275 \end{math},
		\begin{math} \lvert f'(v) \rvert \le 7x \end{math}
		and\nobreakspace \begin{math} \ell \lvert f'' \rvert \le 50 \end{math} along~the segment
		from\nobreakspace \begin{math} R \end{math} to\nobreakspace \begin{math} v \end{math}.
		If\nobreakspace \begin{math} a_{*} < 1 \end{math}, then\nobreakspace \begin{math} f = g \end{math}
		and\nobreakspace \begin{math} \ell = 1 \end{math}. Consequently, the~same~estimates hold. By~Taylor's
		formula at\nobreakspace \begin{math} v \end{math}, we obtain
		\begin{align*}
			N &= f(v) - T - (v - R)f'(v) - R(1 - U)f'(v) + T(1 - V),\\
			|N|/\ell &\le 25(x - a_{*})^{2} + 7xa_{*}(1 - U) + 15|Z|^{2}/(16F) \le 25r^{2}.
		\end{align*}
		We now integrate over six-dimensional shells centered
		at\nobreakspace \begin{math} (a_{*}e_{m}, 0) \end{math}.
		Since\nobreakspace \begin{math} \lvert S^{5} \rvert = \pi^{3} \end{math} and
		\begin{math} -0.433 \le z \le 0.667 \end{math}, the contribution
		from\nobreakspace \begin{math} p \le 1 \end{math} is bounded\nobreakspace above by
		\begin{align*}
			&\frac{30 \cdot 2.21}{8}(0.30)^{-3.84}
			\left(25 \int_{0}^{1/2}r^{-z} \, dr + 8 \int_{1/2}^{\infty} r^{-2 - z} \, dr \right)\\
			& \quad \le \frac{30 \cdot 2.21}{8}(0.30)^{-3.84}
			\left(\frac{25 \cdot 2^{-0.33}}{0.33} + 8 \cdot 2.7 \right) < 70000 .
		\end{align*}
		The bound\nobreakspace \begin{math} 2^{y}/y < 2.7 \end{math} on\nobreakspace \begin{math} [0.56, 1.67] \end{math}
		follows from logarithmic convexity and~the endpoint values.
		For\nobreakspace \begin{math} p > 1 \end{math}, we use the probability measure on~the second sphere
		directly. Since \begin{math} F \le 1.25(p + \sqrt{2}) \end{math}, we have
		\begin{math} F^{n - 1} \le 1.25^{3}p^{n - 1}(1 + \sqrt{2}/p)^{3} \end{math}. Also,
		\begin{math} \lvert D \rvert \ge 0.30 \ell^{2}p^{2} \end{math}. Radial integration
		in\nobreakspace \begin{math} X \end{math} about \begin{math} a_{*}e_{m} \end{math} cancels the
		normalization factor for~the first sphere. The contribution is therefore at\nobreakspace most
		\begin{equation*}
			8 \cdot 2.21 \cdot 1.25^{3}(0.30)^{-3.84} \int_{1}^{\infty} p^{-1.56}(1 + \sqrt{2}/p)^{3} \, dp < 27000 ,
		\end{equation*}
		since~the integral equals
		\begin{math} \sum_{j = 0}^{3}\binom3j 2^{j/2}/(0.56 + j) \end{math}. This
		proves \eqref{eqn:B-3}. To establish holomorphic dependence, set
		\(v=Ry,\ dv=R\,dy\), with \(y>0\) real. The resulting expression
		\[
		I_s(f)=R^m\int_0^\infty y^{m-1}f(Ry)^{n-1}
		\langle N(Ry)D(Ry)^{-q}\rangle_{m,n}\,dy
		\]
		has a fixed domain. All factors off the diagonal are holomorphic in
		\((s,a,t)\) since \(R=e^t\) and the branch estimates are strict.
		On a sufficiently small compact parameter neighborhood we may assume
		\begin{math} -1 < z_{-} \le \Re s \le z_{+} < 1 \end{math} and
		\begin{math} 0 < \rho_{-} \le \lvert R \rvert \le \rho_{+} < \infty \end{math}. Near~the
		diagonal, set \begin{math} \tau^{2} = (y - 1)^{2} + 2(1 - U) + 2(1 - V) \end{math}. The
		denominator estimate and Taylor's formula for\nobreakspace \begin{math} N \end{math} give the~uniform
		bounds \begin{math} \lvert D \rvert \ge c \tau^{2} \end{math}
		and\nobreakspace \begin{math} \lvert N \rvert \le C \tau^{2} \end{math}. In~chord coordinates on~the
		two~spheres, the~vector formed by\nobreakspace \begin{math} y - 1 \end{math} and~the five angular
		coordinates has Euclidean norm\nobreakspace \begin{math} \tau \end{math}. The~resulting radial majorant
		is \begin{math} C \tau^{5} \tau^{2 - 7 - z_{+}} = C \tau^{-z_{+}} \end{math}. At\nobreakspace infinity
		the~estimate for\nobreakspace \begin{math} f - vf' \end{math} gives the~radial majorant
		\begin{math} Cy^{5 - 7 - z_{-}} \end{math}. At\nobreakspace \begin{math} y = 0 \end{math}, the~numerator
		and~the profiles remain bounded, and~the denominator stays bounded away from\nobreakspace zero.
		These~integrable bounds persist, with slightly larger constants, in~a neighborhood of~the
		given domain. Joint holomorphy now follows from~the theorem on holomorphic dependence
		under~the integral sign.
		
		The factor \(1/s\) left by the divergence identity is removable for
		the difference. Indeed, fix real \(a,t\) in the indicated domain.
		Proposition~\ref{prop:A-4} with the same target radius \(R=e^t>0\)
		for both profiles gives
		\(I_s(g)-I_s(g_0)=O(s)\) as \(s\downarrow0\), by \eqref{eqn:B-2}.
		The identity theorem, first in \(a\) and then in \(t\), gives
		\(I_0(g)-I_0(g_0)=0\) for all complex parameters in this product domain.
		For \(D(s)=I_s(g)-I_s(g_0)\), the quotient
		\(D(s)/s=\int_0^1D'(\tau s)\,d\tau\) is jointly holomorphic near zero.
		Finally $\Re(1+R^2)>0$. Substitution of \eqref{eqn:B-2} in
		\eqref{eqn:B-1} therefore gives the extension \eqref{eqn:B-4}.
	\end{proof}
	
	\begin{proposition}\label{prop:B-3}
		In~the closed disks and strip of \textbf{Proposition~\ref{prop:B-2}},
		with\nobreakspace \begin{math} \rho = \lvert R \rvert \end{math}, we have
		\begin{equation*}
			\lvert \mathcal{F}(s, b(\alpha(s)), R) \rvert \le 6 \cdot 10^{7} \max (1, \rho^{3.72}), \qquad
			\lvert \mathcal{F}(s, b(a), 1) \rvert \le 1.2 \cdot 10^{8}.
		\end{equation*}
	\end{proposition}
	\begin{proof}
		For\nobreakspace \begin{math} a = \alpha(s) \end{math}, the~affine
		integral\nobreakspace \begin{math} I_{s}(g_{0}) \end{math} vanishes for~real
		\begin{math} 0 < s \le 0.234 \end{math} and real \begin{math} t \end{math} by stationarity
		in\nobreakspace both orders of~the factors. By \textbf{Proposition~\ref{prop:B-1}}, we can apply
		the~identity theorem first in\nobreakspace \begin{math} s \end{math} and then
		in\nobreakspace \begin{math} t \end{math} to conclude that the integral vanishes throughout the~product
		domain. On\nobreakspace \begin{math} \lvert s - 0.117 \rvert = 0.55 \end{math} we
		have\nobreakspace \begin{math} \lvert s \rvert \ge 0.433 \end{math} and
		\begin{math} \lvert \Gamma(q) \rvert \le \Gamma(\Re q) \le 6 \end{math} by~the integral
		representation of~the gamma function and logarithmic convexity
		on\nobreakspace \begin{math} [3, 4] \end{math}. For \begin{math} \ell = \max (1, \rho) \end{math}, since
		\begin{math} \lvert \arg(1 + R^{2}) \rvert \le 1.3 \end{math}, we have
		\begin{equation*}
			\lvert (1 + R^{2})^{q/2} \rvert \ell^{-z}
			\le 4e^{0.55 \cdot 1.3/4} \ell^{(7 - z)/2}
			\le 4e^{0.55 \cdot 1.3/4} \max (1, \rho^{3.72}).
		\end{equation*}
		By\nobreakspace \eqref{eqn:B-3} and\nobreakspace \eqref{eqn:B-4}, the first\nobreakspace bound follows on~the circle from
		\begin{equation*}
			\frac{16 \cdot 6 \cdot 4 e^{0.55 \cdot 1.3/4} \cdot 10^{5}}{0.433 \sqrt{\pi}} < 6 \cdot 10^{7}.
		\end{equation*}
		For\nobreakspace \begin{math} R = 1 \end{math} and every\nobreakspace \begin{math} a \end{math} in~its disk,
		both~profiles satisfy\nobreakspace \begin{math} \ell = 1 \end{math}. Adding the~affine term can
		therefore increase the~bound by at\nobreakspace most a~factor of\nobreakspace two. The~maximum modulus principle
		in\nobreakspace \begin{math} s \end{math} extends both~estimates to~the whole disk.
	\end{proof}
	
	\begin{lemma}\label{lem:B-1}
		Under~the hypotheses of \textbf{Proposition~\ref{prop:B-3}}, on~the stationary\nobreakspace branch and
		for\nobreakspace \begin{math} \rho \ge 4 \end{math}, we have
		\begin{equation*}
			\lvert \mathcal{F}(s, b(\alpha(s)), R) \rvert < 2 \cdot 10^{7} \rho^{0.72}.
		\end{equation*}
	\end{lemma}
	\begin{proof}
		We first\nobreakspace bound the~difference of~the two\nobreakspace integrals uniformly over~all apertures in~the disk
		of Proposition~\ref{prop:B-2}, using $D,N,U,V$ of Lemma~\ref{lem:A-2}.
		Writing $z=\Re s$, we claim
		that
		\begin{equation*}
			\lvert I_{s}(g) - I_{s}(g_{0}) \rvert < 10^{5} \rho^{-3 - z}.
		\end{equation*}
		Let\nobreakspace \begin{math} \beta = \sqrt{b} \end{math}, \begin{math} c = b/d \end{math},
		\begin{math} L = 1 + cv^{2} \end{math}, \begin{math} A = L^{-d} \end{math}
		and\nobreakspace \begin{math} W = A/L \end{math}. Since
		\begin{math} \lvert \arg L \rvert \le 1.54 \end{math} and
		\begin{math} \lvert L \rvert \ge \max (1, 0.76u^{2}) \end{math},
		where\nobreakspace \begin{math} u = \lvert v \rvert \end{math}, we have
		\begin{align*}
			|A| &\le 1.24|L|^{-0.58},\\
			|A| &\le 1.46/u, \qquad |W| \le 1.93/u^{3} & &(u \ge 1),\\
			|A| &\le 1.32/u, \qquad |W| \le 1.73/u^{3} & &(u \ge 2).
		\end{align*}
		Indeed, \begin{math} e^{0.138 \cdot 1.54} < 1.24 \end{math},
		\begin{math} 1.24(0.76)^{-0.58} < 1.46 \end{math} and
		\begin{math} 1.24(0.76)^{-1.58} < 1.92 \end{math}. For\nobreakspace \begin{math} u \ge 2 \end{math} we
		also gain the~factor \begin{math} u^{-0.16} \le 2^{-0.16} \end{math}.
		
		Set\nobreakspace \begin{math} x = u/\rho \end{math}, \begin{math} h(x) = g(Rx)/R \end{math},
		\begin{math} h_{0}(x) = \beta x \end{math}, \begin{math} e = h - h_{0} \end{math} and
		\begin{math} \delta = \rho^{-3} \end{math}. For\nobreakspace \begin{math} u \ge 2 \end{math}, write
		\begin{math} \chi = h/(\beta x) \end{math}. Then
		\begin{math} \chi^{2} = 1 + A/(bv^{2}) \end{math} and
		\begin{math} \lvert \chi^{2} - 1 \rvert \le 2u^{-3} \end{math}. The~bounds
		\begin{math} \lvert \arg h \rvert \le 0.704 \end{math} and
		\begin{math} \lvert \arg \beta \rvert < 0.024 \end{math} imply
		\begin{math} \Re \chi > 0 \end{math}. Consequently,
		\begin{math} \Re \chi \ge \sqrt{3/4} > 0.866 \end{math} and
		\begin{math} \lvert \chi - 1 \rvert \le 1.08u^{-3} \end{math}. The~identities
		\begin{math} h' = \beta(1 - W)/\chi \end{math} and
		\begin{math} gg'' = b(1 - W) + 2b(1 + d)cv^{2}W/L - (g')^{2} \end{math} give
		\begin{equation*}
			\lvert e \rvert \le 1.35 \delta x^{-2}, \quad \lvert e' \rvert \le 4.1 \delta x^{-3},
			\quad \lvert e'' \rvert \le 40 \delta x^{-4}.
		\end{equation*}
		Indeed \begin{math} 1.25(1.73 + 1.08)/0.866 < 4.1 \end{math},
		\begin{math} e'' = Rg''(Rx) \end{math} and
		\begin{equation*}
			u^{4} \lvert g'' \rvert \le
			\frac{1.55 \cdot 1.73 \cdot 4.76 + 4.1(2.5 + 4.1/8)}{0.8 \cdot 0.866} < 40 .
		\end{equation*}
		For\nobreakspace \begin{math} u \ge 1 \end{math} we also have
		\begin{math} \lvert e \rvert \le 1.8 \delta x^{-2} \end{math} and
		\begin{math} \lvert e' \rvert \le 10 \delta x^{-3} \end{math}. Indeed,
		\begin{math} e = A/[R^{2}(h + \beta x)] \end{math} and
		\begin{math} he' = -\beta e - bxW \end{math}. The~angle estimates give
		\begin{math} \lvert h + \beta x \rvert \ge \lvert \beta \rvert x \ge 0.819x \end{math}.
		The~bounds follow from\nobreakspace \begin{math} \lvert h \rvert \ge 0.55x \end{math} and
		\begin{math} (1.23 \cdot 1.8 + 1.51 \cdot 1.93)/0.55 < 10 \end{math}.
		
		For $X=x\omega$, $p=|X-e_m|$ and the chord coordinate $\eta$ of
		Proposition~\ref{prop:B-2}, set
		\begin{align*}
			B &= D/R^{2} = p^{2} + (h - h(1))^{2} + h h(1)|\eta|^{2},\\
			P &= N/R = h - (x - U)h' - h(1)V, \qquad J = h^{n - 1}.
		\end{align*}
		A~subscript zero denotes the corresponding expression for\nobreakspace \begin{math} h_{0} \end{math}.
		In particular \(P_0=\beta(U-V)\). Since \(\Re B>0\) off the diagonal
		and \(|2\vartheta+\arg B|\le1.3+\pi/2<\pi\), the principal logarithm
		satisfies \(\log D=2\log\rho+2i\vartheta+\log B\).
		Removing the common factor \(R^7\rho^{-2q}\), of modulus \(\rho^{-z}\),
		leaves the difference between \(JP e^{-2i\vartheta q}B^{-q}\)
		and \(J_0P_0e^{-2i\vartheta q}B_0^{-q}\) with measure
		\(x^{m-1}dx\) and the angular probability measures. If
		\begin{math} \Re B, \Re B_{0} \ge l > 0 \end{math}, then the~following bounds hold
		along~the segment joining the two denominators.
		\begin{equation*}
			\lvert e^{-2i\vartheta q}B^{-q} \rvert \le 2.21l^{-\Re q},
			\qquad \lvert q e^{-2i\vartheta q}B^{-q - 1} \rvert \le 8.84l^{-\Re q - 1}.
		\end{equation*}
		Indeed, \begin{math} \lvert q \rvert < 4 \end{math},
		\begin{math} \lvert 2\vartheta + \arg B \rvert \le 1.3 + \pi/2 < \pi \end{math} and~the
		phase factor has modulus at\nobreakspace most \begin{math} e^{0.275(1.3 + \pi/2)} < 2.21 \end{math}.
		Integrating the~derivative along~the segment bounds the~absolute difference by
		\begin{equation*}
			2.21l^{-\Re q} \left[
			|J|\left(|P - P_{0}| + 4|P_{0}|\frac{|B - B_{0}|}{l} \right)
			+|J - J_{0}||P_{0}| \right].
		\end{equation*}
		
		First suppose\nobreakspace \begin{math} x \ge 1/2 \end{math}. On~the segment joining
		\begin{math} 1 \end{math} and\nobreakspace \begin{math} x \end{math} we have
		\begin{math} \lvert \arg h' \rvert \le 0.024 + \arcsin(4.1/(8 \cdot 0.8)) < \pi/4 \end{math}.
		It follows that \begin{math} \Re((h - h(1))^{2}) \ge 0 \end{math} by convexity of~the
		sector and integration of\nobreakspace \begin{math} h' \end{math}. Moreover,
		\begin{equation*}
			\Re(h h(1)) \ge 0.65x \left(\cos (0.048) - 1.08/8 - 1.08/64 - 1.08^{2}/512 \right) > x/2 .
		\end{equation*}
		Since\nobreakspace \begin{math} \Re b > 1/2 \end{math}, the~same~estimates hold for~the cone. Hence we
		can take \begin{math} l = r^{2} = p^{2} + x|\eta|^{2}/2 \end{math}. Since
		\begin{math} |h|^{2} \le (1.51 + 1.24/4)x^{2} < (1.4x)^{2} \end{math}, we have
		\begin{align*}
			\lvert J \rvert &\le 1.4^{3}x^{n - 1}, \qquad
			\lvert J - J_{0} \rvert \le 3 \cdot 1.4^{2} \cdot 1.35 \cdot 8 \delta x^{n - 1} \le 64 \delta x^{n - 1},\\
			\lvert P_{0} \rvert &\le 2.5 \min (1, r^{2}), \qquad
			\lvert P - P_{0} \rvert \le \delta \min (56, 320r^{2}), \qquad \lvert B - B_{0} \rvert \le 100 \delta r^{2} .
		\end{align*}
		Indeed \(r^2=(x-1)^2+2x(1-U)+x(1-V)\), so
		\(|U-V|\le(1-U)+(1-V)\le2r^2\).
		Direct substitution gives
		\[
		|P-P_0|/\delta\le1.35(x^{-2}+1)+4.1(x+1)x^{-3}\le56.
		\]
		For the sharper bound near coincidence, write
		\[
		P-P_0=e(x)-e(1)-(x-1)e'(x)-(1-U)e'(x)+(1-V)e(1).
		\]
		Since \(\sup_{t\ge1/2}|e''(t)|\le640\delta\), Taylor's formula bounds
		the quotient by
		\(320(x-1)^2+32.8(1-U)+1.35(1-V)\le320r^2\).
		Finally, \(|e(x)-e(1)|\le32.8\delta|x-1|\), and multiplying
		\(\chi(x)\chi(1)\) gives
		\[
		|h(x)h(1)-bx|\le
		1.55(8\cdot1.08+1.08+1.08^2/8)\delta x<16\delta x .
		\]
		Factoring the difference of the squares in \(B-B_0\) now yields
		\begin{equation*}
			|B - B_{0}|/\delta \le 32.8(2.5 + 4.1/8)(x - 1)^{2} + 16x|\eta|^{2} \le 100r^{2}.
		\end{equation*}
		For\nobreakspace \begin{math} p \le 1 \end{math} we have\nobreakspace \begin{math} x \le 2 \end{math}
		and\nobreakspace \begin{math} r \le \sqrt{5} \end{math}. In~the bound for~the difference, the
		coefficient of \begin{math} \delta x^{n - 1}r^{-5 - z} \end{math} is at\nobreakspace most
		\begin{math} 2.21[1.4^{3}(320 + 1000) + 64 \cdot 2.5] < 8400 \end{math}. With
		\begin{math} Z = \sqrt{x/2} \, \eta \end{math}, the~measure including the
		factor\nobreakspace \begin{math} x^{n - 1} \end{math} is bounded by
		\begin{math} (2x)^{(n - 1)/2}dX \, dZ/(8 \pi^{3}) \le dX \, dZ/\pi^{3} \end{math}.
		Use \(r^{-z}\le r^{-0.667}\) below one and \(r^{-z}\le r^{0.433}\)
		above one. The six-dimensional shell integral is at most
		\begin{equation*}
			8400\delta\left(\frac1{0.333}+\frac{5^{0.7165}-1}{1.433}\right)<38000\delta .
		\end{equation*}
		For \(p>1\), replace \(320r^2\) by \(56\) and use \(r\ge p\).
		The coefficient \(2.21[1.4^3(56+1000)+64\cdot2.5]\) is less than
		\(6800\). As \(x\le1+p\), angular averaging in the second factor
		and radial integration in \(X\) bound the contribution by
		\begin{equation*}
			6800\delta\int_1^\infty p^{-1.567}(1+1/p)^3\,dp
			=6800\delta\sum_{j=0}^3\binom3j\frac1{0.567+j}<35000\delta .
		\end{equation*}
		
		Now suppose\nobreakspace \begin{math} x < 1/2 \end{math}. The
		estimates\nobreakspace \begin{math} \lvert A(v) \rvert \le 1.24 \end{math} and
		\begin{math} \lvert A(R) \rvert \le 1.32/\rho \end{math} give
		\begin{align*}
			|h(x)|^{2}/|b| &\le 1/4 + 1.24/(16 \cdot 0.66) < 0.61^{2},\\
			|h(1)|^{2}/|b| &\ge 1 - 1.32/(64 \cdot 0.66) > 0.98^{2} .
		\end{align*}
		Since \begin{math} h(1)^{2} = b + A(R)/R^{2} \end{math} and
		\begin{math} \Re(h(1)/\beta) > 0 \end{math}, we have
		\begin{equation*}
			|\arg(h(1) - h(x))| \le 0.024 + \tfrac{1}{2} \arcsin\!\left(\frac{1.32}{64 \cdot 0.66} \right)
			+\arcsin(0.61/0.98) < \pi/4 .
		\end{equation*}
		The~angle estimates for~the profiles imply \begin{math} \Re(h h(1)) \ge 0 \end{math}, so we
		may take \begin{math} l = p^{2} \ge (1 - x)^{2} \end{math}. On
		\begin{math} 1/\rho \le x < 1/2 \end{math} we
		have\nobreakspace \begin{math} \lvert h(x) \rvert \le 1.8x \end{math},
		\begin{math} \lvert h(1) \rvert \le 1.3 \end{math} and
		\begin{align*}
			\lvert J - J_{0} \rvert &\le 3 \cdot 1.8^{2} \cdot 1.8 \delta x^{n - 4} \le 18 \delta x^{n - 4},\\
			\lvert P - P_{0} \rvert &\le \delta[1.8(x^{-2} + 1) + 10(x + 1)x^{-3}] \le 20 \delta x^{-3},\\
			\lvert B - B_{0} \rvert &\le \delta[1.46(x^{-1} + 1) + 2(1.3 \cdot 1.8x^{-2} + 1.25 \cdot 1.35x)]
			\le 6.3 \delta x^{-2}.
		\end{align*}
		In the last estimate, use \(B=p^2+h^2+h(1)^2-2h h(1)V\).
		Multiplying the bound in square brackets by \(x^2\) gives an
		increasing polynomial whose value at \(1/2\) is
		\(1.46\cdot0.75+2(1.3\cdot1.8+1.25\cdot1.35/8)<6.3\).
		Since \(x/(1-x)^2\le2\) and \(m-1+n-4=2\),
		this region contributes at most
		\begin{equation*}
			2.21[1.8^{3}(20 + 126) + 18 \cdot 2.5]\delta
			\int_{0}^{1/2} \frac{x^{2} \, dx}{(1 - x)^{7.667}}
			\le 2000 \delta \, 2^{7.667}/24 < 17000 \delta .
		\end{equation*}
		For\nobreakspace \begin{math} 0 < x < 1/\rho \end{math}, we use
		\begin{math} \lvert h \rvert , \lvert h_{0} \rvert \le 1.8/\rho \end{math},
		and $p\ge3/4$. For either profile,
		$|P|\le1.8/4+(1+1/4)1.6+1.25\sqrt{1+1/16}<12$.
		The two integral bounds sum to at most
		\begin{equation*}
			2 \cdot 2.21 \cdot 12 \cdot 1.8^{3}(4/3)^{7.667} \rho^{-6}/3 < 15 \delta .
		\end{equation*}
		The four constants sum to \(38000+35000+17000+15=90015<10^5\),
		as claimed.
		
		For\nobreakspace \begin{math} \lvert s - 0.117 \rvert = 0.55 \end{math} we
		have\nobreakspace \begin{math} \lvert s \rvert \ge 0.433 \end{math},
		$|\Gamma(q)|\le\Gamma(\Re q)\le6$ by the integral representation
		and log-convexity on $[3,4]$, and
		\begin{equation*}
			\lvert (1 + R^{2})^{q/2} \rvert \le e^{0.55 \cdot 1.3/4}(1 + 1/16)^{7.667/4} \rho^{(7 + z)/2}
			< 1.13e^{0.55 \cdot 1.3/4} \rho^{(7 + z)/2}.
		\end{equation*}
		Since \begin{math} (7 - z)/2 - 3 \le 0.7165 \end{math}, the~estimate on~the circle follows
		from\nobreakspace \eqref{eqn:B-4} and~the inequality
		\begin{equation*}
			\frac{16 \cdot 6 \cdot 1.13e^{0.55 \cdot 1.3/4} \cdot 10^{5}}{0.433 \sqrt{\pi}} < 2 \cdot 10^{7} .
		\end{equation*}
		By Proposition~\ref{prop:B-1} the holomorphic aperture remains in the
		allowed disk. The maximum modulus principle applied to the composition
		extends the estimate to the whole $s$-disk.
	\end{proof}

	\section{Certified curvature signs on the compact region}\label{app:C-1}
	It remains to~prove the~curvature inequalities for
	\begin{math} 1/128 \le R \le 128 \end{math}. For~either phase, set
	\begin{math} W = \pi^{-7/2} \Gamma(q)(1 + R^{2})^{q/2}H_{mn}(s, R) \end{math},
	where\nobreakspace \begin{math} q = (7 + s)/2 \end{math}. Take\nobreakspace \begin{math} S = 0.233033 \end{math} as\nobreakspace in
	\textbf{Lemma~\ref{lem:A-1}} and let\nobreakspace \begin{math} h = (\log2)/2 \end{math}. We group
	the~fourteen dyadic intervals of~radii to~form three rectangles in~the order and radius
	variables. The~exponents \begin{math} k, u \end{math} correspond to~the left and right
	endpoints of each\nobreakspace radius interval, respectively. We use the~following parameters.
	\[
	\begin{array}{c|c|c|c|c|c}
		k &u &N_{s} &N_{R} &\lambda &r_{R}\\ \hline
		-7 &0 &15 &90 &0.94 &1.41\\
		0 &3 &19 &60 &0.78 &2\\
		3 &7 &19 &71 &0.855 &1.74
	\end{array}
	\qquad r_{s} = 9.3 .
	\]
	The~nodal curvature formula involves division by\nobreakspace \begin{math} s \end{math}. To~keep
	the~orders at\nobreakspace all nodes positive while including \begin{math} s = 0 \end{math} in~the
	interpolation estimate, set
	\begin{equation*}
		\epsilon = 128^{-2}, \qquad x_{*} = -\frac{1 + \epsilon}{1 - \epsilon}, \qquad
		s(x) = \frac{S}{2} \left(1 + \epsilon + (1 - \epsilon)x \right).
	\end{equation*}
	Then\nobreakspace \begin{math} s(-1) = S \epsilon \end{math} and
	\begin{math} s([x_{*}, 1]) = [0, S] \end{math}. For\nobreakspace \begin{math} -1 \le y \le 1 \end{math},
	define the~logarithm of~the radius by
	\begin{equation*}
		t(y) = h \left(k + u + (u - k) \frac{\arcsin(\lambda y)}{\arcsin \lambda} \right), \qquad R = e^{t(y)} .
	\end{equation*}
	The map \(t\) is increasing and satisfies
	\(t(-1)=k\log2,\ t(1)=u\log2\). The three radius intervals are
	therefore \([1/128,1]\), \([1,8]\), and \([8,128]\). The change
	of variables allows a larger ellipse in \(y\) while preserving
	\(|\Im t|<0.65\). The weight below compensates for the decay
	of the normalized curvature at large radius.
	Since\nobreakspace \begin{math} \mu + 3 + s = q + 2 \end{math},
	for\nobreakspace \begin{math} 0 < s \le \sigma \end{math} and\nobreakspace \begin{math} R \ge 128 \end{math}
	Proposition~\ref{prop:A-3} gives
	\begin{equation*}
		-R^{2} W(s, R) \ge \frac{2 \Gamma(q)}{25 \pi^{7/2}}(1 + R^{-2})^{q/2}.
	\end{equation*}
	To~use a~common tolerance on~all three rectangles, set
	\begin{equation*}
		w_{k} = 2^{\max (0, 2u - 3)}, \qquad f_{k}(x, y) = -w_{k} W(s, R).
	\end{equation*}
	The three weights are \(1,8,2048\), each at least \(R^2/8\)
	on its rectangle. Thus it suffices to prove \(f_k>0\).
	At \(s=0\) we use Proposition~\ref{prop:A-4}. Put
	\(J=N_s-1\), \(K=N_R-1\), and take the pairs of nodes
	\begin{equation} \label{eqn:C-1}
		(x_{i}, y_{j}) = \left(\cos \frac{i \pi}{J}, \cos \frac{j \pi}{K} \right),
		\qquad 0 \le i \le J, \quad 0 \le j \le K, \quad i + j\ \textnormal{even}.
	\end{equation}
	There are \begin{math} D = \lceil N_{s} N_{R}/2\rceil \end{math} such pairs. Define
	\begin{math} T_{p}(\cos \theta) = \cos (p \theta) \end{math} and
	let\nobreakspace \begin{math} \mathcal{I} \end{math} consist of~the pairs of nonnegative integers
	\begin{math} (p, q) \end{math} satisfying
	\begin{equation*}
		pK + qJ < JK \qquad \textnormal{or} \qquad pK + qJ = JK\ \textnormal{and}\ 2p \ge J .
	\end{equation*}
	On~the product of~the two~Bernstein ellipses we use the~bound
	\begin{align*}
		M = w_{k}\begin{cases}
			6 \cdot 10^{7} \, 2^{3.72(u + 0.8)}, &\textnormal{if }k = -7, 0,\\
			2 \cdot 10^{7} \, 2^{0.72(u + 0.8)}, &\textnormal{if }k = 3.
		\end{cases}
	\end{align*}
	For~the interpolation error, set
	\[
	\begin{gathered}
		\Lambda = \frac{129}{127}, \qquad C = \frac{\Lambda^{J} + \Lambda^{-J}}{2}, \qquad
		A_{0} = (\Lambda/r_{s})^{2}, \qquad B_{0} = r_{R}^{-2},\\
		Q = \frac{1}{1 - B_{0}} \left(\sum_{p = 0}^{J - 1}A_{0}^{p} B_{0}^{K - \lfloor Kp/J\rfloor}
		+\frac{A_{0}^{J}}{1 - A_{0}} \right).
	\end{gathered}
	\]
	\begin{proposition}\label{prop:C-1}
		Suppose that the values of\nobreakspace \begin{math} f_{k} \end{math} at~the pairs in\nobreakspace \eqref{eqn:C-1}
		lie in intervals of~radii at\nobreakspace most \begin{math} \delta \le 10^{-6} \end{math}. Then a~unique
		polynomial \begin{math} P \end{math} in~the span
		of\nobreakspace \begin{math} T_{p}(x)T_{q}(y) \end{math},
		\begin{math} (p, q) \in \mathcal{I} \end{math}, interpolates the~midpoints of~these
		intervals. Write $d_i^{(J)}=1/J$ except for the two endpoint
		weights $1/(2J)$, and $h_p^{(J)}=1/2$ except for
		$h_0^{(J)}=h_J^{(J)}=1$, with the same conventions for $K$.
		For midpoint data $m_{ij}$, the coefficient of each selected
		$T_p(x)T_q(y)$ is
		\begin{equation}\label{eqn:C-coef}
			\frac{2}{H_{pq}}\sum_{i+j\ {\rm even}}
			d_i^{(J)} d_j^{(K)}m_{ij}\cos(p\,i\pi/J)\cos(qj\pi/K),
			\quad H_{pq}=h_p^{(J)}h_q^{(K)}
			(1+\mathbf1_{\{2p=J,\ 2q=K\}}).
		\end{equation}
		Moreover,
		\begin{equation*}
			\|f_{k} - P\|_{L^{\infty}([x_{*}, 1] \times [-1, 1])}
			\le E := 8CM \sqrt{Q} + 2C \sqrt{D} \, \delta < 0.001 .
		\end{equation*}
		In\nobreakspace particular, \begin{math} -w_{k} W(s, R) \ge \min P - E \end{math}
		for\nobreakspace \begin{math} 0 < s \le \sigma \end{math} and
		\begin{math} 2^{k} \le R \le 2^{u} \end{math}, where~the minimum is taken over~the
		corresponding rectangle.
	\end{proposition}
	\begin{proof}
		The stationarity in Lemma~\ref{lem:2-1} gives
		\(W(s,R)=\mathcal F(s,b(\alpha(s)),R)\) for \(0<s\le S\) in either
		phase. Indeed interchanging the factors preserves the kernel and taking
		the complement reverses the cone curvature. This identity extends to
		zero by Propositions~\ref{prop:A-4} and~\ref{prop:B-2}.
		
		We first check that the ellipses lie in~the domain of~the estimates from~the preceding
		appendix. A~Bernstein ellipse of parameter\nobreakspace \begin{math} r \end{math} has semiaxes
		\begin{math} (r + r^{-1})/2 \end{math} and\nobreakspace \begin{math} (r - r^{-1})/2 \end{math}. On~the
		ellipse for~the order we have
		\begin{equation*}
			\lvert s - 0.117 \rvert \le \lvert S(1 + \epsilon)/2 - 0.117 \rvert + S(1 - \epsilon)(r_{s} + r_{s}^{-1})/4 < 0.55.
		\end{equation*}
		For~the ellipse corresponding to~the radius, set
		\begin{math} A = (r_{R} + r_{R}^{-1})/2 \end{math} and
		\begin{math} B = (r_{R} - r_{R}^{-1})/2 \end{math}.
		Since\nobreakspace \begin{math} \lambda A < 1 \end{math}, the~principal branch of
		\begin{math} \arcsin(\lambda y) = \xi + i \eta \end{math} is holomorphic in~a neighborhood
		of~this ellipse. The~identity
		\begin{equation*}
			\lambda y = \sin \xi\cosh \eta + i \cos \xi\sinh \eta
		\end{equation*}
		implies \begin{math} \lvert \xi \rvert \le \arcsin(\lambda A) \end{math}.
		Since\nobreakspace \begin{math} A^{2} - B^{2} = 1 \end{math}, the~ellipse with semiaxes
		\begin{math} \lambda A, \lambda B \end{math} lies in~the ellipse with semiaxes
		\begin{math} \sqrt{1 + \lambda^{2}B^{2}}, \lambda B \end{math}. Hence
		\begin{equation*}
			\frac{\sin^{2} \xi\cosh^{2} \eta}{1 + \lambda^{2}B^{2}} + \frac{\cos^{2} \xi\sinh^{2} \eta}{\lambda^{2}B^{2}} \le 1.
		\end{equation*}
		If \begin{math} \lvert \sinh \eta \rvert > \lambda B \end{math}, then the left-hand side is
		greater than \begin{math} \sin^{2} \xi + \cos^{2} \xi = 1 \end{math}. Consequently,
		\begin{math} \lvert \eta \rvert \le \operatorname{arsinh}(\lambda B) \end{math}. For~the
		three rows of~the preceding table, upper\nobreakspace bounds for
		\begin{equation*}
			\left(\lambda A, \quad (u - k)h \frac{\operatorname{arsinh}(\lambda B)}{\arcsin \lambda},
			\quad \frac{u - k}{2} \left(\frac{\arcsin(\lambda A)}{\arcsin \lambda} - 1 \right) \right)
		\end{equation*}
		are \begin{math} (0.997, 0.643, 0.742) \end{math},
		\begin{math} (0.976, 0.647, 0.759) \end{math} and
		\begin{math} (0.990, 0.649, 0.782) \end{math}, respectively. In\nobreakspace particular,
		\begin{math} \lvert \Im t \rvert < 0.65 \end{math} and
		\begin{math} 2^{k - 0.8} \le \lvert R \rvert \le 2^{u + 0.8} \end{math}. By
		\textbf{Propositions~\ref{prop:B-1}} and~\textbf{\ref{prop:B-2}}, the
		function\nobreakspace \begin{math} f_{k} \end{math} is holomorphic in~a neighborhood of~the product
		of~the two~closed ellipses. For\nobreakspace \begin{math} k = -7, 0 \end{math}, applying
		\textbf{Proposition~\ref{prop:B-3}}
		gives\nobreakspace \begin{math} \lvert f_{k} \rvert \le M \end{math}. For\nobreakspace \begin{math} k = 3 \end{math}
		we have\nobreakspace \begin{math} \lvert R \rvert \ge 4 \end{math} throughout the~ellipse, so
		the~same~bound follows from \textbf{Lemma~\ref{lem:B-1}}.
		
		We prove existence and uniqueness of~the interpolant by discrete orthogonality.
		For\nobreakspace \begin{math} 0 \le i \le J \end{math}, take\nobreakspace \begin{math} d_{i}^{(J)} = 1/J \end{math}
		except at\nobreakspace \begin{math} i = 0, J \end{math}, where~the weight
		is\nobreakspace \begin{math} 1/(2J) \end{math}. Let\nobreakspace \begin{math} h_{p}^{(J)} = 1/2 \end{math}
		for\nobreakspace \begin{math} 0 < p < J \end{math} and
		\begin{math} h_{0}^{(J)} = h_{J}^{(J)} = 1 \end{math}. Then for
		\begin{math} 0 \le p, p' \le J \end{math},
		\begin{equation*}
			\sum_{i = 0}^{J} d_{i}^{(J)}T_{p}(x_{i})T_{p'}(x_{i}) = h_{p}^{(J)} \mathbf{1}_{\{p = p'\}}.
		\end{equation*}
		Indeed, the~weighted average of\nobreakspace \begin{math} \cos (vi \pi/J) \end{math} at integer
		frequency \begin{math} v \end{math} is~the real\nobreakspace part of~the average of
		the\nobreakspace \begin{math} v \end{math}-th powers of the\nobreakspace \begin{math} 2J \end{math}-th roots
		of~unity. Since~this average vanishes unless \begin{math} 2J \end{math} divides
		\begin{math} v \end{math}, the~above identity follows from~the product formula for cosines.
		The~same~argument applies to\nobreakspace \begin{math} K \end{math} and\nobreakspace \begin{math} y_{j} \end{math}.
		
		Assign weight \begin{math} 2d_{i}^{(J)}d_{j}^{(K)} \end{math} to~each selected pair.
		Equivalently, multiply the~weights on~the full product grid
		by\nobreakspace \begin{math} 1 + (-1)^{i + j} \end{math}. The~resulting weights sum to\nobreakspace one. On~the full
		grid, multiplying a~mode by\nobreakspace \begin{math} (-1)^{i + j} \end{math} changes its~index
		from\nobreakspace \begin{math} (p, q) \end{math} to\nobreakspace \begin{math} (J - p, K - q) \end{math}, since
		\begin{equation*}
			(-1)^{i} T_{p}(x_{i}) = T_{J - p}(x_{i}), \qquad (-1)^{j} T_{q}(y_{j}) = T_{K - q}(y_{j}).
		\end{equation*}
		Reflection replaces \(pK+qJ\) by \(2JK-(pK+qJ)\).
		Thus \(\mathcal I\) selects one member of each orbit. On the line of
		equality the condition \(2p\ge J\) resolves the choice, with a fixed
		point only when \(J,K\) are both even. The number of orbits is
		\((N_sN_R+\mathbf1_{\{J,K\ \text{both even}\}})/2=D\).
		Consequently the selected modes are orthogonal on \eqref{eqn:C-1},
		with squared norms
		\begin{equation*}
			H_{pq} = h_{p}^{(J)}h_{q}^{(K)}
			\bigl(1 + \mathbf{1}_{\{2p = J, \ 2q = K\}} \bigr) \ge 1/4 .
		\end{equation*}
		The number\nobreakspace \begin{math} D \end{math} of~nodes equals the~number of orthogonal modes.
		These~modes form a~basis for~the nodal data, which proves existence and uniqueness of~the
		interpolant.
		
		We first\nobreakspace estimate the~effect of~errors at~the nodes. From
		\begin{math} -x_{*} = (\Lambda + \Lambda^{-1})/2 \end{math} we obtain the~following bounds
		on~the extended rectangle.
		\begin{equation*}
			\lvert T_{p}(x) \rvert \le (\Lambda^{p} + \Lambda^{-p})/2 \le \Lambda^{p}, \qquad \lvert T_{q}(y) \rvert \le 1 .
		\end{equation*}
		For\nobreakspace \begin{math} -x = \cosh v \ge 1 \end{math} the~identity
		\begin{math} T_{p}(x) = (-1)^{p}\cosh(pv) \end{math} bounds every~selected mode in\nobreakspace modulus
		by\nobreakspace \begin{math} C \end{math}. The~weighted squared norm of~the nodal errors is at\nobreakspace most
		\begin{math} \delta^{2} \end{math}. Orthogonality and~the
		bound\nobreakspace \begin{math} H_{pq} \ge 1/4 \end{math} therefore give an upper\nobreakspace bound
		of\nobreakspace \begin{math} 4 \delta^{2} \end{math} for~the sum of~the squared coefficient errors. By
		Cauchy--Schwarz the~resulting perturbation in~the expansion is at\nobreakspace most
		\begin{math} 2C \sqrt{D} \, \delta \end{math}.
		
		For~exact nodal data we use the~decay of~the Chebyshev coefficients
		\begin{math} c_{pq} \end{math} of\nobreakspace \begin{math} f_{k} \end{math}. Under~the substitutions
		\begin{math} x = (z + z^{-1})/2 \end{math} and\nobreakspace \begin{math} y = (w + w^{-1})/2 \end{math},
		the~function is holomorphic in~a neighborhood of~the product of~the closed annuli
		\begin{math} r_{s}^{-1} \le \lvert z \rvert \le r_{s} \end{math} and
		\begin{math} r_{R}^{-1} \le \lvert w \rvert \le r_{R} \end{math}. Its~Laurent series
		converges absolutely on~this product. Inverting either variable leaves the~function
		unchanged. Thus \begin{math} c_{pq} \end{math} is~the Laurent coefficient of
		index\nobreakspace \begin{math} (p, q) \end{math} multiplied by
		\begin{math} 2^{\mathbf{1}_{\{p > 0\}} + \mathbf{1}_{\{q > 0\}}} \end{math}. Parseval's
		identity on~the torus \begin{math} \lvert z \rvert = r_{s} \end{math},
		\begin{math} \lvert w \rvert = r_{R} \end{math} gives
		\begin{equation*}
			\sum_{p, q \ge 0}|c_{pq}|^{2} r_{s}^{2p}r_{R}^{2q} \le 16M^{2} .
		\end{equation*}
		The expansion holds on the extended rectangle since \(\Lambda<r_s\).
		Reduce any pair of frequencies modulo \(2J,2K\), reflect each into
		\([0,J]\), \([0,K]\), and if necessary apply the simultaneous
		reflection above. Each step preserves the selected nodal values, so the
		resulting basis mode is the unique interpolant of the original mode.
		The error for an omitted mode is bounded by
		\(\Lambda^p+C\le2C\Lambda^p\).
		
		Absolute convergence permits termwise interpolation. The omitted
		indices belong to \(\mathcal T=\{(p,q):pK+qJ\ge JK\}\). Thus the
		error for exact nodal data is bounded by
		\begin{equation*}
			\begin{aligned}
				2C\sum_{\mathcal T}|c_{pq}|\Lambda^p
				&\le 2C\left(\sum_{\mathcal T}|c_{pq}|^2 r_s^{2p}r_R^{2q}\right)^{1/2}
				\left(\sum_{\mathcal T}A_0^p B_0^q\right)^{1/2}\\
				&\le 8CM\sqrt Q .
			\end{aligned}
		\end{equation*}
		For fixed \(p\) the smallest admissible \(q\) is
		\(\max(0,K-\lfloor Kp/J\rfloor)\), giving the stated \(Q\) by two
		geometric sums. In row order the following are strict upper bounds for
		\((10^6\cdot8CM\sqrt Q,\,2C\sqrt D)\),
		\[
		(805,54),\qquad(897,51),\qquad(666,55).
		\]
		For an exact check write \(M=M_0\,2^{a/125}\), where
		\(M_0=w_k\cdot6\cdot10^7\) and \(a=93(5u+4)\) for \(k=-7,0\),
		and \(M_0=w_k\cdot2\cdot10^7\) and \(a=18(5u+4)\) for \(k=3\).
		For each displayed pair \((L_1,L_2)\), direct rational substitution gives
		\[
		(8\cdot10^6CM_0)^{250}2^{2a}Q^{125}<L_1^{250},
		\qquad 4C^2D<L_2^2 .
		\]
		The largest row sum is \(948\), so \(E<0.000948<0.001\).
		Lemma~\ref{lem:A-1} places the critical order in the covered interval.
	\end{proof}
	
	\subsection{Outward enclosure of a curvature value}\label{subsec:C-1}
	We now enclose the~curvature at each\nobreakspace node, accounting for~the integration errors. Throughout
	this~subsection, assume\nobreakspace \begin{math} 0 < s < 1/4 \end{math}, \begin{math} R > 0 \end{math},
	\begin{math} 0.65 < b < 1.6 \end{math} and\nobreakspace \begin{math} 0.8 < c = b/d < 2.5 \end{math}.
	For~either order of~the factors, set\nobreakspace \begin{math} g = g_{b} \end{math},
	\begin{math} T = g(R) \end{math}, \begin{math} P_{g} = (Re_{m}, Te_{n}) \end{math} and
	\begin{math} E = \{\lvert y \rvert > g(\lvert x \rvert )\} \end{math}, allowing
	\begin{math} b \end{math} to~vary independently of~the stationarity condition.
	We use \(U,V,N,D,I(g)\) from Lemma~\ref{lem:A-2}.
	\begin{proposition}\label{prop:C-2}
		For\nobreakspace \begin{math} S_{0} \ge 16 \end{math}, set\nobreakspace \begin{math} L = S_{0}(1 + R + T) \end{math},
		\begin{math} \nu = 2 + 2d \end{math}, \begin{math} P = S_{0}/8 \end{math}
		and\nobreakspace \begin{math} Q = L^{\nu}/16 \end{math}. Let\nobreakspace \begin{math} I \end{math} denote the~part
		of~the integral\nobreakspace \eqref{eqn:B-2} for\nobreakspace \begin{math} f = g \end{math}
		on\nobreakspace \begin{math} v \ge L \end{math}. Let\nobreakspace \begin{math} Z = 1 + X^{2}/(cL^{2}) \end{math},
		\begin{math} e = c^{-d}L^{-\nu}YZ^{-d} \end{math},
		\begin{math} B = (b + e)^{1/2} \end{math}, \begin{math} w = e(1 + d/Z)/B \end{math}
		and\nobreakspace \begin{math} b_{1} = B - w \end{math}. Define
		\begin{equation*}
			F(X, Y) = B^{n - 1} \left\langle
			\frac{w + (X/L)(R b_{1}U - TV)}
			{(1 + B^{2} + (X/L)^{2}(R^{2} + T^{2}) - 2(X/L)(RU + BTV))^{q}} \right\rangle_{m, n}.
		\end{equation*}
		For\nobreakspace \begin{math} N_{1}, N_{2} \ge 1 \end{math}, let
		\begin{math} \zeta = \exp (2 \pi\mathrm{i}/N_{1}) \end{math} and
		\begin{math} \eta = \exp (2 \pi\mathrm{i}/N_{2}) \end{math}. The~normalized forward
		Fourier\nobreakspace coefficients of\nobreakspace \begin{math} F \end{math} are
		\begin{equation*}
			v_{ij} = \frac{1}{N_{1}N_{2}} \sum_{k = 0}^{N_{1} - 1} \sum_{l = 0}^{N_{2} - 1}
			F(\zeta^{k}, \eta^{l})\zeta^{-ki} \eta^{-lj}.
		\end{equation*}
		Then
		\begin{equation*}
			\left|I - L^{-s} \sum_{i + j > 0} \frac{v_{ij}}{s + i + \nu j} \right|
			\le 24L^{-s}(P^{-N_{1}} + Q^{-N_{2}}).
		\end{equation*}
		Here\nobreakspace \begin{math} 0 \le i < N_{1} \end{math} and\nobreakspace \begin{math} 0 \le j < N_{2} \end{math}.
		If\nobreakspace \begin{math} S_{0} \ge 256 \end{math}, then we may replace \begin{math} 24 \end{math}
		by\nobreakspace \begin{math} 12 \end{math}.
	\end{proposition}
	\begin{proof}
		Substituting \begin{math} v = L/X \end{math} and\nobreakspace \begin{math} Y = X^{\nu} \end{math} gives
		the~identities \begin{math} g(v) = vB \end{math},
		\begin{math} g(v) - vg'(v) = vw \end{math} and\nobreakspace \begin{math} g'(v) = b_{1} \end{math} from
		\begin{math} g^{2} = bv^{2} + (1 + cv^{2})^{-d} \end{math}. In~the radial\nobreakspace integral,
		the~measure, numerator and denominator contribute the~factors
		\begin{math} v^{m + n - 2} \end{math}, \begin{math} v \end{math}
		and\nobreakspace \begin{math} v^{-2q} \end{math}, respectively. Since\nobreakspace \begin{math} m + n = 7 \end{math}
		and\nobreakspace \begin{math} 2q = 7 + s \end{math}, we have
		\begin{math} v^{-1 - s} \lvert dv \rvert = L^{-s}X^{s - 1}dX \end{math}. Thus
		\begin{equation*}
			I = L^{-s} \int_{0}^{1} X^{s - 1} F(X, X^{\nu}) \, dX.
		\end{equation*}
		Throughout the~closed complex bidisk \begin{math} \lvert X \rvert \le P \end{math},
		\begin{math} \lvert Y \rvert \le Q \end{math}, the~bounds
		\begin{math} \lvert X \rvert /L \le 1/[8(1 + R + T)] \end{math},
		\begin{math} \lvert Z - 1 \rvert < 0.02 \end{math}
		and\nobreakspace \begin{math} \lvert e \rvert < 0.09 \end{math} hold because
		\begin{math} c^{-d} < 1.2 \end{math}
		and\nobreakspace \begin{math} \lvert Z^{-d} \rvert < 1.03 \end{math}. In\nobreakspace particular,
		\begin{math} 0.74 < \lvert B \rvert < 1.31 \end{math} on~the principal branch, and we
		have\nobreakspace \begin{math} \lvert w \rvert < 0.23 \end{math}
		and\nobreakspace \begin{math} \lvert b_{1} \rvert < 1.54 \end{math}.
		Using\nobreakspace \begin{math} \lvert U \rvert , \lvert V \rvert \le 1 \end{math} and
		\begin{math} \lvert X \rvert (R + T)/L \le 1/8 \end{math} before raising the~angular
		denominator to~its power, we bound its real\nobreakspace part from below by
		\begin{equation*}
			1 + 0.65 - 0.09 - \frac{1}{64} - \frac{2 \cdot 1.31}{8} > 1 .
		\end{equation*}
		The~numerator has modulus at\nobreakspace most \begin{math} 0.23 + 1.54/8 \end{math}. It follows
		that\nobreakspace \begin{math} F \end{math} is holomorphic in~a neighborhood of~the bidisk,
		with\nobreakspace \begin{math} \lvert F \rvert < 4 \end{math} and\nobreakspace \begin{math} F(0, 0) = 0 \end{math}.
		For \(F(X,Y)=\sum h_{ij}X^iY^j\), Cauchy's estimate gives
		\(|h_{ij}|\le4P^{-i}Q^{-j}\). Thus
		\begin{equation*}
			\sum_{i\ge N_1\ {\rm or}\ j\ge N_2}|h_{ij}|
			\le A:=\frac{4(P^{-N_1}+Q^{-N_2})}{(1-P^{-1})(1-Q^{-1})}.
		\end{equation*}
		The series converges absolutely on the closed unit bidisk and
		\(h_{00}=0\). Termwise integration and Fourier orthogonality give
		\[
		L^s I=\sum_{i+j>0}\frac{h_{ij}}{s+i+\nu j},\qquad
		v_{ij}=\sum_{k,l\ge0}h_{i+kN_1,j+lN_2}
		\quad(0\le i<N_1,\ 0\le j<N_2).
		\]
		We omit \(v_{00}\), including all its aliases. This avoids division
		by \(s\) at the constant mode.
		
		Each~omitted Taylor coefficient contributes at\nobreakspace most its~absolute value to~the integral
		after division by\nobreakspace \begin{math} s + i + \nu j \end{math}. It can also enter at\nobreakspace most
		one~retained Fourier\nobreakspace coefficient, again with a~divisor greater than~one. Accounting
		for~both contributions bounds the~total error by\nobreakspace \begin{math} 2L^{-s}A \end{math}. Since
		\begin{math} (g^{2})'(v) = 2bv[1 - (1 + cv^{2})^{-1 - d}] \ge 0 \end{math}
		and\nobreakspace \begin{math} g(0) = 1 \end{math}, we have\nobreakspace \begin{math} L \ge 32 \end{math}
		and\nobreakspace \begin{math} Q > 1000 \end{math}, while \begin{math} P \ge 2 \end{math},
		or\nobreakspace \begin{math} P \ge 32 \end{math} when\nobreakspace \begin{math} S_{0} \ge 256 \end{math}. These
		inequalities give the~stated constants.
	\end{proof}
	
	\begin{proposition}\label{prop:C-3}
		Let \(0<s<1/4\), \(R>0\), \(0.65<b<1.6\), \(0.8<c=b/d<2.5\),
		and put \(E=D_g\), \(P=P_g\). Take a \texttt{Real} instance for these
		parameters and a \texttt{Family} of series tables for the same order
		enclosure. For a positive tolerance and \(\rho>1\), whenever the
		branch, denominator and enclosure tests below succeed, the first component
		\(\mathcal B\) returned by \texttt{certified(cap,tol,rho)} satisfies
		\[
		\frac{\Gamma(q)}{\pi^{7/2}}H_s[E](P)\in\mathcal B
		\]
		throughout the input balls. On the stationary branch,
		\((1+R^2)^{q/2}\mathcal B\) therefore encloses \(W\).
	\end{proposition}
	\begin{proof}
		Set \(p=q-1\). By \eqref{eqn:A-div},
		\begin{equation} \label{eqn:C-2}
			\frac{\Gamma(q)}{\pi^{7/2}}H_{s}[E](P)
			= -\frac{16 \Gamma(q)}{s \sqrt{\pi}}
			\int_{0}^{\infty} v^{m - 1}g(v)^{n - 1} \langle ND^{-q} \rangle_{m, n} \, dv .
		\end{equation}
		
		We apply\nobreakspace \eqref{eqn:A-4} with~the source and target radii in~the
		order\nobreakspace \begin{math} S^{3}, S^{2} \end{math}. For~phase \begin{math} 43 \end{math}, we
		take\nobreakspace \begin{math} (a, t) = (v, g(v)) \end{math}
		and\nobreakspace \begin{math} \epsilon_{0} = 1 \end{math}. For~phase \begin{math} 34 \end{math}, we
		take\nobreakspace \begin{math} (a, t) = (g(v), v) \end{math}
		and\nobreakspace \begin{math} \epsilon_{0} = -1 \end{math}. Since
		\begin{math} \mathcal{N} = \epsilon_{0} N \end{math} in~these coordinates, the~oriented
		radial integrand is given by
		\begin{equation} \label{eqn:C-3}
			F(v) = a^{3}t^{2} \langle \mathcal{N} D^{-q} \rangle_{4, 3}
			= \epsilon_{0} v^{m - 1}g(v)^{n - 1} \langle ND^{-q} \rangle_{m, n}.
		\end{equation}
		In~the following, we use
		\begin{math} B, C, b_{\pm}, A_{\pm}, c_{\pm}, J_{l}^{\pm} \end{math} as\nobreakspace in\nobreakspace \eqref{eqn:A-4}.
		
		\smallskip\noindent\emph{The integral near\nobreakspace \begin{math} v = R \end{math}.} Set\nobreakspace \begin{math} h = v - R \end{math}, \begin{math} D_{1} = (g(v) - T)/h \end{math} and \begin{math} D_{2} = (g(v) - T - hg'(v))/h^{2} \end{math}. Both divided differences are holomorphic at\nobreakspace \begin{math} h = 0 \end{math}. To bound them on a centered complex box containing the disk\nobreakspace \begin{math} \lvert h \rvert \le 8H \end{math}, use the identities
		\begin{equation*}
			D_{1} = \int_{0}^{1}g'(R + th) \, dt, \qquad
			D_{2} = -\int_{0}^{1}t \, g''(R + th) \, dt.
		\end{equation*}
		Interval evaluation of\nobreakspace \begin{math} g' \end{math} and\nobreakspace \begin{math} -g''/2 \end{math}
		on~this box encloses the two divided differences. To compute the derivatives,
		set\nobreakspace \begin{math} U = 1 + cv^{2} \end{math},
		\begin{math} f_{1} = b(1 - U^{-d - 1}) \end{math} and
		\begin{math} f_{2} = bc(1 + d)U^{-d - 2} \end{math}.
		Then\nobreakspace \begin{math} g' = vf_{1}/g \end{math} and
		\begin{math} g'' = (f_{1} + 2v^{2}f_{2} - (g')^{2})/g \end{math}. At a~real node
		\begin{math} h \ne 0 \end{math}, the~original divided differences can be used directly.
		Throughout the calculation we require the~principal branches of~all powers and square roots
		to~be analytic on~the boxes where they are used.
		
		We have \begin{math} b_{-} = h^{2}(1 + D_{1}^{2}) \end{math}
		and\nobreakspace \begin{math} c_{-} = h^{2}K \end{math}. Indeed, in~phase \begin{math} 43 \end{math} we
		have \begin{math} K = D_{2} + (f_{1}/(2g))(1 + D_{1}^{2}) \end{math}, and in~phase
		\begin{math} 34 \end{math} we have
		\begin{math} K = -D_{2} + (1 + D_{1}^{2})/(2g) \end{math}. To~see how the cancellation
		enters the calculation, write\nobreakspace \begin{math} g = g(v) \end{math}. Substituting
		\begin{math} g' = vf_{1}/g \end{math} into\nobreakspace \eqref{eqn:A-4} gives
		\begin{equation*}
			F(v) = Q_{*} \bigl[2g(c_{-}J_{p}^{-}-c_{+}J_{p}^{+}) + \xi_{*}(J_{p - 1}^{-}-J_{p - 1}^{+}) \bigr].
		\end{equation*}
		Indeed \begin{math} b_{+}-b_{-} = 4tt_{0} \end{math} and
		\begin{math} c_{+}-c_{-} = 2t_{0}(a' + t't/a) \end{math}. In~phase
		\begin{math} 43 \end{math} we have
		\begin{equation*}
			Q_{*} = \frac{v^{3}}{8Tp}, \qquad \xi_{*} = -f_{1} + \frac{1}{p - 1}, \qquad c_{+}-c_{-} = 2T(1 + f_{1}),
		\end{equation*}
		and in~phase \begin{math} 34 \end{math} we have
		\begin{equation*}
			Q_{*} = \frac{g^{2}v}{8Rp}, \qquad \xi_{*} = -1 + \frac{f_{1}}{p - 1}, \qquad c_{+}-c_{-} = \frac{2Rv(1 + f_{1})}{g} .
		\end{equation*}
		These formulas explain the common factors in \texttt{real\_pair},
		\texttt{complex\_bound} and \texttt{rawr}. The case \(R=1\) with \(f_1\)
		replaced by \(f'(r^2)\) gives the factors of \texttt{hessian\_cell}
		in Proposition~\ref{prop:A-3}. Let \(A=A_-\),
		\begin{equation*}
			\Omega = (1 + D_{1}^{2})(2B + b_{-})/A^{2}, \qquad z = h^{2}\Omega .
		\end{equation*}
		Then\nobreakspace \begin{math} z = 1 - (B/A)^{2} \end{math}. For\nobreakspace \begin{math} l = p, p - 1 \end{math},
		set\nobreakspace \begin{math} j = l/2 \end{math}, \begin{math} k = (l + 1)/2 \end{math},
		\begin{math} e = 3/2 - l \end{math},
		\begin{equation*}
			C_{1} = \frac{\Gamma(e)}{\Gamma(2 - j)\Gamma(2 - k)}, \qquad
			C_{2} = \frac{\Gamma(-e)}{\Gamma(j)\Gamma(k)} .
		\end{equation*}
		Here \(e=-1-s/2\) or \(-s/2\) is nonintegral. For real \(h\ne0\),
		the same connection formula~\cite[(15.8.4)]{DLMF} as in
		Proposition~\ref{prop:A-3} gives
		\begin{equation*}
			J_{l}^{-} = A^{-l}\{C_{1} \, {}_{2}F_{1}(j, k; 1 - e; z)
			+ C_{2}|h|^{2e}\Omega^{e} \, {}_{2}F_{1}(2 - j, 2 - k; 1 + e; z)\}.
		\end{equation*}
		Starting with \(H=R/64\), \texttt{near\_integral} halves the
		trial radius until \texttt{complex\_bound} certifies all principal
		branches and \(|z|<3/4\) on the box
		\(|\Re h|,|\Im h|\le8H\). For \(J_l^+\) it uses the ordinary
		Gauss function when \(|(B/A_+)^2|<3/4\), or the connection formula
		when \(|1-(B/A_+)^2|<3/4\) and the power passes its branch test.
		If none of the sixteen trial radii succeeds, the calculation stops
		without returning a bound. For \(l=p\) the singular factor
		is\nobreakspace \begin{math} |h|^{-2 - s} \end{math}, which reduces to\nobreakspace \begin{math} |h|^{-s} \end{math}
		after multiplication by\nobreakspace \begin{math} c_{-} = h^{2}K \end{math}.
		For\nobreakspace \begin{math} l = p - 1 \end{math} the~factor is already
		\begin{math} |h|^{-s} \end{math}. More precisely, we write
		\begin{math} J_{l}^{-} = \mathcal{R}_{l} + |h|^{2e} \mathcal{S}_{l} \end{math} with
		\begin{math} \mathcal{R}_{l}, \mathcal{S}_{l} \end{math} the two analytic coefficients
		above. The~resulting decomposition is
		\begin{math} F(R + h) = F_{0}(h) + |h|^{-s}F_{1}(h) \end{math} for~real
		\begin{math} 0 < \lvert h \rvert \le H \end{math}, with
		\begin{align*}
			F_{0}(h) &= Q_{*} \bigl[2g(h^{2}K \mathcal{R}_{p} - c_{+}J_{p}^{+})
			+\xi_{*}(\mathcal{R}_{p - 1} - J_{p - 1}^{+}) \bigr],\\
			F_{1}(h) &= Q_{*} \bigl[2gK \mathcal{S}_{p} + \xi_{*} \mathcal{S}_{p - 1} \bigr].
		\end{align*}
		Both coefficients \begin{math} F_{0}, F_{1} \end{math} thus extend holomorphically across
		zero. At\nobreakspace \begin{math} h = 0 \end{math} we have\nobreakspace \begin{math} A = B > 0 \end{math} and
		\begin{math} \Omega = 2(1 + g'(R)^{2})/B > 0 \end{math}. The~box tests
		for\nobreakspace \begin{math} A, \Omega \end{math} and~the hypergeometric arguments certify agreement
		of~the chosen branches with~the real formulas to either\nobreakspace side of~zero. Interval evaluation
		on~this rectangle gives\nobreakspace \begin{math} \lvert F_{j} \rvert \le M_{j} \end{math}.
		
		On~each of~the two~intervals \begin{math} v = R \pm Hx \end{math},
		\begin{math} 0 \le x \le 1 \end{math}, we interpolate \begin{math} F_{j} \end{math} at
		the\nobreakspace \begin{math} n \end{math} shifted Chebyshev roots. For a~function bounded in\nobreakspace modulus
		by\nobreakspace \begin{math} M \end{math} on~an ellipse of parameter\nobreakspace \begin{math} r \end{math}, Cauchy's
		formula gives \begin{math} \lvert c_{j} \rvert \le 2Mr^{-j} \end{math}
		for\nobreakspace \begin{math} j > 0 \end{math}. The~shifted ellipse of
		parameter\nobreakspace \begin{math} 16 \end{math} lies in
		\begin{math} \lvert x \rvert \le (2 + 16 + 1/16)/4 < 8 \end{math}. At~the root angles
		\begin{math} \phi_{i} = (2i + 1) \pi/(2n) \end{math}, the~cosine of frequency
		\begin{math} 2an \pm l \end{math} with\nobreakspace \begin{math} 0 \le l \le n \end{math} takes
		the~values \begin{math} (-1)^{a} \cos (l \phi_{i}) \end{math}, which vanish
		when\nobreakspace \begin{math} l = n \end{math}. The interpolant of~each Chebyshev mode consequently has
		norm at\nobreakspace most one. Summing the~errors from degrees \begin{math} n \end{math} and higher
		bounds the interpolation error by
		\begin{math} 4M_{j} \sum_{l \ge n}16^{-l} = 4M_{j}16^{-n}/(1 - 1/16) \end{math}
		for\nobreakspace \begin{math} F_{j} \end{math}.
		
		To compute the~weights for\nobreakspace \begin{math} \beta = 0, s \end{math}, we integrate
		\begin{math} T_{k}(2x - 1) = \sum_{l} b_{kl}x^{l} \end{math} against
		\begin{math} x^{-\beta}dx \end{math} and obtain
		$I_k=\sum_l b_{kl}/(l+1-\beta)$. For $1\le m<2n$ the geometric sum gives
		\[
		\sum_{i=0}^{n-1}\cos(m\phi_i)
		=\Re\!\left(e^{\mathrm i m\pi/(2n)}
		\frac{1-(-1)^m}{1-e^{\mathrm i m\pi/n}}\right)=0,
		\]
		since the quotient including the phase vanishes for even $m$ and is
		purely imaginary for odd $m$. Thus the product-to-sum formula gives
		\[
		\sum_{i=0}^{n-1}\cos(k\phi_i)\cos(l\phi_i)
		=\frac n2(1+\mathbf1_{\{k=0\}})\mathbf1_{\{k=l\}},
		\qquad 0\le k,l<n.
		\]
		Consequently the weights at $x_i=(1+\cos\phi_i)/2$ are
		\[
		w_i=\frac1n\left[I_0+2\sum_{k=1}^{n-1} I_k\cos(k\phi_i)\right],
		\qquad \sum_{i=0}^{n-1} w_i T_l(2x_i-1)=I_l\quad(0\le l<n).
		\]
		Integrating the uniform interpolation error on both intervals gives
		a total error of at most
		\begin{equation*}
			\frac{8 \, 16^{-n}}{1 - 1/16} \left(H M_{0} + \frac{H^{1 - s}M_{1}}{1 - s} \right).
		\end{equation*}
		
		\smallskip\noindent\emph{The remaining finite intervals.}
		Put \(L=256(1+R+T)\). The routine uses the following partition outside
		\([R-H,R+H]\). In the leftmost interval it splits at \(1\) only when
		\(R/2>1\) is certified.
		\[
		\begin{array}{c|c|c}
			\text{interval in }v&\text{coordinate }t&J=|dv/dt|\\ \hline
			[0,R/2]\ \text{without a split}&v&1\\
			{}[0,1],\ [1,R/2]\ \text{with a split}&v,\ \log v&1,\ e^t\\
			{}[R/2,R-H]&\log(R-v)&e^t\\
			{}[R+H,2R]&\log(v-R)&e^t\\
			{}[2R,L]&\log v&e^t
		\end{array}
		\]
		On the left of the singularity the logarithmic offset reverses the
		limits. In all rows the analytic factor \(J\) is the continuation
		of the positive real Jacobian. Since \(H\le R/64\) and \(L>2R\),
		the intervals cover the required set with disjoint interiors.
		
		We bisect a~real panel of~center \begin{math} u_{0} \end{math} and
		half-length\nobreakspace \begin{math} r_{0} \end{math} as~needed to~obtain, on~its ellipse of
		parameter\nobreakspace \begin{math} \rho > 1 \end{math}, a~finite upper\nobreakspace bound\nobreakspace \begin{math} M \end{math}
		for\nobreakspace \begin{math} \lvert JF \rvert \end{math}. We cover the~upper half of~the closed
		bounding rectangle of~the ellipse by interval rectangles. Before bisecting the~panel,
		the~routine tries \begin{math} 1, 3, 6, 12 \end{math} equal horizontal subdivisions
		in\nobreakspace turn. The~horizontal and vertical half-widths of~the full rectangle are
		\begin{math} r_{0}(\rho + \rho^{-1})/2 \end{math} and
		\begin{math} r_{0}(\rho - \rho^{-1})/2 \end{math}, respectively. On~each box we verify that
		the analytic principal branches defining \begin{math} g, g' \end{math} are finite. On~the
		two~intervals with coordinate\nobreakspace \begin{math} \log \lvert h \rvert \end{math}, we use
		\begin{equation*}
			g(v) - T = \frac{b h(v + R) + (1 + cv^{2})^{-d} - (1 + cR^{2})^{-d}}{g(v) + T}.
		\end{equation*}
		Indeed, \begin{math} v - R = h \end{math} and\nobreakspace \begin{math} T = g(R) > 0 \end{math}.
		Since\nobreakspace \begin{math} \Re g(v) > 0 \end{math} on~the analytic principal branch, the
		denominator does not vanish. Let\nobreakspace \begin{math} A_{0} \end{math} be a~lower bound for
		\begin{math} \Re[(v - R)^{2} + (g - T)^{2}] \end{math}, and
		let\nobreakspace \begin{math} a_{v}, a_{g} \end{math} be lower\nobreakspace bounds
		for\nobreakspace \begin{math} \Re v, \Re g \end{math}. Then, uniformly in~the angles, we have
		\begin{equation*}
			\Re D \ge G_{0} = A_{0} + 4R \min (0, a_{v}) + 4T \min (0, a_{g}).
		\end{equation*}
		We require \begin{math} G_{0} > 0 \end{math}. It follows
		that\nobreakspace \begin{math} D^{-q} \end{math} is holomorphic and
		\begin{math} \lvert D^{-q} \rvert \le G_{0}^{-q} \end{math} for~real
		\begin{math} q \end{math}. If\nobreakspace \begin{math} A_{0}, a_{v}, a_{g} \end{math} are positive,
		then we obtain a~second upper\nobreakspace bound for
		\begin{math} \langle \lvert D^{-q} \rvert \rangle_{m, n} \end{math}, namely
		\begin{equation*}
			\frac{\pi^{5/2} \Gamma(q - 5/2)}{8 \pi^{3} \Gamma(q)}
			(a_{v}R)^{-(m - 1)/2}(a_{g}T)^{-(n - 1)/2}A_{0}^{5/2 - q}.
		\end{equation*}
		In each factor use the chord coordinates from the proof of
		\eqref{eqn:B-3}. In dimension \(j\), the coordinate
		\(\xi_j=2\sin(\phi_j/2)\omega_j\), with \(\omega_j\in S^{j-2}\),
		has surface density \((1-|\xi_j|^2/4)^{(j-3)/2}\le1\).
		The joint probability density is therefore at most \(1/(8\pi^3)\).
		Since\nobreakspace \begin{math} r_{m}^{2} = 2(1 - U) \end{math}
		and\nobreakspace \begin{math} r_{n}^{2} = 2(1 - V) \end{math}, we have
		\begin{equation*}
			\Re D \ge A_{0} + a_{v}R|\xi_{m}|^{2} + a_{g}T|\xi_{n}|^{2}.
		\end{equation*}
		We extend both~chord integrals to~the whole spaces and rescale by
		\begin{math} (a_{v}R)^{1/2}, (a_{g}T)^{1/2} \end{math}. The~remaining five-dimensional
		integral is
		\begin{equation*}
			\int_{\R^{5}}(A_{0} + |z|^{2})^{-q}dz
			= \pi^{5/2} \frac{\Gamma(q - 5/2)}{\Gamma(q)}A_{0}^{5/2 - q} \qquad \textnormal{if }q > 5/2.
		\end{equation*}
		We multiply the~smaller valid angular bound by
		\begin{math} |J||v|^{m - 1}|g|^{n - 1}(|g - T|+|v - R||g'| + 2(T + R|g'|)) \end{math} to
		bound\nobreakspace \begin{math} \lvert JF \rvert \end{math} from above. By reflection this~estimate also
		holds on~the lower half of~the rectangle. The~uniform positive lower\nobreakspace bound
		on\nobreakspace \begin{math} \Re D \end{math} over~the compact angular domain ensures holomorphy of~the
		angular\nobreakspace integral. The~program subdivides or rejects any~panel that~fails a~test.
		
		For~an accepted panel, let\nobreakspace \begin{math} Q_{n} \end{math} be
		the\nobreakspace \begin{math} n \end{math}-point Gauss--Legendre rule. Denote
		by\nobreakspace \begin{math} p \end{math} the~truncation of~the Chebyshev series
		of\nobreakspace \begin{math} JF \end{math} at~degree \begin{math} 2n - 1 \end{math}. Since~the rule is
		exact on\nobreakspace \begin{math} p \end{math} and~its weights are positive,
		\begin{equation*}
			\left|\int JF - Q_{n}(JF) \right| \le (2r_{0} + 2r_{0})\|JF - p\|_{\infty}
			\le \frac{8r_{0} M \rho^{-2n}}{1 - \rho^{-1}}.
		\end{equation*}
		The floating-point logarithm only selects the integer \(n\).
		The routine evaluates the right-hand side at that integer in ball
		arithmetic and adds the resulting symmetric error. The nodes and
		weights are enclosed by \texttt{arb.legendre\_p\_root} at the current
		precision. If a panel is divided, both children use the same midpoint
		and receive half the tolerance. An unresolved subdivision past depth
		\(15\) stops the calculation.
		
		At a~real interior node we can evaluate \begin{math} J_{l} \end{math} using the~ordinary
		series at\nobreakspace \begin{math} x = (B/A)^{2} \end{math} when\nobreakspace \begin{math} x < 1/2 \end{math}.
		Otherwise we use the~connection formula at\nobreakspace \begin{math} 1 - x \end{math} and compute
		\begin{math} 1 - x = (A - B)(2B + A - B)/A^{2} \end{math}. For a~Gauss function with
		parameters \begin{math} (j, k; c_{0}) \end{math}, the~table starts
		with\nobreakspace \begin{math} u_{0} = 1 \end{math} and uses the~recurrence
		\begin{math} u_{i + 1} = u_{i}(i + j)(i + k)/[(i + c_{0})(i + 1)] \end{math}. To~bound
		the~tail after index\nobreakspace \begin{math} K - 1 \end{math}
		throughout\nobreakspace \begin{math} \lvert x \rvert \le r < 1 \end{math}, we require
		\begin{math} K > \lvert c_{0} \rvert \end{math} and
		\begin{equation*}
			Q_{K} = r(1 + \lvert j \rvert /K)(1 + \lvert k \rvert /K)/(1 - \lvert c_{0} \rvert /K) < 1 .
		\end{equation*}
		Starting at index\nobreakspace \begin{math} K \end{math}, successive terms have absolute ratio at\nobreakspace most
		\begin{math} Q_{K} \end{math} by~the triangle inequality. Here
		\begin{math} c_{0} \in \{2, 1 - e, 1 + e\} \end{math},
		where\nobreakspace \begin{math} e = -s/2 \end{math} or\nobreakspace \begin{math} -1 - s/2 \end{math}. Thus
		\begin{math} \lvert c_{0} \rvert < 17/8 < 8 \le K \end{math} at~every stopping test.
		The~geometric bound for~the table error is consequently
		\begin{math} \lvert u_{K} \rvert r^{K}/(1 - Q_{K}) \end{math}.
		
		At \(b_{\rm work}\) bits on the rectangle ending at \(2^u\), the
		tables use \(r\in\{0.0001,0.01,0.1,0.3,0.51\}\), with the stopping
		test
		\[
		|u_K|r^K/(1-Q_K)<2^{-(b_{\rm work}-58+4\max(0,u-1))}.
		\]
		At evaluation the exact argument is nonnegative, being a squared
		ratio or \((A-B)(A+B)/A^2\) with \(A\ge B\ge0\). Thus checking its
		upper endpoint suffices to select a valid \(r\), even if the enclosing
		ball extends slightly below zero. The table returns the polynomial
		through degree \(K-1\) plus the symmetric remainder. Failure to find
		a valid radius stops the calculation. These tables are used at real
		nodes only. The complex estimates use the Gauss functions directly.
		
		\smallskip\noindent\emph{The tail and orientation.}
		In \texttt{remote} we use Proposition~\ref{prop:C-2} with \(S_0=256\),
		\(P=32\), \(\nu=2+2d\), \(Q=L^\nu/16\). The proposed positive integers
		\(N_1,N_2\) must satisfy \(12P^{-N_1}\le{\rm tol}_{\rm tail}/2\)
		and \(12Q^{-N_2}\le{\rm tol}_{\rm tail}/2\) in interval arithmetic.
		If either comparison is inconclusive the calculation stops.
		The combined error in the integral is bounded by
		\(12L^{-s}(P^{-N_1}+Q^{-N_2})\).
		At each Fourier node put
		\begin{equation*}
			A = 1 + B_{0}^{2} + (X/L)^{2}(R^{2} + T^{2}), \qquad
			f = \frac{2XR}{LA}, \qquad k_{0} = \frac{2XB_{0}T}{LA},
		\end{equation*}
		where\nobreakspace \begin{math} B_{0}^{2} = b + e \end{math} as\nobreakspace in the~tail formula. At~these nodes
		\begin{math} \lvert X \rvert = \lvert Y \rvert = 1 \end{math},
		\begin{math} L \ge 256 \end{math}, \begin{math} 0 < d < 3/4 \end{math}
		and\nobreakspace \begin{math} c > 0.8 \end{math}. Hence
		\begin{math} \lvert Z \rvert \ge 1 - 1/(0.8L^{2}) > 0.98 \end{math} and
		\begin{math} \lvert e \rvert \le (0.8 \cdot 0.98)^{-3/4}L^{-2 - 2d} < 0.09 \end{math}.
		Since \begin{math} (R^{2} + T^{2})/L^{2} < 256^{-2} \end{math}, we have
		\begin{equation*}
			\Re A \ge 1 + 0.65 - 0.09 - 256^{-2} > 1.55, \qquad
			\Re D_{*} \ge 1 - \lvert f \rvert - \lvert k_{0} \rvert > 0.97, \quad D_{*} = 1 - fU - k_{0}V,
		\end{equation*}
		where\nobreakspace \begin{math} U, V \end{math} are~the angular coordinates. The~routine checks
		the~second inequality at each\nobreakspace node. Both~principal arguments lie
		in\nobreakspace \begin{math} (-\pi/2, \pi/2) \end{math}, so
		\begin{math} (AD_{*})^{-q} = A^{-q}D_{*}^{-q} \end{math}. Define
		\begin{math} M_{\ell}^{m, n} = \langle(1 - fU - k_{0}V)^{-\ell} \rangle_{m, n} \end{math}.
		The~weights for dimensions\nobreakspace \begin{math} j \end{math} and\nobreakspace \begin{math} j + 2 \end{math} are
		related by
		\begin{equation*}
			w_{j + 2}(u) = \frac{j}{j - 1}(1 - u^{2})w_{j}(u), \qquad
			w'_{j + 2}(u) = -juw_{j}(u), \qquad w_{j + 2}(\pm 1) = 0 .
		\end{equation*}
		With\nobreakspace \begin{math} D_{*} = 1 - fU - k_{0}V \end{math}, integration\nobreakspace by\nobreakspace parts in~the
		two~angular coordinates gives
		\begin{equation*}
			\langle UD_{*}^{-q} \rangle_{m, n} = \frac{qf}{m}M_{q + 1}^{m + 2, n}, \qquad
			\langle VD_{*}^{-q} \rangle_{m, n} = \frac{qk_{0}}{n}M_{q + 1}^{m, n + 2}.
		\end{equation*}
		Using the~even spherical moments, we find that the term of~degree
		\begin{math} 2j \end{math} in\nobreakspace \begin{math} M_{\ell}^{m, n} \end{math} is
		\begin{equation*}
			(\ell)_{2j} \sum_{i = 0}^{j} \frac{(f^{2}/4)^{i}(k_{0}^{2}/4)^{j - i}}
			{i!(m/2)_{i}(j - i)!(n/2)_{j - i}} .
		\end{equation*}
		The~odd terms vanish. To estimate the~remaining even powers, the~program checks
		\begin{math} u_{0} = \lvert f \rvert + \lvert k_{0} \rvert < 0.03 \end{math} at~each
		Fourier node. As \begin{math} 1 < \ell \le q + 1 < 37/8 \end{math}, the~ratios of
		successive terms in~the binomial majorant decrease, and
		\begin{math} u_{0}(\ell + 2j + 1)/(2j + 2) < 0.085 \end{math}. Summing the~tail beyond
		degree \begin{math} 2j \end{math} gives the upper\nobreakspace bound
		\begin{equation*}
			\frac{(\ell)_{2j + 1}u_{0}^{2j + 1}}{(2j + 1)!}
			\left(1 - u_{0} \, \frac{\ell + 2j + 1}{2j + 2} \right)^{-1}.
		\end{equation*}
		In\nobreakspace particular, writing \begin{math} w, b_{1} \end{math} as\nobreakspace in
		\textbf{Proposition~\ref{prop:C-2}}, the~value used in~the transform is
		\begin{equation*}
			B_{0}^{n - 1}A^{-q} \left[wM_{q}^{m, n} + \frac{X}{L}
			\left(Rb_{1} \frac{qf}{m}M_{q + 1}^{m + 2, n} - T \frac{qk_{0}}{n}M_{q + 1}^{m, n + 2} \right) \right].
		\end{equation*}
		The two forward Fourier transforms are divided by \(N_1N_2\).
		The exact alias sum is real since the Taylor coefficients of \(F\)
		in Proposition~\ref{prop:C-2} are real. The routine checks containment
		of zero in the imaginary part before projecting to a real interval.
		
		Write \(\mathcal I_{\rm near}\) for the oriented bound from
		\texttt{near\_integral}, \(\mathcal I_j\) for the oriented panel bounds
		from \texttt{cover}, and \(\mathcal I_{\rm tail}\) for the tail in
		the original order of the factors. The routine \texttt{remote} returns
		\(\epsilon_0\mathcal I_{\rm tail}\). Thus the enclosing ball is
		\[
		\mathcal B=-\frac{16\epsilon_0\Gamma(q)}{s\sqrt\pi}
		\left(\mathcal I_{\rm near}+\sum_j\mathcal I_j
		+\epsilon_0\mathcal I_{\rm tail}\right).
		\]
		By \eqref{eqn:C-3} the same orientation is used in all terms and
		\(\epsilon_0^2=1\), giving \eqref{eqn:C-2}. All three contributions
		include their remainders for the actual integers and panel sizes used.
	\end{proof}
	
	\subsection{Curvature bounds at and between the real interpolation nodes}\label{subsec:C-2}
	
	We use the~curvature bounds at~the interpolation nodes to~bound the~curvature between them.
	On~each rectangle, the~routine \texttt{cover\_degree} verifies both~ellipse inclusions and
	\begin{math} 8CM \sqrt{Q} + 2C \sqrt{D} \cdot 10^{-6} < 0.001 \end{math}
	using\nobreakspace \begin{math} 160 \end{math}-bit ball arithmetic. With
	\begin{math} \texttt{ORDER\_CEILING} = S = 0.233033 \end{math}, the~pairs in\nobreakspace \eqref{eqn:C-1}
	correspond to
	\begin{equation*}
		s_{i} = \frac{S}{2} \bigl(1 + \epsilon + (1 - \epsilon) \cos (i \pi/J) \bigr), \qquad
		R_{j} = \exp (t(\cos (j \pi/K))) .
	\end{equation*}
	The two extreme order nodes are\nobreakspace \begin{math} S \end{math}
	and\nobreakspace \begin{math} S/16384 \end{math}. The two extreme radii are evaluated as~exact powers
	of\nobreakspace two.
	
	\paragraph{The aperture at an order node.}
	Let\nobreakspace \begin{math} F(s, a) = J(s, a^{2}) \end{math} be as\nobreakspace in\nobreakspace \eqref{eqn:2-5}, and
	let\nobreakspace \begin{math} G = (1 + a^{2})^{q}F \end{math}.
	
	On \begin{math} 0.80 \le a \le 0.87 \end{math} both denominator bases are at\nobreakspace least
	\begin{math} 0.80^{2} \end{math}. By\nobreakspace \eqref{eqn:2-4} and Euler's integral,
	\begin{math} T_{m, n}(r) \le c_{n}(s) \end{math}
	for\nobreakspace \begin{math} 0 < s \le 0.234 \end{math}. The differentiated integrand is bounded by
	a~constant times \begin{math} r^{2}(1 - r^{2})^{s + 1} \end{math}, uniformly
	in\nobreakspace \begin{math} a \end{math}. Differentiating under~the integral, we have
	\begin{equation*}
		-G_{a} = 2aq(1 + a^{2})^{q - 1} \int_{0}^{1}(1 - r^{2})^{s + 1}
		\left[\frac{r^{3} T_{4, 3}}{(r^{2} + a^{2})^{q + 1}} +
		\frac{r^{2} T_{3, 4}}{(1 + a^{2}r^{2})^{q + 1}} \right]dr.
	\end{equation*}
	If \begin{math} 0.80 \le a \le 0.87 \end{math}, \begin{math} 0 \le s \le 0.234 \end{math}
	and\nobreakspace \begin{math} r \le 1/2 \end{math}, then
	\begin{math} T_{3, 4} \ge (3/2)^{-0.234} > 0.9 \end{math},
	since\nobreakspace \begin{math} \lvert u \rvert , \lvert v \rvert \le 1 \end{math} and
	\begin{math} \langle 1 \rangle_{3, 4} = \int_{-1}^{1}du/2 \int_{-1}^{1}(2/\pi) \sqrt{1 - v^{2}} \, dv = 1 \end{math}.
	Also \begin{math} (1 - r^{2})^{s + 1} > 0.69 \end{math},
	\begin{math} (1 + a^{2}r^{2})^{q + 1} < 2.3 \end{math} and\nobreakspace \begin{math} 2aq > 5 \end{math}.
	Retaining the second term on \(0\le r\le1/2\) and using
	\(\int_0^{1/2}r^2\,dr=1/24\), we get
	\[
	-G_a>\frac{5\cdot0.69\cdot0.9}{24\cdot2.3}>\frac1{30}.
	\]
	Proposition~\ref{prop:B-1} places \(\alpha(s)\) in \([0.80,0.87]\)
	for every real \(0<s\le0.234\). Since \(G(s,\alpha(s))=0\) and
	\((1+a^2)^q<10\), the mean value theorem gives
	\[
	|a-\alpha(s)|\le30|G(s,a)|\le300|F(s,a)|.
	\]
	For \(0\le t\le0.234\), the disk \(|z-t|\le0.43\) lies in
	\(|z-0.117|\le0.547\). Applying Cauchy's derivative estimate to
	\(\alpha(z)-0.838\) gives
	\(|\alpha'(t)|\le0.019/0.43<1/3\). For the order ball \(B_i\)
	containing the node \(s_i\) and its dyadic midpoint \(\widehat s_i\),
	we therefore have
	\[
	|a-\alpha(s_i)|\le
	300|F(\widehat s_i,a)|+\tfrac13\sup_{x\in B_i}|x-\widehat s_i|.
	\]
	Only the segment joining \(s_i\) and \(\widehat s_i\) is needed here.
	Both lie in \((0,0.234)\). The secant iteration proposes \(a\), and
	the routine checks \(0.80<a<0.87\) and encloses the residual directly.
	No convergence estimate for the iteration is required. At a precision
	of\nobreakspace \begin{math} b_{\rm ar} \end{math} bits, we take
	$\eta=2^{16-b_{\rm ar}}$. In \eqref{eqn:2-5} we use
	Lemma~\ref{lem:2-1}. On $[0,1-\eta]$ the analytic callback
	rejects boxes for which $v^2$ may meet $[1,\infty)$ or any of
	$1-v^2,v^2+a^2,1+a^2v^2$ meets the cut $(-\infty,0]$ of its power.
	On the remaining real interval $v^2+a^2\ge(1-\eta)^2+a^2>1$
	and $1+a^2 v^2\ge1$. In \eqref{eqn:2-4} Euler's beta average
	with first parameter $s/2$ has integrand
	$(1-v^2 t)^{(n-2-s)/2}\le1$ for $0\le t\le1$.
	Thus the absolute tail is bounded by
	\[
	(c_3(s)+c_4(s))\int_{1-\eta}^1[2(1-v)]^s\,dv
	=(c_3(s)+c_4(s))\frac{2^s\eta^{1+s}}{1+s}.
	\]
	The program includes this bound in the residual enclosure. With $b_*=124$,
	\texttt{cover\_slope} computes the orders at \(b_*+120\) bits.
	It stores one slope per index pair \((N_s,i)\), shared by all
	corresponding radius nodes. Since the last two grids have the same
	orders, \(15+19=34\) such calculations suffice.
	The routine enlarges the residual multiplier from \(300\) to \(512\)
	and accepts only when
	\begin{equation*}
		512 \lvert F(\widehat{s}_{i}, a) \rvert + \tfrac{1}{3} \sup_{x \in B_{i}} \lvert x - \widehat{s}_{i} \rvert < 2^{-b_{*} - 1}.
	\end{equation*}
	Rounding the~endpoints of~the ball outward to multiples
	of\nobreakspace \begin{math} 2^{-b_{*} - 10} \end{math} gives a~positive dyadic enclosure
	\begin{math} [a_{-}, a_{+}] \end{math}. The corresponding intervals in~the two~orders
	are\nobreakspace \begin{math} [a_{-}^{2}, a_{+}^{2}] \end{math} and
	\begin{math} [a_{+}^{-2}, a_{-}^{-2}] \end{math}, respectively, again with outward rounding.
	
	For~the curvature calculation we recompute \begin{math} s_{i} \end{math} at~the working
	precision. The two order intervals need not have the\nobreakspace same width. Both~contain the~exact
	node, so the~separately computed slope and order enclosures contain the~required pair.
	
	\paragraph{The curvatures at the nodes.}
	
	The~hypotheses of \textbf{Proposition~\ref{prop:C-3}} hold at~every node,
	since\nobreakspace \begin{math} 0 < s \le S < 1/4 \end{math}, \begin{math} 0.65 < b < 1.55 \end{math}
	and\nobreakspace \begin{math} 0.8 < b/d < 2.5 \end{math}. The~working precision for~both curvatures is
	\begin{math} b_{\rm work} = 126 \end{math} bits. On~the row \begin{math} i = J \end{math}
	the~program raises the~precision to \begin{math} b_{\rm work} = 150 \end{math} to control
	division by~the smallest order. Each~worker takes one~order and computes the~radius nodes
	for~which \begin{math} j \equiv i\pmod 2 \end{math}. To specify the~quadrature tolerances,
	put
	\begin{equation*}
		\tau = 10^{-6}, \qquad \mathfrak{c}_{s} = \frac{16 \Gamma(q)}{s \sqrt{\pi}}, \qquad
		e_{0} = \frac{\tau}{2w_{k} \mathfrak{c}_{s}(1 + R^{2})^{q/2}} .
	\end{equation*}
	In \texttt{certified\_cover\_pair} the~first component returned by \texttt{certified} is~the
	signed sum of~the near, intermediate and tail integrals times
	\begin{math} -\epsilon_{0} \mathfrak{c}_{s} \end{math}, as\nobreakspace in
	\textbf{Proposition~\ref{prop:C-3}}. Multiplying this~component by
	\begin{math} w_{k}(1 + R^{2})^{q/2} \end{math} yields an~enclosure
	of\nobreakspace \begin{math} w_{k} W \end{math} in\nobreakspace either phase. By \textbf{Proposition~\ref{prop:C-2}},
	the~error included in \texttt{remote} covers the~full weighted contribution from truncation
	and aliasing. The~near integral and~the Fourier tail each~have raw tolerance
	\begin{math} e_{0}/8 \end{math}. The~raw tolerance is\nobreakspace \begin{math} e_{0}/(2N_{p}) \end{math}
	on~each of the\nobreakspace \begin{math} N_{p} \end{math} initial finite panels with ellipse
	parameter\nobreakspace \begin{math} 5/2 \end{math}. The floating-point quotient in \texttt{panels} serves
	only to propose a~panel count. For\nobreakspace each initial half-length\nobreakspace \begin{math} r_{0} \end{math},
	the routine checks $0<2r_0\le0.65$ in ball arithmetic.
	After multiplication by the weight, each curvature ball must be finite
	and have radius less than \(\tau\). The endpoints are rounded outwards
	to seven decimal places. The routine \texttt{cover\_certificate}
	reconstructs the intervals from these integers and negates them to enclose
	\(f_k\). It computes \(\delta\) as the largest radius of the reconstructed
	balls, checks \(\delta<\tau\), and uses this new radius in
	Proposition~\ref{prop:C-1}. Thus the rounding of the stored data is
	included in \(E\).
	
	\paragraph{A lower bound between the nodes.}
	The program verifies that each pair in \eqref{eqn:C-1} occurs
	exactly once. It then applies the coefficient formula
	\eqref{eqn:C-coef} of Proposition~\ref{prop:C-1} to the midpoint data.
	To~verify the lower\nobreakspace bound up\nobreakspace to and including \begin{math} s = 0 \end{math},
	set\nobreakspace \begin{math} X = 2s/S - 1 \end{math} and
	\begin{equation*}
		\widetilde{P}(X, y) = P \left(\frac{X - \epsilon}{1 - \epsilon}, y \right)
		= \sum_{p = 0}^{J} \sum_{q = 0}^{K} c_{pq}T_{p}(X)T_{q}(y).
	\end{equation*}
	The~routine \texttt{affine\_basis} computes the coefficients of
	\begin{math} B_{p}(X) = T_{p}((X - \epsilon)/(1 - \epsilon)) \end{math} in~the basis
	\begin{math} T_{j}(X) \end{math}. Starting with\nobreakspace \begin{math} B_{0} = 1 \end{math} and
	\begin{math} B_{1} = (X - \epsilon)/(1 - \epsilon) \end{math}, it uses
	\begin{equation*}
		B_{p + 1} = 2B_{1}B_{p} - B_{p - 1}, \qquad
		2XT_{j}(X) = T_{j + 1}(X) + T_{\lvert j - 1 \rvert }(X).
	\end{equation*}
	We use \texttt{poly\_transform} to enclose these coefficients at\nobreakspace \begin{math} 210 \end{math}
	bits. The bound\nobreakspace \begin{math} \lvert T_{j} \rvert \le 1 \end{math}
	on\nobreakspace \begin{math} [-1, 1] \end{math} gives
	\begin{equation*}
		\widetilde{P}(X, y) \ge c_{00} - \sum_{p + q > 0} \lvert c_{pq} \rvert .
	\end{equation*}
	If this bound does not certify \(\widetilde P>0.007\), we try to
	reduce the computation to an edge. For \(j\ge1\),
	\[
	T_j'(\cos\theta)
	=j\frac{\sin(j\theta)}{\sin\theta}
	=j\sum_{\ell=0}^{j-1} e^{i(j-1-2\ell)\theta}.
	\]
	Pairing opposite frequencies gives coefficient \(2j\) at each positive
	frequency \(j-1,j-3,\ldots\), and coefficient \(j\) at frequency zero
	when \(j\) is odd. Thus for fixed \(q\) the derivative coefficients
	in \(X\) are obtained by starting with \(d_{J+1}=d_J=0\), setting
	\(d_j=d_{j+2}+2(j+1)c_{j+1,q}\) for \(j=J-1,\ldots,0\), then halving
	\(d_0\). The same coefficient bound applied to
	\(\pm\partial_X\widetilde P\) certifies a minimum at \(X=\mp1\)
	if it gives a strictly positive lower bound for the corresponding sign.
	Without a sign certificate we keep both variables.
	
	On each remaining dyadic box \texttt{tensor\_positive} encloses
	\(T_p(X)\) and \(T_q(y)\) by cosine evaluation on the hulls of the
	arccosines of the endpoints. Monotonicity of arccosine ensures coverage.
	A box is accepted only for a lower bound above \(0.007\). Otherwise
	it is bisected, retaining both children. The choice of coordinate uses
	the midpoints of the bounds
	\[
	2^{-\ell_X}\sum_{p,q}p^2|c_{pq}|,
	\qquad 2^{-\ell_y}\sum_{p,q}q^2|c_{pq}|,
	\]
	with \(\ell_X,\ell_y\) the subdivision depths. These are upper estimates
	for the variation from the center in each coordinate because the finite
	sum above gives \(\|T_j'\|_\infty\le j^2\). The choice affects only
	the subdivision order. An unresolved box at depth \(70\) in either
	coordinate stops the calculation.
	
	Let\nobreakspace \begin{math} B_{mn, k} \end{math} denote the~direct lower\nobreakspace bound or~the smallest accepted
	lower\nobreakspace bound for\nobreakspace \begin{math} \widetilde{P} \end{math} in~the
	order\nobreakspace \begin{math} (m, n) \end{math}. In Table~\ref{tab:C-1}, both~polynomial columns have
	entries greater than\nobreakspace \begin{math} 7 \end{math}, and~the error column has entries
	less\nobreakspace than\nobreakspace \begin{math} 1 \end{math}. Dividing by\nobreakspace \begin{math} 1000 \end{math} gives, on~each
	rectangle and in\nobreakspace either order,
	\begin{equation*}
		B_{mn, k} > 0.007, \qquad E < 0.001, \qquad -w_{k} W(s, R) \ge B_{mn, k} - E > 0.006 .
	\end{equation*}
	\begin{table}[htbp]\centering\small
		\caption{Bounds on $[0,S]\times[2^k,2^u]$ from $D$ pairs of nodes in each phase. All entries in the last three columns are in thousandths. We round the polynomial lower bounds down and the larger error up.}\label{tab:C-1}
		\begin{tabular}{@{}rrrrccc@{}}\toprule
			$k$ & $N_s$ & $N_R$ & $D$ & $10^3B_{34,k}$ & $10^3B_{43,k}$ & Upper bound for $10^3 E$\\\midrule
			$-7$ & $15$ & $90$ & $675$ & $7.053$ & $172.342$ & $0.812$\\
			$0$ & $19$ & $60$ & $570$ & $7.869$ & $13.123$ & $0.900$\\
			$3$ & $19$ & $71$ & $675$ & $7.051$ & $7.502$ & $0.670$\\
			\bottomrule\end{tabular}
	\end{table}
	
	For~either order of~the factors, the~number of~pairs in\nobreakspace \eqref{eqn:C-1} is
	\begin{equation*}
		\frac{15 \cdot 90}{2} + \frac{19 \cdot 60}{2} +
		\left\lceil \frac{19 \cdot 71}{2} \right\rceil = 675 + 570 + 675 = 1{,}920 .
	\end{equation*}
	Consequently, for~the two~orders of~the factors we need \begin{math} 3{,}840 \end{math}
	curvature enclosures. After division by\nobreakspace \begin{math} 1000 \end{math}, the~smallest
	difference between a~displayed lower\nobreakspace bound and~the corresponding error is
	\begin{math} (7.053 - 0.812)/1000 = 0.006241 \end{math}.
	\paragraph{Reproducing the calculation.}
	Use Python 3.12 with assertions enabled and \texttt{python-flint} 0.9.0. The calculation
	below used FLINT 3.6.0. The comparisons use the enclosing intervals. Last digits in the printed balls may vary across builds. The SHA-256 digest of the accompanying \texttt{bdg\_range.py} (UTF-8, LF) is
	\begin{center}\footnotesize\ttfamily
		c3fbdd5c3f43e78a27eb47cfc3fc5da7\quad 29f509c4c325b6a05016e5a31bdce9e3
	\end{center} The first command prints the grid sizes, pair counts and bounds for\nobreakspace \begin{math} E \end{math} with\nobreakspace \begin{math} \delta = 10^{-6} \end{math}. The second checks the last row of Table~\ref{tab:C-1}. The third runs the full calculation.
	\begin{verbatim}
		python3 bdg_range.py --dimensions
		python3 bdg_range.py --slab 3 --workers 7
		python3 bdg_range.py --all --workers 7
	\end{verbatim}
	The~option \texttt{--slab K} checks the~entire rectangle containing
	\begin{math} [2^{K}, 2^{K + 1}] \end{math} for\nobreakspace \begin{math} -7 \le K \le 6 \end{math}.
	A~full run begins with a~single check of~the order bounds in \textbf{Lemma~\ref{lem:A-1}}.
	The~workers then verify the~joint complex domain, the~complex aperture, the near-axis and
	exterior estimates and~the three grids. They compute the~exterior Hessian bounds separately
	for~each~order interval and phase, all using the\nobreakspace same arithmetic. The~run succeeds only
	if~every check passes.
	
	The~program recomputes the~bounds without reading saved numerical data. For~the integer
	tables, let\nobreakspace \begin{math} [l, u] \end{math} enclose a~quantity after multiplication by~its
	stated scale. The~program rounds outward, using \begin{math} \lfloor l\rfloor \end{math}
	for~the lower\nobreakspace bound and\nobreakspace \begin{math} \lceil u\rceil \end{math} for~the upper\nobreakspace bound. It
	consults the~tables only for~the final comparisons. For\nobreakspace each row of Table~\ref{tab:C-1} with
	entries \begin{math} b_{34}, b_{43}, e \end{math}, the~program verifies in\nobreakspace both phases that
	\begin{equation*}
		1000B_{mn, k} > b_{mn}, \qquad 1000E < e .
	\end{equation*}
	The~six lines that~start with \texttt{Certified dyadic slab} each~report the~left
	exponent\nobreakspace \begin{math} k \end{math}, the~phase, the~polynomial
	lower\nobreakspace bound\nobreakspace \begin{math} B_{mn, k} \end{math} and~the total error \begin{math} E \end{math}.
	Any~failed quadrature or comparison halts the~run. In increasing order
	of\nobreakspace \begin{math} k \end{math} and phase order\nobreakspace \begin{math} 34, 43 \end{math}, the~six lines
	in the Windows x86-64 run (CPython 3.12.16), encoded as ASCII with one LF after each line, have SHA-256 digest
	\begin{center}\footnotesize\ttfamily
		cf790ed20199addbc95885540d14a23a\quad 3cccd67991e4e64c543ae671cc7b0901
	\end{center}

	\subsection{Proof of the global curvature-sign corollary}\label{subsec:C-3}
	\begin{proof}[Proof of \textbf{Corollary~\ref{cor:2-1}}]
		Propositions~\ref{prop:A-1} and~\ref{prop:A-3} give the signs for
		\(R\le1/128\) and \(R\ge128\). For \(1/128\le R\le128\)
		choose the appropriate rectangle. Proposition~\ref{prop:C-3} encloses
		the nodal values, and Proposition~\ref{prop:C-1} with
		Table~\ref{tab:C-1} gives \(-w_kW(s,R)\ge B_{mn,k}-E>0\).
		Since \(w_k>0\) and \(q>0\), we conclude
		\[
		H_{mn}(s,R)=\frac{\pi^{7/2}}{\Gamma(q)(1+R^2)^{q/2}} W(s,R)<0.
		\]
		Every boundary point of radius \(R\) is the image of \(P_g\)
		under an element of \(O(m)\times O(n)\). Such maps preserve the set,
		the kernel and the centered truncations, hence the principal value.
	\end{proof}

	\section*{Acknowledgments}
	\begingroup\raggedright
	C. Gui and M. Zhao were supported by the National Natural Science Foundation of China Key Project (Grant No. 12531010).  C. Gui was also supported by University of Macau research grants CPG2024-00016-FST, CPG2025-00032-FST,  CPG2026-00027-FST, MYRG-GRG2026-00139-FSC,  UMDF Professorial Fellowship of Mathematics, Macao SAR FDCT 0003/2023/RIA1 and Macao SAR FDCT 0024/2023/RIB1.  J. Wei is partially supported by GRF grant of HK RGC entitled "On critical and supercritical Fujita equations".   M. Zhao was also supported by the Sichuan Province Science and Technology Program (Grant No. 2025ZYD0157).
	
	\par\endgroup
	\medspace
	
	\noindent\textbf{Declaration of generative AI and AI-assisted technologies.}
	The authors used ChatGPT (OpenAI) to assist in determining the sign of the fractional mean curvature, particularly in the intermediate compact region, in developing the computer-assisted estimates based on Chebyshev interpolation and interval arithmetic, and in carrying out some of the asymptotic calculations involved in the construction of the comparison profiles and the matching procedure. AI was also used in preparing the initial manuscript. The authors devised the
	proof strategy, critically revised and verified the mathematical
	arguments, and take full responsibility for the final manuscript.
	
	\raggedbottom
	
\end{document}